\documentclass[11pt]{amsbook}
\usepackage[T1]{fontenc}
\usepackage{lmodern}
\usepackage{microtype}
\usepackage{mathrsfs}

\usepackage{geometry}
\usepackage{setspace}

\usepackage[x11names, RGB, table]{xcolor} 
\definecolor{CompactNavy}{HTML}{23435B}
\definecolor{CompactTeal}{HTML}{006C68}
\definecolor{CompactIndigo}{HTML}{394F90}
\definecolor{CompactOchre}{HTML}{87531F}
\definecolor{CompactSlate}{HTML}{4F606A}

\definecolor{ColConjugacy}{HTML}{ADD8E6} 
\definecolor{RowAtom}{HTML}{E0FFD8} 
\definecolor{PropertyNumerical}{HTML}{FFF0D0} 
\definecolor{PropertyAlgebraic}{HTML}{D0E0FF} 
\definecolor{hirecolor}{HTML}{E3F4E5} 
\definecolor{termcolor}{HTML}{FBF1E2} 
\definecolor{extcolor}{HTML}{F9E3E4} 
\definecolor{headerBg}{HTML}{E5E7EB} 
\definecolor{lightHired}{HTML}{D4E8F8} 
\definecolor{lightTerm}{HTML}{E0F0E8}
\definecolor{lightExt}{HTML}{FDECEC} 
\definecolor{lightEmpty}{HTML}{F9FAFB} 
\definecolor{PhaseI}{HTML}{D1D5DB} 
\definecolor{PhaseII}{HTML}{9CA3AF} 
\definecolor{PhaseIII}{HTML}{6B7280} 
\definecolor{fiberd}{RGB}{200, 50, 50}
\definecolor{sechol}{RGB}{50, 50, 200}
\definecolor{secmero}{RGB}{230, 150, 50}

\usepackage{amsmath, amssymb, amsthm, amsfonts}
\usepackage{empheq} 
\usepackage{marvosym} 

\usepackage{csquotes}
\usepackage{enumitem}
\setlist[enumerate]{itemsep=3pt, topsep=4pt}
\setlist[enumerate,1]{label=(\arabic*)}
\usepackage{verbatim} 
\usepackage{etoolbox} 
\usepackage[hyphens]{url} 

\usepackage{graphicx}
\usepackage{array, float} 
\usepackage{tabularx, multirow} 
\usepackage{caption, subcaption} 
\usepackage{booktabs} 
\usepackage{adjustbox}
\usepackage{makecell} 
\usepackage{pifont} 

\renewcommand{\arraystretch}{1.3}

\usepackage{tikz} 
\usepackage{tikz-cd}
\usepackage{xy}
\xyoption{all} 

\usetikzlibrary{
    patterns, chains, positioning, scopes, matrix, arrows, backgrounds, 
    decorations.pathmorphing, decorations.pathreplacing, decorations.shapes, 
    fit, arrows.meta, calc, decorations.markings
}

\tikzset{mytablestyle/.style={%
    every picture/.style={remember picture,baseline},
    every node/.append style={
        inner sep=0pt,anchor=base,
        minimum width=1.8cm,align=center,
        text depth=.25ex,outer sep=1.5pt
    },
    every path/.append style={thick, rounded corners}
}}

\newcommand{\Z}{\mathbb{Z}}

\makeatletter
\renewcommand{\@pnumwidth}{2.1em}
\renewcommand{\@tocrmarg}{3.1em}
\renewcommand{\@makechapterhead}[1]{%
  \vspace*{20pt}%
  {\parindent \z@ \raggedright \normalfont
   \Huge\bfseries \thechapter.\ #1\par\nobreak\vskip 20pt}}

\renewcommand{\@makeschapterhead}[1]{%
  \vspace*{20pt}%
  {\parindent \z@ \raggedright
   \normalfont\Huge\bfseries #1\par\nobreak\vskip 20pt}}

\renewcommand{\section}{\@startsection{section}{1}%
  \z@{2.0ex plus 0.5ex minus 0.2ex}%
  {1.0ex plus 0.2ex}%
  {\normalfont\large\bfseries}}

\renewcommand{\subsection}{\@startsection{subsection}{2}%
  \z@{1.5ex plus 0.5ex minus 0.2ex}%
  {0.5ex plus 0.2ex}%
  {\normalfont\normalsize\bfseries}}
\makeatother

\newtheoremstyle{majorthm}
  {\ifdefined\compactedition 8pt\else 12pt\fi}
  {\ifdefined\compactedition 8pt\else 12pt\fi}
  {\itshape}{}{\bfseries}{.}{0.5em}{}

\newtheoremstyle{subthm}
  {\ifdefined\compactedition 7pt\else 10pt\fi}
  {\ifdefined\compactedition 7pt\else 10pt\fi}
  {\itshape}{}{\bfseries}{.}{0.5em}{}

\newtheoremstyle{defstyle}
  {\ifdefined\compactedition 8pt\else 12pt\fi}
  {\ifdefined\compactedition 8pt\else 12pt\fi}
  {\upshape}{}{\sffamily\bfseries}{.}{0.5em}{}

\newtheoremstyle{exstyle}
  {\ifdefined\compactedition 7pt\else 10pt\fi}
  {\ifdefined\compactedition 7pt\else 10pt\fi}
  {\upshape}{}{\bfseries}{.}{0.5em}{}

\newtheoremstyle{remstyle}
  {\ifdefined\compactedition 6pt\else 8pt\fi}
  {\ifdefined\compactedition 6pt\else 8pt\fi}
  {\upshape}{}{\itshape}{.}{0.5em}{}

\theoremstyle{majorthm}
\newtheorem{theorem}{Theorem}[chapter]

\theoremstyle{subthm}
\newtheorem{lemma}[theorem]{Lemma}
\newtheorem{proposition}[theorem]{Proposition}
\newtheorem{corollary}[theorem]{Corollary}
\newtheorem{conjecture}[theorem]{Conjecture}
\newtheorem{problem}[theorem]{Problem}

\theoremstyle{defstyle}
\newtheorem{definition}[theorem]{Definition}

\theoremstyle{exstyle}
\newtheorem{example}[theorem]{Example}

\theoremstyle{remstyle}
\newtheorem{remark}[theorem]{Remark}

\numberwithin{equation}{chapter}
\numberwithin{figure}{chapter}
\numberwithin{table}{chapter}

\usepackage[
    colorlinks=true,
    linkcolor=blue,   
    citecolor=red,    
    urlcolor=black,   
    filecolor=magenta 
]{hyperref}
\usepackage{bookmark}

\makeatletter
\renewcommand{\chaptermark}[1]{%
  \markboth{\ifx\@secnumber\@empty\else\@secnumber.\ \fi\MakeUppercase{#1}}%
           {\ifx\@secnumber\@empty\else\@secnumber.\ \fi\MakeUppercase{#1}}}
\makeatother

\AtBeginEnvironment{thebibliography}{%
    \setlength{\itemsep}{0pt}%
    \setlength{\parskip}{0pt}%
    \setlength{\topsep}{0pt}%
    \setlength{\partopsep}{0pt}%
}

\usepackage[nameinlink, capitalize]{cleveref}
\ifdefined\compactedition
  \input{compact-style.tex}
\else

\fi

\begin{document}


\frontmatter

\title{9$\frac{1}{2}$ Lectures in Atom Theory}

\author{Leonardo F. Cavenaghi}
\address{Institute of Mathematics and Informatics, Bulgarian Academy of Sciences}
\email{leonardofcavenaghi@gmail.com}

\author{Ludmil Katzarkov}
\address{Simons Center for Geometry and Physics, Stony Brook University, Stony Brook, NY 11794, USA. \& International Center for Mathematical Sciences (ICMS), Sofia, Bulgaria. \& Institute of Mathematics and Informatics, Bulgarian Academy of Sciences, Sofia, Bulgaria.}
\email{lkatzarkov@gmail.com}

\author{Maxim Kontsevich}
\address{Institut des Hautes \'Etudes Scientifiques, 35 route de Chartres, F - 91440 Bures-sur-Yvette}
\email{maxim@ihes.fr}

\date{} 

\maketitle

\cleardoublepage
\thispagestyle{empty}
\vspace*{\fill}
\begin{center}
\textit{To our families, for their infinite patience}
\end{center}
\vspace*{\fill}

\tableofcontents


\mainmatter

\chapter{Introduction}
\label{chap:intro}

A classical problem in algebraic geometry is to determine when a smooth complex projective variety $X$ of dimension $n$ is \emph{rational}, that is, birational to $\mathbb P^n$, or equivalently when its function field satisfies $\mathbb C(X)\cong\mathbb C(t_1,\ldots,t_n)$. A related concept is that of \emph{unirationality}. The variety $X$ is said to be \emph{unirational} if it admits a dominant rational map $\mathbb P^n\dashrightarrow X$. The first question we could ask is to what extent these two notions are related. 

For complex curves and surfaces, unirationality implies rationality: L\"uroth proved the one-dimensional case in $1876$ \cite{Luroth1876}, and Castelnuovo \cite{Castelnuovo1896} showed that a smooth complex projective surface with $q(S)=h^{1,0}(S)=h^1(S,\mathcal O_S)=0$ and $P_2(S)=h^0(S,\omega_S^{\otimes 2})=0$ is rational. (Zariski \cite{Zariski1958} extended this criterion to arbitrary characteristic, with the irregularity read as $h^1(S,\mathcal O_S)$; in positive characteristic, however, unirational surfaces need not be rational.) In general, over $\mathbb C$, unirationality implies the vanishing of $H^0(X,\Omega_X^p)$ for $p\ge 1$, of all plurigenera $H^0(X,\omega_X^{\otimes m})$ for $m\ge 1$, and the triviality of the topological fundamental group. However, already in dimension three, unirationality no longer implies rationality, as established in $1971$--$1972$ by three distinct methods:
\begin{enumerate}
  \item \emph{Birational rigidity.} Iskovskikh and Manin proved that every smooth quartic threefold $X_4\subset\mathbb P^4$ satisfies $\mathrm{Bir}(X_4)=\mathrm{Aut}(X_4)$ and is therefore irrational \cite{IskovskikhManin1971}. Pukhlikov extended birational (super)rigidity to \emph{general} smooth index-one Fano hypersurfaces $X_N\subset\mathbb P^N$ for $N\ge 5$ \cite{Pukhlikov1998}. The underlying method of maximal singularities is closely tied to Sarkisov's work on conic bundles \cite{Sarkisov1982Conic} and to the Sarkisov program, which factors birational maps between Mori fiber spaces into elementary links and was established in arbitrary dimension by Hacon and McKernan \cite{HaconMcKernan2013Sarkisov}. When the Fano index satisfies $r_X\ge 2$, however, birational rigidity typically fails: families of low-degree rational curves produce nontrivial birational maps to other Mori fiber spaces (for instance, projection from a line exhibits a smooth cubic threefold as a conic bundle).
  \item \emph{Intermediate Jacobians and Prym varieties.} Clemens and Griffiths proved the irrationality of every smooth cubic threefold $X_3\subset\mathbb P^4$ using its five-dimensional principally polarized intermediate Jacobian $(J(X_3),\Theta)$ \cite{Clemens1972}: blowing up points and smooth curves on a threefold can only add Jacobians of curves as polarized direct summands, whereas the theta divisor $\Theta\subset J(X_3)$ has a unique singular point, so that $(J(X_3),\Theta)$ is not isomorphic, as a principally polarized abelian variety, to a product of Jacobians of curves (for such products of dimension five, $\operatorname{Sing}\Theta$ is positive-dimensional). Beauville \cite{ASENS_1977_4_10_3_309_0} and Shokurov \cite{Shokurov1984Prym} extended Prym-theoretic obstructions to conic bundles $\pi\colon X\to S$, proving in particular that a standard conic bundle over $\mathbb P^2$ is irrational when its discriminant curve has degree at least $6$. The Clemens--Griffiths obstruction, however, is not a stable birational invariant (the threefolds of \cite{BCTSSD1985} recalled below are irrational by Prym-theoretic arguments, yet stably rational), and it does not extend to dimension $n\ge 4$: the middle cohomology then has even weight ($n$ even) or is in general not of Hodge level one ($n$ odd), and blowup centers of dimension up to $n-2$ contribute cohomology of varieties other than curves.
  \item \emph{Torsion, degenerations, and decompositions of the diagonal.} Artin and Mumford \cite{ArtinMumford1972} used the torsion subgroup of $H^3(X,\mathbb Z)$ to exhibit unirational threefolds that are not \emph{stably rational}, while Beauville, Colliot-Th\'el\`ene, Sansuc, and Swinnerton-Dyer \cite{BCTSSD1985} constructed irrational complex threefolds $X$ with $X\times\mathbb P^3$ birational to $\mathbb P^6$, separating rationality from stable rationality. Koll\'ar introduced reductions to positive characteristic to obstruct rationality of high-degree hypersurfaces \cite{Kollar1995Nonrational}. Combining Bloch and Srinivas's decomposition of the diagonal \cite{BlochSrinivas1983} with specialization in families, Voisin proved stable irrationality of very general quartic double solids \cite{Voisin2015, Voisin2016StableBI}. Extensions via unramified cohomology and differential forms in positive characteristic by Colliot-Th\'el\`ene and Pirutka \cite{ColliotThelene2016}, Totaro \cite{Totaro2016Hypersurfaces}, and Schreieder \cite{Schreieder2019SmallSlopes}, together with the conic-bundle results of Hassett, Kresch, and Tschinkel \cite{Hassett2016}, established stable irrationality for very general members of many families of hypersurfaces and complete intersections, while the specialization of birational types of Kontsevich and Tschinkel \cite{Kontsevich2019} yields the analogous specialization principle for rationality itself. Motivic invariants of birational maps were introduced by Lin and Shinder \cite{LinShinder2024MotivicMaps}.
\end{enumerate}

\ 

In dimension four and higher, smooth Fano varieties of K3 or Calabi--Yau Hodge type are largely beyond the reach of unramified cohomology and integral decompositions of the diagonal. A smooth cubic fourfold $X\subset\mathbb P^5$, for example, is unirational, has $H^{\mathrm{odd}}(X,\mathbb Z)=0$ and $\mathrm{Br}(X)=0$, and carries a weight-four primitive Hodge structure $H^4_{\mathrm{prim}}(X,\mathbb Z)$ of Hodge numbers $(0,1,20,1,0)$: Beauville and Donagi showed that its Fano variety of lines is an irreducible holomorphic symplectic fourfold \cite{BeauvilleDonagi1985}, Voisin proved the global Torelli theorem \cite{Voisin1986, Voisin2008TorelliCorrection}, and Hassett defined the countably many Noether--Lefschetz divisors $\mathcal C_d$, indexed by the discriminant $d$ of a rank-two algebraic sublattice containing the square $h^2$ of the hyperplane class \cite{Hassett1999SomeRationalCubics, Hassett2000SpecialCubics}. Hodge structures of K3 type also occur on ordinary Gushel--Mukai fourfolds \cite{Mukai1989Biregular,debarrekuznetsov,KuznetsovPerry2018GM} and on Verra fourfolds \cite{benedettiGuereManivelPerrin2026Verra,fay2026equivariantverra}, while Fano fivefolds of Calabi--Yau Hodge type carry a weight-five Hodge structure of Calabi--Yau-threefold type \cite{AF5FaveroIlievKatzarkov2014,IlievManivel2015}.

From the derived-category perspective, Bondal, Kapranov, and Orlov showed that blowing up a smooth codimension-$r$ subvariety $Z\subset X$ adds $r-1$ copies of $D^b(Z)$ semi-orthogonally to $D^b(X)$ \cite{BondalKapranov1990Serre, Orlov1993ProjectiveBundles}. On a cubic fourfold, Kuznetsov isolated the residual subcategory $\operatorname{Ku}(X)=\langle\mathcal O_X,\mathcal O_X(1),\mathcal O_X(2)\rangle^\perp \subset D^b(X)$ and conjectured that $X$ is rational if and only if $\operatorname{Ku}(X)\simeq D^b(S)$ for a projective K3 surface $S$ \cite{Kuznetsov2010}. This point of view was developed in connection with Hodge theory and Bridgeland stability in \cite{AddingtonThomas2014, Huybrechts2017K3Category, BLMNPS2021}. However, extracting birational invariants directly from semi-orthogonal decompositions is highly problematic due to the lack of uniqueness of decompositions and phantom subcategories \cite{GALKIN2015238}. Similarly, when a finite group $G$ acts on $X$ (studied classically via minimal models and cohomological invariants \cite{demazure1970sous, Reichstein2002, Dolgachev2009} and more recently through equivariant Burnside groups and symbols \cite{kontsevich2021equivariant, HassettTschinkel2021Equivariant,kresch2022burnside}), one seeks invariants compatible with equivariant blowups.

\ 

\ 

\section*{Quantum cohomology, blowups, and Hodge atoms}

By the Weak Factorization Theorem of W\l odarczyk and Abramovich, Karu, Matsuki, and W\l odarczyk \cite{Wlodarczyk2000, AKMW2002}, any birational map between smooth complex projective varieties factors into a finite chain of blowups and blowdowns along smooth centers of codimension $r\ge 2$. As an immediate consequence, to construct birational invariants it suffices to understand how candidate invariants change under smooth blowups $\operatorname{Bl}_Z X\to X$. The theory of Hodge atoms is built out of two main ingredients, Gromov--Witten invariants and quantum cohomology on the one hand and Hodge theory on the other, as we briefly explain next.

\ 

In rational cohomology, the blowup formula \cite[Theorem~7.31]{Voisin_2002} gives an isomorphism of rational Hodge structures,
\begin{equation}\label{eq:voisin}
H^*(\operatorname{Bl}_Z X,\mathbb Q) \cong H^*(X,\mathbb Q)\oplus\bigoplus_{j=1}^{r-1} H^{*-2j}(Z,\mathbb Q)(-j).
\end{equation}
Here, $(-j)$ denotes the Tate twist; for instance, for a surface center $Z$ the summand $H^2(Z,\mathbb Q)(-1)$ has weight four and Hodge bidegrees $(3,1),(2,2),(1,3)$, exactly as the primitive cohomology of a fourfold of K3 type. Consequently, rational Hodge structures alone do not separate the cohomology of $X$ from summands contributed by lower-dimensional centers. Note moreover that, for the usual cup products, the isomorphism~\eqref{eq:voisin} is not a ring isomorphism. The input coming from Gromov--Witten theory provides the additional structure needed to separate these pieces, as it upgrades~\eqref{eq:voisin} to a decomposition compatible with the (quantum) ring structures.

\ 

The genus-zero Gromov--Witten invariants \cite{Gromov1985, Kontsevich1994, behrend-fantechi1997} yield a deformation of the cup product into a family of associative, supercommutative Frobenius algebras \cite{Dubrovin1999, Manin:Frobenius:1999}; such deformations come from enumerative geometry data related to counting rational curves with incidence conditions. The first basic question is then: what is the analog of the above decomposition for these families of rings?

On a blowup $\operatorname{Bl}_Z X\to X$, the lines in the $\mathbb P^{r-1}$-fibers of the exceptional divisor $E=\mathbb P(N_{Z/X})$ pair positively with the anticanonical class. Consider the (family of) operator(s) of quantum multiplication by the \emph{Euler vector field} $\mathsf{Eu}=c_1(T_X)+\ldots$. These exceptional curves separate the eigenvalues associated with $E$ from the spectrum of the operator of $X$; this is very roughly the content of Iritani's blowup decomposition theorem \cite{iritani2023quantumcohomologyblowups, Iritani2026BlowupNotes}, which more generally gives the splitting of the meromorphic quantum connection of $\operatorname{Bl}_Z X$ locally into that of $X$ together with $r-1$ copies of that of $Z$. Moreover, we can obtain a ring isomorphism by appropriately translating the parameters used to identify the summands in the Hodge structure decomposition in Equation~\eqref{eq:voisin}.

This is the theoretical starting point of the theory of Hodge atoms of Katzarkov, Kontsevich, Pantev, and Yu \cite{katzarkovpantevyu}. They turn this local decomposition into birational invariants through two ingredients:
\begin{itemize}
  \item \emph{Non-Archimedean Berkovich analyticity.} Because complex-analytic convergence of the big Gromov--Witten potential is unknown in general, one works over the completed Puiseux series field $\mathbf k$, a complete algebraically closed non-Archimedean field whose absolute value is trivial on $\mathbb Q$ \cite{Berkovich1990, Temkin2011}. Since $|n!|_{\mathbf k}=1$, the Gromov--Witten series converge on an open Berkovich analytic supermanifold $B_X$, allowing quantum multiplication on tangent spaces $T_b B_X$ and analytic continuation to the blowup comparison domains.
  \item \emph{The Hodge group $\mathsf{Hod}$ and spectral decomposition.} In Deligne's Tannakian formalism \cite{Deligne-HodgeII,DeligneMilne1982}, passing from the universal Mumford--Tate group $\mathsf{MT}$ to the kernel $\mathsf{Hod}=\ker(f_2\colon\mathsf{MT}\to\mathbb G_m)$ of the Tate character $f_2$ (the action of $\mathsf{MT}$ on $\mathbb Q(1)$; see Definition~\ref{def:hodge-group}) trivializes all Tate twists $\mathbb Q(-j)$ while keeping track of Hochschild weights $p-q$ and cohomological parity $(-1)^k$. Since virtual fundamental classes are algebraic cycles, $\star$ and $\mathsf{Eu}$ are $\mathsf{Hod}$-equivariant. Along the Hodge-fixed locus $B_X^{\mathsf{Hod}}\subset B_X$, the Euler multiplication operator $\boldsymbol\kappa_b=(\mathsf{Eu}_b\star_b\cdot)$ commutes with $\mathsf{Hod}_{\mathbf k}$ and decomposes $H^*(X,\mathbf k)$ into $\mathsf{Hod}$-representations. Over the generic locus $\mathcal U_X\subset B_X^{\mathsf{Hod}}$ of maximal eigenvalue splitting, these pieces define the \emph{Hodge atoms} of $X$, while coalescing eigenvalues at special points form \emph{spectral molecules}.
\end{itemize}

The combination of the above-outlined spectral decomposition with Iritani's blowup theorem can be motivated via Bittner's presentation of $K_0(\mathrm{Var}_{\mathbb C})$ \cite{Bittner_2004}. Namely, we can consider an additive \emph{chemical formula}: the atoms of $\operatorname{Bl}_Z X$ consist of those of $X$ together with $r-1$ copies of those of $Z$. Since every smooth blowup center on an $n$-fold has dimension at most $n-2$, Weak Factorization implies that \emph{if an $n$-fold $X$ carries a Hodge atom that does not occur in any smooth projective variety of dimension at most $n-2$, then $X$ is irrational} \cite[Proposition~5.30]{katzarkovpantevyu}.

\ 

\ 

\section*{What are the goals of these lectures and how to read them?}

We have written these $9\frac{1}{2}$ lectures with three goals in mind. 

\ 

First, we aimed to provide a self-contained exposition for geometers without assuming prior familiarity with Gromov--Witten theory, derived categories, or non-Archimedean analytic geometry. We start from the axioms of genus-zero invariants, construct the Berkovich base $B_X$, define coarse, spectral, and $F$-bundle atoms, and compute explicit small-quantum obstructions.

\ 

Second, since the emergence of the theory of Hodge atoms, a remarkably large amount of work has built on it. As it was initially designed to solve problems in birational geometry, we have decided to compile many recent irrationality theorems, explicit calculations, and software implementations in a uniform notation. Briefly, we took it upon ourselves to organize the (already many) constructions in the literature into a unified framework.

Since many readers already have some practice with these subjects, and so that nobody has to finish the whole text before starting to work on related problems,\footnote{Indeed, we encourage readers not to wait until they feel fully prepared: they should start right away.} \textbf{Lecture~$1\frac{1}{2}$} (Chapter~\ref{chap:practical}), which immediately follows this Introduction, summarizes the computational workflow and documents \href{https://leonardofcavenaghi.github.io/atomicdecompositions/}{GEOATOMS} \cite{GEOATOMS2026} (comprising \texttt{gwflags}, \texttt{gwtoric}, \texttt{gwapp}, and a catalogue of $364$ symbolic quantum-cohomology presentations cross-referenced with Fanography \cite{BelmansFanography} and FanoBase \cite{BelmansBenedettiEtAl2026FanoBase}) together with the Julia/OSCAR package \href{https://mgemath.github.io/GKMtools.jl/stable/}{\texttt{GKMtools.jl}} \cite{holmes2025computationsequivariantgromovwittentheory,HolmesMuratore2026Effective}. Geometric results treated or surveyed in the text include the irrationality of very general cubic, Gushel--Mukai, and flag complete-intersection fourfolds \cite{katzarkovpantevyu,benedetti2026quantumcohomologyirrationalitygushelmukai,alexeev2026atomicdecompositioncompleteintersection}, K3-center criteria for special fourfolds \cite{guere2026irrationalitycubicfourfolds}, quartic double fivefolds, and quartic fivefolds \cite{BrockhofGalindoKatzarkovMartins2026}, conic-bundle rationality obstructions \cite{CavenaghiKatzarkovPomerleanoZhang2026}, and $G$-equivariant obstructions on rational threefolds and symmetric Verra fourfolds \cite{cavenaghi2026atomsmeetsymbols,fay2026equivariantverra}.

\ 

Third, we wish to outline a research program.

Chapters~\ref{chap:cr-atoms}--\ref{chap:spectra} formulate open problems connecting birational geometry, orbifold Gromov--Witten theory, homological mirror symmetry, singularity theory, and derived categories:
\begin{enumerate}
  \item Extending Iritani's blowup decomposition to Chen--Ruan orbifold quantum connections and relating orbifold atoms to equivariant Burnside invariants.
  \item Lifting the spectral summands of an A-model $F$-bundle to admissible subcategories in a semi-orthogonal decomposition of $\operatorname{Perf}(X)$, compatibly with Stokes filtrations and Bridgeland stability.
  \item Determining which integral transcendental lattices and quantum projectors are preserved across weak factorizations when categorical K3 conditions do not obstruct rationality \cite{OpenAI2026GeometricK3, Guere2026IntegralHodgeAtoms}.
  \item Proving the conjectural lattice-growth bound $\delta_{\mathrm{spec}}^{\max}(Y)\le\dim Y$ and generic constancy for the quantum differential equation, alongside the obstructions from formal monodromy \cite{Cai2026QuarticSymplectic, Cai2026CubicSymplectic} and from exponent classes modulo $\mathbb Z$ \cite{carazolli2026quantumconnectionapproachrationality, CaiHarderLee2026}.
\end{enumerate}

\ 

\ 

\section*{Structure of the \texorpdfstring{$9\frac{1}{2}$}{9 1/2} lectures}

The book consists of nine lectures (Chapters~1 and~2--\ref{chap:spectra}) together with the computational guide in Chapter~\ref{chap:practical}:
\begin{itemize}
  \item \emph{Computational guide (Chapter~\ref{chap:practical}).} Lecture~$1\frac{1}{2}$ summarizes the five-step procedure for computing atomic invariants, documents GEOATOMS and \texttt{GKMtools.jl} on explicit examples, and indexes where each theorem is proved.
  \item \emph{Foundations and fourfold irrationality (Chapters~\ref{chap:gw}--\ref{chap:f-bundles}).} Chapter~\ref{chap:gw} develops genus-zero Gromov--Witten theory, explains the emergence of the so-called Berkovich A-model base $B_X$, and gives geometric forms of related projective-bundle and blowup comparison theorems in quantum cohomology. We conclude by explaining torus localization methods for computing Gromov--Witten invariants.

  In Chapter~\ref{chap:atoms}, we define coarse and spectral Hodge atoms, weaker versions of Hodge atoms that suffice for many obstruction results; we classify atoms in dimension at most two and conclude with the proof of irrationality of very general cubic and Gushel--Mukai fourfolds.
  
  In Chapter~\ref{chap:f-bundles} we develop $\mathsf{ncHodge}$ structures and meromorphic $F$-bundles, relate them to Gu\'er\'e's formalism, and collect results for complete intersections in flag and toric varieties. We also present a further non-splitting test and introduce spectral molecules.
  \item \emph{Fivefolds, symmetries, and Chen--Ruan orbifold atoms (Chapters~\ref{chap:af5}--\ref{chap:cr-atoms}).} In Chapter~\ref{chap:af5} we study three-dimensional terminal minimal blowup centers via symplectic transversality on log resolutions and prove the irrationality of every smooth $(2,3)$ complete intersection in $\mathbb P^7$; this is the first application of the theory of Hodge atoms to the irrationality of fivefolds. 
  
  In Chapter~\ref{chap:cr-atoms} we turn to $G$-equivariant birational geometry. We incorporate finite group actions $G\subset\mathrm{Aut}(X)$ and prove non-linearizability results and obstructions for symmetric Verra fourfolds. Finally, we explain how to extend the theory of atoms to the setting of Chen--Ruan quantum cohomology and enrich it.
  \item \emph{Derived categories, Landau--Ginzburg mirrors, and spectral dimension (Chapters~\ref{chap:sod}--\ref{chap:spectra}).} 
  In Chapter~\ref{chap:sod} we treat smooth proper dg categories, semi-orthogonal decompositions, integral topological $K$-theory lattices, Kuznetsov components, relative deformations, and special cubic fourfolds. 
  
  In Chapter~\ref{chap:lg-bmodel} we compare the non-Archimedean A-model with the complex B-model of Landau--Ginzburg mirrors. We study Stokes data and vanishing cycles, the B-model $F$-bundle, the two-parameter mirror of $\mathbb P^1$, and the conjectural atomic semi-orthogonal decomposition. Finally, in Chapter~\ref{chap:spectra} we study exponents of quantum connections. Their classes modulo $\mathbb Z$ give an irrationality criterion in dimension at most four. Their refinement to actual numbers, the \emph{spectral dimension}, we compare with Steenbrink spectra, Serre dimensions, oscillatory integrals, and Witten complexes.
\end{itemize}

\ 

\ 

\section*{Some conventions and basic symbols}

Unless stated otherwise, all varieties are smooth, connected, and projective over $\mathbb C$. Throughout the book, $\mathsf{Eu}$ denotes the Euler vector field (specializing to $c_1(T_X)$ on the small-quantum locus) and $\boldsymbol\kappa_b=(\mathsf{Eu}_b\star_b\cdot)$ its multiplication operator. Table~\ref{tab:book-notation} collects the recurring symbols and conventions used across all chapters.

\begin{table}[ht]
\centering
\footnotesize
\begin{tabularx}{\textwidth}{@{}ll>{\raggedright\arraybackslash}X@{}}
\toprule
\textbf{Object} & \textbf{Symbol} & \textbf{Convention / Role} \\
\midrule
Quantum Euler field & $\mathsf{Eu}$ & Tangent vector field on $B_X$ ($c_1(T_X)$ on small locus) \\
Euler multiplication & $\boldsymbol\kappa_b$ & Endomorphism $(\mathsf{Eu}_b\star_b\cdot)$; framed matrix $K_b$ \\
Quantum grading & $\mathsf{Gr}$ & Acts on $H^k(X)$ as $\tfrac{k-\dim_{\mathbb C}X}{2}$ (distinct from $\mathsf{Gr}_{\mathsf{Eu}}$) \\
Generic Hodge-fixed locus & $\mathcal U_X \subset B_X^{\mathsf{Hod}}$ & Open dense locus of maximal distinct eigenvalue count \\
Reduced spectral cover & $\tilde{\mathcal U}_X\to\mathcal U_X$ & Finite \'etale cover; connected components give local atoms \\
Atom sets & $\mathsf{Atoms}_{\mathrm{coarse}},\mathsf{HAtoms},\mathsf{HAtoms}^F$ & Coarse rep., spectral cover, and $F$-bundle refinements \\
Atom multiplicities & $m_\alpha,\, a_\alpha$ & Covering degree $m_\alpha$ and fiber rank $a_\alpha$ (total rank $m_\alpha a_\alpha$) \\
Hodge-invariant rank & $\rho_\alpha,\, \rho_\alpha^G$ & $\dim (E^\alpha)^{\mathsf{Hod}}$ and $\dim (E^\alpha)^{G\times\mathsf{Hod}}$, respectively (distinct from Picard rank $\rho(X)$) \\
Hodge-difference counts & $\nu_j(\alpha)$ & Coefficient $[t^j]P_\alpha(t)$ of the Hodge polynomial \\
Exponents & $\overline{\mathrm{Exp}},\ \mathrm{Exp}(\lambda)$ & Exponent classes in $\mathbb Q/\mathbb Z$; actual growth orders in the natural lattice $H^\ast(X,\mathbf k)[[u]]$ \\
Spectral dimensions & $\dim_{\mathrm{spec}}(\lambda),\, \delta_{\mathrm{spec}}^{\max}(X)$ & Lattice growth dimension and generic max \\
\bottomrule
\end{tabularx}
\caption{Summary of recurring notation and conventions across Lectures~1, $1\frac{1}{2}$, and~2--\ref{chap:spectra}.}
\label{tab:book-notation}
\end{table}

\

\section*{Acknowledgements}

L.~F.~Cavenaghi and L.~Katzarkov are supported by the Simons Foundation, grant SFI-MPS-T-Institutes-00007697, and the Ministry of Education and Science of the Republic of Bulgaria, grant DO1-239/10.12.2024. L.~Katzarkov is supported by the Simons Investigators Award (no.~003136), NSF FRG grant DMS-2245099, and NSF FRG grant DMS-2255039. In addition, Ludmil Katzarkov and Maxim Kontsevich are grateful to Jeffrey Fuqua for his continuous financial support of mathematical research throughout the years.

\let\origthechapter\thechapter
\let\origtheHchapter\theHchapter
\renewcommand{\thechapter}{\texorpdfstring{1$\frac{1}{2}$}{1 1/2}}
\renewcommand{\theHchapter}{1half}

\chapter[How to compute: a practical guide]{How to compute: a practical guide to Hodge atoms}
\label{chap:practical}

This \emph{half}-lecture aims to give a summary of how atomic invariants can be computed in practice and how one works out examples aimed at obtaining new non-rationality results building on the theory of Hodge atoms. The most common interesting situation is when $X$ is a complex smooth projective variety obtained as a complete intersection in a projective space, a flag variety, or a toric variety. One might also want to understand $X$ equipped with a finite group action.

\ 

As we are going to see in the next chapters, the definitions of Hodge atoms rely on many (at least at first glance) complicated concepts. Moreover, they rely heavily on non-Archimedean geometry. However, in this lecture we aim to convince the reader that, for practical computation, we do not need this full machinery. More precisely, although these concepts are the foundation of the theory, for most applications the needed computations reduce to linear algebra over $\mathbb Q$ once one determines the operator of \emph{small quantum multiplication by the first Chern class}
\[
  \boldsymbol\kappa_{\mathrm{small}} := c_1(T_X)\star_{\mathrm{small}}(-).
\]
This is generally presented in matrix form after one chooses a basis, and what is actually computed is its compression (ambient projection) to the ambient part of the cohomology of a complete intersection. We also explain how Krylov determinants certify that these computations suffice and, when they do not, how to use a first-order big-quantum deformation or a Frobenius indicial recursion for the quantum differential equation.  

These computations require genus-zero three-point Gromov--Witten invariants, which are either already tabulated in \href{https://leonardofcavenaghi.github.io/atomicdecompositions/}{GEOATOMS} \cite{GEOATOMS2026} or can be computed with its software or with \href{https://mgemath.github.io/GKMtools.jl/stable/}{\texttt{GKMtools.jl}} \cite{holmes2025computationsequivariantgromovwittentheory, HolmesMuratore2026Effective}.

\subsection*{Organization of the chapter}
\begin{itemize}
  \item \textbf{Section~\ref{sec:prac-blueprint}} states a five-step procedure to obstruct rationality via Hodge atoms of a complete intersection.
  \item \textbf{Section~\ref{sec:prac-software}} describes GEOATOMS (\texttt{gwflags}, \texttt{gwtoric}, \texttt{gwapp}, and its symbolic catalogue) and \texttt{GKMtools.jl}. These are useful computational tools for performing the Gromov--Witten part of the required computations in atom theory. In some cases they can also be used to provide Hodge diamonds and other invariants related to Hodge structures.
  \item \textbf{Section~\ref{sec:prac-walkthroughs}} works out two detailed examples, a smooth cubic fourfold and a smooth quartic fivefold in $\mathbb P^6$, followed by three refinements: vanishing small-quantum cyclicity (Gushel--Mukai fourfolds), exponent classes of the quantum connection (cubic threefolds), and a $\mathbb Z/2$-equivariant linearizability obstruction.
  \item \textbf{Section~\ref{sec:prac-roadmap}} concludes with a summary table that indexes the invariants and chapters where theory is expanded for each geometric setting.
\end{itemize}

\section{A five-step computational procedure}
\label{sec:prac-blueprint}

Suppose $X$ is a smooth complex projective variety of dimension $d\ge 2$, typically Fano or rationally connected. Assume it can be presented inside a variety $F$ with a ``nice torus action''\footnote{Meaning that $F$ is a GKM space; see Section~\ref{sec:GKM-localization}.} (such as $\mathbb P^N$, a generalized flag variety $G/P$, or a smooth projective toric variety $X_\Sigma$). To use the theory of atoms to prove that $X$ is irrational (or that a given $G$-action is not linearizable), one can proceed in five concrete steps.

\medskip
\noindent\textbf{Step 1.}
Determine the Betti numbers $b_k(X)$, the Hodge diamond $h^{p,q}(X)$, and the orthogonal decomposition (with respect to the Poincar\'e pairing $\eta_X(\alpha,\beta)=\int_X\alpha\cup\beta$) between the \emph{ambient} (or monodromy-invariant) subspace and the \emph{primitive} (or vanishing) middle cohomology:
\begin{equation}\label{eq:prac-orth-split}
  H^*(X,\mathbb Q) = H^*_{\mathrm{amb}}(X,\mathbb Q) \oplus W, \qquad W := H^*_{\mathrm{amb}}(X,\mathbb Q)^\perp \subset H^d(X,\mathbb Q).
\end{equation}
For a smooth zero locus $X=Z(s)\subset F$ of an ample globally generated bundle of rank $c$ on an ambient space $F$ with $H^{\mathrm{odd}}(F,\mathbb Q)=0$, Sommese's Lefschetz theorem and Bloch--Gieseker hard Lefschetz ensure that $H^*_{\mathrm{amb}}(X,\mathbb Q) = \operatorname{im}(\iota^*\colon H^*(F,\mathbb Q)\to H^*(X,\mathbb Q))$ is $\eta_X$-nondegenerate and agrees with $H^*(X,\mathbb Q)$ outside the middle degree $d = \dim F - c$ (Section~\ref{sec:small-quantum-spectra}). From $h^{p,q}(X)$, form the total Hochschild--Hodge Laurent polynomial
\[
  P_X(t) = \sum_{k=-d}^{d}\nu_k(X)\,t^k,\qquad \nu_k(X) := \sum_{p-q=k} h^{p,q}(X).
\]

If $X = Y\cap H$ is a smooth Fano fourfold hyperplane section of a smooth Fano fivefold $Y$ with $H^{\mathrm{odd}}(X)=0$, $h^{3,1}(X)=1$, and $h^{3,1}(Y)=0$, check the inequality $b_4(Y) \le h^{2,2}(X) - 20$ of Benedetti, Fay, Gu\'er\'e, Manivel, and Perrin \cite[Theorem~4.1]{benedettiFayGuereManivelPerrin2026Criterion} (Theorem~\ref{thm:atomic-numerical-criterion} and~\eqref{eq:flag-numerical-criterion}). When it holds, as for cubic fourfolds ($1\le 21-20$), Gushel--Mukai fourfolds ($2\le 22-20$), and K\"uchle $(c5)$ fourfolds ($4\le 24-20$), Hodge-general members are irrational without Gromov--Witten computations. When this bound fails, or when one treats all smooth members of a family rather than Hodge-general ones, proceed to Step~2.

\medskip
\noindent\textbf{Step 2.}
Choose a homogeneous basis $\{a_1=\mathbf 1, a_2, \ldots, a_N\}$ of $H^*_{\mathrm{amb}}(X,\mathbb Q)$ where $\deg a_j = 2p_j$, compute the intersection matrix $\eta_{ij} = \int_X a_i\cup a_j$, and form the $N\times N$ matrix $A(q) = \eta^{-1} C(q)$ representing the ambient projection of $\boldsymbol\kappa_{\mathrm{small}} = c_1(T_X)\star_{\mathrm{small}}(-)$, where
\begin{equation}\label{eq:prac-ambient-matrix}
  C_{ij}(q) := \sum_{\beta\in\mathsf{NE}(X,\mathbb Z)} \bigl\langle c_1(T_X), a_j, a_i\bigr\rangle^X_{3,\beta}\, q^\beta.
\end{equation}
By the dimensional constraint~\eqref{eq:dimensional-constraint}, a curve class $\beta$ contributes to $C_{ij}(q)$ only when
\begin{equation}\label{eq:prac-degree-window}
  \langle c_1(T_X), \beta\rangle = p_i + p_j + 1 - d \;\in\; \{0, 1, \ldots, d+1\}.
\end{equation}
When $X$ is Fano, $c_1(T_X)$ is ample, so only \emph{finitely many} curve classes $\beta\in\mathsf{NE}(X,\mathbb Z)$ satisfy~\eqref{eq:prac-degree-window}, and $A(q)$ is a matrix whose entries are polynomials in the Novikov variables. Even though the theory is built over some non-Archimedean field $\mathbf k$, we show in Lemma~\ref{lem:flag-homogeneous-specialization} that setting all Novikov variables to $q^\beta = 1$ gives a matrix $A^{\mathrm{alg}}(1):=A(q)|_{q^\beta=1}\in\mathrm{Mat}_{N\times N}(\mathbb Q)$ that is conjugate (up to an overall nonzero scale $s\in\mathbf k^\times$ with $0<|s|_{\mathbf k}<1$) to the compression of $\boldsymbol\kappa_{b_s}$ to $H^*_{\mathrm{amb}}$ (its restriction, once $H^*_{\mathrm{amb}}$ is shown to be invariant in Step~3) at an actual small-quantum Berkovich point $b_s\in B_X^{\mathsf{Hod}}(\mathbf k)$:
\[
  A(b_s) = D_s^{-1}\bigl(s\,A^{\mathrm{alg}}(1)\bigr)D_s,\qquad D_s = \operatorname{diag}(s^{p_1},\ldots,s^{p_N}).
\]
Thus all eigenvalue multiplicities and Jordan block sizes on the ambient sector can be computed directly over $\mathbb Q$ from $A^{\mathrm{alg}}(1)$ (Section~\ref{subsec:flag-atomic-algorithm}).

Next, we verify whether $H^*_{\mathrm{amb}}(X,\mathbb Q)$ coincides with the full monodromy-invariant (or Hodge-general $\mathsf{Hod}$-invariant) subspace. When $X = Y\cap H \subset F$ satisfies $b_4(F) < b_4(Y)$ (as for K\"uchle $(c5)$ in $\mathrm{Gr}(3,7)$), the flag-ambient matrix $A^{\mathrm{alg}}(1)$ acts only on the image $H^*_F(X)$ of $H^*(F)$, which is strictly smaller than the image $H^*_Y(X)$ of $H^*(Y)$, and the remaining monodromy-invariant classes must be included before evaluating $\rho_\alpha$ (Section~\ref{subsec:flag-atomic-algorithm}).

\medskip
\noindent\textbf{Step 3.}
Suppose $H^*_{\mathrm{amb}}(X)$ is closed under $\star_{\mathrm{small}}$, which holds when $d$ is odd and $H^{\mathrm{odd}}(F)=0$, or when $d$ is even and global family monodromy $\Gamma$ fixes $\mathsf{NE}(X,\mathbb Z)$ with $W^\Gamma = 0$ (Proposition~\ref{prop:closedness}). Then $\boldsymbol\kappa_{\mathrm{small}}$ is block-diagonal on $H^*_{\mathrm{amb}}(X)\oplus W$ (Corollary~\ref{cor:spectrum-general}). To determine which eigenvalue $\lambda_{\mathrm{van}}$ of $A^{\mathrm{alg}}(1)$ carries $W$, apply one of the following criteria:
\begin{enumerate}[label=(\alph*)]
  \item \emph{Fano index $r_X \ge 2$.} Proposition~\ref{prop:closedness-fano} shows that $\boldsymbol\kappa_{\mathrm{small}}|_W = 0$, since $\langle c_1(T_X), \delta, \theta\rangle_{3,\beta}$ requires $\langle c_1(T_X),\beta\rangle = 1$, which cannot occur when $c_1(T_X) = r_X H_0$ with $r_X\ge 2$. Thus $\lambda_{\mathrm{van}} = 0$.
  \item \emph{Irreducible monodromy and a unique rational root.} When $\Gamma$ acts absolutely irreducibly on $W_{\mathbb C}$, Schur's lemma implies $c_1(T_X)\star_{\mathrm{small}}|_W = \lambda_{\mathrm{van}}\operatorname{id}_W$ with $\lambda_{\mathrm{van}}\in\mathbb Q$. Since the minimal polynomial of $A^{\mathrm{alg}}(1)$ annihilates $\mathbf 1$ and therefore annihilates the unital ring $QH^*_{\mathrm{small}}(X)$, if $\det(zI - A^{\mathrm{alg}}(1))$ has a \emph{unique} rational root, that root equals $\lambda_{\mathrm{van}}$.
  \item \emph{Index-one projective complete intersections.} For a smooth complete intersection of multidegree $(d_1,\ldots,d_r)$ in $\mathbb P^N$ of Fano index $r_X = N+1-\sum d_i = 1$, the primitive eigenvalue at $q=1$ is $\lambda_{\mathrm{van}} = -\prod_{i=1}^r d_i!$, the negative of the mirror shift $\prod_{i=1}^r d_i!$ in Givental's mirror theorem for index-one complete intersections \cite{Givental1996,Pandharipande1998}.
  \item \emph{Odd middle cohomology via Poincar\'e self-adjointness.} Suppose $d$ is odd, $H^{\mathrm{odd}}(X)=H^d(X)$, and $\mathbf 1$ is cyclic for $A^{\mathrm{alg}}(1)$ on $H^{\mathrm{even}}(X)$, so that $H^{\mathrm{even}}(X)\otimes_{\mathbb Q}\overline{\mathbb Q}\cong \bigoplus_\lambda \overline{\mathbb Q}[z]/(z-\lambda)^{m_\lambda}$ as a commutative algebra. By Frobenius self-adjointness, $\eta_X$ restricts nondegenerately to each generalized eigenspace $H^d_\lambda$ over $\overline{\mathbb Q}$. If $H^d_\lambda\neq 0$, choosing $\alpha,\beta\in H^d_\lambda$ with $\eta_X(\alpha,\beta)=1$ produces a nonzero even class $\Theta = \alpha\star_{\mathrm{small}}\beta\in H^{\mathrm{even}}_\lambda$ (with nonzero top-degree projection) satisfying $\Theta\star_{\mathrm{small}}\Theta = -(\alpha\star_{\mathrm{small}}\alpha)\star_{\mathrm{small}}(\beta\star_{\mathrm{small}}\beta) = 0$ by graded-commutativity and associativity. It follows that $H^{\mathrm{even}}_\lambda$ contains a nonzero nilpotent element and $m_\lambda\ge 2$. Whenever $\det(zI-A^{\mathrm{alg}}(1))$ has a unique repeated factor, and that factor is linear, all of $H^d(X)$ lies on the generalized eigenspace of that rational eigenvalue.
\end{enumerate}
Adding the Hodge numbers of $W$ to those of the ambient generalized eigenspace $E^A_\lambda$ gives the corresponding cluster rank, Hodge polynomial $P_\Sigma(t)$, invariant rank $\rho_\Sigma = \dim (E_\Sigma)^{\mathsf{Hod}}$ (equal to $\dim E^A_\lambda$ when $W^{\mathsf{Hod}}=0$), and Jordan defect $\gamma_\Sigma = m_a^{A}(\lambda) - m_g^{A}(\lambda)$ (Section~\ref{subsec:evaluation-dictionary}).

\medskip
\noindent\textbf{Step 4.}
At a small-quantum point, a repeated eigenvalue of $A^{\mathrm{alg}}(1)$ could in principle split further when big-quantum coordinates $t_a$ are turned on along $B_X^{\mathsf{Hod}}$. There are three practical ways to handle this (Section~\ref{subsec:choosing-quantum-points}):
\begin{enumerate}[label=(\roman*)]
  \item \emph{Krylov cyclicity determinant.} Assuming $H^*_{\mathrm{amb}}(X) = H^*(X)^{\mathsf{Hod}}$ has dimension $N$, put $K^- := -A^{\mathrm{alg}}(1)$ and compute the $N\times N$ determinant
  \begin{equation}\label{eq:prac-krylov}
    \Delta_{\mathrm{cyc}}^{\mathrm{alg}}(1) := \det\bigl(\mathbf 1,\, K^-\mathbf 1,\, (K^-)^2\mathbf 1,\, \ldots,\, (K^-)^{N-1}\mathbf 1\bigr).
  \end{equation}
  If $\Delta_{\mathrm{cyc}}^{\mathrm{alg}}(1)\neq 0$, Corollary~\ref{cor:small-point-generic-cyclicity} and Remark~\ref{rem:cyclic-specialization-one} guarantee that the small-quantum point \emph{already lies in the generic locus $\mathcal U_X$}. This means that the number of distinct eigenvalues at this point is already the generic one, so no eigenvalue splits on a neighborhood of it in $B_X^{\mathsf{Hod}}$, and the clusters computed in Step~3 are the exact coarse Hodge atoms of $X$.
  \item \emph{Single-cluster cyclicity.} If $\Delta_{\mathrm{cyc}}^{\mathrm{alg}}(1)=0$ because another eigenvalue fails cyclicity, project $\mathbf 1$ onto the generalized eigenspace $A_\lambda$ of $K^-$ for the eigenvalue $\lambda$ (of dimension $m$) to obtain its idempotent unit $e_\lambda = P_\lambda(\mathbf 1)$~\eqref{eq:molecule-idempotent} and check whether $e_\lambda, N_\lambda e_\lambda, \ldots, N_\lambda^{m-1} e_\lambda$ span $A_\lambda$, where $N_\lambda = (K^- - \lambda I)|_{A_\lambda}$ (Proposition~\ref{prop:selected-cluster-no-further-splitting}).
  \item \emph{Monotonicity without non-splitting, or a first-order big deformation.} Even when $\Delta_{\mathrm{cyc}}^{\mathrm{alg}}(1)=0$ (as on ordinary Gushel--Mukai fourfolds, where the $2$-dimensional ambient zero eigenspace is semisimple), any generic coarse atom $\alpha$ descending from a cluster $\Sigma$ on a nearby neighborhood in $\mathcal U_X$ is a $\mathsf{Hod}$-direct summand of $E_\Sigma$ and therefore satisfies $\rho_\alpha \le \rho_\Sigma$. Thus $\rho_\Sigma \le 2$ with $\nu_2(\Sigma)>0$ \emph{already proves irrationality} without needing non-splitting (Theorem~\ref{thm:gm4-irrational}), whereas proving the K3-center criterion for special members uses a first-order big deformation along a degree-$4$ class (Section~\ref{subsec:benedetti-deformation}).
\end{enumerate}

\medskip
\noindent\textbf{Step 5.}
Compare the resulting atom (or cluster) invariants against what can arise from smooth blowup centers $Z$ of dimension $\dim Z \le d - 2$:
\begin{itemize}
  \item \emph{Fourfolds ($d=4$, centers $\dim Z\le 2$).} By Table~\ref{tab:atoms-dim-2} (Chapter~\ref{chap:atoms}), every coarse atom of a point, curve, or surface with $\nu_2(\alpha) = [t^2]P_\alpha(t) > 0$ comes from a minimal surface with $p_{\mathsf g}>0$ and satisfies $\rho_\alpha \ge 3$. Thus \emph{any fourfold carrying an atom (or cluster) with $\nu_2 > 0$ and $\rho \le 2$ is irrational} (Theorem~\ref{thm:non-rationality-atoms}). Moreover, without Hodge-generality, one can use the Jordan defect instead: under the hypotheses of Theorem~\ref{thm:flag-spectral-criteria} (which give $\nu=1$ and $\nu'=0$ on the cluster carrying $W$, see~\eqref{eq:flag-evaluation-invariants}), if every eigenvalue of the specialized Euler matrix has Jordan defect $\gamma = m_a - m_g \le 1$, then condition~\eqref{eq:eval-heart} fails, and $X$ can be rational only if every weak factorization of a birational map $X\dashrightarrow\mathbb P^4$ contains a surface blowup center whose minimal model is a projective K3 surface $S$. For cubic and ordinary Gushel--Mukai fourfolds, the stronger conclusion $H^4_{\mathrm{prim}}(X,\mathbb Q)\cong H^2(S,\mathbb Q)(-1)$, an isomorphism of rational Hodge structures, holds by Theorems~\ref{thm:guere-rational-cubic-k3} and~\ref{thm:gm-rational-k3}.
  \item \emph{Fivefolds ($d=5$, centers $\dim Z\le 3$).} By Theorem~\ref{thm:af5-threefold-bound} (Chapter~\ref{chap:af5}), every coarse atom of a smooth projective threefold with $\nu_3(\alpha) = [t^3]P_\alpha(t) > 0$ satisfies $\rho_\alpha \ge 4$. Consequently, \emph{any smooth projective fivefold carrying a coarse atom (or cluster) with $\nu_3 > 0$ and $\rho \le 3$ is irrational} (Theorem~\ref{thm:af5-general-obstruction}).
  \item \emph{Threefolds ($d=3$, centers $\dim Z\le 1$) and $\mathbb P^1$-products.} Curve centers already have $\rho = 2$ and $\nu_1 = \mathsf g$, so coarse rational Hodge ranks alone rarely obstruct threefold rationality. Instead, pass to the \emph{meromorphic quantum connection} $\nabla_{u\partial_u} = u\partial_u + u^{-1}\boldsymbol\kappa_b + \mathsf{Gr}$: compute the exponent classes modulo $\mathbb Z$ (Definition~\ref{def:exponent-classes}) of a cyclic generic factor (for a point, a curve, and a surface these are $\{\!\{\overline 0\}\!\}$, $\{\!\{\overline{1/2},\overline{1/2}\}\!\}$, and $\{\!\{\overline 0,\overline 0,\overline 0\}\!\}$ \cite{carazolli2026quantumconnectionapproachrationality}; Proposition~\ref{prop:low-dim-types}), or compute the actual growth orders and the spectral dimension $\dim_{\mathrm{spec}}(\lambda)$ in the natural lattice $L_b = H^*(X,\mathbf k)[[u]]$ (Definition~\ref{def:dimension}).
  \item \emph{Finite group actions ($G\subset\mathrm{Aut}(X)$).} Work on the $(G\times\mathsf{Hod})$-fixed locus and track the pair $(\rho_\alpha,\rho_\alpha^G)$ (Chapter~\ref{chap:cr-atoms}): for $d=3$, comparing $(\rho,\rho^G,P(t))$ against the $1$-dimensional $G$-atom table (Lemmas~\ref{lem:general-low-dim-atoms}--\ref{lem:Zp-low-dim-atoms}) obstructs linearizability even on rational threefolds (Theorem~\ref{thm:x1111}); for $d=4$, $\nu_2 > 0$ and $\rho^G \le 2$ obstructs $G$-birationality to $\mathbb P^4$ even when non-equivariant $\rho$ is large (Theorem~\ref{thm:g-verra-evaluated-obstruction}).
\end{itemize}

\section{Computational platforms: GEOATOMS and \texttt{GKMtools.jl}}
\label{sec:prac-software}

When $X$ is a generalized flag variety $G/P$, a smooth projective toric variety $X_\Sigma$, a GKM space, or a smooth complete intersection cut out by a globally generated equivariant vector bundle $E$, virtual localization and the quantum Lefschetz theorem (Theorems~\ref{thm:GKM-formulae} and~\ref{thm:GKM-complete-intersection} in Section~\ref{sec:GKM-localization}) reduce the three-point invariants in~\eqref{eq:prac-ambient-matrix} to finite sums over decorated trees of torus-invariant curves. Each tree weight is a rational function on the Lie algebra $\mathfrak t$ of the torus, with poles along the hyperplanes where moving equivariant weights of the deformation complex vanish; besides tangent weights of $X$ at fixed points, these include combinations such as $\lambda_{C,j,0}-\tfrac kd\lambda_C$ and node-smoothing weights $\lambda_{v,e_1}/d(e_1)+\lambda_{v,e_2}/d(e_2)$ (Section~\ref{sec:GKM-localization}). These poles cancel upon summing over all trees of fixed degree. Two open-source packages evaluate these localization sums in exact arithmetic.

\subsection{GEOATOMS (\texttt{gwflags}, \texttt{gwtoric}, \texttt{gwapp}, and the symbolic catalogue)}
\label{subsec:prac-geoatoms}

\href{https://leonardofcavenaghi.github.io/atomicdecompositions/}{GEOATOMS} (\url{https://leonardofcavenaghi.github.io/atomicdecompositions/}, source repository \url{https://github.com/leonardofcavenaghi/atomicdecompositions}) \cite{GEOATOMS2026} provides genus-zero Gromov--Witten computations and atomic-invariant routines in Python ($\ge 3.9$, using \texttt{sympy} and \texttt{mpmath}, with optional SageMath support). It consists of four parts:
\begin{enumerate}
  \item \emph{\texttt{gwflags} (Flag varieties and homogeneous complete intersections \cite{alexeev2026atomicdecompositioncompleteintersection}).} Computes genus-zero Gromov--Witten invariants and ambient small-quantum Euler matrices $c_1(T_X)\star_{\mathrm{small}}$ for generalized flag varieties $G/P$ of simple Lie types $A$--$G$ and products thereof (such as $\mathbb P^3\times\mathbb P^3$, specified as \texttt{A3xA3 -{}-keep 1,4}), twisted by direct sums of line bundles or curve-wise convex homogeneous vector bundles. Equivariant Schubert classes are restricted to torus fixed points via Billey's formula, decorated trees are canonicalized via center-rooted AHU hashing to compute $|\mathrm{Aut}(T)|$, and each localization sum is evaluated in exact \texttt{fractions.Fraction} arithmetic at two independent rational points of $\mathfrak t$. The package \texttt{gwflags} is also used for the computations related to Steps 4 and 5 above.
  \item \emph{\texttt{gwtoric} (Smooth projective toric varieties and complete intersections \cite{BrockhofGalindoKatzarkovMartins2026}).} Implements decorated-tree localization on smooth projective toric varieties $X_\Sigma$ specified by primitive fan ray generators and maximal cones (including projective spaces, products, and split projective bundles $\mathbb P_{\mathbb P^n}(\bigoplus_i \mathcal O(a_i))$ in the quotient convention), twisted by direct sums of nef torus-invariant line bundles, together with routines for unit cyclic determinants and multisets of exponent classes.
  \item \emph{\texttt{gwapp} (Browser workspace).} Running \texttt{python3 -m gwapp -{}-port 8650} (or \texttt{python3 -m gwflags.gui} / \texttt{python3 -m gwtoric.gui}; the flag, toric, and combined packages are distributed as development versions \texttt{1.1.0.dev1}, alongside the stable flag release \texttt{v1.0.5}) launches a local interface with separate Flag and Toric workspaces, Schubert and toric basis inspectors, checkpointed execution (with parallel workers, set by \texttt{-{}-workers N} on the command line), and JSON/LaTeX export of $A(\mathbf y)$ (the matrix $A(q)$ of Step~2, with the Novikov variables written $\mathbf y$), $\mathsf{Gr}$, eigenvalues, cyclic determinants, and exponent classes. (In the public catalogue and \texttt{spectral-data.json}, $A(\mathbf y)=[c_1(T_X)\star_{\mathrm{small}}(-)]_{\mathrm{amb}}$, whereas eigenvalue selection in the connection-analysis interface and legacy \texttt{connection-exponents.json} exports uses $B=-A$, matching $K_b^-=-\boldsymbol\kappa_b$ in~\eqref{eq:prac-krylov}.)
  \item \emph{Symbolic catalogue.} The online catalogue records $364$ symbolic quantum-cohomology presentations across dimensions $0$ through $8$: $131$ flag-variety and homogeneous bundle computations together with $3$ fourfolds cut out in the homogeneous varieties $\mathrm{LG}(3,6)$, $\mathsf{G}_2/P_2$, and the spinor tenfold; $62$ toric presentations of Fano threefolds (smooth toric Fano threefolds and nef complete intersections in toric varieties), covering $81$ of the $105$ smooth Fano threefold families of Iskovskikh and Mori--Mukai ($20$ flag realizations and $62$ toric presentations, with $\mathrm{Fl}(1,2;\mathbb C^3)$ in both models and all $105$ families indexed against \href{https://fanography.info/}{Fanography} \cite{BelmansFanography}); $96$ toric complete-intersection fourfolds (Coates--Kasprzyk--Prince \texttt{CKP} and Hausen--Laface--Mauz \texttt{HLM} models, including the Verra fourfold \texttt{HLM-29}); and $72$ toric and projective-bundle Fano fivefolds. Each entry records the ambient matrix rank, the full Hodge-invariant dimension, the unit cyclic determinant, the per-eigenvalue multisets of exponent classes in $\mathbb Q/\mathbb Z$ (called regularized exponent multisets in the catalogue), and the atomic Hodge polynomials $P_\alpha(t)$ when the stated cohomological and cyclicity hypotheses hold, together with cross-references to Fanography, FanoBase, \texttt{Grassmannian.info}, and the Graded Ring Database (GRDB).
\end{enumerate}

\noindent\emph{Python and command-line usage.}
The following script evaluates the plane-curve numbers $N_1,N_2$ of Example~\ref{ex:kontsevich-proof}, the $27$ lines on a smooth cubic surface (Example~\ref{ex:cubic-surface}) in both engines, Bertram's degree-$1$ invariant on $\mathrm{Gr}(2,4)$, and the $5\times 5$ ambient Euler matrix of a smooth cubic fourfold (Example~\ref{ex:cubic-fourfold}):
\begin{verbatim}
from gwflags import FlagVariety, projective_space, grassmannian
import gwtoric

# 1. Plane curves via gwflags: N_1 = 1 line, N_2 = 1 conic
P2 = projective_space(2)
print(P2.gw([P2.pt, P2.pt], beta=(1,)))  # 1
print(P2.gw([P2.pt] * 5,    beta=(2,)))  # 1

# 2. 27 lines on a cubic surface (zero insertions, twisted by O(3))
P3_flag  = FlagVariety("A3", [1])
P3_toric = gwtoric.projective_space(3)
print(P3_flag.gw([],  beta=(1,),      K=[[3]]))  # 27
print(P3_toric.gw([], beta=(1,1,1,1), K=[[3]]))  # 27

# 3. Bertram's degree-1 invariant on Gr(2,4) = A3 / P_2
G = grassmannian(2, 4)
print(G.gw([G.schubert((2,)), G.schubert((1,3,2)), G.pt], beta=(1,)))  # 1

# 4. Ambient matrix M = c_1(TX)*, grading Gr, and basis indices idx
P5 = FlagVariety("A5", [1])
M, Gr, idx = P5.small_quantum_multiplication(K=[[3]])
print("M =", M)
print("Gr =", Gr)
print("idx =", idx)
\end{verbatim}
Equivalently, from the command line, a complete intersection $X\subset G/P$ is specified by the Lie type, the kept simple roots (\texttt{-{}-keep}), and the bundle multidegrees (\texttt{-K}):
\begin{verbatim}
# Inspect Schubert basis, dimension, and Fano index of ordinary GM fourfolds:
python3 -m gwflags.cli A4 --keep 2 -K "1;2" info
# Compute c_1(TX)*, Gr, and specialized spectrum with 8 parallel workers:
python3 -m gwflags.cli A4 --keep 2 -K "1;2" sqm --workers 8
\end{verbatim}

\subsection{GKM localization and big-quantum correlators via \texttt{GKMtools.jl}}
\label{subsec:prac-gkmtools}

Holmes and Muratore's package \href{https://mgemath.github.io/GKMtools.jl/stable/}{\texttt{GKMtools.jl}} \cite{holmes2025computationsequivariantgromovwittentheory,HolmesMuratore2026Effective} (\url{https://mgemath.github.io/GKMtools.jl/stable/}, repository \url{https://github.com/mgemath/GKMtools.jl}) is a Julia library built on \texttt{OSCAR} for equivariant cohomology, quantum Schubert calculus, and Gromov--Witten localization on GKM spaces.

The two packages cover overlapping and distinct computational regimes:
\begin{itemize}
  \item \emph{Flag and toric atomic invariants in GEOATOMS.} For flag varieties $G/P$, smooth projective toric varieties $X_\Sigma$, and supported complete intersections, GEOATOMS archives $364$ symbolic operator matrices together with cyclic determinants, multisets of exponent classes, and atomic Hodge polynomials, and \texttt{gwflags} / \texttt{gwtoric} compute $A(\mathbf y)$, $\mathsf{Gr}$, $\Delta_{\mathrm{cyc}}^{\mathrm{alg}}(1)$, and exponent classes over $\mathbb Q$.
  \item \emph{Abstract GKM graphs and higher-point invariants.} Operating on combinatorial GKM graphs, \texttt{GKMtools.jl} (version \texttt{v1.0.0} \cite{HolmesMuratore2026Effective}) applies to smooth Schubert and Bott--Samelson varieties, equivariant and weighted blowups, Seidel spaces, noncompact bundle total spaces, and orbifold GKM graphs (such as stacky weighted projective spaces). It also computes symbolic $\mathbb T$-equivariant invariants in any genus (positive genus through tables of Hodge integrals; for proper targets these lie in $H^*_{\mathbb T}(\mathrm{pt},\mathbb Q)$, while for non-proper targets such as bundle total spaces they are defined by localization and are rational functions of the equivariant parameters), $\psi$-class insertions and top Chern classes of vector bundles on the moduli space, correlators with any number of insertions (as needed for big-quantum products), the small equivariant quantum product, and, on homogeneous spaces $G/P$, a quantum Chevalley routine that reconstructs ordinary small quantum Schubert calculus from root data \cite{HolmesMuratore2026Effective}. These positive-genus computations concern the GKM target itself: the quantum Lefschetz formula~\eqref{eq:GKM-quantum-lefschetz} used for complete intersections is a genus-zero statement (convexity fails in positive genus), so it does not by itself compute higher-genus invariants of complete intersections. When comparing $G/P$ inputs across the two packages, \texttt{GKMtools.jl} specifies the parabolic $P$ by its Levi simple roots $\Pi_P\subset\Pi$, whereas \texttt{gwflags} specifies the kept roots $\Pi\setminus\Pi_P$.
\end{itemize}

\section{Worked examples}
\label{sec:prac-walkthroughs}

We illustrate Steps~1--5 on two detailed examples, followed by three refinements; together they represent the main cases treated in later chapters.

\begin{example}[Smooth cubic fourfolds]
\label{ex:prac-cubic-fourfold}
Let $X\subset\mathbb P^5$ be a smooth cubic fourfold ($d=4$, Fano index $r_X=3$, $c_1(T_X)=3h$).
\begin{enumerate}[label=\textbf{Step~\arabic*.}, wide, labelindent=0pt]
  \item  $H^*_{\mathrm{amb}}(X,\mathbb Q)=\langle \mathbf 1,h,h^2,h^3,h^4\rangle$ has dimension $5$ ($\eta(h^a,h^b)=3\,\delta_{a+b,4}$ for $0\le a,b\le 4$), while $W = H^4_{\mathrm{prim}}(X,\mathbb Q)$ has dimension $22$ with $(h^{3,1},h^{2,2}_{\mathrm{prim}},h^{1,3})=(1,20,1)$, so $P_X(t)=t^2+25+t^{-2}$ and $\nu_2(X)=1$. (Inequality~\eqref{eq:flag-numerical-criterion} already gives $b_4(\mathbb P^5)=1 = 21-20$, where $X$ is viewed as a hyperplane section of $Y=\mathbb P^5$ in its cubic Veronese embedding (Example~\ref{ex:atomic-three-comparisons}), implying that a Hodge-general smooth cubic fourfold is irrational; continuing yields the chemical formula and Gu\'er\'e's K3 condition for arbitrary smooth cubics.)
  \item {\emergencystretch=3em Calling \path{FlagVariety("A5",[1]).small_quantum_multiplication(K=[[3]])} in GEOATOMS
 (or, since $A=\eta^{-1}C$ with $\eta^{-1}=\tfrac13\,(\delta_{a+b,4})_{0\le a,b\le 4}$, dividing the line-class invariants $\langle c_1(T_X),h^2,h^4\rangle_{3,1}=54$ and $\langle c_1(T_X),h^3,h^3\rangle_{3,1}=135$ by $\int_X h^4=3$) gives at $q=1$ the $5\times 5$ matrix of Example~\ref{ex:cubic-fourfold}:\par}
  \[
    A^{\mathrm{alg}}(1) = \begin{pmatrix}
      0 & 0 & 18 & 0 & 0 \\
      3 & 0 & 0 & 45 & 0 \\
      0 & 3 & 0 & 0 & 18 \\
      0 & 0 & 3 & 0 & 0 \\
      0 & 0 & 0 & 3 & 0
    \end{pmatrix}, \qquad \det\bigl(\lambda I - A^{\mathrm{alg}}(1)\bigr) = \lambda^2(\lambda^3 - 729).
  \]
  \item Since $r_X=3\ge 2$, Rule~(a) of Step~3 gives $\boldsymbol\kappa_{\mathrm{small}}|_W = 0$. On $H^*_{\mathrm{amb}}(X)$, the kernel of $A^{\mathrm{alg}}(1)$ is $1$-dimensional, spanned by $w_4 = h^4-6h$, while $\ker(A^{\mathrm{alg}}(1)^2) = \langle w_3,w_4\rangle$ ($w_3=h^3-21\mathbf 1$) is a single $2\times 2$ Jordan block. Thus the $24$-dimensional zero cluster $E_0 = \langle w_3,w_4\rangle\oplus W$ has $P_{E_0}(t) = t^2 + 22 + t^{-2}$, $\nu_2(E_0)=1$, and Jordan defect $\gamma_0 = 24 - 23 = 1$, while the three cube roots of $729$ ($9, 9\zeta_3, 9\zeta_3^2$) are simple ambient point clusters.
  \item For $X$ Noether--Lefschetz general ($W^{\mathsf{Hod}}=0$, $N=5$), the Krylov matrix of $K^- = -A^{\mathrm{alg}}(1)$ is upper triangular with diagonal $(1,-3,9,-27,81)$, so $\Delta_{\mathrm{cyc}}^{\mathrm{alg}}(1) = 3^{10} = 59049 \neq 0$. Hence small-quantum points already lie in $\mathcal U_X$, and $\mathsf{CF}_{\mathrm{coarse}}(X) = \alpha_0 + 3[\mathrm{pt}]$ with $\rho_{\alpha_0}=2$.
  \item For Hodge-general $X$, $\nu_2(\alpha_0)=1>0$ and $\rho_{\alpha_0}=2<3$ violate the surface bound $\rho\ge 3$, proving $X$ is irrational (Theorem~\ref{thm:cubic4-irrational}). For \emph{arbitrary} smooth $X$ (where extra algebraic cycles in $W$ can raise $\rho_{\alpha_0}$), the defect $\gamma_0 = 1 \le 1$ is independent of Noether--Lefschetz generality and forces any rational cubic fourfold to satisfy $H^4_{\mathrm{prim}}(X,\mathbb Q)\cong H^2(S,\mathbb Q)(-1)$ for a projective K3 surface $S$ (Theorem~\ref{thm:guere-rational-cubic-k3}, Section~\ref{subsec:guere-cubic}; see Section~\ref{sec:sod-kuznetsov-2026} for the integral refinement on Hassett divisors $\mathcal C_d$).
\end{enumerate}
\end{example}

\begin{example}[Smooth quartic fivefolds in $\mathbb P^6$]
\label{ex:prac-quartic-fivefold}
Let $X = X_4\subset\mathbb P^6$ be a smooth quartic fivefold ($d=5$, $c_1(T_X)=3h$, Fano index $r_X=3$, record \texttt{PCI5-4} in GEOATOMS; see \cite[Theorem~5.8]{BrockhofGalindoKatzarkovMartins2026} and compare Section~\ref{sec:af5-quadric-cubic} for the $(2,3)$ fivefold in $\mathbb P^7$). Because $d=5$ is odd, every smooth member satisfies $H^{\mathrm{even}}(X,\mathbb Q) = \langle \mathbf 1,h,h^{\cup 2},h^{\cup 3},h^{\cup 4},h^{\cup 5}\rangle$ ($N=6$), without any Noether--Lefschetz generality hypothesis.
\begin{enumerate}[label=\textbf{Step~\arabic*.}, wide, labelindent=0pt]
  \item  From $c(T_X) = (1+h)^7/(1+4h)$ and $\int_X h^{\cup 5}=4$, one computes $\chi_{\mathrm{top}}(X) = -540$, so $b_5(X) = 6 - (-540) = 546$, with middle Hodge numbers $(h^{5,0},h^{4,1},h^{3,2})=(0,7,266)$ and $\nu_3(X) = h^{4,1}(X) = 7 > 0$.
  \item Running \texttt{python3 -m gwflags.cli A6 -{}-keep 1 -K 4 sqm} (or \texttt{gwtoric}) returns in the cup-power basis $(\mathbf 1,h,h^{\cup 2},h^{\cup 3},h^{\cup 4},h^{\cup 5})$ the $6\times 6$ matrix
  \[
    A(q) = \begin{pmatrix}
      0 & 0 & 72q & 0 & 0 & 1728q^2 \\
      3 & 0 & 0 & 312q & 0 & 0 \\
      0 & 3 & 0 & 0 & 312q & 0 \\
      0 & 0 & 3 & 0 & 0 & 72q \\
      0 & 0 & 0 & 3 & 0 & 0 \\
      0 & 0 & 0 & 0 & 3 & 0
    \end{pmatrix}, \qquad \det\bigl(\lambda I - A(q)\bigr) = \lambda^3(\lambda^3 - 6912q).
  \]
  (Here $6912 = 3^3\cdot 4^4$ corresponds to Beauville's relation $x^6 = 256q\,x^3$ in the quantum-power basis, while the cup-basis entries $72q, 312q, 1728q^2$ preserve the grading $\mathsf{Gr}=\tfrac12\operatorname{diag}(-5,-3,-1,1,3,5)$ and determine the growth orders $\{-\tfrac74,-1,-\tfrac14\}$ at $\lambda=0$ (Definition~\ref{def:dimension}), whose classes modulo $\mathbb Z$ are $\{\!\{\overline 0,\overline{1/4},\overline{3/4}\}\!\}$.)
  \item Since $r_X=3\ge 2$, Rule~(a) of Step~3 shows that $\boldsymbol\kappa_{\mathrm{small}}$ annihilates $H^5(X)$.
  \item At $q=1$, the Krylov determinant $\Delta_{\mathrm{cyc}}^{\mathrm{alg}}(1)$ of $K^- = -A(1)$ equals $-3^{15} \neq 0$, since $\det(\mathbf 1,A\mathbf 1,\ldots,A^5\mathbf 1)=3^{15}=14348907$ (the sign is $(-1)^{0+1+\cdots+5}=-1$); hence small-quantum points lie in $\mathcal U_X$.
  \item The coarse atom $\alpha_0$ at $\lambda=0$ has rank $3 + 546 = 549$, Hodge polynomial $P_{\alpha_0}(t) = 7t^3 + 266t + 3 + 266t^{-1} + 7t^{-3}$, $\nu_3(\alpha_0) = 7 > 0$, and $\rho_{\alpha_0} = 3$. Since every threefold center atom with $\nu_3>0$ satisfies $\rho \ge 4$ (Theorem~\ref{thm:af5-threefold-bound}), Theorem~\ref{thm:af5-general-obstruction} implies that \emph{every smooth quartic fivefold in $\mathbb P^6$ is irrational} \cite[Theorem~5.8]{BrockhofGalindoKatzarkovMartins2026} (compare \cite{PavicSchreieder2023} for stable irrationality of very general members).
\end{enumerate}
\end{example}

\begin{example}[Refinements]
\label{ex:prac-upgrades}
When the small-quantum computation and the resulting Hodge ranks are inconclusive, one can rely on three refinements:
\begin{enumerate}
  \item \emph{Vanishing Krylov determinant ($\Delta_{\mathrm{cyc}}=0$).} On a smooth ordinary Gushel--Mukai fourfold $X\subset\mathrm{Gr}(2,5)$ (\texttt{A4 -{}-keep 2 -K "1;2"}), $A^{\mathrm{alg}}(1)$ is $6\times 6$ with $\chi_A(\lambda)=\lambda^2(\lambda^4-176\lambda^2-256)$, whose $2$-dimensional ambient $0$-eigenspace is semisimple ($\gamma_0=0$), so $\Delta_{\mathrm{cyc}}^{\mathrm{alg}}(1)=0$. By Step~4(iii), Hodge-general irrationality still follows from $\rho\le 2 < 3$ (Theorem~\ref{thm:gm4-irrational}), whereas turning on the big-quantum parameter $t\sigma_2$ produces a $2\times 2$ Jordan block ($\gamma=1$) and yields the K3-center condition (Theorem~\ref{thm:gm-rational-k3}, Section~\ref{subsec:benedetti-deformation}).
  \item \emph{Threefolds and exponent classes.} On a smooth cubic threefold $X\subset\mathbb P^4$ (\texttt{A4 -{}-keep 1 -K 3}), the zero atom has $\rho=2$ and $P_{\alpha_0}(t)=5t+2+5t^{-1}$, matching the coarse invariants of a genus-$5$ curve. Passing to the quantum differential equation $(u^2\partial_u + \boldsymbol\kappa_b + u\mathsf{Gr})\psi = 0$ on the $2\times 2$ even zero block (Example~\ref{ex:cubic-spectral-dimension} in Chapter~\ref{chap:spectra}) yields the indicial polynomial $(6s+1)(6s+5)=0$ in the exponent $s$ of $u^{s}$, with growth orders $\{-\tfrac16,-\tfrac56\}$ and spectral dimension $\dim_{\mathrm{spec}}(0)=\tfrac53 > 1$. Their classes modulo $\mathbb Z$ (Definition~\ref{def:exponent-classes}) are $\{\!\{\overline{5/6},\overline{1/6}\}\!\}$, which differs from the curve-center multiset $\{\!\{\overline{1/2},\overline{1/2}\}\!\}$ and proves irrationality of both $X$ and $X\times\mathbb P^1$ \cite{carazolli2026quantumconnectionapproachrationality} (Section~\ref{sec:recent-spectral-results}; see also \cite{Cai2026CubicSymplectic}).
  \item \emph{Equivariant actions on rational varieties.} On a smooth $(1,1,1,1)$-hypersurface $X\subset(\mathbb P^1)^4$ (\texttt{A1xA1xA1xA1 -{}-keep 1,2,3,4 -K "1,1,1,1"}) with $\sigma=(12)(34)$, the variety $X$ is rational, but restricting to the diagonal $q_1=q_2=q_3=q_4=q$ inside the $\mathbb Z/2$-invariant small-quantum locus $\{q_1=q_2,\ q_3=q_4\}$ gives zero-cluster invariants $(\rho_0,\rho_0^G,P_0(t))=(5,3,t^{-1}+5+t)$. Since $a(1,1)+b(2,1)=(3,1)$ has no solution in $\mathbb Z_{\ge 0}^2$, $\sigma$ is non-linearizable (Theorem~\ref{thm:x1111}).
\end{enumerate}
\end{example}

\section{Summary of invariants and chapter references}
\label{sec:prac-roadmap}

Table~\ref{tab:prac-roadmap} indexes the invariants, computational methods, and sections of Lectures~2--\ref{chap:spectra} corresponding to each problem class.

\begin{table}[htbp]
\centering
\footnotesize
\renewcommand{\arraystretch}{1.28}
\begin{tabularx}{\textwidth}{@{}>{\raggedright\arraybackslash}p{3.1cm}>{\raggedright\arraybackslash}p{3.6cm}>{\raggedright\arraybackslash}p{3.6cm}>{\raggedright\arraybackslash}X@{}}
\toprule
\textbf{Problem Class} & \textbf{Invariant} & \textbf{Computation} & \textbf{Reference} \\
\midrule
Enumerative GW counts & $\langle\gamma_1,\ldots,\gamma_n\rangle_{n,\beta}$ on $G/P$, $X_\Sigma$, or GKM $X$ & GEOATOMS (\texttt{gw}), \texttt{GKMtools.jl} & Ch.~\ref{chap:gw}, \S\S\ref{sec:axiomatics}, \ref{sec:GKM-localization} \\
Hodge-general Fano 4-fold $X=Y\cap H$ & $b_4(Y)\le h^{2,2}(X)-20$; else $m_a\le 2$ in $A^{\mathrm{alg}}(1)$ & Hodge numbers; GEOATOMS (\texttt{gwflags}/\texttt{gwtoric}) & Ch.~\ref{chap:atoms} (\S\ref{sec:first-applications}); Ch.~\ref{chap:f-bundles} (\S\ref{subsec:flag-atomic-algorithm}) \\
Arbitrary smooth K3-type 4-fold & Jordan defect $\gamma = m_a - m_g \le 1$ (small or 1st-order big $\boldsymbol\kappa_t$); $T_X$ disc. & GEOATOMS; \texttt{GKMtools.jl} (big correlators) & Ch.~\ref{chap:f-bundles} (\S\S\ref{subsec:evaluation-dictionary}--\ref{subsec:guere-cubic}); Ch.~\ref{chap:sod} (\S\ref{sec:sod-kuznetsov-2026}) \\
Smooth Fano 5-folds ($h^{4,1}>0$) & Coarse atom/cluster with $\nu_3>0$ and $\rho\le 3$; $\Delta_{\mathrm{cyc}}^{\mathrm{alg}}(1)\neq 0$ & GEOATOMS (\texttt{gwflags}, \texttt{gwtoric}) & Ch.~\ref{chap:af5} (\S\S\ref{sec:af5-centers}--\ref{sec:af5-quadric-cubic}) \\
Fano 3-folds, conic bundles & Exponent classes mod $\mathbb Z$ of a cyclic factor; growth orders and $\dim_{\mathrm{spec}}(\lambda)$ & GEOATOMS exponent module; Frobenius recursion & Ch.~\ref{chap:spectra} (\S\S\ref{sec:recent-spectral-results}, \ref{sec:spectral-dimension}) \\
$G$-actions & $(\rho_\alpha,\rho_\alpha^G,P_\alpha(t))$ on $B_X^{G\times\mathsf{Hod}}$; sector matrix $\mathcal M_{\alpha,[g]}$ & GEOATOMS / \texttt{GKMtools.jl} on $H^*(X)^{\pm}$ & Ch.~\ref{chap:cr-atoms} (\S\S\ref{sec:g-hodge-atoms}--\ref{sec:invariants}) \\
Derived categories & $\operatorname{Ku}(X)$, Mukai / $K^{\mathrm{top}}$ lattice $\Lambda_{\bar i}$, LG B-model $F$-bundle, Serre dimension $\overline{\mathrm{Sdim}}$ & HKR / Serre periodicity / twisted de Rham & Ch.~\ref{chap:sod}; Ch.~\ref{chap:lg-bmodel}; Ch.~\ref{chap:spectra} (\S\ref{sec:categorical-dimension}) \\
\bottomrule
\end{tabularx}
\caption{Summary of invariants, computational tools, and chapter references.}
\label{tab:prac-roadmap}
\end{table}

\let\thechapter\origthechapter
\let\theHchapter\origtheHchapter
\setcounter{chapter}{1}

\chapter[Gromov--Witten invariants and quantum cohomology]{Foundations of Gromov--Witten theory and quantum cohomology}
\label{chap:gw}

Quantum cohomology originated in Witten's two-dimensional topological sigma model \cite{Witten1988Sigma, Witten:1991}, Gromov's theory of pseudoholomorphic curves \cite{Gromov1985}, and classical enumerative geometry \cite{fulton1997notesstablemapsquantum}. From the symplectic point of view, quantum cohomology was constructed by Ruan and Tian \cite{Ruan1995, Ruan1996} for semipositive targets and, more generally, for general symplectic manifolds via virtual cycles (see, e.g., Siebert \cite{AF5Siebert1998}); more recently, this was simplified by Pardon~\cite{Pardon2016}. From the algebro-geometric viewpoint, it rests on Kontsevich's moduli stacks of stable maps and on the virtual fundamental classes of Li--Tian and of Behrend--Fantechi \cite{Kontsevich1994, li-tian1998, behrend-fantechi1997, Manin:Frobenius:1999}; recently a new treatment was proposed by Khan~\cite{khan2026intersectiontheoryderivedstacks}. In these lectures, we only use \emph{genus-zero Gromov--Witten invariants}. Specifically, we are interested in how they deform the classical intersection ring $H^*(X,\mathbb Q)$ using incidence conditions along rational curves, yielding what is known as quantum cohomology. We will follow the axtiomatic treatment proposed by Kontsevich and Manin~\cite{Kontsevich1994}.

We do not aim to produce a complete picture; instead, we offer the minimum necessary for the unfamiliar reader to start working with this machinery and to fix the notation and terminology throughout.

\ 

Unless explicitly stated otherwise, all varieties are connected, smooth, and projective over $\mathbb C$, and cohomology denotes rational Betti cohomology. 

\ 

\subsection*{Organization of the chapter}
\begin{itemize}
  \item \textbf{Section~\ref{sec:axiomatics}} introduces genus-zero Gromov--Witten classes and the axioms governing their numerical invariants. It then recalls moduli stacks of stable maps and virtual fundamental classes, and summarizes the algebraic, deformation-invariant, and equivariant properties of Gromov--Witten invariants used throughout these lectures.

  \item \textbf{Section~\ref{sec:quantum-multiplication}} constructs the genus-zero Gromov--Witten potential and the associated quantum product. This is done first formally over the Novikov ring and then analytically over the Berkovich A-model base. We introduce the Euler vector field and explain how quantum multiplication behaves under disjoint unions and products. We then state the quantum Leray--Hirsch theorem and the blowup decomposition of quantum cohomology in the language of A-model manifolds. 

  \item \textbf{Section~\ref{sec:GKM-localization}} introduces GKM varieties and explains how to use decorated-tree localization and the fixed-point formula to compute genus-zero Gromov--Witten invariants and hence, a posteriori, quantum multiplication.
\end{itemize}

\section{Systems of Gromov--Witten classes}
\label{sec:axiomatics}

From the standpoint of enumerative geometry, Gromov--Witten theory provides invariants that virtually count stable maps to a smooth projective variety subject to incidence conditions. As a motivating example, consider the enumerative problem of determining the number $N_d$ of rational plane curves of degree $d$ passing through $3d-1$ points in general position in $\mathbb{P}^2$.\footnote{The space of plane rational curves of degree $d$ has expected dimension $3d-1$.} For $d=1$ (lines) and $d=2$ (conics), elementary geometry gives $N_1=N_2=1$. In Gromov--Witten theory, $N_d$ is expressed for every $d\ge 1$ as the correlator
\[
  N_d
  =
  \bigl\langle\underbrace{P,\ldots,P}_{3d-1}\bigr\rangle_{d},
\]
where $P\in H^4(\mathbb{P}^2,\mathbb{Z})$ is the cohomology class Poincaré dual to a point, and the subscript $d$ records the curve class $\beta=d[\ell]\in H_2(\mathbb{P}^2,\mathbb{Z})\cong\mathbb{Z}$ of a degree-$d$ plane curve (with $[\ell]$ the class of a line). Geometrically, this bracket is defined by integration over the moduli space of genus-zero stable maps, as we explain in Section~\ref{sec:origins}. In essence, it counts genus-zero stable maps of degree $d$ to $\mathbb{P}^2$ whose images pass through $3d-1$ general points. We begin by formulating the axiomatic properties of such invariants for an arbitrary smooth complex projective variety $X$.

\ 

Let $N_1(X, \mathbb{Z})$ denote the lattice of algebraic $1$-cycles on $X$ modulo numerical equivalence. A class $\beta \in N_1(X, \mathbb{Z})$ is \emph{effective} if it can be represented by an algebraic $1$-cycle with non-negative integer coefficients.\footnote{For algebraic curve classes on a smooth complex projective variety, numerical equivalence agrees with homological equivalence modulo torsion.} The effective classes form a commutative submonoid
\[
  \mathsf{NE}(X,\mathbb Z) \subset N_1(X,\mathbb Z).
\]
We index Gromov--Witten classes by the set of \emph{admissible pairs}
\[
  \mathsf{Adm}(X)
  :=
  \bigl\{\, (n,\beta)\in\mathbb{Z}_{\geq 0}\times N_1(X,\mathbb Z)
  \;\big|\;
  \beta\neq 0 \text{ or } n\geq 3
  \,\bigr\},
\]
where $n$ is called the \emph{number of markings}. For each $(n,\beta)\in\mathsf{Adm}(X)$, we consider a \emph{genus-zero Gromov--Witten class}
\[
  GW_{n,\beta}(X)\in H_{2\boldsymbol{\delta}(n,\beta)}(X^{\times n},\mathbb{Q})
\]
of real degree $2\boldsymbol{\delta}(n,\beta)$, where
\begin{equation}\label{eq:vdim}
  \boldsymbol{\delta}(n,\beta)
  :=
  n + \dim_{\mathbb{C}}X - 3 + \int_\beta c_1(T_X)
\end{equation}
is the \emph{expected complex dimension} of the moduli space of $n$-pointed genus-zero stable maps of class $\beta$ to $X$. We also write $\langle \beta, c_1(T_X)\rangle$ for $\int_\beta c_1(T_X)$.

Pairing $GW_{n,\beta}(X)$ with cohomology classes $\gamma_1,\ldots,\gamma_n\in H^{\ast}(X,\mathbb{Q})$ defines the \emph{genus-zero Gromov--Witten invariant} (or \emph{correlator})
\begin{equation}\label{eq:invariant}
  \langle\gamma_1,\ldots,\gamma_n\rangle_{n,\beta}
  :=
  \int_{GW_{n,\beta}(X)}\gamma_1\boxtimes\cdots\boxtimes\gamma_n,
\end{equation}
where $\gamma_1\boxtimes\cdots\boxtimes\gamma_n:=\pi_1^{\ast}\gamma_1\cup\cdots\cup\pi_n^{\ast}\gamma_n\in H^{\ast}(X^{\times n},\mathbb{Q})$ and $\pi_i\colon X^{\times n}\to X$ denotes the $i$-th projection.\footnote{In the literature, genus-zero correlators are often written $\langle\gamma_1,\ldots,\gamma_n\rangle_{0,n,\beta}$; we omit the genus subscript $0$ because these are the only invariants used in these lectures, and suppress $n$ when the number of insertions is unambiguous.} By multilinearity, these correlators are determined by their values on homogeneous classes $\gamma_1,\dots,\gamma_n$, for which $\langle\gamma_1,\ldots,\gamma_n\rangle_{n,\beta}$ can be nonzero only if the \emph{dimensional constraint}
\begin{equation}\label{eq:dimensional-constraint}
  \sum_{i=1}^n \deg(\gamma_i) = 2\boldsymbol{\delta}(n,\beta)
\end{equation}
holds (where a class of complex codimension $k$ has cohomological degree $2k$). Next, we specify required properties of Gromov--Witten cycle classes and correlators.

\begin{definition}
\label{def:GW-axioms}
Let $X$ be a smooth complex projective variety. A \emph{system of genus-zero Gromov--Witten classes} on $X$ is a collection of homology classes
\[
  GW_{n,\beta}(X)\in H_{2\boldsymbol{\delta}(n,\beta)}(X^{\times n},\mathbb{Q}),
  \qquad (n,\beta)\in\mathsf{Adm}(X),
\]
satisfying the following axioms:
\begin{itemize}
  \item[(A1)] \emph{Effectiveness.}
    $GW_{n,\beta}(X)=0$ whenever $\beta\notin\mathsf{NE}(X,\mathbb Z)$.

  \item[(A2)] \emph{$\mathcal{S}_n$-Equivariance.}
    For every permutation $\sigma\in\mathcal S_n$, the class $GW_{n,\beta}(X)$ is invariant under the induced permutation of the factors of $X^{\times n}$. Consequently, the correlator $\langle\gamma_1,\ldots,\gamma_n\rangle_{n,\beta}$ is graded-symmetric in its arguments with respect to the Koszul sign rule. Moreover, for any finite marking set $S$ with $(|S|,\beta)\in\mathsf{Adm}(X)$, choosing a bijection $\{1,\dots,|S|\}\xrightarrow{\sim} S$ defines a class $GW_{S,\beta}(X)\in H_{2\boldsymbol{\delta}(|S|,\beta)}(X^S,\mathbb Q)$ independently of the chosen bijection.

  \item[(A3)] \emph{Mapping to a Point (Degree Zero).}
    For $\beta=0$, one has $GW_{n,0}(X)=0$ for all $n\geq 4$, and
    \[
      GW_{3,0}(X) = \Delta_*[X]\in H_{2\dim_{\mathbb{C}}X}(X^{\times 3},\mathbb{Q}),
    \]
    where $\Delta\colon X\hookrightarrow X^{\times 3}$ is the small diagonal. Equivalently, the three-point degree-zero correlator is the classical triple intersection:
    \[
      \langle\gamma_1,\gamma_2,\gamma_3\rangle_{3,0} = \int_X\gamma_1\cup\gamma_2\cup\gamma_3.
    \]

  \item[(A4)] \emph{Fundamental Class Axiom.}
    Let $\mathbf{1}\in H^0(X,\mathbb{Q})$ denote the unit class, Poincaré dual to the fundamental class $[X]$. For every $(n,\beta)\in\mathsf{Adm}(X)$ with $n\geq 1$,
    \[
      \langle\gamma_1,\ldots,\gamma_{n-1},\mathbf{1}\rangle_{n,\beta}
      =
      \begin{cases}
        \displaystyle\int_X\gamma_1\cup\gamma_2
          & \text{if }(n,\beta)=(3,0),\\[6pt]
        0 & \text{if }(n,\beta)\neq(3,0).
      \end{cases}
    \]

  \item[(A5)] \emph{Divisor Axiom.}
    For every $(n,\beta)\in\mathsf{Adm}(X)$ with $\beta\neq 0$ and $n\geq 1$, and any divisor class $D\in H^2(X,\mathbb{Q})$,
    \begin{equation}\label{eq:divisor-axiom}
      \langle\gamma_1,\ldots,\gamma_{n-1},D\rangle_{n,\beta}
      =
      \Bigl(\int_\beta D\Bigr)
      \langle\gamma_1,\ldots,\gamma_{n-1}\rangle_{n-1,\beta}.
    \end{equation}

  \item[(A6)] \emph{Splitting Axiom (WDVV\footnote{Witten--Dijkgraaf--Verlinde--Verlinde.} Equation).}
    Fix $(n,\beta)\in\mathsf{Adm}(X)$ with $n\geq 4$. For any partition $S_1\sqcup S_2=\{1,\ldots,n\}$ with $|S_1|,|S_2|\ge 2$ and any decomposition $\beta=\beta_1+\beta_2$ with $\beta_1,\beta_2\in \mathsf{NE}(X, \mathbb{Z})$, introduce two auxiliary markings $\ast_1,\ast_2$. Since $|S_i\cup\{\ast_i\}|=|S_i|+1\ge 3$, the pairs $(|S_i|+1,\beta_i)$ belong to $\mathsf{Adm}(X)$, and Axiom~(A2) gives well-defined classes $GW_{S_i\cup\{\ast_i\},\beta_i}(X)$ with Künneth external product
    \[
      GW_{S_1\cup\{\ast_1\},\beta_1}(X)
      \boxtimes
      GW_{S_2\cup\{\ast_2\},\beta_2}(X)
      \in
      H_*\!\bigl(X^{S_1\cup\{\ast_1\}}\times X^{S_2\cup\{\ast_2\}},\mathbb{Q}\bigr).
    \]
    Let $\iota\colon X^{S_1\cup\{\ast_1\}}\times X^{S_2\cup\{\ast_2\}}\xrightarrow{\sim} X^{\times n}\times X^{\times 2}$ be the canonical isomorphism reordering the factors so that $S_1\sqcup S_2=\{1,\dots,n\}$ maps to $X^{\times n}$ in standard order and $(\ast_1,\ast_2)$ maps to $X^{\times 2}$, and let $p\colon X^{\times n}\times X^{\times 2}\to X^{\times n}$ and $\mathrm{pr}_{X^{\times 2}}\colon X^{\times n}\times X^{\times 2}\to X^{\times 2}$ be the projections. Denoting by $[\Delta_X] \in H^{2\dim_{\mathbb{C}}X}(X^{\times 2}, \mathbb{Q})$ the Poincaré dual of the diagonal, define the \emph{glued class} in $H_{2\boldsymbol{\delta}(n,\beta)-2} (X^{\times n},\mathbb{Q})$ by
    \[
      \operatorname{Glue}_{S_1,S_2}(\beta_1,\beta_2)
      :=
      p_*\!\left(
        \iota_*\bigl(
          GW_{S_1\cup\{\ast_1\},\beta_1}(X)
          \boxtimes
          GW_{S_2\cup\{\ast_2\},\beta_2}(X)
        \bigr)
        \cap
        \mathrm{pr}_{X^{\times 2}}^{\ast}\,[\Delta_X]
      \right).
    \]
    The \emph{WDVV equation} is the homological identity in $H_*(X^{\times n},\mathbb{Q})$:
    \begin{equation}\label{eq:WDVV-classes}
      \sum_{\substack{S_1\sqcup S_2=\{1,\ldots,n\}\\
          \{1,2\}\subset S_1,\;\{3,4\}\subset S_2}}
      \;\sum_{\beta_1+\beta_2=\beta}
      \operatorname{Glue}_{S_1,S_2}(\beta_1,\beta_2)
      \;=\;
      \sum_{\substack{S_1\sqcup S_2=\{1,\ldots,n\}\\
          \{1,3\}\subset S_1,\;\{2,4\}\subset S_2}}
      \;\sum_{\beta_1+\beta_2=\beta}
      \operatorname{Glue}_{S_1,S_2}(\beta_1,\beta_2).
    \end{equation}
\end{itemize}
\end{definition}

To express the Splitting Axiom~(A6) in numerical form, fix a homogeneous basis $\{\Delta_a\}$ of $H^{\ast}(X,\mathbb{Q})$ and let $\eta_{ab} := \int_X\Delta_a\cup\Delta_b$ be the Poincaré pairing, with inverse matrix $(\eta^{ab})$ satisfying $\sum_b\eta^{ab}\eta_{bc}=\delta^a_c$. When $H^{\mathrm{odd}}(X,\mathbb Q)=0$, the diagonal class admits the Künneth decomposition
\[
  [\Delta_X]=\sum_{a,b}\eta^{ab}\,\Delta_a\boxtimes\Delta_b,
\]
and pairing~\eqref{eq:WDVV-classes} with homogeneous insertions $\gamma_1,\ldots,\gamma_n\in H^{\mathrm{even}}(X,\mathbb Q)$ yields the numerical WDVV equation
\begin{align}
  &\sum_{\substack{S_1\sqcup S_2=\{1,\ldots,n\}\\
      \{1,2\}\subset S_1,\;\{3,4\}\subset S_2}}
  \;\sum_{\beta_1+\beta_2=\beta}
  \;\sum_{a,b}
  \langle\gamma_{S_1},\Delta_a\rangle_{|S_1|+1,\beta_1}
  \,\eta^{ab}\,
  \langle\Delta_b,\gamma_{S_2}\rangle_{|S_2|+1,\beta_2}
  \nonumber\\
  &\quad=
  \sum_{\substack{S_1\sqcup S_2=\{1,\ldots,n\}\\
      \{1,3\}\subset S_1,\;\{2,4\}\subset S_2}}
  \;\sum_{\beta_1+\beta_2=\beta}
  \;\sum_{a,b}
  \langle\gamma_{S_1},\Delta_a\rangle_{|S_1|+1,\beta_1}
  \,\eta^{ab}\,
  \langle\Delta_b,\gamma_{S_2}\rangle_{|S_2|+1,\beta_2},
  \label{eq:WDVV-numerical}
\end{align}
where $\gamma_{S_i}$ denotes the tuple of insertions indexed by $S_i$.\footnote{When $H^{\mathrm{odd}}(X,\mathbb Q)\neq 0$, the Künneth decomposition of $[\Delta_X]$ includes the odd basis elements, and permuting odd insertions introduces Koszul signs. In this case, the homological identity~\eqref{eq:WDVV-classes} should be understood as being evaluated in the symmetric monoidal category of super vector spaces.}

\ 

In Section~\ref{sec:origins}, we construct the cycle-classes $GW_{n,\beta}(X)$ geometrically from moduli spaces of stable maps. We finish this section with Example~\ref{ex:kontsevich-proof} which illustrates how Axioms~(A1)--(A6) yield a recursion for the numbers $N_d$ with which we motivated this chapter.

\begin{example}[{\cite{Kontsevich1994}}]
\label{ex:kontsevich-proof}
Let $X=\mathbb{P}^2$, with the homogeneous basis $\{\Delta_0=\mathbf{1}, \Delta_1=H, \Delta_2=P\}$ of $H^{\ast}(\mathbb{P}^2,\mathbb{Q})$, where $H\in H^2(\mathbb P^2,\mathbb Z)$ is the hyperplane class and $P\in H^4(\mathbb P^2,\mathbb Z)$ is the point class. Since $\int_{\mathbb{P}^2}H\cup H=1$ and $\int_{\mathbb{P}^2}\mathbf{1}\cup P=1$, the nonzero entries of the inverse Poincaré pairing are $\eta^{11}=1$ and $\eta^{02}=\eta^{20}=1$. Identifying $N_1(\mathbb{P}^2, \mathbb{Z}) \cong \mathbb{Z}$ via $\beta = d[\ell]$, we have $\int_{d[\ell]} c_1(T_{\mathbb{P}^2})=3d$ and $\boldsymbol{\delta}(n,d) = n-1+3d$.

We determine the invariants
\[
  N_d := \bigl\langle\underbrace{P,\ldots,P}_{3d-1}\bigr\rangle_d \qquad (d\ge 1)
\]
recursively from $N_1=1$ (a unique line passes through two distinct points). For any $d\ge 2$, apply the numerical WDVV equation~\eqref{eq:WDVV-numerical} with $\beta=d[\ell]$ and $n=3d\ge 6$ insertions consisting of four distinguished classes
\[
  \gamma_1 = H,\qquad \gamma_2 = H,\qquad \gamma_3 = P,\qquad \gamma_4 = P,
\]
together with a set $S=\{5,\dots,3d\}$ of $|S|=3d-4$ additional insertions equal to $P$. Writing $S_1=\{1,2\}\sqcup A$ and $S_2=\{3,4\}\sqcup B$ on the left-hand side (and $S_1=\{1,3\}\sqcup A$, $S_2=\{2,4\}\sqcup B$ on the right-hand side), Equation~\eqref{eq:WDVV-numerical} becomes
\begin{align}
  &\sum_{d_1+d_2=d}
  \sum_{A\sqcup B=S}
  \sum_{a,b}
  \langle H,H,\underbrace{P,\dots,P}_{|A|},\Delta_a\rangle_{d_1}
  \,\eta^{ab}\,
  \langle\Delta_b,\underbrace{P,\dots,P}_{|B|},P,P\rangle_{d_2}
  \label{eq:WDVV-K}\\
  &\quad=
  \sum_{d_1+d_2=d}
  \sum_{A\sqcup B=S}
  \sum_{a,b}
  \langle H,P,\underbrace{P,\dots,P}_{|A|},\Delta_a\rangle_{d_1}
  \,\eta^{ab}\,
  \langle\Delta_b,\underbrace{P,\dots,P}_{|B|},H,P\rangle_{d_2}.
  \nonumber
\end{align}

Consider first the boundary terms in~\eqref{eq:WDVV-K} where $d_1=0$ or $d_2=0$. By Axiom~(A3), every degree-zero correlator with four or more insertions vanishes, and the three-point correlator is the classical triple intersection on $\mathbb P^2$. Because $P\cup P = 0$ and $H\cup P = 0$ in $H^*(\mathbb P^2,\mathbb Q)$ for dimension reasons, the three-point correlators $\langle\Delta_b,P,P\rangle_0$ (for $d_2=0, |B|=0$ on the left-hand side) and $\langle H,P,\Delta_a\rangle_0$, $\langle\Delta_b,H,P\rangle_0$ (for $d_1=0, |A|=0$ or $d_2=0, |B|=0$ on the right-hand side) all vanish. The only nonzero degree-zero factor occurs on the left-hand side when $d_1=0$, $A=\varnothing$, and $\Delta_a=\Delta_0=\mathbf{1}$, where $\langle H, H,\mathbf{1}\rangle_0 = \int_{\mathbb P^2} H\cup H = 1$. Since $\eta^{02}=1$ forces $\Delta_b=\Delta_2=P$, this single boundary term contributes
\[
  \langle H,H,\mathbf 1\rangle_{0}\, \eta^{02}\, \langle P,\underbrace{P,\dots,P}_{3d-4},P,P\rangle_{d} = N_d
\]
to the left-hand side of~\eqref{eq:WDVV-K}.

For the remaining terms with $d_1,d_2\geq 1$, neither factor has $(n_i,d_i)=(3,0)$, so any term with $\Delta_a=\mathbf{1}$ or $\Delta_b=\mathbf{1}$ vanishes by the Fundamental Class Axiom~(A4). Since $\eta^{02}=\eta^{20}=1$ pairs $\mathbf{1}$ with $P$, only the diagonal term $a=b=1$ ($\Delta_1=H$, $\eta^{11}=1$) survives. By the dimensional constraint~\eqref{eq:dimensional-constraint}, a correlator of degree $d_i\ge 1$ involving only $H$ (degree $2$) and $P$ (degree $4$) can be nonzero only if it contains exactly $3d_i-1$ insertions of $P$. Consequently:
\begin{itemize}
\item On the left-hand side, the factors $\langle H,H,P^{|A|},H\rangle_{d_1}$ and $\langle H,P^{|B|},P,P\rangle_{d_2}$ require $|A|=3d_1-1$ and $|B|=3d_2-3$. Applying the Divisor Axiom~(A5) to extract the $H$ insertions (each contributing $\int_{d_i[\ell]}H = d_i$) evaluates their product to $(d_1^3 N_{d_1})(d_2 N_{d_2})$, and there are $\binom{3d-4}{3d_1-1}$ subsets $A\subset S$ of cardinality $3d_1-1$.
\item On the right-hand side, the factors $\langle H,P,P^{|A|},H\rangle_{d_1}$ and $\langle H,P^{|B|},H,P\rangle_{d_2}$ require $|A|=3d_1-2$ and $|B|=3d_2-2$. By the Divisor Axiom~(A5), their product equals $(d_1^2 N_{d_1})(d_2^2 N_{d_2})$, with $\binom{3d-4}{3d_1-2}$ subsets $A\subset S$ of cardinality $3d_1-2$.
\end{itemize}
Equation~\eqref{eq:WDVV-K} therefore simplifies to the recursion formula:
\[
  N_d + \sum_{\substack{d_1+d_2=d\\d_1,d_2\geq 1}}
  \binom{3d-4}{3d_1-1}d_1^3 d_2\,N_{d_1}N_{d_2}
  =
  \sum_{\substack{d_1+d_2=d\\d_1,d_2\geq 1}}
  \binom{3d-4}{3d_1-2}d_1^2 d_2^2\,N_{d_1}N_{d_2}.
\]
Starting from $N_1=1$, this recursion yields $N_2=1$, $N_3=12$, $N_4=620$, $N_5=87304,\dots$.
\end{example}

\subsection{Geometric foundations: the moduli space of stable maps}
\label{sec:origins}

In this section, we briefly explain the origins of the axioms that we have asked Gromov--Witten cycle classes to satisfy. We do not aim to provide a very detailed discussion, just minimal contextualization. We refer the interested reader to \cite{Kontsevich1994, fulton1997notesstablemapsquantum} for further details.

\ 

Axioms~(A1)--(A6) reflect the geometry of the moduli stack of genus-zero stable maps $\overline{\mathcal{M}}_{0,n}(X,\beta)$. Recall that a \emph{genus-zero $n$-pointed stable map} of class $\beta\in\mathsf{NE}(X,\mathbb Z)$ to $X$ is a morphism $f\colon(C;x_1,\ldots,x_n)\to X$ from a connected projective nodal curve $C$ of arithmetic genus zero equipped with $n$ distinct smooth marked points $x_1,\ldots,x_n\in C$, such that $f_*[C]=\beta$ in $N_1(X,\mathbb Z)$ and every irreducible component of $C$ contracted by $f$ contains at least three \emph{special points}, i.e., either marked points or nodes. This \emph{stability condition} is equivalent to the finiteness of the automorphism group $\mathrm{Aut}(f)$, and it explains the restriction to admissible pairs $(n,\beta)\in\mathsf{Adm}(X)$, for which $\overline{\mathcal{M}}_{0,n}(X,\beta)$ is a proper Deligne--Mumford stack. If $\beta=0$ and $n<3$, there is no stable map because a contracted genus-zero tree with fewer than three markings cannot have three special points on every component. In particular, when $X$ is a point and $\beta=0$, $\overline{\mathcal{M}}_{0,n}:= \overline{\mathcal{M}}_{0,n}(\mathrm{pt},0)$ is the Deligne--Mumford--Knudsen compactification of the moduli space of $n$-pointed rational curves, which is a smooth projective variety of dimension $n-3$ for $n\ge 3$ \cite{Knudsen1983}.

\ 

For a general smooth projective variety $X$, the stack $\overline{\mathcal{M}}_{0,n}(X,\beta)$ may be singular and have components of dimension strictly larger than the expected dimension $\boldsymbol{\delta}(n,\beta)$ of~\eqref{eq:vdim}. To obtain deformation-invariant intersection numbers, one replaces the ordinary fundamental class with the \emph{virtual fundamental class}
\[
  \bigl[\overline{\mathcal{M}}_{0,n}(X,\beta)\bigr]^{\mathrm{vir}}
  \in
  H_{2\boldsymbol{\delta}(n,\beta)}\bigl(\overline{\mathcal{M}}_{0,n}(X,\beta),\mathbb{Q}\bigr),
\]
constructed from the canonical relative perfect obstruction theory of the moduli problem \cite{behrend-fantechi1997, li-tian1998}. Let $\mathrm{ev}:=(\mathrm{ev}_1,\ldots,\mathrm{ev}_n)\colon \overline{\mathcal{M}}_{0,n}(X,\beta)\to X^{\times n}$ be the \emph{total evaluation morphism} defined by
\[
  \mathrm{ev}_i\bigl([f\colon(C;x_1,\ldots,x_n)\to X]\bigr) := f(x_i) \qquad (1\le i\le n).
\]
The Gromov--Witten class is then defined as the pushforward
\[
  GW_{n,\beta}(X) := \mathrm{ev}_*\bigl[\overline{\mathcal{M}}_{0,n}(X,\beta)\bigr]^{\mathrm{vir}} \in H_{2\boldsymbol{\delta}(n,\beta)}(X^{\times n},\mathbb Q),
\]
so that by the projection formula the correlator~\eqref{eq:invariant} takes the form
\begin{equation}\label{eq:GW-integral-moduli}
  \langle\gamma_1,\ldots,\gamma_n\rangle_{n,\beta}
  =
  \int_{[\overline{\mathcal{M}}_{0,n}(X,\beta)]^{\mathrm{vir}}}
  \mathrm{ev}_1^{\ast}\gamma_1\cup\cdots\cup\mathrm{ev}_n^{\ast}\gamma_n.
\end{equation}
If $\beta\notin\mathsf{NE}(X,\mathbb Z)$, the moduli stack $\overline{\mathcal{M}}_{0,n}(X,\beta)$ is empty and $GW_{n,\beta}(X)=0$, yielding the Effectiveness Axiom~(A1), while $\mathcal S_n$-Equivariance~(A2) follows from the symmetry of the markings.
\begin{remark}
    Although we have discussed only genus $0$ in these lectures, the notion of stable maps extends to higher genus and to $J$-holomorphic maps in symplectic geometry (this will be useful in Chapter~\ref{chap:af5}): Let $\omega$ be a symplectic form on $X$ and $J$ a compatible almost complex structure, so that $g_X(v,w)=\omega(v,Jw)$ is a Riemannian metric. Suppose that $\sec(g_X)<1$. A marked nodal $J$-holomorphic map $f\colon C\to X$ is stable precisely when each component of the normalization of $C$, punctured at its special points, carries a complete finite-area conformal metric $g_C$ with cusp ends satisfying
\[
  \operatorname{Ric}(g_C)+g_C=f^*g_X .
\]
Indeed, on a normalization component $\Sigma$ of genus $h$ with $r$ special points, Gauss--Bonnet prescribes the area $\int_\Sigma f^*\omega+2\pi(2h-2+r)$. If this is positive, the cusp Monge--Amp\`ere theorem of Kobayashi and Tian--Yau, in the formulation recalled in \cite[\S1.3, Theorem~1.7]{Guenancia2014Cusp}, applied with the smooth twist $f^*\omega$, gives the unique metric in the cusp class. For a contracted component positivity is exactly $2h-2+r>0$, giving the familiar three special points in genus zero. For a nonconstant component of positive genus it is automatic. A nonconstant $J$-holomorphic sphere is minimal and has area $\int_\Sigma f^*\omega$ \cite[\S\S2.2 and~5.2]{AF5Wendl2014}. The Gauss equation gives induced curvature $K<1$ away from the branch points, and branched Gauss--Bonnet gives $\int_\Sigma K\,dA=4\pi+2\pi b$, where $b$ is the total branching order. Thus $\int_\Sigma f^*\omega>4\pi$, so the prescribed area is positive even when $r=0$. Concretely, writing $g_C=e^{\psi}g_P$ for a reference complete metric $g_P$ of Poincar\'e type with cusp ends at the special points, and $f^*g_X=\tau\,g_P$, the equation becomes the one-dimensional twisted Monge--Amp\`ere (Liouville-type) equation $\tfrac12\Delta_{g_P}\psi=K_{g_P}+e^{\psi}-\tau$ on the punctured component; the cusp class consists of the metrics for which $\psi$ is bounded together with its derivatives in quasi-coordinates, and uniqueness within this class follows from Yau's generalized maximum principle. This argument is componentwise; it is not a statement about continuity over the compactified universal curve.
\end{remark}

\ 

Let us briefly explain the enumerative meaning of Gromov--Witten invariants. Recall the following class of smooth projective varieties, which includes projective spaces $\mathbb{P}^m$, Grassmannians, and more generally homogeneous spaces $G/P$.

\begin{definition}\label{def:convexity}
A smooth projective variety $X$ is \emph{convex} if $H^1(C,f^{\ast}T_X)=0$ for every genus-zero stable map $f\colon C\to X$.
\end{definition}

Convex varieties $X$ are such that the deformation theory of genus-zero stable maps to $X$ is unobstructed and so $\overline{\mathcal{M}}_{0,n}(X,\beta)$ is a smooth Deligne--Mumford stack of pure dimension $\boldsymbol{\delta}(n,\beta)$. In this case, its virtual fundamental class coincides with its ordinary fundamental class $[\overline{\mathcal{M}}_{0,n}(X,\beta)]$. Suppose $\gamma_1,\dots,\gamma_n$ are Poincaré dual to subvarieties $Y_1,\ldots,Y_n\subset X$. The pullback $\mathrm{ev}_i^*\gamma_i$ represents the incidence condition $f(x_i)\in Y_i$ in cohomology, and the cup product $\mathrm{ev}_1^*\gamma_1\cup\cdots\cup\mathrm{ev}_n^*\gamma_n$ computes their intersection-theoretic product on $\overline{\mathcal{M}}_{0,n}(X,\beta)$ (correcting for excess or nontransverse intersections of the naive set-theoretic locus). If moreover $X$ is homogeneous, Kleiman's transversality theorem shows that, for general translates of $Y_1,\dots,Y_n$, the total evaluation map is transverse to $Y_1\times\cdots\times Y_n$, and when the dimensional constraint~\eqref{eq:dimensional-constraint} holds the incidence conditions have total complex codimension $\boldsymbol{\delta}(n,\beta)$. Hence, the integral~\eqref{eq:GW-integral-moduli} gives a weighted count of stable maps meeting $Y_1,\dots, Y_n$. Notice that, in general, these invariants are rational numbers because stable maps may possess nontrivial finite automorphism groups.

\ 

The remaining axioms given in Definition~\ref{def:GW-axioms} can be explained from basic morphisms between moduli stacks of stable maps (see \cite[\S2]{Kontsevich1994} and \cite{behrend-fantechi1997, li-tian1998}):
\begin{itemize}
  \item \emph{Mapping to a Point~(A3).}
    For $\beta=0$ and $n\ge 3$, every stable map to $X$ is constant, which identifies $\overline{\mathcal M}_{0,n}(X,0)\cong X \times \overline{\mathcal{M}}_{0,n}$, a smooth proper scheme of complex dimension $\dim_{\mathbb{C}}X + n - 3$ whose virtual class is the ordinary fundamental class. Under this identification, the evaluation map $\mathrm{ev}\colon X \times \overline{\mathcal{M}}_{0,n} \to X^{\times n}$ is the projection onto $X$ followed by the small diagonal embedding $\Delta\colon X\hookrightarrow X^{\times n}$. For $n=3$, $\overline{\mathcal{M}}_{0,3}=\mathrm{pt}$ and $\mathrm{ev}_*[X\times\mathrm{pt}]=\Delta_*[X]$; for $n\ge 4$, the fibers of $\mathrm{ev}$ over $\Delta(X)$ have positive dimension $n-3$, so $\mathrm{ev}_*[X\times\overline{\mathcal{M}}_{0,n}]=0$.

 \item \emph{Fundamental Class Axiom~(A4).}
  Suppose that $(n,\beta)\neq(3,0)$ and that $(n-1,\beta)$ is admissible.
  Let
  \[
    \pi_n\colon
    \overline{\mathcal M}_{0,n}(X,\beta)
    \longrightarrow
    \overline{\mathcal M}_{0,n-1}(X,\beta)
  \]
  be the morphism forgetting the last marking and stabilizing the domain.

  For $i<n$, evaluation at the $i$-th marking commutes with this morphism:
  \[
    \mathrm{ev}_i^{(n)}
    =
    \mathrm{ev}_i^{(n-1)}
    \circ\pi_n.
  \]
  The compatibility of virtual fundamental classes with the universal-curve morphism, together with the fact that its relative dimension is one, gives the vanishing of a primary invariant containing the insertion  $\mathrm{ev}_n^*\mathbf1=1$.

  The exceptional case  $(n,\beta)=(3,0)$ is the classical Poincar\'e pairing.

  \item \emph{Divisor Axiom~(A5).}
    For $\beta\neq 0$, $(n-1,\beta)\in\mathsf{Adm}(X)$, and $D\in H^2(X,\mathbb Q)$, the forgetful morphism $\pi_n\colon\overline{\mathcal{M}}_{0,n}(X,\beta)\to\overline{\mathcal{M}}_{0,n-1}(X,\beta)$ satisfies
    \[
      (\pi_n)_*\!\Bigl(\mathrm{ev}_n^{\ast}(D)
        \cap[\overline{\mathcal{M}}_{0,n}(X,\beta)]^{\mathrm{vir}}\Bigr)
      =
      \Bigl(\int_\beta D\Bigr)[\overline{\mathcal{M}}_{0,n-1}(X,\beta)]^{\mathrm{vir}},
    \]
    reflecting the geometric fact that restricting $D$ to a curve of class $\beta$ has degree $\int_\beta D$. (When $n=1$, $(0,\beta)\in\mathsf{Adm}(X)$ and the same relation holds for the projection to $\overline{\mathcal{M}}_{0,0}(X,\beta)$.)

  \item \emph{Splitting Axiom~(A6).}
    For $n\ge 4$, the stabilization morphism $\overline{\mathcal{M}}_{0,n}(X,\beta)\to\overline{\mathcal{M}}_{0,4}\cong\mathbb P^1$ forgetting the map $f$ and all markings except $\{1,2,3,4\}$ pulls back the linear equivalence between the boundary points of $\overline{\mathcal{M}}_{0,4}$ separating $\{1,2\}$ from $\{3,4\}$ and $\{1,3\}$ from $\{2,4\}$. On $\overline{\mathcal{M}}_{0,n}(X,\beta)$, the preimage of each boundary point decomposes into gluing strata parameterized by fiber products $\overline{\mathcal{M}}_{0, S_1\cup\{\ast_1\}}(X,\beta_1)\times_X \overline{\mathcal{M}}_{0, S_2\cup\{\ast_2\}}(X,\beta_2)$ with $\beta_1+\beta_2=\beta$. By the splitting property of the virtual fundamental class along separating nodes, the refined Gysin pullback along $\Delta_X\subset X\times X$ gives the virtual class on each fiber product of map spaces. Its pushforward by evaluation at the original $n$ markings is $\operatorname{Glue}_{S_1,S_2}(\beta_1,\beta_2)$ in $H_*(X^{\times n},\mathbb Q)$, yielding~\eqref{eq:WDVV-classes}.
\end{itemize}

\subsection{Fundamental properties of Gromov--Witten invariants}
\label{sec:GW-properties}

Beyond Axioms~(A1)--(A6), the geometric construction of Gromov--Witten classes endows them with three further structural properties used in the sequel:

\begin{enumerate}
\item \emph{Algebraic (Motivic) Nature.}
Because the virtual fundamental class is constructed via intersection theory on algebraic Deligne--Mumford stacks \cite{behrend-fantechi1997}, it lifts canonically to the rational Chow group:
\[
  \bigl[\overline{\mathcal{M}}_{0,n}(X,\beta)\bigr]^{\mathrm{vir}}
  \in
  \mathsf{CH}_{\boldsymbol{\delta}(n,\beta)}
  \bigl(\overline{\mathcal{M}}_{0,n}(X,\beta)\bigr)_{\mathbb{Q}}.
\]
Proper pushforward along the evaluation morphism $\mathrm{ev}\colon\overline{\mathcal{M}}_{0,n}(X,\beta)\to X^{\times n}$ therefore yields an algebraic cycle class
\[
  GW_{n,\beta}(X)
  \in
  \mathsf{CH}_{\boldsymbol{\delta}(n,\beta)}(X^{\times n})_{\mathbb{Q}},
\]
whose image under the cycle class map is the homological Gromov--Witten class of Section~\ref{sec:axiomatics}. By a standard abuse of notation, we denote both classes by $GW_{n,\beta}(X)$.

\item \emph{Deformation Invariance (Constancy in Families).}
Gromov--Witten invariants are invariant under smooth deformations of the target variety. Let $\varpi\colon\mathcal{X}\to S$ be a smooth projective morphism over a connected base scheme (or complex manifold) $S$. Over the complex points $S(\mathbb C)$, the rational Betti cohomology groups $H^{\ast}(X_s,\mathbb{Q})$ form a local system $R^{\ast}\varpi_*\mathbb{Q}$ (corresponding to the flat sections of the Gauss--Manin connection on $R^{\ast}\varpi_*\mathbb{Q}\otimes_{\mathbb{Q}}\mathcal{O}_S$), so parallel transport along any path in $S$ identifies $H^{\ast}(X_s,\mathbb{Q})$ with $H^{\ast}(X_{s'},\mathbb{Q})$ up to monodromy. By \cite[Proposition~7.2]{behrend-fantechi1997}, the relative virtual fundamental class on the relative moduli stack $\overline{\mathcal{M}}_{0,n}(\mathcal{X}/S,\beta)$ is compatible with specialization to fibers. Consequently, for any locally constant sections $\widetilde\gamma_1,\dots,\widetilde\gamma_n$ of $R^{\ast}\varpi_*\mathbb{Q}$ and any locally constant curve class $\beta_s\in H_2(X_s,\mathbb Z)/\text{torsion}$ on a simply connected open subset of $S$, the correlator $\langle\widetilde\gamma_1(s),\ldots,\widetilde\gamma_n(s)\rangle^{X_s}_{n,\beta_s}$ is independent of $s$. (In particular, if $\beta_s$ can no longer be represented by an effective algebraic curve on some fiber $X_s$, the invariant vanishes identically across the family.)\footnote{We have formulated this constancy in terms of locally transported homology classes rather than numerical curve classes because the Picard rank and effective numerical monoid can jump along Noether--Lefschetz loci. One remarks that whenever a compatible identification of numerical classes is fixed along a family, the same invariance holds for numerically indexed correlators.}

Alternatively, following the symplectic viewpoint, where Gromov--Witten invariants are defined via $J$-holomorphic curves on a symplectic manifold $(X,\omega)$ for an $\omega$-compatible almost complex structure $J$ \cite{Ruan1995, Ruan1996}, the space of $\omega$-compatible almost complex structures is contractible and a virtual cobordism argument implies that the invariants depend only on the symplectic deformation equivalence class of $(X,\omega)$.

\item \emph{Functoriality under Isomorphisms and Equivariance.}
Every isomorphism of smooth projective varieties $\phi\colon X\xrightarrow{\sim}Y$ induces an isomorphism of moduli stacks $\overline{\mathcal{M}}_{0,n}(X,\beta) \xrightarrow{\sim}\overline{\mathcal{M}}_{0,n}(Y,\phi_*\beta)$ compatible with the virtual fundamental classes, yielding the covariance identity
\[
  \langle\gamma_1,\ldots,\gamma_n\rangle^Y_{n,\phi_*\beta}
  =
  \langle\phi^{\ast}\gamma_1,\ldots,\phi^{\ast}\gamma_n\rangle^X_{n,\beta}.
\]
Moreover, when a connected algebraic group $G$ acts on $X$, the action lifts to $\overline{\mathcal{M}}_{0,n}(X,\beta)$ and endows it with a $G$-equivariant virtual fundamental class, defining \emph{equivariant Gromov--Witten invariants} valued in $H^{\ast}_G(\mathrm{pt},\mathbb Q)$. In the case that an algebraic torus $\mathbb T$ acts on $X$ with finitely many fixed points and finitely many one-dimensional orbits, the virtual localization formula \cite{Kontsevich:1995, Graber1999} reduces Gromov--Witten invariants to explicit sums over fixed-locus graphs \cite{Liu-Sheshmani, holmes2025computationsequivariantgromovwittentheory, alexeev2026atomicdecompositioncompleteintersection}; we return to this technique in Section~\ref{sec:GKM-localization}.
\end{enumerate}

\section{Quantum cohomology}
\label{sec:quantum-multiplication}

Let $X$ be a smooth complex projective variety, and view its rational Betti cohomology $V:= H^{\ast}(X,\mathbb{Q})$ as a $\mathbb Z$-graded super vector space with $\mathbb{Z}/2\mathbb{Z}$-parity induced by cohomological degree:
\[
  V = V_{\bar 0}\oplus V_{\bar 1},
  \qquad
  V_{\bar 0} := H^{\mathrm{even}}(X,\mathbb Q) = \bigoplus_{k\text{ even}}H^k(X,\mathbb{Q}),
  \quad
  V_{\bar 1} := H^{\mathrm{odd}}(X,\mathbb Q) = \bigoplus_{k\text{ odd}}H^k(X,\mathbb{Q}).
\]
Fix a homogeneous basis $\{\Delta_a\}_{a\in I}$ of $V$, and denote the parity of $\Delta_a$ by $|\Delta_a| := \deg\Delta_a \bmod 2 \in \{\bar 0,\bar 1\}$. The Poincaré pairing
\[
  \eta_{ab} := \int_X\Delta_a\cup\Delta_b
\]
is nondegenerate and graded-symmetric, with inverse matrix $(\eta^{ab})$ characterized by $\sum_{b\in I}\eta^{ab}\eta_{bc}=\delta^a_c$. Let $\{t_a\}_{a\in I}$ be the dual formal super-coordinates, of parity $|t_a|=|\Delta_a|$.

To package the genus-zero Gromov--Witten invariants of $X$ into a generating series, we introduce the \emph{small Novikov ring} as the completed monoid algebra of the effective curve monoid $\mathsf{NE}(X,\mathbb Z)\subset N_1(X,\mathbb Z)$:
\[
  \mathcal N_X := \mathbb Q[[\mathsf{NE}(X,\mathbb Z)]]
  = \left\{\, \sum_{\beta\in\mathsf{NE}(X,\mathbb Z)}c_\beta q^\beta
      \;\middle|\; c_\beta\in\mathbb Q \,\right\},
\]
equipped with coefficientwise addition and the convolution product
\[
  \left(\sum_\beta c_\beta q^\beta\right)
  \left(\sum_\beta d_\beta q^\beta\right)
  = \sum_{\beta\in\mathsf{NE}(X,\mathbb Z)}\left(\sum_{\beta_1+\beta_2=\beta}
                  c_{\beta_1}d_{\beta_2}\right)q^\beta.
\]
Because $X$ is projective, Kleiman's criterion ensures that an ample class $A$ is strictly positive on the nonzero closed cone of curves. Hence, the slice $A\cdot\gamma\le A\cdot\beta$ is compact and meets the numerical lattice in only finitely many points. Since both summands of any decomposition $\beta=\beta_1+\beta_2$ in $\mathsf{NE}(X,\mathbb Z)$ lie in this slice, each effective class admits only finitely many such decompositions, and the product on $\mathcal N_X$ is well-defined. We endow $\mathcal N_X$ with the topology of coefficientwise convergence (with $\mathbb Q$ discrete), in which the polynomial monoid algebra $\mathbb Q[\mathsf{NE}(X,\mathbb Z)]$ is dense. The \emph{big Novikov ring} is the completed graded-symmetric algebra of $V^*$ over $\mathcal N_X$:
\[
  \mathsf{Nov}_X
  :=
  \mathcal N_X\,\widehat{\otimes}_{\mathbb{Q}}\,\widehat{\mathrm{Sym}}(V^{\ast})
  \;\cong\;
  \mathcal N_X\bigl[\!\bigl[(t_a)_{|\Delta_a|=\bar 0}\bigr]\!\bigr]\otimes_{\mathbb{Q}}\Lambda\bigl((t_a)_{|\Delta_a|=\bar 1}\bigr).
\]

Let $\mathbf t:= \sum_{a\in I} t_a\otimes\Delta_a \in \mathsf{Nov}_X\otimes_{\mathbb Q} V$ denote the universal even cohomology class, and extend the cup product and Gromov--Witten correlators $\mathsf{Nov}_X$-multilinearly in accordance with the Koszul sign rule (so that moving $\Delta_a$ past $t_b$ introduces the sign $(-1)^{|\Delta_a||t_b|}$). The \emph{genus-zero Gromov--Witten potential} of $X$ is the even formal series $\Phi_X\in\mathsf{Nov}_X$ defined by
\begin{equation}\label{eq:GW-potential}
  \Phi_X(\boldsymbol{t},q)
  :=
  \Phi_{\mathrm{cl}}(\boldsymbol{t}) + \Phi_{\mathrm{q}}(\boldsymbol{t},q),
\end{equation}
where the \emph{classical potential} and the \emph{quantum part} are given respectively by
\begin{equation}\label{eq:classical-potential}
  \Phi_{\mathrm{cl}}(\boldsymbol{t})
  :=
  \frac{1}{3!}\int_X\mathbf t\cup\mathbf t\cup\mathbf t,
  \qquad
  \Phi_{\mathrm{q}}(\boldsymbol{t},q)
  :=
  \sum_{\substack{\beta\in\mathsf{NE}(X,\mathbb Z)\\\beta\neq 0}}
  \sum_{n\geq 0}
  \frac{q^\beta}{n!}
  \langle\underbrace{\mathbf t,\ldots,\mathbf t}_{n}\rangle_{n,\beta}.
\end{equation}

Set $V_{\mathrm{big}} := V\otimes_{\mathbb{Q}}\mathsf{Nov}_X$. The \emph{big quantum product} $\star$ on $V_{\mathrm{big}}$ is the $\mathsf{Nov}_X$-bilinear multiplication defined on the basis $\{\Delta_a\}_{a\in I}$ by
\begin{equation}\label{eq:big-product}
  \Delta_a\star\Delta_b
  :=
  \sum_{c,d\in I}
  \frac{\partial^3\Phi_X}{\partial t_a\,\partial t_b\,\partial t_d}\,
  \eta^{dc}\,\Delta_c,
\end{equation}
where $\partial/\partial t_a$ denotes the left super-derivative on $\mathsf{Nov}_X$ (acting from the left, so that $\partial_{t_d}$ acts first in $\partial_{t_a}\partial_{t_b}\partial_{t_d}\Phi_X$).\footnote{In particular, when expanding $(t_a\Delta_a)(t_b\Delta_b)(t_d\Delta_d)$ in $\Phi_{\mathrm{cl}}$, moving the classes $\Delta_a,\Delta_b$ to the right of the coordinates $t_b,t_d$ introduces the Koszul sign $(-1)^{|a||b|+|a||d|+|b||d|}$, which matches the sign acquired when $\partial_{t_a}\partial_{t_b}\partial_{t_d}$ differentiates $t_a t_b t_d$; thus $\partial_{t_a}\partial_{t_b}\partial_{t_d}\Phi_{\mathrm{cl}} = \int_X\Delta_a\cup\Delta_b\cup\Delta_d$ for all parities.} Assigning the cohomological degrees
\[
  \deg q^{\beta} := 2\langle \beta,c_1(T_X)\rangle, \qquad \deg t_a := 2-\deg \Delta_a,
\]
the dimensional constraint~\eqref{eq:dimensional-constraint} implies that every term of $\Phi_X$ has degree $6-2\dim_{\mathbb C}X$. Since $\eta^{dc}\neq 0$ requires $\deg\Delta_d + \deg\Delta_c = 2\dim_{\mathbb C}X$, the structure constant $\sum_d (\partial_{t_a}\partial_{t_b}\partial_{t_d}\Phi_X)\eta^{dc}$ has degree $\deg\Delta_a+\deg\Delta_b-\deg\Delta_c$, making $\star$ a degree-preserving multiplication on the graded $\mathsf{Nov}_X$-module $V_{\mathrm{big}}$. By the Fundamental Class Axiom~(A4) and the Splitting Axiom~(A6) (which is equivalent to the WDVV equations for $\Phi_X$ \cite{Kontsevich1994, Manin:Frobenius:1999}), $QH^{\ast}(X) := (V_{\mathrm{big}},\star,\eta)$ is a graded-commutative, associative, unital $\mathsf{Nov}_X$-algebra with unit $\mathbf{1}\in H^0(X,\mathbb{Q})$.

\begin{definition}
    The \emph{big quantum cohomology} of $X$ is the graded-commutative, associative, unital $\mathsf{Nov}_X$-algebra with unit $\mathbf{1}\in H^0(X,\mathbb{Q})$ given by $QH^{\ast}(X) := (V_{\mathrm{big}},\star,\eta)$.
\end{definition}

\begin{definition}\label{def:small}
Set $V_{\mathrm{small}} := V\otimes_{\mathbb{Q}}\mathcal N_X$. The \emph{small quantum product} $\star_{\mathrm{small}}$ on $V_{\mathrm{small}}$ is the specialization of the big quantum product~\eqref{eq:big-product} at $\boldsymbol{t}=0$:
\begin{equation}\label{eq:small-product}
  \Delta_a\star_{\mathrm{small}}\Delta_b
  :=
  \sum_{c,d\in I}
  \Bigl(\sum_{\beta\in\mathsf{NE}(X,\mathbb Z)}
    \langle\Delta_a,\Delta_b,\Delta_d\rangle_{3,\beta}\,q^\beta
  \Bigr)\,\eta^{dc}\,\Delta_c.
\end{equation}
The resulting $\mathcal N_X$-algebra $QH^{\ast}_{\mathrm{small}}(X) := (V_{\mathrm{small}},\star_{\mathrm{small}},\eta)$, called the \emph{small quantum cohomology} of $X$, is graded-commutative, associative, and unital with unit $\mathbf{1}$.
\end{definition}

\begin{example}
\label{ex:P1-detailed}
Let $X=\mathbb{P}^1$, with basis $\{\Delta_0=\mathbf{1},\Delta_1=H\}$ where $H\in H^2(\mathbb P^1,\mathbb Z)$ is the point class. The Poincaré pairing and its inverse are given by
\[
  \eta = \eta^{-1} = \begin{pmatrix} 0 & 1 \\ 1 & 0 \end{pmatrix},
\]
so $\eta^{01}=\eta^{10}=1$ and $\eta^{00}=\eta^{11}=0$. The only nonzero classical triple intersection (up to permutation) is $\int_{\mathbb{P}^1}\mathbf{1}\cup\mathbf{1}\cup H = 1$, which yields the classical potential
\[
  \Phi_{\mathrm{cl}}(t_0,t_1) = \frac{1}{2}t_0^2 t_1.
\]
For the quantum part, identify $\mathsf{NE}(\mathbb P^1,\mathbb Z)\cong \mathbb Z_{\ge 0}$ via $\beta = d[\mathbb P^1]$. Since $\int_{d[\mathbb P^1]}c_1(T_{\mathbb{P}^1})=2d$, the expected dimension~\eqref{eq:vdim} is $\boldsymbol{\delta}(n,d) = n - 2 + 2d$. By the Fundamental Class Axiom~(A4), any positive-degree correlator containing $\mathbf{1}$ vanishes; for $n$ insertions of $H$, the dimensional constraint~\eqref{eq:dimensional-constraint} reads $2n = 2(n-2+2d)$, which holds if and only if $d=1$. For $d=1$, every pair $(n,1)$ with $n\ge 0$ lies in $\mathsf{Adm}(\mathbb P^1)$. Because an unmarked genus-zero degree-one stable map to $\mathbb P^1$ has no stable contracted subtree and is an isomorphism with trivial automorphism group, $\overline{\mathcal M}_{0,0}(\mathbb P^1,1)$ is a single reduced point, so $\langle\rangle_{0,1}=1$. Applying the Divisor Axiom~(A5) iteratively with $\int_{[\mathbb P^1]}H = 1$ gives $\langle H,\dots,H\rangle_{n,1} = 1$ for all $n\ge 0$. Consequently,
\[
  \Phi_{\mathrm{q}}(t_1,q)
  =
  q\sum_{n=0}^\infty\frac{t_1^n}{n!}
  =
  q e^{t_1},
  \qquad
  \Phi_{\mathbb P^1}(t_0,t_1,q) = \frac{1}{2}t_0^2 t_1 + q e^{t_1}.
\]
By Equation~\eqref{eq:big-product}, the big quantum product on $V_{\mathrm{big}}$ is given by
\[
  \mathbf{1} \star \mathbf{1} = \mathbf 1,\qquad \mathbf{1} \star H = H, \qquad H \star H = \frac{\partial^3\Phi_{\mathbb P^1}}{\partial t_1^3}\,\eta^{10}\mathbf{1} = q e^{t_1} \mathbf{1}.
\]
Specializing to $t_0=t_1=0$ yields the small quantum product $H \star_{\mathrm{small}} H = q \mathbf 1$, so $QH^*_{\mathrm{small}}(\mathbb P^1)\cong \mathbb Q[[q]][H]/(H^2-q)$.
\end{example}

\begin{example}
\label{ex:P2-detailed}
Let $X=\mathbb{P}^2$, with basis $\{\Delta_0=\mathbf{1},\Delta_1=H,\Delta_2=P\}$ as in Example~\ref{ex:kontsevich-proof}. The Poincaré pairing and its inverse are
\[
  \eta = \eta^{-1} = \begin{pmatrix} 0 & 0 & 1 \\ 0 & 1 & 0 \\ 1 & 0 & 0 \end{pmatrix},
\]
so $\eta^{02}=\eta^{20}=\eta^{11}=1$ and all other entries vanish. Since $\int_{\mathbb{P}^2}\mathbf{1}\cup\mathbf{1}\cup P = 1$ and $\int_{\mathbb{P}^2}\mathbf{1}\cup H\cup H = 1$, the classical potential is
\[
  \Phi_{\mathrm{cl}}(t_0,t_1,t_2) = \frac{1}{2}t_0^2 t_2 + \frac{1}{2}t_0 t_1^2.
\]
For the quantum part, $\boldsymbol{\delta}(n,d) = n - 1 + 3d$. By Axiom~(A4), any positive-degree correlator involving $\mathbf{1}$ vanishes. For a correlator of degree $d\ge 1$ with $n_1$ insertions of $H$ and $n_2$ insertions of $P$ ($n=n_1+n_2$), the dimensional constraint~\eqref{eq:dimensional-constraint} gives $2n_1 + 4n_2 = 2(n_1+n_2-1+3d)$, which forces $n_2 = 3d - 1$. Pulling out the $n_1$ divisor insertions of $H$ via the Divisor Axiom~(A5) yields
\[
  \langle\underbrace{H,\ldots,H}_{n_1}, \underbrace{P,\ldots,P}_{3d-1}\rangle_{n_1+3d-1, d}
  = d^{n_1} \langle \underbrace{P,\ldots,P}_{3d-1} \rangle_{3d-1, d}
  = d^{n_1} N_d,
\]
where $N_d$ are the numbers computed in Example~\ref{ex:kontsevich-proof}. Summing over $d \geq 1$ and $n_1 \geq 0$ gives the full genus-zero potential
\[
  \Phi_{\mathbb P^2}(t_0,t_1,t_2,q)
  = \frac{1}{2}t_0^2 t_2 + \frac{1}{2}t_0 t_1^2 + \sum_{d=1}^\infty N_d \frac{t_2^{3d-1}}{(3d-1)!} q^d e^{d t_1}.
\]
Setting $\Gamma_{ijk} := \partial_{t_i}\partial_{t_j}\partial_{t_k}\Phi_{\mathrm{q}}$ for $i,j,k\in\{1,2\}$, we obtain the four series in $\mathsf{Nov}_{\mathbb P^2}$:
\begin{align*}
  \Gamma_{111} &= \sum_{d=1}^\infty d^3 N_d \frac{t_2^{3d-1}}{(3d-1)!} q^d e^{dt_1}, &
  \Gamma_{112} &= \sum_{d=1}^\infty d^2 N_d \frac{t_2^{3d-2}}{(3d-2)!} q^d e^{dt_1}, \\[4pt]
  \Gamma_{122} &= \sum_{d=1}^\infty d N_d \frac{t_2^{3d-3}}{(3d-3)!} q^d e^{dt_1}, &
  \Gamma_{222} &= \sum_{d=2}^\infty N_d \frac{t_2^{3d-4}}{(3d-4)!} q^d e^{dt_1}.
\end{align*}
By Equation~\eqref{eq:big-product}, $\mathbf{1}$ is the unit ($\mathbf{1} \star \Delta_a = \Delta_a$) and the remaining big quantum products are
\begin{align*}
  H \star H &= P + \Gamma_{111} H + \Gamma_{112} \mathbf{1}, \\[4pt]
  H \star P &= \Gamma_{112} H + \Gamma_{122} \mathbf{1}, \\[4pt]
  P \star P &= \Gamma_{122} H + \Gamma_{222} \mathbf{1}.
\end{align*}
Notice that all structure constants lie in the subring $\mathbb Q[[q e^{t_1},t_2]]\subset \mathbb Q[[t_0,t_1,t_2,q]]=\mathsf{Nov}_{\mathbb P^2}$, and that the associativity identity $(H\star H)\star P = H\star (H\star P)$ is equivalent to the differential equation $\Gamma_{222} = \Gamma_{112}^2 - \Gamma_{111}\Gamma_{122}$, which recovers Kontsevich's recursion from Example~\ref{ex:kontsevich-proof}.

Finally, specializing to $t_0=t_1=t_2=0$ annihilates all terms of $\Gamma_{ijk}$ except the $d=1$ term of $\Gamma_{122}$, which equals $N_1 q = q$. The small quantum product is therefore given by
\[
  H\star_{\mathrm{small}} H = P, \qquad H\star_{\mathrm{small}}P = q\mathbf 1, \qquad P\star_{\mathrm{small}}P = q H,
\]
inducing an isomorphism of $\mathcal N_{\mathbb P^2}$-algebras $QH^*_{\mathrm{small}}(\mathbb P^2)\cong \mathbb Q[[q]][H]/(H^3-q)$.
\end{example}

\begin{remark}\label{rem:convergence}
Although complex-analytic convergence of the Gromov--Witten potential is not guaranteed a priori by the formal definitions, it holds in many examples: for $X=\mathbb P^1$, $\Phi_{\mathbb P^1}$ is an entire function of $(t_0,t_1,q)$, while for $X=\mathbb P^2$ the asymptotic growth of the Kontsevich numbers \cite{diFrancesco},
\[
  \lim_{d \to \infty} \left( \frac{N_d}{(3d)!} \right)^{1/d} = A \approx 0.1380093,
\]
ensures convergence on the domain $|t_2^3 q e^{t_1}| < A^{-1}$.
\end{remark}

\subsection{Quantum cohomology of a disjoint union}
\label{sec:disjoint-union}

Let $X_1, \dots, X_m$ be smooth complex projective varieties (possibly of different dimensions), and let $X:= \bigsqcup_{i=1}^m X_i$ be their disjoint union.\footnote{When the components $X_i$ have different dimensions, $\dim_{\mathbb C}X$ in Equation~\eqref{eq:vdim} is defined componentwise on each connected component of the moduli space.} Because every connected curve $C\to X$ maps entirely into a single connected component $X_i$, the moduli space of stable maps decomposes as a disjoint union, and any correlator involving cohomology classes supported on different components $X_i\neq X_j$ vanishes identically. Under the canonical decomposition $H^*(X, \mathbb{Q}) = \bigoplus_{i=1}^m H^*(X_i, \mathbb{Q})$, the genus-zero Gromov--Witten potential of $X$ is therefore the external (Thom--Sebastiani) sum of the potentials of its components:
\[
  \Phi_X = \Phi_{X_1} \boxplus \Phi_{X_2} \boxplus \dots \boxplus \Phi_{X_m},
\]
where $(f\boxplus g)(u,w) := f(u)+g(w)$ for functions $f,g$ on $U,W$. Consequently, the quantum product $\star_X$ acts componentwise as the direct sum $\bigoplus_{i=1}^m \star_{X_i}$, orthogonal with respect to $\eta_X = \bigoplus_{i=1}^m \eta_{X_i}$.

\subsection{Quantum cohomology of a product}
\label{sec:product-formula}

Let $X$ and $Y$ be smooth complex projective varieties. By the Künneth theorem, $V_{X\times Y}\cong V_X\otimes_{\mathbb{Q}}V_Y$ as super vector spaces, with Poincaré pairing $\eta^{X\times Y}=\eta^X\otimes\eta^Y$ in the graded tensor convention. To compare the Novikov rings of $X\times Y$ and of its factors, assume that
\[
  \mathrm{Hom}\bigl(\mathrm{Alb}(X),\mathrm{Pic}^0(Y)\bigr)=0,
\]
where $\mathrm{Alb}(X)$ is the Albanese variety (dual to the Picard variety $\mathrm{Pic}^0(X)$); this condition holds in particular whenever $H^1(X,\mathbb Q)=0$ or $H^1(Y,\mathbb Q)=0$. Under this hypothesis, every rational divisor class on $X\times Y$ is a sum of pullbacks from the two factors. The projections identify $\mathsf{NE}(X\times Y,\mathbb Z)$ with $\mathsf{NE}(X,\mathbb Z)\times\mathsf{NE}(Y,\mathbb Z)$.\footnote{Without this hypothesis, $N_1(X\times Y,\mathbb Z)$ is strictly larger than $N_1(X,\mathbb Z)\oplus N_1(Y,\mathbb Z)$: for instance, on the product $E\times E$ of an elliptic curve with itself, the class of the diagonal is not a linear combination of the two fiber classes.} Consequently, the small Novikov ring decomposes as the completed tensor product $\mathcal N_{X\times Y}\cong\mathcal N_X\widehat{\otimes}_{\mathbb{Q}}\mathcal N_Y$.

A general reconstruction of the full genus-zero potential $\Phi_{X\times Y}$ (and hence the big quantum product of $X\times Y$) from the Gromov--Witten invariants of $X$ and $Y$ was formulated by Kontsevich and Manin \cite{Kontsevich1994, Kontsevich1996} in the language of Cohomological Field Theories and proved by Behrend \cite{behrend1999product} via the intersection theory of $\overline{\mathcal M}_{0,n}$: for $n\ge3$, one compares the stabilization pushforward of the virtual fundamental class of $\overline{\mathcal M}_{0,n}(X\times Y,(\beta_1,\beta_2))$ with the virtual fiber product of $\overline{\mathcal M}_{0,n}(X,\beta_1)$ and $\overline{\mathcal M}_{0,n}(Y,\beta_2)$ over $\overline{\mathcal M}_{0,n}$ via the diagonal morphism of $\overline{\mathcal M}_{0,n}$. In general, the projections of a stable map to $X\times Y$ may require stabilization, so the product formula is not obtained by identifying the stable-map spaces of the three targets. For three marked points, however, $\overline{\mathcal M}_{0,3} =\mathrm{pt}$. The product formula for virtual fundamental classes then reduces the three-point Gromov--Witten invariants of $X\times Y$ to products of the corresponding three-point invariants of the factors. After applying the K\"unneth identification and the graded tensor convention, we obtain the following isomorphism of small quantum cohomology rings:

\begin{theorem}[{\cite{behrend1999product}}]
\label{thm:product-ring-corrected}
Suppose that $\mathrm{Hom}\bigl(\mathrm{Alb}(X),\mathrm{Pic}^0(Y)\bigr)=0$. Then the Künneth isomorphism induces a canonical isomorphism of $\mathcal N_{X\times Y}$-algebras
\[
  QH^{\ast}_{\mathrm{small}}(X\times Y)
  \;\cong\;
  QH^{\ast}_{\mathrm{small}}(X)
  \;\widehat{\otimes}_{\mathbb{Q}}\;
  QH^{\ast}_{\mathrm{small}}(Y),
\]
compatible with the grading and the Poincaré pairing. Explicitly, for homogeneous classes $\gamma_1,\gamma_2\in H^{\ast}(X,\mathbb Q)$ and $\delta_1,\delta_2\in H^{\ast}(Y,\mathbb Q)$,
\[
  (\gamma_1\otimes\delta_1)\star_{\mathrm{small}, X\times Y}(\gamma_2\otimes\delta_2)
  =
  (-1)^{|\delta_1||\gamma_2|}
  (\gamma_1\star_{\mathrm{small},X}\gamma_2)\otimes(\delta_1\star_{\mathrm{small},Y}\delta_2).
\]
\end{theorem}

\begin{example}
Applying Theorem~\ref{thm:product-ring-corrected} to $X=Y=\mathbb P^1$ together with Example~\ref{ex:P1-detailed} gives
\[
  QH^{\ast}_{\mathrm{small}}(\mathbb{P}^1\times\mathbb{P}^1)
  \;\cong\;
  \frac{\mathbb{Q}[[q_1,q_2]][H_1,H_2]}
       {\langle H_1^2-q_1,\;H_2^2-q_2\rangle},
\]
where $H_1:=H\otimes\mathbf 1$ and $H_2:=\mathbf 1\otimes H$ denote the pullbacks of the point class $H\in H^2(\mathbb P^1,\mathbb Z)$ from the two factors.
\end{example}

\subsection{Quantum product as a multiplication on the tangent bundle}
\label{sec:quantum-as-tangent}

The big quantum product is a deformation of the commutative\footnote{Throughout this section, ``commutative'' means ``graded-commutative''.} associative unital algebra structure on the super vector space $H^*(X,\mathbb Q)$, parameterized by the Novikov variables $q^\beta$ and the cohomology coordinates $\boldsymbol{t}$ in the coefficient algebra $\mathsf{Nov}_X$. To study the geometry of this deformation, we recast the quantum product as a multiplication on the logarithmic tangent bundle of a base space on which the redundancy between the Novikov parameters and the divisor coordinates has been eliminated. 

We first illustrate this reduction over the complex numbers for $X=\mathbb P^2$. In terms of the basis $\Delta_0=\mathbf{1}$, $\Delta_1=H$, and $\Delta_2=P$ of $H^*(\mathbb P^2,\mathbb C)$ with dual coordinates $(t_0,t_1,t_2)$, the positive-degree terms of the genus-zero Gromov--Witten potential take the form
\[
\frac{N_d}{(3d-1)!}\, t_2^{3d-1} \bigl(q e^{t_1}\bigr)^d.
\]
For any fixed $q \in \mathbb C^\times$, the growth estimate for $N_d/(3d)!$ (recall Remark~\ref{rem:convergence}) ensures that the potential converges on an open neighborhood of $t_1=t_2=0$ in $H^*(\mathbb P^2,\mathbb C)$. Endowing this domain with the flat holomorphic metric
\[
\mathrm{d}t_1\otimes \mathrm{d}t_1+\mathrm{d}t_0 \otimes \mathrm{d}t_2+\mathrm{d}t_2\otimes \mathrm{d}t_0,
\]
the third partial derivatives of the potential define a holomorphic product on the tangent bundle. The symmetry of the third derivatives guarantees commutativity, the Fundamental Class Axiom~(A4) specifies $\partial/\partial t_0$ as the unit field, and the WDVV equations encode associativity.

Replacing $q$ by another nonzero complex number $q'$ yields an isomorphic local structure. Indeed, the coordinate translation $t_1 \leadsto t_1' = t_1 - \log(q'/q)$ preserves the combination $q e^{t_1}$ and therefore leaves the quantum part of the potential unchanged, while altering the classical cubic part $\frac{1}{2}t_0^2 t_2 + \frac{1}{2}t_0 t_1^2$ by a polynomial of degree at most two in $(t_0,t_1',t_2)$. Consequently, the third derivatives of the potential, the flat metric, and the induced multiplication on the tangent bundle are preserved. We may therefore absorb the external parameter $q$ into the base geometry by introducing the multiplicative coordinate $\widetilde{q}:= q e^{t_1}$ on $\mathbb C \times \mathbb C^\times \times \mathbb C$. Identifying the cohomology basis with the frame of derivations
\[
\Delta_0=\mathbf 1\mapsto \frac{\partial}{\partial t_0},\qquad \Delta_1=H\mapsto \widetilde {q}\frac{\partial}{\partial \widetilde q},\qquad \Delta_2=P\mapsto \frac{\partial}{\partial t_2},
\]
the flat metric takes the logarithmic form
\[
\frac{\mathrm{d}\widetilde q}{\widetilde q}\otimes \frac{\mathrm{d}\widetilde q}{\widetilde q}+\mathrm{d}t_0 \otimes \mathrm{d}t_2+\mathrm{d}t_2\otimes \mathrm{d}t_0,
\]
and the quantum product becomes a multiplication on the logarithmic tangent bundle along the divisor $\widetilde{q}=0$.

This absorption of the Novikov parameter into the divisor coordinates holds for any smooth projective variety $X$ as a consequence of the Divisor Axiom~(A5). Choose a homogeneous basis $\{\Delta_a\}_{a\in I}$ of $H^*(X,\mathbb Q)$ extending an integral basis $\Delta_1,\dots ,\Delta_\rho$ of the torsion-free N\'{e}ron--Severi lattice
\[
\mathsf{NS}(X):=\bigl\{\,c\in H^2(X,\mathbb Z)/\text{torsion}\;\big|\; c_{\mathbb C}\in H^{1,1}(X)\,\bigr\},
\]
where $\rho=\operatorname{rk}\mathsf{NS}(X)$ (identified by the Lefschetz $(1,1)$-theorem with divisors modulo algebraic equivalence and torsion), and choosing the remaining degree-two basis vectors in the common kernel of integration over algebraic curves.\footnote{Indeed, semisimplicity of polarizable rational Hodge structures (Section~\ref{sec:hodge}) supplies a complement to $\mathsf{NS}(X)\otimes\mathbb Q$ in $H^2(X,\mathbb Q)$; since pairing with any algebraic curve is a Hodge morphism to $\mathbb Q(-1)$ and is nondegenerate on $\mathsf{NS}(X)\otimes\mathbb Q$, this complement coincides with the common kernel.} The divisor basis identifies the additive generators $q^\beta$ of $\mathcal N_X$ with Laurent monomials in the variables $q_1,\dots,q_\rho$ via
\[
q^\beta=\prod_{i=1}^\rho q_i^{\langle \beta, \Delta_i\rangle},\qquad \langle \beta, \Delta_i\rangle :=\int_{\beta}\Delta_i.
\]
By the Divisor Axiom~(A5), the structure constants of the big quantum product depend on the Novikov variables $q^\beta$ and the divisor coordinates $t_1,\dots,t_\rho$ solely through the elements
\[
Q^\beta := q^\beta \exp\left(\sum_{i=1}^{\rho} t_i\langle\beta,\Delta_i\rangle\right) = \prod_{i=1}^\rho \bigl(q_i e^{t_i}\bigr)^{\langle \beta, \Delta_i\rangle}.
\]
Accordingly, we define the \emph{reduced big Novikov ring} $\mathsf{Nov}^{\mathrm{red}}_X\subset \mathsf{Nov}_X$ as the image of the injective homomorphism
\begin{equation} 
\begin{gathered}
\mathcal N_X\bigl[\!\bigl[(t_a)_{a\notin \{1,\dots,\rho\},\ |\Delta_a|=\bar 0}\bigr]\!\bigr]\otimes_{\mathbb{Q}}\Lambda\bigl((t_a)_{|\Delta_a|=\bar 1}\bigr) \longrightarrow \mathsf{Nov}_X,\\
q^\beta \longmapsto Q^\beta, \quad t_a \longmapsto t_a \quad (a \notin \{1,\dots,\rho\}).
\end{gathered} \label{eq:subring} 
\end{equation}
By construction, all structure constants of the big quantum product lie in the subring $\mathsf{Nov}^{\mathrm{red}}_X$,\footnote{By the Fundamental Class and Divisor Axioms, the structure constants are also independent of $t_0$ and of the coordinates dual to degree-two classes that pair trivially with all curve classes; we nevertheless retain these directions in the base so that the tangent bundle remains isomorphic to $H^*(X)$.} in agreement with Examples~\ref{ex:P1-detailed} and~\ref{ex:P2-detailed}.

Under the identification~\eqref{eq:subring}, the divisor derivations $\partial/\partial t_i$ ($1\le i\le\rho$) preserve $\mathsf{Nov}^{\mathrm{red}}_X$ and act on $\mathcal N_X$ as the distinguished logarithmic derivations
\[
q_i \frac{\partial}{\partial q_i}(q^\beta) := \langle \beta, \Delta_i\rangle q^\beta,
\]
while each remaining generator $\Delta_a$ ($a\notin \{1,\dots,\rho\}$) acts as $\partial/\partial t_a$. Together these operators span a free $\mathsf{Nov}^{\mathrm{red}}_X$-module of distinguished derivations (the formal logarithmic tangent frame, which we distinguish from the full derivation module of an arbitrary completed monoid algebra), realizing the big quantum product as a $\mathsf{Nov}^{\mathrm{red}}_X$-bilinear multiplication.

At this stage, $\mathsf{Nov}^{\mathrm{red}}_X$ is only a completed coefficient algebra: its coefficientwise topology does not, without further hypotheses, arise from an adic topology defining a formal scheme $\operatorname{Spf}\,\mathsf{Nov}^{\mathrm{red}}_X$. To pass from this formal algebraic framework to a geometric base space equipped with a genuine tangent bundle (as required for the spectral constructions below), we need an analytic domain on which the structure constants converge. Because complex-analytic convergence is not known for arbitrary $X$, we perform a base change to an auxiliary non-Archimedean field. Over this field, the Gromov--Witten potential converges on a non-Archimedean analytic domain (Lemma~\ref{lem:GW-analyticity}), allowing us to realize the base as a Berkovich analytic space and to exploit its topological properties, such as path connectedness, which we now recall.

To construct the required non-Archimedean base, we work over the metric completion $\mathbf{k}$ of the field of Puiseux series
\begin{equation}\label{eq:puiseux}
\bigcup_{n\ge 1}\overline{\mathbb Q}(\!(T^{1/n})\!).
\end{equation}
For any nonzero Puiseux series $f(T) = \sum_{r\in \mathbb Q} a_r T^r$, its $T$-adic valuation\footnote{Recall that an additive valuation on a field $K$ takes values in $\Gamma\cup\{+\infty\}$ for an ordered abelian group $\Gamma$ (here $\Gamma=\mathbb Q$). Its axioms are (a) $v(a)=+\infty\Leftrightarrow a=0$, (b) $v(ab)=v(a)+v(b)$, and (c) $v(a+b)\ge\min\{v(a),v(b)\}$ (the ultrametric inequality).} $v(f) \in \mathbb Q$ is the minimal rational exponent $r$ for which $a_r \neq 0$. This valuation induces a non-Archimedean absolute value $|f|_{\mathbf{k}} := e^{-v(f)}$, where we fix the base $e$ for convenience so that $|T|_{\mathbf{k}} = e^{-1} \in (0,1)$ and every nonzero scalar $c \in \overline{\mathbb{Q}}^\times$ satisfies $v(c)=0$ and $|c|_{\mathbf{k}} = 1$. Both $v$ and $|\cdot|_{\mathbf{k}}$ extend uniquely to the metric completion $\mathbf{k}$, which therefore has value group $v(\mathbf{k}^\times) = \mathbb{Q}$, absolute value group $|\mathbf{k}^\times| = e^{\mathbb{Q}}$, and residue field $\overline{\mathbb{Q}}$ of characteristic zero. Because the Puiseux series field~\eqref{eq:puiseux} is algebraically closed by the Newton--Puiseux theorem, its completion $\mathbf{k}$ remains algebraically closed by Krasner's lemma.\footnote{Alternatively, \cite{katzarkovpantevyu} allow any algebraically closed non-Archimedean field whose absolute value is trivial on the coefficient field, and suggest the Hahn (Mal'cev--Neumann) field $\overline{\mathbb{Q}}(\!(T^{\mathbb{Q}})\!)$ of formal series with well-ordered $\mathbb{Q}$-support (whereas \cite{cavenaghi2026atomsmeetsymbols} work over the field of Puiseux series). This field contains $\mathbf{k}$, shares the same value group $\mathbb{Q}$ and residue field $\overline{\mathbb{Q}}$, and is moreover spherically complete, whereas $\mathbf{k}$ is not. Since spherical completeness is not needed for our arguments, we work with the completed Puiseux field $\mathbf{k}$.}

In the metric topology induced by $|\cdot|_{\mathbf{k}}$, the affine space $\mathbf{k}^n$ is totally disconnected. To obtain a base space with genuine topological connectedness and a well-behaved sheaf of analytic functions, we work in the category of $\mathbf{k}$-analytic spaces in the sense of Berkovich \cite{Berkovich1990, Temkin2011}. We briefly recall the local models and basic properties of these spaces following \cite{Temkin2011}.

Given real numbers $r_1,\dots,r_n > 0$, the \emph{Tate algebra} $\mathbf{k}\{r_1^{-1}z_1,\ldots, r_n^{-1}z_n\}$ is the commutative Banach $\mathbf{k}$-algebra of power series
\[
\sum_{\underline\nu\in \mathbb Z^n_{\ge 0}}a_{\underline\nu}\,z^{\underline\nu},\qquad a_{\underline\nu}\in\mathbf{k},\quad z^{\underline\nu}:=z_1^{\nu_1}\cdots z_n^{\nu_n},
\]
such that $|a_{\underline\nu}|_{\mathbf{k}}\,r^{\underline\nu}\to 0$ as $|\underline\nu|=\nu_1+\cdots+\nu_n\to\infty$, where $r^{\underline\nu}:=r_1^{\nu_1}\cdots r_n^{\nu_n}$.\footnote{The Banach norm is given by $\bigl\|\sum_{\underline\nu\in\mathbb Z^n_{\ge0}}a_{\underline\nu}z^{\underline\nu}\bigr\|:=\max_{\underline\nu}|a_{\underline\nu}|_{\mathbf{k}}\,r^{\underline\nu}$, where the maximum is attained by the convergence condition.} A \emph{$\mathbf{k}$-affinoid algebra} is a commutative Banach $\mathbf{k}$-algebra $A$ admitting an admissible epimorphism from a Tate algebra $\mathbf{k}\{r_1^{-1}z_1,\ldots, r_n^{-1}z_n\}$; it is called \emph{strictly $\mathbf{k}$-affinoid} if the radii can be chosen in $|\mathbf{k}^\times| = e^{\mathbb{Q}}$. The \emph{affinoid spectrum} $\mathcal M(A)$ of $A$ is the set of bounded multiplicative seminorms $|\cdot|_x\colon A\to\mathbb R_{\ge0}$ extending $|\cdot|_{\mathbf{k}}$, endowed with the coarsest topology making the evaluation map $x\mapsto|f|_x$ continuous for every $f\in A$ \cite[\S2.2.2]{Temkin2011}. A point $x\in \mathcal M(A)$ is called \emph{$\mathbf{k}$-rational} if $|\cdot|_x$ is the evaluation seminorm $f\mapsto|\chi(f)|_{\mathbf{k}}$ induced by a $\mathbf{k}$-algebra homomorphism $\chi\colon A\to\mathbf{k}$. Explicitly, for a presentation $A=\mathbf{k}\{r_1^{-1}z_1,\dots,r_n^{-1}z_n\}/I$, the $\mathbf{k}$-rational points correspond bijectively to tuples $a=(a_1,\dots,a_n)\in\mathbf{k}^n$ with $|a_i|_{\mathbf{k}}\le r_i$ on which all elements of $I$ vanish, via $f\mapsto|f(a)|_{\mathbf{k}}$.

Affinoid spectra serve as the local charts of Berkovich geometry: a \emph{$\mathbf{k}$-analytic space} is constructed by gluing affinoid spectra along affinoid subdomains, and is called \emph{strictly $\mathbf{k}$-analytic} if it can be covered by strictly $\mathbf{k}$-affinoid subdomains (see \cite[\S\S3--5]{Temkin2011} for the general theory). In particular, every finite-type $\mathbf{k}$-scheme $Y$ admits an \emph{analytification} $Y^{\mathrm{an}}$ whose regular functions restrict on each chart to analytic functions. In the sequel, the even formal variables $(q_i, t_a)$ of the previous sections serve as analytic coordinates on such spaces, with $|q_i|_x$ and $|t_a|_x$ denoting their values with respect to the seminorm at a Berkovich point $x$.

Two fundamental properties of $\mathbf{k}$-analytic spaces underpin our constructions:
\begin{enumerate}
\item \emph{Path-connectedness.} Unlike $\mathbf{k}^n$, the analytic affine space $\mathbb A^{n,\mathrm{an}}_{\mathbf{k}}$ and open polydisks are path-connected, and the analytic domains considered below admit path-connected neighborhoods \cite[Exercise~2.3.3.6, Fact~4.3.1.1]{Temkin2011}.
\item \emph{Determination by $\mathbf{k}$-rational points.} The $\mathbf{k}$-rational points of an analytification $Y^{\mathrm{an}}$ coincide with the scheme-theoretic points $Y(\mathbf{k})$ \cite[Fact~5.1.1.3]{Temkin2011}; since $\mathbf{k}$ is algebraically closed, these are exactly the rigid points of $Y^{\mathrm{an}}$. By the affinoid Nullstellensatz, any analytic function on a reduced, strictly $\mathbf{k}$-analytic open domain is uniquely determined by its values at $\mathbf{k}$-rational points.
\end{enumerate}

To define the analytic base for the big quantum product, we partition the index set $I$ of the homogeneous basis $\{\Delta_a\}_{a\in I}$ of $H^*(X,\mathbb Q)$. Recall that $\Delta_0 = \mathbf{1}$ is the unit class and $\Delta_1,\dots,\Delta_\rho$ form an integral basis of $\mathsf{NS}(X)$. We set
\[
I_{\mathrm{ev}}' := \bigl\{\, a \in I \setminus \{0,1,\dots,\rho\} \;\big|\; \deg \Delta_a \text{ is even} \,\bigr\}, \qquad I_{\mathrm{odd}} := \bigl\{\, a \in I \;\big|\; \deg \Delta_a \text{ is odd} \,\bigr\}.
\]

\begin{definition}\label{def:A-manifold} 
For a smooth complex projective variety $X$, the associated \emph{A-model manifold} is the Berkovich $\mathbf{k}$-analytic supermanifold
\[
B_X := U_1\times U_2\times U_{\mathrm{odd}},
\]
whose factors are defined as follows:
\begin{itemize}
\item $U_1$ is the open tube domain over the negated ample cone in the analytic torus $(\mathbb G_{m,\mathbf{k}}^{\mathrm{an}})^\rho$ with Novikov coordinates $q_1,\dots,q_\rho$ dual to $\Delta_1,\dots,\Delta_\rho$:
\[
U_1 := \mathrm{pr}^{-1} \bigl(-\operatorname{Amp}(X)\bigr) \subset (\mathbb G_{m,\mathbf{k}}^{\mathrm{an}})^\rho,\qquad \mathrm{pr}(x) := \bigl(\log|q_1|_x,\dots,\log|q_\rho|_x\bigr),
\]
where $\operatorname{Amp}(X)\subset \mathbb R^\rho$ denotes the open ample cone in $\mathsf{NS}(X)_{\mathbb R} := \mathsf{NS}(X)\otimes_{\mathbb Z}\mathbb R$,
\[
\operatorname{Amp}(X) := \Bigl\{\, (c_1,\dots,c_\rho)\in \mathbb R^\rho \;\Big|\; \sum_{i=1}^\rho c_i \Delta_i \text{ is ample in } \mathsf{NS}(X)_{\mathbb R} \,\Bigr\}.
\]
\item $U_2$ is the product of the analytic affine line $\mathbb{A}^{1,\mathrm{an}}_{\mathbf{k}}$ (with coordinate $t_0$ dual to $\Delta_0=\mathbf 1$) and the open unit polydisk in the vector space
\[
V^{\mathrm{ev}} := \bigoplus_{a\in I_{\mathrm{ev}}'} \mathbf{k}\,\Delta_a \subset H^{\mathrm{even}}(X,\mathbf{k})
\]
with linear coordinates $t_a := \Delta_a^\vee$ ($a\in I_{\mathrm{ev}}'$):
\[
U_2 := \mathbb{A}^{1,\mathrm{an}}_{\mathbf{k}} \times \Bigl\{\, x \in \bigl(V^{\mathrm{ev}}\bigr)^{\mathrm{an}} \;\Big|\; |t_a|_x < 1 \text{ for all } a\in I_{\mathrm{ev}}' \,\Bigr\}.
\]
\item $U_{\mathrm{odd}}$ is the purely odd superspace consisting of a single point equipped with the exterior $\mathbf{k}$-algebra $\mathbf{k}\otimes_{\mathbb{Q}}\Lambda\bigl((t_a)_{a\in I_{\mathrm{odd}}}\bigr)$ generated by the odd coordinates $t_a:= \Delta_a^\vee$.
\end{itemize}
\end{definition}

Because the evaluation maps $x\mapsto |q_i|_x$ and $x\mapsto |t_a|_x$ are continuous in the Berkovich topology and $\operatorname{Amp}(X) \subset \mathbb R^\rho$ is open, the conditions defining $U_1$ and $U_2$ cut out open analytic domains in $(\mathbb G_{m,\mathbf{k}}^{\mathrm{an}})^\rho$ and $\mathbb A^{1,\mathrm{an}}_{\mathbf{k}} \times (V^{\mathrm{ev}})^{\mathrm{an}}$, respectively. Moreover, $B_X$ is path-connected: the torus deformation retracts onto its skeleton $\mathbb R^\rho$ along the fibers of $\mathrm{pr}$. The retraction restricts to $U_1=\mathrm{pr}^{-1}(-\operatorname{Amp}(X))$, whose skeleton is convex. Thus $U_1$ is path-connected, as are the affine line $\mathbb A^{1,\mathrm{an}}_{\mathbf{k}}$ and the open unit polydisk in $(V^{\mathrm{ev}})^{\mathrm{an}}$.

\begin{lemma}\label{lem:rational-even}
The odd coordinates $t_a$ ($a\in I_{\mathrm{odd}}$) are nilpotent sections of $\mathcal O_{B_X}$. Consequently, each $t_a$ ($a\in I_{\mathrm{odd}}$)  vanishes at every $\mathbf{k}$-rational point $b\in B_X(\mathbf{k})$, and the $\mathbf{k}$-rational points of $B_X$ coincide with those of its underlying even analytic space $U_1\times U_2$.
\end{lemma}
\begin{proof}
Because each odd generator satisfies $(t_a)^2 = 0$ in $\mathcal O_{B_X}$ and $\mathbf{k}$ is a field, any $\mathbf{k}$-algebra homomorphism $\chi_b\colon\mathcal O_{B_X,b}\to\mathbf{k}$ corresponding to a $\mathbf{k}$-rational point $b\in B_X(\mathbf{k})$ satisfies $\chi_b(t_a)^2 = 0$ and hence annihilates $t_a$ for all $a\in I_{\mathrm{odd}}$. Every such homomorphism therefore factors uniquely through the quotient by the ideal generated by $\{t_a\}_{a\in I_{\mathrm{odd}}}$, which on each chart is the structure algebra of $U_1\times U_2$.
\end{proof}

By Lemma~\ref{lem:rational-even}, a $\mathbf{k}$-rational point $b\in B_X(\mathbf{k}) = U_1(\mathbf{k})\times U_2(\mathbf{k})$ is uniquely determined by the evaluations of the even coordinates:
\begin{enumerate}
\item a tuple of nonzero scalars $\bigl(q_1(b),\dots,q_\rho(b)\bigr)\in (\mathbf{k}^\times)^\rho$ such that the real divisor class
\[
\omega_b := \sum_{i=1}^\rho v\bigl(q_i(b)\bigr)\Delta_i = -\sum_{i=1}^\rho \bigl(\log |q_i|_b\bigr)\Delta_i \in \mathsf{NS}(X)_{\mathbb R}
\]
lies in the ample cone $\operatorname{Amp}(X)$;
\item an unconstrained scalar $t_0(b)\in \mathbf{k}$; and
\item a tuple of scalars $\bigl(t_a(b)\bigr)_{a\in I_{\mathrm{ev}}'}$ satisfying $|t_a(b)|_{\mathbf{k}} < 1$ for all $a\in I_{\mathrm{ev}}'$.
\end{enumerate}
For any curve class $\beta \in \mathsf{NE}(X,\mathbb Z)$, evaluating the monomial $q^\beta$ at $b$ yields
\[
q^\beta(b) := \prod_{i=1}^\rho q_i(b)^{\langle \beta, \Delta_i\rangle} \in \mathbf{k}^\times.
\]
This assignment defines a monoid homomorphism $\phi_q\colon \mathsf{NE}(X,\mathbb Z)\to \mathbf{k}^\times$, $\beta\mapsto q^\beta(b)$, with $\phi_q(0)=1$. Because $\omega_b\in \operatorname{Amp}(X)$ is ample, Kleiman's criterion ensures that $\langle \beta, \omega_b\rangle > 0$ for every nonzero effective curve class $\beta\in \mathsf{NE}(X,\mathbb Z)\setminus\{0\}$, and hence
\[
\bigl|q^\beta(b)\bigr|_{\mathbf{k}} = \exp\bigl(-\langle \beta, \omega_b\rangle\bigr) < 1.
\]

\begin{lemma}[{\cite[Lemma~3.29]{katzarkovpantevyu}}]
\label{lem:GW-analyticity}
Let $\Phi^{\mathrm{red}}(q,t)$ denote the series obtained by setting the divisor coordinates $t_1,\dots,t_\rho$ equal to zero in the Gromov--Witten potential\footnote{All products and multilinear extensions use the Koszul convention fixed in the definition of $\Phi_X$. In particular, the odd coordinates are not treated as ordinary commuting variables.}:
\[
  \mathbf t_{\mathrm{red}}
  :=
  \sum_{a\notin\{1,\ldots,\rho\}}
  t_a\otimes\Delta_a,
\]
\[
  \Phi^{\mathrm{red}}(q,t)
  :=
  \frac{1}{3!}
  \int_X
  \mathbf t_{\mathrm{red}}^{\cup3}
  +
  \sum_{\substack{
    \beta\in\mathsf{NE}(X,\mathbb Z)\\
    \beta\neq0
  }}
  \sum_{n\ge0}
  \frac{q^\beta}{n!}
  \left\langle
    \underbrace{
      \mathbf t_{\mathrm{red}},
      \ldots,
      \mathbf t_{\mathrm{red}}
    }_{n}
  \right\rangle_{n,\beta},
\]
where unstable degree-zero terms ($n<3$ and $\beta=0$) are set to zero by convention. Then both $\Phi^{\mathrm{red}}(q,t)$ and its positive-curve-degree part $\Phi^{\mathrm{red}}_{\mathrm q}(q,t)$ (the sum over $\beta\neq 0$) converge to $\mathbf{k}$-analytic superfunctions on $B_X$, i.e., global sections of $\mathcal O_{B_X}$, and the same holds for all of their iterated coordinate derivatives.
\end{lemma}

\begin{example}
\label{ex:P2-A-model}
For $X=\mathbb{P}^2$ with the basis $\Delta_0=\mathbf{1}$, $\Delta_1=H$, and $\Delta_2=P$ of Example~\ref{ex:P2-detailed}, the N\'{e}ron--Severi lattice $\mathsf{NS}(\mathbb{P}^2)$ has rank $\rho=1$ and is generated by the hyperplane class $H$. Since every ample class is of the form $c H$ with $c>0$, the ample cone $\operatorname{Amp}(\mathbb P^2)\subset \mathsf{NS}(\mathbb P^2)_{\mathbb R}\cong \mathbb R$ is identified with $\mathbb{R}_{>0}$. The factor $U_1\subset \mathbb{G}_{m,\mathbf{k}}^{\mathrm{an}}$ is therefore the punctured open unit disk
\[
U_1 = \bigl\{\, x\in \mathbb{G}_{m,\mathbf{k}}^{\mathrm{an}} \;\big|\; 0 < |q|_x < 1 \,\bigr\}.
\]
Among the remaining basis classes, $\Delta_0=\mathbf 1$ carries the coordinate $t_0$ on $\mathbb{A}^{1,\mathrm{an}}_{\mathbf{k}}$, while $\Delta_2=P\in H^4(\mathbb P^2,\mathbb Z)$ spans the one-dimensional space $V^{\mathrm{ev}}=\mathbf{k}\,\Delta_2$ with coordinate $t_2$. Hence
\[
U_2 = \mathbb{A}^{1,\mathrm{an}}_{\mathbf{k}} \times \bigl\{\, x\in \mathbb{A}^{1,\mathrm{an}}_{\mathbf{k}} \;\big|\; |t_2|_x < 1 \,\bigr\}
\]
is the product of the analytic affine line and the open unit disk. Because $H^{\mathrm{odd}}(\mathbb P^2,\mathbb Q)=0$, the odd factor $U_{\mathrm{odd}}$ is a reduced point, so $B_{\mathbb P^2} = U_1\times U_2$, with $\mathbf{k}$-rational points
\[
B_{\mathbb P^2}(\mathbf{k}) = \bigl\{\, (q,t_0,t_2)\in \mathbf{k}^\times\times \mathbf{k}^2 \;\big|\; 0 < |q|_{\mathbf{k}} < 1,\ |t_2|_{\mathbf{k}} < 1 \,\bigr\}.
\]
Unlike the complex-analytic setting of Section~\ref{sec:quantum-as-tangent}, where convergence of the potential required shrinking $|t_2|$ depending on $|q|$, all rational coefficients $N_d/(3d-1)!\in \mathbb Q^\times$ have non-Archimedean absolute value $1$, so Lemma~\ref{lem:GW-analyticity} guarantees convergence on the entire product domain $B_{\mathbb P^2}$.
\end{example}

\ 

To describe the tangent bundle of $B_X$, set
\[
n_{\mathrm{ev}} := \dim_{\mathbb{Q}}H^{\mathrm{even}}(X,\mathbb{Q}),\qquad n_{\mathrm{odd}} := \dim_{\mathbb{Q}}H^{\mathrm{odd}}(X,\mathbb{Q}),\qquad D := n_{\mathrm{ev}}+n_{\mathrm{odd}}.
\]
The underlying even analytic space $B_X^{\mathrm{red}}:= U_1\times U_2$ is an open analytic domain in the analytification of the smooth $\mathbf{k}$-scheme $\mathbb{G}_{m,\mathbf{k}}^{\rho}\times \mathbb{A}^{1}_{\mathbf{k}}\times V^{\mathrm{ev}}$, and is therefore a smooth strictly $\mathbf{k}$-analytic space of dimension $n_{\mathrm{ev}}$ \cite[\S3]{Berkovich1993}. Adjoining the odd coordinates $t_a$ ($a\in I_{\mathrm{odd}}$) endows $B_X$ with the structure sheaf
\[
\mathcal{O}_{B_X} = \mathcal{O}_{B_X^{\mathrm{red}}}\otimes_{\mathbf{k}}\Lambda\bigl((t_a)_{a\in I_{\mathrm{odd}}}\bigr),
\]
making $B_X$ a smooth $\mathbf{k}$-analytic supermanifold of super-dimension $n_{\mathrm{ev}}|n_{\mathrm{odd}}$.

Because the tangent sheaf of the ambient algebraic variety $\mathbb{G}_{m,\mathbf{k}}^{\rho}\times \mathbb{A}^{1}_{\mathbf{k}}\times V^{\mathrm{ev}}$ is globally trivialized by the logarithmic and linear derivations $\{q_i\partial_{q_i}\}_{i=1}^\rho\cup\{\partial_{t_a}\}_{a\in \{0\}\cup I_{\mathrm{ev}}'}$, its analytification restricts on the open domain $B_X^{\mathrm{red}}$ to a globally free even tangent sheaf $T_{B_X^{\mathrm{red}}}$ of rank $n_{\mathrm{ev}}$ \cite[\S3.5]{Berkovich1993}. Adjoining the odd derivations $\{\partial_{t_a}\}_{a\in I_{\mathrm{odd}}}$ yields a globally free tangent sheaf $T_{B_X}$ of super-rank $n_{\mathrm{ev}}|n_{\mathrm{odd}}$, equipped with the canonical global trivialization
\begin{equation}\label{eq:tangent-trivialization}
H^*(X,\mathbf{k})\otimes_{\mathbf{k}}\mathcal O_{B_X} \stackrel{\sim}{\longrightarrow} T_{B_X},\qquad \Delta_a \longmapsto D_a := \begin{cases} q_i\partial_{q_i} & \text{if } a=i\in\{1,\dots,\rho\}, \\ \partial_{t_a} & \text{if } a\in I\setminus\{1,\dots,\rho\}. \end{cases}
\end{equation}
At any $\mathbf{k}$-rational point $b\in B_X(\mathbf{k})$, the completed analytic local ring $\widehat{\mathcal{O}}_{B_X^{\mathrm{red}},b}$ coincides with that of the ambient algebraic scheme, so the fiber $T_b B_X$ is canonically identified with the classical super-tangent space $H^*(X,\mathbf{k})$. Moreover, expanding any analytic section of a tensor bundle of $T_{B_X}$ in the frame $\{D_a\}_{a\in I}$ and the monomial basis of $\Lambda\bigl((t_a)_{a\in I_{\mathrm{odd}}}\bigr)$ expresses its coefficients as analytic functions on the reduced strictly $\mathbf{k}$-analytic space $B_X^{\mathrm{red}}$, which are uniquely determined by their values at $\mathbf{k}$-rational points.

We now obtain the global analytic realization of the big quantum product on $T_{B_X}$. Note that setting $t_1=\dots=t_\rho=0$ in $\Phi^{\mathrm{red}}$ drops the divisor variables from the degree-zero cubic terms; on the torus $U_1$, where $\log q_i$ is not defined as a single-valued function, the degree-zero contribution to the third derivatives is recorded directly by the classical cup product.

\begin{lemma}\label{lem:quantum-analytic-product}
For $a,b,c\in I$, define the analytic superfunctions $C_{abc}\in \mathcal O(B_X)$ by
\[
C_{abc}(q,t) := \int_X\Delta_a\cup\Delta_b\cup\Delta_c + D_aD_bD_c\Phi^{\mathrm{red}}_{\mathrm q}(q,t),
\]
where $\{D_a\}_{a\in I}$ is the frame~\eqref{eq:tangent-trivialization}. Under the trivialization $T_{B_X}\cong H^\ast(X,\mathbf{k})\otimes_{\mathbf{k}}\mathcal O_{B_X}$, raising the third index via the inverse Poincar\'{e} pairing $\eta^{dc}$ defines a global analytic section of the graded-symmetric tensor bundle,
\[
\star\in\Gamma\bigl(B_X,\mathrm{Sym}^2 T_{B_X}^{\ast}\otimes T_{B_X}\bigr),
\qquad D_a \star D_b = \sum_{c,d\in I} C_{abd}(q,t)\eta^{dc} D_c,
\]
following the graded contraction convention of Equation~\eqref{eq:big-product}. This section endows $T_{B_X}$ with the big quantum product: a graded-commutative, associative, unital $\mathcal O_{B_X}$-bilinear multiplication with unit $D_0=\partial_{t_0}$, with respect to which the constant Poincar\'{e} pairing $\eta$ is Frobenius:
\[
\eta(u\star v,w)=\eta(u,v\star w).
\]
\end{lemma}

\begin{proof}
By Lemma~\ref{lem:GW-analyticity}, $\Phi^{\mathrm{red}}_{\mathrm q}$ and its third derivatives $D_aD_bD_c\Phi^{\mathrm{red}}_{\mathrm q}$ belong to $\mathcal O(B_X)$, so $C_{abc}$ and $\star$ are global analytic sections. For each nonzero curve class $\beta\in\mathsf{NE}(X,\mathbb Z)\setminus\{0\}$, the logarithmic derivation $D_i = q_i\partial_{q_i}$ ($1\le i\le \rho$) multiplies $q^\beta$ by $\langle\beta,\Delta_i\rangle$, which by the Divisor Axiom~(A5) coincides with the factor produced by differentiating the unreduced potential with respect to $t_i$ and applying the homomorphism~\eqref{eq:subring}. For $a\notin\{1,\dots,\rho\}$, $D_a = \partial_{t_a}$ differentiates with respect to $t_a$ directly. Adding the degree-zero triple intersection $\int_X \Delta_a\cup\Delta_b\cup\Delta_c$ therefore recovers the image of the structure constants of Equation~\eqref{eq:big-product} in $\mathsf{Nov}^{\mathrm{red}}_X$.

Finally, graded-commutativity and the Frobenius property follow from the graded symmetry of $C_{abc}$, the unit property of $D_0=\partial_{t_0}$ follows from the Fundamental Class Axiom~(A4), and associativity follows from the WDVV equations. Because these identities hold formally in $\mathsf{Nov}^{\mathrm{red}}_X$ and the series defining $C_{abc}$ converge in $\mathcal O(B_X)$ coefficientwise in the odd variables $t_a$, they hold as identities of global analytic sections on $B_X$.
\end{proof}

With the big quantum product realized as a global analytic section on $B_X$, we can formulate its homogeneity in terms of a global analytic vector field on $B_X$.

\ 

Historically, \emph{Frobenius manifolds} were introduced by Dubrovin as the geometric form of two-dimensional topological field theory \cite{Dubrovin1999}, with antecedents in K.~Saito's flat structures in singularity theory \cite{SaitoPrimitiveForms1983}, and quantum cohomology is a central source of examples \cite{Kontsevich1994}. They are manifolds equipped with an affine structure, a compatible flat metric, and a potential whose third covariant derivatives (after raising one index via the metric) define an associative, commutative, unital product on the tangent bundle. In our setting, we work directly with the quantum product on the tangent bundle $T_{B_X}$, which in the formal neighborhood of any $\mathbf{k}$-rational point is the third derivative of a potential defined up to a polynomial of degree at most two.

C.~Hertling and Yu.~I.~Manin \cite{Hertling-Manin} weakened the notion of a Frobenius manifold by discarding the flat metric and affine structure, retaining only a tangent-bundle multiplication
\[
\star\in \Gamma\bigl(M,\mathrm{Sym}^2 T_M^*\otimes T_M\bigr)
\]
subject to an integrability condition satisfied by the quantum product; they termed the resulting structure an \emph{$F$-manifold}. More recently, Katzarkov, Kontsevich, Pantev, and Yu \cite{katzarkovpantevyu} introduced the notion of an \emph{$F$-bundle}, which we discuss in Section~\ref{sec:f-bundles}. The underlying $F$-manifold $(T_{\mathcal B},\circ)$ of a maximal $F$-bundle carries an intrinsic Euler vector field $\mathsf{Eu}^F$ satisfying $\mathrm{Lie}_{\,\mathsf{Eu}^F}(\circ)=-\circ$. For the A-model, Section~\ref{sec:a-model} gives the sign dictionary $\circ=-\star$ and $\mathsf{Eu}^F=-\mathsf{Eu}$ (coming from $\mu_b(\xi)=-(\xi\star_b\cdot)$ in the connection variable $u$, Dubrovin's variable being $z=-u$), so that, in terms of the quantum product and the Euler field $\mathsf{Eu}$ used in this section, the homogeneity identity reads
\[
\mathrm{Lie}_{\,\mathsf{Eu}}(\star)=\star.
\]
For the present section, we do not need the Hertling--Manin integrability identity and work instead with the following structure.

\begin{definition}\label{def:pre-F-manifold}
A \emph{pre-$F$-manifold with Euler vector field} is a smooth $\mathbf{k}$-analytic supermanifold $M$ equipped with an even global section $\star\in\Gamma(M,\mathrm{Sym}^2 T_M^{\ast}\otimes T_M)$ and an even global vector field $\mathsf{Eu}\in\Gamma(M, T_M)$ such that:
\begin{enumerate}
\item $\star$ defines an associative, graded-commutative, unital $\mathcal O_M$-bilinear product on $T_M$; and
\item $\mathrm{Lie}_{\,\mathsf{Eu}}(\star)=\star$.
\end{enumerate}
An \emph{isomorphism of pre-$F$-manifolds with Euler vector field} is an isomorphism $\Psi\colon M_1\xrightarrow{\sim} M_2$ of smooth $\mathbf{k}$-analytic supermanifolds whose tangent map $d\Psi\colon T_{M_1}\xrightarrow{\sim} \Psi^* T_{M_2}$ intertwines the products and the Euler vector fields:
\[
d\Psi(\xi\star_{M_1}\zeta) = d\Psi(\xi)\star_{M_2} d\Psi(\zeta),\qquad d\Psi(\mathsf{Eu}_{M_1}) = \mathsf{Eu}_{M_2}\circ \Psi,
\]
for all local sections $\xi,\zeta$ of $T_{M_1}$.
\end{definition}

In Gromov--Witten theory, expanding the first Chern class $c_1(T_X) = \sum_{i=1}^\rho c^i \Delta_i$ in the N\'{e}ron--Severi basis $\Delta_1,\dots,\Delta_\rho$, the \emph{Euler vector field} on $B_X$ is the even global analytic vector field $\mathsf{Eu}\in\Gamma(B_X,T_{B_X})$ defined in the frame~\eqref{eq:tangent-trivialization} by
\begin{equation}\label{eq:Euler-global}
\mathsf{Eu} := c_1(T_X) + \sum_{\substack{a\in I\setminus\{1,\dots,\rho\}\\ \deg \Delta_a\neq 2}} \left( \frac{2 - \deg \Delta_a}{2} \right) t_a D_a = \sum_{i=1}^\rho c^i q_i\partial_{q_i} + \sum_{\substack{a\in I\setminus\{1,\dots,\rho\}\\ \deg \Delta_a\neq 2}} \left( \frac{2 - \deg \Delta_a}{2} \right) t_a \partial_{t_a}.
\end{equation}
At any $\mathbf{k}$-rational point $b\in B_X(\mathbf{k})$, where the odd coordinates vanish by Lemma~\ref{lem:rational-even}, $\mathsf{Eu}$ evaluates to
\[
\mathsf{Eu}_b = c_1(T_X) + \sum_{\substack{a\in \{0\}\cup I_{\mathrm{ev}}'\\ \deg \Delta_a\neq 2}} \left( \frac{2 - \deg \Delta_a}{2} \right) t_a(b) \Delta_a \;\in\; H^{\mathrm{even}}(X,\mathbf{k}) \subset H^*(X,\mathbf{k})\cong T_{b}B_X.
\]
Notice that the tube domain $U_1$ of Definition~\ref{def:A-manifold} embeds into $B_X$ as the purely even submanifold $B_{X,\mathrm{small}}\subset B_X$ of dimension $\rho$ cut out by $t_a=0$ for all $a\notin\{1,\dots,\rho\}$, which parameterizes the small quantum product. Along $B_{X,\mathrm{small}}$, the Euler vector field restricts to $\sum_{i=1}^\rho c^i q_i\partial_{q_i}$, evaluating to $c_1(T_X)\in H^*(X,\mathbf{k})\cong T_b B_X$ at every $b\in B_{X,\mathrm{small}}(\mathbf{k})$.

Endowed with $\star$ and $\mathsf{Eu}$, the A-model manifold $B_X$ is a pre-$F$-manifold with Euler vector field. Indeed, $\mathsf{Eu}$ acts on the coordinates with weights equal to half of their cohomological degrees ($\deg q^\beta = 2\langle\beta, c_1(T_X)\rangle$ and $\deg t_a = 2-\deg\Delta_a$):
\[
\mathsf{Eu}(q^\beta) = \langle \beta, c_1(T_X)\rangle q^\beta,\qquad \mathsf{Eu}(t_a) = \left(1-\frac{\deg\Delta_a}{2}\right) t_a,\qquad [\mathsf{Eu}, D_a] = \left(\frac{\deg\Delta_a}{2}-1\right)D_a.
\]
By the Divisor Axiom and the dimensional constraint for Gromov--Witten invariants, $\mathsf{Eu}(\Phi^{\mathrm{red}}_{\mathrm{q}}) = (3-\dim_{\mathbb C} X)\Phi^{\mathrm{red}}_{\mathrm{q}}$, which implies $\mathsf{Eu}(\star_{ab}{}^c) = \frac{1}{2}(\deg\Delta_a + \deg\Delta_b - \deg\Delta_c)\star_{ab}{}^c$ and hence $\mathrm{Lie}_{\,\mathsf{Eu}}(\star)=\star$. For example, on $\mathbb P^2$ we have $c_1(T_{\mathbb P^2}) = 3H$, so $\mathsf{Eu} = 3q\partial_q + t_0\partial_{t_0} - t_2\partial_{t_2}$.

Combining Section~\ref{sec:disjoint-union} with Definition~\ref{def:A-manifold} and the construction above, for a finite disjoint union $Y=\bigsqcup_{i=1}^{m}Y_i$ of smooth projective varieties the A-model manifold is the product
\[
B_{Y} = \prod_{i=1}^{m}B_{Y_i},
\]
where, for disconnected $Y$, the unconstrained affine factor of $U_2$ in Definition~\ref{def:A-manifold} is understood to be the whole analytic space $\bigl(H^0(Y,\mathbf k)\bigr)^{\mathrm{an}}\cong\mathbb A^{m,\mathrm{an}}_{\mathbf k}$ (as in \cite{katzarkovpantevyu}) rather than the single line dual to $\mathbf 1_Y$,
equipped with the direct-sum product $\star_Y = \bigoplus_{i=1}^m \star_{Y_i}$ and Euler vector field $\mathsf{Eu}_Y = \bigoplus_{i=1}^m \mathsf{Eu}_{Y_i}$. The language of pre-$F$-manifolds allows us to state cleanly how the quantum cohomology of a projective bundle (H.~Iritani and Y.~Koto, Section~\ref{sec:Quantum-Leray-Hirsch}) and of a blowup (H.~Iritani, Section~\ref{sec:blowupQC}) decomposes locally into products of A-model manifolds of the base and center.

\subsection{Quantum Leray--Hirsch theorem}
\label{sec:Quantum-Leray-Hirsch}

Let $\pi\colon P=\mathbb{P}(V)\to X$ be the projective bundle of one-dimensional subspaces of a vector bundle $V\to X$ of rank $r\ge2$, with tautological subbundle $\mathcal O_P(-1)\subset\pi^{\ast}V$ and relative hyperplane class $h:= c_1(\mathcal{O}_P(1))\in H^2(P,\mathbb Q)$. The classical Leray--Hirsch theorem provides a graded ring isomorphism
\begin{equation}\label{eq:Leray--Hirsch-classical}
H^{\ast}(P,\mathbb{Q}) \cong H^{\ast}(X,\mathbb{Q})[p]\big/ \bigl\langle p^r + c_1(V)p^{r-1}+\cdots+c_r(V)\bigr\rangle,\qquad p\longmapsto h,
\end{equation}
where $c_i(V)\in H^{2i}(X,\mathbb Q)$ are the Chern classes of $V$ (identified with their pullbacks $\pi^* c_i(V)$). Equivalently, cup product with powers of $h$ induces a canonical isomorphism of $\mathbb Z$-graded vector spaces
\[
\bigoplus_{i=0}^{r-1}H^{\ast}(X,\mathbb{Q})[-2i]\stackrel{\sim}{\longrightarrow} H^{\ast}(P,\mathbb{Q}),\qquad (\alpha_0,\dots,\alpha_{r-1})\longmapsto \sum_{i=0}^{r-1} \pi^*\alpha_i \cup h^i.
\]

As a first step toward the full quantum geometry of $P$, we define the \emph{small vertical quantum cohomology ring} $QH^{\ast}_{\mathrm{sv}}(P)$ by retaining only effective curve classes in $P$ contracted by $\pi$. Because $\mathsf{NE}(X,\mathbb Z)$ is strictly convex, the classes $\beta\in\mathsf{NE}(P,\mathbb Z)$ satisfying $\pi_*\beta = 0$ form an extremal ray $\mathbb Z_{\ge 0}[\mathbb P^1_{\mathrm{vert}}]$ generated by the class $[\mathbb P^1_{\mathrm{vert}}]$ of a line in a fiber of $\pi$, on which $\int_{[\mathbb P^1_{\mathrm{vert}}]} h = 1$. The assignment
\[
\mathcal{N}_P \longrightarrow \mathbb Q[[q_{\mathrm {vert}}]],\qquad q^\beta\longmapsto \begin{cases} 0 & \text{if }\pi_*\beta\ne 0,\\ q_{\mathrm{vert}}^d & \text{if }\beta=d[\mathbb P^1_{\mathrm {vert}}]\ (d\ge 0),\end{cases}
\]
is therefore a well-defined ring homomorphism, and we define $QH^{\ast}_{\mathrm{sv}}(P)$ from the small quantum cohomology $QH^{\ast}_{\mathrm{small}}(P)$ by the base change\footnote{Similarly, the classical cohomology ring is recovered from $QH^{\ast}_{\mathrm{small}}(P)$ by sending $q^\beta\mapsto 0$ for all $\beta\neq 0$.}
\[
QH^{\ast}_{\mathrm{sv}}(P) := \mathbb Q[[q_{\mathrm {vert}}]]\otimes_{\mathcal{N}_P} QH^{\ast}_{\mathrm{small}}(P).
\]
As a $\mathbb Q[[q_{\mathrm {vert}}]]$-module, $QH^{\ast}_{\mathrm{sv}}(P)$ is canonically identified with $H^*(P,\mathbb Q)\otimes_{\mathbb Q} \mathbb Q[[q_{\mathrm {vert}}]]$.

For every class $\alpha\in H^*(X,\mathbb Q)$, small vertical quantum multiplication by $\pi^*\alpha$ in $QH^{\ast}_{\mathrm{sv}}(P)$ coincides with the classical cup product. Indeed, any stable map $f\colon C \to P$ of class $\beta = d[\mathbb P^1_{\mathrm{vert}}]$ is contracted to a point by $\pi\colon P \to X$, so the evaluation map $\mathrm{ev} \colon \overline{\mathcal{M}}_{0,3}(P, \beta) \to P^{\times 3}$ factors through the fiber product $P\times_X P\times_X P \subset P^{\times 3}$. Consequently, the pullbacks $\mathrm{ev}_i^{\ast}\pi^{\ast}\alpha$ ($i=1,2,3$) coincide on $\overline{\mathcal{M}}_{0,3}(P, \beta)$, and hence
\[
\langle\pi^{\ast}\alpha,\gamma,\delta\rangle_{3,\beta} = \langle\mathbf 1,\pi^{\ast}\alpha\cup\gamma,\delta\rangle_{3,\beta} = 0\qquad (\beta = d[\mathbb P^1_{\mathrm{vert}}],\ d\ge 1)
\]
by the Fundamental Class Axiom~(A4). Thus $QH^{\ast}_{\mathrm{sv}}(P)$ is an $H^*(X,\mathbb Q)[[q_{\mathrm {vert}}]]$-algebra, free of rank $r$ with basis $1,h,\dots,h^{r-1}$ as an $H^*(X,\mathbb Q)[[q_{\mathrm {vert}}]]$-module:
\[
QH^{\ast}_{\mathrm{sv}}(P) = \bigoplus_{i=0}^{r-1}H^*(X,\mathbb Q)[[q_{\mathrm {vert}}]]\cdot h^i.
\]

To determine the ring structure of $QH^{\ast}_{\mathrm{sv}}(P)$, it therefore suffices to compute the operator of small vertical quantum multiplication by $h$ on the basis $1,h,\dots,h^{r-1}$. The degree-zero ($d=0$) contribution is the classical cup product~\eqref{eq:Leray--Hirsch-classical}:
\begin{equation}\label{eq:classic-relation}
h^0\longmapsto h^1,\quad h^1\longmapsto h^2,\quad \dots,\quad h^{r-2}\longmapsto h^{r-1},\quad h^{r-1}\longmapsto -\sum_{i=1}^r c_i(V)\cup h^{r-i}.
\end{equation}
For the contribution of vertical curves of class $\beta=d[\mathbb P^1_{\mathrm{vert}}]$ ($d\ge 1$), the Divisor Axiom~(A5) implies that the coefficient of $q_{\mathrm{vert}}^d$ in $h\star_{\mathrm{sv}} h^k$ is given by $d$ times the action of the two-point correspondence $(\mathrm{ev}_1,\mathrm{ev}_2)_*[\overline{\mathcal M}_{0,2}(P,\beta)]^{\mathrm{vir}} \in H_*(P^{\times 2}, \mathbb{Q})$. From the relative Euler sequence, $c_1(T_{P/X}) = rh + \pi^* c_1(V)$, so $\int_{[\mathbb P^1_{\mathrm{vert}}]} c_1(T_P) = r$ and $q_{\mathrm{vert}}$ has cohomological degree $2r$. By the dimensional constraint, the coefficient of $q_{\mathrm{vert}}^d$ in $h \star_{\mathrm{sv}} h^k$ has cohomological degree $2k+2-2rd$. For $0\le k \le r-2$ and $d \ge 1$, as well as for $k = r-1$ and $d \ge 2$, we have $2k+2-2rd < 0$, so all such quantum corrections vanish. 

In the remaining case $k=r-1$ and $d=1$, the moduli space $\overline{\mathcal M}_{0,2}(P,[\mathbb P^1_{\mathrm{vert}}])$ is unobstructed of the expected dimension, and the evaluation map
\[
(\mathrm{ev}_1,\mathrm{ev}_2)\colon \overline{\mathcal M}_{0,2}(P,[\mathbb P^1_{\mathrm{vert}}]) \longrightarrow P\times_X P
\]
is birational, since two distinct points in the same projective fiber $\mathbb P(V_x)$ span a unique line. Thus $(\mathrm{ev}_1,\mathrm{ev}_2)_*[\overline{\mathcal M}_{0,2}(P,[\mathbb P^1_{\mathrm{vert}}])]^{\mathrm{vir}} = [P\times_X P]$. Because $\pi_* (h^{r-1}) = \mathbf{1}_X$, base change in the Cartesian square for $P\times_X P\to X$ sends $h^{r-1}$ to $\pi^*\pi_*(h^{r-1}) = \mathbf{1}_P = h^0$, so the quantum correction to multiplication by $h$ acts by
\begin{equation}\label{eq:quantum-relation}
h^0\longmapsto 0,\quad h^1\longmapsto 0,\quad \dots,\quad h^{r-2}\longmapsto 0,\quad h^{r-1}\longmapsto q_{\mathrm {vert}} h^0.
\end{equation}
Summing~\eqref{eq:classic-relation} and~\eqref{eq:quantum-relation} yields the small vertical quantum Leray--Hirsch isomorphism of $H^*(X,\mathbb Q)[[q_{\mathrm{vert}}]]$-algebras:
\begin{equation}\label{eq:small-q-l-h}
QH^{\ast}_{\mathrm{sv}}(P)\;\cong\;
H^\ast(X,\mathbb Q)[[q_{\mathrm{vert}}]][p]\big/
\bigl\langle p^r + c_1(V)p^{r-1}+\cdots+c_r(V)-q_{\mathrm{vert}}\bigr\rangle.
\end{equation}

After inverting $q_{\mathrm{vert}}$ and passing to a suitable splitting field, this defining polynomial reduces modulo the nilpotent ideal $H^{>0}(X)$ to $p^r-q_{\mathrm{vert}}$, which has $r$ simple roots in characteristic zero. By Hensel's lemma these roots lift to $QH^{\ast}_{\mathrm{sv}}(P)$, splitting the small vertical algebra into $r$ factors of rank $\dim H^{\ast}(X)$. Extending this splitting to the full big quantum cohomology and its meromorphic connection is the content of the quantum Leray--Hirsch theorem: Iritani and Koto \cite{iritani2024quantumcohomologyprojectivebundles} establish the formal decomposition incorporating all curve classes $\beta\in\mathsf{NE}(P,\mathbb Z)$, and Katzarkov, Kontsevich, Pantev, and Yu \cite[Theorem~4.11]{katzarkovpantevyu} prove that it converges on non-Archimedean analytic domains to an isomorphism of A-model $F$-bundles. Passing to the underlying pre-$F$-manifolds yields the following statement.

\begin{theorem}[{\cite{iritani2024quantumcohomologyprojectivebundles,katzarkovpantevyu}}]
\label{thm:quantum-LH-existence}
Let $X$ be a smooth complex projective variety and let $\pi\colon P=\mathbb P(V)\to X$ be the projective bundle of one-dimensional subspaces of a vector bundle $V\to X$ of rank $r\ge2$. Let $X^{\sqcup r}$ denote the disjoint union of $r$ copies of $X$, with Berkovich A-model manifold $B_{X^{\sqcup r}}=(B_X)^{\times r}$ over $\mathbf{k}$. Then there exist nonempty path-connected open analytic domains $U_P\subseteq B_P$ and $U_{X^{\sqcup r}}\subseteq B_{X^{\sqcup r}}$ and an isomorphism of pre-$F$-manifolds with Euler vector field over $\mathbf{k}$,
\[
\Psi\colon\;U_P\;\xrightarrow{\ \sim\ }\;U_{X^{\sqcup r}}.
\]
On $\mathbf{k}$-rational points, $\Psi$ restricts to a bijection $U_P(\mathbf{k})\xrightarrow{\sim}U_{X^{\sqcup r}}(\mathbf{k})$ such that, at each $b\in U_P(\mathbf{k})$, the tangent map $d\Psi_b$ is an isomorphism of unital $\mathbf{k}$-algebras
\[
(T_b B_P,\star_P)\;\xrightarrow{\ \sim\ }\;\bigl(T_{\Psi(b)}B_{X^{\sqcup r}},\star_{X^{\sqcup r}}\bigr)
\]
sending $\mathsf{Eu}_P(b)$ to $\mathsf{Eu}_{X^{\sqcup r}}(\Psi(b))$.
\end{theorem}

\begin{remark}
The analytic convergence of $\Psi$ on the domains $U_P$ and $U_{X^{\sqcup r}}$ follows from \cite[Theorem~4.11]{katzarkovpantevyu}, which promotes the formal decomposition of Iritani and Koto \cite{iritani2024quantumcohomologyprojectivebundles} to Berkovich analytic spaces. We return to the explicit construction of these domains in Section~\ref{sec:quantum-Leray--Hirsch-A-model}.
\end{remark}

\subsection{Quantum cohomology of a blowup}
\label{sec:blowupQC}

Let $X$ be a smooth complex projective variety and let $Z \subset X$ be a smooth closed subvariety of codimension $r \geq 2$. Let $\pi \colon \widetilde{X} = \mathrm{Bl}_Z X \to X$ be the blowup of $X$ along $Z$, with exceptional divisor $j \colon E \hookrightarrow \widetilde{X}$. Identifying $E \cong \mathbb{P}(N_{Z/X})$ with the projective bundle of the normal bundle $N_{Z/X}\to Z$ and denoting by $h := c_1(\mathcal O_E(1))\in H^2(E,\mathbb Q)$ its relative hyperplane class, the classical blowup formula \cite[Theorem~7.31]{Voisin_2002} gives a direct-sum decomposition of graded vector spaces
\begin{equation}\label{eq:classical-dec-blowup}
H^*(\widetilde{X}, \mathbb{Q}) \cong \pi^* H^*(X, \mathbb{Q}) \oplus \bigoplus_{i=1}^{r-1} j_* \bigl(\pi|_E^* H^*(Z, \mathbb{Q}) \cup h^{i-1}\bigr),
\end{equation}
in which $\pi^* H^*(X,\mathbb{Q})$ is orthogonal to the exceptional summands with respect to the Poincar\'{e} pairing on $\widetilde X$ (whereas the exceptional summands need not be mutually orthogonal).

In the quantum setting, Iritani \cite{iritani2023quantumcohomologyblowups} established a formal decomposition of the quantum $D$-module of $\widetilde X$ into that of $X$ and $r-1$ copies of that of $Z$. By \cite[Theorem~4.5]{katzarkovpantevyu}, this formal decomposition admits a non-Archimedean analytic realization on suitable A-model domains. Passing from maximal $F$-bundles to their underlying pre-$F$-manifolds yields the blowup counterpart of Theorem~\ref{thm:quantum-LH-existence}.

\begin{theorem}[{\cite{iritani2023quantumcohomologyblowups,katzarkovpantevyu}}]
\label{thm:blowup-existence}
Let $X$ be a smooth complex projective variety and let $Z\subset X$ be a smooth closed subvariety of codimension $r\ge 2$, with blowup $\pi\colon\widetilde X=\mathrm{Bl}_Z X\to X$. Set $X' := X\sqcup Z^{\sqcup(r-1)}$, with Berkovich A-model manifold $B_{X'} = B_X\times (B_Z)^{\times(r-1)}$ over $\mathbf{k}$. Then there exist nonempty path-connected open analytic domains $U_{\widetilde X}\subseteq B_{\widetilde X}$ and $U_{X'}\subseteq B_{X'}$ and an isomorphism of pre-$F$-manifolds with Euler vector field over $\mathbf{k}$,
\[
\Psi\colon\;U_{\widetilde X}\;\xrightarrow{\ \sim\ }\;U_{X'}.
\]
On $\mathbf{k}$-rational points, $\Psi$ restricts to a bijection $U_{\widetilde X}(\mathbf{k})\xrightarrow{\sim}U_{X'}(\mathbf{k})$ such that, at each $b\in U_{\widetilde X}(\mathbf{k})$, the tangent map $d\Psi_b$ is an isomorphism of unital $\mathbf{k}$-algebras
\[
(T_b B_{\widetilde X},\star_{\widetilde X})\;\xrightarrow{\ \sim\ }\;\bigl(T_{\Psi(b)}B_{X'},\star_{X'}\bigr)
\]
sending $\mathsf{Eu}_{\widetilde X}(b)$ to $\mathsf{Eu}_{X'}(\Psi(b))$.
\end{theorem}

\begin{remark}
As in the projective bundle case, the analytic realization of $\Psi$ uses \cite[Theorem~4.5]{katzarkovpantevyu} to promote Iritani's formal decomposition \cite{iritani2023quantumcohomologyblowups} to Berkovich analytic domains; we examine this construction in detail in Section~\ref{sec:blowup-A-model}.
\end{remark}

\section{Torus localization methods}
\label{sec:GKM-localization}

Computing Gromov--Witten invariants directly from the moduli space definition is seldom practical. In this section, we explain how torus localization, introduced in Gromov--Witten theory by Kontsevich \cite{Kontsevich:1995} and developed in \cite{Graber1999, Liu-Sheshmani}, reduces genus-zero invariants on spaces with a torus action to graph combinatorics.

\ 

Recall from Section~\ref{sec:origins} that the genus-zero Gromov--Witten invariants of a smooth projective variety $X$ are defined by pairing the virtual fundamental class of $\overline{\mathcal{M}}_{0,n}(X,\beta)$ with evaluation pullbacks $\mathrm{ev}_i^*\gamma_i$. Suppose that an algebraic torus $\mathbb{T}$ of rank $r$ acts on $X$. Then the $\mathbb T$-action lifts canonically to $\overline{\mathcal{M}}_{0,n}(X,\beta)$, and the virtual localization formula reduces integrals against $[\overline{\mathcal{M}}_{0,n}(X,\beta)]^{\mathrm{vir}}$ to integrals over the fixed locus $\overline{\mathcal{M}}_{0,n}(X,\beta)^{\mathbb T}$.

A well-studied class of varieties with torus action is particularly suited to this method:

\begin{definition}
A smooth projective variety $X$ endowed with an action of an algebraic torus $\mathbb T$ is called a \emph{GKM\footnote{Goresky--Kottwitz--MacPherson.} space} if the fixed-point locus $X^{\mathbb T}$ and the set of one-dimensional $\mathbb T$-orbits in $X$ are both finite.\footnote{GKM spaces are also defined in the noncompact setting. For a smooth projective variety with finitely many $\mathbb T$-fixed points, the Bia\l ynicki--Birula decomposition implies that $X$ has finitely many one-dimensional $\mathbb T$-orbits if and only if, at every $x\in X^{\mathbb{T}}$, the weights of the $\mathbb T$-action on the tangent space $T_x X$ are pairwise linearly independent.}
\end{definition}

The class of GKM spaces includes smooth projective toric varieties and generalized flag varieties $G/P$. As documented in Section~\ref{sec:prac-software}, the decorated-tree localization formulas below are implemented for flag and toric complete intersections in GEOATOMS \cite{GEOATOMS2026}\footnote{As explained in Section~\ref{sec:GKM-ci} below, complete intersections in GKM spaces need not themselves admit a $\mathbb T$-action, but their invariants supported on ambient classes are computed by the quantum Lefschetz theorem.} and for general combinatorial GKM graphs in \texttt{GKMtools.jl} \cite{holmes2025computationsequivariantgromovwittentheory, HolmesMuratore2026Effective}.

For a GKM space $X$, the fixed locus $\overline{\mathcal{M}}_{0,n}(X,\beta)^{\mathbb T}$ has a concrete combinatorial structure. The domain of any $\mathbb T$-fixed stable map is a tree of rational curves in which each irreducible component is either a totally ramified cyclic cover of the closure of a one-dimensional $\mathbb T$-orbit (ramified over the two $\mathbb T$-fixed points in its closure) or a contracted component mapped to a single fixed point in $X^{\mathbb T}$. Consequently, each connected component of $\overline{\mathcal{M}}_{0,n}(X,\beta)^{\mathbb T}$ is isomorphic, up to the action of a finite group of deck transformations and graph symmetries, to a product of moduli spaces $\overline{\mathcal M}_{0,k_v}$ of pointed genus-zero stable curves ($k_v\ge 3$) indexed by the contracted components.

We now state the resulting localization formula, which reduces to Atiyah--Bott localization when the moduli space is unobstructed; see \cite[\S3]{Kontsevich:1995} and \cite{Liu-Sheshmani,holmes2025computationsequivariantgromovwittentheory} for proofs.

\begin{definition}
For $n\ge 0$, an \emph{$n$-marked decorated tree} $T$ in a GKM space $X$ consists of:
\begin{itemize}
  \item a finite non-empty vertex set $V(T)$ and an edge set $E(T)\subseteq \binom{V(T)}{2}$ such that $(V(T),E(T))$ is a tree;
  \item a marking map $\psi\colon\{1,\dots,n\}\to V(T)$;
  \item a vertex label map $\phi_V\colon V(T)\to X^{\mathbb T}$;
  \item an edge label map $\phi_E\colon E(T)\to \{\text{one-dimensional }\mathbb T\text{-orbits in }X\}$ such that for every edge $e=\{v_1,v_2\}\in E(T)$, the closure $\overline{\phi_E(e)}$ contains the distinct fixed points $\phi_V(v_1)$ and $\phi_V(v_2)$; and
  \item a degree map $d\colon E(T)\to\mathbb Z_{>0}$, recording the degree of the cyclic cover along each edge.
\end{itemize}
\end{definition}

The connected components of $\overline{\mathcal{M}}_{0,n}(X,\beta)^{\mathbb T}$ are indexed by isomorphism classes of $n$-marked decorated trees with
\[
  \beta = \sum_{e\in E(T)} d(e)\bigl[\overline{\phi_E(e)}\bigr] \in N_1(X,\mathbb Z).
\]
Here $\mathrm{Aut}(T)$ denotes the group of graph automorphisms of $(V(T), E(T))$ preserving $\phi_V$, $\phi_E$, $d$, and $\psi$; the orders $d(e)$ of the cyclic deck-transformation groups along the edges are absorbed directly into the edge weights defined below.

To write the localization weight of a decorated tree $T$, let $\mathfrak t := X_*(\mathbb T)\otimes_{\mathbb Z}\mathbb Q$ be the rational cocharacter space of $\mathbb T$, with dual character space $\mathfrak t^* := X^*(\mathbb T)\otimes_{\mathbb Z}\mathbb Q$. At each fixed point $x\in X^{\mathbb T}$, the tangent space decomposes into one-dimensional $\mathbb T$-weight spaces $T_x X = \bigoplus_{i=1}^{\dim X} T_{x,i}$ with nonzero weights $\lambda_{x,i}\in \mathfrak t^*\setminus\{0\}$.

\begin{definition}
For $x\in X^{\mathbb T}$, the \emph{local Euler factor} at $x$ is the polynomial on $\mathfrak t$ given by
\[
  \mathsf{eu}_x := \prod_{i=1}^{\dim X} \lambda_{x,i} \in \mathrm{Sym}^{\dim X}(\mathfrak t^*).
\]
\end{definition}

Let $C\simeq \mathbb P^1\subset X$ be the closure of a one-dimensional $\mathbb T$-orbit connecting two fixed points $x_1,x_2\in X^{\mathbb T}$, identified with $0,\infty \in \mathbb P^1$, respectively. Let $\lambda_C\in \mathfrak t^*\setminus\{0\}$ denote the $\mathbb T$-weight on $T_0\mathbb P^1\simeq T_{x_1}C$. The normal bundle $N_{C/X}$ splits $\mathbb T$-equivariantly into a direct sum of line bundles
\[
  N_{C/X}\simeq \bigoplus_{j=1}^{\dim X-1}L_{C,j},
\]
where each $L_{C,j}$ has degree $a_{C,j}\in \mathbb Z$ and $\mathbb T$ acts on the fibers of $L_{C,j}$ at $0$ and $\infty$ with weights $\lambda_{C,j,0},\lambda_{C,j,\infty}\in \mathfrak t^*\setminus\{0\}$, respectively.\footnote{The multiset of weights $\{\lambda_C\}\cup\{\lambda_{C,j,0}\}_{j=1}^{\dim X-1}$ coincides with the tangent weights $\{\lambda_{x_1,i}\}_{i=1}^{\dim X}$ at $x_1$; similarly, $\{-\lambda_C\}\cup\{\lambda_{C,j,\infty}\}_{j=1}^{\dim X-1}$ coincides with $\{\lambda_{x_2,i}\}_{i=1}^{\dim X}$ at $x_2$.} These weights satisfy the linear relation
\[
  \lambda_{C,j,0}-\lambda_{C,j,\infty} = a_{C,j}\lambda_C.
\]

\begin{definition}
For the closure $C$ of a one-dimensional $\mathbb T$-orbit as above and an integer $d\ge 1$, the \emph{local edge contribution} is the rational function on $\mathfrak t$ defined by
\[
\begin{gathered}
B_{C,j}(d):=\begin{cases}
\displaystyle\prod_{k=0}^{a_{C,j}d}\left(\lambda_{C,j,0}-\frac{k}{d}\lambda_C\right)^{-1},&a_{C,j}\ge0,\\[6pt]
\displaystyle\prod_{k=1}^{-a_{C,j}d-1}\left(\lambda_{C,j,0}+\frac{k}{d}\lambda_C\right),&a_{C,j}<0,
\end{cases}
\\[8pt]
h(C,d):=\frac{(-1)^d d^{2d-1}}{(d!)^2\lambda_C^{2d}}
\prod_{j=1}^{\dim X-1}B_{C,j}(d).
\end{gathered}
\]
\end{definition}

The factor $h(C,d)$ already incorporates the factor $1/d$ from the automorphism group of the degree-$d$ cover of $C$ \cite[Theorem~4.7 and Equation~(4.7)]{Liu-Sheshmani}, and is independent of the ordering of the endpoints $\{x_1,x_2\}$ and of the chosen equivariant splitting of $N_{C/X}$.

\begin{definition}
For a vertex $v\in V(T)$, let $E_v\subseteq E(T)$ be the set of edges incident to $v$, set $\mathrm{val}\,v := |E_v|$, and let $k(v) := |E_v| + |\psi^{-1}(v)|$ be the total valence of $v$. Partition $V(T)$ into the stable and unstable vertex sets
\[
  V_{\mathrm{stable}} := \{\, v \in V(T) \mid k(v) \ge 3 \,\},\qquad V_{\mathrm{unstable}} := \{\, v \in V(T) \mid k(v) \le 2 \,\}.
\]
For each incident pair $(v,e)$ with $v\in e$, let $\lambda_{v,e}\in\mathfrak t^*\setminus\{0\}$ denote the $\mathbb T$-weight on $T_{\phi_V(v)}\overline{\phi_E(e)}$. For a marked tree $T$ with $E(T)\neq\varnothing$, the \emph{tree weight} $w(T)$ is defined by
\[
\begin{aligned}
w(T) := {}&\prod_{e\in E(T)}h\bigl(\phi_E(e),d(e)\bigr)\cdot\prod_{v\in V(T)}\mathsf{eu}_{\phi_V(v)}^{|E_v|-1}\cdot\prod_{v \in V_{\mathrm{unstable}}} U(v) \\
&\cdot \prod_{v\in V_{\mathrm{stable}}}\left(\prod_{e \in E_v} d(e)\lambda_{v,e}^{-1} \right)\left(\sum_{e\in E_v}d(e)\lambda_{v,e}^{-1}\right)^{k(v) -3},
\end{aligned}
\]
where the unstable vertex factors $U(v)$ are given by
\[
U(v) := 
\begin{cases}
\bigl( \lambda_{v,e_1}/d(e_1) + \lambda_{v,e_2}/d(e_2) \bigr)^{-1} & \text{if } |E_v| = 2 \text{ and } |\psi^{-1}(v)| = 0 \ (E_v=\{e_1,e_2\}), \\[4pt]
1 & \text{if } |E_v| = 1 \text{ and } |\psi^{-1}(v)| = 1, \\[4pt]
\dfrac{1}{d(e)}\lambda_{v,e} & \text{if } |E_v| = 1 \text{ and } |\psi^{-1}(v)| = 0 \ (E_v=\{e\}).
\end{cases}
\]
\end{definition}

To incorporate cohomology insertions, recall that for a smooth projective variety $X$ with isolated $\mathbb T$-fixed points, a generic one-parameter subgroup of $\mathbb T$ induces a Bia\l ynicki--Birula cell decomposition into even-dimensional affine cells, so $H^{\ast}(X,\mathbb Q)$ is concentrated in even degrees. Consequently, the $\mathbb T$-equivariant cohomology $H^\ast_{\mathbb T}(X,\mathbb Q)$ is a free graded module over the polynomial ring
\[
  H^\ast_{\mathbb T}(\mathrm{pt},\mathbb Q) = \mathrm{Sym}^\ast(\mathfrak t^\ast),
\]
where elements of $\mathfrak t^*$ have cohomological degree two, and the fiber over $0\in \mathfrak t$ recovers $H^*(X,\mathbb Q) = \mathbb Q\otimes_{\mathrm{Sym}^*(\mathfrak t^*)} H^*_{\mathbb T}(X,\mathbb Q)$. Following Atiyah--Bott \cite{Atiyah1984} and Edidin--Graham \cite{Edidin1998}, the theorem of Goresky, Kottwitz, and MacPherson \cite[Theorem~1.2.2]{Goresky1997} shows that the restriction map to the fixed locus,
\[
  H^\ast_\mathbb{T}(X,\mathbb Q)\lhook\joinrel\longrightarrow H^\ast_\mathbb{T}(X^{\mathbb T},\mathbb Q)\cong \bigoplus_{x\in X^\mathbb{T}} \mathrm{Sym}^\ast(\mathfrak t^*)\cdot {\mathbf 1}_x,
\]
is injective, with image consisting of tuples $\sum_{x\in X^{\mathbb T}} f_x \cdot \mathbf{1}_x$ ($f_x\in\mathrm{Sym}^*(\mathfrak t^*)$) such that whenever a one-dimensional $\mathbb T$-orbit connects $x_1$ and $x_2$ with tangent weight $\lambda\in\mathfrak t^*\setminus\{0\}$, one has
\[
  f_{x_1}-f_{x_2}\in \lambda\cdot \mathrm{Sym}^{\ast}(\mathfrak t^*).
\]
Choosing a degree-preserving $\mathbb Q$-linear splitting $s\colon H^*(X,\mathbb Q)\to H^*_{\mathbb T}(X,\mathbb Q)$ of the specialization map $H^*_{\mathbb T}(X,\mathbb Q)\twoheadrightarrow H^*(X,\mathbb Q)$ and composing with restriction to $X^{\mathbb T}$,
\[
\begin{tikzcd}
{H^{\ast}(X,\mathbb Q)} \arrow[d, dashed, bend right=40, "s"'] \\
{H^\ast_{\mathbb T}(X,\mathbb Q)} \arrow[r, hook] \arrow[u, two heads] & \bigoplus_{x\in X^\mathbb{T}}\mathrm{Sym}^\ast(\mathfrak t^*)\cdot {\mathbf 1}_x,
\end{tikzcd}
\]
produces a family of $\mathbb Q$-linear evaluation maps
\[
  s_x\colon H^{\ast}(X,\mathbb Q)\longrightarrow \mathrm{Sym}^\ast(\mathfrak t^*)\qquad (x\in X^{\mathbb T}).
\]

\begin{theorem}\label{thm:GKM-formulae}
Let $X$ be a smooth projective GKM space and let $s\colon H^*(X,\mathbb Q)\to H^*_{\mathbb T}(X,\mathbb Q)$ be a degree-preserving splitting. For any $(n,\beta)\in \mathsf{Adm}(X)$ with $\beta\ne0$ and any cohomology classes $\gamma_1,\dots,\gamma_n\in H^*(X,\mathbb Q)$, the equivariant Gromov--Witten invariant is given by
\[
  \langle s(\gamma_1),\dots,s(\gamma_n)\rangle^{\mathbb T}_{n,\beta}
  =
  \sum_{T}\frac{1}{|\mathrm{Aut}(T)|}w(T)\prod_{i=1}^n s_{\phi_V(\psi(i))}(\gamma_i),
\]
where the sum runs over the finite set of isomorphism classes of $n$-marked decorated trees $T$ satisfying $\beta=\sum_{e\in E(T)}d(e)[\overline{\phi_E(e)}]$.
\end{theorem}

\begin{remark}
Although each individual tree contribution is a rational function on $\mathfrak t$, properness of $\overline{\mathcal{M}}_{0,n}(X,\beta)$ guarantees that the total sum is a polynomial in $\mathrm{Sym}^*(\mathfrak t^*) = H^*_{\mathbb T}(\mathrm{pt},\mathbb Q)$. For homogeneous insertions $\gamma_i$, this polynomial is homogeneous of cohomological degree $\sum_{i=1}^n\deg\gamma_i-2\boldsymbol\delta(n,\beta)$. When the dimensional constraint~\eqref{eq:dimensional-constraint} holds, the sum is a constant in $\mathbb Q$ equal to the non-equivariant Gromov--Witten invariant $\langle\gamma_1,\dots,\gamma_n\rangle_{n,\beta}$; in general, the non-equivariant invariant is obtained by evaluating the polynomial at $0\in\mathfrak t$ after summing over all trees and canceling denominators (see \cite[\S3 and Theorem~4.7]{Liu-Sheshmani}). For $\beta=0$, the degree-zero invariants are given directly by Axiom~(A3).
\end{remark}

\begin{example}
\label{ex:P2-lines}
We illustrate Theorem~\ref{thm:GKM-formulae} by computing $\langle P, P\rangle_{2,1} = N_1 = 1$ on $X=\mathbb P^2$. Let $\mathbb{T} = (\mathbb{C}^\times)^3$ act on homogeneous coordinates $[x_0:x_1:x_2]$ with character weights $\lambda_0, \lambda_1, \lambda_2 \in \mathfrak{t}^*$. The fixed points are the three coordinate points $p_0, p_1, p_2$, connected by the three coordinate lines $C_{ij}$ ($0\le i<j\le 2$). We choose the equivariant lift of the point class $P\in H^4(\mathbb P^2,\mathbb Q)$ with fixed-point restrictions $s_{p_i}(P) = \lambda_i^2$.

For $\beta=[\ell]$ ($d=1$) and $n=2$, every marked tree $T$ consists of a single edge $e=\{v_i,v_j\}$ of degree $d(e)=1$ mapping to one of the three lines $C_{ij}$, with vertices $v_i,v_j$ mapping to $p_i,p_j$. For a fixed edge $C_{ij}$, there are $2^2=4$ marking assignments $\psi\colon \{1, 2\} \to \{v_i, v_j\}$:
\begin{enumerate}
  \item $\psi(1)=\psi(2)=v_i$;
  \item $\psi(1)=\psi(2)=v_j$;
  \item $\psi(1)=v_i$ and $\psi(2)=v_j$;
  \item $\psi(1)=v_j$ and $\psi(2)=v_i$.
\end{enumerate}

Consider the edge $C_{01}$. The tangent weight at $p_0$ along $C_{01}$ is $\lambda_{C_{01}} = \lambda_1 - \lambda_0$. The normal bundle $N_{C_{01}/\mathbb P^2}\cong \mathcal O(1)$ has degree $1$, with fiber weights $\lambda_2 - \lambda_0$ at $p_0$ and $\lambda_2 - \lambda_1$ at $p_1$, giving the local edge factor
\[
  h(C_{01}, 1) = -\frac{1}{(\lambda_1 - \lambda_0)^2 (\lambda_2 - \lambda_0)(\lambda_2 - \lambda_1)}.
\]
Since $|E_{v_0}|=|E_{v_1}|=1$, the local Euler factors have exponent zero. In configuration~(1), $v_0$ is stable of valence $k(v_0)=3$ (contributing $\lambda_{v_0,e}^{-1}$) and $v_1$ is unstable with $|\psi^{-1}(v_1)|=0$ (contributing $\lambda_{v_1,e} = -\lambda_{v_0,e}$), so their product is $-1$; multiplying by the insertions $s_{p_0}(P)^2 = \lambda_0^4$ gives $-\lambda_0^4$. Symmetrically, configuration~(2) contributes $-\lambda_1^4$. In configurations~(3) and~(4), both vertices have $|E_v|=|\psi^{-1}(v)|=1$, so $U(v_0)=U(v_1)=1$ and each configuration contributes $\lambda_0^2\lambda_1^2$. Summing the four configurations on $C_{01}$ gives $-(\lambda_0^2-\lambda_1^2)^2 = -(\lambda_1-\lambda_0)^2(\lambda_0+\lambda_1)^2$, which multiplied by $h(C_{01},1)$ yields
\[
  T_{01} = \frac{(\lambda_0 + \lambda_1)^2}{(\lambda_2 - \lambda_0)(\lambda_2 - \lambda_1)}.
\]
Since $|\mathrm{Aut}(T)|=1$ for each tree, summing over the three edges $C_{01}, C_{12}, C_{02}$ gives
\[
  \langle P, P \rangle_{2,1} = \frac{(\lambda_0 + \lambda_1)^2}{(\lambda_2 - \lambda_0)(\lambda_2 - \lambda_1)} + \frac{(\lambda_1 + \lambda_2)^2}{(\lambda_0 - \lambda_1)(\lambda_0 - \lambda_2)} + \frac{(\lambda_2 + \lambda_0)^2}{(\lambda_1 - \lambda_2)(\lambda_1 - \lambda_0)} = 1.
\]
\end{example}

\subsection{Extension to complete intersections}
\label{sec:GKM-ci}

Let $X$ be a smooth projective variety and let $E\to X$ be a globally generated vector bundle of rank $r$. For $(n,\beta)\in\mathsf{Adm}(X)$ with $\beta\in\mathsf{NE}(X,\mathbb Z)$, let $p\colon\mathcal C\to\overline{\mathcal M}_{0,n}(X,\beta)$ be the universal curve and $f\colon\mathcal C\to X$ the universal stable map. Because $E$ is globally generated, $H^1(C,f^*E)=0$ for every genus-zero stable map $f\colon C\to X$. By cohomology and base change, the \emph{obstruction bundle} (or \emph{quantum Lefschetz bundle})
\[
  \mathcal E_{n,\beta} := p_*f^*E
\]
is a vector bundle on $\overline{\mathcal M}_{0,n}(X,\beta)$ of rank
\[
  \operatorname{rk}\mathcal E_{n,\beta} = r + \langle \beta, c_1(E)\rangle,
\]
whose fiber at $[f\colon C\to X]$ is $H^0(C,f^*E)$.

Let $\sigma\in H^0(X, E)$ be a regular section whose zero locus $Y:= Z(\sigma)\subset X$ is smooth of codimension $r$, and let $i\colon Y\hookrightarrow X$ denote the inclusion. Evaluation of $\sigma$ along stable maps induces a section of $\mathcal E_{n,\beta}$ whose zero locus is the substack of stable maps factoring through $Y$. By the quantum Lefschetz hyperplane theorem \cite{Kim2003}, the virtual fundamental classes of $Y$ and $X$ are related in $\mathsf{CH}_*\bigl(\overline{\mathcal M}_{0,n}(X,\beta)\bigr)_{\mathbb Q}$ by
\begin{equation}\label{eq:GKM-quantum-lefschetz}
\sum_{\substack{\beta'\in\mathsf{NE}(Y,\mathbb Z)\\i_*\beta'=\beta}}
(j_{\beta'})_*\bigl[\overline{\mathcal M}_{0,n}(Y,\beta')\bigr]^{\mathrm{vir}}
=
c_{\mathrm{top}}(\mathcal E_{n,\beta})\cap
\bigl[\overline{\mathcal M}_{0,n}(X,\beta)\bigr]^{\mathrm{vir}},
\end{equation}
where $i_*$ denotes pushforward of numerical curve classes and composition with $i$ induces the closed immersion
\[
 j_{\beta'}\colon\overline{\mathcal M}_{0,n}(Y,\beta')\hookrightarrow\overline{\mathcal M}_{0,n}(X,\beta).
\]

Suppose now that $X$ is a GKM space and $E\to X$ is a $\mathbb T$-equivariant vector bundle (the regular section $\sigma$ defining $Y$ is \emph{not} required to be $\mathbb T$-equivariant). Pairing~\eqref{eq:GKM-quantum-lefschetz} with ambient cohomology classes $\gamma_1,\dots,\gamma_n\in H^*(X,\mathbb Q)$ expresses the sum of correlators on $Y$,
\[
  \sum_{\substack{\beta'\in\mathsf{NE}(Y,\mathbb Z)\\i_*\beta'=\beta}} \langle i^*\gamma_1,\dots,i^*\gamma_n\rangle^Y_{n,\beta'}
  =
  \int_{[\overline{\mathcal M}_{0,n}(X,\beta)]^{\mathrm{vir}}} \mathrm{ev}_1^*\gamma_1\cup\cdots\cup\mathrm{ev}_n^*\gamma_n\cup c_{\mathrm{top}}(\mathcal E_{n,\beta}),
\]
as an integral on $\overline{\mathcal M}_{0,n}(X,\beta)$ that can be computed by $\mathbb T$-localization.

To write the local bundle factors, at each fixed point $x \in X^{\mathbb{T}}$ decompose the fiber $E_x$ into one-dimensional $\mathbb T$-weight spaces with weights $\mu_{x,l} \in \mathfrak{t}^*$ ($1\le l\le \operatorname{rk} E$).

\begin{definition}
For $x \in X^{\mathbb{T}}$, the \emph{local bundle Euler factor} is the polynomial on $\mathfrak{t}$ defined by
\[
  \mathsf{eu}^E_x := \prod_{l=1}^{\operatorname{rk} E} \mu_{x,l}.
\]
\end{definition}

Along the closure $C \simeq \mathbb{P}^1$ of a one-dimensional $\mathbb T$-orbit connecting $0,\infty\in\mathbb P^1$, the restriction of $E$ splits $\mathbb T$-equivariantly as $E|_C \simeq \bigoplus_{l=1}^{\operatorname{rk} E} M_{C,l}$. Since $E$ is globally generated, each line bundle $M_{C,l}$ has degree $b_{C,l} \ge 0$, and the fiber weights $\mu_{C,l,0}$ and $\mu_{C,l,\infty}$ at $0$ and $\infty$ satisfy
\[
  \mu_{C,l,0} - \mu_{C,l,\infty} = b_{C,l}\lambda_C.
\]

\begin{definition}
For the closure $C$ of a one-dimensional $\mathbb{T}$-orbit and an integer $d \ge 1$, the \emph{local bundle edge contribution} is the polynomial on $\mathfrak{t}$ given by
\[
  h^E(C,d) := \prod_{l=1}^{\operatorname{rk} E} \prod_{k=0}^{b_{C,l} d} \left(\mu_{C,l,0} - \frac{k}{d}\lambda_C\right).
\]
\end{definition}

On a $\mathbb T$-fixed domain curve $C$ corresponding to a decorated tree $T$, the normalization exact sequence relates $H^0(C,f^*E)$ to the sections over the non-contracted edge components and the fibers $E_{\phi_V(v)}$ at the vertices: each node imposes a matching condition that subtracts one copy of $E_{\phi_V(v)}$, so in $\mathbb T$-equivariant $K$-theory the virtual representation $H^0(C,f^*E)$ is the sum of the edge spaces minus $(\mathrm{val}\,v-1)$ copies of $E_{\phi_V(v)}$ at each vertex $v\in V(T)$. Taking the equivariant Euler class yields the bundle weight of $T$:

\begin{definition}
The \emph{bundle weight} $w^E(T)$ associated to a decorated tree $T$ is the rational function
\[
  w^E(T) := \frac{\prod_{e \in E(T)} h^E\bigl(\phi_E(e), d(e)\bigr)}{\prod_{v \in V(T)} \bigl(\mathsf{eu}^E_{\phi_V(v)}\bigr)^{\mathrm{val}\,v - 1}}.
\]
\end{definition}

If a fiber $E_x$ has a zero $\mathbb T$-weight, one adjoins an auxiliary one-dimensional torus $\mathbb C^\times$ acting by scalar multiplication on the fibers of $E$, computes the localization sum over $(\mathbb T\times\mathbb C^\times)$-equivariant cohomology, and specializes the auxiliary equivariant parameter to zero at the end of the calculation, avoiding division by zero in individual tree weights.

\begin{theorem}\label{thm:GKM-complete-intersection}
Let $X$ be a smooth projective GKM space, and let $E\to X$ be a globally generated $\mathbb T$-equivariant vector bundle. Let $\sigma\in H^0(X, E)$ be a regular section whose zero locus $Y=Z(\sigma)\subset X$ is smooth of codimension $\operatorname{rk}E$, and let $s\colon H^*(X,\mathbb Q)\to H^*_{\mathbb T}(X,\mathbb Q)$ be a degree-preserving splitting with fixed-point restrictions $s_x$, as in Theorem~\ref{thm:GKM-formulae}. Then for every nonzero effective curve class $\beta\in\mathsf{NE}(X,\mathbb Z)\setminus\{0\}$ and any classes $\gamma_1,\dots,\gamma_n\in H^*(X,\mathbb Q)$,
\[
\sum_{\substack{\beta'\in\mathsf{NE}(Y,\mathbb Z)\\i_*\beta'=\beta}}\langle i^*\gamma_1,\dots,i^*\gamma_n\rangle^Y_{n,\beta'}
=
\left.\left(\sum_T\frac{w(T)w^E(T)}{|\mathrm{Aut}(T)|}
\prod_{i=1}^n s_{\phi_V(\psi(i))}(\gamma_i)\right)\right|_{\mathfrak t=0},
\]
where the sum runs over all isomorphism classes of $n$-marked decorated trees $T$ in $X$ with $\beta=\sum_{e\in E(T)} d(e)[\overline{\phi_E(e)}]$.
\end{theorem}

\begin{remark}
In Theorem~\ref{thm:GKM-complete-intersection}, the nonequivariant specialization is performed only after summing the contributions of all decorated trees and canceling the localization denominators. If an auxiliary fiber-scaling parameter was introduced to avoid zero weights, that parameter is also specialized to zero only after the complete sum has been formed. The resulting polynomial specialization is independent of the order in which the equivariant parameters are set to zero. When the homogeneous lifts $s(\gamma_i)$ satisfy the dimensional constraint $\sum_{i=1}^n\deg\gamma_i=2\bigl(n+\dim_{\mathbb C} Y-3+\langle\beta,c_1(T_X)-c_1(E)\rangle\bigr)$ on $Y$, the total sum is already a constant in $\mathbb Q$. For $\beta=0$ and three markings, the invariant reduces to the classical intersection number \[   \int_Y   i^*\gamma_1\cup   i^*\gamma_2\cup   i^*\gamma_3   =   \int_X   \gamma_1\cup\gamma_2   \cup\gamma_3   \cup c_{\mathrm{top}}(E). \] For four or more insertions, the degree-zero evaluation-pushforward Gromov--Witten class vanishes by Axiom~(A3).
\end{remark}

\begin{example}
\label{ex:cubic-surface}
We apply Theorem~\ref{thm:GKM-complete-intersection} to compute the number of lines on a smooth cubic surface $Y \subset \mathbb{P}^3$. Let $\mathbb{T} = (\mathbb{C}^\times)^4$ act on $X = \mathbb{P}^3$ with coordinate weights $\lambda_0, \lambda_1, \lambda_2, \lambda_3 \in \mathfrak{t}^*$, fixing the four coordinate points $p_0, p_1, p_2, p_3$ connected by the six coordinate lines $C_{ij}$ ($0\le i<j\le 3$).

A smooth cubic surface $Y$ is the zero locus of a regular section of $E = \mathcal{O}_{\mathbb{P}^3}(3)$, and the unpointed degree-one invariant $\sum_{i_*\beta'=[\ell]}\langle \, \rangle^Y_{0,\beta'}$ counts the lines on $Y$. For $n=0$ and $\beta=[\ell]$ ($d=1$), the decorated trees $T$ are the six single-edge trees $C_{ij}$ ($0\le i<j\le 3$) with $d(e)=1$ and $|\mathrm{Aut}(T)| = 1$.

With the standard linearization of $E=\mathcal O_{\mathbb P^3}(3)$, the fiber weight at $p_i$ is $\mu_{p_i}=-3\lambda_i$. Along $C_{ij}$, $E|_{C_{ij}}$ has degree $b = 3$ and the tangent weight at $p_i$ is $\lambda_{C_{ij}} = \lambda_j - \lambda_i$, so
\[
\begin{aligned}
w^E(T)=h^E(C_{ij},1)
&=(-3\lambda_i)(-2\lambda_i-\lambda_j)(-\lambda_i-2\lambda_j)(-3\lambda_j)\\
&=9\lambda_i\lambda_j(2\lambda_i+\lambda_j)(\lambda_i+2\lambda_j).
\end{aligned}
\]
Since $N_{C_{ij}/\mathbb P^3}\cong \mathcal O(1)\oplus\mathcal O(1)$ has fiber weights $\lambda_m-\lambda_i$ at $p_i$ and $\lambda_m-\lambda_j$ at $p_j$ ($m\neq i,j$), and the two unstable unpointed vertices contribute $U(v_i)U(v_j) = (\lambda_j-\lambda_i)(\lambda_i-\lambda_j) = -(\lambda_j-\lambda_i)^2$, the combined weight for $C_{ij}$ is
\[
  w(T)w^E(T) = \frac{9\lambda_i\lambda_j(2\lambda_i^2 + 5\lambda_i\lambda_j + 2\lambda_j^2)}{\prod_{m \neq i,j} (\lambda_m - \lambda_i)(\lambda_m - \lambda_j)}.
\]
Summing over the six edges $0\le i<j\le 3$ by Theorem~\ref{thm:GKM-complete-intersection} yields the classical count of $27$ lines on a smooth cubic surface:
\[
  \sum_{\substack{\beta'\in\mathsf{NE}(Y,\mathbb Z)\\ i_*\beta'=[\ell]}}\langle\,\rangle^Y_{0,\beta'}
  =
  \sum_{0 \le i < j \le 3} \frac{9\lambda_i\lambda_j(2\lambda_i^2 + 5\lambda_i\lambda_j + 2\lambda_j^2)}{\prod_{m \neq i,j} (\lambda_m - \lambda_i)(\lambda_m - \lambda_j)}
  = 27.
\]
\end{example}

\subsection{The genus-zero potential of a quintic threefold}
\label{sec:GKM-quintic}

Let $Y\subset X=\mathbb P^4$ be a smooth quintic threefold, and let $H$ denote the hyperplane class and its restriction to $Y$. As in Example~\ref{ex:cubic-surface}, we use the standard linearization of $E=\mathcal O_{\mathbb P^4}(5)$. Write $a_i=-\lambda_i$ for the weight of $\mathcal O(1)$ at the coordinate point $p_i$, $0\le i\le4$. Then the tangent weight on $C_{ij}$ at $p_i$ is $a_i-a_j$, and the fiber weight of $E$ at $p_i$ is $5a_i$.

Let $N_d=\langle\,\rangle^Y_{0,d[\ell]}$ be the unpointed invariant of degree $d$, where $[\ell]$ is the class of a line. Since $c_1(T_Y)=0$ and $\dim_{\mathbb C}Y=3$, the virtual dimension is zero in every degree. In degree one there are ten single-edge trees. The calculation of Example~\ref{ex:cubic-surface} now gives
\[
 N_1=\sum_{0\le i<j\le4}
 \frac{\prod_{m=0}^5\bigl((5-m)a_i+ma_j\bigr)}
 {\prod_{k\ne i,j}(a_i-a_k)(a_j-a_k)}
 =2875.
\]
The dimension constraint makes the sum a constant, so the last equality may be checked at $a_i=i+1$. We now compute the same sum of tree weights in every degree. Write $q=q^{[\ell]}$ on the small Novikov base. In the notation of~\eqref{eq:classical-potential}, the series to be determined is $\Phi_{\mathrm q}(0,q)=\sum_{d\ge1}N_d q^d$ for $Y$.

\begin{proposition}\label{prop:GKM-quintic-mirror}
Let $x$ be a formal parameter, and set
\[
 I(w,x)=\sum_{d\ge0}x^d
 \frac{\prod_{m=1}^{5d}(5w+m)}{\prod_{m=1}^{d}(w+m)^5},
 \qquad I_0(x)=I(0,x),\qquad
 g(x)=\frac{[w]I(w,x)}{I_0(x)} .
\]
Under the change of variable $q=xe^{g(x)}$, the quantum part of the genus-zero potential of $Y$ is
\begin{equation}\label{eq:GKM-quintic-potential}
 \Phi_{\mathrm q}(0,q)=-\frac52[w^3]\log\frac{I(w,x)}{I_0(x)}.
\end{equation}
In particular, if $H_n=\sum_{m=1}^n1/m$, the mirror map is
\begin{equation}\label{eq:GKM-quintic-map}
 q=x\exp\!\left(\frac5{I_0(x)}
 \sum_{d\ge1}\frac{(5d)!}{(d!)^5}(H_{5d}-H_d)x^d\right)
 =x+770x^2+1\,014\,275x^3+O(x^4).
\end{equation}
\end{proposition}

The argument below is closely related to Givental's localization recursion in canonical coordinates \cite[\S12, Proposition~12.2 and the subsequent remark, pp.~658--660]{Givental1996}.\footnote{Section~12, \enquote{Quantum Serre duality}, appears in the published paper and in \href{https://math.berkeley.edu/~giventh/papers/eqv.pdf}{the author's full version}. The \href{https://arxiv.org/abs/alg-geom/9603021}{arXiv version} ends with Section~11.} Givental identifies the linear recursion and the change from canonical to flat coordinates with the critical-point equations of Kontsevich's localization action~\cite[\S4]{Kontsevich:1995}. In his proof of the mirror theorem, an auxiliary circle action on the graph spaces gives the polynomiality condition used to compare the generating series~\cite[\S11]{Givental1996}. Starting from Kontsevich's action, we give a direct derivation of the quintic mirror formula in the present notation, self-contained once the critical-point and critical-value identities of that action \cite[\S\S4.2--4.4]{Kontsevich:1995} recalled below are granted. The residues of the equivariant hypergeometric series give the edge equations, and its formal asymptotics at infinity give the vertex equations. Evaluating the action at the resulting critical point yields the potential $\Phi_{\mathrm q}(0,q)$.

\begin{proof}
 Throughout, the weights $a_i$ are indeterminates: all series are formal power series in $x$ (or $q$) with coefficients in $K:=\mathbb Q(a_0,\ldots,a_4)$, or in $K(w)$ for series involving the auxiliary variable $w$, whose expansions at $w=0$ and $w=\infty$ are taken coefficientwise in $x$. We first recall how the trees in Theorem~\ref{thm:GKM-complete-intersection} enter the calculation. A flag $\alpha=(i,j,d)$ records a degree-$d$ edge on $C_{ij}$ viewed from $p_i$. Put
\[
 s_\alpha=\frac{d}{a_i-a_j},\qquad
 \nu_i=\frac{\mathsf{eu}^E_{p_i}}{\mathsf{eu}_{p_i}}
       =\frac{5a_i}{\prod_{k\ne i}(a_i-a_k)},\qquad
 b_\alpha=-\frac{s_\alpha^2}{\nu_i}\,h(C_{ij},d)h^E(C_{ij},d).
\]
Denote by $\phi_\alpha=\phi_{ij,d}$ the flag variable in Kontsevich's quadratic action for $\alpha=(i,j,d)$ and by $\xi_i$ its vertex variable at $p_i$. Grouping the trees at a chosen edge gives the critical-value formula of \cite[\S\S4.2--4.4]{Kontsevich:1995}. For each $p_i$, we sum over the other four coordinate points $p_j$ and all covering degrees $d\ge1$. Writing $s_{ij,d}=d/(a_i-a_j)$ as above, set
\[
 G_i(w)=\frac1{w^2}-\frac{\xi_i}{w}
           +\sum_{j\ne i}\sum_{d\ge1}\frac{\phi_{ij,d}}{w+s_{ij,d}}.
\]
Then the edge equation and the vertex equation, respectively, are
\begin{equation}\label{eq:GKM-quintic-edges}
 \phi_\alpha=b_\alpha q^d e^{s_\alpha(\xi_i-\xi_j)}G_j(-s_\alpha),
 \qquad
 \xi_i=\sum_{j\ne i}\sum_{d\ge1}\phi_{ij,d}.
\end{equation}
The first attaches the opposite end of the covered line. The second is equivalent to $G_i(w)=O(w^{-2})$ at infinity. The factor $q^d$ in the first equation determines the solution recursively in the degree. On this branch the action has value
\begin{equation}\label{eq:GKM-quintic-critical}
 \Phi_{\mathrm q}(0,q)=\sum_i\nu_i\left\{\frac{\xi_i^3}{6}
 +\frac12\sum_{j\ne i}\sum_{d\ge1}(s_{ij,d}^{-2}-\xi_i s_{ij,d}^{-1})\phi_{ij,d}\right\}.
\end{equation}
Indeed, at a critical point of a quadratic function of the flag variables, its constant term plus half its linear term is its value.

To solve~\eqref{eq:GKM-quintic-edges}, associate to $p_i$ the series
\[
 I_i(w,x)=\sum_{n\ge0}x^n
 \frac{\prod_{m=1}^{5n}(5a_iw+m)}
 {\prod_{m=1}^n\prod_{k=0}^4((a_i-a_k)w+m)} .
\]
At $w=-s_\alpha$ we have $a_iw+d=a_jw$. Splitting the numerator after $5d$ factors and the denominator after $d$ blocks gives
\[
 \mathop{\rm Res}_{w=-s_\alpha}I_i(w,x)=b_\alpha x^d I_j(-s_\alpha,x).
\]
The residue of the initial blocks is precisely $b_\alpha$ by the local edge and bundle formulas above. The remaining factors give the indicated series at $p_j$.

It remains to impose the vertex equation. Put $D=x\partial_x$. Let $U_i(0)=a_i$ be the branch of $\prod_k(U_i-a_k)=5^5xU_i^5$ and define $D\mu_i=U_i-a_i$, $\mu_i(0)=0$. Then $e^{-\mu_i w}I_i(w,x)$ is regular at $w=\infty$, coefficientwise in $x$. To see this, put $h=1/w$ and $p=a_i+hD$. The coefficient ratio for $I_i$ gives the operator $\prod_k(p-a_k)-x\prod_{m=1}^5(5p+mh)$. Conjugation by $e^{\mu_i/h}$ replaces $p$ by $U_i+hD$. Its constant term in $h$ vanishes by the equation for $U_i$. After division by $h$, the coefficient of the degree-$n$ unknown at $h=0$ is $n\prod_{k\ne i}(a_i-a_k)$, which is nonzero for $n>0$. Induction in $n$ proves regularity.

Set $B_i=e^{-\mu_i w}I_i/I_0$. At zero we have $B_i=1-\xi_i w+O(w^2)$ with
\[
 \xi_i=\mu_i-a_i g-c,\qquad
 c=\frac{\sum_k a_k}{I_0(x)}
       \sum_{n\ge1}\frac{(5n)!}{(n!)^5}H_nx^n .
\]
The same $c$ occurs at every vertex. Thus for $\alpha=(i,j,d)$,
\[
 x^d e^{s_\alpha(\mu_i-\mu_j)}
    =(xe^{g})^d e^{s_\alpha(\xi_i-\xi_j)}.
\]
This identity gives the change of variable in~\eqref{eq:GKM-quintic-map}. Indeed, $B_i/w^2$ has the prescribed principal part at zero, simple edge poles, and order $O(w^{-2})$ at infinity. Its partial fractions therefore give $G_i$, with $\phi_\alpha$ equal to its residue at $-s_\alpha$. The residue identity gives the edge equation and the vanishing coefficient of $w^{-1}$ at infinity gives the vertex equation.

Finally, expanding $B_i=w^2G_i$ at zero gives
\[
 [w^2]B_i=\sum_{j\ne i}\sum_{d\ge1}\frac{\phi_{ij,d}}{s_{ij,d}},
 \qquad
 [w^3]B_i=-\sum_{j\ne i}\sum_{d\ge1}\frac{\phi_{ij,d}}{s_{ij,d}^2}.
\]
Substitution in~\eqref{eq:GKM-quintic-critical} gives
\[
 \Phi_{\mathrm q}(0,q)=-\frac12\sum_i\nu_i[w^3]\log B_i
 =-\frac12\sum_i\nu_i[w^3]\log(I_i/I_0).
\]
The linear term $-\mu_i w$ has disappeared from the cubic coefficient. Replace $a_i$ in $I_i$ by an indeterminate $P$, retaining the five external weights $a_k$ in the denominator, and denote the resulting cubic logarithmic coefficient by $L(P)$. It has total degree three in $P,a_0,\ldots,a_4$. Lagrange interpolation of $P L(P)$ at the five points $a_i$ gives $\sum_i\nu_iL(a_i)=5[P^3]L(P)$. This last coefficient has degree zero in the external weights, so we may compute it by setting them equal to zero. The product then becomes $I(Pw,x)$, giving~\eqref{eq:GKM-quintic-potential}.
\end{proof}

To identify the flat coordinate on the mirror, take $x=(5\psi)^{-5}$ for the mirror quintic family associated with $\sum_{i=0}^4y_i^5-5\psi\prod_{i=0}^4y_i=0$. Its period equation is $\bigl(D^4-5x\prod_{m=1}^4(5D+m)\bigr)\Pi=0$ \cite{CoxKatz:1999}. Substituting $x^wI(w,x)$ gives a solution modulo $w^4$. Its constant and linear coefficients are the holomorphic period $I_0$ and the logarithmic period $I_0(\log x+g)$, respectively. Their ratio is $\log q$, with $q/x\to1$. Returning to the A-model, Axiom~(A5) gives the three-divisor correlator
\[
 C_{HHH}(q)=5+(q\partial_q)^3\Phi_{\mathrm q}(0,q)
           =5+2875q+4\,876\,875q^2+O(q^3).
\]
The constant is $\int_Y H^3=5$, and the coefficient of $q$ recovers the sum over the ten coordinate lines.

\ 

Proposition~\ref{prop:GKM-quintic-mirror} gives an instance of the hypergeometric series that enter Givental's mirror theorem for toric complete intersections. For the general comparison of the $I$- and $J$-functions we refer the reader to \cite{Givental1996, CoxKatz:1999}. With the Berkovich A-model base $B_X$, its projective-bundle and blowup comparisons, and explicit localization tools now in hand, we combine quantum multiplication with the classical rational Hodge structure in Chapter~\ref{chap:atoms} to construct Hodge atoms.

\chapter{Hodge atoms}
\label{chap:atoms}

In dimension three, Clemens and Griffiths deduced birational obstructions from the behavior of the polarized intermediate Jacobian $(J(X),\Theta)$ under point and curve blowups \cite{Clemens1972}. Extending Hodge-theoretic obstructions to dimension four and higher meets two difficulties: middle cohomology need not carry a principal polarization singling out lower-dimensional centers, and the Tate twists $(-j)$ in the classical blowup formula shift the cohomology of blowup centers into the same weight as the ambient variety. When they introduced the theory of atoms, Katzarkov, Kontsevich, Pantev, and Yu \cite{katzarkovpantevyu} addressed both issues by combining Deligne's Tannakian formalism for Hodge structures \cite{Deligne-HodgeII, DeligneMilne1982,deligne1982hodge} with quantum cohomology. Geometrically, we will understand the base $B_X$ of Chapter~\ref{chap:gw} as a sort of parameter space where the subgroup $\mathsf{Hod}$ of the Mumford--Tate group $\mathsf{MT}$ naturally acts. Because the virtual fundamental classes come from algebraic cycles, the big quantum product $\star$ and the Euler vector field $\mathsf{Eu}$ are $\mathsf{Hod}$-equivariant. Thus, if one restricts to the Hodge-fixed locus $B_X^{\mathsf{Hod}}\subset B_X$, quantum multiplication by the Euler vector field defines at each $\mathbf{k}$-rational point $b\in B_X^{\mathsf{Hod}}(\mathbf{k})$ a $\mathsf{Hod}_{\mathbf{k}}$-equivariant endomorphism of $T_b B_X \cong H^*(X,\mathbf{k})$, the \emph{Euler operator}
\[
  \boldsymbol\kappa_b := \bigl(\mathsf{Eu}_b\star_b (-)\bigr) \in \mathrm{End}_{\mathsf{Hod}_{\mathbf{k}}}\bigl(H^*(X,\mathbf{k})\bigr).
\]
Consequently, each generalized eigenspace $\mathcal V_{\lambda,b}$ is a $\mathsf{Hod}_{\mathbf{k}}$-subrepresentation. Its isomorphism class is obtained by scalar extension from a finite-dimensional $\mathsf{Hod}_{\overline{\mathbb Q}}$-representation. Over the open dense generic locus $\mathcal U_X\subset B_X^{\mathsf{Hod}}$ where the number of distinct eigenvalues of $\boldsymbol\kappa_b$ is maximal, the unordered multiset of isomorphism classes of these generalized eigenspace representations is independent of $b$. These isomorphism classes are called the \emph{coarse Hodge atoms} of $X$. The suitability to questions in birational geometry comes from both the blowup and projective-bundle decomposition theorems of Chapter~\ref{chap:gw} (Theorems~\ref{thm:blowup-existence} and~\ref{thm:quantum-LH-existence}), which ensure that the multiset of coarse Hodge atoms is additive under blowup.

Lastly, we argue that the eigenvalues themselves provide finer information: as $b$ moves in $\mathcal U_X$, they define a finite \'{e}tale cover $\pi\colon\tilde{\mathcal U}_X\to\mathcal U_X$ with monodromy permuting its sheets. Its connected components, considered modulo the equivalence relation generated by the local A-model isomorphisms for disjoint unions, projective bundles, and blowups, define the \emph{spectral Hodge atoms} of $X$.

\subsection*{Organization of the chapter}
\begin{itemize}
  \item \textbf{Section~\ref{sec:hodge-atoms}} recalls pure and polarizable rational Hodge structures, the universal Mumford--Tate group $\mathsf{MT}$, and the Hodge group $\mathsf{Hod}$. We construct the Hodge-fixed locus $B_X^{\mathsf{Hod}}$ and the generic locus $\mathcal U_X$, define coarse Hodge atoms and their numerical invariants ($\rho_\alpha$ and the Hodge polynomial $P_\alpha(t)$), prove the blowup and projective-bundle formulas for coarse chemical formulas, derive the resulting non-rationality criterion (Theorem~\ref{thm:non-rationality-atoms}), and classify all coarse Hodge atoms occurring in dimensions at most two.

  \item \textbf{Section~\ref{sec:small-quantum-spectra}} studies the small quantum Euler operator $\boldsymbol\kappa_{\mathrm{small}} = c_1(T_Y)\star_{\mathrm{small}}(-)$ on smooth zero loci $Y\subset X$ of ample globally generated vector bundles. We prove that the ambient cohomology $H^*_{\mathrm{amb}}(Y)$ forms a $\star_{\mathrm{small}}$-subalgebra under natural parity or monodromy conditions (Proposition~\ref{prop:closedness}), and that when $Y$ is Fano of index $r_Y\ge 2$, $\boldsymbol\kappa_{\mathrm{small}}$ annihilates the ambient-primitive middle cohomology $H^{d_Y}_{\mathrm{prim}}(Y)$ (Proposition~\ref{prop:closedness-fano}). We then compute the explicit small-quantum spectra for cubic threefolds, products of cubic threefolds with $\mathbb P^1$, cubic fourfolds, and Gushel--Mukai fourfolds.

  \item \textbf{Section~\ref{sec:first-applications}} combines the small-quantum spectral clusters of Section~\ref{sec:small-quantum-spectra} with the surface classification of Section~\ref{sec:hodge-atoms} to give self-contained proofs of the irrationality of very general cubic fourfolds and very general Gushel--Mukai fourfolds.

  \item \textbf{Section~\ref{sec:Hodge-Atoms}} passes from coarse atoms to spectral Hodge atoms by constructing the finite \'{e}tale spectral cover $\pi\colon\tilde{\mathcal U}_X\to\mathcal U_X$. We define local and global Hodge atoms via the elementary correspondences induced by blowups and projective bundles, introduce the dimension filtration on $\mathsf{HAtoms}$, and show how coarse chemical formulas are recovered from spectral chemical formulas by forgetting the covering map.
\end{itemize}

\section{Coarse Hodge atoms}
\label{sec:hodge-atoms}

\subsection{Hodge structures and the Mumford--Tate group}
\label{sec:hodge}

Let $\mathbb S := \mathrm{Res}_{\mathbb C/\mathbb R}\mathbb G_{m,\mathbb C}$ denote the \emph{Deligne torus}, a two-dimensional real algebraic torus with $\mathbb S(\mathbb R)=\mathbb C^{\times}$, and let $\mathrm{Nm}\colon\mathbb S\to\mathbb G_{m,\mathbb R}$ be the \emph{norm character}, given on real points by $z\mapsto z\bar z = |z|^2$. We recall the two equivalent descriptions of rational Hodge structures.

\begin{definition}\label{def:hs-bigrading}
A \emph{pure $\mathbb Q$-Hodge structure of weight $k\in\mathbb Z$} is a finite-dimensional $\mathbb Q$-vector space $V$ equipped with a bigrading of its complexification $V_{\mathbb C} := V\otimes_{\mathbb Q}\mathbb C$,
\[
  V_{\mathbb C}=\bigoplus_{p+q=k}V^{p,q},\qquad \overline{V^{p,q}}=V^{q,p},
\]
where $\overline{(\cdot)}$ denotes complex conjugation with respect to the real structure $V_{\mathbb R}:=V\otimes_{\mathbb Q}\mathbb R$. A \emph{$\mathbb Q$-Hodge structure} is a finite direct sum $V = \bigoplus_{k\in\mathbb Z} V_k$ of pure $\mathbb Q$-Hodge structures $V_k$ of weight $k$; its \emph{Hodge filtration} is the decreasing filtration $F^pV_{\mathbb C}:=\bigoplus_{p'\ge p,\, q'}V^{p',q'}$.
\end{definition}

\begin{definition}\label{def:hs-rep}
A \emph{rational Hodge structure} is a pair $(V,\mathsf h)$ consisting of a finite-dimensional $\mathbb Q$-vector space $V$ and a homomorphism of real algebraic groups
\[
  \mathsf h\colon \mathbb S\longrightarrow \mathrm{GL}(V_{\mathbb R})
\]
whose \emph{weight homomorphism} $w_{\mathsf h}:=\mathsf h|_{\mathbb G_{m,\mathbb R}}\colon \mathbb G_{m,\mathbb R}\to\mathrm{GL}(V_{\mathbb R})$ is defined over $\mathbb Q$.
\end{definition}

\begin{lemma}\label{lem:hodge-equivalence}
For any finite-dimensional $\mathbb Q$-vector space $V$, the assignment
\[
  \mathsf h\ \longmapsto\ \{V^{p,q}\}_{(p,q)\in\mathbb Z^2},\qquad
  V^{p,q}:=\bigl\{\,v\in V_{\mathbb C}\ \big|\ \mathsf h(z)\,v=z^{p}\bar z^{q}\,v
  \ \text{for all } z\in\mathbb C^{\times}\,\bigr\},
\]
and the assignment $\{V^{p,q}\}\mapsto\mathsf h$ (where $\mathsf h(z)$ acts on $V^{p,q}$ as multiplication by $z^p\bar z^q$) define mutually inverse bijections between homomorphisms of real algebraic groups $\mathsf h\colon\mathbb S\to\mathrm{GL}(V_{\mathbb R})$ and decompositions $V_{\mathbb C}=\bigoplus_{p,q}V^{p,q}$ satisfying $\overline{V^{p,q}}=V^{q,p}$. Under this correspondence, $w_{\mathsf h}$ is defined over $\mathbb Q$ if and only if each weight space $V_{\mathbb C,k}:=\bigoplus_{p+q=k}V^{p,q}$ is defined over $\mathbb Q$, and $(V,\mathsf h)$ is pure of weight $k$ if and only if $V^{p,q}=0$ for all $p+q\ne k$.
\end{lemma}
\begin{proof}
Over $\mathbb C$, the Deligne torus splits via $\mathbb S_{\mathbb C}\xrightarrow{\sim}\mathbb G_{m,\mathbb C}\times\mathbb G_{m,\mathbb C}$, sending $z\in\mathbb S(\mathbb R)=\mathbb C^\times$ to $(z,\bar z)$, so its character group is $\mathbb Z^2$ with characters $(p,q)\mapsto z^p\bar z^q$. Any algebraic representation $\mathsf h\colon\mathbb S\to\mathrm{GL}(V_{\mathbb R})$ therefore decomposes $V_{\mathbb C}$ into the character spaces $V^{p,q}$. Denoting by $\sigma$ the conjugate-linear involution of $V_{\mathbb C}$ fixing $V_{\mathbb R}$, the reality of $\mathsf h(z)$ implies $\mathsf h(z)\circ\sigma = \sigma\circ\mathsf h(z)$ for all $z\in\mathbb C^\times$. Thus, for $v\in V^{p,q}$,
\[
  \mathsf h(z)\,\sigma(v)=\sigma\bigl(\mathsf h(z)\,v\bigr)
  =\sigma\bigl(z^{p}\bar z^{q}v\bigr)
  =z^{q}\bar z^{p}\,\sigma(v),
\]
so $\sigma(v)\in V^{q,p}$ and $\overline{V^{p,q}}=V^{q,p}$. Conversely, any bigrading with $\overline{V^{p,q}}=V^{q,p}$ defines a complex representation $\mathsf h_{\mathbb C}$ that commutes with $\sigma$ and hence descends to $\mathrm{GL}(V_{\mathbb R})$. Finally, for $r\in\mathbb G_{m,\mathbb R}(\mathbb R)=\mathbb R^\times$, $w_{\mathsf h}(r)=\mathsf h(r)$ acts on $V^{p,q}$ by $r^{p+q}$, so $w_{\mathsf h}$ is defined over $\mathbb Q$ if and only if the weight spaces $\bigoplus_{p+q=k}V^{p,q}$ are defined over $\mathbb Q$.
\end{proof}

\begin{remark}\label{rem:hs-conventions}
We use the bigraded and representation-theoretic descriptions of Lemma~\ref{lem:hodge-equivalence} interchangeably. Under our convention $\mathsf h(z)|_{V^{p,q}}=z^{p}\bar z^{q}$, a real scalar $r\in\mathbb R^{\times}$ acts on a pure Hodge structure of weight $k$ as multiplication by $r^{k}$. (The opposite convention $\mathsf h(z)|_{V^{p,q}}=z^{-p}\bar z^{-q}$ precomposes $\mathsf h$ with the inversion $z\mapsto z^{-1}$ on $\mathbb S$, reversing the sign of the weight cocharacter.)
\end{remark}

\begin{example}\label{ex:tate}
For $n\in\mathbb Z$, the \emph{Tate Hodge structure} $\mathbb Q(n)$ is the pure one-dimensional $\mathbb Q$-Hodge structure of weight $-2n$ with underlying vector space $(2\pi\mathbf i)^{n}\mathbb Q\subset\mathbb C$ of pure type $(-n,-n)$, on which $\mathsf h(z)$ acts by $\mathrm{Nm}(z)^{-n}=(z\bar z)^{-n}$. For any $\mathbb Q$-Hodge structure $V$, its \emph{$n$-th Tate twist} is $V(n):=V\otimes_{\mathbb Q}\mathbb Q(n)$, which shifts weights by $-2n$ and satisfies $\bigl(V(n)\bigr)^{p,q}=V^{p+n,q+n}$. When $V$ is pure of even weight $2r$, the elements of $V\cap V^{r,r}\subset V_{\mathbb C}$ are called the \emph{Hodge classes} of $V$.
\end{example}

A pure $\mathbb Q$-Hodge structure $V$ of weight $k$ is \emph{polarizable} if it admits a morphism of $\mathbb Q$-Hodge structures
\[
  Q\colon V\otimes_{\mathbb Q}V\longrightarrow\mathbb Q(-k)
\]
such that the rational bilinear form $Q_0(v,w):=(2\pi\mathbf i)^{k}Q(v,w)$ satisfies the \emph{Hodge--Riemann bilinear relations}:
\begin{enumerate}
\item[(a)] $Q_0(w,v) = (-1)^k Q_0(v,w)$ for all $v,w\in V$; and
\item[(b)] the Hermitian form $h(v,w):=Q_0(Cv,\overline w)$ is positive-definite on each $V^{p,k-p}$, where $C:=\mathsf h(\mathbf i)$ is the \emph{Weil operator} (acting on $V^{p,q}$ by $\mathbf i^{\,p-q}=\mathbf i^{\,2p-k}$).
\end{enumerate}
We denote by $\mathcal{HS}$ the category of finite direct sums of pure polarizable $\mathbb Q$-Hodge structures, with morphisms given by $\mathbb Q$-linear maps that preserve the weight grading and Hodge filtration. Polarizability implies that $\mathcal{HS}$ is a semisimple $\mathbb Q$-linear abelian rigid symmetric monoidal category, with unit object $\mathbf 1:= \mathbb Q(0)$. Equipped with the faithful exact forgetful fiber functor $\omega\colon\mathcal{HS}\to\mathsf{Vec}_{\mathbb Q}$, $\mathcal{HS}$ is a neutral Tannakian category over $\mathbb Q$. By the Tannakian formalism \cite{SaavedraRivano1972, DeligneMilne1982}, $\omega$ induces an equivalence of symmetric monoidal categories between $\mathcal{HS}$ and the category of finite-dimensional algebraic representations of a pro-reductive affine group scheme over $\mathbb Q$, the \emph{universal Mumford--Tate group} $\mathsf{MT}$.

Concretely, for any object $V\in\mathcal{HS}$, the image of $\mathsf{MT}$ in $\mathrm{GL}(V)\times\mathrm{GL}(\mathbb Q(1)) = \mathrm{GL}(V)\times\mathbb G_{m,\mathbb Q}$ is the Mumford--Tate group $\mathsf{MT}(V)$, the smallest $\mathbb Q$-algebraic subgroup whose group of $\mathbb R$-points contains $\bigl\{\bigl(\mathsf h(z),\mathrm{Nm}(z)^{-1}\bigr) \;\big|\; z\in\mathbb S(\mathbb R)\bigr\}$. Equivalently, $\mathsf{MT}(V)$ is the joint stabilizer of all rational Hodge tensors of type $(0,0)$ in the twisted tensor spaces $T^{m,n}(V)(p):=V^{\otimes m}\otimes(V^{\ast})^{\otimes n}\otimes\mathbb Q(p)$ for all $m,n\ge 0$ and $p\in\mathbb Z$.

The universal group scheme $\mathsf{MT}$ fits into a fundamental sequence of homomorphisms of $\mathbb Q$-group schemes:
\[
  \mathbb{G}_{m,\mathbb{Q}} \overset{f_1}{\lhook\joinrel\longrightarrow} \mathsf{MT} \overset{f_2}{\relbar\joinrel\twoheadrightarrow} \mathbb{G}_{m,\mathbb{Q}}.
\]
Here:
\begin{itemize}
\item The \emph{weight monomorphism} $f_1\colon \mathbb{G}_{m,\mathbb{Q}} \hookrightarrow \mathsf{MT}$ is the central cocharacter induced by the inclusion $\mathbb G_{m,\mathbb R}\hookrightarrow\mathbb S$: for any $\mathbb Q$-algebra $R$ and $\lambda\in R^\times$, $f_1(\lambda)$ acts on every pure Hodge structure of weight $k$ as multiplication by $\lambda^k$.
\item The \emph{Tate epimorphism} $f_2\colon \mathsf{MT} \twoheadrightarrow \mathbb{G}_{m,\mathbb{Q}} = \mathrm{GL}(\mathbb Q(1))$ is the character given by the action of $\mathsf{MT}$ on the one-dimensional Tate object $\mathbb{Q}(1)$. Because $\mathbb{Q}(1)$ has weight $-2$, the composition $f_2 \circ f_1\colon \mathbb{G}_{m,\mathbb{Q}} \to \mathbb{G}_{m,\mathbb{Q}}$ is given by $\lambda \mapsto \lambda^{-2}$.
\end{itemize}

\begin{definition}\label{def:hodge-group}
The \emph{Hodge group} is the pro-reductive $\mathbb Q$-group scheme defined as the kernel of the Tate epimorphism:
\[
  \mathsf{Hod} := \ker\bigl(f_2\colon \mathsf{MT} \twoheadrightarrow \mathbb{G}_{m,\mathbb{Q}}\bigr).
\]
Because $f_2(f_1(-1)) = (-1)^{-2} = 1$, $\mathsf{Hod}(\mathbb Q)$ contains the central involution
\[
  \epsilon := f_1(-1) \in \mathsf{Hod}(\mathbb Q),
\]
which acts on any pure Hodge structure of weight $k$ as multiplication by $(-1)^k$.
\end{definition}

Tensoring with $\mathbb Q(n)$ preserves the restriction of a representation to $\mathsf{Hod}$, since the Tate character is trivial on $\ker f_2$.\footnote{For example, $\mathbb Q(0)\oplus\mathbb Q(1)$ and $\mathbb Q(0)\oplus\mathbb Q(2)$ give the same trivial two-dimensional $\mathsf{Hod}$-representation, although no single Tate twist relates them.} The subgroup $\mathsf H_{\mathbb C}$ introduced below records the Hochschild weight $p-q$, and the involution $\epsilon$ records the parity of the original weight.

Now let $X$ be a smooth complex projective variety. By the Hard Lefschetz theorem and the Hodge--Riemann bilinear relations associated with an ample class, each Betti cohomology group $H^k(X,\mathbb Q)$ is a pure polarizable $\mathbb Q$-Hodge structure of weight $k$. The total cohomology
\[
  H^{\ast}(X, \mathbb{Q}) = \bigoplus_{k=0}^{2\dim_{\mathbb C} X} H^k(X, \mathbb{Q}) = H^{\mathrm{even}}(X, \mathbb{Q}) \oplus H^{\mathrm{odd}}(X, \mathbb{Q})
\]
is therefore a $\mathbb{Z}/2\mathbb{Z}$-graded object of $\mathcal{HS}$, on which the central involution $\epsilon\in\mathsf{Hod}(\mathbb Q)$ acts as the parity operator $(-1)^k$.

\begin{lemma}\label{lem:hod-invariants-are-hodge-classes}
The $\mathsf{Hod}$-invariant subspace of $H^{\ast}(X, \mathbb{Q})$ coincides with the space of rational Hodge classes on $X$:
\[
  H^{\ast}(X, \mathbb{Q})^{\mathsf{Hod}} = \bigoplus_{p=0}^{\dim_{\mathbb C} X} \bigl( H^{2p}(X, \mathbb{Q}) \cap H^{p,p}(X) \bigr).
\]
\end{lemma}
\begin{proof}
Every nonzero rational class of type $(p,p)$ in $H^{2p}(X,\mathbb Q)$ spans a sub-Hodge structure isomorphic to $\mathbb Q(-p)$, on which $\mathsf{Hod}=\ker f_2$ acts trivially. Conversely, the norm-one circle $\mathrm{U}(1):=\ker\mathrm{Nm}\subset\mathbb S(\mathbb R)$ acts trivially on $\mathbb Q(1)$ since $\mathrm{Nm}(z)^{-1}=1$ for $|z|=1$, so $\mathsf h_V(\mathrm{U}(1))$ lies in the image of $\mathsf{Hod}(\mathbb R)$ for every $V\in\mathcal{HS}$. On $H^{p,q}(X)$, an element $z\in\mathrm{U}(1)$ acts by $z^p\bar z^q = z^{p-q}$. Any $\mathsf{Hod}$-invariant class in $H^*(X,\mathbb Q)$ is fixed by $\mathrm{U}(1)$, so its components in $H^{p,q}(X)$ vanish whenever $p\neq q$; being rational, it belongs to $\bigoplus_p\bigl(H^{2p}(X,\mathbb Q)\cap H^{p,p}(X)\bigr)$.
\end{proof}

\subsection{The Hodge-fixed locus and coarse Hodge atoms}
\label{sec:coarse-atoms-subsec}

Let $\mathbf{k}$ be the completed Puiseux series field of~\eqref{eq:puiseux}, and let
\[
  \mathsf{Hod}_{\mathbf{k}} := \mathsf{Hod} \times_{\operatorname{Spec}(\mathbb{Q})} \operatorname{Spec}(\mathbf{k})
\]
be the base change of $\mathsf{Hod}$ to $\mathbf{k}$. To study how $\mathsf{Hod}_{\mathbf{k}}$ interacts with the Berkovich A-model manifold $B_X = U_1\times U_2\times U_{\mathrm{odd}}$ of Definition~\ref{def:A-manifold}, we refine the choice of the homogeneous basis $\{\Delta_a\}_{a\in I}$ of $H^*(X,\mathbb Q)$.

Because $\mathsf{NS}(X)\otimes_{\mathbb Z}\mathbb Q = H^2(X,\mathbb Q)\cap H^{1,1}(X) = H^2(X,\mathbb Q)^{\mathsf{Hod}}$ is a $\mathsf{Hod}$-submodule of $H^2(X,\mathbb Q)$ and finite-dimensional representations of $\mathsf{Hod}$ are semisimple, we can choose a $\mathsf{Hod}$-stable complement to $\mathsf{NS}(X)\otimes_{\mathbb Z}\mathbb Q$ in $H^2(X,\mathbb Q)$ and obtain a graded $\mathsf{Hod}$-module decomposition
\begin{equation}\label{eq:Hod-splitting-W}
  H^\ast(X,\mathbb Q)=\bigl(\mathsf{NS}(X)\otimes_{\mathbb Z}\mathbb Q\bigr)\oplus \mathcal W,
\end{equation}
where $\mathcal W = H^0(X,\mathbb Q)\oplus \mathcal W^2 \oplus \bigoplus_{k\neq 0,2} H^k(X,\mathbb Q)$ with $(\mathcal W^2)^{\mathsf{Hod}} = 0$. We choose the non-divisor basis elements $\{\Delta_a\}_{a\in I\setminus\{1,\dots,\rho\}}$ inside $\mathcal W$ so that each $\Delta_a$ is homogeneous in cohomological degree and lies in a single $\mathsf{Hod}$-isotypic component of $\mathcal W$, with a subset spanning $\mathcal W^{\mathsf{Hod}} = \bigoplus_{p\neq 1}\bigl(H^{2p}(X,\mathbb Q)\cap H^{p,p}(X)\bigr)$ (including $\Delta_0=\mathbf{1}$).

\begin{remark}
When constructing $G$-equivariant atoms for a finite group $G\subset\mathrm{Aut}(X)$ in Chapter~\ref{chap:cr-atoms}, we choose the complement $\mathcal W$ in~\eqref{eq:Hod-splitting-W} to be stable under $G\times\mathsf{Hod}$.
\end{remark}

Under the global trivialization $T_{B_X}\cong H^*(X,\mathbf{k})\otimes_{\mathbf{k}}\mathcal O_{B_X}$ of~\eqref{eq:tangent-trivialization}, the linear representation of $\mathsf{Hod}_{\mathbf{k}}$ on $V_{\mathbf{k}} := H^*(X,\mathbf{k})$ induces a contragredient action on the coordinate functions of $B_X$:
\begin{itemize}
\item On $U_1$, $\mathsf{Hod}(\mathbf{k})$ acts trivially on the Novikov coordinates $q_1,\dots,q_\rho$, because the N\'{e}ron--Severi basis elements $\Delta_1,\dots,\Delta_\rho$ are of type $(1,1)$ and hence $\mathsf{Hod}$-invariant.
\item On the additive coordinates $t_a$ ($a\in I\setminus\{1,\dots,\rho\}$), $\mathsf{Hod}(\mathbf{k})$ acts linearly within each cohomological degree, preserving the unit coordinate $t_0$ and sending each odd coordinate $t_a$ ($a\in I_{\mathrm{odd}}$) to $-t_a$ under the central involution $\epsilon = f_1(-1)$.
\end{itemize}

As established in Section~\ref{sec:GW-properties}, the Gromov--Witten class $GW_{n,\beta}(X) \in \mathsf{CH}_{\boldsymbol\delta(n,\beta)}(X^{\times n})_{\mathbb{Q}}$ is an algebraic cycle class, so its Poincar\'e dual in $X^{\times n}$ is a rational Hodge class of type $(c,c)$ with $c=n\dim_{\mathbb C}X-\boldsymbol\delta(n,\beta)$. Pairing with $GW_{n,\beta}(X)$ therefore defines a morphism in the Tannakian category $\mathcal{HS}$:
\[
  \langle - \rangle_{n,\beta}\colon H^\ast(X, \mathbb{Q})^{\otimes n} \longrightarrow \mathbb{Q}\bigl(-\boldsymbol\delta(n,\beta)\bigr).
\]
Similarly, the Poincar\'{e} pairing $\eta_X\colon H^*(X,\mathbb Q)\otimes H^*(X,\mathbb Q)\to \mathbb Q(-\dim_{\mathbb C}X)$ is a morphism in $\mathcal{HS}$. Because $\mathsf{Hod} = \ker f_2$ acts trivially on all Tate objects $\mathbb Q(-m)$, both $\langle - \rangle_{n,\beta}$ and $\eta_X$ are $\mathsf{Hod}$-invariant tensors.\footnote{To make the correlators and quantum product equivariant under the full Mumford--Tate group $\mathsf{MT}$, one assigns $q^\beta$ to $\mathbb Q(-\langle\beta, c_1(T_X)\rangle)$ and views the dual parameter space as $V^*\otimes\mathbb Q(-1)$, so that a coordinate $t_a$ dual to a class of type $(p,q)$ has type $(1-p,1-q)$ and weight $2-p-q = 2-\deg\Delta_a$. Restricting from $\mathsf{MT}$ to $\mathsf{Hod}=\ker f_2$ trivializes all Tate twists.}

On the open unit polydisk factor $\mathbb D := \{\,x\in (V^{\mathrm{ev}})^{\mathrm{an}} \mid |t_a|_x < 1 \text{ for all } a\in I_{\mathrm{ev}}'\,\} \subset U_2$, an arbitrary element $g\in\mathsf{Hod}(\mathbf{k})$ need not preserve the strict norm bound $|t_a|_x < 1$ if its matrix entries have negative valuation ($|g_{ab}|_{\mathbf{k}} > 1$). The subgroup of elements preserving $\mathbb D$ is characterized as follows:

\begin{lemma}\label{lem:polydisc-preservation}
Let $\mathcal{O}_{\mathbf{k}} := \{c \in \mathbf{k} \mid |c|_{\mathbf{k}} \le 1\}$ be the valuation ring of $\mathbf{k}$. Let $M_g$ denote the matrix of the induced action on the bounded even coordinates. The transformation $g$ maps the open unit polydisk $\mathbb D\subset U_2$ into itself if and only if all entries of $M_g$ belong to $\mathcal O_{\mathbf{k}}$. It restricts to an analytic automorphism of $\mathbb D$ if and only if both $M_g$ and $M_g^{-1}$ have entries in $\mathcal O_{\mathbf{k}}$, equivalently, \[   M_g\in   \operatorname{GL}_{|I_{\mathrm{ev}}'|}   (\mathcal O_{\mathbf{k}}). \]  Consequently, the subgroup
\[
  \mathsf{Hod}_{\mathrm{bd}}(\mathbf{k}) := \bigl\{\, g\in\mathsf{Hod}(\mathbf{k}) \;\big|\; M_g\in \mathrm{GL}_{|I_{\mathrm{ev}}'|}(\mathcal O_{\mathbf{k}}) \,\bigr\}
\]
acts on $B_X$ by analytic automorphisms.
\end{lemma}
\begin{proof}
By~\eqref{eq:Hod-splitting-W}, $\mathsf{Hod}(\mathbf{k})$ preserves the subspace $V^{\mathrm{ev}}$ spanned by $\{\Delta_a\}_{a\in I_{\mathrm{ev}}'}$, transforming the coordinates by $t'_a=\sum_{b\in I_{\mathrm{ev}}'} g_{ab}t_b$. If $|g_{ab}|_{\mathbf{k}}\le 1$ for all $a,b\in I_{\mathrm{ev}}'$, the ultrametric inequality yields $|t'_a|_x \le \max_b |g_{ab}|_{\mathbf{k}}|t_b|_x < 1$ for every $x\in\mathbb D$. Conversely, if $|g_{ab}|_{\mathbf{k}} > 1$ for some pair $(a,b)$, the density of $|\mathbf{k}^\times| = e^{\mathbb Q}$ in $\mathbb R_{>0}$ furnishes $c\in\mathbf{k}$ with $|g_{ab}|_{\mathbf{k}}^{-1} < |c|_{\mathbf{k}} < 1$; the $\mathbf{k}$-rational point of $\mathbb D$ with $t_b = c$ and $t_d = 0$ ($d\neq b$) then satisfies $|t'_a|_{\mathbf{k}} = |g_{ab}c|_{\mathbf{k}} > 1$ and leaves $\mathbb D$. Applying this to $g$ and $g^{-1}$ gives the result.
\end{proof}

\begin{definition}\label{def:hodge-fixed-locus}
Set $V^{\mathsf{Hod}}_{\mathbf{k}} := H^*(X,\mathbb Q)^{\mathsf{Hod}}\otimes_{\mathbb Q}\mathbf{k}$. The \emph{Hodge-fixed locus} $B_X^{\mathsf{Hod}} \subset B_X$ is the closed analytic subspace cut out by the vanishing of all odd coordinates $t_a$ ($a\in I_{\mathrm{odd}}$) and of all even coordinates $t_a$ ($a\in I_{\mathrm{ev}}'$) dual to the non-invariant $\mathsf{Hod}$-isotypic components of $\mathcal W$. Explicitly,
\[
  B_X^{\mathsf{Hod}} = U_1 \times U_2^{\mathsf{Hod}}, \qquad U_2^{\mathsf{Hod}} := \mathbb A^{1,\mathrm{an}}_{\mathbf{k}} \times \Bigl\{\, x\in \bigl((V^{\mathrm{ev}})^{\mathsf{Hod}}\bigr)^{\mathrm{an}} \;\Big|\; |t_a|_x < 1 \text{ for all } \Delta_a\in (V^{\mathrm{ev}})^{\mathsf{Hod}} \,\Bigr\}.
\]
\end{definition}

Because $B_X^{\mathsf{Hod}}$ is the product of the tube domain $U_1$, the analytic affine line $\mathbb A^{1,\mathrm{an}}_{\mathbf{k}}$, and an open unit polydisk of dimension $\dim_{\mathbb Q} H^*(X,\mathbb Q)^{\mathsf{Hod}} - \rho - 1$, it is a purely even, smooth, normal, and path-connected strictly $\mathbf{k}$-analytic space \cite[Exercise~2.3.3.6, Fact~4.3.1.1]{Temkin2011}. The invariant-coordinate description shows that every point of $B_X^{\mathsf{Hod}}$ is fixed under the algebraic linear action of $\mathsf{Hod}_{\mathbf{k}}$ on the parameter space. We stress that this does not mean that every $g\in\mathsf{Hod}(\mathbf{k})$ acts globally on $B_X$.  Nevertheless, every such linear transformation defines an analytic map on a sufficiently small germ around a fixed point, and the local analytic Hodge-group action factors through the finite-dimensional quotient described in \cite[\S5.2.2]{katzarkovpantevyu}.\footnote{More generally, the action of $\mathsf{Hod}$ on $H^*(X,\mathbb Q)$ factors through a finite-dimensional reductive quotient $G$, whose analytification acts as a local analytic group germ on the germ of $B_X$ along $B_X^{\mathsf{Hod}}$ \cite[\S5.2.2]{katzarkovpantevyu}; thus $B_X^{\mathsf{Hod}}$ depends only on the $\mathsf{Hod}$-representation on $H^*(X,\mathbb Q)$ and not on the choice of basis of $V^{\mathrm{ev}}$.}

\begin{lemma}\label{lem:euler-invariance}
The big quantum product $\star$ and the Euler vector field $\mathsf{Eu}$ are $\mathsf{Hod}_{\mathbf{k}}$-equivariant: for every $g\in\mathsf{Hod}(\mathbf{k})$ and every $b\in B_X(\mathbf{k})$ such that $g\cdot b\in B_X(\mathbf{k})$, one has
\[
  g\cdot (v\star_b w) = (g\cdot v)\star_{g\cdot b} (g\cdot w)\quad (v,w\in T_b B_X),\qquad g\cdot \mathsf{Eu}_b = \mathsf{Eu}_{g\cdot b}.
\]
In particular, at every $\mathbf{k}$-rational point $b\in B_X^{\mathsf{Hod}}(\mathbf{k})$, the Euler vector field and the quantum multiplication tensor are invariant under the algebraic Hodge-group representation on the tangent fiber. Equivalently,
 \[   \mathsf{Eu}_b   \in (T_bB_X)^{\mathsf{Hod}_{\mathbf{k}}},   \qquad   \boldsymbol\kappa_b   \in  \operatorname{End}_{\mathsf{Hod}_{\mathbf{k}}}   (T_bB_X). \]
 The corresponding analytic equivariance holds for the local group action wherever that action is defined.
\end{lemma}
\begin{proof}
The $\mathsf{Hod}_{\mathbf{k}}$-equivariance of $\star$ follows immediately from the $\mathsf{Hod}$-invariance of the Gromov--Witten correlators $\langle - \rangle_{n,\beta}$ and the Poincar\'{e} pairing $\eta_X$. For the Euler vector field, let $\mathsf{Gr}_{\mathsf{Eu}}\in\mathrm{End}(\mathcal W)$ be the linear operator acting on $\mathcal W\cap H^k(X,\mathbb Q)$ as multiplication by $\frac{2-k}{2}$. Because the weight cocharacter $f_1$ is central in $\mathsf{MT}$, the action of $\mathsf{Hod}$ preserves each degree $H^k(X,\mathbb Q)$ and therefore commutes with $\mathsf{Gr}_{\mathsf{Eu}}$. For $b\in B_X(\mathbf{k})$, define the \emph{position vector} $\gamma(b) := \sum_{a\in I\setminus\{1,\dots,\rho\}} t_a(b)\Delta_a \in \mathcal W\otimes_{\mathbb Q}\mathbf{k}$, which satisfies $\gamma(g\cdot b) = g\cdot\gamma(b)$. By Equation~\eqref{eq:Euler-global},
\[
  \mathsf{Eu}_b = c_1(T_X) + \mathsf{Gr}_{\mathsf{Eu}}\bigl(\gamma(b)\bigr).
\]
Since $c_1(T_X)\in \mathsf{NS}(X)$ is $\mathsf{Hod}$-invariant and $\mathsf{Gr}_{\mathsf{Eu}}$ is $\mathsf{Hod}$-equivariant, we obtain $g\cdot\mathsf{Eu}_b = c_1(T_X) + \mathsf{Gr}_{\mathsf{Eu}}(g\cdot\gamma(b)) = \mathsf{Eu}_{g\cdot b}$. When $b\in B_X^{\mathsf{Hod}}(\mathbf{k})$, we have $g\cdot b = b$ for all $g\in\mathsf{Hod}_{\mathbf{k}}$, which yields the final assertion.
\end{proof}

At any $\mathbf{k}$-rational point $b \in B_X^{\mathsf{Hod}}(\mathbf{k})$, the tangent space $T_b B_X \cong H^\ast(X,\mathbf{k})$ carries two canonical decompositions:
\begin{enumerate}
  \item \emph{The Isotypic Decomposition.}
    By the pro-reductivity of $\mathsf{Hod}_{\mathbf{k}}$, the representation $T_b B_X \cong H^*(X,\mathbf{k})$ decomposes into its isotypic components:
    \[
      T_b B_X = \bigoplus_{\gamma \in \mathrm{Irrep}(\mathsf{Hod}_{\mathbf{k}})} (T_b B_X)_\gamma,
    \]
    which is independent of $b\in B_X^{\mathsf{Hod}}(\mathbf{k})$.

  \item \emph{The Generalized Eigenspace Decomposition.}
    Define the \emph{Euler operator} at $b$ to be the $\mathbf{k}$-linear endomorphism
    \[
      \boldsymbol\kappa_b\colon T_b B_X \longrightarrow T_b B_X,\qquad \boldsymbol\kappa_b(v) := \mathsf{Eu}_b \star_b v.
    \]
    Since $\mathbf{k}$ is algebraically closed and $\dim_{\mathbf{k}} T_b B_X = D < \infty$, $T_b B_X$ decomposes into the generalized eigenspaces of $\boldsymbol\kappa_b$:
    \[
      T_b B_X = \bigoplus_{\lambda \in \operatorname{spec}(\boldsymbol\kappa_b)} \mathcal{V}_{\lambda, b},
      \qquad
      \mathcal{V}_{\lambda,b} := \ker\bigl((\boldsymbol\kappa_b -\lambda\operatorname{id})^D \bigr).
    \]
\end{enumerate}

At a point $b\in B_X^{\mathsf{Hod}}(\mathbf{k})$, Lemma~\ref{lem:euler-invariance} makes the Euler operator $\mathsf{Hod}_{\mathbf{k}}$-equivariant:
\[
  \boldsymbol\kappa_b \in \mathrm{End}_{\mathsf{Hod}_{\mathbf{k}}}(T_b B_X).
\]
Consequently, $\boldsymbol\kappa_b$ preserves each isotypic component $(T_b B_X)_\gamma$.  By the Chinese Remainder Theorem applied to the minimal polynomial of $\boldsymbol\kappa_b$, the projection onto each generalized eigenspace $\mathcal{V}_{\lambda,b}$ along $\bigoplus_{\mu\neq\lambda}\mathcal{V}_{\mu,b}$, called the \emph{spectral projector} onto $\mathcal{V}_{\lambda,b}$, is a polynomial in $\boldsymbol\kappa_b$; hence every $\mathcal{V}_{\lambda, b}$ is a $\mathsf{Hod}_{\mathbf{k}}$-subrepresentation of $T_b B_X$.

To track how the generalized eigenspaces $\mathcal{V}_{\lambda,b}$ vary with $b\in B_X^{\mathsf{Hod}}(\mathbf{k})$, consider the characteristic polynomial of $\boldsymbol\kappa_b$:
\[
  \chi_b(\lambda) := \det(\lambda \operatorname{id}_{T_b B_X} - \boldsymbol\kappa_b) = \lambda^D + \sum_{i=1}^D a_i(b) \lambda^{D-i},
\]
whose coefficients $a_i \in \mathcal{O}(B_X^{\mathsf{Hod}})$ are global analytic functions on $B_X^{\mathsf{Hod}}$ by Lemma~\ref{lem:quantum-analytic-product}. For each $b\in B_X^{\mathsf{Hod}}(\mathbf{k})$, let $N(b) := |\operatorname{spec}(\boldsymbol\kappa_b)|$ denote the number of distinct roots of $\chi_b(\lambda)$ in $\mathbf{k}$, which equals the degree of the square-free polynomial
\[
  \chi_b^{\mathrm{red}}(\lambda) := \frac{\chi_b(\lambda)}{\gcd\bigl(\chi_b(\lambda),\chi_b'(\lambda)\bigr)},\qquad N(b) = \deg \chi_b^{\mathrm{red}} = D - \deg\gcd(\chi_b,\chi_b').
\]
Let $N_{\max} := \max_{b\in B_X^{\mathsf{Hod}}(\mathbf{k})} N(b)$ be the maximal number of distinct eigenvalues attained on $B_X^{\mathsf{Hod}}(\mathbf{k})$, and set $r := D - N_{\max}$. Since $N(b) = D - \deg\gcd(\chi_b,\chi_b')$, the condition $N(b) < N_{\max}$ is equivalent to $\deg\gcd(\chi_b,\chi_b') > r$, which is cut out by the vanishing of the subresultant determinants of the Sylvester matrix of $(\chi_b,\chi_b')$ through index $r$. Because the coefficients of $\chi_b$ are analytic on $B_X^{\mathsf{Hod}}$, these equations define a proper closed analytic subset $Z_{\mathrm{nonmax}}\subsetneq B_X^{\mathsf{Hod}}$. We define the \emph{generic Hodge-fixed locus} as its open complement
\[
  \mathcal U_X := B_X^{\mathsf{Hod}}\setminus Z_{\mathrm{nonmax}},
\]
whose $\mathbf{k}$-rational points are precisely those $b\in B_X^{\mathsf{Hod}}(\mathbf{k})$ with $N(b) = N_{\max}$.

Because $B_X^{\mathsf{Hod}}$ is smooth and connected, it is normal and irreducible, so the open subset $\mathcal U_X$ is smooth, normal, and dense in $B_X^{\mathsf{Hod}}$ \cite[Lemme~4.27 and Proposition~5.12]{Ducros2009}. Moreover, $\mathcal U_X$ is connected: any clopen decomposition of $\mathcal U_X$ produces a bounded analytic idempotent on $\mathcal U_X$, which extends across $Z_{\mathrm{nonmax}}$ to a global analytic function on $B_X^{\mathsf{Hod}}$ by the non-Archimedean first Riemann extension theorem \cite{Bartenwerfer1976} (applied locally on affinoid domains via \cite[\S3.3]{Berkovich1990}); density forces the extension to remain idempotent, and connectedness of $B_X^{\mathsf{Hod}}$ forces it to be constant. Consequently, $\mathcal U_X$ is connected and therefore path-connected \cite[Theorem~3.2.1]{Berkovich1990}.

\begin{lemma}[{\cite{katzarkovpantevyu}}]\label{lem:rigid_rep}
For every $\mathbf{k}$-rational point $b \in \mathcal{U}_X(\mathbf{k})$ and every eigenvalue $\lambda \in \operatorname{spec}(\boldsymbol\kappa_b)$, the $\mathsf{Hod}_{\mathbf{k}}$-representation $\mathcal{V}_{\lambda, b}$ descends uniquely up to isomorphism to a finite-dimensional $\overline{\mathbb{Q}}$-linear representation of $\mathsf{Hod}_{\overline{\mathbb{Q}}}$. Moreover, the unordered multiset of isomorphism classes
\[
  \bigl\{\, [\mathcal V_{\lambda,b}] \;\big|\; \lambda\in\operatorname{spec}(\boldsymbol\kappa_b) \,\bigr\}
\]
(with one entry for each of the $N_{\max}$ distinct eigenvalues of $\boldsymbol\kappa_b$) is independent of $b\in\mathcal U_X(\mathbf{k})$.
\end{lemma}
\begin{proof}
Because $\mathsf{Hod}$ is a pro-reductive group scheme over $\mathbb Q$, all of its irreducible representations split over $\overline{\mathbb Q}$, and the isotypic components of $H^*(X,\mathbf{k}) = H^*(X,\overline{\mathbb Q})\otimes_{\overline{\mathbb Q}}\mathbf{k}$ are the base changes from $\overline{\mathbb Q}$ to $\mathbf{k}$ of the isotypic components of $H^*(X,\overline{\mathbb Q})$. Since $\mathcal V_{\lambda,b}$ is a finite-dimensional $\mathsf{Hod}_{\mathbf{k}}$-subrepresentation of $H^{\ast}(X,\mathbf{k})$, its isomorphism class is uniquely determined by the multiplicities of the irreducible constituents of $H^{\ast}(X,\overline{\mathbb Q})$ occurring in it, and therefore descends uniquely up to isomorphism (though not as a canonical embedded subspace of $H^{\ast}(X,\overline{\mathbb Q})$) to a $\mathsf{Hod}_{\overline{\mathbb Q}}$-representation.

On $\mathcal U_X$, the square-free polynomial $\chi_b^{\mathrm{red}}(\lambda)$ has constant degree $N_{\max}$ and nowhere-vanishing discriminant, so it defines a finite \'{e}tale cover $\pi\colon \tilde{\mathcal U}_X\to\mathcal U_X$ whose fiber over $b\in\mathcal U_X(\mathbf{k})$ consists of the pairs $(b,\lambda)$ with $\lambda\in\operatorname{spec}(\boldsymbol\kappa_b)$ (see Section~\ref{sec:Hodge-Atoms}). Over $\tilde{\mathcal U}_X$, the spectral projector onto $\mathcal V_{\lambda,b}$ varies analytically as a $\mathsf{Hod}_{\mathbf{k}}$-equivariant idempotent of the pullback of $T_{B_X}$. Restricting this idempotent to each isotypic component of $H^*(X,\mathbf{k})$ and taking its trace yields a locally constant integer on $\tilde{\mathcal U}_X$. Thus the isomorphism class $[\mathcal V_{\lambda,b}]$ is constant on each connected component of $\tilde{\mathcal U}_X$. Since every connected component of the finite \'{e}tale cover $\tilde{\mathcal U}_X$ surjects onto the connected base $\mathcal U_X$ with constant degree, the multiset of isomorphism classes $\{[\mathcal V_{\lambda,b}] \mid \lambda\in\operatorname{spec}(\boldsymbol\kappa_b)\}$ is independent of $b\in\mathcal U_X(\mathbf{k})$.
\end{proof}

\begin{definition}\label{def:coarse-atom}
A \emph{coarse Hodge atom} of $X$ is the isomorphism class $\alpha = [E^\alpha]$ of a $\mathsf{Hod}_{\overline{\mathbb{Q}}}$-representation occurring as $\mathcal{V}_{\lambda, b}$ for some $b \in \mathcal{U}_X(\mathbf{k})$ and $\lambda \in \operatorname{spec}(\boldsymbol\kappa_b)$. The \emph{multiplicity} of a coarse Hodge atom $\alpha$ in $X$ is the number of distinct eigenvalues $\lambda \in \operatorname{spec}(\boldsymbol\kappa_b)$ (at any $b \in \mathcal{U}_X(\mathbf{k})$) for which $\mathcal{V}_{\lambda, b}$ belongs to the isomorphism class $\alpha$.\footnote{Note that the multiplicity of $\alpha$ counts the number of distinct eigenvalues $\lambda$ whose generalized eigenspace is isomorphic to $E^\alpha$, whereas the algebraic multiplicity of $\lambda$ as a root of $\chi_b$ equals $\dim_{\overline{\mathbb Q}} E^\alpha$.}
\end{definition}

To attach numerical Hodge-theoretic invariants to a coarse Hodge atom $\alpha = [E^\alpha]$, fix an embedding $\overline{\mathbb{Q}} \hookrightarrow \mathbb{C}$ and consider the complexified $\mathsf{Hod}_{\mathbb{C}}$-representation $E^\alpha_{\mathbb{C}} := E^\alpha \otimes_{\overline{\mathbb{Q}}} \mathbb{C}$. Let $\mathsf{H}_{\mathbb{C}} \cong \mathbb{G}_{m, \mathbb{C}} \subset \mathsf{Hod}_{\mathbb{C}}$ denote the algebraic one-parameter subgroup induced by the cocharacter that acts on the $(p,q)$-component of any pure polarizable Hodge structure as multiplication by $z^{p-q}$ (which acts trivially on all Tate objects $\mathbb Q(n)$ since $p-q=0$ for type $(-n,-n)$, and therefore factors through $\mathsf{Hod}_{\mathbb C} = \ker f_{2,\mathbb C}$). The action of $\mathsf{H}_{\mathbb{C}}$ endows $E^\alpha_{\mathbb{C}}$ with a canonical $\mathbb{Z}$-grading, called the \emph{Hochschild grading}, recording the weight difference $p-q$.\footnote{Under a different choice of complex fiber functor, the cocharacter $\mathsf H_{\mathbb C}$ is conjugated inside $\mathsf{Hod}_{\mathbb C}$, which leaves the dimensions of its weight spaces invariant.}

\begin{definition}\label{def:hodge_atom_invariants}
For a coarse Hodge atom $\alpha = [E^\alpha]$, we define:
\begin{enumerate}
  \item the \emph{Hodge-invariant rank}, i.e., the dimension of the space of Hodge classes in $E^\alpha$ (Lemma~\ref{lem:hod-invariants-are-hodge-classes}),
    \[
      \rho_\alpha := \dim_{\mathbb{C}} \bigl( E^\alpha_{\mathbb{C}} \bigr)^{\mathsf{Hod}_{\mathbb{C}}} = \dim_{\overline{\mathbb Q}} (E^\alpha)^{\mathsf{Hod}_{\overline{\mathbb Q}}};
    \]
  \item the \emph{Hodge polynomial} $P_\alpha(t) \in \mathbb{Z}[t, t^{-1}]$, defined as the Laurent generating polynomial of the Hochschild weight spaces of $E^\alpha_{\mathbb C}$:
    \[
      P_\alpha(t) := \sum_{k \in \mathbb{Z}} \nu_k(\alpha)\, t^k,
      \qquad
      \nu_k(\alpha) := [t^k]P_\alpha(t) = \dim_{\mathbb{C}} \bigl( (E^\alpha_{\mathbb{C}})_k \bigr),
    \]
    where $(E^\alpha_{\mathbb{C}})_k := \{\, v\in E^\alpha_{\mathbb C} \mid z\cdot v = z^k v \text{ for all } z\in\mathsf H_{\mathbb C}(\mathbb C)=\mathbb C^\times \,\}$.
\end{enumerate}
\end{definition}

\begin{remark}\label{rem:atomic-pairing}
For every coarse Hodge atom $\alpha$ of a smooth projective variety $X$, the Hodge polynomial is palindromic:
\[
  P_\alpha(t) = P_\alpha(t^{-1}).
\]
Indeed, at any $b \in \mathcal{U}_X(\mathbf{k})$, the Frobenius property $\eta_X(\mathsf{Eu}_b\star_b v, w) = \eta_X(v, \mathsf{Eu}_b\star_b w)$ implies that $\boldsymbol\kappa_b$ is self-adjoint with respect to $\eta_X$. Generalized eigenspaces for distinct eigenvalues $\lambda\neq\mu$ are therefore mutually orthogonal: if $(\boldsymbol\kappa_b-\lambda)^D v = 0$ and $w\in\mathcal V_{\mu,b}$, then $\boldsymbol\kappa_b-\lambda$ is invertible on $\mathcal V_{\mu,b}$, so writing $w=(\boldsymbol\kappa_b-\lambda)^D w'$ gives $\eta_X(v,w)=\eta_X((\boldsymbol\kappa_b-\lambda)^D v, w')=0$. Thus $\eta_X$ restricts to a nondegenerate $\mathsf{Hod}_{\mathbf{k}}$-invariant bilinear form on every generalized eigenspace $\mathcal V_{\lambda,b}$. After extending scalars to $\mathbb C$ to pass to the Hochschild grading, this form pairs the weight-$k$ subspace nondegenerately with the weight-$(-k)$ subspace, giving $\dim(E^\alpha_{\mathbb C})_k = \dim(E^\alpha_{\mathbb C})_{-k}$ and hence $P_\alpha(t)=P_\alpha(t^{-1})$. This reciprocity relies on the Frobenius pairing inherited from quantum cohomology: an abstract $\mathsf{Hod}_{\overline{\mathbb Q}}$-representation need not admit such a pairing (compare the last sentence of \cite[Remark~5.27]{katzarkovpantevyu}, which is stated for a general Hodge atom).
\end{remark}

\subsection{Algebra structure on coarse Hodge atoms}

In addition to their $\mathsf{Hod}_{\mathbf{k}}$-module structure, the generalized eigenspaces $\mathcal{V}_{\lambda, b}$ inherit a unital algebra structure from the quantum product $\star_b$, which implies a universal lower bound on $\rho_\alpha$.

\begin{lemma}\label{lem:eigenspace-algebra}
At any $b \in \mathcal{U}_X(\mathbf{k})$, the generalized eigenspaces $\mathcal{V}_{\lambda, b}$ ($\lambda \in \operatorname{spec}(\boldsymbol\kappa_b)$) are mutually orthogonal $\mathbb{Z}/2\mathbb{Z}$-graded ideals of $(T_b B_X, \star_b)$, satisfying $\mathcal{V}_{\lambda, b} \star_b \mathcal{V}_{\mu, b} = 0$ for $\lambda \neq \mu$. Consequently, $(T_b B_X,\star_b) = \prod_{\lambda\in\operatorname{spec}(\boldsymbol\kappa_b)} (\mathcal V_{\lambda,b},\star_b)$ is a direct product of unital graded-commutative associative algebras, where the unit of $\mathcal V_{\lambda,b}$ is the nonzero idempotent $e_{\lambda,b}$ obtained by projecting the global unit $\mathbf{1}\in T_b B_X$ onto $\mathcal V_{\lambda,b}$.
\end{lemma}
\begin{proof}
Since $\mathsf{Eu}_b$ is even, associativity of $\star_b$ gives $(\boldsymbol\kappa_b-\lambda)^m(v\star_b w) = \bigl((\boldsymbol\kappa_b-\lambda)^m v\bigr)\star_b w$ for all $v,w\in T_b B_X$. Hence each $\mathcal V_{\lambda,b}$ is a two-sided graded ideal of $(T_b B_X,\star_b)$, and for $\lambda\neq\mu$ one has $\mathcal V_{\lambda,b}\star_b\mathcal V_{\mu,b}\subseteq \mathcal V_{\lambda,b}\cap\mathcal V_{\mu,b} = 0$. Decomposing $\mathbf{1} = \sum_\mu e_{\mu,b}$ with $e_{\mu,b}\in\mathcal V_{\mu,b}$ then gives $v = \mathbf{1}\star_b v = e_{\lambda,b}\star_b v$ for all $v\in\mathcal V_{\lambda,b}$.
\end{proof}

\begin{lemma}[{\cite{katzarkovpantevyu}}]\label{lem:rho-geq-1}
For every coarse Hodge atom $\alpha$, the dimension of its $\mathsf{Hod}$-invariant subspace satisfies
\[
  \rho_\alpha \geq 1.
\]
Specifically, for any $\mathcal V_{\lambda,b}$ representing $\alpha$, the idempotent unit $e_{\lambda, b} \in \mathcal{V}_{\lambda, b}$ is a nonzero $\mathsf{Hod}_{\mathbf{k}}$-invariant vector.
\end{lemma}
\begin{proof}
Because the spectral projector onto $\mathcal V_{\lambda,b}$ is a polynomial in the $\mathsf{Hod}_{\mathbf{k}}$-equivariant operator $\boldsymbol\kappa_b$ and the global unit $\mathbf{1}\in H^0(X,\mathbf{k})$ is $\mathsf{Hod}_{\mathbf{k}}$-invariant, its image $e_{\lambda,b}\in\mathcal V_{\lambda,b}$ is $\mathsf{Hod}_{\mathbf{k}}$-invariant. Since $\mathcal V_{\lambda,b}\neq 0$, its identity element $e_{\lambda,b}$ is nonzero, so $\rho_\alpha = \dim_{\mathbf{k}}(\mathcal V_{\lambda,b})^{\mathsf{Hod}_{\mathbf{k}}} \ge 1$.
\end{proof}

\subsection{Coarse Hodge atoms and birational geometry}
\label{sec:birational-geometry-atoms}

Let $\mathsf{Atoms}_{\mathrm{coarse}}$ denote the set of all coarse Hodge atoms that occur with positive multiplicity in at least one smooth complex projective variety $X$ (a subset of the set of isomorphism classes of finite-dimensional algebraic representations of $\mathsf{Hod}_{\overline{\mathbb Q}}$). We denote by $\mathbb{Z}^{\oplus\mathsf{Atoms}_{\mathrm{coarse}}}$ the free abelian group on $\mathsf{Atoms}_{\mathrm{coarse}}$ and by $\mathbb{Z}_{\ge 0}^{\oplus\mathsf{Atoms}_{\mathrm{coarse}}} \subset \mathbb{Z}^{\oplus\mathsf{Atoms}_{\mathrm{coarse}}}$ the free commutative monoid of formal non-negative integer linear combinations.

\begin{remark}\label{eq:product-ring-structure}
Throughout these lectures we use only the additive structure on formal sums of atoms and refer to~\cite[\S\S5.2.6.1 and~5.3.2]{katzarkovpantevyu} for the multiplication obtained by decomposing Cartesian products of
varieties into atoms.
\end{remark}

\begin{definition}
The \emph{coarse chemical formula} of a smooth complex projective variety $X$ is the element
\[
  \mathsf{CF}_{\mathrm{coarse}}(X) := \sum_{\lambda\in\operatorname{spec}(\boldsymbol\kappa_b)} [\mathcal V_{\lambda,b}] = \sum_{j=1}^m c_j \alpha_j \;\in\; \mathbb{Z}_{\ge 0}^{\oplus\mathsf{Atoms}_{\mathrm{coarse}}},
\]
evaluated at any $b\in\mathcal U_X(\mathbf{k})$, where $\alpha_1,\dots,\alpha_m\in\mathsf{Atoms}_{\mathrm{coarse}}$ are the distinct coarse Hodge atoms of $X$ and $c_j\in\mathbb Z_{>0}$ are their multiplicities (Definition~\ref{def:coarse-atom}).
\end{definition}

We now determine how $\mathsf{CF}_{\mathrm{coarse}}(X)$ behaves under disjoint unions, blowups, and projective bundles.

\begin{lemma}\label{lem:disjoint-union-coarse}
For any smooth complex projective varieties $X_1$ and $X_2$,
\[
  \mathsf{CF}_{\mathrm{coarse}}(X_1 \sqcup X_2) = \mathsf{CF}_{\mathrm{coarse}}(X_1) + \mathsf{CF}_{\mathrm{coarse}}(X_2).
\]
\end{lemma}
\begin{proof}
By Sections~\ref{sec:disjoint-union} and~\ref{sec:quantum-as-tangent}, $B_{X_1\sqcup X_2} = B_{X_1}\times B_{X_2}$ with $B_{X_1\sqcup X_2}^{\mathsf{Hod}} = B_{X_1}^{\mathsf{Hod}}\times B_{X_2}^{\mathsf{Hod}}$, and at $b=(b_1,b_2)$ the Euler operator splits block-diagonally as $\boldsymbol\kappa_b = \boldsymbol\kappa_{b_1}\oplus\boldsymbol\kappa_{b_2}$. On each factor $B_{X_i}$, the Fundamental Class Axiom~(A4) implies that $\star_{b_i}$ is independent of the unit coordinate $t_{0,i}$, while $\mathsf{Eu}_{b_i} = t_{0,i}\mathbf{1}_{X_i} + w_i$ with $w_i$ independent of $t_{0,i}$, so $\boldsymbol\kappa_{b_i} = t_{0,i}\operatorname{id} + (w_i\star_{b_i}-)$. Varying $t_{0,1}$ and $t_{0,2}$ independently shifts the spectra of $\boldsymbol\kappa_{b_1}$ and $\boldsymbol\kappa_{b_2}$ relative to one another without altering their generalized eigenspace representations. Thus the resultant $\mathrm{Res}(\chi_{b_1},\chi_{b_2})$ is nonvanishing on a dense open analytic subset of $\mathcal U_{X_1}\times\mathcal U_{X_2}$, which therefore coincides with $\mathcal U_{X_1\sqcup X_2}$. At any point $b=(b_1,b_2)\in\mathcal U_{X_1\sqcup X_2}(\mathbf{k})$, $\operatorname{spec}(\boldsymbol\kappa_{b_1})$ and $\operatorname{spec}(\boldsymbol\kappa_{b_2})$ are disjoint, so each generalized eigenspace of $\boldsymbol\kappa_b$ is a generalized eigenspace of either $\boldsymbol\kappa_{b_1}$ or $\boldsymbol\kappa_{b_2}$.
\end{proof}

Next, let $\pi \colon \widetilde{X} = \mathrm{Bl}_Z X \to X$ be the blowup of $X$ along a smooth closed subvariety $Z\subset X$ of codimension $r\ge 2$, and set $X' := X \sqcup Z^{\sqcup (r-1)}$. By Theorem~\ref{thm:blowup-existence}, there exist nonempty path-connected open analytic domains $U_{\widetilde X}\subseteq B_{\widetilde X}$ and $U_{X'}\subseteq B_{X'}$ and an isomorphism of pre-$F$-manifolds with Euler vector field $\Psi \colon U_{\widetilde{X}} \xrightarrow{\sim} U_{X'}$.

\begin{lemma}\label{lem:psi-hod-equivariant}
With the algebraic initial data of the formal blowup decomposition fixed compatibly with the Hodge structure \cite[Proposition~8, Lemma~10, and Corollary~11]{Iritani2026BlowupNotes}, the analytic isomorphism $\Psi\colon U_{\widetilde X}\xrightarrow{\sim} U_{X'}$ of \cite[Theorem~4.5 and \S5.2.4]{katzarkovpantevyu} and its tangent map $d\Psi$ are $\mathsf{Hod}_{\mathbf{k}}$-equivariant wherever the group action is defined, and $\Psi$ restricts to an isomorphism between the nonempty open domains $U_{\widetilde X}^{\mathsf{Hod}}:= U_{\widetilde X}\cap B_{\widetilde X}^{\mathsf{Hod}}$ and $U_{X'}^{\mathsf{Hod}}:= U_{X'}\cap B_{X'}^{\mathsf{Hod}}$. The same holds for the projective-bundle isomorphism $\Psi\colon U_{\mathbb P(V)}\xrightarrow{\sim} U_{X^{\sqcup r}}$ of Theorem~\ref{thm:quantum-LH-existence} and \cite[Theorem~4.11 and \S5.2.5]{katzarkovpantevyu}.
\end{lemma}
\begin{proof}
Consider first the blowup comparison. Because the quantum product, descendant fundamental solutions, and Poincar\'e pairing are $\mathsf{Hod}$-equivariant, Iritani proves via Birkhoff factorization that the formal blowup coordinate maps $(\tau,\varsigma_0,\ldots,\varsigma_{r-2})$ and the quantum $D$-module isomorphism are $\mathsf{Hod}$-equivariant, and in particular that the shifted initial basepoints $(\tau^\circ,\varsigma_j^\circ)$ corresponding to the small-quantum locus $\tilde\tau=0$ of $\widetilde X$ consist entirely of $\mathsf{Hod}$-invariant Hodge classes \cite[Proposition~8, Lemma~10, and Corollary~11]{Iritani2026BlowupNotes}; we can promote this formal decomposition to Berkovich analytic domains via \cite[Theorem~4.5 and \S5.2.4]{katzarkovpantevyu}. Note that $\mathsf{Hod}_{\mathbf{k}}$ acts trivially on the Novikov coordinates (since $\mathsf{NS}\otimes\mathbb Q$ is $\mathsf{Hod}$-invariant), fixing the $q$-scaling freedom in \cite[Theorem~5.24]{hinault2024decompositionframingfbundlesapplications} so that uniqueness of the framing carries $\mathsf{Hod}_{\mathbf{k}}$-equivariance to $\Psi$ and $d\Psi$ wherever the local action is defined. Moreover, in the analytic comparison domain $U_{\widetilde X}$ of \cite[Theorem~4.5]{katzarkovpantevyu} (where the inverse exceptional-line parameter $q_{\mathrm{exc}}^{-1}$ and ambient Novikov variables have sufficiently small norm in $\mathbf k$), the small-quantum points $\tilde\tau=0$ belong to $U_{\widetilde X}\cap B_{\widetilde X}^{\mathsf{Hod}}$, and their images $(\tau^\circ,\varsigma_j^\circ)$ have $\mathsf{Hod}$-invariant coordinates whose non-unit components have norm strictly less than $1$ while the degree-zero unit shifts lie in $\mathbb A^{1,\mathrm{an}}_{\mathbf k}$. It follows that $\Psi$ maps these small-quantum points into $U_{X'}\cap B_{X'}^{\mathsf{Hod}}$. Because $U_{\widetilde X}$ and $U_{X'}$ are open, $U_{\widetilde X}^{\mathsf{Hod}}$ and $U_{X'}^{\mathsf{Hod}}$ are nonempty open analytic subspaces of the respective Hodge-fixed loci, identified equivariantly by $\Psi$. The projective-bundle case follows by the same argument from \cite[Theorem~4.11 and \S5.2.5]{katzarkovpantevyu}, where the Hensel root shifts along the fiber hyperplane polynomial lie on the invariant unit lines of $X^{\sqcup r}$.
\end{proof}

\begin{proposition}\label{prop:blowup-bundle-coarse}
Let $X$ be a smooth complex projective variety.
\begin{enumerate}
\item For the blowup $\widetilde X = \mathrm{Bl}_Z X$ along a smooth closed subvariety $Z\subset X$ of codimension $r\ge 2$,
\begin{equation}\label{eq:blowup_chemical}
  \mathsf{CF}_{\mathrm{coarse}}(\widetilde{X}) = \mathsf{CF}_{\mathrm{coarse}}(X) + (r-1)\mathsf{CF}_{\mathrm{coarse}}(Z).
\end{equation}
\item For the projective bundle $\mathbb P(V)\to X$ of a vector bundle $V\to X$ of rank $r\ge 1$,
\begin{equation}\label{eq:bundle_chemical}
  \mathsf{CF}_{\mathrm{coarse}}\bigl(\mathbb P(V)\bigr) = r\,\mathsf{CF}_{\mathrm{coarse}}(X).
\end{equation}
\end{enumerate}
Consequently, $\mathsf{CF}_{\mathrm{coarse}}$ descends to a group homomorphism on the Grothendieck ring of complex varieties,
\[
  \mathsf{cf}_{\mathrm{coarse}}\colon K_0(\mathrm{Var}_{\mathbb C}) \longrightarrow \mathbb{Z}^{\oplus\mathsf{Atoms}_{\mathrm{coarse}}}.
\]
\end{proposition}
\begin{proof}
In the blowup case, set $X' := X\sqcup Z^{\sqcup(r-1)}$. Since $B_{\widetilde X}^{\mathsf{Hod}}\setminus\mathcal U_{\widetilde X}$ and $B_{X'}^{\mathsf{Hod}}\setminus\mathcal U_{X'}$ are proper closed analytic subsets with empty interior, their intersections with the nonempty open comparison domains $U_{\widetilde X}^{\mathsf{Hod}}$ and $U_{X'}^{\mathsf{Hod}}$ are nowhere dense; hence $U_{\widetilde X}^{\mathsf{Hod}} \cap \mathcal U_{\widetilde X} \cap \Psi^{-1}(\mathcal U_{X'})$ is a nonempty open analytic subspace. Since $\mathbf{k}$ is algebraically closed, we may choose a $\mathbf{k}$-rational point $b$ in this intersection. At $b$, Lemma~\ref{lem:psi-hod-equivariant} and Theorem~\ref{thm:blowup-existence} imply that $d\Psi_b\colon T_b B_{\widetilde X}\xrightarrow{\sim} T_{\Psi(b)}B_{X'}$ is a $\mathsf{Hod}_{\mathbf{k}}$-equivariant algebra isomorphism intertwining $\boldsymbol\kappa_{\widetilde X,b}$ and $\boldsymbol\kappa_{X',\Psi(b)}$, so it maps the generalized eigenspaces of $\boldsymbol\kappa_{\widetilde X,b}$ isomorphically onto those of $\boldsymbol\kappa_{X',\Psi(b)}$. Applying Lemma~\ref{lem:disjoint-union-coarse} gives~\eqref{eq:blowup_chemical}. The projective-bundle formula~\eqref{eq:bundle_chemical} follows identically from Theorem~\ref{thm:quantum-LH-existence} and Lemma~\ref{lem:psi-hod-equivariant}.

Finally, by Bittner's presentation \cite{Bittner_2004}, $K_0(\mathrm{Var}_{\mathbb C})$ is generated by isomorphism classes of smooth projective varieties subject to $[X_1\sqcup X_2] = [X_1]+[X_2]$ and the blowup relation $[\widetilde X] - [E] = [X] - [Z]$, where $E\cong\mathbb P(N_{Z/X})$ is a $\mathbb P^{r-1}$-bundle over $Z$. Combining~\eqref{eq:blowup_chemical} and~\eqref{eq:bundle_chemical} gives
\begin{align*}
  \mathsf{CF}_{\mathrm{coarse}}(\widetilde X) - \mathsf{CF}_{\mathrm{coarse}}(E)
  &= \bigl(\mathsf{CF}_{\mathrm{coarse}}(X) + (r-1)\mathsf{CF}_{\mathrm{coarse}}(Z)\bigr) - r\,\mathsf{CF}_{\mathrm{coarse}}(Z) \\
  &= \mathsf{CF}_{\mathrm{coarse}}(X) - \mathsf{CF}_{\mathrm{coarse}}(Z),
\end{align*}
so $\mathsf{CF}_{\mathrm{coarse}}$ extends uniquely to $K_0(\mathrm{Var}_{\mathbb C})$.
\end{proof}

To turn Proposition~\ref{prop:blowup-bundle-coarse} into a birational obstruction, we combine it with the Weak Factorization Theorem of Abramovich, Karu, Matsuki, and W{\l}odarczyk \cite{AKMW2002}, which states that any birational map $\phi\colon X\dashrightarrow Y$ between smooth complex projective varieties factors into a finite sequence of blowups and blowdowns along smooth centers of codimension at least $2$. Applying~\eqref{eq:blowup_chemical} at each step of a weak factorization yields:

\begin{theorem}\label{thm:birational_cobordism}
If $X$ and $Y$ are birationally equivalent smooth complex projective varieties of dimension $d$, there exist smooth complex projective varieties $W_j$ and $W'_k$ of dimension at most $d-2$ and integers $r_j, r'_k \ge 2$ such that
\[
  \mathsf{CF}_{\mathrm{coarse}}(X) + \sum_j (r_j - 1)\,\mathsf{CF}_{\mathrm{coarse}}(W_j) = \mathsf{CF}_{\mathrm{coarse}}(Y) + \sum_k (r_k' - 1)\,\mathsf{CF}_{\mathrm{coarse}}(W'_k).
\]
\end{theorem}

\begin{theorem}[{\cite[Prop.~5.30]{katzarkovpantevyu}}]\label{thm:non-rationality-atoms}
Let $X$ be a smooth complex projective variety of dimension $d \ge 2$. If $\mathsf{CF}_{\mathrm{coarse}}(X)$ contains a coarse Hodge atom $\alpha$ that does not appear in $\mathsf{CF}_{\mathrm{coarse}}(W)$ for any smooth complex projective variety $W$ with $\dim_{\mathbb C} W \le d-2$, then $X$ is not rational.
\end{theorem}
\begin{proof}
The projective-bundle formula~\eqref{eq:bundle_chemical} gives
\[
  \mathsf{CF}_{\mathrm{coarse}}(\mathbb P^d) = (d+1)\mathsf{CF}_{\mathrm{coarse}}(\mathrm{pt}).
\]
If $X$ were rational, applying Theorem~\ref{thm:birational_cobordism} with $Y=\mathbb P^d$ would express $\mathsf{CF}_{\mathrm{coarse}}(X) + \sum_j (r_j-1)\mathsf{CF}_{\mathrm{coarse}}(W_j)$ as a non-negative linear combination of coarse atoms of $\mathrm{pt}$ and of the centers $W'_k$, all of which have dimension at most $d-2$. Since coefficients in $\mathbb Z_{\ge 0}^{\oplus\mathsf{Atoms}_{\mathrm{coarse}}}$ are non-negative, every coarse atom occurring in $\mathsf{CF}_{\mathrm{coarse}}(X)$ would have to occur in some smooth projective variety of dimension at most $d-2$, contradicting the hypothesis.
\end{proof}

\subsection{Coarse Hodge atoms in dimensions at most two}
\label{sec:atoms-small-dim}

To apply Theorem~\ref{thm:non-rationality-atoms} to threefolds and fourfolds, we classify the coarse Hodge atoms of smooth projective varieties of dimension at most two. We begin with a general rigidity lemma for varieties with numerically effective canonical class:

\begin{lemma}[{\cite[Lemma~5.24]{katzarkovpantevyu}}]\label{lem:nef-canonical}
Let $X$ be a connected smooth complex projective variety whose canonical class $K_X$ is numerically effective (nef). Then at every point $b\in B_X^{\mathsf{Hod}}(\mathbf{k})$, the Euler operator $\boldsymbol\kappa_b$ has the single eigenvalue $t_0(b)$, and hence
\[
  \mathsf{CF}_{\mathrm{coarse}}(X) = 1\cdot\bigl[H^*(X,\overline{\mathbb Q})\bigr].
\]
\end{lemma}
\begin{proof}
Let $b\in B_X^{\mathsf{Hod}}(\mathbf{k})$. By Definition~\ref{def:hodge-fixed-locus}, all odd coordinates vanish at $b$. By the Fundamental Class Axiom~(A4), no term of $\Phi_{\mathrm{q}}$ involves $t_0$, so every additional insertion $\Delta_{j_i}$ in a nonvanishing positive-degree term of $\Delta_a\star_b\Delta_e$ at $b$ has even degree $\deg\Delta_{j_i}\ge 2$. Since $c_1(T_X) = -K_X$, the dimensional constraint~\eqref{eq:dimensional-constraint} implies that the coefficient of $\Delta_c$ in $\Delta_a\star_b\Delta_e$ can be nonzero only if
\[
  \deg\Delta_c = \deg\Delta_a + \deg\Delta_e + 2K_X\cdot\beta + \sum_{i=1}^n (\deg\Delta_{j_i} - 2).
\]
Because $K_X$ is nef, $K_X\cdot\beta\ge 0$ for every $\beta\in\mathsf{NE}(X,\mathbb Z)$, and since $\deg\Delta_{j_i}-2\ge 0$, every nonzero term satisfies $\deg\Delta_c \ge \deg\Delta_a + \deg\Delta_e$. Consequently, $\star_b$ preserves the decreasing degree filtration $H^{\ge p}(X,\mathbf{k})\star_b H^{\ge q}(X,\mathbf{k})\subseteq H^{\ge p+q}(X,\mathbf{k})$.

Because $X$ is connected, $H^0(X,\mathbf{k})=\mathbf{k}\mathbf{1}$, and Equation~\eqref{eq:Euler-global} writes the Euler vector field at $b$ as $\mathsf{Eu}_b = t_0(b)\mathbf{1} + w_{>0}$ with $w_{>0}\in H^{\ge 2}(X,\mathbf{k})$. Quantum multiplication by $w_{>0}$ strictly increases cohomological degree by at least $2$ and is therefore nilpotent on $H^*(X,\mathbf{k})$. Hence $\boldsymbol\kappa_b = t_0(b)\operatorname{id} + (w_{>0}\star_b -)$ has the unique eigenvalue $t_0(b)$, with generalized eigenspace the entire cohomology $H^*(X,\mathbf{k})$.
\end{proof}

Using Lemma~\ref{lem:nef-canonical} and Proposition~\ref{prop:blowup-bundle-coarse}, we can describe the coarse chemical formulas of all smooth projective varieties of dimension at most two in terms of their minimal models. This classification is by geometric type and does not identify all Hodge-group representation classes arising from different curves or surfaces; those classes retain the underlying rational Hodge-theoretic information.

\begin{itemize}
\item \emph{Dimension $0$ (Points).} For $X=\mathrm{pt}$, $H^*(\mathrm{pt},\mathbb Q)=\mathbb Q\mathbf{1}$ is trivial of type $(0,0)$. This defines the \emph{point atom} $H^*(\mathrm{pt})$, which has rank $1$, $\rho_{H^*(\mathrm{pt})}=1$, and $P_{H^*(\mathrm{pt})}(t)=1$.

\item \emph{Dimension $1$ (Smooth Projective Curves).}
  \begin{itemize}
  \item For $X=\mathbb P^1$, Equation~\eqref{eq:bundle_chemical} (or direct diagonalization of $\boldsymbol\kappa_{\mathrm{small}} = \bigl(\begin{smallmatrix} 0 & 2q \\ 2 & 0\end{smallmatrix}\bigr)$ with eigenvalues $\pm 2\sqrt{q}$ from Example~\ref{ex:P1-detailed}) gives $\mathsf{CF}_{\mathrm{coarse}}(\mathbb P^1) = 2\,H^*(\mathrm{pt})$.
  \item For a smooth curve $C$ of genus $\mathsf g\ge 1$, $\deg K_C = 2\mathsf g - 2 \ge 0$, so $K_C$ is nef. By Lemma~\ref{lem:nef-canonical}, $\mathsf{CF}_{\mathrm{coarse}}(C) = H^*(C)$, a single coarse atom of rank $2+2\mathsf g$ with $\rho_{H^*(C)} = 2$ (spanned by $H^0(C)$ and $H^2(C)$) and Hodge polynomial $P_{H^*(C)}(t) = \mathsf g t^{-1} + 2 + \mathsf g t$ supported in Hochschild degrees $|p-q|\le 1$.
  \end{itemize}

\item \emph{Dimension $2$ (Smooth Projective Surfaces).} By the Enriques--Kodaira classification, every smooth projective surface $S$ is obtained by blowing up $k\ge 0$ points on a smooth minimal surface $S_{\min}$. By~\eqref{eq:blowup_chemical} with $r=2$ and $Z=\mathrm{pt}$,
  \[
    \mathsf{CF}_{\mathrm{coarse}}(S) = \mathsf{CF}_{\mathrm{coarse}}(S_{\min}) + k\,H^*(\mathrm{pt}),
  \]
  so every non-point coarse atom of $S$ comes from its minimal model $S_{\min}$:
  \begin{itemize}
  \item \emph{Kodaira dimension $\kappa(S) = -\infty$ (Rational and Ruled Surfaces).} The minimal models are $\mathbb P^2$, the Hirzebruch surfaces $\mathbb F_n = \mathbb P(\mathcal O_{\mathbb P^1}\oplus\mathcal O_{\mathbb P^1}(n))$ ($n\ge 0,\ n\neq 1$), and geometrically ruled surfaces $\mathbb P(E)\to C$ over a smooth curve $C$ of genus $\mathsf g\ge 1$. By~\eqref{eq:bundle_chemical}, $\mathsf{CF}_{\mathrm{coarse}}(\mathbb P^2) = 3\,H^*(\mathrm{pt})$, $\mathsf{CF}_{\mathrm{coarse}}(\mathbb F_n) = 4\,H^*(\mathrm{pt})$, and $\mathsf{CF}_{\mathrm{coarse}}(\mathbb P(E)) = 2\,H^*(C)$. All resulting coarse atoms have Hochschild weights $|p-q|\le 1$.
  \item \emph{Kodaira dimension $\kappa(S) \ge 0$.} By the minimal model classification of surfaces, the canonical class $K_{S_{\min}}$ of a minimal surface with $\kappa(S_{\min})\ge 0$ is nef. Lemma~\ref{lem:nef-canonical} therefore implies that $S_{\min}$ contributes a single coarse atom $\alpha = H^*(S_{\min})$ of rank $\dim_{\mathbb Q} H^*(S_{\min},\mathbb Q)$. Because $H^0(S_{\min},\mathbb Q)$, an ample class $H\in\mathsf{NS}(S_{\min})$, and $H^4(S_{\min},\mathbb Q)$ are linearly independent $\mathsf{Hod}$-invariant classes, this atom always satisfies
    \[
      \rho_{H^*(S_{\min})} = 2 + \operatorname{rk}\mathsf{NS}(S_{\min}) \ge 3.
    \]
    Moreover, $P_{H^*(S_{\min})}(t)$ has nonzero terms in extreme Hochschild weights $|p-q|=2$ if and only if $p_{\mathsf g}(S_{\min}) := h^{2,0}(S_{\min}) > 0$.
  \end{itemize}
\end{itemize}

\begin{table}[htbp]
  \centering
  \small\renewcommand{\arraystretch}{1.25}
  \begin{tabular}{@{}cllc@{}}
    \toprule
    \textbf{Dim.} & \textbf{Variety $X$ (Minimal Representative)} & \textbf{$\mathsf{CF}_{\mathrm{coarse}}(X)$} & \textbf{Hochschild Weights} \\
    \midrule
    $0$ & Point $\mathrm{pt}$ & $H^\ast(\mathrm{pt})$ & $p-q = 0$ \\
    $1$ & Projective line $\mathbb{P}^1$ & $2\,H^\ast(\mathrm{pt})$ & $p-q = 0$ \\
    $1$ & Smooth curve $C$ of genus $\mathsf{g} \ge 1$ & $H^\ast(C)$ & $|p-q| \le 1$ \\
    $2$ & Projective plane $\mathbb{P}^2$ & $3\,H^\ast(\mathrm{pt})$ & $p-q = 0$ \\
    $2$ & Hirzebruch surface $\mathbb{F}_n$ ($n \ge 0,\ n \neq 1$) & $4\,H^\ast(\mathrm{pt})$ & $p-q = 0$ \\
    $2$ & Ruled surface $\mathbb{P}(E) \to C$ ($\mathsf{g} \ge 1$) & $2\,H^\ast(C)$ & $|p-q| \le 1$ \\
    $2$ & Minimal surface $S_{\min}$ with $\kappa\ge 0$, $p_{\mathsf g}=0$ & $H^\ast(S_{\min})$ ($\rho\ge 3$) & $|p-q| \le 1$ \\
    $2$ & Minimal surface $S_{\min}$ with $\kappa\ge 0$, $p_{\mathsf g}>0$ & $H^\ast(S_{\min})$ ($\rho\ge 3$) & $|p-q| \le 2$ \\
    \bottomrule
  \end{tabular}
  \caption{Classification of coarse chemical formulas in dimensions at most two \cite{katzarkovpantevyu}. Blowing up a smooth surface at $k$ points adds $k\,H^*(\mathrm{pt})$.}
  \label{tab:atoms-dim-2}
\end{table}

For fourfold applications, Table~\ref{tab:atoms-dim-2} implies that any coarse Hodge atom $\alpha$ occurring in a smooth projective variety of dimension at most two with $\nu_2(\alpha)>0$ satisfies $\rho_\alpha\ge 3$: such an atom cannot arise from a point, curve, or ruled surface, and must therefore come from a minimal surface with $p_{\mathsf g}>0$ and nef canonical class, whose coarse chemical formula is its entire cohomology representation.

\section{On the spectrum of the small quantum multiplication}
\label{sec:small-quantum-spectra}

Although the full big quantum product on $B_X$ is rarely known in closed form, its restriction to the small-quantum locus $B_{X,\mathrm{small}} = U_1 \subset B_X^{\mathsf{Hod}}$ is accessible via quantum Lefschetz and torus localization (Section~\ref{sec:GKM-localization}). Along $B_{X,\mathrm{small}}$, the Euler vector field evaluates to $c_1(T_X)$, so the Euler operator simplifies to small quantum multiplication by the first Chern class,
\[
  \boldsymbol\kappa_{\mathrm{small}} := c_1(T_X)\star_{\mathrm{small}} (-).
\]
In this section, we study $\boldsymbol\kappa_{\mathrm{small}}$ on smooth zero loci $Y\subset X$ of ample globally generated vector bundles (see also \cite{Pandharipande1998, Galkin, Sanda2020}).

\ 

Throughout this section, let $X$ be a smooth complex projective variety with $H^{\mathrm{odd}}(X,\mathbb Q)=0$, and let $E\to X$ be an ample globally generated vector bundle of rank $c$. Let $Y := Z(s) \subset X$ be the smooth zero locus of a regular section $s\in H^0(X,E)$, of complex dimension $d_Y := \dim_{\mathbb C}Y = \dim_{\mathbb C}X - c$, with inclusion $\iota\colon Y\hookrightarrow X$. Define the \emph{ambient cohomology} of $Y$ to be the pullback subring
\[
  H^{\ast}_{\mathrm{amb}}(Y, \mathbb{Q}) := \operatorname{im}\bigl(\iota^\ast \colon H^\ast(X, \mathbb{Q}) \to H^\ast(Y, \mathbb{Q})\bigr).
\]
By Sommese's Lefschetz theorem for ample vector bundles \cite[Theorem~7.1.1]{lazarsfeld2004positivity}, $\iota^*$ is an isomorphism in degrees $k < d_Y$. Furthermore, since $[Y] = c_c(E)\cap [X]$, we have $\eta_Y(\iota^* a, \iota^* b) = \int_X a\cup b\cup c_c(E)$, and the Bloch--Gieseker hard Lefschetz theorem \cite[Theorem~7.1.10]{lazarsfeld2004positivity} together with Poincar\'{e} duality on $X$ implies that $\eta_Y$ restricts nondegenerately to $H^*_{\mathrm{amb}}(Y,\mathbb Q)$. Consequently, $H^*(Y,\mathbb Q)$ splits orthogonally with respect to $\eta_Y$ as
\begin{equation}\label{eq:ambient-primitive-splitting}
  H^\ast(Y, \mathbb{Q}) = H^\ast_{\mathrm{amb}}(Y, \mathbb{Q}) \oplus H^{d_Y}_{\mathrm{prim}}(Y, \mathbb{Q}),\qquad H^{d_Y}_{\mathrm{prim}}(Y, \mathbb{Q}) := H^\ast_{\mathrm{amb}}(Y, \mathbb{Q})^\perp \subset H^{d_Y}(Y, \mathbb{Q}),
\end{equation}
where the \emph{ambient-primitive cohomology} $H^{d_Y}_{\mathrm{prim}}(Y,\mathbb Q)$ is concentrated entirely in the middle degree $d_Y$. Notice that this complement depends on the embedding: in general it differs both from Lefschetz-primitive cohomology (for instance, for Gushel--Mukai fourfolds it has dimension $22$, while the kernel of $h\cup(-)\colon H^4\to H^6$ has dimension $23$) and from the transcendental lattice $T_Y$, which is smaller when $Y$ carries extra algebraic classes; for hypersurfaces in projective space, the ambient-primitive and Lefschetz-primitive parts agree.

\begin{lemma}\label{lem:classical-kill}
For every positive-degree ambient class $\xi \in H^{>0}_{\mathrm{amb}}(Y, \mathbb{Q})$ and every $\delta \in H^{d_Y}_{\mathrm{prim}}(Y,\mathbb Q)$, one has $\xi \cup \delta = 0$ in $H^*(Y,\mathbb Q)$.
\end{lemma}
\begin{proof}
Since $\deg(\xi\cup\delta) = \deg\xi + d_Y > d_Y$, the class $\xi\cup\delta$ lies in $H^*_{\mathrm{amb}}(Y,\mathbb Q)$ by~\eqref{eq:ambient-primitive-splitting}. For any homogeneous $\zeta\in H^*(Y,\mathbb Q)$, $\eta_Y(\xi\cup\delta,\zeta) = \int_Y \delta\cup(\xi\cup\zeta)$ can be nonzero only if $\deg\zeta = d_Y - \deg\xi < d_Y$, in which case $\zeta$ (and hence $\xi\cup\zeta$) lies in $H^*_{\mathrm{amb}}(Y,\mathbb Q)$ and is orthogonal to $\delta$. By the nondegeneracy of $\eta_Y$, $\xi\cup\delta = 0$.
\end{proof}

\begin{proposition}\label{prop:closedness}
Let $Y \subset X$ be a smooth zero locus of an ample globally generated vector bundle $E \to X$, with $H^{\mathrm{odd}}(X,\mathbb Q)=0$ and $d_Y=\dim_{\mathbb C}Y$. Assume that one of the following holds:
\begin{enumerate}
\item[(i)] $d_Y$ is odd; or
\item[(ii)] $d_Y$ is even, and for the connected family of smooth zero loci, the numerical curve classes are identified compatibly with parallel transport, the global monodromy group \[   \Gamma:=\pi_1(B^\circ) \] of the parameter space $B^\circ\subset H^0(X,E)$ of sections with smooth zero locus acts trivially on this numerical lattice, and \[   H^{d_Y}_{\mathrm{prim}}   (Y,\mathbb Q)^\Gamma=0. \]
\end{enumerate}
Then $H^{\ast}_{\mathrm{amb}}(Y,\mathbb Q)\otimes_{\mathbb Q}\mathcal N_Y$ is a graded unital $\mathcal N_Y$-subalgebra of $QH^\ast_{\mathrm{small}}(Y)$, stable under $\boldsymbol\kappa_{\mathrm{small}}=c_1(T_Y)\star_{\mathrm{small}}(-)$.
\end{proposition}
\begin{proof}
From the normal bundle sequence $0\to T_Y\to T_X|_Y\to E|_Y\to 0$, we have $c_1(T_Y) = \iota^*\bigl(c_1(T_X)-c_1(E)\bigr)\in H^2_{\mathrm{amb}}(Y,\mathbb Q)$, so stability under $\boldsymbol\kappa_{\mathrm{small}}$ follows once $H^*_{\mathrm{amb}}(Y,\mathbb Q)\otimes_{\mathbb Q}\mathcal N_Y$ is shown to be a $\star_{\mathrm{small}}$-subalgebra. By the orthogonal decomposition~\eqref{eq:ambient-primitive-splitting}, $H^*_{\mathrm{amb}}(Y,\mathbb Q)\otimes_{\mathbb Q}\mathcal N_Y$ is closed under $\star_{\mathrm{small}}$ if and only if
\begin{equation}\label{eq:ambient-vanishing}
  \langle a,b,\delta\rangle^Y_{3,\beta_Y} = 0\qquad \text{for all } a,b\in H^{\ast}_{\mathrm{amb}}(Y,\mathbb Q),\ \delta\in H^{d_Y}_{\mathrm{prim}}(Y,\mathbb Q),\ \beta_Y\in\mathsf{NE}(Y,\mathbb Z).
\end{equation}
For $\beta_Y=0$, $\langle a,b,\delta\rangle^Y_{3,0} = \int_Y (a\cup b)\cup\delta = 0$ because $a\cup b\in H^*_{\mathrm{amb}}(Y,\mathbb Q)$ is orthogonal to $\delta$. Assume now that $\beta_Y\neq 0$.

In case~(i), $H^{\mathrm{odd}}(X,\mathbb Q)=0$ implies that $\deg a + \deg b$ is even, whereas $\deg\delta = d_Y$ is odd. Thus $\deg a + \deg b + \deg\delta$ is odd, while the right-hand side $2\boldsymbol\delta(3,\beta_Y)$ of the dimensional constraint~\eqref{eq:dimensional-constraint} is even, forcing $\langle a,b,\delta\rangle^Y_{3,\beta_Y}=0$.

In case~(ii), fix $a=\iota^*\tilde a$, $b=\iota^*\tilde b$, and $\beta_Y\in\mathsf{NE}(Y,\mathbb Z)$, and consider the linear functional $L\colon H^{d_Y}_{\mathrm{prim}}(Y,\mathbb Q)\to\mathbb Q$ given by $\delta\mapsto\langle a,b,\delta\rangle^Y_{3,\beta_Y}$. Because $\tilde a,\tilde b$ come from the fixed ambient variety $X$ and $\beta_Y$ is $\Gamma$-invariant by hypothesis, the deformation invariance of Gromov--Witten invariants (Section~\ref{sec:GW-properties}) implies that $L$ is a $\Gamma$-invariant functional on the local system $H^{d_Y}_{\mathrm{prim}}(Y,\mathbb Q)$. Since the $\Gamma$-invariant nondegenerate pairing $\eta_Y$ identifies $H^{d_Y}_{\mathrm{prim}}(Y,\mathbb Q)^\vee$ with $H^{d_Y}_{\mathrm{prim}}(Y,\mathbb Q)$, the hypothesis $H^{d_Y}_{\mathrm{prim}}(Y,\mathbb Q)^\Gamma=0$ implies $L=0$, proving~\eqref{eq:ambient-vanishing}.
\end{proof}

\begin{proposition}\label{prop:closedness-fano}
Under the hypotheses of Proposition~\ref{prop:closedness}, assume in addition that $Y$ is Fano of index $r_Y\ge 2$ (meaning that $c_1(T_Y) = r_Y H_0$ for an ample class $H_0\in H^2(Y,\mathbb Z)$). Then
\[
  c_1(T_Y) \star_{\mathrm{small}} \bigl( H^{d_Y}_{\mathrm{prim}}(Y,\mathbb Q) \otimes_{\mathbb Q} \mathcal N_Y \bigr) = 0.
\]
\end{proposition}
\begin{proof}
For $\delta\in H^{d_Y}_{\mathrm{prim}}(Y,\mathbb Q)$, we must show that $\langle c_1(T_Y),\delta,\theta\rangle^Y_{3,\beta} = 0$ for every $\theta\in H^*(Y,\mathbb Q)$ and every $\beta\in\mathsf{NE}(Y,\mathbb Z)$: at $\beta=0$ this vanishes as $\int_Y (c_1(T_Y)\cup\delta)\cup\theta = 0$ by Lemma~\ref{lem:classical-kill}, whereas for $\beta\neq 0$ decomposing $\theta = \theta_{\mathrm{a}} + \theta_{\mathrm{p}}$ into $\theta_{\mathrm{a}}\in H^*_{\mathrm{amb}}(Y,\mathbb Q)$ and $\theta_{\mathrm{p}}\in H^{d_Y}_{\mathrm{prim}}(Y,\mathbb Q)$ leaves two cases:
\begin{itemize}
\item Since $c_1(T_Y),\theta_{\mathrm{a}}\in H^*_{\mathrm{amb}}(Y,\mathbb Q)$ and $\delta\in H^{d_Y}_{\mathrm{prim}}(Y,\mathbb Q)$, we have $\langle c_1(T_Y),\delta,\theta_{\mathrm{a}}\rangle^Y_{3,\beta} = 0$ by~\eqref{eq:ambient-vanishing}.
\item For $\theta_{\mathrm{p}}\in H^{d_Y}_{\mathrm{prim}}(Y,\mathbb Q)$, the dimensional constraint~\eqref{eq:dimensional-constraint} for $\langle c_1(T_Y),\delta,\theta_{\mathrm{p}}\rangle^Y_{3,\beta}$ reads
\[
  2 + 2d_Y = 2\bigl(d_Y + \langle \beta, c_1(T_Y)\rangle\bigr) \quad\Longleftrightarrow\quad \langle \beta, c_1(T_Y)\rangle = 1.
\]
However, for any nonzero effective curve class $\beta\in\mathsf{NE}(Y,\mathbb Z)\setminus\{0\}$, the integral ample class $H_0$ satisfies $\langle\beta, H_0\rangle \ge 1$, so $\langle\beta, c_1(T_Y)\rangle = r_Y\langle\beta,H_0\rangle \ge r_Y \ge 2$, a contradiction. Thus $\langle c_1(T_Y),\delta,\theta_{\mathrm{p}}\rangle^Y_{3,\beta}=0$.\qedhere
\end{itemize}
\end{proof}

\begin{remark}\label{rem:quadric-ruling-monodromy}
The hypothesis in Proposition~\ref{prop:closedness}(ii) that monodromy fixes each numerical curve class is necessary: on a smooth quadric surface $Y\cong\mathbb P^1\times\mathbb P^1\subset\mathbb P^3$ (Fano of index $2$), monodromy in the family of smooth quadrics swaps the two ruling classes. Denoting by $h_1,h_2$ the fiber classes and by $q_1,q_2$ their Novikov variables, the ambient hyperplane class is $h=h_1+h_2$ and $H^2_{\mathrm{prim}}(Y,\mathbb Q)$ is spanned by $\delta=h_1-h_2$. From Example~\ref{ex:P1-detailed} and Theorem~\ref{thm:product-ring-corrected}, $c_1(T_Y)\star_{\mathrm{small}}\delta = 2(h_1+h_2)\star_{\mathrm{small}}(h_1-h_2) = 2(q_1-q_2)\mathbf{1}$. Moreover, since $h^{\cup2}=2h_1h_2$, \[   h\star_{\mathrm{small}}h^{\cup2}   =   2(q_1h_2+q_2h_1)   =   (q_1+q_2)h   +(q_2-q_1)\delta. \] Thus the ambient subspace is not preserved by small quantum multiplication for independent $q_1,q_2$. The primitive component vanishes only after the specialization $q_1=q_2$.
\end{remark}

Combining Propositions~\ref{prop:closedness} and~\ref{prop:closedness-fano} with the self-adjointness of $\boldsymbol\kappa_{\mathrm{small}}$ with respect to $\eta_Y$ immediately describes the spectrum of $\boldsymbol\kappa_{\mathrm{small}}$:

\begin{corollary}\label{cor:spectrum-general}
Under the hypotheses of Proposition~\ref{prop:closedness}, the operator $\boldsymbol\kappa_{\mathrm{small}} = c_1(T_Y)\star_{\mathrm{small}}(-)$ is block-diagonal with respect to the orthogonal decomposition $H^*(Y) = H^*_{\mathrm{amb}}(Y)\oplus H^{d_Y}_{\mathrm{prim}}(Y)$:
\[
  \boldsymbol\kappa_{\mathrm{small}} = \begin{pmatrix} A & 0 \\ 0 & D \end{pmatrix},\qquad A := \boldsymbol\kappa_{\mathrm{small}}\big|_{H^*_{\mathrm{amb}}(Y)},\quad D := \boldsymbol\kappa_{\mathrm{small}}\big|_{H^{d_Y}_{\mathrm{prim}}(Y)}.
\]
If, in addition, $Y$ is Fano of index $r_Y\ge 2$ and $m := \dim_{\mathbb Q} H^{d_Y}_{\mathrm{prim}}(Y,\mathbb Q)$, then $D = 0$, so
\begin{equation}\label{eq:char-poly-split}
  \chi_{\boldsymbol\kappa_{\mathrm{small}}}(\lambda) = \lambda^m \chi_A(\lambda),\qquad \operatorname{spec}(\boldsymbol\kappa_{\mathrm{small}}) = \begin{cases} \operatorname{spec}(A) & \text{if } m=0 \text{ or } 0\in\operatorname{spec}(A), \\ \operatorname{spec}(A)\cup\{0\} & \text{if } m>0 \text{ and } 0\notin\operatorname{spec}(A). \end{cases}
\end{equation}
\end{corollary}

We now apply Corollary~\ref{cor:spectrum-general} to compute the small-quantum spectrum in four examples.

\begin{example}[Smooth cubic threefolds]\label{ex:cubicthreefold}
Let $Y\subset\mathbb P^4$ be a smooth cubic threefold ($E=\mathcal O_{\mathbb P^4}(3)$, $d_Y=3$, Fano index $r_Y = 5-3 = 2$). Here $H^*_{\mathrm{amb}}(Y) = \langle 1,h,h^2,h^3\rangle$ has dimension $4$, and $H^3_{\mathrm{prim}}(Y) = H^3(Y)$ has dimension $m = b_3(Y) = 10$. Since $d_Y=3$ is odd, Corollary~\ref{cor:spectrum-general} applies. In the basis $(1,h,h^2,h^3)$, small quantum multiplication by $c_1(T_Y) = 2h$ is given by the matrix
\[
  A = \begin{pmatrix}
    0 & 12q & 0 & 72q^2 \\
    2 & 0 & 30q & 0 \\
    0 & 2 & 0 & 12q \\
    0 & 0 & 2 & 0
  \end{pmatrix},
\]
with characteristic polynomial $\chi_A(\lambda) = \lambda^2(\lambda^2 - 108q)$. Thus $\chi_{\boldsymbol\kappa_{\mathrm{small}}}(\lambda) = \lambda^{12}(\lambda^2-108q)$, and for $q\neq 0$,
\[
  \operatorname{spec}(\boldsymbol\kappa_{\mathrm{small}}) = \operatorname{spec}(A) = \bigl\{0,\ \pm 6\sqrt{3q}\bigr\}.
\]
\end{example}

\begin{example}[Product of a cubic threefold and $\mathbb P^1$]\label{ex:cubicthreefoldtimesp1}
Let $Y\subset\mathbb P^4$ be a smooth cubic threefold and set $Z:= Y\times\mathbb P^1$. Since $H^1(\mathbb P^1,\mathbb Q)=0$, Theorem~\ref{thm:product-ring-corrected} gives $QH^*_{\mathrm{small}}(Z)\cong QH^*_{\mathrm{small}}(Y)\widehat{\otimes} QH^*_{\mathrm{small}}(\mathbb P^1)$, so
\[
  \boldsymbol\kappa_{\mathrm{small},Z} = \boldsymbol\kappa_{\mathrm{small},Y}\otimes\operatorname{id}_{H^*(\mathbb P^1)} + \operatorname{id}_{H^*(Y)}\otimes\boldsymbol\kappa_{\mathrm{small},\mathbb P^1}.
\] Because $\operatorname{spec}(\boldsymbol\kappa_{\mathrm{small},Y}) = \{0,\pm 6\sqrt{3q_Y}\}$ by Example~\ref{ex:cubicthreefold} and $\operatorname{spec}(\boldsymbol\kappa_{\mathrm{small},\mathbb P^1}) = \{\pm 2\sqrt{q_{\mathbb P^1}}\}$ by Example~\ref{ex:P1-detailed}, the spectrum of $\boldsymbol\kappa_{\mathrm{small},Z}$ on $H^*(Z,\mathbf{k})$ is the Minkowski sum
\[
  \operatorname{spec}(\boldsymbol\kappa_{\mathrm{small},Z}) = \bigl\{0,\ \pm 6\sqrt{3q_Y}\bigr\} + \bigl\{\pm 2\sqrt{q_{\mathbb P^1}}\bigr\} = \bigl\{\pm 2\sqrt{q_{\mathbb P^1}},\ \pm 6\sqrt{3q_Y} \pm 2\sqrt{q_{\mathbb P^1}}\bigr\},
\]
which consists of six distinct eigenvalues for generic $(q_Y,q_{\mathbb P^1})$.
\end{example}

\begin{example}[Smooth cubic fourfolds]\label{ex:cubic-fourfold}
Let $Y\subset\mathbb P^5$ be a smooth cubic fourfold ($E=\mathcal O_{\mathbb P^5}(3)$, $d_Y=4$, Fano index $r_Y = 6-3 = 3$). Here $H^*_{\mathrm{amb}}(Y) = \langle 1,h,h^2,h^3,h^4\rangle$ has dimension $5$, while $b_4(Y)=23$ and $H^4_{\mathrm{prim}}(Y)$ has dimension $m=22$ with Hodge numbers $(h^{3,1},h^{2,2}_{\mathrm{prim}},h^{1,3})=(1,20,1)$ (see \cite{BeauvilleDonagi1985,Voisin1986,Hassett2000SpecialCubics} and \cite{Huybrechts2023CubicFourfolds}). In the family of smooth cubic fourfolds, $N_1(Y,\mathbb Z)=\mathbb Z[\ell]$ is fixed by monodromy and $H^4_{\mathrm{prim}}(Y,\mathbb Q)^\Gamma = 0$ by the classical Lefschetz monodromy theorem \cite[\S3.2]{voisin2003hodge2}. By Corollary~\ref{cor:spectrum-general}, $\boldsymbol\kappa_{\mathrm{small}} = c_1(T_Y)\star_{\mathrm{small}}(-)$ annihilates $H^4_{\mathrm{prim}}(Y)$, and its restriction to $H^*_{\mathrm{amb}}(Y)$ in the basis $(1,h,h^2,h^3,h^4)$ (with $c_1(T_Y)=3h$) is
\[
  A = \begin{pmatrix}
    0 & 0 & 18q & 0 & 0 \\
    3 & 0 & 0 & 45q & 0 \\
    0 & 3 & 0 & 0 & 18q \\
    0 & 0 & 3 & 0 & 0 \\
    0 & 0 & 0 & 3 & 0
  \end{pmatrix},
\]
with characteristic polynomial $\chi_A(\lambda) = \lambda^2(\lambda^3 - 729q)$. Hence $\chi_{\boldsymbol\kappa_{\mathrm{small}}}(\lambda) = \lambda^{24}(\lambda^3 - 729q)$, and for $q\neq 0$,
\[
  \operatorname{spec}(\boldsymbol\kappa_{\mathrm{small}}) = \operatorname{spec}(A) = \{0\} \cup \bigl\{\, 9q^{1/3}\zeta \;\big|\; \zeta^3 = 1 \,\bigr\}.
\]
\end{example}

\begin{example}[Smooth ordinary Gushel--Mukai fourfolds]\label{ex:gm-fourfold}
Let $X = \mathrm{Gr}(2,5)$ be the Grassmannian of $2$-planes in $\mathbb C^5$ ($\dim_{\mathbb C}X = 6$, $K_X = \mathcal O_X(-5)$), and let $E = \mathcal O_X(1)\oplus\mathcal O_X(2)$ ($\operatorname{rk} E = 2$, $\det E = \mathcal O_X(3)$). The zero locus of a general section $s\in H^0(X,E)$ is a smooth ordinary Gushel--Mukai fourfold $Y = Z(s)\subset\mathrm{Gr}(2,5)$ of dimension $d_Y=4$, degree $10$, and Fano index $r_Y = 5-3 = 2$. The ambient cohomology $H^*_{\mathrm{amb}}(Y) = \iota^* H^*(\mathrm{Gr}(2,5))$ has dimension $6$ (with $\dim H^4_{\mathrm{amb}}(Y)=2$), while $b_4(Y)=24$ and $H^4_{\mathrm{prim}}(Y)$ has dimension $m=22$ with Hodge numbers $(h^{3,1},h^{2,2}_{\mathrm{prim}},h^{1,3})=(1,20,1)$ \cite{debarrekuznetsov}.

In the family of smooth ordinary Gushel--Mukai fourfolds, $N_1(Y,\mathbb Z)$ is generated by the line class and is fixed by monodromy, while $H^4_{\mathrm{prim}}(Y,\mathbb Q)^\Gamma = 0$ (see the proof of \cite[Proposition~3]{benedetti2026quantumcohomologyirrationalitygushelmukai}). By Corollary~\ref{cor:spectrum-general}, $\boldsymbol\kappa_{\mathrm{small}} = c_1(T_Y)\star_{\mathrm{small}}(-)$ annihilates $H^4_{\mathrm{prim}}(Y)$, and its restriction to $H^*_{\mathrm{amb}}(Y)$ in the Schubert basis $(\sigma_0=1,\sigma_1,\sigma_2,\sigma_{1,1},\sigma_3,\sigma_{3,1})$ of \cite[Theorem~1]{benedetti2026quantumcohomologyirrationalitygushelmukai} (with $c_1(T_Y)=2\sigma_1$) is
\[
  A = \begin{pmatrix}
    0 & 12q & 0 & 0 & 48q^2 & 0 \\
    2 & 0 & 20q & 12q & 0 & 48q^2 \\
    0 & 2 & 0 & 0 & 8q & 0 \\
    0 & 2 & 0 & 0 & 4q & 0 \\
    0 & 0 & 6 & 4 & 0 & 12q \\
    0 & 0 & 0 & 0 & 2 & 0
  \end{pmatrix},
\]
with characteristic polynomial $\chi_A(\lambda) = \lambda^2\bigl(\lambda^4 - 176q\lambda^2 - 256q^2\bigr)$. Thus $\chi_{\boldsymbol\kappa_{\mathrm{small}}}(\lambda) = \lambda^{24}\bigl(\lambda^4 - 176q\lambda^2 - 256q^2\bigr)$, and for $q\neq 0$,
\[
  \operatorname{spec}(\boldsymbol\kappa_{\mathrm{small}}) = \operatorname{spec}(A) = \{0\} \cup \Bigl\{\, \pm 2\sqrt{2q(11+5\sqrt{5})},\ \pm 2\sqrt{2q(11-5\sqrt{5})} \,\Bigr\},
\]
which consists of five distinct eigenvalues.
\end{example}

\section{First applications to irrationality}
\label{sec:first-applications}

Katzarkov, Kontsevich, Pantev, and Yu proved the irrationality of very general cubic fourfolds using Hodge atoms \cite[Theorem~6.8]{katzarkovpantevyu}, and Benedetti, Manivel, and Perrin proved the irrationality of very general Gushel--Mukai fourfolds by the same method \cite[Theorem~4]{benedetti2026quantumcohomologyirrationalitygushelmukai} (using the geometry and period map of Gushel--Mukai fourfolds \cite{debarrekuznetsov, DebKuznGM2021,debarre2025gushelmukaivarieties}). We now deduce both theorems from Theorem~\ref{thm:non-rationality-atoms}, Table~\ref{tab:atoms-dim-2}, and Examples~\ref{ex:cubic-fourfold}--\ref{ex:gm-fourfold}. 

\begin{theorem}[{\cite[Thm.~6.8]{katzarkovpantevyu}}]\label{thm:cubic4-irrational}
A very general smooth cubic fourfold $Y \subset \mathbb{P}^5$ is not rational.
\end{theorem}
\begin{proof}
Let $Y\subset\mathbb P^5$ be a very general, hence Noether--Lefschetz general, smooth cubic fourfold, so that $H^4_{\mathrm{prim}}(Y,\mathbb Q)$ contains no nonzero Hodge classes and hence $H^*(Y,\mathbb Q)^{\mathsf{Hod}} = H^*_{\mathrm{amb}}(Y,\mathbb Q) = \langle 1,h,h^2,h^3,h^4\rangle$ has dimension $5$. Choose a point $b_0\in B_{Y,\mathrm{small}}(\mathbf{k})\subset B_Y^{\mathsf{Hod}}(\mathbf{k})$ with $q(b_0)\neq 0$. By Example~\ref{ex:cubic-fourfold}, $\chi_{\boldsymbol\kappa_{b_0}}(\lambda) = \lambda^{24}(\lambda^3 - 729q(b_0))$, so $T_{b_0}B_Y = H^*(Y,\mathbf{k})$ decomposes into four $\mathsf{Hod}_{\mathbf{k}}$-stable generalized eigenspaces of $\boldsymbol\kappa_{b_0}$:
\begin{itemize}
\item three one-dimensional eigenspaces for the simple nonzero eigenvalues $9q(b_0)^{1/3}\zeta$ ($\zeta^3=1$), each contained in $H^*_{\mathrm{amb}}(Y,\mathbf{k})$ and hence carrying a one-dimensional $\mathsf{Hod}_{\mathbf{k}}$-invariant subspace; and
\item the $24$-dimensional zero generalized eigenspace $\mathcal V_{0,b_0} = \ker(A^2)\oplus H^4_{\mathrm{prim}}(Y,\mathbf{k})$, whose invariant part is the two-dimensional ambient space $\ker(A^2)$ because $H^4_{\mathrm{prim}}(Y,\mathbf{k})^{\mathsf{Hod}_{\mathbf{k}}} = 0$.
\end{itemize}

In a small analytic neighborhood $U\subset B_Y^{\mathsf{Hod}}$ of $b_0$, the four eigenvalue clusters of $\boldsymbol\kappa_b$ remain pairwise disjoint, and the corresponding cluster spectral projectors vary analytically and commute with $\mathsf{Hod}_{\mathbf{k}}$, preserving the dimensions $1,1,1,2$ of their $\mathsf{Hod}_{\mathbf{k}}$-invariant subspaces. Because $\mathcal U_Y\subset B_Y^{\mathsf{Hod}}$ is dense, we may pick a generic point $b\in U(\mathbf{k})\cap\mathcal U_Y(\mathbf{k})$. At $b$, each generalized eigenspace $\mathcal V_{\lambda,b}$ of $\boldsymbol\kappa_b$ is a $\mathsf{Hod}_{\mathbf{k}}$-direct summand of one of the four clusters, so every coarse Hodge atom $\alpha$ occurring in $\mathsf{CF}_{\mathrm{coarse}}(Y)$ satisfies
\[
  \rho_\alpha \le 2.
\]
On the other hand, because $h^{3,1}(Y)=1$, the Hochschild weight-$2$ subspace of $H^*(Y,\mathbb C)$ is nonzero, so at least one coarse Hodge atom $\alpha$ in $\mathsf{CF}_{\mathrm{coarse}}(Y)$ has a nonzero $p-q=2$ weight space. By the classification of coarse atoms in dimensions at most two (Section~\ref{sec:atoms-small-dim} and Table~\ref{tab:atoms-dim-2}), every coarse atom of a variety $W$ with $\dim_{\mathbb C}W \le 2$ having a nonzero $p-q=2$ weight space satisfies $\rho \ge 3$. Since $\rho_\alpha \le 2$, the atom $\alpha$ cannot occur in any smooth projective variety of dimension at most $2 = \dim_{\mathbb C}Y - 2$, so $Y$ is not rational by Theorem~\ref{thm:non-rationality-atoms}.
\end{proof}

\begin{theorem}[{\cite[Thm.~4]{benedetti2026quantumcohomologyirrationalitygushelmukai}}]\label{thm:gm4-irrational}
A very general smooth Gushel--Mukai fourfold $Y \subset \mathrm{Gr}(2,5)$ is not rational.
\end{theorem}
\begin{proof}
For a very general (hence Noether--Lefschetz general) Gushel--Mukai fourfold $Y$, the Hodge-invariant cohomology is the six-dimensional ambient part:
\[
 H^4_{\mathrm{prim}}(Y,\mathbb Q)^{\mathsf{Hod}}=0,\qquad
 H^*(Y,\mathbb Q)^{\mathsf{Hod}}=H^*_{\mathrm{amb}}(Y,\mathbb Q).
\]
At a point $b_0\in B_{Y,\mathrm{small}}(\mathbf{k})$ with $q(b_0)\neq 0$, Example~\ref{ex:gm-fourfold} shows that $\chi_{\boldsymbol\kappa_{b_0}}(\lambda) = \lambda^{24}\bigl(\lambda^4 - 176q(b_0)\lambda^2 - 256q(b_0)^2\bigr)$ has four simple nonzero eigenvalues in $H^*_{\mathrm{amb}}(Y,\mathbf{k})$ (each with a one-dimensional $\mathsf{Hod}_{\mathbf{k}}$-invariant subspace) and a $24$-dimensional zero generalized eigenspace $\mathcal V_{0,b_0} = \ker(A^2)\oplus H^4_{\mathrm{prim}}(Y,\mathbf{k})$ whose $\mathsf{Hod}_{\mathbf{k}}$-invariant subspace $\ker(A^2)$ has dimension $2$.

Choosing a generic point $b\in\mathcal U_Y(\mathbf{k})$ in a small neighborhood of $b_0$ as in the proof of Theorem~\ref{thm:cubic4-irrational}, every coarse Hodge atom $\alpha$ occurring in $\mathsf{CF}_{\mathrm{coarse}}(Y)$ is a $\mathsf{Hod}_{\mathbf{k}}$-direct summand of one of these five clusters and therefore satisfies $\rho_\alpha\le 2$. Since $h^{3,1}(Y)=1$, at least one coarse atom $\alpha$ of $Y$ has a nonzero $p-q=2$ Hochschild weight space. Because every coarse atom of a smooth projective variety of dimension at most $2$ with a nonzero $p-q=2$ weight space has $\rho\ge 3$ (Table~\ref{tab:atoms-dim-2}), $\alpha$ cannot arise from dimension $\le 2$, and Theorem~\ref{thm:non-rationality-atoms} implies that $Y$ is not rational.
\end{proof}

\section{From coarse atoms to spectral Hodge atoms}
\label{sec:Hodge-Atoms}

While coarse Hodge atoms record the $\mathsf{Hod}_{\overline{\mathbb Q}}$-representations on the individual generalized eigenspaces $\mathcal V_{\lambda,b}$, they forget how the eigenvalue branches $\lambda\in\operatorname{spec}(\boldsymbol\kappa_b)$ are permuted by the \'etale fundamental group of $\mathcal U_X$ acting on the geometric fiber at $b$. Retaining the connected components of the spectral cover leads to the notion of \emph{spectral Hodge atoms}, which we now develop.

\ 

Over the smooth, normal, path-connected generic locus $\mathcal U_X \subset B_X^{\mathsf{Hod}}$, the $r$-th subresultant polynomial of $(\chi_b,\chi_b')$ (where $r = D - N_{\max}$) has nowhere-vanishing leading coefficient, so normalizing it to be monic yields an analytic polynomial $\gcd(\chi_b,\chi_b')$ globally on $\mathcal U_X$. Consider the square-free analytic polynomial $\chi_b^{\mathrm{red}}(\lambda) = \chi_b(\lambda)/\gcd(\chi_b,\chi_b')$ of constant degree $N_{\max}$ and nowhere-vanishing discriminant. It defines a finite \'{e}tale cover in the category of Berkovich $\mathbf{k}$-analytic spaces,
\[
  \pi \colon \tilde{\mathcal{U}}_X \longrightarrow \mathcal{U}_X,
\]
called the \emph{reduced spectral cover} of $\mathcal{U}_X$, whose fiber over $b\in\mathcal U_X(\mathbf{k})$ is $\bigl\{(b,\lambda) \;\big|\; \lambda\in\operatorname{spec}(\boldsymbol\kappa_b)\bigr\}$.

\begin{definition}\label{def:hodge_atoms}
The set of \emph{local Hodge atoms} of $X$ is the set of connected components of $\tilde{\mathcal{U}}_X$ in the Berkovich topology:
\[
  \mathsf{HAtoms}_{\mathrm{loc}}(X) := \pi_0(\tilde{\mathcal{U}}_X).
\]
For each connected component $\tilde{\mathcal{U}}_{X,\alpha}$ ($\alpha \in \mathsf{HAtoms}_{\mathrm{loc}}(X)$), the restriction $\pi_\alpha \colon \tilde{\mathcal{U}}_{X,\alpha} \to \mathcal{U}_X$ is a connected finite \'{e}tale cover of degree
\[
  m_\alpha := \deg(\pi_\alpha) = \bigl|\pi_\alpha^{-1}(b)\bigr|,
\]
where the fiber is geometric (in particular, one may take $b\in\mathcal U_X(\mathbf{k})$). This number is called the \emph{degree} (or \emph{sheet multiplicity}) of $\alpha$.
\end{definition}

The elementary symmetric functions of the eigenvalues on the fibers of $\pi_\alpha$ descend to analytic functions on $\mathcal U_X$ and define a monic polynomial
\[   Q_{\alpha,b}(z):=   \prod_{\lambda\in     \pi_\alpha^{-1}(b)}   (z-\lambda) \]
whose coefficients vary analytically with $b$. Consequently,
 \[   \chi_b^{\mathrm{red}}(z)=\prod_{\alpha\in     \mathsf{HAtoms}_{\mathrm{loc}}(X)}   Q_{\alpha,b}(z). \]
 By the proof of Lemma~\ref{lem:rigid_rep}, the generalized eigenspace representation $\mathcal V_{\lambda,b}$ has a constant $\mathsf{Hod}_{\overline{\mathbb Q}}$-isomorphism class $E^\alpha$ of rank $a_\alpha := \dim_{\overline{\mathbb Q}} E^\alpha$ along all points $(b,\lambda)\in\tilde{\mathcal U}_{X,\alpha}(\mathbf{k})$, so that
\[
  \chi_b(\lambda) = \prod_{\alpha\in\mathsf{HAtoms}_{\mathrm{loc}}(X)} Q_{\alpha,b}(\lambda)^{a_\alpha},\qquad \sum_{\alpha\in\mathsf{HAtoms}_{\mathrm{loc}}(X)} m_\alpha a_\alpha = \dim_{\mathbb Q} H^*(X,\mathbb Q).
\]
The exponents $a_\alpha$, which are constant along each component, are the algebraic multiplicities of the eigenvalue sheets belonging to the component $\alpha$.

\begin{example}[The local Hodge atom of $\mathbb P^2$]\label{ex:P2-spectral-atom}
For $X=\mathbb P^2$, all cohomology is of type $(p,p)$, so $\mathsf{Hod}_{\mathbf{k}}$ acts trivially and $B_{\mathbb P^2}^{\mathsf{Hod}} = B_{\mathbb P^2} = U_1\times U_2$ (Example~\ref{ex:P2-A-model}). Along the small-quantum punctured disk $U_1 = \{0 < |q|_x < 1\}$ ($t_0=t_2=0$), the characteristic polynomial of $\boldsymbol\kappa_q = 3H\star_{\mathrm{small}}(-)$ is $\chi_q(\lambda) = \lambda^3 - 27q$, which has $N_{\max}=3$ distinct roots at every $q\in U_1(\mathbf{k})$. Thus $U_1\subset\mathcal U_{\mathbb P^2}$.

Over the small-quantum locus $U_1$, the reduced spectral cover is cut out by $\lambda^3 = 27q$, or equivalently $q = \lambda^3/27$. Since $|27|_{\mathbf{k}}=1$, the inequality $0 < |q|_{\mathbf{k}} < 1$ is equivalent to $0 < |\lambda|_{\mathbf{k}} < 1$, identifying the restricted cover with a punctured Berkovich disk in $\lambda$; in particular, it is connected.

Because every connected component of the finite \'etale cover $\tilde{\mathcal U}_{\mathbb P^2}\to\mathcal U_{\mathbb P^2}$ surjects onto the connected base $\mathcal U_{\mathbb P^2}$, any disconnection of $\tilde{\mathcal U}_{\mathbb P^2}$ would restrict to a disconnection over $U_1$. Thus the full reduced spectral cover is connected, defining a single local Hodge atom $\alpha$ with $m_\alpha=3$ and $a_\alpha=1$ whose three sheets each carry the trivial one-dimensional $\mathsf{Hod}$-representation, recovering $\mathsf{CF}_{\mathrm{coarse}}(\mathbb P^2) = 3\, H^*(\mathrm{pt})$.
\end{example}

To compare local Hodge atoms across birational modifications and projective bundles, we use the analytic comparison theorems of Chapter~\ref{chap:gw}. 

 \ 

Let $\pi\colon\widetilde X = \mathrm{Bl}_Z X \to X$ be the blowup of $X$ along a smooth closed subvariety $Z\subset X$ of codimension $r\ge 2$, and set $X' := X\sqcup Z^{\sqcup(r-1)}$. By Theorem~\ref{thm:blowup-existence} and Lemma~\ref{lem:psi-hod-equivariant}, there exists a $\mathsf{Hod}_{\mathbf{k}}$-equivariant isomorphism $\Psi\colon U_{\widetilde X}^{\mathsf{Hod}}\xrightarrow{\sim} U_{X'}^{\mathsf{Hod}}$ between nonempty open domains of the Hodge-fixed loci intertwining $\boldsymbol\kappa_{\widetilde X}$ and $\boldsymbol\kappa_{X'} = \boldsymbol\kappa_X\oplus\boldsymbol\kappa_Z^{\oplus(r-1)}$. Choosing a connected open analytic neighborhood $\mathbb U_{\widetilde X}\subset U_{\widetilde X}^{\mathsf{Hod}}\cap\mathcal U_{\widetilde X}$ of a common generic point $b$ such that $\mathbb U_{X'} := \Psi(\mathbb U_{\widetilde X}) \subset U_{X'}^{\mathsf{Hod}}\cap\mathcal U_{X'}$, the isomorphism $\Psi$ lifts to an isomorphism between the restricted spectral covers $\tilde{\mathbb U}_{\widetilde X}\xrightarrow{\sim}\tilde{\mathbb U}_{X'}$, inducing a bijection
\[
  \pi_0(\tilde{\mathbb U}_{\widetilde X}) \stackrel{\sim}{\longrightarrow} \pi_0(\tilde{\mathbb U}_{X'}).
\]
Because every connected component of the finite \'{e}tale cover $\tilde{\mathcal U}_{\widetilde X}\to\mathcal U_{\widetilde X}$ surjects onto $\mathcal U_{\widetilde X}$, the inclusion of the cover over $\mathbb U_{\widetilde X}$ into the cover over $\mathcal U_{\widetilde X}$ induces a surjective map $\pi_0(\tilde{\mathbb U}_{\widetilde X})\twoheadrightarrow\pi_0(\tilde{\mathcal U}_{\widetilde X}) = \mathsf{HAtoms}_{\mathrm{loc}}(\widetilde X)$. Using the disjointness of factor spectra on $\mathcal U_{X'}$ (Lemma~\ref{lem:disjoint-union-coarse}), we have $\pi_0(\tilde{\mathcal U}_{X'}) = \mathsf{HAtoms}_{\mathrm{loc}}(X)\sqcup \bigsqcup_{i=1}^{r-1}\mathsf{HAtoms}_{\mathrm{loc}}(Z)$, giving the blowup correspondence span
\begin{equation}\label{eq:atom_correspondence}
\begin{array}{ccc}
\pi_0(\tilde{\mathbb{U}}_{\widetilde{X}}) & \stackrel{\sim}{\longrightarrow} & \pi_0(\tilde{\mathbb{U}}_{X'}) \\[4pt]
\Big\downarrow & & \Big\downarrow \\[4pt]
\mathsf{HAtoms}_{\mathrm{loc}}(\widetilde{X}) & & \mathsf{HAtoms}_{\mathrm{loc}}(X) \sqcup \bigsqcup_{i=1}^{r-1} \mathsf{HAtoms}_{\mathrm{loc}}(Z),
\end{array}
\end{equation}
which defines a correspondence and preserves the total covering degree of the sheets mapping to each class. Identical correspondence diagrams arise from the disjoint-union decomposition $B_{X_1\sqcup X_2} = B_{X_1}\times B_{X_2}$ and the projective-bundle isomorphism $\Psi\colon U_{\mathbb P(V)}\xrightarrow{\sim} U_{X^{\sqcup r}}$ of Theorem~\ref{thm:quantum-LH-existence}.

\begin{definition}\label{def:global_hodge_atoms}
The set $\mathsf{HAtoms}$ of \emph{(spectral) Hodge atoms} is the quotient
\[
  \mathsf{HAtoms} := \left( \bigsqcup_{[X]} \mathsf{HAtoms}_{\mathrm{loc}}(X) \big/ \mathrm{Aut}(X) \right) \Bigg/ \sim,
\]
where $[X]$ ranges over isomorphism classes of smooth complex projective varieties and $\sim$ is the equivalence relation generated by the elementary correspondences~\eqref{eq:atom_correspondence} for disjoint unions, blowups, and projective bundles. The \emph{spectral chemical formula} of $X$ is the element
\[
  \mathsf{CF}(X) := \sum_{\alpha \in \mathsf{HAtoms}_{\mathrm{loc}}(X)} m_\alpha \, [\alpha] \;\in\; \mathbb{Z}_{\ge 0}^{\oplus\mathsf{HAtoms}},
\]
where $[\alpha]\in\mathsf{HAtoms}$ denotes the equivalence class of $\alpha$ and $m_\alpha = \deg(\pi_\alpha)$ is its covering degree.
\end{definition}

\subsection{The dimension filtration and comparison with coarse atoms}

For each integer $d\ge 0$, define $\mathsf{HAtoms}_{\le d}\subset\mathsf{HAtoms}$ (respectively $\mathsf{Atoms}_{\mathrm{coarse},\le d}\subset\mathsf{Atoms}_{\mathrm{coarse}}$) to be the subset of atoms occurring in $\mathsf{HAtoms}_{\mathrm{loc}}(W)$ (respectively $\mathsf{CF}_{\mathrm{coarse}}(W)$) for at least one smooth complex projective variety $W$ with $\dim_{\mathbb C} W\le d$. This defines an exhaustive increasing filtration
\[
  \mathsf{HAtoms}_{\le 0} \subseteq \mathsf{HAtoms}_{\le 1} \subseteq \mathsf{HAtoms}_{\le 2} \subseteq \cdots,\qquad \bigcup_{d\ge 0}\mathsf{HAtoms}_{\le d} = \mathsf{HAtoms}.
\]

Because the correspondence~\eqref{eq:atom_correspondence} preserves total covering degrees across sheets, $\mathsf{CF}(X)$ satisfies the same additivity formulas as $\mathsf{CF}_{\mathrm{coarse}}(X)$:
\[
  \mathsf{CF}(\mathrm{Bl}_Z X) = \mathsf{CF}(X) + (r-1)\mathsf{CF}(Z),\qquad \mathsf{CF}\bigl(\mathbb P(V)\bigr) = r\,\mathsf{CF}(X),
\]
and the Weak Factorization argument of Theorem~\ref{thm:non-rationality-atoms} carries over verbatim to $\mathsf{CF}(X)$:

\begin{proposition}\label{prop:nonrationality}
Let $X$ be a smooth complex projective variety of dimension $d \ge 2$. If $\mathsf{CF}(X)$ contains a Hodge atom $\alpha \notin \mathsf{HAtoms}_{\le d-2}$, then $X$ is not rational.
\end{proposition}

Each local Hodge atom $\alpha$ determines the common representation class $[E^\alpha]$ of its fibers. This assignment defines the coarsening map:

\begin{proposition}\label{prop:coarsening}
The assignment $\alpha\mapsto [E^\alpha]$ descends to a well-defined map
\[
  c \colon \mathsf{HAtoms} \longrightarrow \mathsf{Atoms}_{\mathrm{coarse}}
\]
satisfying $c(\mathsf{HAtoms}_{\le d})\subseteq \mathsf{Atoms}_{\mathrm{coarse},\le d}$ for all $d\ge 0$. Moreover, the numerical invariants $\rho_\alpha$ and $P_\alpha(t)$ factor through $c$, and the $\mathbb Z$-linear extension $c_*\colon \mathbb Z_{\ge 0}^{\oplus\mathsf{HAtoms}}\to \mathbb Z_{\ge 0}^{\oplus\mathsf{Atoms}_{\mathrm{coarse}}}$ maps the spectral chemical formula to the coarse chemical formula:
\[
  c_*\bigl(\mathsf{CF}(X)\bigr) = \sum_{\alpha\in\mathsf{HAtoms}_{\mathrm{loc}}(X)} m_\alpha\, c([\alpha]) = \mathsf{CF}_{\mathrm{coarse}}(X).
\]
\end{proposition}
\begin{proof}
By Lemma~\ref{lem:rigid_rep}, $[E^\alpha]$ is constant on each connected component $\tilde{\mathcal U}_{X,\alpha}$ and is invariant under $\mathrm{Aut}(X)$. By Lemma~\ref{lem:psi-hod-equivariant}, the local isomorphisms $\Psi$ inducing the elementary correspondences for disjoint unions, blowups, and projective bundles are $\mathsf{Hod}_{\mathbf{k}}$-equivariant and intertwine the Euler operators, so they preserve the isomorphism classes $[E^\alpha]$ of the generalized eigenspaces over the comparison domains $\mathbb U$. Hence $\alpha\mapsto [E^\alpha]$ is constant on $\sim$-equivalence classes and descends to $c\colon\mathsf{HAtoms}\to\mathsf{Atoms}_{\mathrm{coarse}}$. Since each component $\tilde{\mathcal U}_{X,\alpha}$ contributes $m_\alpha$ distinct eigenvalues at $b\in\mathcal U_X(\mathbf{k})$ whose generalized eigenspaces belong to the class $c([\alpha])$, summing $m_\alpha c([\alpha])$ over $\alpha\in\mathsf{HAtoms}_{\mathrm{loc}}(X)$ recovers $\mathsf{CF}_{\mathrm{coarse}}(X)$.
\end{proof}

\begin{remark}
Note that while the sum of the covering degrees $m_\alpha$ in each equivalence class is preserved under the elementary correspondences, individual local covering degrees can change: for example, the projective-bundle correspondence between $\mathbb P^2$ and $\mathrm{pt}^{\sqcup 3}$ relates the single degree-$3$ local atom of $\mathbb P^2$ (Example~\ref{ex:P2-spectral-atom}) to the three degree-$1$ local atoms of $\mathrm{pt}^{\sqcup 3}$, so that both give three copies of the global Hodge atom represented by a point in $\mathbb Z_{\ge0}^{\oplus\mathsf{HAtoms}}$. 
\end{remark}

\chapter{From \texorpdfstring{$\mathsf{ncHodge}$}{ncHodge} structures to \texorpdfstring{$F$}{F}-bundles}
\label{chap:f-bundles}

In Chapter~\ref{chap:atoms}, we constructed the coarse and spectral Hodge atoms of a smooth complex projective variety $X$ from the pointwise spectral decomposition of the Euler endomorphism
    $\boldsymbol{\kappa}_b=(\mathsf{Eu}_b\star_b\cdot)$ along the Hodge-fixed locus $B_X^{\mathsf{Hod}}\subset B_X$. Two parts of the theory, however, require passing from the operator
    $\boldsymbol{\kappa}_b$ to the flat meromorphic connection underlying quantum cohomology: proving the product, projective-bundle, and blowup decompositions used in Chapter~\ref{chap:atoms}, and
    formulating Hodge atoms as local differential objects as in \cite{katzarkovpantevyu}. Over $B_X\times\mathbb D_u$, where $\mathbb D_u$ is the germ of the $\mathbf k$-analytic disk at $u=0$, quantum
    cohomology is encoded in the \emph{A-model quantum connection}
    \[
      \nabla_{\partial_u}
      =
      \partial_u
      +\frac{\mathsf{Eu}\star\cdot}{u^2}
      +\frac{\mathsf{Gr}}{u},
      \qquad
      \nabla_\xi
      =
      \partial_\xi-\frac{\xi\star\cdot}{u},
    \]
    which has a pole of order at most two in the $u$-direction and a simple pole along $u=0$ in the base directions $\xi\in T_{B_X}$. Its leading irregular endomorphism along $u=0$ recovers
    \[
      \boldsymbol{\kappa}_b
      =
      \left.\nabla_{u^2\partial_u}\right|_{(b,0)},
    \]
    while the subleading term $\mathsf{Gr}/u$ and the base operators $\nabla_\xi$ record the cohomological grading and the variation of the quantum product across $B_X$.

    To explain the passage in the chapter title, we begin over $\mathbb C$. Packaging Hodge filtrations and quantum products into meromorphic connections along an auxiliary $u$-line builds on Simpson's
    Rees-bundle description of the Hodge filtration \cite{simpson1996hodgefiltrationnonabeliancohomology}, Barannikov and Kontsevich's semi-infinite variations of Hodge structures
    \cite{BarannikovKontsevich1998}, and the theory of Saito structures, $F$-manifolds, and irregular connections \cite{SaitoPrimitiveForms1983,Hertling-Manin,Hertling2002} (see also
    \cite{CSabbah,HertlingManinTeleman2009,CDG}). Katzarkov, Kontsevich, and Pantev unified these data in the notion of a pure $\mathbb Q$-\emph{noncommutative Hodge ($\mathsf{ncHodge}$) structure}
    \cite{KatzarkovKontsevichPantev2008}, combining a meromorphic de Rham connection on $\mathbb A^1_{\mathbb C}$ (with a pole of order at most two at $u=0$ and a regular singularity at $u=\infty$), a
    rational Betti local system on $\mathbb C^\times$ compatible with the Stokes filtration at $u=0$, and a twistor opposedness condition on $\mathbb P^1_{\mathbb C}$. Promoting the A-model connection
    of a general variety $X$ to a variation of $\mathsf{ncHodge}$ structures over $\mathbb C$ requires complex-analytic convergence of the Gromov--Witten series together with Stokes rationality and
    opposedness. Working instead over the non-Archimedean field $\mathbf k$, where the Gromov--Witten series converge on the Berkovich base $B_X$, one retains only the meromorphic de Rham
    $(b,u)$-connection on $B_X\times\mathbb D_u$; this purely de Rham datum is an \emph{$F$-bundle}
    \cite{hinault2024decompositionframingfbundlesapplications,katzarkovpantevyu,HinaultLiYuZhangZhang2025}.

    Equipped with the A-model quantum connection, the trivial bundle over $B_X\times\mathbb D_u$ forms a \emph{maximal} $F$-bundle $(\mathcal H,\nabla)$: at each point $b\in B_X$, acting on the identity
    class via the residue of $\nabla_{u\xi}$ identifies $T_{B_X,b}$ with the central fiber $\mathcal H_{(b,0)}$. Maximality allows one to apply the local spectral decomposition theorem
    (Theorem~\ref{thm:decomposition}), by which any pointwise splitting of $\mathcal H_{(b,0)}$ into $\boldsymbol\kappa_b$-invariant summands with pairwise disjoint spectra lifts uniquely to an
    external-sum decomposition of $(\mathcal H,\nabla)$ over a local product of factor bases. Restricting to generic Hodge-fixed points $b\in\mathcal U_X\subset B_X^{\mathsf{Hod}}$ and keeping the
    $\mathsf{Hod}$-equivariant local connection germs yields the \emph{Hodge-atomic $F$-bundles} of \cite{katzarkovpantevyu} and, via the $F$-bundle decompositions for products, projective bundles, and
    blowups, the $F$-bundle chemical formula $\mathsf{CF}^F(X)$ refining $\mathsf{CF}_{\mathrm{coarse}}(X)$.

    Whereas this decomposition takes place over the generic locus $\mathcal U_X$, explicit Gromov--Witten invariants are typically accessible only on special subloci such as the small-quantum locus, 
    where distinct generic branches of the spectrum can coalesce. The second half of the chapter addresses how to extract atomic birational obstructions from such specializations: through graded
    evaluation maps and Jordan-defect invariants $\gamma_{b,\lambda}$, GKM localization matrices and numerical Hodge-number tests for complete intersections in flag varieties, Euler-power cyclicity
    criteria certifying that a cluster undergoes no further generic splitting, and the spectral projectors and ultrametric cluster  trees of \emph{spectral molecules} governing coalescing eigenvalues.

\subsection*{Organization of the chapter}
\begin{itemize}
  \item \textbf{Section~\ref{sec:ncHodge}} recalls the Rees construction for pure rational Hodge structures and introduces pure $\mathbb{Q}$-$\mathsf{ncHodge}$ structures and their variations, concluding with the A-model quantum connection as the motivating de Rham model.

  \item \textbf{Section~\ref{sec:f-bundles}} develops the theory of analytic and formal $F$-bundles: the tangent action $\mu_b$, the leading irregular endomorphism $\boldsymbol{\kappa}_b$, maximality, framings, and the local spectral decomposition theorem. We construct the A-model $F$-bundles over the overmaximal base $\mathcal{B}_X$ and the maximal base $B_X$, prove flatness and $\mathsf{Hod}$-equivariance, establish the product, projective-bundle, and blowup decompositions, and define Hodge-atomic $F$-bundle classes $\mathsf{HAtoms}^F$ and their birational obstruction theorem.

  \item \textbf{Section~\ref{sec:evaluation-flag-applications}} connects the Hodge-fixed spectrum to Gu\'er\'e's graded evaluation maps and Jordan-defect invariant $\gamma_{b,\lambda}$, explaining how K3 Hodge structures emerge as rationality obstructions for cubic, Gushel--Mukai, and Verra fourfolds. We then present the GKM localization algorithm and numerical Hodge-number test for Fano complete intersections in flag varieties, followed by the Euler-power cyclicity criteria for certifying that a spectral cluster does not split further along $B_X^{\mathsf{Hod}}$.

\item \textbf{Section~\ref{sec:molecule-molecules}} introduces realized spectral molecules via spectral projectors onto subsets of eigenvalues and their local $F$-bundle factors.
\end{itemize}

\section{A primer on \texorpdfstring{$\mathsf{ncHodge}$}{ncHodge} structures}
\label{sec:ncHodge}

Let $\bigl(V_{\mathbb Q},\bigoplus_{p\in\mathbb Z}V^{p,k-p}\bigr)$ be a pure $\mathbb Q$-Hodge structure of weight $k$, with decreasing Hodge filtration $F^pV_{\mathbb C}=\bigoplus_{p'\ge p}V^{p',k-p'}$ (Definition~\ref{def:hs-bigrading}). Via the \emph{Rees module construction} \cite{simpson1996hodgefiltrationnonabeliancohomology, KatzarkovKontsevichPantev2008}, we associate to $(V_{\mathbb C},F^\bullet V_{\mathbb C})$ a quasi-coherent sheaf $\mathsf{H}$ on $\mathbb{A}_{\mathbb C}^1=\operatorname{Spec}\mathbb{C}[u]$ whose module of global sections is the graded $\mathbb{C}[u]$-submodule
\[
  \Gamma(\mathbb{A}_{\mathbb C}^1, \mathsf{H}) := \bigoplus_{m\in\mathbb{Z}} u^m F^{-m}V_{\mathbb{C}} = \bigoplus_{p\in\mathbb{Z}} u^{-p} F^{p}V_{\mathbb{C}} \;\subset\; V_{\mathbb{C}} \otimes_{\mathbb{C}} \mathbb{C}[u, u^{-1}].
\]

\begin{lemma}\label{lem:rees-bundle}
The sheaf $\mathsf{H}\to\mathbb{A}_{\mathbb C}^1$ is an algebraic vector bundle of rank $r:=\dim_{\mathbb Q}V_{\mathbb Q}$, with fibers
\[
  \mathsf{H}_{u_0} \;\cong\; V_{\mathbb{C}} \quad (u_0\in\mathbb{C}^\times), \qquad
  \mathsf{H}_0 \;\cong\; \operatorname{gr}_F^{\bullet}V_{\mathbb{C}} := \bigoplus_{p\in\mathbb{Z}} F^pV_{\mathbb{C}}/F^{p+1}V_{\mathbb{C}} \;\cong\; \bigoplus_{p\in\mathbb{Z}} V^{p,k-p}.
\]
\end{lemma}
\begin{proof}
Choose a basis $\{v_j\}_{j=1}^r$ of $V_{\mathbb C}$ adapted to the Hodge decomposition, with $v_j\in V^{p_j,k-p_j}\subset F^{p_j}V_{\mathbb C}$. Then $e_j := u^{-p_j}v_j$ belongs to $\Gamma(\mathbb{A}_{\mathbb C}^1,\mathsf{H})$ in degree $-p_j$. Since $\{v_j\}_{j=1}^r$ is a $\mathbb{C}[u,u^{-1}]$-basis of $V_{\mathbb C}\otimes_{\mathbb C}\mathbb{C}[u,u^{-1}]$ and each $u^{-p_j}$ is invertible in $\mathbb{C}[u,u^{-1}]$, the sections $e_1,\dots,e_r$ are $\mathbb{C}[u]$-linearly independent; moreover, every element of $u^{-p} F^{p}V_{\mathbb C}$ is a $\mathbb{C}$-linear combination of $u^{-p} v_j = u^{p_j-p}e_j$ with $p_j\ge p$. Thus $\{e_1,\dots,e_r\}$ is a free $\mathbb C[u]$-basis of $\Gamma(\mathbb{A}_{\mathbb C}^1,\mathsf{H})$.

Inverting $u$ gives $\Gamma(\mathbb{A}_{\mathbb C}^1,\mathsf{H})\otimes_{\mathbb{C}[u]}\mathbb{C}[u,u^{-1}] = V_{\mathbb C}\otimes_{\mathbb C}\mathbb C[u,u^{-1}]$, so $\mathsf{H}_{u_0}\cong V_{\mathbb C}$ for every $u_0\in\mathbb{C}^\times$. At $u_0=0$, the degree-$(-p)$ summand of $u\Gamma(\mathbb{A}_{\mathbb C}^1,\mathsf{H})$ is $u(u^{-p-1}F^{p+1}V_{\mathbb C}) = u^{-p}F^{p+1}V_{\mathbb C}$, so the quotient $\Gamma(\mathbb{A}_{\mathbb C}^1,\mathsf{H})/u\Gamma(\mathbb{A}_{\mathbb C}^1,\mathsf{H})$ in degree $-p$ is $u^{-p}F^pV_{\mathbb C}/u^{-p}F^{p+1}V_{\mathbb C}\cong\operatorname{gr}_F^pV_{\mathbb C}$.
\end{proof}

\ 

Recall that for a finite-rank free module $\mathcal{M}$ over $R[u^{-1}]$ (where $R = \mathbb C[u]$ in the algebraic setting or $R = \mathbb C\{u\}$ in the convergent analytic setting at $u=0$) equipped with a connection $\nabla$, an \emph{$R$-lattice} in $\mathcal{M}$ is a finitely generated (hence free) $R$-submodule $\mathcal{L}\subset\mathcal{M}$ such that $\mathcal{L}\otimes_{R} R[u^{-1}]\xrightarrow{\sim}\mathcal{M}$. The lattice $\mathcal{L}$ is a \emph{logarithmic lattice} for $\nabla$ (and $\nabla$ has a \emph{regular singularity} at $u=0$) if $\nabla_{u\partial_u}(\mathcal{L})\subset\mathcal{L}$; in this case, $\nabla_{u\partial_u}(u\mathcal L)\subset u\mathcal L$ by the Leibniz rule, and $\nabla_{u\partial_u}$ induces the \emph{logarithmic residue} endomorphism on the central fiber $\mathcal{L}_0 := \mathcal{L}/u\mathcal{L}$:
\[
  \operatorname{Res}_{u=0}(\nabla)\colon \mathcal{L}/u\mathcal{L}\longrightarrow \mathcal{L}/u\mathcal{L},
  \qquad [s]\longmapsto [\nabla_{u\partial_u}(s)].
\]
More generally, $\nabla$ has a \emph{pole of order at most $2$} along a lattice $\mathcal{L}$ if $\nabla_{u^2\partial_u}(\mathcal{L})\subset\mathcal{L}$, so that in any $R$-basis of $\mathcal{L}$ the connection takes the form $\nabla = d + A(u)\,\frac{du}{u^2}$ with $A(u)\in\operatorname{Mat}_{r\times r}(R)$.

\ 

Equip $V_{\mathbb C}\otimes_{\mathbb C}\mathbb{C}[u,u^{-1}]$ with the connection
\[
  \nabla \;:=\; d + \frac{k}{2}\operatorname{id}_{V_{\mathbb C}}\otimes\frac{du}{u}.
\]

\begin{lemma}\label{lem:rees-residue}
For a pure $\mathbb Q$-Hodge structure $\bigl(V_{\mathbb Q},\bigoplus_{p\in\mathbb Z}V^{p,k-p}\bigr)$ of weight $k$, the Rees module $\Gamma(\mathbb{A}_{\mathbb C}^1,\mathsf{H}) = \bigoplus_{p\in\mathbb Z} u^{-p}F^pV_{\mathbb C}$ is a logarithmic lattice for $\nabla$, on whose central fiber $\mathsf{H}_0 \cong \bigoplus_{p\in\mathbb Z}\operatorname{gr}_F^p V_{\mathbb C}$ the residue $\operatorname{Res}_{u=0}(\nabla)$ acts on $\operatorname{gr}_F^p V_{\mathbb C}\cong V^{p,k-p}$ as multiplication by $\frac{k}{2}-p$. Furthermore, analytic continuation of $\nabla$-flat sections along the counterclockwise unit circle based at $u_0=1$ preserves $V_{\mathbb Q}\subset V_{\mathbb C}\cong\mathsf{H}_1$ with monodromy $(-1)^k\operatorname{id}_{V_{\mathbb Q}}$.
\end{lemma}
\begin{proof}
For $v\in F^pV_{\mathbb C}$, the Leibniz rule gives
\[
  \nabla(u^{-p}v) = -pu^{-p}v\,\frac{du}{u} + \frac{k}{2}u^{-p}v\,\frac{du}{u} = \left(\frac{k}{2}-p\right)u^{-p}v\,\frac{du}{u},
\]
so $\nabla_{u\partial_u}$ preserves $\Gamma(\mathbb{A}_{\mathbb C}^1,\mathsf{H})$ and induces multiplication by $\frac{k}{2}-p$ on $\operatorname{gr}_F^p V_{\mathbb C}$. Near $u_0=1$, the unique $\nabla$-flat section with value $v\in V_{\mathbb C}$ at $u_0=1$ is $s_v(u) = \exp\bigl(-\frac{k}{2}\log u\bigr)v$, whose analytic continuation along $u(t) = e^{2\pi\mathbf i t}$ ($t\in [0,1]$) multiplies $v$ by $e^{-\pi\mathbf i k} = (-1)^k$.
\end{proof}

While Deligne's canonical extension of a regular-singular flat bundle across a puncture is determined uniquely by choosing a half-open interval of length $1$ for the real parts of the residue eigenvalues \cite[Proposition~II.5.4]{deligne1970equations}, choosing a lattice $\mathsf H\to\mathbb A^1_{\mathbb C}$ across $u=0$ on which $\nabla$ has a pole of order at most $2$ is a genuine additional datum that plays the role of the Hodge filtration in the noncommutative setting \cite{KatzarkovKontsevichPantev2008, CSabbah}.

\begin{definition}[{\cite[Definition~2.5]{KatzarkovKontsevichPantev2008}}]\label{def:nc-Hodge-structure}
A \emph{pure $\mathbb{Q}$-$\mathsf{ncHodge}$ structure} of rank $r$ consists of:
\begin{itemize}
  \item \emph{(de Rham data)} a rank-$r$, $\mathbb{Z}/2\mathbb{Z}$-graded algebraic vector bundle $\mathsf{H}\to \mathbb{A}^{1}_{\mathbb C}$ equipped with an even algebraic connection $\nabla$ on $\mathsf{H}|_{\mathbb{A}_{\mathbb C}^1\setminus\{0\}}$;
  \item \emph{(Betti data)} a $\mathbb{Q}$-local system $\mathcal{E}_B$ of $r$-dimensional $\mathbb{Z}/2\mathbb{Z}$-graded $\mathbb{Q}$-vector spaces on $\mathbb{C}^\times = (\mathbb{A}_{\mathbb C}^1\setminus\{0\})^{\mathrm{an}}$; and
  \item \emph{(Comparison data)} an isomorphism of $\mathbb{Z}/2\mathbb{Z}$-graded analytic vector bundles $\operatorname{iso}\colon \mathcal{E}_B\otimes_{\mathbb{Q}}\mathcal{O}^{\mathrm{an}}_{\mathbb{C}^\times}\xrightarrow{\sim}\mathsf{H}^{\mathrm{an}}|_{\mathbb{C}^\times}$,
\end{itemize}
satisfying the following four axioms:
\begin{enumerate}
  \item[(a)] \emph{(Pole orders)} $\nabla$ has a pole of order at most $2$ at $u_0=0$ on $\mathsf H$ and a regular singularity at $u_0=\infty$. Explicitly, in a $\mathbb Z/2\mathbb Z$-graded holomorphic frame of $\mathsf H^{\mathrm{an}}$ near $u_0=0$ and of a logarithmic extension near $v := u^{-1} = 0$,
  \[
    \nabla = d + \left(\sum_{m=-2}^{\infty}A_m u^m\right)du \quad (u\to 0),\qquad \nabla = d + \left(\sum_{m=-1}^{\infty}B_m v^m\right)dv \quad (v\to 0).
  \]
  \item[(b)] \emph{(de Rham--Betti compatibility)} $\operatorname{iso}$ is flat with respect to $1\otimes d$ and $\nabla^{\mathrm{an}}$, identifying $\mathcal{E}_B\otimes_{\mathbb{Q}}\mathbb{C}$ with the local system $(\mathsf{H}^{\mathrm{an}}|_{\mathbb{C}^\times})^{\nabla}$ of $\nabla$-flat sections.
  \item[(c)] \emph{(Stokes rationality)} On the real oriented circle of directions at $u_0=0$, the Deligne--Malgrange--Stokes filtration $\{\mathbf S_{\leq\phi}\}$ on the local system $\mathbf S$ of $\nabla$-flat sections is defined over the rational local system $\mathbf S_{\mathbb Q}$ induced by $\mathcal E_B$ via $\operatorname{iso}$. Here the \emph{exponential factors} $\phi$ are the polar parts in the formal decomposition of $\nabla$ at $u_0=0$: by the Levelt--Turrittin theorem (recalled as Theorem~\ref{thm:turrittin-levelt}), after a ramification $u=v^{\ell}$ the formal completion of $\nabla$ at $u_0=0$ becomes a direct sum of pieces $\mathcal E^{\phi}\otimes\mathcal R_\phi$, where $\phi\in v^{-1}\mathbb C[v^{-1}]$, $\mathcal E^{\phi}$ is the rank-one connection with horizontal section $e^{\phi}$, and $\mathcal R_\phi$ is regular singular. The subsheaf $\mathbf S_{\leq\phi}$ consists of the flat sections whose growth along a given direction is at most that of $e^{\phi}$ (Section~\ref{ss:sod-stokes-paths}). The condition is that for every exponential factor $\phi$, $(\mathbf S_{\leq\phi}\cap\mathbf S_{\mathbb Q})\otimes_{\mathbb Q}\mathbb C = \mathbf S_{\leq\phi}$ as sheaves on the circle of directions \cite[\S2.1.3]{KatzarkovKontsevichPantev2008}.
  \item[(d)] \emph{(Opposedness)} Let $\iota\colon\mathbb P^1_{\mathbb C}\to\mathbb P^1_{\mathbb C}$ be the antiholomorphic involution $\iota(u)=1/\bar u$ fixing the unit circle $|u|=1$. Gluing $\mathsf H^{\mathrm{an}}$ over $|u|\le 1$ to $\iota^*\overline{\mathsf H}^{\mathrm{an}}$ over $|u|\ge 1$ along $|u|=1$ via the real structure $\mathcal E_B\otimes_{\mathbb Q}\mathbb R$ yields a holomorphic vector bundle $\widehat{\mathsf H}\to\mathbb P^1_{\mathbb C}$ that is holomorphically trivial: $\widehat{\mathsf H}\cong\mathcal O_{\mathbb P^1_{\mathbb C}}^{\oplus r}$ \cite[\S2.1.4]{KatzarkovKontsevichPantev2008}.
\end{enumerate}
\end{definition}

For a pure $\mathbb Q$-Hodge structure $(V_{\mathbb Q},\bigoplus_p V^{p,k-p})$ of weight $k$ (placed in parity $k\bmod 2$), the Rees bundle $(\mathsf H,\nabla)$ of Lemmas~\ref{lem:rees-bundle}--\ref{lem:rees-residue} together with the local system $\mathcal E_B$ of branches of the flat sections $u^{-k/2}v$, with $v\in V_{\mathbb Q}$, satisfies Axioms~(a)--(d): the Stokes filtration in~(c) is trivial because $\nabla$ is regular singular at $u=0$, and Axiom~(d) is equivalent to the classical opposedness identity $F^p V_{\mathbb C}\oplus\overline{F^{k+1-p}V_{\mathbb C}} = V_{\mathbb C}$ \cite{simpson1996hodgefiltrationnonabeliancohomology, KatzarkovKontsevichPantev2008}. This $\mathsf{ncHodge }$-structure depends on the representation of the Hodge group $\mathsf{Hod}$ (not of the Mumford--Tate group $\mathsf{MT}$) defined in Chapter~\ref{chap:atoms}.

\begin{definition}[{\cite[Definition~2.7]{KatzarkovKontsevichPantev2008}}]\label{def:variation-nc-Hodge}
Let $B$ be a complex manifold. A \emph{variation of pure $\mathbb{Q}$-$\mathsf{ncHodge}$ structures} of rank $r$ over $B$ consists of a rank-$r$, $\mathbb{Z}/2\mathbb{Z}$-graded holomorphic vector bundle $\mathsf{H}\to B\times\mathbb{A}_{\mathbb C}^1$ (algebraic along the $\mathbb A^1_{\mathbb C}$-fibers) with an even flat holomorphic connection $\nabla$ on $\mathsf{H}|_{B\times\mathbb C^\times}$, a $\mathbb{Z}/2\mathbb{Z}$-graded $\mathbb{Q}$-local system $\mathcal{E}_{\mathbb Q}$ on $B\times\mathbb{C}^\times$, and a flat isomorphism $\operatorname{iso}\colon \mathcal{E}_{\mathbb Q}\otimes_{\mathbb{Q}}\mathcal{O}^{\mathrm{an}}_{B\times\mathbb{C}^\times}\xrightarrow{\sim}\mathsf{H}^{\mathrm{an}}|_{B\times\mathbb{C}^\times}$, such that:
\begin{enumerate}
  \item[(a)] $\nabla_{u^2\partial_u}\colon\mathsf{H}\to\mathsf{H}$ is a holomorphic differential operator on $B\times\mathbb{A}_{\mathbb C}^1$, and $\nabla$ has a regular singularity along $B\times\{\infty\}$;
  \item[(b)] \emph{(Griffiths transversality)} for every local holomorphic vector field $\xi$ on $B$, $\nabla_{u\xi}\colon\mathsf{H}\to\mathsf{H}$ is a holomorphic differential operator across $B\times\{0\}$;
  \item[(c)] the relative Deligne--Malgrange--Stokes filtration at $u=0$ is defined over $\mathcal E_{\mathbb Q}$; and
  \item[(d)] for every $b\in B$, the fiberwise glued bundle $\widehat{\mathsf H}_b\to\mathbb P^1_{\mathbb C}$ is holomorphically trivial, and $\nabla$ extends meromorphically with Poincar\'e rank at most $1$ along $B\times\{0,\infty\}$.
\end{enumerate}
\end{definition}

\begin{example}[The small A-model quantum connection {\cite[\S3.1]{KatzarkovKontsevichPantev2008}}]\label{ex:A-model-nc}
Let $X$ be a smooth connected complex projective variety of dimension $d$, equipped with a K\"ahler form $\omega$ whose integral cohomology class $[\omega]$ is ample. Assume that $b_2(X)=1$ and that $[\omega]$ generates $H^2(X,\mathbb Z)$ modulo torsion, so that a curve class $\beta$ is indexed by its degree $n = \int_\beta\omega \in\mathbb Z_{\ge 0}$. Assume that the small quantum product $\star_q := \star_{\mathrm{small}}$ converges on an open disk $\mathbb D_q\subset\mathbb C$ and set $B := \mathbb D_q^\times = \mathbb D_q\setminus\{0\}$.

Let $V:= H^*(X,\mathbb Q)$, $V_{\mathbb C}:= V\otimes_{\mathbb Q}\mathbb C$, and $\mathsf H:= V_{\mathbb C}\otimes_{\mathbb C}\mathcal O_{B\times\mathbb A^1_{\mathbb C}}$, equipped with the cohomological parity grading ($H^k(X)$ in parity $k\bmod 2$).\footnote{Note that \cite[\S3.1]{KatzarkovKontsevichPantev2008} places $H^k(X)$ in parity $k-d\bmod 2$; the two conventions agree for $d$ even and differ by an overall parity shift of the bundle for $d$ odd, without altering the signs in the quantum product $\star_q$.} Define the meromorphic connection $\nabla$ on $\mathsf H$ by
\[
  \nabla_{\partial_u} := \partial_u + \frac{1}{u^2}\bigl(c_1(T_X)\star_q\cdot\bigr) + \frac{1}{u}\mathsf{Gr},\qquad
  \nabla_{\partial_q} := \partial_q - \frac{1}{qu}\bigl([\omega]\star_q\cdot\bigr),
\]
where $\mathsf{Gr}\in\mathrm{End}(V_{\mathbb C})$ is the grading operator
\[
  \mathsf{Gr}\big|_{H^k(X,\mathbb C)} := \frac{k-d}{2}\operatorname{id},
\]
which is related to the operator $\mathsf{Gr}_{\mathsf{Eu}}|_{H^k} = \frac{2-k}{2}\operatorname{id}$ of Chapter~\ref{chap:atoms} by $\mathsf{Gr}_{\mathsf{Eu}} = \bigl(1-\frac{d}{2}\bigr)\operatorname{id} - \mathsf{Gr}$.

The pair $(\mathsf H,\nabla)$ satisfies all de Rham conditions of Definition~\ref{def:variation-nc-Hodge}:
\begin{itemize}
\item By the dimensional constraint~\eqref{eq:dimensional-constraint}, the class $\alpha\star_\beta\gamma$ has cohomological degree $\deg(\alpha)+\deg(\gamma)-2\int_\beta c_1(T_X)$, which preserves cohomological parity and requires $\int_\beta c_1(T_X)\le 2d$. Since $b_2(X)=1$, we have $c_1(T_X) = \lambda[\omega]$ for a unique $\lambda\in\mathbb Q$; when $X$ is Fano ($\lambda > 0$), any contributing curve class satisfies $\lambda n \le 2d$, so $\star_q$ is a polynomial in $q$ and $B$ may be taken to be all of $\mathbb C^\times$.
\item Set $C(q) := c_1(T_X)\star_q\cdot$ and $D(q) := [\omega]\star_q\cdot = \sum_{n\ge 0} q^n D_n$. By associativity and graded-commutativity of $\star_q$, $[C(q),D(q)] = 0$. Since $c_1(T_X) = \lambda[\omega]$, we have $C(q) = \lambda D(q)$ and $D_n(H^k(X))\subset H^{k+2-2\lambda n}(X)$, so $[\mathsf{Gr},D_n] = (1-\lambda n)D_n$. Summing over $n\ge 0$ gives $[\mathsf{Gr},D(q)] + q\partial_q C(q) = D(q)$, and hence
\[
  [\nabla_{\partial_u},\nabla_{q\partial_q}] = \frac{D(q) - q\partial_q C(q) - [\mathsf{Gr},D(q)]}{u^2} + \frac{[D(q),C(q)]}{u^3} = 0.
\]
Moreover, $\nabla_{u^2\partial_u} = u^2\partial_u + C(q) + u\mathsf{Gr}$ and $\nabla_{u\partial_q} = u\partial_q - q^{-1}D(q)$ are holomorphic across $u=0$, while in $v=u^{-1}$ near $u=\infty$, $\nabla_{v\partial_v} = -u\nabla_{\partial_u} = v\partial_v - vC(q) - \mathsf{Gr}$ and $\nabla_{\partial_q} = \partial_q - q^{-1}vD(q)$ define a logarithmic extension at $v=0$. Finally, across the large-volume limit $q=0$, the operators $\nabla_{uq\partial_q}$ and $\nabla_{u^2\partial_u}$ preserve the holomorphic lattice $\mathcal H := V_{\mathbb C}\otimes_{\mathbb C}\mathbb C\{q,u\}$, with $\nabla_{u^2\partial_u}|_{u=0} = c_1(T_X)\star_q\cdot = \boldsymbol\kappa_{\mathrm{small}}$.
\end{itemize}
\end{example}

\section{\texorpdfstring{$F$}{F}-bundles}
\label{sec:f-bundles}

Promoting the de Rham connection of Example~\ref{ex:A-model-nc} to a full variation of pure $\mathbb Q$-$\mathsf{ncHodge}$ structures over $\mathbb C$ involves three analytic and topological requirements:
\begin{enumerate}
  \item \emph{Complex-analytic convergence.} The Gromov--Witten potential is a formal series whose complex-analytic convergence is established only for restricted classes of varieties \cite{Iritani2007,li2026convergencesemisimplicitybigquantum}.
  \item \emph{Betti structure and Stokes rationality.} Constructing a compatible $\mathbb Q$-local system $\mathcal E_{\mathbb Q}$ and establishing rationality of the Stokes filtration at $u=0$ rely on Iritani's $\widehat{\Gamma}$-integral structure (Section~\ref{ss:sod-b-oscillatory}), the Gamma conjectures, and exponential type (Definition~\ref{def:exponential-type} in Chapter~\ref{chap:lg-bmodel}) \cite{Iritani2009Gamma,Galkin,chen2024exponentialtypeconjecture} (see also \cite{Sanda2020,pomerleano2024quantumconnectionfourierlaplacetransform}).
  \item \emph{Opposedness.} Verifying holomorphic triviality of the glued bundle $\widehat{\mathsf H}_b\to\mathbb P^1_{\mathbb C}$ requires Riemann--Hilbert and twistor methods \cite{CSabbah,ThomasReichelt2017}.
\end{enumerate}

For the birational geometry of Hodge atoms, however, it suffices to retain the de Rham connection near $u=0$ over the non-Archimedean field $\mathbf{k}$ of~\eqref{eq:puiseux}, where convergence holds on the Berkovich A-model base $B_X$ by Lemma~\ref{lem:GW-analyticity}. This leads to the notion of an \emph{$F$-bundle} \cite{Hertling-Manin, hinault2024decompositionframingfbundlesapplications, katzarkovpantevyu}.

\begin{definition}[{\cite[Definition~2.1]{hinault2024decompositionframingfbundlesapplications}, \cite[Definition~3.1]{katzarkovpantevyu}}]\label{def:f-bundles}
Let $K$ be a complete valued field of characteristic zero; in these lectures $K$ is either the non-Archimedean field $\mathbf k$ of~\eqref{eq:puiseux} (the A-model) or $\mathbb C$ (the B-model of Chapter~\ref{chap:lg-bmodel}). Let $\mathcal{B}$ be a smooth $K$-analytic supermanifold (or germ thereof), and let $\mathbb{D}_u$ denote the $K$-analytic $u$-disk (or its germ at $u=0$). An analytic \emph{$F$-bundle} $(\mathcal{H},\nabla)$ over $\mathcal{B}$ is a $K$-analytic $\mathbb{Z}/2\mathbb{Z}$-graded vector bundle $\mathcal{H}\to\mathcal{B}\times\mathbb{D}_u$ equipped with an even flat connection $\nabla$ on $\mathcal{H}|_{\mathcal{B}\times(\mathbb{D}_u\setminus\{0\})}$, meromorphic along $u=0$, such that $\nabla_{u^2\partial_u}$ and $\nabla_{u\xi}$ extend to regular differential operators on $\mathcal{H}$ across $u=0$ for every local vector field $\xi$ on $\mathcal{B}$. 
\end{definition}
\begin{remark}
    An analogous definition holds over formal disks; cf.\ \cite[Definition~2.1]{hinault2024decompositionframingfbundlesapplications}. From now on in this chapter $K=\mathbf k$, so that $u$ is a coordinate on a non-Archimedean disk: only the formal structure of $\nabla$ at $u=0$, not sectors or Stokes data, is available.
\end{remark}

By the Leibniz rule, $\nabla_{u\xi}(fs) = u\xi(f)s + (-1)^{|f||\xi|}f\nabla_{u\xi}(s)$ and $\nabla_{u^2\partial_u}(fs) = u^2(\partial_u f)s + f\nabla_{u^2\partial_u}(s)$, so along $u=0$ both operators induce $\mathcal O_{\mathcal B}$-linear endomorphisms of $\mathcal H|_{\mathcal B\times\{0\}}$. At each $\mathbf{k}$-rational point $b\in\mathcal B(\mathbf{k})$ (or over the completed residue field $\mathscr H(b)$ of a general Berkovich point), we obtain a parity-preserving $\mathbf{k}$-linear tangent-action map \[   \mu_b\colon   T_{\mathcal B,b}   \longrightarrow   \operatorname{End}(\mathcal H_{(b,0)}), \] and an even leading irregular endomorphism \[   \boldsymbol{\kappa}_b   \in   \operatorname{End}_{\bar0}   (\mathcal H_{(b,0)}). \] For homogeneous $\xi$, the endomorphism $\mu_b(\xi)$ has parity $|\xi|$.

An $F$-bundle $(\mathcal H,\nabla)$ is called \emph{maximal} (respectively \emph{overmaximal}) at $b\in\mathcal B$ if there exists an even vector $h\in\mathcal{H}_{(b,0),\bar{0}}$, called a \emph{cyclic vector}, such that the evaluation map
\[
  \operatorname{ev}_h\circ\mu_b\colon T_{\mathcal{B},b} \longrightarrow \mathcal{H}_{(b,0)}, \qquad \xi\longmapsto \mu_b(\xi)(h),
\]
is an isomorphism (respectively surjective); it is \emph{maximal} (respectively \emph{overmaximal}) on $\mathcal B$ if this holds at every $b\in\mathcal B$. Maximality is an open condition on $\mathcal B$.

When $(\mathcal H,\nabla)$ is maximal on $\mathcal B$, flatness of $\nabla$ endows $T_{\mathcal B}$ with an intrinsic tangent multiplication $\circ$ and Euler vector field $\mathsf{Eu}^F$ independent of the cyclic vector $h$ \cite[Lemma~3.9]{katzarkovpantevyu}:
\begin{itemize}
\item Flatness gives
\[
 [\nabla_{u\xi},\nabla_{u\zeta}]_{\mathrm{s}} = \nabla_{u^2[\xi,\zeta]_{\mathrm{s}}}
 = u\nabla_{u[\xi,\zeta]_{\mathrm{s}}}.
\]
Evaluating at $u=0$ gives $[\mu_b(\xi),\mu_b(\zeta)]_{\mathrm{s}} = 0$. Similarly, $[u^2\partial_u,u\xi] = u^2\xi$ implies $[\boldsymbol\kappa_b,\mu_b(\xi)] = 0$.
\item Consequently, the product $\circ_b$ and even vector $\mathsf{Eu}_b^F\in T_{\mathcal B,b}$ defined via a cyclic vector $h$ by $\mu_b(\xi\circ_b\zeta)(h) := \mu_b(\xi)\mu_b(\zeta)(h)$ and $\mu_b(\mathsf{Eu}_b^F)(h) := \boldsymbol\kappa_b(h)$ satisfy the $h$-independent endomorphism identities
\[
  \mu_b(\xi\circ_b\zeta) = \mu_b(\xi)\mu_b(\zeta),\qquad \mu_b(\mathsf{Eu}_b^F) = \boldsymbol\kappa_b,
\]
making $(T_{\mathcal B,b},\circ_b)$ a graded-commutative associative unital algebra (with unit $e_b$ characterized by $\mu_b(e_b)=\operatorname{id}_{\mathcal H_{(b,0)}}$).
\end{itemize}

\begin{definition}[{\cite[Definition~2.9]{hinault2024decompositionframingfbundlesapplications}}]\label{def:framing}
A \emph{framing} of an analytic $F$-bundle $(\mathcal{H},\nabla)$ is an even, flat, pole-free connection $\nabla^{\mathrm{fr}}$ on $\mathcal{H}$ such that, in any local $\nabla^{\mathrm{fr}}$-flat trivialization $\mathcal{H}\cong H\otimes_{\mathbf{k}}\mathcal{O}_{\mathcal{B}\times\mathbb{D}_u}$ (for a $\mathbb{Z}/2\mathbb{Z}$-graded $\mathbf{k}$-vector space $H$), the connection $\nabla$ takes the form
\[
  \nabla_{\partial_u} = \partial_{u} + \frac{1}{u^2}\boldsymbol{K} + \frac{1}{u}\boldsymbol{G}, \qquad
  \nabla_{\xi} = \partial_{\xi} + \frac{1}{u}\boldsymbol{A}(\xi),
\]
where $\boldsymbol{K},\boldsymbol{G}\in\operatorname{End}_{\mathbf{k}}(H)\otimes_{\mathbf{k}}\mathcal{O}(\mathcal{B})$ and $\boldsymbol{A}\in\operatorname{End}_{\mathbf{k}}(H)\otimes_{\mathbf{k}}\Omega^1(\mathcal{B})$ are independent of $u$. In such a frame, $\mu_b(\xi) = \boldsymbol{A}_b(\xi)$ and $\boldsymbol{\kappa}_b = \boldsymbol{K}_b$.
\end{definition}

\begin{example}[Rank-$1$ maximal $F$-bundles {\cite[Example~3.33]{hinault2024decompositionframingfbundlesapplications}}]\label{ex:rank1}
Let $\mathcal{B} := \mathbb{D}_t$ be a one-dimensional analytic disk over $\mathbf{k}$ with coordinate $t$ centered at $b=0$, and let $(\mathcal{H},\nabla)$ be a rank-$1$ even analytic $F$-bundle over $\mathcal{B}$. In a local trivializing section $s$ of $\mathcal{H}$, write
\[
  \nabla = d + u^{-2}f(t,u)\,du + u^{-1}g(t,u)\,dt,\qquad f(t,u),g(t,u)\in\mathbf{k}\{t,u\}.
\]
Flatness of $\nabla$ is equivalent to $\partial_t(u^{-2}f) = \partial_u(u^{-1}g)$, i.e.,
\[
  \frac{\partial f}{\partial t} = u\frac{\partial g}{\partial u} - g.
\]
Along $u=0$, $\mu_t(\partial_t) = g(t,0)$ and $\boldsymbol{\kappa}_t = f(t,0)$, so $(\mathcal H,\nabla)$ is maximal at $t=0$ if and only if $g(0,0)\neq 0$, in which case the intrinsic Euler vector field near $t=0$ is
\[
  \mathsf{Eu}^F = \frac{f(t,0)}{g(t,0)}\partial_t.
\]
Expanding $f = \sum_{m\ge 0} f_m(t)u^m$ and $g = \sum_{m\ge 0} g_m(t)u^m$, the flatness equation $\partial_t f_m = (m-1)g_m$ for $m=1$ shows that $f_1(t) = c\in\mathbf{k}$ is constant, and integrating $g$ with respect to $t$ produces a potential $\psi(t,u)\in\mathbf{k}\{t,u\}$ (unique up to adding $au$) such that $g = \partial_t\psi$ and $f = u\partial_u\psi - \psi + cu$. The trivialization $s$ comes from a framing $\nabla^{\mathrm{fr}}$ if and only if $g(t)$ is independent of $u$ and $f(t,u) = -\psi(t) + cu$ is affine-linear in $u$ (with $\boldsymbol G = c$).
\end{example}

\begin{definition}[{\cite[Definition~2.11]{hinault2024decompositionframingfbundlesapplications}, \cite[Definition~3.3]{katzarkovpantevyu}}]\label{def:external-sum}
Given analytic $F$-bundles $(\mathcal{H}^1,\nabla^1)$ over $\mathcal{B}_1$ and $(\mathcal{H}^2,\nabla^2)$ over $\mathcal{B}_2$, their \emph{external sum} is the $F$-bundle $(\mathcal{H}^1\boxplus\mathcal{H}^2, \nabla^1\boxplus\nabla^2)$ over $\mathcal{B}_1\times\mathcal{B}_2$ with bundle $\pi_1^\ast\mathcal{H}^1 \oplus \pi_2^\ast\mathcal{H}^2$ and connection $\pi_1^\ast\nabla^1\oplus\pi_2^\ast\nabla^2$ along the projections $\pi_i\colon \mathcal{B}_1\times\mathcal{B}_2\times\mathbb{D}_u \to \mathcal{B}_i\times\mathbb{D}_u$. At $b=(b_1,b_2)$, $\boldsymbol\kappa_{(b_1,b_2)} = \boldsymbol\kappa^1_{b_1}\oplus\boldsymbol\kappa^2_{b_2}$ and $\mu_{(b_1,b_2)}(\xi_1,\xi_2) = \mu^1_{b_1}(\xi_1)\oplus\mu^2_{b_2}(\xi_2)$, so the external sum is maximal at $(b_1,b_2)$ if and only if each factor is maximal at $b_i$.
\end{definition}

The local decomposition theorem for maximal $F$-bundles is the following:

\begin{theorem}[{\cite[Theorem~1.2]{hinault2024decompositionframingfbundlesapplications}, \cite[Theorem~4.1]{katzarkovpantevyu}}]\label{thm:decomposition}
Let $\mathcal{B}$ be an open analytic neighborhood of a $\mathbf{k}$-rational point $b$ in a smooth $\mathbf{k}$-analytic affine space, and let $(\mathcal{H},\nabla)$ be an analytic $F$-bundle over $\mathcal{B}$ that is maximal at $b$. Suppose that the central fiber decomposes into $\boldsymbol{\kappa}_b$-invariant $\mathbb{Z}/2\mathbb{Z}$-graded subspaces
\[
  \mathcal{H}_{(b,0)} = \bigoplus_{i\in I}\mathcal{H}_i
\]
such that $\operatorname{spec}(\boldsymbol{\kappa}_b|_{\mathcal{H}_i})\cap\operatorname{spec}(\boldsymbol{\kappa}_b|_{\mathcal{H}_j}) = \varnothing$ in $\overline{\mathbf{k}}$ for all $i\neq j$. Then there exist an open analytic neighborhood $\mathcal B'\subset\mathcal{B}$ of $b$ and a local product decomposition $\mathcal B'\cong\prod_{i\in I}\mathcal{B}_i$ over which $(\mathcal{H}|_{\mathcal B'\times\mathbb{D}_u},\nabla)$ is isomorphic to the external sum $\boxplus_{i\in I}(\mathcal{H}^i,\nabla^i)$ of maximal $F$-bundles $(\mathcal{H}^i,\nabla^i)$ over $\mathcal{B}_i$ extending the decomposition of $\mathcal{H}_{(b,0)}$. 
\end{theorem}

\begin{remark}
    Theorem~\ref{thm:decomposition} holds over any complete non-Archimedean field of characteristic zero with nontrivial absolute value that is trivial on $\mathbb Q$ \cite{hinault2024decompositionframingfbundlesapplications}; this is where the choice of $\mathbf k$ enters. When $H^{\mathrm{odd}}(X)\neq 0$, the base, the bundle, and the connection of the A-model $F$-bundle are understood in the sense of supergeometry, as stipulated after \cite[Definition~2.1]{hinault2024decompositionframingfbundlesapplications} and in \cite[Definition~3.1]{katzarkovpantevyu} (arXiv version~2); throughout these lectures, Theorem~\ref{thm:decomposition} and the comparison theorems of Section~\ref{sec:f-bundles} are used in this $\mathbb Z/2\mathbb Z$-graded form, in particular in Chapter~\ref{chap:af5}. The factor subbundles and tangent distributions are canonically determined by the spectral splitting of $\boldsymbol\kappa_b$, whereas local coordinates on $\mathcal B_i$ are non-canonical.
\end{remark}

\begin{example}[Simple spectrum {\cite[Example~3.34]{hinault2024decompositionframingfbundlesapplications}}]\label{ex:simple-spectrum}
When $\mathcal B$ is an $n$-dimensional purely even manifold and $(\mathcal H,\nabla)$ is maximal at $b\in\mathcal B(\mathbf{k})$ with $n$ distinct simple eigenvalues $\lambda_1,\dots,\lambda_n\in\mathbf{k}$ of $\boldsymbol\kappa_b$, Theorem~\ref{thm:decomposition} and Example~\ref{ex:rank1} decompose $(\mathcal H,\nabla)$ on a product neighborhood $\mathcal B'\cong\prod_{i=1}^n\mathcal B_i$ into $n$ rank-$1$ maximal $F$-bundles with diagonal connection
\[
  \nabla = d + u^{-1}\operatorname{diag}\!\left(\frac{\partial\psi_i}{\partial t_i}\,dt_i\right)_{i=1}^n + u^{-2}\operatorname{diag}\!\left(\left(u\frac{\partial\psi_i}{\partial u} - \psi_i + c_i u\right)du\right)_{i=1}^n,
\]
where $\lambda_i = -\psi_i(0,0)$ and $\frac{\partial\psi_i}{\partial t_i}(0,0)\neq 0$ for each $i=1,\dots,n$.
\end{example}

\subsection{The A-model \texorpdfstring{$F$}{F}-bundle}
\label{sec:a-model}

We now construct the A-model $F$-bundle of a smooth complex projective variety $X$ over the completed Puiseux field $\mathbf{k}$ of~\eqref{eq:puiseux}. Recall from Section~\ref{sec:quantum-as-tangent} and Definition~\ref{def:A-manifold} that the \emph{maximal A-model base} $B_X = U_1\times U_2\times U_{\mathrm{odd}}$ eliminates the divisor coordinates $t_1,\dots,t_\rho$ by absorbing them into the Novikov torus coordinates $q_1,\dots,q_\rho$ on $U_1$. If instead we retain the divisor coordinates $t_1,\dots,t_\rho$ on the open unit polydisk $\{|t_j|_x < 1\}_{j=1}^\rho$, the dressed Novikov variables $Q_j = q_j e^{t_j}$ have $|e^{t_j}|_x = 1$ (since $\mathbf{k}$ has residue characteristic zero) and thus remain in $U_1$. This defines the \emph{overmaximal A-model base} $\mathcal B_X$, in which $B_X = \{t_1=\cdots=t_\rho=0\}\subset\mathcal B_X$ sits as a closed analytic slice.

\ 

Let $\mathbb D_u$ be the germ at $0$ of the analytic $u$-disk over $\mathbf{k}$, and consider the trivial $\mathbb Z/2\mathbb Z$-graded vector bundle of rank $D := \dim_{\mathbb Q} H^*(X,\mathbb Q)$,
\[
  \mathcal{H} \;:=\; H^\ast(X,\mathbf{k})\otimes_{\mathbf{k}}\mathcal{O}_{\mathcal{B}_X\times\mathbb{D}_u},
\]
with constant frame $\{\Delta_a\}_{a\in I}$. We equip $\mathcal{H}$ with the \emph{A-model quantum connection} $\nabla$ defined by the framing operators (Definition~\ref{def:framing})
\[
  \boldsymbol{K} = (\mathsf{Eu}\star\cdot), \qquad
  \boldsymbol{G} = \mathsf{Gr}, \qquad
  \boldsymbol{A}(\xi) = -\,(\xi\star\cdot).
\]
On $\mathcal B_X$ we pull the connection back from $B_X$ by the map $p$ with $Q_j=q_je^{t_j}$ and all non-divisor coordinates fixed. Both $q_j\partial_{q_j}$ and $\partial_{t_j}$ map to $Q_j\partial_{Q_j}$ for $1\le j\le\rho$. Thus, in the constant frame, for $1\le j\le\rho$ and all $a\in I$,
\[
  \nabla_{\partial_u} = \partial_u + \frac{1}{u^2}(\mathsf{Eu}\star\cdot) + \frac{1}{u}\mathsf{Gr},
  \qquad
  \nabla_{q_j\partial_{q_j}} = q_j\partial_{q_j} - \frac{1}{u}(\Delta_j\star\cdot),
  \qquad
  \nabla_{\partial_{t_a}} = \partial_{t_a} - \frac{1}{u}(\Delta_a\star\cdot),
\]
where $\mathsf{Eu} = c_1(T_X) + \sum_{\deg\Delta_a\neq 2}\frac{2-\deg\Delta_a}{2}t_a\Delta_a$ and $\mathsf{Gr}|_{H^k(X,\mathbf{k})} = \frac{k-\dim_{\mathbb C}X}{2}\operatorname{id}$.

\begin{proposition}\label{prop:a-model-flat}
The A-model quantum connection $\nabla$ on $\mathcal{H}\to\mathcal{B}_X\times\mathbb{D}_u$ is flat, and $(\mathcal{H},\nabla)$ is an analytic $F$-bundle over $\mathcal{B}_X$ (and by restriction over $B_X$).
\end{proposition}
\begin{proof}
It suffices to check flatness on the maximal slice, since curvature pulls back under $p$. For any of its coordinate derivations $\xi\in\{q_j\partial_{q_j}, \partial_{t_a}:a\notin\{1,\dots,\rho\}\}$, write $M_\xi := (\xi\star\cdot)$. For two supercommuting coordinate derivations $\xi,\zeta$, we have
\[
  [\nabla_\xi,\nabla_\zeta]_{\mathrm{s}} = u^{-2}[M_\xi,M_\zeta]_{\mathrm{s}} - u^{-1}\bigl(\partial_\xi(M_\zeta) - (-1)^{|\xi||\zeta|}\partial_\zeta(M_\xi)\bigr) = 0,
\]
where $[M_\xi,M_\zeta]_{\mathrm{s}} = 0$ by the associativity and graded-commutativity of $\star$ (WDVV), and $\partial_\xi(M_\zeta) = (-1)^{|\xi||\zeta|}\partial_\zeta(M_\xi)$ by the symmetry of the fourth derivatives of $\Phi^{\mathrm{red}}_{\mathrm{q}}$ and the Divisor Axiom~(A5).

For the mixed commutator $[\nabla_{\partial_u},\nabla_\xi]$, using $[\partial_u,-u^{-1}M_\xi] = u^{-2}M_\xi$ and $\partial_\xi(\mathsf{Gr}) = 0$, we obtain
\[
  [\nabla_{\partial_u},\nabla_\xi] = u^{-2}\bigl(M_\xi - \partial_\xi(M_{\mathsf{Eu}}) - [\mathsf{Gr},M_\xi]\bigr) - u^{-3}[M_{\mathsf{Eu}},M_\xi].
\]
Here $[M_{\mathsf{Eu}},M_\xi] = 0$ by associativity and graded-commutativity of $\star$. Moreover, writing $\mathsf{Eu} = \sum_a \mathsf{Eu}^a \Delta_a$ (which is even, so $|\mathsf{Eu}^a|=|\Delta_a|$), we have $\partial_\xi(\mathsf{Eu}) = \mathsf{Gr}_{\mathsf{Eu}}(\xi)$ (where $\mathsf{Gr}_{\mathsf{Eu}} = \bigl(1-\frac{\dim_{\mathbb C}X}{2}\bigr)\operatorname{id} - \mathsf{Gr}$ acts on $H^k(X)$ by $\frac{2-k}{2}$) and $\partial_\xi(M_{\Delta_a}) = (-1)^{|\xi||\Delta_a|}\partial_{\Delta_a}(M_\xi)$; applying the super-Leibniz rule to $M_{\mathsf{Eu}} = \sum_a \mathsf{Eu}^a M_{\Delta_a}$, the two Koszul signs $(-1)^{|\xi||\Delta_a|}$ cancel and yield $\partial_\xi(M_{\mathsf{Eu}}) = M_{\mathsf{Gr}_{\mathsf{Eu}}(\xi)} + \partial_{\mathsf{Eu}}(M_\xi)$. Because $[\mathsf{Gr},M_\xi] = -[\mathsf{Gr}_{\mathsf{Eu}},M_\xi]$, the Euler homogeneity identity $\mathrm{Lie}_{\,\mathsf{Eu}}(\star) = \star$ in the flat frame reads
\[
  \partial_\xi(M_{\mathsf{Eu}}) + [\mathsf{Gr},M_\xi] = \partial_{\mathsf{Eu}}(M_\xi) + M_{\mathsf{Gr}_{\mathsf{Eu}}(\xi)} - [\mathsf{Gr}_{\mathsf{Eu}},M_\xi] = M_\xi,
\]
so $[\nabla_{\partial_u},\nabla_\xi] = 0$. Finally, $\nabla_{u^2\partial_u}$ and $\nabla_{u\xi}$ are regular across $u=0$.
\end{proof}

\begin{definition}\label{def:a-model-f-bundle}
The pair $(\mathcal{H},\nabla)$ over $\mathcal{B}_X$ is called the \emph{overmaximal A-model $F$-bundle} of $X$, and its restriction to $B_X\times\mathbb{D}_u$ is called the \emph{maximal A-model $F$-bundle} of $X$.
\end{definition}

Taking the cohomology unit $h = \mathbf{1}\in H^0(X,\mathbf{k})$ as the cyclic vector, the evaluation map $\Theta_b := \operatorname{ev}_{\mathbf{1}}\circ\mu_b$ at any $b\in\mathcal B_X$ acts on the coordinate derivations by
\[
  \Theta_b(q_j\partial_{q_j}) = -\,\Delta_j\star_b\mathbf{1} = -\,\Delta_j,\qquad
  \Theta_b(\partial_{t_a}) = -\,\Delta_a\star_b\mathbf{1} = -\,\Delta_a.
\]
On $\mathcal B_X$, $\Theta_b$ is surjective with $\rho$-dimensional kernel spanned by $\{q_j\partial_{q_j} - \partial_{t_j}\}_{j=1}^\rho$, so $(\mathcal H,\nabla)$ is overmaximal on $\mathcal B_X$. Restricting to the slice $B_X = \{t_1=\cdots=t_\rho=0\}$ kills $\ker\Theta_b$ and makes
\[
  \Theta_b\colon T_{B_X,b}\stackrel{\sim}{\longrightarrow} H^\ast(X,\mathbf{k}),\qquad \Theta_b(\xi) = -\xi,
\]
an isomorphism at every $b\in B_X$, establishing maximality of $(\mathcal H,\nabla)$ over $B_X$. Notice that because $\mu_b(\xi) = -(\xi\star_b\cdot)$ carries a minus sign, the intrinsic $F$-bundle multiplication $\circ_b$ and intrinsic Euler field $\mathsf{Eu}^F$ are related to the quantum product $\star_b$ and the Frobenius--Manin Euler field $\mathsf{Eu}$ by
\[
  \xi\circ_b\zeta = -\,\xi\star_b\zeta \quad (\text{with unit } -\mathbf{1}),\qquad \mathsf{Eu}^F = -\,\mathsf{Eu},\qquad \Theta_b(\xi\circ_b\zeta) = \Theta_b(\xi)\star_b\Theta_b(\zeta),
\]
while the leading irregular endomorphism is $\boldsymbol{\kappa}_b = \nabla_{u^2\partial_u}|_{(b,0)} = (\mathsf{Eu}_b\star_b\cdot)$.

\subsection{Spectral cover and local decomposition}
\label{sec:spectral-cover-decomposition}

Over the generic Hodge-fixed locus $\mathcal{U}_X\subset B_X^{\mathsf{Hod}}$ where $\boldsymbol{\kappa}_b$ has the maximal number $N_{\max}$ of distinct eigenvalues $\lambda_1(b),\dots,\lambda_{N_{\max}}(b)\in\mathbf{k}$, the reduced spectral cover $\pi\colon\tilde{\mathcal{U}}_X\to\mathcal{U}_X$ is finite \'{e}tale of degree $N_{\max}$ (Section~\ref{sec:Hodge-Atoms}). At any $b\in\mathcal{U}_X(\mathbf{k})$, the central fiber decomposes into the generalized eigenspaces of $\boldsymbol{\kappa}_b$:
\[
  \mathcal{H}_{(b,0)} = \bigoplus_{i=1}^{N_{\max}} \mathcal{V}_{\lambda_i(b),b},\qquad \mathcal{V}_{\lambda_i(b),b} = \ker\bigl(\boldsymbol{\kappa}_b - \lambda_i(b)\operatorname{id}\bigr)^{m_i},
\]
where $m_i$ is the algebraic multiplicity of $\lambda_i(b)$. Because $\lambda_1(b),\dots,\lambda_{N_{\max}}(b)$ are pairwise distinct, Theorem~\ref{thm:decomposition} provides an open neighborhood $\mathcal B'\subset B_X$ of $b$ with a local product decomposition $\mathcal B'\cong\prod_{i=1}^{N_{\max}}\mathcal{B}_i$ over which the A-model $F$-bundle splits as an external sum of maximal $F$-bundles:
\[
  (\mathcal{H}|_{\mathcal B'\times\mathbb{D}_u},\nabla) \;\cong\; \boxplus_{i=1}^{N_{\max}} (\mathcal{H}^i,\nabla^i),
  \qquad \operatorname{rk}(\mathcal{H}^i) = m_i = \dim_{\mathbf{k}}\mathcal{V}_{\lambda_i(b),b}.
\]
Thus each sheet of the fiber $\tilde{\mathcal{U}}_{X,b}$ carries a local maximal $F$-bundle summand $(\mathcal{H}^i,\nabla^i)$ near $b$, while the connected components $\alpha\in\pi_0(\tilde{\mathcal{U}}_X)$ organize these sheets into global monodromy orbits over $\mathcal{U}_X$.

\subsection{A-model decompositions for products, projective bundles, and blowups}
\label{sec:a-model-product}\label{sec:quantum-Leray--Hirsch-A-model}\label{sec:blowup-A-model}

We now promote the product, projective-bundle, and blowup decompositions of Chapter~\ref{chap:gw} to isomorphisms of A-model $F$-bundles.

\medskip
\noindent\textbf{Products.}
Suppose the smooth complex projective varieties $X$ and $Y$ satisfy
\[
 \operatorname{Hom}(\operatorname{Alb}(X),\operatorname{Pic}^0(Y))=0.
\]
Then $\mathsf{NS}(X\times Y)\cong\mathsf{NS}(X)\oplus\mathsf{NS}(Y)$ and the ample cone of $X\times Y$ is the product of those of $X$ and $Y$, giving a canonical isomorphism of small-quantum bases
\[
  B_{X\times Y,\mathrm{small}} \;\cong\; B_{X,\mathrm{small}}\times B_{Y,\mathrm{small}}.
\]
Given $F$-bundles $(\mathcal{H}_X,\nabla_X)$ over $B_{X,\mathrm{small}}$ and $(\mathcal{H}_Y,\nabla_Y)$ over $B_{Y,\mathrm{small}}$, their \emph{external tensor product} $(\mathcal{H}_X,\nabla_X)\boxtimes(\mathcal{H}_Y,\nabla_Y)$ over $B_{X,\mathrm{small}}\times B_{Y,\mathrm{small}}$ is the graded tensor product bundle $\pi_X^\ast\mathcal{H}_X\otimes_{\mathcal O}\pi_Y^\ast\mathcal{H}_Y$ equipped with the connection $\pi_X^\ast\nabla_X\otimes\operatorname{id} + \operatorname{id}\otimes\pi_Y^\ast\nabla_Y$.

\begin{theorem}\label{thm:f-bundle-product}
Suppose $\operatorname{Hom}(\operatorname{Alb}(X),\operatorname{Pic}^0(Y))=0$. Under $B_{X\times Y,\mathrm{small}}\cong B_{X,\mathrm{small}}\times B_{Y,\mathrm{small}}$, there is a canonical isomorphism of small A-model $F$-bundles
\[
  (\mathcal{H}_{X\times Y},\nabla_{X\times Y})\big|_{B_{X\times Y,\mathrm{small}}\times\mathbb{D}_u}
  \;\cong\;
  (\mathcal{H}_X,\nabla_X)\big|_{B_{X,\mathrm{small}}\times\mathbb{D}_u}\;\boxtimes\;(\mathcal{H}_Y,\nabla_Y)\big|_{B_{Y,\mathrm{small}}\times\mathbb{D}_u}.
\]
\end{theorem}
\begin{proof}
In the K\"unneth frame $H^*(X\times Y,\mathbf{k})\cong H^*(X,\mathbf{k})\otimes_{\mathbf{k}} H^*(Y,\mathbf{k})$, Theorem~\ref{thm:product-ring-corrected} gives $\boldsymbol A_{X\times Y}(\xi_X,\xi_Y) = \boldsymbol A_X(\xi_X)\otimes\operatorname{id} + \operatorname{id}\otimes\boldsymbol A_Y(\xi_Y)$. Since $c_1(T_{X\times Y}) = \mathrm{pr}_X^* c_1(T_X) + \mathrm{pr}_Y^* c_1(T_Y)$ and $\frac{k+\ell-(d_X+d_Y)}{2} = \frac{k-d_X}{2} + \frac{\ell-d_Y}{2}$ on $H^k(X)\otimes H^\ell(Y)$, we likewise have $\boldsymbol K_{X\times Y} = \boldsymbol K_X\otimes\operatorname{id} + \operatorname{id}\otimes\boldsymbol K_Y$ and $\mathsf{Gr}_{X\times Y} = \mathsf{Gr}_X\otimes\operatorname{id} + \operatorname{id}\otimes\mathsf{Gr}_Y$.
\end{proof}

\begin{remark}
For arbitrary $X$ and $Y$, 
we have canonical decomposition
$$\mathsf{NS}(X\times Y)\simeq \mathsf{NS}(X)\oplus \mathsf{NS}(Y)\oplus \big( H^{1,1}(X\times Y)\cap (H^1(X,\Z)/\mathrm{tors}\otimes H^1(Y,\Z)/\mathrm{tors})\big)  $$
hence we get a projection \[
 B_{X\times Y,\mathrm{small}}\twoheadrightarrow  B_{X,\mathrm{small}}\times B_{Y,\mathrm{small}}.\]
 The additional divisor directions are represented by classes $D$ in the K\"unneth summand $H^1(X,\mathbb Q)\otimes H^1(Y,\mathbb Q)$. For a genus-zero stable map $f\colon C\to X\times Y$, both $H^1$ factors pull back to zero on each rational component of the normalization of $C$.
Thus $\int_{f_*[C]}D=0$. By the Divisor Axiom~\eqref{eq:divisor-axiom}, the small quantum product is independent of the mixed divisor parameters, and for every $\gamma\in H^*(X\times Y,\mathbf{k})$ we have
\[
  D\star_{\mathrm{small}}\gamma = D\cup\gamma.
\]

In general, we could formulate general decomposition theorem for big quantum product, but this amounts to first write more familiary decomposition theory for big quantum product, which is more complicated, as we have explained in Section~\ref{sec:product-formula}. This step is needed to introduce a ring structure on $\mathbb Z^{\oplus\mathsf{Atoms}_{\mathrm{coarse}}}$; recall Remark~\ref{eq:product-ring-structure}.
\end{remark}

\medskip
\noindent\textbf{Projective bundles (Quantum Leray--Hirsch).}
Let $\pi\colon P = \mathbb{P}(V)\to X$ be the projective bundle of lines in a vector bundle $V\to X$ of rank $r\ge 2$, and set $X' := X^{\sqcup r}$, whose A-model $F$-bundle over $B_{X'} = B_X^r$ is the external sum $\boxplus_{i=1}^r(\mathcal{H}_X,\nabla_X)$.

Recall from Equation~\eqref{eq:small-q-l-h} that at the small vertical specialization (where all nonvertical Novikov variables and additive coordinates vanish and $q:= q_{\mathrm{vert}}\neq 0$), the relative hyperplane class $h = c_1(\mathcal{O}_P(1))$ satisfies $h^{\star r} + c_1(V)h^{\star(r-1)} + \cdots + c_r(V) = q$. Over the finite-dimensional commutative local Artinian algebra $R := \mathbf{k}[c_1(V),\dots,c_r(V)]\subset H^{\mathrm{even}}(X,\mathbf{k})$ with nilpotent maximal ideal $\mathfrak m := R\cap H^{>0}(X,\mathbf{k})$, the polynomial $p^r + c_1(V)p^{r-1} + \cdots + c_r(V) - q$ reduces modulo $\mathfrak m$ to $p^r - q$, which has $r$ distinct simple roots $\lambda_{i,0} = q^{1/r}\zeta_i$ ($\zeta_i^r = 1$). By Hensel's lemma, these lift to $r$ unique roots $\lambda_1,\dots,\lambda_r\in R$ giving an \'{e}tale splitting $R[p]/(p^r + c_1(V)p^{r-1} + \cdots + c_r(V) - q) \cong \prod_{i=1}^r R$. Since $c_1(T_P) = \pi^* c_1(T_X) + c_1(V) + rh$, the spectrum of $\boldsymbol{\kappa}_P$ splits at the vertical specialization into $r$ disjoint clusters with leading terms $c_1(T_X) + c_1(V) + r\lambda_i$. Expanding $\lambda_i = \lambda_{i,0} + \lambda_{i,1} + O(H^{\ge 4}(X))$ gives $r\lambda_{i,0}^{r-1}\lambda_{i,1} + c_1(V)\lambda_{i,0}^{r-1} = 0$, so $\lambda_{i,1} = -c_1(V)/r$ and
\[
  c_1(V) + r\lambda_i = r\,q^{1/r}\zeta_i\,\mathbf{1}_X + O\bigl(H^{\ge 4}(X,\mathbf{k})\bigr),
\]
whose degree-two component vanishes identically. Matching this vertical operator with the Euler vector field $c_1(T_X) + \sum_{\deg\Delta_k^X\neq 2}\frac{2-\deg\Delta_k^X}{2}a_{i,k}\Delta_k^X$ at a shifted base point $\Delta_i = \sum_k a_{i,k}\Delta_k^X$ on the $i$-th copy of $B_X$,
\begin{equation}\label{eq:qlh-basepoint}
  \sum_{\deg\Delta_k^X\neq 2}\frac{2-\deg\Delta_k^X}{2}\,a_{i,k}\Delta_k^X \;=\; c_1(V) + r\lambda_i,
\end{equation}
therefore determines the non-divisor shift coordinates $a_{i,k}$ ($\deg\Delta_k^X\neq 2$) uniquely. Promoting Iritani and Koto's formal quantum Leray--Hirsch decomposition \cite{iritani2024quantumcohomologyprojectivebundles} to Berkovich analytic domains yields:

\begin{theorem}[{\cite[Theorem~4.11]{katzarkovpantevyu}, \cite[Theorems~5.16 and 5.20]{hinault2024decompositionframingfbundlesapplications}}]\label{thm:qlh-fbundle}
Let $X$ be a smooth complex projective variety and let $P = \mathbb{P}(V)\to X$ be the projective bundle of a vector bundle $V\to X$ of rank $r\ge 2$. Then there exist nonempty open analytic comparison domains $U\subset B_P$ and $U'\subset B_X^r$, an analytic isomorphism $\varphi\colon U\xrightarrow{\sim} U'$, and an isomorphism of maximal $F$-bundles over $U\times\mathbb{D}_u$,
\[
  \Phi\colon (\mathcal{H}_P,\nabla_P)\big|_{U\times\mathbb{D}_u} \xrightarrow{\;\sim\;}
  (\varphi\times\operatorname{id}_{\mathbb{D}_u})^\ast\!\left(\boxplus_{i=1}^r(\mathcal{H}_X,\nabla_X)\big|_{U'\times\mathbb{D}_u}\right),
\]
compatible with the $\mathsf{Hod}_{\mathbf{k}}$-actions (for compatible algebraic initial data) and restricting to the Hodge-fixed loci.
\end{theorem}

\medskip
\noindent\textbf{Blowups.}
Let $\pi\colon\widetilde{X} = \operatorname{Bl}_Z X\to X$ be the blowup of $X$ along a smooth closed subvariety $Z\subset X$ of codimension $r\ge 2$, and set $X' := X\sqcup Z^{\sqcup(r-1)}$, with A-model $F$-bundle $(\mathcal{H}_X,\nabla_X)\boxplus(\mathcal{H}_Z,\nabla_Z)^{\boxplus(r-1)}$ over $B_{X'} = B_X\times B_Z^{r-1}$. At the formal vertical specialization $b_0$ where all Novikov monomials with $\pi^\ast\omega_X\cdot\beta > 0$ and all additive coordinates vanish while the exceptional-line parameter $y = q^e \neq 0$ is retained, the scalar reductions of the spectral cluster centers of \[   \boldsymbol{\kappa}_{b_0}   =   c_1(T_{\widetilde X})   \star_{b_0}\cdot \] are the roots of the degree-$r$ polynomial
\[
  P_0(\lambda) = \lambda\bigl(\lambda^{r-1} + (r-1)^{r-1}y\bigr) = \lambda^r + (r-1)^{r-1}y\,\lambda,
\]
splitting into a cluster centered at $\lambda_1 = 0$ of rank $\dim H^\ast(X,\mathbf{k})$ and $r-1$ clusters centered at $\mu_j = (r-1)\zeta_j y^{1/(r-1)}$ ($\zeta_j^{r-1} = -1$) each of rank $\dim H^\ast(Z,\mathbf{k})$. At a single point, such a central-fiber splitting lifts uniquely to a formal $u$-connection splitting:

\begin{theorem}\label{thm:pointwise-isomorphism}
Let $H$ be a finite-dimensional vector space over an algebraically closed field $K$ of characteristic zero (in these lectures $K=\mathbf k$ or $K=\mathbb C$), equipped with the formal meromorphic connection on $H[[u]]$ given by
\begin{equation}\label{eq:blowup-basepoint}
  \nabla_{\partial_u} = \partial_u + u^{-2}K_0 + u^{-1}G, \qquad K_0,G\in\operatorname{End}(H).
\end{equation}
  If $H = \bigoplus_{i\in I} H_i$ is the decomposition of $K_0$ into generalized eigenspaces for its distinct eigenvalues, then $(H[[u]],\nabla_{\partial_u})$ admits a unique decomposition into $\nabla_{\partial_u}$-invariant formal direct summands lifting $H = \bigoplus_{i\in I} H_i$ modulo $u$.
    \end{theorem}
    \begin{proof}
    We lift the spectral projectors $\Pi_{i,0}\in\operatorname{End}(H)$ onto $H_i$ to formal horizontal idempotents
 $\Pi_i(u) = \sum_{m=0}^\infty \Pi_{i,m}u^m \in \operatorname{End}(H)[[u]]$ satisfying $\Pi_i(u)^2 = \Pi_i(u)$ and
\[
  D(\Pi_i) := u^2\frac{d\Pi_i}{du} + [K_0,\Pi_i(u)] + u[G,\Pi_i(u)] = 0.
\]
Proceeding by induction on $m\ge 1$ relative to $H = H_i\oplus H_{\neq i}$ ($H_{\neq i} := \bigoplus_{j\neq i} H_j$), suppose $\Pi_{i,0},\dots,\Pi_{i,m-1}$ have been uniquely determined so that $\Pi_i^2 - \Pi_i \equiv 0$ and $D(\Pi_i) \equiv 0 \pmod{u^m}$. Set $R_m := \sum_{a=1}^{m-1}\Pi_{i,a}\Pi_{i,m-a}$. Since $\Pi_i$ commutes with $\Pi_i^2 - \Pi_i$, taking the $u^m$-coefficient of $\Pi_i(\Pi_i^2-\Pi_i) = (\Pi_i^2-\Pi_i)\Pi_i$ shows that $\Pi_{i,0}$ commutes with $R_m$, so the off-diagonal blocks of $R_m$ vanish. At order $u^m$, the idempotency equation $\Pi_{i,0}\Pi_{i,m} + \Pi_{i,m}\Pi_{i,0} - \Pi_{i,m} = -R_m$ kills the off-diagonal blocks on the left-hand side and uniquely determines the diagonal blocks of $\Pi_{i,m}$ on $\operatorname{End}(H_i)$ and $\operatorname{End}(H_{\neq i})$, achieving $\Pi_i^2 - \Pi_i \equiv 0 \pmod{u^{m+1}}$ for any choice of off-diagonal blocks of $\Pi_{i,m}$. Because $D$ is a derivation with $D(u^{m+1}\operatorname{End}(H)[[u]]) \subseteq u^{m+1}\operatorname{End}(H)[[u]]$, taking the $u^m$-coefficient of $D(\Pi_i^2-\Pi_i) = D(\Pi_i)\Pi_i + \Pi_i D(\Pi_i) - D(\Pi_i)$ yields $D(\Pi_i)_m\Pi_{i,0} + \Pi_{i,0}D(\Pi_i)_m - D(\Pi_i)_m = 0$, so the diagonal blocks of $D(\Pi_i)_m$ automatically vanish. On the off-diagonal blocks $\operatorname{Hom}(H_{\neq i},H_i)\oplus\operatorname{Hom}(H_i,H_{\neq i})$, the horizontality equation at order $u^m$ reads
\[
  [K_0,\Pi_{i,m}] = -(m-1)\Pi_{i,m-1} - [G,\Pi_{i,m-1}].
\]
Because $K_0|_{H_i}$ and $K_0|_{H_{\neq i}}$ have disjoint spectra, the Sylvester operator $\operatorname{ad}(K_0)$ is invertible on the off-diagonal blocks, determining the off-diagonal blocks of $\Pi_{i,m}$ uniquely. Finally, for $j\neq i$, conjugating $\Pi_i$ by the horizontal involution $1-2\Pi_j$ preserves both idempotency and reduction modulo $u$, so uniqueness implies $\Pi_i\Pi_j = \Pi_j\Pi_i$. Their product $\Pi_i\Pi_j$ is therefore an idempotent lying in $u\operatorname{End}(H)[[u]]$, which forces $\Pi_i\Pi_j = (\Pi_i\Pi_j)^k \in u^k\operatorname{End}(H)[[u]]$ for all $k\ge 1$ and hence $\Pi_i\Pi_j = 0$. Applying the same remark to the idempotent $1-\sum_i\Pi_i \in u\operatorname{End}(H)[[u]]$ yields $\sum_i\Pi_i = 1$.
\end{proof}

Promoting Iritani's formal quantum $D$-module blowup decomposition \cite{iritani2023quantumcohomologyblowups} from the boundary limit to interior Berkovich analytic domains yields the full blowup comparison of $F$-bundles:

\begin{theorem}[{\cite[Theorem~4.5]{katzarkovpantevyu}, \cite[Theorems~5.22 and 5.24]{hinault2024decompositionframingfbundlesapplications}, \cite[Proposition~8]{Iritani2026BlowupNotes}}]\label{thm:global-blowup}
Let $X$ be a smooth complex projective variety, let $Z\subset X$ be a smooth closed subvariety of codimension $r\ge 2$, and set $\widetilde{X} = \operatorname{Bl}_Z X$. Then there exist nonempty open analytic comparison domains $\widetilde{U}\subset B_{\widetilde{X}}$ and $U'\subset B_X\times B_Z^{r-1}$, an analytic isomorphism $\varphi\colon\widetilde{U}\xrightarrow{\sim} U'$, and an isomorphism of maximal $F$-bundles over $\widetilde{U}\times\mathbb{D}_u$,
\[
  (\mathcal{H}_{\widetilde{X}},\nabla_{\widetilde{X}})\big|_{\widetilde{U}\times\mathbb{D}_u}
  \;\cong\;
  (\varphi\times\operatorname{id}_{\mathbb{D}_u})^\ast\!\left(\Bigl((\mathcal{H}_X,\nabla_X)\boxplus(\mathcal{H}_Z,\nabla_Z)^{\boxplus(r-1)}\Bigr)\Big|_{U'\times\mathbb{D}_u}\right),
\]
compatible with the $\mathsf{Hod}_{\mathbf{k}}$-actions (for compatible algebraic initial data) and restricting to the Hodge-fixed loci.
\end{theorem}

\subsection{Hodge-atomic \texorpdfstring{$F$}{F}-bundles and the non-rationality criterion}
\label{sec:hodge-atoms-fbundle}

We now associate local $F$-bundle germs to the spectral Hodge atoms of Section~\ref{sec:Hodge-Atoms}. Let $G$ be a finite-dimensional reductive quotient of $\mathsf{Hod}$ through which the action on $H^*(X,\mathbb Q)$ factors, and let $\mathcal G_{\mathsf{Hod}}$ denote the analytic group germ of $G_{\mathbf{k}}^{\mathrm{an}}$ along its bounded subgroup $G_{\mathbf{k}}^\beth$ \cite[\S5.2.2]{katzarkovpantevyu}.

\begin{proposition}\label{prop:fbundle-hod-equiv}
The maximal A-model $F$-bundle $(\mathcal H,\nabla)$ over $B_X$ is $\mathcal G_{\mathsf{Hod}}$-equivariant: the action is trivial on $u$, preserves $\nabla$, and fixes $B_X^{\mathsf{Hod}}$ pointwise.
\end{proposition}
\begin{proof}
By Lemma~\ref{lem:euler-invariance}, the quantum product $\star$ and Euler vector field $\mathsf{Eu}$ are $\mathsf{Hod}_{\mathbf{k}}$-equivariant, so, writing $g$ also for its linear action on $H^*(X,\mathbf{k})$ and $\tau_g$ for its action on the base, $g\,\boldsymbol K_b\,g^{-1} = \boldsymbol K_{\tau_g(b)}$ and $g\,\boldsymbol A_b(\xi)\,g^{-1} = \boldsymbol A_{\tau_g(b)}(d\tau_g(\xi))$. Since the $\mathsf{Hod}$-action preserves each cohomological degree $H^k(X,\mathbf{k})$, it also commutes with $\boldsymbol G = \mathsf{Gr}$. Thus all three framing tensors $\boldsymbol K,\boldsymbol G,\boldsymbol A$ are $\mathcal G_{\mathsf{Hod}}$-equivariant.
\end{proof}

\begin{definition}[{\cite[Definition~5.20]{katzarkovpantevyu}}]\label{def:hod-atomic-fbundle}
A \emph{Hodge-atomic $F$-bundle} is an analytic $F$-bundle germ $(\mathcal A,\nabla)/(\mathcal B,b)$ equipped with a compatible local analytic action of $\mathcal G_{\mathsf{Hod}}$ fixing $b\in\mathcal B(\mathbf{k})$ such that:
\begin{enumerate}
  \item[(i)] $(\mathcal A,\nabla)$ is maximal at $b$;
  \item[(ii)] the central involution $\epsilon=f_1(-1)\in\mathsf{Hod}$ acts on $\mathcal A$ as the $\mathbb Z/2\mathbb Z$-grading involution; and
  \item[(iii)] the leading irregular endomorphism $\boldsymbol{\kappa} = \nabla_{u^2\partial_u}|_{u=0}$, restricted to the germ $(\mathcal B^{\mathcal G_{\mathsf{Hod}}},b)$ of the Hodge-fixed locus, has a single geometric eigenvalue.
\end{enumerate}
\end{definition}

\begin{proposition}[{\cite[Proposition~5.23 and Lemma~5.25]{katzarkovpantevyu}}]\label{prop:geometric-hod-atomic}
Let $X$ be a smooth complex projective variety and let $b\in\mathcal U_X(\mathbf{k})\subset B_X^{\mathsf{Hod}}(\mathbf{k})$ be a generic Hodge-fixed point (when $H^{\mathrm{odd}}(X)\neq 0$, Theorem~\ref{thm:decomposition} is used in its $\mathbb Z/2\mathbb Z$-graded form; see the remark following it).  Then the generalized-eigenspace decomposition of $\boldsymbol{\kappa}_b = (\mathsf{Eu}_b\star_b\cdot)$ induces a local product decomposition $\mathcal B'\cong\prod_{\tilde b\in\tilde{\mathcal U}_{X,b}}\mathcal B_{\tilde b}$ and an external-sum decomposition
\[
  (\mathcal H,\nabla)|_{\mathcal B'\times\mathbb D_u} \;\cong\; \boxplus_{\tilde b\in\tilde{\mathcal U}_{X,b}} (\mathcal H^{\tilde b},\nabla^{\tilde b})
\]
into maximal Hodge-atomic $F$-bundle germs $(\mathcal H^{\tilde b},\nabla^{\tilde b})/(\mathcal B_{\tilde b},b_{\tilde b})$ with central fibers $\mathcal V_{\lambda(\tilde b),b}$, whose underlying $\mathsf{Hod}_{\overline{\mathbb Q}}$-representation classes $[E^\alpha]$ are constant along each connected component $\alpha\in\pi_0(\tilde{\mathcal U}_X)$.
\end{proposition}
\begin{proof}
By Proposition~\ref{prop:fbundle-hod-equiv}, $\mathcal G_{\mathsf{Hod}}$ fixes $b\in\mathcal U_X(\mathbf{k})$ and commutes with $\boldsymbol\kappa_b$, so it preserves each spectral projector and its local $F$-bundle factor $(\mathcal H^{\tilde b},\nabla^{\tilde b})/(\mathcal B_{\tilde b},b_{\tilde b})$ supplied by Theorem~\ref{thm:decomposition}. Because $b\in\mathcal U_X(\mathbf{k})$ lies in the generic locus where the number of distinct eigenvalues on $B_X^{\mathsf{Hod}}$ is maximal, each factor has a single eigenvalue along the germ $(\mathcal B_{\tilde b}^{\mathcal G_{\mathsf{Hod}}},b_{\tilde b})$ and thus satisfies Definition~\ref{def:hod-atomic-fbundle}. Constancy of $[E^\alpha]$ along each connected component $\alpha\in\pi_0(\tilde{\mathcal U}_X)$ was proved in Lemma~\ref{lem:rigid_rep}.
\end{proof}

\begin{definition}\label{def:hodge-atoms-full}
For a smooth complex projective variety $X$, let $\mathscr A_X^F$ denote the set of Hodge-atomic $F$-bundle germs $(\mathcal H^{\tilde b},\nabla^{\tilde b})/(\mathcal B_{\tilde b},b_{\tilde b})$ ($\tilde b\in\tilde{\mathcal U}_X$) of Proposition~\ref{prop:geometric-hod-atomic}. The set of \emph{$F$-bundle Hodge atom classes} is the quotient
\[
  \mathsf{HAtoms}^{F} := \left(\bigsqcup_{[X]} \mathscr A_X^F\big/\operatorname{Aut}(X)\right)\Bigg/\sim,
\]
where $\sim$ is the equivalence relation generated by:
\begin{enumerate}
  \item[(a)] $\mathcal G_{\mathsf{Hod}}$-equivariant isomorphism of Hodge-atomic $F$-bundle germs;
  \item[(b)] membership in the same connected component $\tilde{\mathcal{U}}_{X,\alpha}$ ($\alpha\in\pi_0(\tilde{\mathcal{U}}_X)$); and
  \item[(c)] the elementary equivalences induced by the $F$-bundle decompositions for disjoint unions, projective bundles (Theorem~\ref{thm:qlh-fbundle}), and blowups (Theorem~\ref{thm:global-blowup}).
\end{enumerate}
Denoting by $[\mathcal{H}^\alpha,\nabla^\alpha]\in\mathsf{HAtoms}^{F}$ the common equivalence class of the germs over $\tilde{\mathcal{U}}_{X,\alpha}$ and by $m_\alpha = \deg(\tilde{\mathcal{U}}_{X,\alpha}\to\mathcal{U}_X)$ its covering degree, the \emph{$F$-bundle chemical formula} of $X$ is
\[
  \mathsf{CF}^{F}(X) \;:=\; \sum_{\alpha\in\pi_0(\tilde{\mathcal{U}}_X)} m_\alpha\cdot[\mathcal{H}^\alpha,\nabla^\alpha] \;\in\; \mathbb{Z}_{\ge 0}^{\oplus\mathsf{HAtoms}^{F}}.
\]
\end{definition}

\begin{remark}\label{rem:cf-fbundle-additive}
Relations~(b) and~(c) contain the equivalences used to define $\mathsf{HAtoms}$ in Definition~\ref{def:global_hodge_atoms}, while relation~(a) allows further identifications of isomorphic $F$-bundle germs. Thus, with the equivalence relation as stated, $\mathsf{HAtoms}^{F}$ is a quotient of the set of spectral Hodge atoms. Forgetting the connection and base germ recovers the coarse representation class $[E^\alpha]\in\mathsf{Atoms}_{\mathrm{coarse}}$, giving canonical maps
\[
  \mathsf{HAtoms} \relbar\joinrel\twoheadrightarrow \mathsf{HAtoms}^{F} \relbar\joinrel\twoheadrightarrow \mathsf{Atoms}_{\mathrm{coarse}},
  \qquad
  \mathsf{CF}(X) \longmapsto \mathsf{CF}^{F}(X) \longmapsto \mathsf{CF}_{\mathrm{coarse}}(X).
\]
By Theorems~\ref{thm:qlh-fbundle} and~\ref{thm:global-blowup}, $\mathsf{CF}^{F}$ satisfies the same additivity identities under disjoint unions, projective bundles, and blowups as $\mathsf{CF}$ and $\mathsf{CF}_{\mathrm{coarse}}$:
\begin{gather*}
  \mathsf{CF}^{F}(X_1\sqcup X_2) = \mathsf{CF}^{F}(X_1) + \mathsf{CF}^{F}(X_2),\qquad
  \mathsf{CF}^{F}(\mathbb{P}(V)) = r\,\mathsf{CF}^{F}(X),\\
  \mathsf{CF}^{F}(\operatorname{Bl}_Z X) = \mathsf{CF}^{F}(X) + (r-1)\,\mathsf{CF}^{F}(Z),
\end{gather*}
and therefore descends to a group homomorphism $\mathsf{cf}^{F}\colon K_0(\mathrm{Var}_{\mathbb C})\to\mathbb Z^{\oplus\mathsf{HAtoms}^{F}}$ by Bittner's presentation \cite{Bittner_2004}.
\end{remark}

For $d\ge0$, let $\mathsf{HAtoms}^{F}_{\le d}$ be the set of atom classes occurring in the $F$-bundle chemical formula of some smooth projective variety of dimension at most $d$. The blowup formula and weak factorization now give the same dimension-filtration obstruction as in Theorem~\ref{thm:non-rationality-atoms}:

\begin{theorem}\label{thm:nonrationality-fbundle}
Let $X$ be a smooth complex projective variety of dimension $d\geq 2$ (assuming the graded spectral and geometric comparison theorems when odd cohomology is present). If $\mathsf{CF}^{F}(X)$ contains an atom class $\alpha\notin\mathsf{HAtoms}^{F}_{\leq d-2}$, then $X$ is not rational.
\end{theorem}

\section[Computational applications of Hodge atoms]{Evaluation maps, quantum spectra, and further birational applications}
\label{sec:evaluation-flag-applications}

While the definition of Hodge atoms over the generic locus $\mathcal U_X\subset B_X^{\mathsf{Hod}}$ is conceptually intrinsic, in practice the quantum product is rarely known in closed form across all of $B_X^{\mathsf{Hod}}$. In this section, we present four tools for extracting atomic birational obstructions from explicit calculations at special loci:
\begin{enumerate}
  \item Gu\'er\'e's graded evaluation maps and the Jordan-defect invariant $\gamma_{b,\lambda}$ \cite{guere2026irrationalitycubicfourfolds, Guere2026IntegralHodgeAtoms};
  \item first-order big-quantum perturbations for Gushel--Mukai and Verra fourfolds \cite{benedetti2026quantumcohomologyirrationalitygushelmukai, benedettiGuereManivelPerrin2026Verra};
  \item GKM localization algorithms and purely numerical Hodge-number tests for Fano complete intersections in flag varieties \cite{alexeev2026atomicdecompositioncompleteintersection, benedettiFayGuereManivelPerrin2026Criterion}; and
  \item the Euler-power cyclicity criterion for certifying from a single point $b\in B_X^{\mathsf{Hod}}$ that a spectral cluster undergoes no further splitting \cite{katzarkovpantevyu, carazolli2026quantumconnectionapproachrationality}.
\end{enumerate}

\subsection{From evaluation maps to the Hodge-fixed spectrum}
\label{subsec:evaluation-dictionary}

Recall from Section~\ref{sec:quantum-multiplication} the cohomological degrees $\deg q^\beta = 2\langle c_1(T_X),\beta\rangle$ and $\deg t_a = 2 - \deg\Delta_a$, under which every term of $\mathsf{Eu}$ has degree $2$ and the $(k,j)$-entry $\boldsymbol{\kappa}_{kj}(q,t)$ of $\boldsymbol{\kappa} = (\mathsf{Eu}\star\cdot)$ in a homogeneous basis $\{\Delta_j\}$ is homogeneous of degree $\deg\Delta_j - \deg\Delta_k + 2$. In Gu\'er\'e's formalism \cite{guere2026irrationalitycubicfourfolds}, one specializes the completed graded coefficient ring via a continuous graded algebra homomorphism into a valued field adjoined with an invertible degree-one variable $z$:
\[
  \operatorname{ev}(q^\beta) = Q_\beta\, z^{2\langle c_1(T_X),\beta\rangle},
  \qquad
  \operatorname{ev}(t_a) = T_a\, z^{2-\deg\Delta_a},
\]
and forms the degree-zero operator $\mathcal{K}_{\mathrm{ev}} := z^{-2}\,\operatorname{ev}(\boldsymbol{\kappa})$. In the rescaled degree-zero basis $\widetilde{\Delta}_j := z^{-\deg\Delta_j}\Delta_j$, the matrix of $\mathcal{K}_{\mathrm{ev}}$ has scalar entries $\boldsymbol{\kappa}_{kj}(Q,T)$ independent of $z$. Whenever the scalars $(Q_\beta,T_a)$ define a $\mathbf{k}$-rational point $b\in B_X^{\mathsf{Hod}}(\mathbf{k})$, setting $D_z := \operatorname{diag}(z^{\deg\Delta_0},\ldots,z^{\deg\Delta_{D-1}})$ gives
\[
  [\mathcal K_{\mathrm{ev}}]_{\Delta} = D_z^{-1}\boldsymbol{\kappa}_b D_z,
\]
so $\mathcal K_{\mathrm{ev}}$ and $\boldsymbol{\kappa}_b$ have identical characteristic polynomials, eigenvalues, and Jordan block structures.

\begin{definition}\label{def:evaluation-spectral-data}
For $b\in B_X^{\mathsf{Hod}}(\mathbf{k})$ and an eigenvalue $\lambda\in\operatorname{spec}(\boldsymbol{\kappa}_b)$, let
\[
  E_{b,\lambda} := \ker\bigl(   (\boldsymbol{\kappa}_b   -\lambda\operatorname{id})^D \bigr),
  \qquad
  N_{b,\lambda} := (\boldsymbol{\kappa}_b - \lambda\operatorname{id})\big|_{E_{b,\lambda}},
\]
be the generalized $\lambda$-eigenspace and nilpotent part of $\boldsymbol{\kappa}_b$. The generalized eigenspace $E_{b,\lambda}$ is a $\mathsf{Hod}_{\mathbf{k}}$-subrepresentation whose isomorphism class descends uniquely to $\overline{\mathbb Q}$; extending scalars to $\mathbb C$ and denoting by $E_{b,\lambda,\mathbb C}^{(j)}$ its weight-$j$ subspace for the induced Hochschild grading (Definition~\ref{def:hodge_atom_invariants}), we define the four numerical invariants
\[
  \rho_{b,\lambda} := \dim_{\mathbf{k}} E_{b,\lambda}^{\mathsf{Hod}},\qquad
  \nu_{b,\lambda} := \dim_{\mathbb{C}} E_{b,\lambda,\mathbb{C}}^{(2)},\qquad
  \nu'_{b,\lambda} := \dim_{\mathbb{C}} E_{b,\lambda,\mathbb{C}}^{(1)},\qquad
  \gamma_{b,\lambda} := \operatorname{rank}_{\mathbf{k}} N_{b,\lambda}.
\]
The same quadruple $(\rho_{\mathrm{ev},\lambda},\nu_{\mathrm{ev},\lambda},\nu'_{\mathrm{ev},\lambda},\gamma_{\mathrm{ev},\lambda})$ is defined for any admissible graded evaluation $\mathcal K_{\mathrm{ev}}$.
\end{definition}

While $(\rho_{b,\lambda},\nu_{b,\lambda},\nu'_{b,\lambda})$ depend only on the $\mathsf{Hod}$-representation of $E_{b,\lambda}$ (giving $\rho_\alpha$, $[t^2]P_\alpha(t)$, and $[t^1]P_\alpha(t)$ for $b\in\mathcal U_X(\mathbf{k})$), the \emph{Jordan defect} $\gamma_{b,\lambda}$ records the size of the nilpotent operator $N_{b,\lambda}$. By the rank--nullity theorem, if $E_{b,\lambda}$ has algebraic multiplicity $m_a(\lambda) = \dim_{\mathbf{k}} E_{b,\lambda}$ and geometric multiplicity $m_g(\lambda) = \dim_{\mathbf{k}}\ker N_{b,\lambda}$, then
\begin{equation}\label{eq:evaluation-jordan-defect}
  \gamma_{b,\lambda}
  = \operatorname{rank}_{\mathbf{k}}\!\bigl((\boldsymbol{\kappa}_b - \lambda\operatorname{id})\big|_{E_{b,\lambda}}\bigr)
  = m_a(\lambda) - m_g(\lambda).
\end{equation}
For an individual admissible graded evaluation, consider the following conditions for each distinct eigenvalue (in \cite[Definition~33]{guere2026irrationalitycubicfourfolds}, Gu\'er\'e defines the corresponding properties of $X$ on a dense set of generic admissible evaluations, and their strong versions at every admissible evaluation):
\begin{align}
  \tag{$\clubsuit$}\label{eq:eval-club}
  &\nu_{\mathrm{ev},\lambda} = 0
      \quad\text{or}\quad \rho_{\mathrm{ev},\lambda} \ge 3,\\
  \tag{$\heartsuit$}\label{eq:eval-heart}
  &\nu_{\mathrm{ev},\lambda} = 0
      \quad\text{or}\quad \nu'_{\mathrm{ev},\lambda} \neq 0
      \quad\text{or}\quad \gamma_{\mathrm{ev},\lambda} \ge 2.
\end{align}
Here condition~\eqref{eq:eval-club} is the coarse surface criterion used in Theorem~\ref{thm:cubic4-irrational}, whereas condition~\eqref{eq:eval-heart} replaces $\rho_{\mathrm{ev},\lambda}$ (which depends on Noether--Lefschetz generality) with the Jordan defect $\gamma_{\mathrm{ev},\lambda}$.

\subsection{Cubic, Gushel--Mukai, and Verra fourfolds: K3 Hodge structures}
\label{subsec:guere-cubic}\label{subsec:benedetti-deformation}

\noindent\textbf{Smooth cubic fourfolds.}
Let $X\subset\mathbb{P}^5$ be any smooth cubic fourfold, with orthogonal splitting $H^\ast(X,\mathbb{Q}) = H^\ast_{\mathrm{amb}}(X,\mathbb{Q}) \oplus H^4_{\mathrm{prim}}(X,\mathbb{Q})$ ($\dim_{\mathbb Q} H^4_{\mathrm{prim}}(X,\mathbb Q)=22$). By Example~\ref{ex:cubic-fourfold}, in the ambient basis $(1,h,h^2,h^3,h^4)$ (where $h\star_{\mathrm{small}}h^2 = h^3 + 6q\mathbf{1}$, $h\star_{\mathrm{small}}h^3 = h^4 + 15qh$, and $h\star_{\mathrm{small}}h^4 = 6qh^2$), small quantum multiplication by $c_1(T_X) = 3h$ has characteristic polynomial
\begin{equation}\label{eq:guere-cubic-small-spectrum}
  \chi_{\mathrm{amb}}(\lambda) = \lambda^2(\lambda^3 - 729q),
\end{equation}
and annihilates $H^4_{\mathrm{prim}}(X,\mathbb{Q})$ by Proposition~\ref{prop:closedness-fano}. For $q\neq 0$, the ambient generalized $0$-eigenspace is spanned by
\[
  w_3 := h^3 - 21q\mathbf{1}, \qquad w_4 := h^4 - 6qh,
\]
on which $(3h)\star_{\mathrm{small}} w_3 = 3w_4 \neq 0$ and $(3h)\star_{\mathrm{small}} w_4 = 0$. Consequently, the ambient generalized $0$-eigenspace is a single Jordan block of size $2$, and the full generalized $0$-eigenspace $E_{b,0} = \operatorname{span}(w_3,w_4)\oplus H^4_{\mathrm{prim}}(X,\mathbf{k})$ has $m_a(0) = 24$ and $m_g(0) = 23$. For \emph{every} smooth cubic fourfold $X$ (without any Hodge-generality assumption), $E_{b,0}$ therefore satisfies
\begin{equation}\label{eq:guere-cubic-evaluation-data}
  \nu_{b,0} = h^{3,1}(X) = 1, \qquad
  \nu'_{b,0} = 0, \qquad
  \gamma_{b,0} = 24 - 23 = 1,
\end{equation}
which violates condition~\eqref{eq:eval-heart}. Transporting the quadruple $(\rho,\nu,\nu',\gamma)$ across a weak factorization via Gu\'er\'e's blowup formula forces any rational cubic fourfold to blow up a smooth surface whose minimal model $S$ violates the strong form of~\eqref{eq:eval-heart}, which by surface classification forces $h^{2,0}(S)=1$, $h^{1,0}(S)=0$, and $c_1(K_S)=0$ in $H^2(S,\mathbb Q)$---that is, $S$ is a projective K3 surface:

\begin{theorem}[{\cite[Theorem~63]{guere2026irrationalitycubicfourfolds}}]
\label{thm:guere-rational-cubic-k3}
If a smooth complex cubic fourfold $X$ is rational, then there exists a smooth projective K3 surface $S$ and an isomorphism of rational Hodge structures
\[
  H^4_{\mathrm{prim}}(X,\mathbb Q)
  \cong
  H^2(S,\mathbb Q)(-1).
\]
\end{theorem}
\begin{remark}
Gu\'er\'e's subsequent preprint \cite[Theorem~27]{Guere2026IntegralHodgeAtoms} states an integral Hodge-isometry refinement. As written for the full primitive lattice of a cubic fourfold and the full second cohomology lattice of a K3 surface, this requires clarification because the former has discriminant $3$, while the latter is unimodular. We therefore use only the rational Hodge-structure conclusion above.
\end{remark}

\medskip
\noindent\textbf{Gushel--Mukai and Verra fourfolds.}
For a smooth ordinary Gushel--Mukai fourfold $X\subset\mathrm{Gr}(2,5)$, the six-dimensional ambient small-quantum Euler matrix of Example~\ref{ex:gm-fourfold} has characteristic polynomial $\chi_{\mathrm{amb}}(\lambda) = \lambda^2(\lambda^4 - 176q\lambda^2 - 256q^2)$, whose two-dimensional $0$-eigenspace at $q\neq 0$ is \emph{semisimple}. Thus at a small-quantum point $b$, the $24$-dimensional zero cluster $E_{b,0}$ has $\gamma_{b,0} = 0$, which does not yet isolate the ambient Jordan block needed for the K3 Hodge-structure theorem.

Benedetti, Manivel, and Perrin \cite[\S6]{benedetti2026quantumcohomologyirrationalitygushelmukai} resolve this by deforming along the coordinate $t$ dual to the degree-four Schubert class $\sigma_2\in H^4(X,\mathbb Q)$, where $\mathsf{Eu}_{t\sigma_2} = 2h - t\sigma_2$. To first order in $t$, the deformed Euler operator $\boldsymbol{\kappa}_t$ on the two-dimensional ambient cluster has a basis $\alpha(t),\beta(t)$ satisfying
\[
  \boldsymbol{\kappa}_t\alpha(t) = -4qt\,\alpha(t) - t\,\beta(t) + O(t^2),\qquad
  \boldsymbol{\kappa}_t\beta(t) = -4qt\,\beta(t) + O(t^2).
\]
Using monodromy and the Noether--Lefschetz specialization argument \cite[Lemmas~10--11]{benedetti2026quantumcohomologyirrationalitygushelmukai}, they prove that $H^4_{\mathrm{prim}}(X)$ and the two-dimensional ambient cluster share the exact eigenvalue $\lambda_0(t) = -4qt + O(t^2)$ to all orders in $t$, and that $\boldsymbol{\kappa}_t - \lambda_0(t)\operatorname{id}$ has rank $1$ on this $24$-dimensional generalized eigenspace over the generic fiber of the formal $t$-disk (at $t=0$ the rank is zero). Thus $\nu_{\mathrm{ev},\lambda_0} = 1$, $\nu'_{\mathrm{ev},\lambda_0} = 0$, and $\gamma_{\mathrm{ev},\lambda_0} = 1$, yielding the Gushel--Mukai counterpart of Theorem~\ref{thm:guere-rational-cubic-k3}:

\begin{theorem}[{\cite[Theorem~13]{benedetti2026quantumcohomologyirrationalitygushelmukai}}]\label{thm:gm-rational-k3}
If a smooth ordinary Gushel--Mukai fourfold $X$ is rational, then there exists a smooth projective K3 surface $S$ such that $H^4_{\mathrm{prim}}(X,\mathbb{Q}) \cong H^2(S,\mathbb{Q})(-1)$ as rational Hodge structures.
\end{theorem}

Benedetti, Gu\'er\'e, Manivel, and Perrin \cite{benedettiGuereManivelPerrin2026Verra} show that if a smooth cubic or Gushel--Mukai fourfold is birational to a Verra fourfold, its primitive fourth cohomology must come from a projective K3 surface (so no Verra fourfold is birational to a very general cubic or Gushel--Mukai fourfold). Gu\'er\'e \cite[Corollary~28]{Guere2026IntegralHodgeAtoms} also deduces the irrationality of very general Verra fourfolds from the transcendental-lattice isometry $T_X\simeq T_\Sigma(-1)$ of \cite[Proposition~26]{Guere2026IntegralHodgeAtoms} (comparing $\operatorname{disc}(T_X)=(\mathbb Z/2\mathbb Z)^3$ with the cyclic discriminant group of $T_\Sigma$), an argument that relies only on the transcendental sublattice rather than the full-lattice statement of \cite[Theorem~27]{Guere2026IntegralHodgeAtoms}.

\subsection{Complete intersections in flag varieties and a numerical test}
\label{subsec:flag-atomic-algorithm}\label{subsec:atomic-no-quantum}

Following \cite{alexeev2026atomicdecompositioncompleteintersection}, let $F = G/P$ be a homogeneous flag variety, $\mathcal{E}\to F$ a globally generated homogeneous vector bundle, and $L\to F$ an ample line bundle. Consider a smooth Fano fivefold $Y = Z(s_{\mathcal{E}})\subset F$ and a smooth Fano fourfold hyperplane section $X = Y\cap H$ ($H\in |L|$) with $H^{\mathrm{odd}}(X,\mathbb Q)=0$ and $h^{3,1}(X)=1$. Define the flag-ambient and $Y$-ambient subspaces
\begin{equation}\label{eq:flag-two-ambient-spaces}
  H_F^\ast(X) := \operatorname{im}\bigl(H^\ast(F,\mathbb{Q})\to H^\ast(X,\mathbb{Q})\bigr) \;\subseteq\;
  H_Y^\ast(X) := \operatorname{im}\bigl(H^\ast(Y,\mathbb{Q})\to H^\ast(X,\mathbb{Q})\bigr),
\end{equation}
and the vanishing cohomology $W := H_Y^*(X)^\perp \subset H^4(X,\mathbb Q)$, so that $H^*(X,\mathbb Q) = H_Y^*(X)\oplus W$. We assume the standing hypotheses of \cite[\S5.2.4]{alexeev2026atomicdecompositioncompleteintersection}:
\begin{enumerate}
  \item[(H0)] restriction identifies the Picard and numerical curve lattices of $F$, $Y$, and $X$;
  \item[(H1)] $H^k(F,\mathbb{Q})\to H^k(Y,\mathbb{Q})$ is an isomorphism for all $k < 4$;
  \item[(H2)] $H^4(Y,\mathbb{Q})$ is purely of Hodge type $(2,2)$; and
  \item[(H3)] the fivefold $Y$ is Fano.
\end{enumerate}
When, in addition, the degree-four restriction map is an isomorphism,
\begin{equation}\label{eq:flag-ambient-condition}
  H^4(F,\mathbb{Q}) \xrightarrow{\;\sim\;} H^4(Y,\mathbb{Q}),
\end{equation}
we have $H_F^\ast(X) = H_Y^\ast(X)$.

Let $\iota\colon X\hookrightarrow F$ denote the inclusion. Assume that the Poincar\'e pairing restricted to $H_F^\ast(X)$ is nondegenerate. Choose a homogeneous basis $\{a_1,\ldots,a_N\}$ of $H_F^\ast(X)$, and set \[   \eta_{ij}   :=   \int_X a_i\cup a_j. \] Write $(\eta^{ij})$ for the inverse matrix.  For each $i$, choose $\widetilde a_i\in H^\ast(F,\mathbb Q)$ such that \[   \iota^\ast\widetilde a_i=a_i. \]  By the genus-zero quantum Lefschetz formula~\eqref{eq:GKM-quantum-lefschetz} (which can then be evaluated via torus localization using Theorem~\ref{thm:GKM-complete-intersection}), the correlators with insertions restricted from $F$ satisfy
\begin{equation}\label{eq:flag-quantum-lefschetz}
\sum_{\iota_\ast\beta'=\beta}
\left\langle
  \iota^\ast\widetilde a_{i_1},
  \ldots,
  \iota^\ast\widetilde a_{i_n}
\right\rangle^X_{n,\beta'}
=
\int_{[\overline{\mathcal M}_{0,n}
(F,\beta)]^{\mathrm{vir}}}
\left(
  \prod_{j=1}^n
  \operatorname{ev}_j^\ast
  \widetilde a_{i_j}
\right)
e\!\left(
  (\pi_{n+1})_\ast
  \operatorname{ev}_{n+1}^\ast
  (\mathcal E\oplus L)
\right).
\end{equation}
The projected matrix of $(c_1(T_X)\star_{\mathrm{small}}\cdot)$ on $H_F^*(X)$ is $A(q) = \eta^{-1}C(q)$, where
\begin{equation}\label{eq:flag-quantum-matrix}
  C_{ij}(q) := \eta_X\bigl(c_1(T_X)\star_{\mathrm{small}}a_j, a_i\bigr) = \sum_{\beta\in\mathsf{NE}(X,\mathbb Z)} \big\langle c_1(T_X),a_j,a_i\big\rangle^X_{3,\beta}q^\beta.
\end{equation}
Because $\dim_{\mathbb C}X = 4$ and $0\le\deg a_i,\deg a_j\le 8$, the dimensional constraint $2+\deg a_j+\deg a_i = 8 + 2\langle c_1(T_X),\beta\rangle$ implies that every nonzero positive-degree term in $C_{ij}(q)$ satisfies $1\le\langle c_1(T_X),\beta\rangle\le 5$. Since $X$ is Fano, only finitely many $\beta\in\mathsf{NE}(X,\mathbb Z)$ satisfy this bound, so $A(q)$ is a polynomial matrix in $q$ that can be evaluated algebraically at $q^\beta = 1$.

\begin{lemma}\label{lem:flag-homogeneous-specialization}
Let $B(q)$ be the matrix of $(c_1(T_X)\star_{\mathrm{small}}\cdot)$ on $H_Y^\ast(X)$ in a homogeneous basis $\{e_1,\dots,e_N\}$ with $\deg(e_j) = 2p_j$, and let $B^{\mathrm{alg}}(1)$ be the matrix obtained by setting $q^\beta = 1$. For any $s\in\mathbf{k}$ with $0 < |s|_{\mathbf{k}} < 1$, let $b_s\in B_X^{\mathsf{Hod}}(\mathbf{k})$ be the small-quantum point defined by $q^\beta(b_s) := s^{\langle c_1(T_X),\beta\rangle}$ and $t_a(b_s) := 0$. Setting $D_s := \operatorname{diag}(s^{p_1},\ldots,s^{p_N})$, we have
\begin{equation}\label{eq:flag-homogeneous-conjugation}
  B(b_s) = D_s^{-1}\bigl(s\,B^{\mathrm{alg}}(1)\bigr)D_s.
\end{equation}
In particular, $\lambda\mapsto s\lambda$ is a bijection between $\operatorname{spec}(B^{\mathrm{alg}}(1))$ and $\operatorname{spec}(B(b_s))$ preserving all algebraic multiplicities, geometric multiplicities, and Jordan block sizes.
\end{lemma}
\begin{proof}
By degree homogeneity, a monomial $q^\beta$ appearing in $B_{ij}(q)$ satisfies $\langle c_1(T_X),\beta\rangle = p_j - p_i + 1$, so $B_{ij}(b_s) = s^{p_j-p_i+1}B^{\mathrm{alg}}_{ij}(1) = \bigl(D_s^{-1}(sB^{\mathrm{alg}}(1))D_s\bigr)_{ij}$. Since $c_1(T_X)$ is ample and $|s|_{\mathbf{k}}<1$, we have $|q^\beta(b_s)|_{\mathbf{k}} < 1$ for all $\beta\neq 0$, so $b_s\in B_{X,\mathrm{small}}(\mathbf{k})\subset B_X^{\mathsf{Hod}}(\mathbf{k})$.
\end{proof}

For the Lefschetz family under consideration, let $\Gamma$ denote the global monodromy group. We use the standard monodromy hypotheses that $\Gamma$ fixes $H_Y^\ast(X)$ pointwise and, when $W\neq0$, acts absolutely irreducibly on the vanishing cohomology $W$, with \[   W^\Gamma=0. \]  After extending scalars to $\mathbf{k}$, Schur's lemma then gives \[   \operatorname{End}_{\Gamma}   (W_{\mathbf{k}})   =   \mathbf{k}\operatorname{id}. \] At any small-quantum point $b\in B_X^{\mathsf{Hod}}(\mathbf{k})$, deformation invariance of the Gromov--Witten tensors implies that $\boldsymbol\kappa_b$ commutes with the action of $\Gamma$, so by Schur's lemma $\boldsymbol\kappa_b$ preserves $H_Y^*(X,\mathbf{k})\oplus W_{\mathbf{k}}$ and acts on $W_{\mathbf{k}}$ as multiplication by a scalar $\lambda_{\mathrm{van}}(b)\in\mathbf{k}$. Denoting by $B_b := \boldsymbol\kappa_b|_{H_Y^*(X,\mathbf{k})}$, the generalized eigenspaces of $\boldsymbol\kappa_b$ decompose as
\begin{equation}\label{eq:flag-vanishing-splitting}
  E_{b,\lambda} = E^{B_b}_{\lambda} \oplus
    \begin{cases}
      W_{\mathbf{k}}, & \lambda = \lambda_{\mathrm{van}}(b),\\
      0, & \lambda \neq \lambda_{\mathrm{van}}(b).
    \end{cases}
\end{equation}
At $\lambda = \lambda_{\mathrm{van}}(b)$ (where $W$ carries $H^{3,1}(X)$ and $N_{b,\lambda}|_{W_{\mathbf{k}}} = 0$), the invariants of Definition~\ref{def:evaluation-spectral-data} are
\begin{equation}\label{eq:flag-evaluation-invariants}
  \nu_{b,\lambda} = 1, \qquad
  \nu'_{b,\lambda} = 0, \qquad
  \gamma_{b,\lambda} = m_a^{B_b}(\lambda) - m_g^{B_b}(\lambda),
\end{equation}
and when $X$ is Hodge-general ($W^{\mathsf{Hod}}=0$), $\rho_{b,\lambda} = m_a^{B_b}(\lambda)$. Combining~\eqref{eq:flag-evaluation-invariants} and Lemma~\ref{lem:flag-homogeneous-specialization} with criteria~\eqref{eq:eval-club} and~\eqref{eq:eval-heart} yields:

\begin{theorem}[{\cite[Theorems~5.47--5.48]{alexeev2026atomicdecompositioncompleteintersection}}]\label{thm:flag-spectral-criteria}
Under hypotheses~(H0)--(H3) with $h^{3,1}(X)=1$, and under the monodromy hypotheses stated above (namely that the global monodromy fixes $H_Y^\ast(X)$ pointwise and acts absolutely irreducibly on the vanishing cohomology $W$ with $W^\Gamma=0$ when $W\ne0$), let $B^{\mathrm{alg}}(1)$ be the specialized small-quantum Euler matrix on $H_Y^\ast(X)$ (which represents the same operator as $A^{\mathrm{alg}}(1)$ whenever \eqref{eq:flag-ambient-condition} holds, and is equal to that matrix when the same basis is chosen).
\begin{enumerate}
  \item If $X$ is Hodge-general ($W^{\mathsf{Hod}}=0$) and every eigenvalue of $B^{\mathrm{alg}}(1)$ has algebraic multiplicity $m_a \le 2$, then $X$ is irrational.
  \item If every eigenvalue of $B^{\mathrm{alg}}(1)$ has Jordan defect $m_a - m_g \le 1$ and $X$ is rational, then \emph{every} weak factorization of a birational map $X\dashrightarrow\mathbb{P}^4$ contains a smooth surface blowup center whose minimal model is a projective K3 surface.
\end{enumerate}
\end{theorem}

Moreover, by combining the irreducibility of the vanishing Hodge structure $W$ with surface geography bounds on the Hodge numbers of blowup centers, Benedetti, Fay, Gu\'er\'e, Manivel, and Perrin established a purely numerical irrationality criterion that requires no Gromov--Witten invariants at all:

\begin{theorem}[{\cite[Theorem~4.1]{benedettiFayGuereManivelPerrin2026Criterion}}]\label{thm:atomic-numerical-criterion}
Let $Y\subset\mathbb{P}^{M}$ be a smooth Fano fivefold and $X=Y\cap H$ a smooth Fano fourfold hyperplane section with $b_1(X) = b_3(X) = 0$, $h^{3,1}(X) > h^{3,1}(Y)$, and $b_4(X)_{\mathrm{van}} \ge 10 + 12h^{3,1}(X)$. If $X$ is Hodge-general ($W^{\mathsf{Hod}}=0$), then $X$ is irrational.
\end{theorem}

Under hypotheses~(H0)--(H3) with $h^{3,1}(X)=1$ and $H^{\mathrm{odd}}(X)=0$, we have $h^{3,1}(Y)=0$ and $b_4(X)_{\mathrm{van}} = b_4(X) - b_4(Y) = h^{2,2}(X) + 2 - b_4(Y)$, so the inequality $b_4(X)_{\mathrm{van}}\ge 22$ of Theorem~\ref{thm:atomic-numerical-criterion} simplifies to
\begin{equation}\label{eq:flag-numerical-criterion}
  b_4(Y) \;\le\; h^{2,2}(X) - 20.
\end{equation}

\begin{example}[{\cite[Proposition~5.1]{benedettiFayGuereManivelPerrin2026Criterion}}]\label{ex:atomic-three-comparisons}
 Inequality~\eqref{eq:flag-numerical-criterion} holds with equality for three classical families of K3-type Fano fourfolds, immediately proving the irrationality of their Hodge-general members:
\begin{itemize}
  \item \emph{Cubic fourfolds.} Here $Y=\mathbb P^5$, embedded by $\mathcal O_{\mathbb P^5}(3)$, so $h^{2,2}(X)=21$ and $b_4(Y)=1 = 21-20$.
  \item \emph{Ordinary Gushel--Mukai fourfolds.} Here $X$ is a hyperplane section of a smooth Gushel--Mukai fivefold $Y\subset\mathrm{Gr}(2,5)$, so $h^{2,2}(X)=22$ and $b_4(Y)=2 = 22-20$.
  \item \emph{K\"uchle fourfolds of type $(c5)$.} Here $F=\mathrm{Gr}(3,7)$ and $b_4(F)=2 < b_4(Y)=4$, so~\eqref{eq:flag-ambient-condition} fails and $H_F^*(X)\subsetneq H_Y^*(X)$, but $h^{2,2}(X)=24$ still satisfies $b_4(Y)=4 = 24-20$ \cite{benedettiFayGuereManivelPerrin2026Criterion, alexeev2026atomicdecompositioncompleteintersection}.
\end{itemize}
When~\eqref{eq:flag-numerical-criterion} fails (for instance, on complete intersections of a hyperplane and a quadric in $\mathrm{LG}(3,6)$, quadric sections of $\mathsf{G}_2/P_2$, or intersections of five hyperplanes and a quadric in the spinor tenfold), evaluating $A^{\mathrm{alg}}(1)$ via Theorem~\ref{thm:flag-spectral-criteria} still proves Hodge-general irrationality \cite[Theorem~6.18]{alexeev2026atomicdecompositioncompleteintersection}.
\end{example}

\subsection{Choosing the points of computation}
\label{subsec:choosing-quantum-points}

At a special point $b\in B_X^{\mathsf{Hod}}(\mathbf{k})$ (such as a small-quantum point), a repeated root of $\det(z\operatorname{id}-\boldsymbol\kappa_b)$ could a priori arise from the collision of distinct generic eigenvalue branches that separate elsewhere on $B_X^{\mathsf{Hod}}$. We now present a one-point test, based on the \emph{Euler-power distribution} of \cite[Remark~3.14]{katzarkovpantevyu} and \cite[Theorem~A.3 and Lemma~3.9]{carazolli2026quantumconnectionapproachrationality}, that guarantees that no further splitting occurs in a neighborhood of $b$ in $B_X^{\mathsf{Hod}}$.

Set $H_{\mathrm{Hdg}}(X) := H^\ast(X,\mathbb{Q})^{\mathsf{Hod}}$ and $N := \dim_{\mathbb{Q}} H_{\mathrm{Hdg}}(X) = \dim B_X^{\mathsf{Hod}}$.

\begin{lemma}\label{lem:hodge-invariant-fbundle-reduction}
Over the smooth, purely even Hodge-fixed base $B_X^{\mathsf{Hod}}$, the subbundle
\[
  \mathcal{H}^{\mathsf{Hod}} := \bigl(H_{\mathrm{Hdg}}(X)\otimes_{\mathbb{Q}}\mathbf{k}\bigr)\otimes_{\mathbf{k}}\mathcal{O}_{B_X^{\mathsf{Hod}}\times\mathbb{D}_u} \subset \mathcal{H}\big|_{B_X^{\mathsf{Hod}}\times\mathbb{D}_u}
\]
is preserved by the A-model quantum connection $\nabla$ and forms a maximal $F$-bundle over $B_X^{\mathsf{Hod}}$ with cyclic vector $\mathbf{1}$.
\end{lemma}
\begin{proof}
By Proposition~\ref{prop:fbundle-hod-equiv}, $\nabla$ commutes with $\mathsf{Hod}_{\mathbf{k}}$ along $B_X^{\mathsf{Hod}}\times\mathbb D_u$ and therefore preserves the $\mathsf{Hod}_{\mathbf{k}}$-invariant subbundle $\mathcal H^{\mathsf{Hod}}$. At any $b\in B_X^{\mathsf{Hod}}$, $\mu_b(\xi)(\mathbf{1}) = -\xi\star_b\mathbf{1} = -\xi$ is an isomorphism $T_{B_X^{\mathsf{Hod}},b}\xrightarrow{\sim} H_{\mathrm{Hdg}}(X)\otimes_{\mathbb Q}\mathbf{k}$.
\end{proof}

At each $b\in B_X^{\mathsf{Hod}}(\mathbf{k})$, define the \emph{Euler-power subspace}
\begin{equation}\label{eq:euler-power-distribution-computation}
  \mathcal{D}_b \;:=\; \operatorname{span}_{\mathbf{k}} \bigl\{\mathbf{1},\,\mathsf{Eu}_b,\,\mathsf{Eu}_b^{\star 2},\,\ldots,\,\mathsf{Eu}_b^{\star(N-1)}\bigr\} \;\subseteq\; T_{B_X^{\mathsf{Hod}},b} \cong H_{\mathrm{Hdg}}(X)\otimes_{\mathbb Q}\mathbf{k}.
\end{equation}

\begin{proposition}[{\cite[Remark~3.14]{katzarkovpantevyu}, \cite[Theorem~A.3]{carazolli2026quantumconnectionapproachrationality}}]\label{prop:euler-power-leaf-computations}
For every $b\in B_X^{\mathsf{Hod}}(\mathbf{k})$, there exists a unique germ of a smooth analytic submanifold $W_b\subset B_X^{\mathsf{Hod}}$ through $b$ such that $T_{W_b,w} = \mathcal{D}_w$ for all $w\in W_b$ near $b$. Along $W_b$, the number of distinct eigenvalues of Euler multiplication on $T_{W_b}$ and their algebraic multiplicities are constant.
\end{proposition}

Fix a basis of $H_{\mathrm{Hdg}}(X)$ with first vector $\mathbf{1}$, and put $K_b^-:= -\boldsymbol{\kappa}_b|_{H_{\mathrm{Hdg}}(X)\otimes_{\mathbb Q}\mathbf{k}}$ (this sign flip matches the convention of \cite{carazolli2026quantumconnectionapproachrationality} and clearly preserves cyclicity, multiplicities, and Jordan block sizes). Form the $N\times N$ Krylov matrix and its \emph{cyclicity determinant}:
\begin{equation}\label{eq:hodge-cyclic-determinant}
  \mathcal{C}_b := \bigl(\mathbf{1},\,K_b^{-}\mathbf{1},\,\ldots,\,(K_b^{-})^{N-1}\mathbf{1}\bigr), \qquad
  \Delta_{\mathrm{cyc}}(b) := \det\mathcal{C}_b.
\end{equation}

\begin{corollary}[{\cite[Lemma~3.9]{carazolli2026quantumconnectionapproachrationality}}]\label{cor:small-point-generic-cyclicity}
If $\Delta_{\mathrm{cyc}}(b)\neq 0$, then $b$ belongs to the generic locus $\mathcal{U}_X\subset B_X^{\mathsf{Hod}}$, and on an open analytic neighborhood $U\subset B_X^{\mathsf{Hod}}$ of $b$, the number of distinct eigenvalues of $\boldsymbol{\kappa}$ on $H^*(X,\mathbf{k})$ as well as the algebraic multiplicities and Jordan block sizes of $\boldsymbol{\kappa}|_{H_{\mathrm{Hdg}}(X)\otimes\mathbf{k}}$ are constant. In particular, no eigenvalue at $b$ splits on $U$.
\end{corollary}
\begin{proof}
The condition $\Delta_{\mathrm{cyc}}(b)\neq 0$ means that $\mathcal D_b = T_{B_X^{\mathsf{Hod}},b}$, so the integral submanifold $W_b$ of Proposition~\ref{prop:euler-power-leaf-computations} has dimension $N = \dim B_X^{\mathsf{Hod}}$ and is an open analytic neighborhood $U\subset B_X^{\mathsf{Hod}}$ of $b$. Shrinking $U$ so that $\Delta_{\mathrm{cyc}}(w)\neq 0$ on $U$, the operator $K_w^-$ is cyclic (hence has a single Jordan block per distinct eigenvalue) with a constant number of distinct eigenvalues and constant algebraic multiplicities on $U$. Moreover, every eigenvalue $\lambda$ of $\boldsymbol\kappa_w$ on $H^*(X,\mathbf{k})$ already appears on $H_{\mathrm{Hdg}}(X)\otimes_{\mathbb Q}\mathbf{k}$, since the associated spectral idempotent $e_{\lambda,w} = P_{\lambda,w}(\mathbf{1})$ is nonzero and $\mathsf{Hod}$-invariant (as in Lemma~\ref{lem:rho-geq-1}); hence $\operatorname{spec}(\boldsymbol\kappa_w) = \operatorname{spec}(\boldsymbol\kappa_w|_{H_{\mathrm{Hdg}}(X)\otimes_{\mathbb Q}\mathbf{k}})$.
Because $U$ meets the dense open locus $\mathcal U_X$, the constant number of distinct eigenvalues on $U$ equals $N_{\max}$, so $b\in U\subset\mathcal U_X$.
\end{proof}

More locally, suppose we wish to rule out further splitting only for a single eigenvalue $\lambda$ of $K_b^-$ on $H_{\mathrm{Hdg}}(X)\otimes_{\mathbb Q}\mathbf{k}$, with generalized eigenspace $A_{\lambda,b}$ of dimension $m$, spectral projector $P_{\lambda,b}$, idempotent unit $e_{\lambda,b}:= P_{\lambda,b}(\mathbf{1})$, and nilpotent part $N_{\lambda,b}:= (K_b^- - \lambda\operatorname{id})|_{A_{\lambda,b}}$.

\begin{proposition}\label{prop:selected-cluster-no-further-splitting}
If $e_{\lambda,b}$ is a cyclic vector for $N_{\lambda,b}$ on $A_{\lambda,b}$, i.e.,
\begin{equation}\label{eq:factor-cyclic-locus-computation}
  e_{\lambda,b},\quad N_{\lambda,b}e_{\lambda,b},\quad \ldots,\quad N_{\lambda,b}^{m-1}e_{\lambda,b} \quad\text{form a basis of } A_{\lambda,b},
\end{equation}
then, on a sufficiently small neighborhood of $b$ in $B_X^{\mathsf{Hod}}$, the corresponding spectral factor of the Hodge-invariant $F$-bundle has a single eigenvalue of constant algebraic multiplicity $m$. The same generalized eigenspace has a single eigenvalue on the full cohomology throughout this neighborhood, since the idempotent unit of every generalized eigenspace is $\mathsf{Hod}$-invariant (Lemma~\ref{lem:rho-geq-1}). Its full multiplicity may exceed $m$.
\end{proposition}
\begin{proof}
Applying Theorem~\ref{thm:decomposition} to the maximal $F$-bundle $\mathcal H^{\mathsf{Hod}}$ of Lemma~\ref{lem:hodge-invariant-fbundle-reduction} isolates a maximal $F$-bundle factor $(\mathcal H^\lambda,\nabla^\lambda)$ over an $m$-dimensional base germ $(\mathcal B_\lambda,b_\lambda)$ with central fiber $A_{\lambda,b}$ and unit $-e_{\lambda,b}$. Since $K_b^-|_{A_{\lambda,b}} = \lambda\operatorname{id} + N_{\lambda,b}$, condition~\eqref{eq:factor-cyclic-locus-computation} implies that the iterates of $-e_{\lambda,b}$ under $K_b^-|_{A_{\lambda,b}}$ span $A_{\lambda,b}\cong T_{\mathcal B_\lambda,b_\lambda}$. By Proposition~\ref{prop:euler-power-leaf-computations} applied to $(\mathcal H^\lambda,\nabla^\lambda)$, the Euler-power leaf through $b_\lambda$ is an open neighborhood in $\mathcal B_\lambda$ on which the single eigenvalue of multiplicity $m$ cannot split.
\end{proof}

\begin{remark}\label{rem:cyclic-specialization-one}
Under the homogeneous specialization $q^\beta(b_s) = s^{\langle c_1(T_X),\beta\rangle}$ of Lemma~\ref{lem:flag-homogeneous-specialization}, choosing a homogeneous basis $\{e_1=\mathbf{1},e_2,\dots,e_N\}$ of $H_{\mathrm{Hdg}}(X)$ with $\deg e_i = 2p_i$ ($p_1=0$) gives $K_{b_s}^- = D_s^{-1}(sK^{-,\mathrm{alg}}(1))D_s$. Since $D_s\mathbf{1}=\mathbf{1}$,
\[
 \mathcal C_{b_s} = D_s^{-1}\mathcal C^{\mathrm{alg}}(1)\operatorname{diag}(1,s,\dots,s^{N-1}).
\]
Taking determinants gives
\[
  \Delta_{\mathrm{cyc}}(b_s) = s^{\frac{N(N-1)}{2} - \sum_{i=1}^N p_i}\,\Delta_{\mathrm{cyc}}^{\mathrm{alg}}(1).
\]
Consequently, $\Delta_{\mathrm{cyc}}(b_s)\neq 0$ holds if and only if $\Delta_{\mathrm{cyc}}^{\mathrm{alg}}(1)\neq 0$ at the algebraic specialization $q^\beta = 1$.
\end{remark}

\begin{example}
We apply the cyclicity tests to three of the examples of Section~\ref{sec:small-quantum-spectra}:
\begin{itemize}
  \item \emph{Smooth cubic threefolds.} Here $N=4$, with basis $(1,h,h^2,h^3)$. By Example~\ref{ex:cubicthreefold}, $K_b^- = -(2h\star_{\mathrm{small}}\cdot)$ has characteristic polynomial $\det(z\operatorname{id}-K_b^-) = z^2(z^2-108q)$ and upper-triangular Krylov matrix $\mathcal C_b$ with diagonal entries $(1,-2,4,-8)$, so $\Delta_{\mathrm{cyc}}(b) = 64\neq 0$. Thus every small-quantum point with $q\neq 0$ lies in $\mathcal U_X$.
  \item \emph{Noether--Lefschetz general cubic fourfolds.} Here $N=5$, with basis $(1,h,h^2,h^3,h^4)$. By Example~\ref{ex:cubic-fourfold}, $K_b^- = -(3h\star_{\mathrm{small}}\cdot)$ has characteristic polynomial
\[
 \det(z\operatorname{id}-K_b^-) = (-1)^5\chi_A(-z) = z^2(z^3+729q).
\]
Its Krylov matrix is upper triangular with diagonal entries $(1,-3,9,-27,81)$, giving $\Delta_{\mathrm{cyc}}(b) = 3^{10}\neq 0$. Thus $b\in\mathcal U_X$ for all $q\neq 0$, and the double root at zero on the ambient cohomology continues locally as one eigenvalue of multiplicity two.
  \item \emph{Hodge-general ordinary Gushel--Mukai fourfolds.} Here $N=6$. By Example~\ref{ex:gm-fourfold}, the two-dimensional ambient $0$-eigenspace is semisimple, so the minimal polynomial of $K_b^-$ has degree $5 < 6$. Hence $\Delta_{\mathrm{cyc}}(b)=0$ and the single-cluster cyclicity condition likewise vanishes on the zero cluster: while Hodge-general irrationality (Chapter~\ref{chap:atoms}) needs no further input, establishing the K3 Hodge-structure criterion for arbitrary smooth members uses the first-order big-quantum deformation along $\sigma_2$ from Subsection~\ref{subsec:benedetti-deformation} to produce the required Jordan block.
\end{itemize}
\end{example}

In summary, the procedure for Fano complete intersections $X\subset Y\subset F$ (see Chapter~\ref{chap:practical}) consists of three steps:
\begin{enumerate}
  \item Check the numerical inequality~\eqref{eq:flag-numerical-criterion}, namely $b_4(Y)\le h^{2,2}(X)-20$.
  \item If~\eqref{eq:flag-numerical-criterion} fails, compute $A^{\mathrm{alg}}(1)$ on $H_F^\ast(X)$ by GKM localization. If~\eqref{eq:flag-ambient-condition} holds, then $H_F^\ast(X)=H_Y^\ast(X)$ and, in the same basis, $A^{\mathrm{alg}}(1)=B^{\mathrm{alg}}(1)$; apply Theorem~\ref{thm:flag-spectral-criteria}. Otherwise, determine the additional monodromy-invariant classes in $H_Y^\ast(X)$ and their quantum products.
  \item If the small-quantum Euler operator has a repeated eigenvalue, test whether its cluster splits on $B_X^{\mathsf{Hod}}$ using the global cyclicity determinant $\Delta_{\mathrm{cyc}}^{\mathrm{alg}}(1)$ (Corollary~\ref{cor:small-point-generic-cyclicity}) or the single-cluster condition~\eqref{eq:factor-cyclic-locus-computation} (Proposition~\ref{prop:selected-cluster-no-further-splitting}). If neither test applies, compute higher-point or big-quantum deformations as in Subsection~\ref{subsec:benedetti-deformation}.
\end{enumerate}

\section{Spectral clusters and molecules}
\label{sec:molecule-molecules}

 When a quantum product is evaluated at a non-generic point $b\in B_X^{\mathsf{Hod}}(\mathbf{k})$ where several generic eigenvalue branches coalesce or remain close in valuation, the corresponding direct sum of generalized eigenspaces retains local differential and algebraic data prior to generic branch separation. We call such a local $F$-bundle factor a \emph{spectral molecule}. Unlike a Hodge atom, which is an equivalence class of generic spectral components, a spectral molecule is a concrete local realization attached to a chosen spectral cluster  $\Sigma\subseteq\operatorname{spec}(\boldsymbol\kappa_b)$ at a chosen point $b$.

 \subsection{Spectral projectors and realized molecules}
  \label{subsec:primary-projectors-molecules}

  Let $(\mathcal{H},\nabla)$ over $B_X$ be the maximal A-model $F$-bundle, and fix $b\in B_X^{\mathsf{Hod}}(\mathbf{k})$ with central fiber $H_b := \mathcal{H}_{(b,0)}$ ($D := \dim_{\mathbf{k}} H_b$)   and Euler operator $\boldsymbol{\kappa}_b = (\mathsf{Eu}_b\star_b\cdot)\in\operatorname{End}_{\mathbf{k}}(H_b)$. For any nonempty subset $\Sigma\subseteq\operatorname{spec}(\boldsymbol{\kappa}_b)$
    with complement $\Sigma^c := \operatorname{spec}(\boldsymbol{\kappa}_b)\setminus\Sigma$, define the direct sum of generalized eigenspaces
    \begin{equation}\label{eq:molecule-primary-sum}
      E_{\Sigma,b} := \bigoplus_{\lambda\in\Sigma} \ker\bigl((\boldsymbol{\kappa}_b -\lambda\operatorname{id}_{H_b})^D\bigr).
    \end{equation}
    Factor the minimal polynomial $m_{\boldsymbol{\kappa}_b}(z)\in\mathbf{k}[z]$ as $m_{\boldsymbol{\kappa}_b}(z) = m_\Sigma(z)m_{\Sigma^c}(z)$ with $\gcd(m_\Sigma,m_{\Sigma^c})=1$ (where $m_\Sigma(z) =
    \prod_{\lambda\in\Sigma}(z-\lambda)^{r_\lambda}$ and $m_\varnothing(z):=1$). Choosing B\'ezout polynomials $A(z),B(z)\in\mathbf{k}[z]$ such that $A(z)m_\Sigma(z) + B(z)m_{\Sigma^c}(z) = 1$, the
    \emph{spectral projector} onto $E_{\Sigma,b}$ along $E_{\Sigma^c,b}$ is given by
    \begin{equation}\label{eq:molecule-bezout-projector}
      p_{\Sigma,b} := B(\boldsymbol{\kappa}_b)m_{\Sigma^c}(\boldsymbol{\kappa}_b), \qquad
      p_{\Sigma,b}^2 = p_{\Sigma,b}, \qquad
      \operatorname{im}(p_{\Sigma,b}) = E_{\Sigma,b}, \qquad
      \ker(p_{\Sigma,b}) = E_{\Sigma^c,b},
    \end{equation}
    which depends only on the residue class of $B(z)m_{\Sigma^c}(z)$ in $\mathbf{k}[z]/(m_{\boldsymbol{\kappa}_b}(z))$ by the Chinese Remainder Theorem. Because $\boldsymbol{\kappa}_b =
    (\mathsf{Eu}_b\star_b\cdot)$, $p_{\Sigma,b}$ acts as quantum multiplication by the idempotent unit of $E_{\Sigma,b}$,

\begin{equation}\label{eq:molecule-idempotent}
  e_{\Sigma,b} := p_{\Sigma,b}(\mathbf{1}), \qquad
  e_{\Sigma,b}\star_b e_{\Sigma,b} = e_{\Sigma,b}, \qquad
  E_{\Sigma,b} = e_{\Sigma,b}\star_b H_b.
\end{equation}

\begin{definition}\label{def:molecule-molecule}
A \emph{realized spectral molecule} of $X$ consists of:
\begin{enumerate}
  \item[(i)] a point $b\in B_X^{\mathsf{Hod}}(\mathbf{k})$ and a nonempty subset $\Sigma\subseteq\operatorname{spec}(\boldsymbol{\kappa}_b)$;
  \item[(ii)] the subspace $E_{\Sigma,b}\subseteq H_b$ with its spectral projector $p_{\Sigma,b}$; and
  \item[(iii)] the local maximal $F$-bundle factor $(\mathcal H^\Sigma,\nabla^\Sigma)$ over $(\mathcal B_\Sigma,b_\Sigma)$ and its connection-preserving embedding $\operatorname{pr}_\Sigma^*\mathcal H^\Sigma\hookrightarrow\mathcal H|_{U\times\mathbb D_u}$ over a product neighborhood $U\cong\mathcal B_\Sigma\times\mathcal B_{\Sigma^c}$ of $b$ given by Theorem~\ref{thm:decomposition}.
\end{enumerate}
A \emph{paired spectral molecule} is equipped in addition with the restriction $P_\Sigma\colon j^*\mathcal H^\Sigma\otimes_{\mathcal O}\mathcal H^\Sigma\to\mathcal O$ of the Poincar\'e pairing $P(j^* s_1,s_2)(b',u) := \eta_X(s_1(b',-u),s_2(b',u))$ (where $j(b',u)=(b',-u)$), which is horizontal with respect to $j^*\nabla^\Sigma\otimes\nabla^\Sigma$ by the $\eta_X$-self-adjointness of $\star$ and skew-adjointness of $\mathsf{Gr}$. Choose a connected component $V$ of $U\cap\mathcal U_X$ and restrict the reduced spectral cover to $V$. The connected components of the part belonging to $\mathcal H^\Sigma$ are the \emph{descendants} of $\Sigma$ over $V$. For each descendant $C$, let $m_C$ denote the degree of $C\to V$ and let $c(C)$ be its underlying coarse Hodge atom. The \emph{local coarse chemical formula} of the molecule is \[   \mathsf{CF}_{\mathrm{coarse}}^{\mathrm{loc}}   (\Sigma,b;V)   :=   \sum_C m_C\,c(C). \]
\end{definition}

\begin{proposition}\label{prop:molecule-molecule-pairing}
Let $(H,g)$ be a finite-dimensional $\mathbb{Z}/2\mathbb{Z}$-graded $\mathbf{k}$-vector space with a nondegenerate even bilinear pairing $g$, and let $\boldsymbol{\kappa}\in\operatorname{End}_{\mathbf{k}}(H)$ be an even $g$-self-adjoint endomorphism. For any $\Sigma\subseteq\operatorname{spec}(\boldsymbol{\kappa})$:
\begin{enumerate}
\item $p_\Sigma$ is even and $g$-self-adjoint, inducing a $g$-orthogonal splitting $H = E_\Sigma\mathbin{\perp} E_{\Sigma^c}$ into nondegenerate subspaces;
\item if $(H,\star,\mathbf{1},g)$ is a unital graded-commutative Frobenius algebra and $\boldsymbol{\kappa} = (a\star\cdot)$ for $a\in H_{\bar 0}$, then $E_\Sigma$ is a unital ideal with unit $e_\Sigma = p_\Sigma(\mathbf{1})$ satisfying $e_\Sigma\star e_{\Sigma^c}=0$ and $e_\Sigma + e_{\Sigma^c} = \mathbf{1}$; and
\item $p_\Sigma$ commutes with every $\mathbf{k}$-linear operator (in particular, the $\mathsf{Hod}_{\mathbf{k}}$-action) commuting with $\boldsymbol{\kappa}$, and if $(H,\boldsymbol{\kappa}) = (H_0,\boldsymbol{\kappa}_0)\otimes_{\mathbf{k}_0}\mathbf{k}$ and $\Sigma$ is $\operatorname{Gal}(\overline{\mathbf{k}_0}/\mathbf{k}_0)$-stable, then $p_\Sigma$ descends to $\mathbf{k}_0$.
\end{enumerate}
\end{proposition}
\begin{proof}
Since $p_\Sigma$ is a polynomial in the even $g$-self-adjoint operator $\boldsymbol{\kappa}$, $p_\Sigma$ is even, $g$-self-adjoint, and commutes with any operator commuting with $\boldsymbol{\kappa}$. Thus $g(p_\Sigma x, (\operatorname{id}-p_\Sigma)y) = g(x, p_\Sigma(\operatorname{id}-p_\Sigma)y) = 0$, proving~(1), while~(2) follows from~\eqref{eq:molecule-idempotent}. If $\Sigma$ is $\operatorname{Gal}(\overline{\mathbf{k}_0}/\mathbf{k}_0)$-stable, $m_\Sigma$ and $m_{\Sigma^c}$ lie in $\mathbf{k}_0[z]$ and remain coprime over $\mathbf{k}_0$, so $A,B$ may be chosen in $\mathbf{k}_0[z]$.
\end{proof}

Notice that while $p_{\Sigma,b'}$ splits the central-fiber Frobenius algebra $(H_{b'},\star_{b'},\eta_X)$ at $u=0$, the horizontal $F$-bundle projector $\Pi_\Sigma(b',u)$ satisfying $[\nabla,\Pi_\Sigma(b',u)]=0$ and $\Pi_\Sigma(b',0)=p_{\Sigma,b'}$ depends nontrivially on $u$ in general (cf.\ Theorem~\ref{thm:pointwise-isomorphism}). Moreover, at an eigenvalue collision $a\to 0$, the B\'ezout denominators degenerate: for example, in $A_a = \mathbf{k}[z]/(z^2(z-a))$ ($a\in\mathbf{k}^\times$), the idempotents
\begin{equation}\label{eq:molecule-projector-example}
  e_0 = 1 - \frac{z^2}{a^2}, \qquad e_a = \frac{z^2}{a^2}
\end{equation}
split $A_a\cong \mathbf{k}[z]/(z^2)\times\mathbf{k}$ for $a\neq 0$, but acquire poles at $a=0$, where $A_0 = \mathbf{k}[z]/(z^3)$ is local and indecomposable.

\subsection{The tree of clusters and its residue configurations}
\label{subsec:cluster-tree-residues}

When a spectral molecule over a rank-one non-Archimedean valued field $(K,v)$ (with valuation $v\colon K^\times\to\mathbb R$ extended by $v(0)=+\infty$, valuation ring $\mathcal O_K$, maximal ideal $\mathfrak m_K$, and residue field $\widetilde K = \mathcal O_K/\mathfrak m_K$) contains $m\ge 2$ distinct eigenvalues $\lambda_1,\dots,\lambda_m\in K$, the valuations of their pairwise differences organize $\{1,\dots,m\}$ into an ultrametric rooted tree.

For each threshold $a\in\mathbb R$, the ultrametric inequality $v(\lambda_i-\lambda_k)\ge\min\{v(\lambda_i-\lambda_j),v(\lambda_j-\lambda_k)\}$ makes
\begin{equation}\label{eq:molecule-valuation-equivalence}
  i \sim_a j \quad\Longleftrightarrow\quad v(\lambda_i - \lambda_j) \;\ge\; a
\end{equation}
an equivalence relation on $\{1,\dots,m\}$. As $a$ increases from $-\infty$ to $+\infty$, the equivalence classes refine from the single root $\{1,\dots,m\}$ to the singletons $\{1\},\dots,\{m\}$, jumping only at the finitely many values $v(\lambda_i-\lambda_j)$ ($i\neq j$). The distinct equivalence classes form the vertices of a finite rooted tree, where each non-singleton vertex $C\subseteq\{1,\dots,m\}$ has \emph{splitting valuation}
\begin{equation}\label{eq:molecule-splitting-valuation}
  a_C := \min_{i\neq j\in C} v(\lambda_i - \lambda_j) \in \mathbb R,
\end{equation}
and its children are the equivalence classes on $C$ of the strict relation $v(\lambda_i-\lambda_j) > a_C$.

Choosing a reference index $i_0\in C$ and a scale element $t_C\in K^\times$ with $v(t_C)=a_C$, each $i\in C$ defines a \emph{normalized residue}
\begin{equation}\label{eq:molecule-normalized-residues}
  r_i(C) := \overline{\left(\frac{\lambda_i - \lambda_{i_0}}{t_C}\right)} \in \widetilde K = \mathcal O_K/\mathfrak m_K,
\end{equation}
which satisfies $r_i(C)=r_j(C)$ if and only if $v(\lambda_i-\lambda_j) > a_C$. Thus $r_i(C)$ is constant on each child of $C$ and takes $k\ge 2$ distinct values on the $k$ children of $C$. Changing $i_0\in C$ and $t_C$ acts on these $k$ values in $\mathbb A^1(\widetilde K)$ by an affine transformation $r\mapsto\alpha r + \beta$ ($\alpha\in\widetilde K^\times, \beta\in\widetilde K$). Thus, after choosing an ordering of the $k$ children, their normalized residues together with the distinguished point $\infty$ determine a point of the moduli space of $(k+1)$-pointed genus-zero curves:
\begin{equation}\label{eq:molecule-vertex-moduli}
  \operatorname{Conf}_k(\mathbb{A}^1)(\widetilde K)\big/\operatorname{Aff}_1(\widetilde{K}) \;\cong\; M_{0,k+1}(\widetilde{K}).
\end{equation}

\begin{example}\label{ex:molecule-cluster-tree}
Over $K=\mathbb C((t))$ with $v(t)=1$ and $\widetilde K=\mathbb C$:
\begin{itemize}
\item For the four eigenvalues $\lambda_1=0$, $\lambda_2=t^2$, $\lambda_3=t$, $\lambda_4=t+t^3$, the pairwise difference valuations are
\begin{equation}\label{eq:molecule-four-distances}
  \begin{array}{c|cccccc}
    \{i,j\} & \{1,2\} & \{1,3\} & \{1,4\} & \{2,3\} & \{2,4\} & \{3,4\} \\ \hline
    v(\lambda_i - \lambda_j) & 2 & 1 & 1 & 1 & 1 & 3
  \end{array}.
\end{equation}
The root $\{1,2,3,4\}$ splits at $a=1$ into $C_0=\{1,2\}$ and $C_1=\{3,4\}$; $C_0$ splits at $a=2$ into $\{1\}\sqcup\{2\}$, and $C_1$ splits at $a=3$ into $\{3\}\sqcup\{4\}$. All three branching vertices are binary ($k=2$), so their residue configurations lie in $M_{0,3}(\mathbb C)=\{\mathrm{pt}\}$, while the valuations $1,2,3$ record the hierarchical separation scales.
\item For the five eigenvalues $\lambda_1=0, \lambda_2=t^2, \lambda_3=t^2+t^4, \lambda_4=t, \lambda_5=ct$ ($c\in\mathbb C\setminus\{0,1\}$), the root $\{1,2,3,4,5\}$ splits at $a=1$ (with $t_C=t$) into $k=3$ children $\{1,2,3\}$, $\{4\}$, $\{5\}$ with normalized residues $(0,1,c,\infty)\in M_{0,4}(\mathbb C)$, recording the cross-ratio parameter $c$ independently of the secondary splitting valuations $a=2$ and $a=4$ inside $\{1,2,3\}$.
\end{itemize}
\end{example}

\ 

With the $F$-bundle formalism, the non-Archimedean spectral decomposition theorem, and the one-point Euler-power cyclicity criterion now in place, we turn in the next two chapters to geometric applications beyond fourfolds and non-equivariant birationality: first to the irrationality of smooth $(2,3)$ Fano fivefolds in Chapter~\ref{chap:af5}, and then to $G$-equivariant and orbifold Hodge atoms in Chapter~\ref{chap:cr-atoms}.

\chapter{Atomic criteria for the irrationality of some Fano fivefolds}
\label{chap:af5}

 On a smooth projective fourfold, every nontrivial blowup center in a weak factorization has dimension at most two; hence, on a \emph{rational} smooth projective fourfold, comparison with $\mathbb P^4$ through weak factorization shows that a coarse Hodge atom $\alpha$ with $\nu_2(\alpha)>0$ must arise from a surface center of positive geometric genus and therefore satisfies $\rho_\alpha\ge 3$ (Table~\ref{tab:atoms-dim-2}). On a smooth projective fivefold $X$, blowup centers can have dimension up to three, and
    the analogous invariant is the dimension $\nu_3(\alpha):= [t^3]P_\alpha(t)$ of the Hochschild weight-$3$ ($p-q=3$) subspace of $\alpha$. Because smooth projective varieties of dimension at most two
    have no cohomology in $|p-q|=3$, a rational fivefold can carry a coarse atom $\alpha$ with $\nu_3(\alpha)>0$ only if $\alpha$ occurs in $\mathsf{CF}_{\mathrm{coarse}}(Z)$ for some smooth projective
    threefold blowup center $Z$; in particular, $h^{3,0}(Z)>0$ and $Z$ is not uniruled.

    Our main structural bound in Section~\ref{sec:af5-centers} (Theorem~\ref{thm:af5-threefold-bound}) states that \emph{every} coarse Hodge atom $\alpha$ of a smooth projective threefold $Z$ with
    $\nu_3(\alpha)>0$ satisfies $\rho_\alpha\ge 4$; consequently, any smooth projective fivefold carrying a coarse atom with $\nu_3(\alpha)>0$ and $\rho_\alpha\le 3$ is irrational
    (Theorem~\ref{thm:af5-general-obstruction}; compare \cite{Laterveer, PavicSchreieder2023} for cycle-theoretic approaches to fivefolds). Unlike non-ruled surfaces, which always admit smooth minimal
    models, running Mori's Minimal Model Program \cite{AF5KollarMori1998,birkar2012lecturesbirationalgeometry} on a smooth threefold $Z$ with $h^{3,0}(Z)>0$ produces a minimal model $Z_0$ with $K_{Z_0}$
    nef and isolated terminal singularities. When $Z_0$ is smooth, Lemma~\ref{lem:nef-canonical} and Hard Lefschetz immediately yield a single atom $[H^\ast(Z_0)]$ with
    $\rho_{[H^\ast(Z_0)]}=2+2\rho(Z_0)\ge 4$. When $Z_0$ is singular, passing to a smooth projective log resolution $\pi\colon W\to Z_0$ introduces exceptional divisors $E_i$ with positive discrepancies
    $K_W=\pi^\ast K_{Z_0}+\sum a_i E_i$ ($a_i>0$), along which $K_W$ fails to be nef and rational curves with $c_1(T_W)\cdot\beta>0$ can occur.

    To establish $\rho_\alpha\ge 4$ across $\pi\colon W\to Z_0$, we combine two observations. First, because $h^{3,0}(W)>0$, there is a unique eigenvalue
    $\lambda\in\operatorname{spec}(\boldsymbol\kappa_b)$ whose generalized eigenspace $\mathcal V_{\lambda,b}$ contains $H^{3,0}(W)$, and the idempotent unit $e\in\mathcal V_{\lambda,b}$ fixes the point
    class (Lemma~\ref{lem:af5-top-form}). Second, using symplectic Gromov--Witten theory and localized Fredholm regularity away from $E=\bigcup E_i$, taming an almost complex structure outside $E$ by a
    K\"ahler perturbation of $\pi^\ast c_1(K_{Z_0})$ confines every $J$-holomorphic sphere on $W$ with $c_1(T_W)\cdot\beta>0$ to the exceptional locus $E$ \cite{Gromov1985}. For an ample Cartier divisor
    $A$ on $Z_0$, the pulled-back class $D=\pi^\ast c_1(A)$ restricts trivially to $E$, so all Gromov--Witten invariants involving $\{D,D^{\cup 2},D^{\cup 3}\}$ in curve classes $\beta$ with $c_1(T_W)\cdot\beta>0$ vanish
    (Lemma~\ref{lem:af5-exceptional-support}); projecting $\mathbf{1},D,D^{\cup 2},D^{\cup 3}$ onto $\mathcal V_{\lambda,b}$ via $v\mapsto e\star_b v$ then produces four linearly independent
    $\mathsf{Hod}$-invariant vectors.

    In Section~\ref{sec:af5-quadric-cubic}, we apply Theorem~\ref{thm:af5-general-obstruction} to a smooth $(2,3)$ complete intersection $X = X_{2,3}\subset\mathbb P^7$. Using Beauville's presentation
    of $QH^\ast_{\mathrm{small}}(X)$ \cite{AF5Beauville1995}, we show that at any nonzero small-quantum point $b_0$, the generalized zero eigenspace $E_0$ of the Euler operator $\boldsymbol\kappa_{b_0}$
    contains $H^5(X)$ (with $h^{4,1}=1$, hence $\nu_3 = 1$) together with a three-dimensional nilpotent Jordan block in $H^{\mathrm{even}}(X)$, giving $\rho = 3$. Applying the Euler-power cyclicity test
    of Corollary~\ref{cor:small-point-generic-cyclicity} shows that $b_0$ lies in the generic locus $\mathcal U_X$, so $E_0$ defines a coarse atom $\alpha_X$ with $\nu_3(\alpha_X)=1$ and
    $\rho_{\alpha_X}=3$, proving that every smooth quadric--cubic fivefold is irrational.

\subsection*{Organization of the chapter}
\begin{itemize}
  \item \textbf{Section~\ref{sec:af5-centers}} establishes the threefold bound $\rho_\alpha \ge 4$ for any coarse atom with $\nu_3(\alpha) > 0$. After reducing the fivefold rationality problem to threefold blowup centers via weak factorization and treating smooth minimal models with nef canonical class,  we isolate the primary quantum summand containing $H^{3,0}(W)$ and prove that its idempotent unit satisfies $e\star_b P = P$ (Lemma~\ref{lem:af5-top-form}), followed by the symplectic Gromov--Witten vanishing lemma on log resolutions of terminal minimal models (Lemma~\ref{lem:af5-exceptional-support}), yielding Theorems~\ref{thm:af5-threefold-bound} and~\ref{thm:af5-general-obstruction}.
  \item \textbf{Section~\ref{sec:af5-quadric-cubic}} applies Theorem~\ref{thm:af5-general-obstruction} to smooth $(2,3)$ complete intersections in $\mathbb P^7$. We combine Beauville's description of $QH^\ast_{\mathrm{small}}(X)$ with the Euler-power cyclicity determinant to compute $\mathsf{CF}_{\mathrm{coarse}}(X)$ and deduce the irrationality of every smooth member $X_{2,3}\subset\mathbb P^7$ (Theorem~\ref{thm:af5-final}).
\end{itemize}

\section{The threefold obstruction}
\label{sec:af5-centers}

Throughout this chapter we work with the full $\mathbb Z/2\mathbb Z$-graded A-model, including odd cohomology, using the graded Hodge-equivariant analytic blowup and projective-bundle comparisons of Chapters~\ref{chap:atoms} and~\ref{chap:f-bundles} (Proposition~\ref{prop:blowup-bundle-coarse} and Theorems~\ref{thm:qlh-fbundle} and~\ref{thm:global-blowup}). The new ingredient in dimension five is the analysis of three-dimensional blowup centers.

\ 

For any coarse Hodge atom $\alpha = [E^\alpha]$, let
\[
  \nu_3(\alpha) := [t^3]P_\alpha(t) = \dim_{\mathbb C}\bigl((E^\alpha_{\mathbb C})_3\bigr)
\]
denote the dimension of its Hochschild weight-$3$ ($p-q=3$) subspace (Definition~\ref{def:hodge_atom_invariants}), and for a smooth projective variety $Y$, write $m_\alpha(Y)\in\mathbb Z_{\ge 0}$ for the multiplicity of $\alpha$ in $\mathsf{CF}_{\mathrm{coarse}}(Y)$. We also write $[\mathrm{pt}] := H^\ast(\mathrm{pt})$ for the point atom.

\begin{lemma}\label{lem:af5-bearing-center}
Let $X$ be a connected smooth projective fivefold, and let $\alpha$ be a coarse Hodge atom occurring in $\mathsf{CF}_{\mathrm{coarse}}(X)$ with $\nu_3(\alpha) > 0$. If $X$ is rational, then every weak factorization between $X$ and $\mathbb{P}^5$ contains a connected smooth projective threefold center $Z$ such that $\alpha$ occurs in $\mathsf{CF}_{\mathrm{coarse}}(Z)$. In particular, $h^{3,0}(Z) > 0$.
\end{lemma}
\begin{proof}
By Theorem~\ref{thm:birational_cobordism}, along any weak factorization between $X$ and $\mathbb{P}^5$, the coarse chemical formula $\mathsf{CF}_{\mathrm{coarse}}(X)$ is a linear combination of $\mathsf{CF}_{\mathrm{coarse}}(\mathbb{P}^5) = 6[\mathrm{pt}]$ and the coarse chemical formulas of the smooth blowup centers. Since $\nu_3([\mathrm{pt}]) = 0$, at least one connected blowup center $Z$ must satisfy $m_\alpha(Z) > 0$. Because every blowup center in a weak factorization of fivefolds has codimension at least $2$, we have $\dim_{\mathbb C} Z \le 3$. For any smooth projective variety of dimension $d \le 2$, the Hodge numbers $h^{p,q}$ vanish outside $0 \le p,q \le 2$, so $|p-q| \le 2$ and $\nu_3 = 0$ on all of its coarse atoms. Hence $\dim_{\mathbb C} Z = 3$. Finally, on a threefold $Z$, the only Hodge bidegree $(p,q)$ with $p-q=3$ is $(3,0)$, so $h^{3,0}(Z) \ge m_\alpha(Z)\nu_3(\alpha) \ge \nu_3(\alpha) > 0$.
\end{proof}

\begin{lemma}\label{lem:af5-birational-threefold}
Let $Z$ and $M$ be birationally equivalent connected smooth projective threefolds. For every coarse atom $\alpha$ with $\nu_3(\alpha) > 0$, one has
\[
  m_\alpha(Z) = m_\alpha(M).
\]
\end{lemma}
\begin{proof}
Every smooth blowup center $C$ in a weak factorization between threefolds has codimension at least $2$ and hence dimension $\dim_{\mathbb C} C \le 1$. Since $|p-q| \le 1$ on $H^\ast(C)$, no coarse atom of $C$ can have $\nu_3 > 0$. Applying the blowup formula~\eqref{eq:blowup_chemical} at each step of the weak factorization therefore leaves the coefficient of $\alpha$ unchanged, giving $m_\alpha(Z) = m_\alpha(M)$.
\end{proof}

When $Z$ is birational to a \emph{smooth} minimal model $M$, Lemma~\ref{lem:nef-canonical} immediately yields the desired lower bound $\rho_\alpha \ge 4$:

\begin{proposition}\label{prop:af5-nef}
Let $M$ be a connected smooth projective threefold with $K_M$ nef. Then $\mathsf{CF}_{\mathrm{coarse}}(M) = 1\cdot[H^\ast(M)]$, and this single coarse atom satisfies
\[
  \rho_{[H^\ast(M)]} = 2 + 2\rho(M) \ge 4,
\]
where $\rho(M) := \operatorname{rk}\mathsf{NS}(M) \ge 1$. Consequently, if a smooth projective threefold $Z$ is birational to $M$, every coarse atom $\alpha$ of $Z$ with $\nu_3(\alpha) > 0$ satisfies $\rho_\alpha \ge 4$.
\end{proposition}
\begin{proof}
By Lemma~\ref{lem:nef-canonical}, $\mathsf{CF}_{\mathrm{coarse}}(M)$ consists of the single coarse atom $[H^\ast(M)]$. By Lemma~\ref{lem:hod-invariants-are-hodge-classes},
\[
  H^\ast(M,\mathbb{Q})^{\mathsf{Hod}} = \bigoplus_{p=0}^3 \bigl(H^{2p}(M,\mathbb{Q})\cap H^{p,p}(M)\bigr).
\]
Here $H^0(M,\mathbb Q) = \mathbb Q\mathbf{1}$ and $H^6(M,\mathbb Q) = \mathbb Q P$ are one-dimensional, while $H^2(M,\mathbb{Q})\cap H^{1,1}(M) = \mathsf{NS}(M)\otimes_{\mathbb Z}\mathbb{Q}$ has dimension $\rho(M) \ge 1$ by the Lefschetz $(1,1)$-theorem and projectivity of $M$. By the Hard Lefschetz isomorphism, $H^4(M,\mathbb{Q})\cap H^{2,2}(M)$ also has dimension $\rho(M)$, so $\rho_{[H^\ast(M)]} = 2 + 2\rho(M) \ge 4$. The final statement follows from Lemma~\ref{lem:af5-birational-threefold}.
\end{proof}

 \subsection{Holomorphic three-forms and log resolutions of terminal minimal models}
    \label{sec:af5-top-form}
    
    When the minimal model $Z_0$ of $Z$ has terminal singularities, passing to a smooth projective log resolution $\pi\colon W\to Z_0$ introduces exceptional curves with $c_1(T_W)\cdot\beta > 0$, so $K_W$ is no longer nef and
    $\boldsymbol{\kappa}_b$ on $H^\ast(W,\mathbf{k})$ can have several distinct eigenvalues unlike Proposition~\ref{prop:af5-nef}. Before analyzing the resolution $\pi$, we show that on any connected smooth projective threefold
    $W$ with $h^{3,0}(W)>0$, there is a unique eigenvalue $\lambda\in\operatorname{spec}(\boldsymbol{\kappa}_b)$ whose generalized eigenspace $\mathcal{V}_{\lambda,b}$ contains $H^{3,0}(W)$, and its idempotent unit fixes the
    point class.
    
    To compare the spectral projectors of $\boldsymbol{\kappa}_b$, defined over the non-Archimedean field $\mathbf{k}$, with the Hodge subspace $H^{3,0}(W)\subset H^3(W,\mathbb C)$, fix an algebraically closed field $\Omega$
    equipped with compatible embeddings of $\mathbf{k}$ and $\mathbb C$ over $\overline{\mathbb Q}$, and set
    \[
      H^\ast(W,\Omega)
      \;:=\;
      H^\ast(W,\mathbb Q)\otimes_{\mathbb Q}\Omega
      \;\cong\;
      H^\ast(W,\mathbf{k})\otimes_{\mathbf{k}}\Omega
      \;\cong\;
      H^\ast(W,\mathbb C)\otimes_{\mathbb C}\Omega.
    \] 
All comparisons between generalized eigenspaces of $\boldsymbol{\kappa}_b$ and Hodge subspaces below are taken inside $H^\ast(W,\Omega)$.
    
    \begin{lemma}\label{lem:af5-top-form}
    Let $W$ be a connected smooth projective threefold with $h^{3,0}(W) > 0$. At any generic point $b\in\mathcal{U}_W(\mathbf{k})\subset B_W^{\mathsf{Hod}}(\mathbf{k})$, there is a unique eigenvalue
    $\lambda\in\operatorname{spec}(\boldsymbol{\kappa}_b)$ whose generalized eigenspace $\mathcal{V}_{\lambda,b}\subset H^\ast(W,\mathbf{k})$ satisfies
    $\bigl(\mathcal{V}_{\lambda,b}\otimes_{\mathbf{k}}\Omega\bigr)\cap\bigl(H^{3,0}(W)\otimes_{\mathbb C}\Omega\bigr)\neq 0$; in particular, $\mathcal{V}_{\lambda,b}\otimes_{\mathbf{k}}\Omega$ contains
    $H^{3,0}(W)\otimes_{\mathbb C}\Omega$. Its idempotent unit $e := e_{\lambda,b}\in\mathcal{V}_{\lambda,b}^{\mathsf{Hod}}$ (Lemma~\ref{lem:eigenspace-algebra}) and the point class $P\in H^6(W,\mathbb{Q})$ normalized by
    $\int_W P = 1$ satisfy
    \[
      e\star_b P = P,
    \]
    and the coarse atom $\alpha = [\mathcal{V}_{\lambda,b}]$ occurs with multiplicity $m_\alpha(W) = 1$ in $\mathsf{CF}_{\mathrm{coarse}}(W)$, with $\nu_3(\alpha) = h^{3,0}(W)$.
    \end{lemma}
    \begin{proof}
    Because $h^{3,0}(W) > 0$, $W$ is not uniruled. Fix a nonzero effective numerical class $\beta$ and an integer $n\ge1$. The stack $\overline{\mathcal M}_{0,n}(W,\beta)$ is proper and of finite type, so the image of each
    evaluation morphism $\operatorname{ev}_i$ is closed. If $\operatorname{ev}_i$ were dominant, these stable maps would yield a covering family of rational curves on $W$, contradicting the fact that $W$ is not uniruled.
    Consequently, the image of each evaluation morphism is contained in a proper closed subvariety \[   S_i\subsetneq W,   \qquad \dim S_i\le2. \] Factoring $\operatorname{ev}_i$ through $\iota_i\colon S_i\hookrightarrow W$,
    the pullback $\operatorname{ev}_i^\ast(P)$ factors through $H^6(S_i,\mathbb{Q}) = 0$ and vanishes. Likewise, for any $\sigma\in H^{3,0}(W) = F^3 H^3(W,\mathbb{C})$, the restriction $\iota_i^\ast(\sigma)$ lies in $F^3
    H^3(S_i,\mathbb{C}) = 0$ by Deligne's dimension bound on the Hodge filtration of a proper scheme of dimension at most $2$ \cite[Th\'eor\`eme~8.2.4(ii)]{AF5Deligne1974}. Hence every positive-degree ($\beta\neq 0$)
    Gromov--Witten invariant of $W$ involving $P$ or $\sigma$ vanishes. Since degree-zero ($\beta=0$) invariants with $n\ge 4$ markings also vanish by Axiom~(A3), the big quantum product of any $\sigma\in H^{3,0}(W)$ and
    $\tau\in H^{0,3}(W)$ at $b$ reduces to the classical cup product:
    \[
      \sigma\star_b\tau = \sigma\cup\tau.
    \]
    
    At $b\in\mathcal U_W(\mathbf{k})$, the spectral projectors onto the generalized eigenspaces $\mathcal{V}_{\mu,b}$ of $\boldsymbol\kappa_b$ are $\mathsf{Hod}$-equivariant. After extension to $\Omega$, they commute with the
    Hodge cocharacter and hence preserve the Hochschild-weight subspaces. Since $W$ is a threefold, the only Hodge type satisfying $p-q=3$ is $(3,0)$, so the weight-$3$ subspace is $H^{3,0}(W)\otimes_{\mathbb C}\Omega$, which
    decomposes into its intersections with the spaces $\mathcal{V}_{\mu,b}\otimes_{\mathbf{k}}\Omega$. Since $h^{3,0}(W) > 0$, some generalized eigenspace $\mathcal{V}_{\lambda,b}$ with idempotent unit $e := e_{\lambda,b}$
    contains a nonzero vector $\sigma\in e\star_b\bigl(H^{3,0}(W)\otimes_{\mathbb C}\Omega\bigr)$ ($e\star_b\sigma = \sigma$). By the Hodge--Riemann bilinear relations on $H^{3,0}(W)$, there exists $\tau\in
    H^{0,3}(W)\otimes_{\mathbb C}\Omega$ such that $\sigma\cup\tau = cP$ with $c\in\Omega^\times$. Associativity of $\star_b$ then gives
    \[
      c(e\star_b P) = e\star_b(cP) = e\star_b(\sigma\cup\tau) = e\star_b(\sigma\star_b\tau) = (e\star_b\sigma)\star_b\tau = \sigma\star_b\tau = cP,
    \]
    whence $e\star_b P = P$. For the idempotent unit $e' := e_{\mu,b}$ of any other eigenvalue $\mu\neq\lambda$ at $b$, orthogonality $e'\star_b e = 0$ (Lemma~\ref{lem:eigenspace-algebra}) implies $e'\star_b P = (e'\star_b
    e)\star_b P = 0$, so $\mathcal{V}_{\mu,b}\otimes_{\mathbf{k}}\Omega$ contains no nonzero element of $H^{3,0}(W)\otimes_{\mathbb C}\Omega$. Thus $H^{3,0}(W)\otimes_{\mathbb
    C}\Omega\subset\mathcal{V}_{\lambda,b}\otimes_{\mathbf{k}}\Omega = e\star_b H^\ast(W,\Omega)$, and $\alpha = [\mathcal{V}_{\lambda,b}]$ occurs with multiplicity $1$ in $\mathsf{CF}_{\mathrm{coarse}}(W)$ and satisfies
    $\nu_3(\alpha) = h^{3,0}(W)$.
    \end{proof}

Now let $Z_0$ be a projective threefold with terminal singularities and $K_{Z_0}$ nef, and let $\pi\colon W\to Z_0$ be a projective log resolution that is an isomorphism over the smooth locus $Z_0^{\mathrm{sm}}$ with simple normal-crossings exceptional divisor $E = \bigcup_{i=1}^s E_i$. Because terminal threefold singularities are isolated \cite[Corollary~5.18]{AF5KollarMori1998}, $\pi(E)\subset Z_0$ is a finite set of points, and the canonical bundle of $W$ satisfies
\[
  K_W = \pi^\ast K_{Z_0} + \sum_{i=1}^s a_i E_i \qquad (a_i\in\mathbb Q_{>0}).
\]
We next use the symplectic formulation of Gromov--Witten invariants. For each effective class $\beta$ with $c_1(T_W)\cdot\beta>0$, we choose a generic compatible almost complex structure which agrees with the integrable one along $E$. We show that all genus-zero stable maps of class $\beta$ for this almost complex structure have image in $E$. Deformation invariance and the algebraic--symplectic comparison then give the required vanishing of Gromov--Witten invariants with insertions pulled back from $Z_0$.

\begin{lemma}\label{lem:af5-exceptional-support}
Let $Z_0$ be a projective terminal threefold with $K_{Z_0}$ nef, and let $\pi\colon W\to Z_0$ be a projective log resolution that is an isomorphism over $Z_0^{\mathrm{sm}}$. For an ample Cartier divisor $A$ on $Z_0$, set $D := \pi^\ast c_1(A)\in H^2(W,\mathbb{Q})$. Then, for every nonzero effective curve class $\beta\in\mathsf{NE}(W,\mathbb{Z})$ satisfying $c_1(T_W)\cdot\beta > 0$ and any classes $\gamma_1,\ldots,\gamma_n\in H^\ast(W,\mathbb{Q})$, one has
\[
  \bigl\langle D^{\cup j},\gamma_1,\ldots,\gamma_n \bigr\rangle^W_{n+1,\beta} = 0 \qquad (1\le j\le 3).
\]
\end{lemma}
\begin{proof}
If $Z_0$ is smooth, then $\pi$ is an isomorphism; since $K_{Z_0}$ is nef, no effective class $\beta$ satisfies $c_1(T_W)\cdot\beta>0$ and the statement is vacuous. Assume therefore that $Z_0$ is singular, and let $E=\bigcup_{i=1}^s E_i$ be the simple normal-crossing exceptional divisor. Because $Z_0$ has terminal singularities, $K_W = \pi^* K_{Z_0} + \sum_{i=1}^s a_i E_i$ with rational discrepancies $a_i > 0$, giving the cohomology identity
\begin{equation}\label{eq:af5-discrepancy}
  c_1(T_W) = -k_0 - \sum_{i=1}^s a_i [E_i],
  \qquad
  k_0 := \pi^* c_1(K_{Z_0}),
\end{equation}
where $k_0$ is nef.

Fix a nonzero effective numerical curve class $\beta$ with $c_1(T_W)\cdot\beta>0$. Choose a K\"ahler form $\omega$ on $W$ representing the first Chern class of an ample line bundle and set $L:= [\omega]\cdot\beta > 0$. In the symplectic argument below, we work with any integral homology class $A_\beta\in H_2(W,\mathbb Z)$ represented by algebraic curves of numerical class $\beta$; in particular, $[\omega]\cdot A_\beta = L$ and $c_1(T_W)\cdot A_\beta = c_1(T_W)\cdot\beta$. Pick $\varepsilon > 0$ so small that $\varepsilon L < \min\{1,a_1,\ldots,a_s\}$. Since $k_0$ is nef, the class $k_0+\varepsilon[\omega]$ is K\"ahler and is represented by a K\"ahler form $\theta_\varepsilon$. Letting $J_0$ denote the integrable complex structure on $W$ and $U:= W\setminus E$, consider the space of $\omega$-compatible almost complex structures that agree with $J_0$ on $E$ and are tamed by $\theta_\varepsilon$. This space contains $J_0$, taming is an open condition, and perturbations supported in $U$ keep every component $E_i$ $J$-holomorphic; by localized generic transversality \cite[Theorem~4.8 and Corollary~4.10]{AF5Wendl2014}, we may pick such a $J$ for which every simple $J$-holomorphic sphere with an injective point in $U$ is Fredholm regular.

Let $u\colon\mathbb P^1\to W$ be any nonconstant $J$-holomorphic sphere of $\omega$-energy at most $L$ whose image is not contained in $E$. Because each $E_i$ is a $J$-holomorphic hypersurface, positivity of intersections \cite[Theorem~2.88]{AF5Wendl2014} gives $E_i\cdot[u]\ge 0$ for all $i$, with $E_i\cdot[u]\ge 1$ for some $i$ whenever $u(\mathbb P^1)$ meets $E$. Moreover, $\theta_\varepsilon$-taming gives $0 < \int_{\mathbb P^1} u^*\theta_\varepsilon = k_0\cdot[u] + \varepsilon[\omega]\cdot[u] \le k_0\cdot[u] + \varepsilon L$, whence $-k_0\cdot[u] < \varepsilon L$. Substituting into~\eqref{eq:af5-discrepancy} yields
\[
  c_1(T_W)\cdot[u] < \varepsilon L - \sum_{i=1}^s a_i (E_i\cdot[u]).
\]
By integrality of $c_1(T_W)\cdot[u]$ and our choice of $\varepsilon$, we obtain $c_1(T_W)\cdot[u]\le 0$ if $u(\mathbb P^1)\cap E=\emptyset$, and $c_1(T_W)\cdot[u]\le -1$ if $u(\mathbb P^1)$ meets $E$. If $u$ is simple, then it has an injective point in $U$ and is therefore Fredholm regular; in complex dimension three its unparametrized Fredholm index is $\operatorname{ind}(u) = 2c_1(T_W)\cdot[u]\ge 0$, forcing $u(\mathbb P^1)\cap E=\emptyset$ and $c_1(T_W)\cdot[u]=0$. Because any multiple cover factors through a simple $J$-holomorphic sphere (scaling both energy and $c_1(T_W)$-degree by the covering degree), the same conclusion holds for every nonconstant $J$-holomorphic sphere of energy at most $L$ not contained in $E$.

Now let $f\colon C\to W$ be any connected genus-zero stable $J$-holomorphic map with $f_*[C]=A_\beta$. If $f$ had both a nonconstant component mapped into $E$ and one not mapped into $E$, a path in the dual graph joining them (with contracted components mapping to points) would force a nonconstant component outside $E$ to intersect $E$, contradicting the preceding paragraph. On the other hand, if all nonconstant components were disjoint from $E$, then $c_1(T_W)\cdot\beta$ would vanish, contradicting $c_1(T_W)\cdot\beta>0$. Hence every stable $J$-holomorphic map in $\overline{\mathcal M}_{0,n+1}(W,J,A_\beta)$ has image inside $E$.

Finally, choose a closed neighborhood $N\supset E$ in $W$ that contains $E$ in its interior and deformation-retracts onto $E$. Since $\pi|_E$ factors through the finite set $\pi(E)$, the pullback $D=\pi^*c_1(A)$ vanishes in $H^2(E,\mathbb Q)\cong H^2(N,\mathbb Q)$. Because the first evaluation map on $\overline{\mathcal M}_{0,n+1}(W, J, A_\beta)$ factors through $E$, its pullback $\mathrm{ev}_1^*(D^{\cup j})$ vanishes in rational cohomology for every $1\le j\le 3$, so pairing against the symplectic virtual fundamental class gives zero; equivalently, in a virtual perturbation construction, representing $D$ by a closed $2$-form vanishing on $N$ ensures that $\mathrm{ev}_1$ remains in $N$ under sufficiently small perturbations and the pullback vanishes identically. Applying the algebraic--symplectic comparison theorem \cite{AF5Siebert1999} to each integral homology class $A_\beta$ contributing to the numerical class $\beta$ and summing the resulting vanishings gives $\langle D^{\cup j},\gamma_1,\ldots,\gamma_n\rangle^W_{n+1,\beta}=0$ for $1\le j\le 3$.
\end{proof}

\begin{theorem}\label{thm:af5-threefold-bound}
Let $Z$ be a connected smooth projective complex threefold. Every coarse Hodge atom $\alpha$ of $Z$ with $\nu_3(\alpha) > 0$ satisfies
\[
  \rho_\alpha \ge 4.
\]
\end{theorem}
\begin{proof}
Since $\nu_3(\alpha) > 0$, we have $h^{3,0}(Z) \ge \nu_3(\alpha) > 0$, so $K_Z$ is effective and hence pseudo-effective; the three-dimensional minimal model program \cite{AF5KollarMori1998} produces a projective $\mathbb Q$-factorial terminal minimal model $Z_0$ birational to $Z$ with $K_{Z_0}$ nef. If $Z_0$ is smooth, Proposition~\ref{prop:af5-nef} gives $\rho_\alpha\ge 4$. Otherwise, let $\pi\colon W\to Z_0$ be a projective log resolution that is an isomorphism over $Z_0^{\mathrm{sm}}$. By Lemma~\ref{lem:af5-birational-threefold}, $m_\alpha(W) = m_\alpha(Z) > 0$, and by Lemma~\ref{lem:af5-top-form}, at any generic point $b\in\mathcal U_W(\mathbf{k})\subset B_W^{\mathsf{Hod}}(\mathbf{k})$ there is a unique generalized eigenspace $E_\alpha := \mathcal{V}_{\lambda,b} = e\star_b H^\ast(W,\mathbf{k})$ of $\boldsymbol\kappa_b$ representing $\alpha$, whose $\mathsf{Hod}$-invariant idempotent unit $e$ satisfies
\begin{equation}\label{eq:af5-point-projector-identity}
  e\star_b P = P, \qquad \int_W P = 1.
\end{equation}

Let $A$ be an ample Cartier divisor on $Z_0$ and set $D := \pi^\ast c_1(A)\in H^2(W,\mathbb Q)$ and $C_i := D^{\cup i}$ ($0\le i\le 3$, with $C_0=\mathbf{1}$). Since $\pi$ is birational and $H^6(W,\mathbb Q)=\mathbb Q P$, the projection formula gives $\delta := \int_W D^{\cup 3} = A^3 > 0$, so
\begin{equation}\label{eq:af5-positive-top-class}
  C_3 = D^{\cup 3} = \delta P \neq 0.
\end{equation}

We claim that at $b\in\mathcal U_W(\mathbf{k})$, the quantum products of the classes $C_i$ satisfy
\begin{equation}\label{eq:af5-complementary-products}
  C_i\star_b C_j = 0 \quad (i+j > 3), \qquad
  C_i\star_b C_j = \delta P \quad (i+j = 3),
  \qquad (0\le i,j\le 3).
\end{equation}
To verify~\eqref{eq:af5-complementary-products}, consider any correlator $\langle C_i,C_j,e_\mu,\gamma_1,\dots,\gamma_s\rangle^W_{3+s,\beta}$ contributing to the coefficient of a dual basis element $e^\mu$ in $C_i\star_b C_j$ at $b\in B_W^{\mathsf{Hod}}(\mathbf{k})$ for $i+j\ge 3$. By the Fundamental Class Axiom~(A4) and the vanishing of odd coordinates on $B_W^{\mathsf{Hod}}$, each base insertion $\gamma_\ell$ has even degree $\deg\gamma_\ell = 2b_\ell$ with $b_\ell\ge 1$, and by the dimensional constraint~\eqref{eq:dimensional-constraint} on the threefold $W$, the output class $e^\mu$ has complex codimension $\frac{1}{2}\deg(e^\mu)$ equal to
\begin{equation}\label{eq:af5-product-codim}
  i + j - c_1(T_W)\cdot\beta + \sum_{\ell=1}^s (b_\ell - 1).
\end{equation}
Since $i+j\ge 3$ and $0\le i,j\le 3$, at least one of $i,j$ lies in $\{1,2,3\}$. If $\beta\neq 0$ and $c_1(T_W)\cdot\beta > 0$, the correlator vanishes by Lemma~\ref{lem:af5-exceptional-support}. If instead $c_1(T_W)\cdot\beta \le 0$, then since $b_\ell\ge 1$, the output codimension~\eqref{eq:af5-product-codim} is at least $i+j$: for $i+j > 3$, this exceeds $\dim_{\mathbb C}W = 3$ so the term vanishes for dimension reasons; for $i+j = 3$, the output codimension can be at most $3$ only if it equals $3$, meaning $e^\mu\in H^6(W)$ and $e_\mu\in H^0(W) = \mathbb Q\mathbf{1}$, which vanishes by Axiom~(A4) whenever $\beta\neq 0$ or $s\ge 1$. Only the classical $(s=0,\beta=0)$ term $C_i\cup C_j = D^{\cup(i+j)}$ survives, proving~\eqref{eq:af5-complementary-products}.

Now project $C_0,C_1,C_2,C_3\in H^\ast(W,\mathbb Q)^{\mathsf{Hod}}$ onto $E_\alpha^{\mathsf{Hod}}$ via $v\mapsto e\star_b v$: using~\eqref{eq:af5-point-projector-identity} and~\eqref{eq:af5-positive-top-class}, we obtain the four $\mathsf{Hod}$-invariant vectors
\begin{equation}\label{eq:af5-four-projected-classes}
  e\star_b C_0 = e, \qquad
  e\star_b C_1 = e\star_b D, \qquad
  e\star_b C_2 = e\star_b D^{\cup 2}, \qquad
  e\star_b C_3 = e\star_b(\delta P) = \delta P
\end{equation}
in $E_\alpha^{\mathsf{Hod}}$. Suppose $a_0,a_1,a_2,a_3\in\mathbf{k}$ satisfy
\[
  a_0 e + a_1(e\star_b C_1) + a_2(e\star_b C_2) + a_3\delta P = 0.
\]
Quantum-multiplying by $C_3$ and applying~\eqref{eq:af5-point-projector-identity} and~\eqref{eq:af5-complementary-products} annihilates the last three terms ($C_1\star_b C_3 = C_2\star_b C_3 = P\star_b C_3 = 0$) and leaves $a_0(e\star_b C_3) = a_0\delta P = 0$, so $a_0 = 0$. Quantum-multiplying the remaining relation successively by $C_2$ and $C_1$ similarly yields $a_1\delta P = 0$ ($a_1=0$) and $a_2\delta P = 0$ ($a_2=0$), leaving $a_3\delta P = 0$ ($a_3=0$). Hence the four vectors in~\eqref{eq:af5-four-projected-classes} are linearly independent in $E_\alpha^{\mathsf{Hod}}$, so $\rho_\alpha = \dim_{\mathbf{k}} E_\alpha^{\mathsf{Hod}} \ge 4$.
\end{proof}

\begin{remark}
We work with an ordinary projective log resolution of $Z_0$ because $Z_0$ admits no nontrivial projective crepant resolution: terminality forces every exceptional divisor over $Z_0$ to have strictly positive discrepancy. At the same time, $\mathbb Q$-factoriality rules out nontrivial projective small resolutions.
\end{remark}

Combining Lemma~\ref{lem:af5-bearing-center} and Theorem~\ref{thm:af5-threefold-bound} yields our general fivefold irrationality criterion:

\begin{theorem}\label{thm:af5-general-obstruction}
Let $X$ be a connected smooth complex projective fivefold whose coarse chemical formula $\mathsf{CF}_{\mathrm{coarse}}(X)$ contains a coarse Hodge atom $\alpha$ satisfying
\[
  \nu_3(\alpha) > 0 \qquad\text{and}\qquad \rho_\alpha \le 3.
\]
Then $X$ is irrational.
\end{theorem}
\begin{proof}
If $X$ were rational, Lemma~\ref{lem:af5-bearing-center} would produce a connected smooth projective threefold blowup center $Z$ with $m_\alpha(Z) > 0$, contradicting $\rho_\alpha \ge 4$ from Theorem~\ref{thm:af5-threefold-bound}.
\end{proof}

\section{The quadric--cubic fivefold}
\label{sec:af5-quadric-cubic}

We apply Theorem~\ref{thm:af5-general-obstruction} to the smooth complete intersection $X = X_{2,3}\subset\mathbb{P}^7$ of a quadric and a cubic hypersurface. Let $h := c_1(\mathcal{O}_X(1))\in H^2(X,\mathbb Z)$ denote the hyperplane class. By the adjunction formula, $K_X = \mathcal{O}_X(-3)$, so $X$ is a Fano fivefold of index $3$ and degree $\int_X h^{\cup 5} = 6$, with $c_1(T_X) = 3h$. By the Lefschetz hyperplane theorem and Poincar\'e duality,
\[
  H^{\mathrm{even}}(X,\mathbb{Q}) = \langle\mathbf{1},h,h^{\cup 2},h^{\cup 3},h^{\cup 4},h^{\cup 5}\rangle_{\mathbb Q}, \qquad H^{\mathrm{odd}}(X,\mathbb{Q}) = H^5(X,\mathbb{Q}),
\]
so $H^\ast(X,\mathbb{Q})^{\mathsf{Hod}} = H^{\mathrm{even}}(X,\mathbb{Q})$ has dimension $N = 6$. From the normal bundle sequence, the total Chern class of $X$ is
\[
  c(T_X) = \frac{(1+h)^8}{(1+2h)(1+3h)} = 1 + 3h + 7h^{\cup 2} + 3h^{\cup 3} + 13h^{\cup 4} - 27h^{\cup 5},
\]
so $\chi_{\mathrm{top}}(X) = \int_X c_5(T_X) = -27\cdot 6 = -162$ and $b_5(X) = 6 - \chi_{\mathrm{top}}(X) = 168$. The middle Hodge numbers of $X$ are \cite[\S5.4]{AF5FaveroIlievKatzarkov2014}
\begin{equation}\label{eq:af5-hodge}
  h^{5,0} = h^{0,5} = 0, \qquad
  h^{4,1} = h^{1,4} = 1, \qquad
  h^{3,2} = h^{2,3} = 83,
\end{equation}
giving total dimension $\dim_{\mathbb Q} H^\ast(X,\mathbb Q) = 6 + 168 = 174$ and total Hodge polynomial
\begin{equation}\label{eq:af5-total-polynomial}
  P_X(t) = t^3 + 83t + 6 + 83t^{-1} + t^{-3}.
\end{equation}

Let $b_0\in B_{X,\mathrm{small}}(\mathbf{k})\subset B_X^{\mathsf{Hod}}(\mathbf{k})$ be a small-quantum point with $0 < |q|_{\mathbf{k}} < 1$ (where $q$ has cohomological degree $2c_1(T_X)\cdot[\ell] = 6$). Writing $x := h$ and denoting by $x^j$ the $j$-th small quantum power at $b_0$ (to distinguish it from the classical cup power $h^{\cup j}$), Beauville's theorem gives the complete structure of $QH^\ast_{\mathrm{small}}(X)$ at $b_0$:

\begin{proposition}[{\cite[Theorem and \S4]{AF5Beauville1995}}]\label{prop:af5-small-algebra}
For any smooth $(2,3)$ complete intersection $X\subset\mathbb{P}^7$, the even small quantum cohomology ring at $b_0$ ($q\neq 0$) is
\begin{equation}\label{eq:af5-ring}
  QH^{\mathrm{even}}_{\mathrm{small}}(X) \;\cong\; \mathbf{k}[x]/\bigl(x^6 - 108q\,x^3\bigr), \qquad x = h.
\end{equation}
Moreover, on the $168$-dimensional odd cohomology $V := H^5(X,\mathbf{k})$,
\begin{equation}\label{eq:af5-primitive-product}
  x\star_{b_0} V = 0, \qquad
  v\star_{b_0} w = \frac{\langle v,w\rangle}{6} \bigl(x^5 - 108q\,x^2\bigr) \quad (v,w\in V),
\end{equation}
where $\langle v,w\rangle = \int_X v\cup w$ is the alternating Poincar\'e pairing on $H^5(X,\mathbf{k})$.
\end{proposition}
\begin{proof}
For a complete intersection of degrees $(d_1,\dots,d_r)$ in $\mathbb P^N$ satisfying $\dim_{\mathbb C} X = N-r \ge 2\sum_{i=1}^r(d_i-1)-1$ (which holds with equality $5 = 2(1+2)-1$ for $(d_1,d_2)=(2,3)$ in $\mathbb P^7$), Beauville \cite{AF5Beauville1995} proves that $x^{\dim X + 1} = \bigl(\prod_{i=1}^r d_i^{d_i}\bigr)q\,x^{\dim X + 1 - r_X}$. With $r_X = 3$ and $2^2\cdot 3^3 = 108$, this gives $x^6 = 108q\,x^3$, and since positive-degree curve classes lower cohomological degree by $6d$, the quantum powers $(\mathbf1,x,\ldots,x^5)$ and the classical cup powers $(\mathbf1,h,\ldots,h^{\cup5})$ are related by a triangular change-of-basis matrix with diagonal entries equal to one, proving~\eqref{eq:af5-ring}. For $v\in H^5(X,\mathbf{k})$, the degree-$d$ contribution to $x\star_{b_0} v$ lies in $H^{7-6d}(X)$, which vanishes for all $d\ge 0$ since $H^7(X) = H^1(X) = 0$, while the formula for $v\star_{b_0} w$ is given by \cite[Theorem and \S4]{AF5Beauville1995}.
\end{proof}

At $b_0$, $\mathsf{Eu}_{b_0} = c_1(T_X) = 3x$, so $\boldsymbol{\kappa}_{b_0} = (3x\star_{b_0}\cdot)$. Using $3x\star_{b_0} x^5 = 3x^6 = 324q\,x^3$, the matrix of $\boldsymbol{\kappa}_{b_0}$ on $H^{\mathrm{even}}(X,\mathbf{k})$ in the basis $(\mathbf{1},x,x^2,x^3,x^4,x^5)$ is
\begin{equation}\label{eq:af5-matrix}
  K_{\mathrm{even}} =
  \begin{pmatrix}
  0 & 0 & 0 & 0 & 0 & 0\\
  3 & 0 & 0 & 0 & 0 & 0\\
  0 & 3 & 0 & 0 & 0 & 0\\
  0 & 0 & 3 & 0 & 0 & 324q\\
  0 & 0 & 0 & 3 & 0 & 0\\
  0 & 0 & 0 & 0 & 3 & 0
  \end{pmatrix}.
\end{equation}
Since $\boldsymbol{\kappa}_{b_0}$ annihilates the $168$-dimensional space $V = H^5(X,\mathbf{k})$ by~\eqref{eq:af5-primitive-product}, the characteristic polynomials on $H^{\mathrm{even}}(X,\mathbf{k})$ and on $H^\ast(X,\mathbf{k})$ are
\begin{equation}\label{eq:af5-characteristic}
  \det(\lambda\,\operatorname{id} - K_{\mathrm{even}}) = \lambda^3(\lambda^3 - 2916q), \qquad
  \det(\lambda\,\operatorname{id} - \boldsymbol{\kappa}_{b_0}) = \lambda^{171}(\lambda^3 - 2916q).
\end{equation}
In $QH^{\mathrm{even}}_{\mathrm{small}}(X)$, the orthogonal idempotents
\[
  e_0 := \mathbf{1} - \frac{x^3}{108q}, \qquad e_\ast := \frac{x^3}{108q}
\]
split $QH^{\mathrm{even}}_{\mathrm{small}}(X)$ into the generalized $0$-eigenspace ideal $\langle e_0,\, x\star_{b_0} e_0,\, x^2\star_{b_0} e_0\rangle$ (a single Jordan block of size $3$ for $\boldsymbol\kappa_{b_0}$, since $x^3\star_{b_0} e_0 = 0$) and the semisimple ideal $e_\ast\star_{b_0} QH^{\mathrm{even}}_{\mathrm{small}}(X)\cong\mathbf{k}[x]/(x^3-108q)$ corresponding to the three simple nonzero roots of $\lambda^3 = 2916q$. Because $x\star_{b_0} V = 0$, $e_0$ acts as the identity on $V$, so the full $171$-dimensional generalized $0$-eigenspace of $\boldsymbol{\kappa}_{b_0}$ is
\begin{equation}\label{eq:af5-zero-space}
  E_0 = \langle e_0,\,x\star_{b_0} e_0,\,x^2\star_{b_0} e_0\rangle \oplus V,
\end{equation}
with invariants
\begin{equation}\label{eq:af5-zero-invariants}
  \dim_{\mathbf{k}} E_0^{\mathsf{Hod}} = 3, \qquad
  P_{E_0}(t) = t^3 + 83t + 3 + 83t^{-1} + t^{-3}.
\end{equation}

\begin{proposition}\label{prop:af5-generic-atom}
For every smooth $(2,3)$ complete intersection $X = X_{2,3}\subset\mathbb{P}^7$, there is a unique coarse Hodge atom $\alpha_X$ with a nonzero odd part, and the coarse chemical formula of $X$ is
\[
  \mathsf{CF}_{\mathrm{coarse}}(X) = \alpha_X + 3[\mathrm{pt}],
\]
where $E^{\alpha_X}\otimes_{\overline{\mathbb Q}}\mathbf{k} \cong \bigl(H^5(X,\mathbb Q)\otimes_{\mathbb Q}\mathbf{k}\bigr)\oplus\mathbf{k}^3$ has invariants
\[
  \rho_{\alpha_X} = 3, \qquad
  \nu_3(\alpha_X) = 1, \qquad
  P_{\alpha_X}(t) = t^3 + 83t + 3 + 83t^{-1} + t^{-3}.
\]
\end{proposition}
\begin{proof}
At $b_0$, the operator $K_{b_0}^- = -\boldsymbol{\kappa}_{b_0}|_{H^{\mathrm{even}}(X,\mathbf{k})} = -(3x\star_{b_0}\cdot)$ applied to $\mathbf{1}$ generates the Krylov vectors $(\mathbf{1}, -3x, 3^2 x^2, -3^3 x^3, 3^4 x^4, -3^5 x^5)$, whose determinant in the basis $(\mathbf{1},x,x^2,x^3,x^4,x^5)$ (and hence in the classical basis $(\mathbf{1},h,\dots,h^{\cup 5})$) is $\Delta_{\mathrm{cyc}}(b_0) = -3^{15}\neq 0$. By Corollary~\ref{cor:small-point-generic-cyclicity}, $b_0\in\mathcal U_X$, so the eigenvalue clusters remain distinct and unsplit near $b_0$ on $B_X^{\mathsf{Hod}}$. Thus $E_0$ defines a single generic coarse atom $\alpha_X$ with invariants given by~\eqref{eq:af5-zero-invariants}, while the three simple nonzero eigenvalues contribute $3[\mathrm{pt}]$.
\end{proof}

\begin{theorem}\label{thm:af5-final}
Every smooth complete intersection $X\subset\mathbb{P}^7$ of a quadric and a cubic hypersurface is irrational over $\mathbb{C}$.
\end{theorem}
\begin{proof}
By Proposition~\ref{prop:af5-generic-atom}, $\mathsf{CF}_{\mathrm{coarse}}(X)$ contains the coarse atom $\alpha_X$ satisfying $\nu_3(\alpha_X) = 1 > 0$ and $\rho_{\alpha_X} = 3$. By Theorem~\ref{thm:af5-general-obstruction}, $X$ is irrational.
\end{proof}

\ 

Iliev and Manivel's short list \cite[\S3.1]{IlievManivel2015} of smooth weighted complete intersections of Calabi--Yau Hodge type in dimension at least four consists of smooth cubic sevenfolds in $\mathbb P^8$, smooth quartic double fivefolds, and smooth $(2,3)$ complete intersections in $\mathbb P^7$ (cubic sections of the quadric $Q^6$). Applying Theorem~\ref{thm:af5-general-obstruction} via toric localization on projective bundles, Brockhof, Galindo, Katzarkov, and Muniz Martins \cite[Theorems~5.6 and~5.8]{BrockhofGalindoKatzarkovMartins2026} proved the irrationality of every smooth quartic double fivefold (establishing \cite[Conjecture~1.2]{ChengPerryZhao2025}, since Hochschild homology rules out an equivalence between the Kuznetsov component $\operatorname{Ku}(X)$, the residual category of the natural exceptional collection of line bundles (Section~\ref{ss:sod-orlov}), and $D^b(W)$ for any smooth projective variety $W$) and of every smooth quartic fivefold in $\mathbb P^6$ (Example~\ref{ex:prac-quartic-fivefold}; compare \cite{PavicSchreieder2023}).

\chapter{Equivariant and Chen--Ruan atoms}
\label{chap:cr-atoms}

When a finite group $G$ acts regularly on a smooth complex projective variety $X$, the action need not be \emph{linearizable} even when $X$ is rational over $\mathbb C$. That is, there may exist no $G$-equivariant birational map $X\dashrightarrow\mathbb P(V)$ for any linear representation $V$ of $G$. Even more drastically, there could be linear actions on projective space which fail to be $G$-birationally equivalent. Understanding the criteria for non-$G$-equivariant birationality lies in the field of $G$-equivariant birational geometry. It has been approached in the literature by diverse methods, of which we provide a non-exhaustive list:
\begin{itemize}
    \item[(a)] It can be studied via finite subgroups of Cremona groups, minimal surfaces, conic bundles, and cohomological invariants \cite{demazure1970sous, Reichstein2002, Dolgachev2009} (see also \cite{FedorBogomolov2013,blanc2017algebraic,kraft2018}).
    \item[(b)] In higher dimensions, it can be approached via specialization and Burnside group invariants. Specifically, Kontsevich, Pestun, and Tschinkel \cite{kontsevich2021equivariant} introduced birational symbol groups $\mathcal B_n(G)$, and Kresch and Tschinkel (partly jointly with Hassett) developed equivariant Burnside groups $\mathrm{Burn}_n(G)$ and orbifold birational invariants for Deligne--Mumford stacks \cite{HassettTschinkel2021Equivariant,kresch2022burnside,kresch2023birational} (see also \cite{Kresch-Tschinke-Structure-and-Operations, Tschinkel2024,cheltsov2024equivariant}).
\end{itemize}

This chapter has two main goals.

First, we develop the Hodge-atomic approach to equivariant birational geometry in two stages, following \cite{cavenaghi2026atomsmeetsymbols}. We start by replacing the Hodge group $\mathsf{Hod}$ with $G\times\mathsf{Hod}$ (where $G$ is a finite subgroup of the automorphism group) on the ordinary cohomology $H^*(X,\mathbb Q)$, and restrict the A-model base $B_X$ to its simultaneous fixed locus $B_X^{G\times\mathsf{Hod}}$; this yields the notion of \emph{$G$-equivariant Hodge atoms}. The construction is compatible with the blowup formula. It yields equivariant chemical formulas that satisfy additive blowup relations. As applications, we explain how to obstruct non-linearizable actions on rational surfaces and threefolds, as well as $\mathbb Z/2$-rationality on symmetric Verra fourfolds.

Second, because the cohomology $H^*(X,\mathbb Q)$ does not remember the twisted fixed-locus strata $X^g$ ($g\neq 1$) or the normal-bundle eigenvalues of $g$, we pass to the smooth Deligne--Mumford quotient stack $\mathcal X = [X/G]$ and its genus-zero orbifold Gromov--Witten theory \cite{ChenRuan2002OrbifoldGW, Chen2004, AGV2008}. We then recall the construction of the quantum Chen--Ruan cohomology from twisted stable maps, and explain how \emph{Chen--Ruan Hodge atoms} of $[X/G]$ are defined conditionally on an orbifold counterpart of Iritani's blowup isomorphism (non-Archimedean convergence near the untwisted locus being elementary, Lemma~\ref{lem:orbifold-analyticity}). Then we explain how this proposed construction enriches the set of $G$-equivariant Hodge atoms. We conclude by proposing an enhancement for Chen--Ruan atoms by considering a poset of normal subgroup pairs $(H_1\triangleleft H_2\le G)$.

\subsection*{Organization of the chapter}
\begin{itemize}
  \item \textbf{Section~\ref{sec:g-hodge-atoms}} constructs the simultaneous fixed locus $B_X^{G\times\mathsf{Hod}}$, defines coarse and spectral $G$-equivariant Hodge atoms with invariants $(\rho_\alpha,\rho_\alpha^G,P_\alpha(t))$, and proves the unconditional $G$-equivariant blowup, projective-bundle, and disjoint-union formulas.

  \item \textbf{Section~\ref{sec:equivariant-linearizability}} introduces the dimension filtration on $\mathsf{HAtoms}^G$, classifies $G$-atoms in dimensions at most one, proves non-linearizability for a smooth $(1,1,1,1)$-hypersurface in $(\mathbb P^1)^4$ and for cubic surfaces, and combines $G$-atoms with monodromy and fixed-curve invariants.

  \item \textbf{Section~\ref{sec:g-verra}} studies smooth symmetric Verra fourfolds $X\to\mathbb P^2\times\mathbb P^2$ equipped with the factor-swapping involution $\sigma$, proving after Fay \cite{fay2026equivariantverra} that a very general symmetric Verra fourfold is not $\mathbb Z/2$-birational to $\mathbb P^4$ with any regular involution.

  \item \textbf{Section~\ref{sec:framework}} introduces global quotient orbifolds $\mathcal X=[X/G]$, inertia stacks, and the Chen--Ruan age grading, culminating in the construction of quantum Chen--Ruan cohomology.

  \item \textbf{Section~\ref{sec:invariants}} formulates conditional Chen--Ruan Hodge atoms and the orbifold blowup conjectures of \cite{cavenaghi2026atomsmeetsymbols}. We then explain how this enhances the criteria for obstructions to linearizability, and conclude with nested inertia bases indexed by pairs of normal subgroups.
\end{itemize}

\section{\texorpdfstring{$G$}{G}-equivariant Hodge atoms}
\label{sec:g-hodge-atoms}

Throughout this section, $G$ denotes a finite group acting regularly on a smooth complex projective variety $X$. Because $G$ acts on $X$ by algebraic automorphisms, its pullback action on $H^*(X,\mathbb Q)$ preserves the cohomological grading, the rational Hodge structure, and the Poincar\'{e} pairing $\eta_X$, and therefore commutes with the action of the Hodge group $\mathsf{Hod}$. By the functoriality of Gromov--Witten invariants under automorphisms (Section~\ref{sec:GW-properties}), $G$ also preserves the effective curve monoid $\mathsf{NE}(X,\mathbb Z)$ and the genus-zero Gromov--Witten potential $\Phi_X$.

To ensure that $G$ acts by analytic automorphisms on the Berkovich A-model base $B_X$ of Definition~\ref{def:A-manifold}, we refine the $\mathsf{Hod}$-stable splitting~\eqref{eq:Hod-splitting-W}. Using the semisimplicity of finite-dimensional representations of the pro-reductive group $G\times\mathsf{Hod}$, we choose the complement $\mathcal W$ in
\[
  H^*(X,\mathbb Q) = \bigl(\mathsf{NS}(X)\otimes_{\mathbb Z}\mathbb Q\bigr)\oplus \mathcal W
\]
to be invariant under $G\times\mathsf{Hod}$. Since $G$ is finite and acts on $\mathcal W$ via matrices with rational entries, all matrix entries of $g\in G$ and $g^{-1}$ have non-Archimedean absolute value at most $1$ in $\mathbf{k}$ and therefore preserve the open unit polydisk $\mathbb D\subset U_2$ by Lemma~\ref{lem:polydisc-preservation}. Likewise, the integral action of $G$ on $\mathsf{NS}(X)$ preserves the ample cone $\operatorname{Amp}(X)\subset\mathsf{NS}(X)_{\mathbb R}$ and induces an action of $G$ by analytic automorphisms on the tube domain $U_1\subset(\mathbb G_{m,\mathbf{k}}^{\mathrm{an}})^\rho$.

Let $B_X^G\subset B_X$ denote the closed analytic fixed-point locus of the $G$-action on $B_X$. We work over the simultaneous invariant locus
\[
  B_X^{G\times\mathsf{Hod}} := B_X^G \cap B_X^{\mathsf{Hod}},
\]
which is a purely even, smooth, closed analytic subspace of $B_X^{\mathsf{Hod}}$. Notice that the corresponding small-quantum locus $U_1^G = B_{X,\mathrm{small}}^G$ is nonempty. Indeed, averaging any ample divisor over $G$ yields a $G$-invariant ample class in $\operatorname{Amp}(X)^G := \operatorname{Amp}(X)\cap\mathsf{NS}(X)_{\mathbb R}^G$. Because the $G$-invariant ample cone $\operatorname{Amp}(X)^G$ is convex and hence connected, the points $b\in U_1^G(\mathbf{k})$ with $q^\beta(b) = T^{\langle\beta,\omega\rangle}$ for $\omega\in\operatorname{Amp}(X)^G\cap\mathsf{NS}(X)_{\mathbb Q}$ and vanishing additive coordinates $t_a=0$ single out a distinguished connected component $C_X \subset B_X^{G\times\mathsf{Hod}}$.\footnote{On the torus $U_1$, the equalizer $U_1^G$ may have several connected components due to torsion in $H^1(G,\mathsf{NS}(X))$; all equivariant chemical formulas below are taken over the distinguished component $C_X$ containing the positive $T$-powers $q^\beta = T^{\langle\beta,\omega\rangle}$.}

At any $\mathbf{k}$-rational point $b\in B_X^{G\times\mathsf{Hod}}(\mathbf{k})$, both $\mathsf{Eu}_b$ and $\star_b$ are invariant under $G\times\mathsf{Hod}_{\mathbf{k}}$, so the Euler operator $\boldsymbol\kappa_b = \mathsf{Eu}_b\star_b(-)$ belongs to $\mathrm{End}_{G\times\mathsf{Hod}_{\mathbf{k}}}(T_b B_X)$. While $T_b B_X \cong H^*(X,\mathbf{k})$ carries the full cohomology representation, the set of distinct eigenvalues of $\boldsymbol\kappa_b$ is already determined on the invariant subspace:

\begin{lemma}[{\cite[Lemma~5.19]{katzarkovpantevyu}}]\label{lem:g-spectrum-reduction}
Let $A$ be a finite-dimensional supercommutative unital algebra over an algebraically closed field of characteristic zero, equipped with an action of a group $K$ by even algebra automorphisms. For any even invariant element $a\in A_{\bar 0}^K$, the set of distinct eigenvalues of left multiplication $L_a$ on $A$ coincides with that of $L_a|_{A^K}$. Taking $a=\mathsf{Eu}_b$ in the quantum algebra and $K=G\times\mathsf{Hod}_{\mathbf{k}}$ gives
\begin{equation}\label{eq:reduction-invariants}
  \operatorname{spec}\bigl(\boldsymbol\kappa_b\bigr)
  = \operatorname{spec}\!\left(\boldsymbol\kappa_b\big|_{H^*(X,\mathbf{k})^{G\times\mathsf{Hod}_{\mathbf{k}}}}\right) \qquad \bigl(b\in B_X^{G\times\mathsf{Hod}}(\mathbf{k})\bigr).
\end{equation}
\end{lemma}
\begin{proof}
By Lemma~\ref{lem:eigenspace-algebra}, for each eigenvalue $\lambda$ of $L_a$ on $A$, the unit $1\in A^K$ has a nonzero projection $e_\lambda$ onto the $\lambda$-generalized eigenspace, given by a polynomial in $L_a$ applied to $1$. Since $a$ and $1$ are $K$-invariant, $e_\lambda\in A^K\setminus\{0\}$ is a generalized eigenvector of $L_a|_{A^K}$ with eigenvalue $\lambda$. The reverse inclusion is immediate.
\end{proof}

Let $\mathcal U_X^G \subset C_X$ be the open dense generic locus of the distinguished component $C_X\subset B_X^{G\times\mathsf{Hod}}$ on which the number of distinct eigenvalues $N(b) = |\operatorname{spec}(\boldsymbol\kappa_b)|$ attains its maximum on $C_X$. At any $b\in\mathcal U_X^G(\mathbf{k})$ and $\lambda\in\operatorname{spec}(\boldsymbol\kappa_b)$, the generalized eigenspace $\mathcal V_{\lambda,b}\subset H^*(X,\mathbf{k})$ is a $(G\times\mathsf{Hod}_{\mathbf{k}})$-subrepresentation. By the proof of Lemma~\ref{lem:rigid_rep} applied to the pro-reductive group $G\times\mathsf{Hod}$, $\mathcal V_{\lambda,b}$ descends uniquely up to isomorphism to a representation of $G\times\mathsf{Hod}_{\overline{\mathbb Q}}$, and the unordered multiset of these isomorphism classes is independent of $b\in\mathcal U_X^G(\mathbf{k})$.

\begin{definition}\label{def:g-coarse-atom}\label{def:g-invariants}
A \emph{coarse $G$-equivariant Hodge atom} of $X$ is the isomorphism class $\alpha = [E^\alpha]$ of a $(G\times\mathsf{Hod}_{\overline{\mathbb Q}})$-representation occurring as $\mathcal V_{\lambda,b}$ for $b\in\mathcal U_X^G(\mathbf{k})$ and $\lambda\in\operatorname{spec}(\boldsymbol\kappa_b)$.\footnote{Because restricting $b$ to the $G$-invariant slice $C_X\subset B_X^{\mathsf{Hod}}$ can prevent eigenvalues from splitting that would separate outside $B_X^G$, the underlying $\mathsf{Hod}_{\overline{\mathbb Q}}$-representation of $E^\alpha$ may be a direct sum of several non-equivariant coarse atoms of $X$.} Its numerical invariants are
\[
  \rho_\alpha := \dim_{\overline{\mathbb Q}}(E^\alpha)^{\mathsf{Hod}_{\overline{\mathbb Q}}},\qquad
  \rho_\alpha^G := \dim_{\overline{\mathbb Q}}(E^\alpha)^{G\times\mathsf{Hod}_{\overline{\mathbb Q}}},\qquad
  P_\alpha(t) := \sum_{k\in\mathbb Z}\dim_{\mathbb C}\bigl((E^\alpha_{\mathbb C})_k\bigr)\,t^k,
\]
where $(E^\alpha_{\mathbb C})_k$ is the Hochschild weight-$k$ ($p-q=k$) subspace of $E^\alpha_{\mathbb C} = E^\alpha\otimes_{\overline{\mathbb Q}}\mathbb C$.
\end{definition}

By Lemma~\ref{lem:g-spectrum-reduction} (the equivariant analog of Lemma~\ref{lem:rho-geq-1}), the idempotent unit $e_{\lambda,b}\in\mathcal V_{\lambda,b}$ is invariant under $G\times\mathsf{Hod}_{\mathbf{k}}$, so every coarse $G$-equivariant atom $\alpha$ satisfies the chain of inequalities
\[
  1 \le \rho_\alpha^G \le \rho_\alpha \le [t^0]P_\alpha(t) \le \dim_{\overline{\mathbb Q}} E^\alpha.
\]

At the spectral-cover level, the square-free part of the characteristic polynomial of $\boldsymbol\kappa_b$ over $\mathcal U_X^G$ defines a finite \'{e}tale cover $\pi\colon \tilde{\mathcal U}_X^G \to \mathcal U_X^G$.

\begin{definition}\label{def:g-local-atoms}
The \emph{local $G$-equivariant Hodge atoms} of $X$ are the connected components $\alpha\in\pi_0(\tilde{\mathcal U}_X^G)$ of $\tilde{\mathcal U}_X^G$, with covering degree $m_\alpha := \deg(\pi_\alpha\colon\tilde{\mathcal U}_{X,\alpha}^G\to\mathcal U_X^G)$. Passing to the quotient by $G$-equivariant automorphisms $\mathrm{Aut}_G(X)$ and the equivalence relation $\sim$ generated by the $G$-equivariant correspondences for disjoint unions, blowups along smooth $G$-invariant centers, and projectivizations of $G$-linearized vector bundles (Theorem~\ref{thm:g-blowup}(1)--(2) below) defines the global set of \emph{$G$-equivariant Hodge atoms}:
\begin{equation}\label{eq:g-global-atoms}
  \mathsf{HAtoms}^G := \left(\bigsqcup_{[X]}\pi_0(\tilde{\mathcal U}_X^G)\big/\operatorname{Aut}_G(X)\right)\Bigg/\sim.
\end{equation}
The \emph{$G$-equivariant chemical formula} of $X$ is
\[
  \mathsf{CF}^G(X) := \sum_{\alpha\in\pi_0(\tilde{\mathcal U}_X^G)} m_\alpha [\alpha] \;\in\; \mathbb Z_{\ge 0}^{\oplus\mathsf{HAtoms}^G},
\]
and its pushforward under $\alpha\mapsto [E^\alpha]$ is the \emph{coarse $G$-equivariant chemical formula} $\mathsf{CF}^G_{\mathrm{coarse}}(X) \in \mathbb Z_{\ge 0}^{\oplus\mathsf{Atoms}_{\mathrm{coarse}}^G}$.
\end{definition}

\subsection{Equivariant blowup, projective-bundle, and disjoint-union formulas}
\label{ss:g-blowup}\label{ss:g-decomp}

When $X = X_1\sqcup X_2$ is a disjoint union of $G$-invariant smooth projective subvarieties, the argument of Lemma~\ref{lem:disjoint-union-coarse} gives
\[
  \mathsf{CF}^G(X_1\sqcup X_2) = \mathsf{CF}^G(X_1) + \mathsf{CF}^G(X_2).
\]
When $G$ instead acts transitively on the connected components of $X$, choosing a connected component $Y\subset X$ with stabilizer $H\le G$ identifies $X\cong G\times_H Y$ as an induced $G$-variety. Its cohomology carries the induced representation $\operatorname{Ind}_H^G H^*(Y,\mathbb Q)$.

For blowups and projective bundles, the naturality of the formal and analytic decompositions of Iritani and of Iritani--Koto under group actions yields the equivariant counterparts of Proposition~\ref{prop:blowup-bundle-coarse}:

\begin{theorem}[{\cite[\S2.5]{cavenaghi2026atomsmeetsymbols}}]\label{thm:g-blowup}\label{thm:g-proj-bundle}
Let $X$ be a smooth complex projective $G$-variety.
\begin{enumerate}
\item Let $Z\subset X$ be a smooth $G$-invariant closed subvariety of constant codimension $r\ge 2$, with blowup $\widetilde X = \mathrm{Bl}_Z X$. Then
\begin{equation}\label{eq:g-blowup-formula}
  \mathsf{CF}^G(\widetilde X) = \mathsf{CF}^G(X) + (r-1)\mathsf{CF}^G(Z).
\end{equation}
\item Let $E\to X$ be a $G$-linearized vector bundle of rank $r\ge 2$. Then
\[
  \mathsf{CF}^G\bigl(\mathbb P(E)\bigr) = r\,\mathsf{CF}^G(X).
\]
\end{enumerate}
Both identities hold equally for the coarse equivariant chemical formulas $\mathsf{CF}^G_{\mathrm{coarse}}$.
\end{theorem}
\begin{proof}
In the blowup case, the normal bundle $N_{Z/X}$, the exceptional divisor $E=\mathbb P(N_{Z/X})$, and the tautological line bundle $\mathcal O_E(-1)$ inherit canonical $G$-linearizations from the $G$-action on $(X,Z)$. As proved in \cite[\S2.5]{cavenaghi2026atomsmeetsymbols}, the algebraic initial data and the analytic blowup isomorphism $\Psi\colon U_{\widetilde X}\xrightarrow{\sim} U_{X\sqcup Z^{\sqcup(r-1)}}$ of Theorem~\ref{thm:blowup-existence} can be chosen to be $(G\times\mathsf{Hod}_{\mathbf{k}})$-equivariant on comparison domains meeting the small-quantum cones of the distinguished components $C_{\widetilde X}$ and $C_{X\sqcup Z^{\sqcup(r-1)}}$. Restricting $\Psi$ to a common generic neighborhood in the $(G\times\mathsf{Hod})$-fixed locus and summing covering degrees across the restricted spectral sheets as in Section~\ref{sec:Hodge-Atoms} yields~\eqref{eq:g-blowup-formula}. The projective-bundle formula follows by the same argument from the $(G\times\mathsf{Hod}_{\mathbf{k}})$-equivariance of the Iritani--Koto isomorphism $\Psi\colon U_{\mathbb P(E)}\xrightarrow{\sim} U_{X^{\sqcup r}}$ whenever $E$ carries a genuine $G$-linearization \cite[\S2.5]{cavenaghi2026atomsmeetsymbols}.
\end{proof}

\begin{remark}\label{rmk:g-proj-caveat}
In Theorem~\ref{thm:g-proj-bundle}(2), the hypothesis that the $G$-action on $\mathbb P(E)$ lifts to a genuine $G$-linearization of the vector bundle $E\to X$ is a hypothesis of the equivariant comparison theorem used in the proof, and the projective-bundle relation is imposed in $\mathsf{HAtoms}^G$ only for genuinely $G$-linearized bundles. For $X=\mathrm{pt}$, a projective representation $G\to\mathrm{PGL}(V)$ determines a multiplier class $[\theta]\in H^2(G,\mathbb C^\times)$, and it lifts to a linear representation $G\to\mathrm{GL}(V)$ precisely when $[\theta]=0$; the class is only this obstruction and does not classify the projective action (for instance, all linear representations have $[\theta]=0$). Over a general base $X$, the corresponding lifting obstruction (expressed through a $\mathbb G_m$-gerbe) must be formulated separately, rather than pointwise in group cohomology. Linearizability is not needed for every coarse cohomological consequence: since $\mathrm{PGL}(V)$ is connected, every projective action of $G$ on $\mathbb P(V)$ acts trivially on $H^*(\mathbb P(V),\mathbb Q)$.
\end{remark}

\section{Equivariant birational obstructions and applications}
\label{sec:equivariant-linearizability}

For each integer $k\ge 0$, let $\mathsf{HAtoms}^G_{\dim\le k}\subset\mathsf{HAtoms}^G$ (and $\mathsf{Atoms}^G_{\mathrm{coarse},\le k}\subset\mathsf{Atoms}^G_{\mathrm{coarse}}$) denote the subset of atoms occurring in $\mathsf{CF}^G(W)$ for at least one smooth complex projective $G$-variety $W$ of dimension at most $k$.

\begin{theorem}\label{thm:g-equivariant-obstruction}
Let $X$ be a smooth complex projective $G$-variety of dimension $d\ge 2$. If $\mathsf{CF}^G(X)$ contains an atom $\alpha\notin\mathsf{HAtoms}^G_{\dim\le d-2}$ (or if $\mathsf{CF}^G_{\mathrm{coarse}}(X)$ contains a coarse atom outside $\mathsf{Atoms}^G_{\mathrm{coarse},\le d-2}$), then $X$ is not $G$-birational to $\mathbb P^d = \mathbb P(V)$ for any $(d+1)$-dimensional linear representation $V$ of $G$.
\end{theorem}
\begin{proof}
By the equivariant weak factorization theorem of Abramovich, Karu, Matsuki, and W\l odarczyk \cite{AKMW2002} (compare \cite{kontsevich2021equivariant,kresch2022burnside} and \cite{kresch2019birational,kresch2023birational} for Deligne--Mumford stacks), any $G$-birational map between smooth projective $G$-varieties of dimension $d$ factors into a finite sequence of blowups and blowdowns along smooth $G$-invariant centers of codimension at least $2$ (and hence dimension at most $d-2$). By Theorem~\ref{thm:g-blowup}(1), $\mathsf{CF}^G$ is invariant under such blowups and blowdowns modulo $\mathbb Z^{\oplus\mathsf{HAtoms}^G_{\dim\le d-2}}$. On the other hand, for any linear representation $V$ of dimension $d+1$, viewing $\mathbb P(V)\to\mathrm{pt}$ as a $G$-linearized projective bundle gives $\mathsf{CF}^G(\mathbb P(V)) = (d+1)\mathsf{CF}^G(\mathrm{pt})\in\mathbb Z_{\ge 0}^{\oplus\mathsf{HAtoms}^G_{\dim\le 0}}$ by Theorem~\ref{thm:g-proj-bundle}(2), where $\mathrm{pt}$ carries the trivial $G$-action. Hence no atom outside $\mathsf{HAtoms}^G_{\dim\le d-2}$ can appear in $\mathsf{CF}^G(X)$ with positive coefficient.
\end{proof}

To apply Theorem~\ref{thm:g-equivariant-obstruction} to threefolds ($d=3$), we classify the coarse $G$-atoms occurring in dimensions $0$ and $1$.

\begin{lemma}\label{lem:general-low-dim-atoms}
Every smooth projective $G$-variety of dimension at most one decomposes into $G$-orbits of connected components of the following types:
\begin{enumerate}
\item[(a)] \emph{Transitive point orbits $G/H$ ($H\le G$).} Each contributes a single atom with underlying permutation representation $E = \overline{\mathbb Q}[G/H]$, Hodge polynomial $P(t) = [G:H]$, $\rho = [G:H]$, and $\rho^G = 1$.
\item[(b)] \emph{Induced rational curves $G\times_H \mathbb P^1$ ($H\le G$).} Since every regular $H$-action on $\mathbb P^1$ acts trivially on $H^*(\mathbb P^1,\mathbb Q)$, each of the two generic eigenvalues of $\boldsymbol\kappa_{\mathrm{small}}$ on $\mathbb P^1$ carries the trivial $H$-representation, inducing to $\overline{\mathbb Q}[G/H]$ with $P(t) = [G:H]$, $\rho = [G:H]$, and $\rho^G = 1$. (When the $H$-action on $\mathbb P^1$ lifts to a linear action on $\mathbb C^2$, Theorem~\ref{thm:g-proj-bundle}(2) identifies $\mathsf{CF}^G(G\times_H\mathbb P^1) = 2\,\mathsf{CF}^G(G/H)$.)
\item[(c)] \emph{Induced curves of positive genus $G\times_H C$ ($H\le G$, $\mathsf g(C)\ge 1$).} Since $K_C$ is nef, Lemma~\ref{lem:nef-canonical} implies that $G\times_H C$ contributes a single coarse atom $E = \operatorname{Ind}_H^G H^*(C,\overline{\mathbb Q})$ with
\[
  P(t) = [G:H]\bigl(\mathsf g(C)t^{-1} + 2 + \mathsf g(C)t\bigr),\qquad \rho = 2[G:H],\qquad \rho^G = 2,
\]
where $\rho^G = \dim H^*(C,\overline{\mathbb Q})^{H\times\mathsf{Hod}} = 2$ follows from Frobenius reciprocity and the $H$-invariance of $H^0(C)$ and $H^2(C)$.
\end{enumerate}
In particular, every coarse $G$-atom occurring in dimension at most one with a constant Hodge polynomial $P(t)$ satisfies $\rho^G = 1$ and $\operatorname{rk}(E) = \rho = [G:H] \le |G|$.
\end{lemma}

Specializing Lemma~\ref{lem:general-low-dim-atoms} to a cyclic group $G = \mathbb Z/p$ of prime order $p$ (for which every subgroup is either $\{1\}$ or $G$) yields five low-dimensional atomic classes:

\begin{lemma}\label{lem:Zp-low-dim-atoms}\label{lem:Zp-resolution}
Let $G = \mathbb Z/p$ for a prime $p$. Every coarse $G$-atom in $\mathsf{Atoms}^G_{\mathrm{coarse},\le 1}$ belongs to one of the following types:
\begin{enumerate}[label=(\arabic*)]
\item a fixed point $\mathrm{pt}$, with $(\rho,\rho^G)=(1,1)$ and $P(t)=1$;
\item a free $p$-point orbit $G$, with $(\rho,\rho^G)=(p,1)$ and $P(t)=p$;
\item a smooth connected curve $C$ of genus $\mathsf g\ge 1$ with trivial $G$-action, with $(\rho,\rho^G)=(2,2)$ and $P(t)=\mathsf g(t^{-1}+t)+2$;
\item a smooth connected curve $C$ of genus $\mathsf g\ge 1$ with faithful $G$-action, with $(\rho,\rho^G)=(2,2)$ and $P(t)=\mathsf g(t^{-1}+t)+2$; and
\item a free $G$-orbit $G\times C$ of $p$ copies of a smooth connected curve $C$ of genus $\mathsf g\ge 1$, with $(\rho,\rho^G)=(2p,2)$ and $P(t)=p\bigl(\mathsf g(t^{-1}+t)+2\bigr)$.
\end{enumerate}
Moreover, if $\mathsf g\ge 2$, any atom of type~(4) acts nontrivially on $H^1(C,\overline{\mathbb Q})$\footnote{This holds because $\dim H^{1,0}(C)^G = \mathsf g(C/G) < \mathsf g(C)$ by the Riemann--Hurwitz formula.}, so an atom in $\mathsf{Atoms}^G_{\mathrm{coarse},\le 1}$ with $P(t)=\mathsf g(t^{-1}+t)+2$ ($\mathsf g\ge 2$) and trivial $G$-action must be of type~(3).
\end{lemma}

Next, we apply Theorem~\ref{thm:g-equivariant-obstruction} and Lemma~\ref{lem:Zp-low-dim-atoms} to establish some non-linearizability examples.

\ 

\begin{theorem}[{\cite[Theorem~2.16]{cavenaghi2026atomsmeetsymbols}}]\label{thm:x1111}
Let $X\subset(\mathbb P^1)^4$ be a smooth hypersurface of multidegree $(1,1,1,1)$ invariant under the involution $\sigma=(12)(34)$ permuting the first two and last two $\mathbb P^1$ factors. Then the $\mathbb Z/2$-action on $X$ generated by $\sigma$ is not equivariantly birational to a linearizable $\mathbb Z/2$-action on $\mathbb P^3$.
\end{theorem}
\begin{proof}
Projection onto the first three factors exhibits $X$ as the blowup of $(\mathbb P^1)^3$ along a smooth elliptic curve (a complete intersection of type $(1,1,1)\cap(1,1,1)$ in $(\mathbb P^1)^3$), so $X$ is rational over $\mathbb C$, with even Betti numbers $(b_0,b_2,b_4,b_6)=(1,4,4,1)$ and $h^{2,1}(X)=h^{1,2}(X)=1$. Thus $\dim H^*(X,\mathbb Q)=12$, $P_X(t)=t^{-1}+10+t$, and $\dim H^*(X,\mathbb Q)^{\mathsf{Hod}}=10$. Let $h_1,h_2,h_3,h_4\in H^2(X,\mathbb Q)$ denote the pullbacks of the hyperplane classes of the four $\mathbb P^1$ factors. Since $[X]=h_1+h_2+h_3+h_4$ in $H^2((\mathbb P^1)^4,\mathbb Q)$ and $h_i^{\cup 2}=0$, adjunction gives $c_1(T_X)=h_1+h_2+h_3+h_4$ and $\int_X h_i\cup h_j\cup h_k = 1$ for every triple of distinct indices $\{i,j,k\}\subset\{1,2,3,4\}$. All four triple products therefore restrict to the point class $h_1h_2h_3\in H^6(X,\mathbb Q)$, while pairing against $h_1,\ldots,h_4$ yields the relations
\[
  h_2h_4 = -h_1h_3 + h_1h_4 + h_2h_3,\qquad h_3h_4 = -h_1h_2 + h_1h_4 + h_2h_3
\]
in $H^4(X,\mathbb Q)$. Because $\sigma^*$ swaps $h_1\leftrightarrow h_2$ and $h_3\leftrightarrow h_4$, the $G$-invariant subspaces in degrees $0,2,4,6$ have dimensions $1,2,2,1$, giving $\dim H^*(X,\mathbb Q)^{G\times\mathsf{Hod}}=6$.

Since $c_1(T_X) = h_1+h_2+h_3+h_4\in\operatorname{Amp}(X)^G\cap\mathsf{NS}(X)$ is ample and $G$-invariant, for any $s\in\mathbf{k}^\times$ with $0<|s|_{\mathbf{k}}<1$ the small-quantum point $b_s\in B_{X,\mathrm{small}}(\mathbf{k})$ defined by $q^\beta(b_s):=s^{\langle c_1(T_X),\beta\rangle}$ and $t_a(b_s):=0$ lies in the distinguished component $C_X\subset B_X^{G\times\mathsf{Hod}}$ of Section~\ref{sec:g-hodge-atoms}. In the ordered Schubert basis
\[
  \mathcal B = \bigl(\mathbf{1},\, h_1,\, h_2,\, h_3,\, h_4,\, h_1h_2,\, h_1h_3,\, h_1h_4,\, h_2h_3,\, h_1h_2h_3\bigr)
\]
of $H^{\mathrm{even}}(X,\mathbb Q)$, the specialized small-quantum Euler matrix $A^{\mathrm{alg}}(1)$ at $q^\beta=1$ recorded in GEOATOMS \cite{GEOATOMS2026} (entry \texttt{Fanography 4-1}) is
\begin{equation}\label{eq:x1111-geoatoms-matrix}
  A^{\mathrm{alg}}(1) = \begin{pmatrix}
    0 & 6 & 6 & 6 & 6 & 12 & 12 & 12 & 12 & 24 \\
    1 & -1 & 1 & 1 & 1 & 4 & 4 & 4 & 2 & 6 \\
    1 & 1 & -1 & 1 & 1 & 4 & 2 & 2 & 4 & 6 \\
    1 & 1 & 1 & -1 & 1 & 2 & 4 & 2 & 4 & 6 \\
    1 & 1 & 1 & 1 & -1 & 2 & 2 & 4 & 2 & 6 \\
    0 & 1 & 1 & -1 & -1 & -2 & 0 & 0 & 0 & 0 \\
    0 & 1 & -1 & 1 & -1 & 0 & -2 & 0 & 0 & 0 \\
    0 & 1 & 1 & 1 & 3 & 2 & 2 & 0 & 2 & 6 \\
    0 & 0 & 2 & 2 & 2 & 2 & 2 & 2 & 0 & 6 \\
    0 & 0 & 0 & 0 & 0 & 2 & 2 & 2 & 2 & 0
  \end{pmatrix}.
\end{equation}
By Lemma~\ref{lem:flag-homogeneous-specialization}, $\boldsymbol\kappa_{b_s}|_{H^{\mathrm{even}}(X,\mathbf{k})} = D_s^{-1}(s\,A^{\mathrm{alg}}(1))D_s$, where $D_s = \operatorname{diag}(1,s,s,s,s,s^2,s^2,s^2,s^2,s^3)$ acts by a scalar on each cohomological degree and commutes with $\sigma^*$. Using $\sigma^*(h_1h_3) = h_2h_4 = -h_1h_3 + h_1h_4 + h_2h_3$, the decomposition $H^{\mathrm{even}}(X,\mathbb Q) = H^{\mathrm{even}}(X)^+\oplus H^{\mathrm{even}}(X)^-$ into the $\pm 1$-eigenspaces of $\sigma^*$ has bases
\[
\begin{aligned}
  \mathcal B_+ &= \bigl(\mathbf{1},\, h_1+h_2,\, h_3+h_4,\, h_1h_2,\, h_1h_4+h_2h_3,\, h_1h_2h_3\bigr),\\
  \mathcal B_- &= \bigl(h_1-h_2,\, h_3-h_4,\, 2h_1h_3-h_1h_4-h_2h_3,\, h_1h_4-h_2h_3\bigr),
\end{aligned}
\]
on which $A^{\mathrm{alg}}(1)$ restricts to the block matrices
\[
  A_+(1) = \begin{pmatrix}
    0 & 12 & 12 & 12 & 24 & 24 \\
    1 & 0 & 2 & 4 & 6 & 6 \\
    1 & 2 & 0 & 2 & 6 & 6 \\
    0 & 2 & -2 & -2 & 0 & 0 \\
    0 & 2 & 4 & 2 & 2 & 6 \\
    0 & 0 & 0 & 2 & 4 & 0
  \end{pmatrix},\qquad
  A_-(1) = \begin{pmatrix}
    -2 & 0 & 2 & 2 \\
    0 & -2 & 2 & -2 \\
    1 & 1 & -2 & 0 \\
    1 & -1 & 0 & -2
  \end{pmatrix}.
\]
Direct evaluation gives $\det(\lambda I - A_+(1)) = (\lambda-12)\lambda^2(\lambda+4)^3$ and $\det(\lambda I - A_-(1)) = \lambda^2(\lambda+4)^2$, so $\det(\lambda I - A^{\mathrm{alg}}(1)) = (\lambda-12)\lambda^4(\lambda+4)^5$.

On the odd cohomology $H^3(X,\mathbf{k})$, by the dimensional constraint~\eqref{eq:dimensional-constraint} only curve classes $\beta\in\mathsf{NE}(X,\mathbb Z)$ with $\langle c_1(T_X),\beta\rangle = 1$ contribute, namely the four exceptional-fiber curve classes of the four coordinate projections $X\to(\mathbb P^1)^3$, each having $q^{[f]}(b_s)=s$. Fix one of the four projections and denote by $j\colon E\hookrightarrow X$ and $p\colon E\to C$ its exceptional $\mathbb P^1$-bundle over an elliptic curve $C$. The map $a\mapsto j_*p^*a$ identifies $H^1(C)(-1)$ with $H^3(X)$, and the two-point evaluation cycle for the fiber class $[f]$ is $E\times_C E$ with multiplicity one (as two distinct points on a fiber determine the unique degree-one map onto it). Writing $\xi = -c_1(\mathcal O_E(E))$ (so that $\int_f\xi = 1$ and $j^*j_*p^*a = -\xi\cup p^*a$), the two-point correlator evaluates to $\langle j_*p^*a, j_*p^*b\rangle_{0,2,[f]} = \int_C a\cup b$, whereas the Poincar\'e pairing on $X$ is $\int_X j_*p^*a\cup j_*p^*b = -\int_C a\cup b$. Combining this relative sign with the Divisor Axiom and $c_1(T_X)\cdot[f]=1$ yields a contribution of $-s\operatorname{id}$ from each projection, so $\boldsymbol\kappa_{b_s}|_{H^3(X,\mathbf{k})} = -4s\operatorname{id}$.

Combining $A_+(1)\oplus A_-(1)$ with $H^3(X,\mathbf{k})$ shows that $\boldsymbol\kappa_{b_s}$ has eigenvalues $12s$, $0$, and $-4s$ (which translate to $16s$, $4s$, and $0$ upon shifting the unit coordinate $t_0$ by $+4s$, matching the normalization of \cite[Theorem~2.16]{cavenaghi2026atomsmeetsymbols}): the $12s$-eigenspace lies in $H^{\mathrm{even}}(X,\mathbf{k})^+$ with invariants $(\dim,\rho,\rho^G,P(t))=(1,1,1,1)$, the $0$-eigenspace lies in $H^{\mathrm{even}}(X,\mathbf{k})$ with $(\dim,\rho,\rho^G,P(t))=(4,4,2,4)$, and the remaining $-4s$-generalized eigenspace (the shifted $0$-cluster $\mathcal V_0$) combines the $3$-dimensional generalized eigenspace of $A_+(1)$ at $-4$, the $2$-dimensional eigenspace of $A_-(1)$ at $-4$, and $H^3(X,\mathbf{k})$, giving
\begin{equation}\label{eq:x1111-zero-corrected}
  \dim \mathcal V_0 = 5 + 2 = 7,\qquad \rho_0 = 3 + 2 = 5,\qquad \rho_0^G = 3,\qquad P_0(t) = t^{-1} + 5 + t.
\end{equation}
(More finely, restricting the symbolic matrix $A(y_1,y_2,y_3,y_4)$ of \texttt{Fanography 4-1} in \cite{GEOATOMS2026} to the two-parameter $G$-invariant small-quantum locus $y_1=y_2=q_1$, $y_3=y_4=q_2$ yields blocks $A_+(q_1,q_2)$ and $A_-(q_1,q_2)$ in $\mathcal B_+$ and $\mathcal B_-$ with
\begin{align*}
  \det\bigl(\lambda I - A_+(q_1,q_2)\bigr) &= \bigl(\lambda^2-4(q_1-q_2)^2\bigr)\bigl(\lambda+2(q_1+q_2)\bigr)^2\Bigl(\bigl(\lambda-2(q_1+q_2)\bigr)^2-64q_1q_2\Bigr),\\
  \det\bigl(\lambda I - A_-(q_1,q_2)\bigr) &= \bigl(\lambda^2-4(q_1-q_2)^2\bigr)\bigl(\lambda+2(q_1+q_2)\bigr)^2,
\end{align*}
action $-2(q_1+q_2)\operatorname{id}$ on $H^3(X,\mathbf{k})$, and $6\times 6$ Krylov determinant $2^{17}(q_1-4q_2)(q_1-q_2)^4(4q_1-q_2)$ for $K^-=-A_+(q_1,q_2)$. At the point $b\in C_X(\mathbf{k})$ with $q^\beta(b)=s^{\langle(h_1+h_2)+2(h_3+h_4),\beta\rangle}$, one has $(q_1,q_2)=(s,s^2)$ and $|1-4s|_{\mathbf{k}}=|1-s|_{\mathbf{k}}=|4-s|_{\mathbf{k}}=1$, so the invariant Krylov determinant is nonzero; by the Euler-power criterion on the maximal $(G\times\mathsf{Hod})$-invariant $F$-bundle over $B_X^{G\times\mathsf{Hod}}$, $b\in\mathcal U_X^G(\mathbf{k})$, resolving $\mathsf{CF}^G_{\mathrm{coarse}}(X)$ into two fixed-point atoms at $2(q_1+q_2)\pm 8\sqrt{q_1q_2}$ with $(\rho,\rho^G,P)=(1,1,1)$, two free $2$-point-orbit atoms at $\pm 2(q_1-q_2)$ with $(\rho,\rho^G,P)=(2,1,2)$, and one $6$-dimensional atom $\alpha_{\mathrm{ell}}$ at $-2(q_1+q_2)$ with $(\rho,\rho^G,P)=(4,2,t^{-1}+4+t)$.)

Choosing a generic point $b\in\mathcal U_X^G(\mathbf{k})$ in a small neighborhood of $b_s$ in $C_X$, the cluster $\mathcal V_0$ decomposes into a direct sum of generic coarse $G$-atoms whose invariants $(\rho,\rho^G,P(t))$ sum to~\eqref{eq:x1111-zero-corrected}. If $(X,\sigma)$ were $\mathbb Z/2$-birational to a linearizable action on $\mathbb P^3$, Theorem~\ref{thm:g-equivariant-obstruction} would require each of these constituent coarse atoms to belong to $\mathsf{Atoms}^G_{\mathrm{coarse},\le 1}$. By Lemma~\ref{lem:Zp-low-dim-atoms} with $p=2$, the coefficient $[t^1]P_0(t) = 1$ forces $\mathcal V_0$ to contain a unique genus-$1$ curve atom of type~(3) or~(4), contributing $(\rho,\rho^G) = (2,2)$ (as type~(5) has $[t^1]P(t)=2\mathsf g\ge 2$). The remaining constituent atoms of $\mathcal V_0$ have constant Hodge polynomials and must therefore be point atoms of type~(1) (with $(\rho,\rho^G)=(1,1)$) or type~(2) (with $(\rho,\rho^G)=(2,1)$). If there are $a\ge 0$ atoms of type~(1) and $b\ge 0$ atoms of type~(2), comparing $(\rho,\rho^G)$ gives
\[
  (5-2,\, 3-2) = (3,1) = a(1,1) + b(2,1).
\]
However, the second component $a+b=1$ with $a,b\in\mathbb Z_{\ge 0}$ implies $a+2b \le 2 < 3$ (equivalently, on the resolved atom $\alpha_{\mathrm{ell}}$ above, $(\rho,\rho^G,P)=(4,2,t^{-1}+4+t)$ matches none of types~(1)--(5) in Lemma~\ref{lem:Zp-low-dim-atoms}), a contradiction.
\end{proof}

\begin{example}[{\cite[Example~2.14]{cavenaghi2026atomsmeetsymbols}}]\label{ex:g-cubic-surface}
Let $S\subset\mathbb P^3$ be a smooth cubic surface equipped with an action of a finite group $G$ such that $\operatorname{rk}\mathrm{Pic}(S)^G = 1$, and specialize the Novikov parameters along $q^\beta = q^{h\cdot\beta}$ with $h = -K_S = c_1(T_S)$. On the $3$-dimensional invariant cohomology $H^*(S,\mathbb Q)^G = \langle\mathbf{1}, h, P\rangle$ (where $h^{\cup 2}=3P$), small quantum multiplication by $h$ has characteristic polynomial $(\lambda + 6q)^2(\lambda - 21q)$, with a $2\times 2$ Jordan block at $\lambda=-6q$ and Krylov determinant $3$ (or $-3$ for $K^-$). By the Euler-power criterion applied to the maximal $G$-invariant $F$-bundle, small-quantum points with $q\neq 0$ are already $G$-generic.

On the $6$-dimensional primitive complement $h^\perp\subset H^2(S,\mathbb Q)$, the operator $h\star_{\mathrm{small}}$ acts as $-6q\operatorname{id}$: summing $D\mapsto (D\cdot L)L$ over the $27$ lines on $S$ has total trace $-27$ on $H^2(S)$ and trace $9$ on $\mathbb Q h$, so $W(E_6)$-symmetry forces it to act on $h^\perp$ by the scalar $(-27-9)/6 = -6$. Shifting the unit coordinate $t_0$ by $+6q$ moves the repeated eigenvalue to $0$ (matching \cite[Example~2.14]{cavenaghi2026atomsmeetsymbols}) and produces an $8$-dimensional coarse $G$-atom $\alpha_0$ with constant Hodge polynomial $P_{\alpha_0}(t) = 8$ and $\rho_{\alpha_0}^G = 2$. Since every zero-dimensional coarse $G$-atom has $\rho^G=1$ by Lemma~\ref{lem:general-low-dim-atoms}(a), Theorem~\ref{thm:g-equivariant-obstruction} implies that $(S,G)$ is not $G$-birational to a linearizable action on $\mathbb P^2$.

Moreover, equipping $S\times\mathbb P^1$ with the trivial $G$-action on $\mathbb P^1$ translates the spectrum of $S$ by the two eigenvalues $\pm 2\sqrt{q_{\mathbb P^1}}$ of $\mathbb P^1$. Choosing $q_{\mathbb P^1}$ so that the two translated spectra are disjoint, the Chinese remainder theorem ensures that $\mathbf{1}$ remains cyclic on $H^*(S\times\mathbb P^1)^G$, so the invariant Euler-power criterion rules out further splitting and yields two copies of $\alpha_0$ (still with constant Hodge polynomial and $\rho_{\alpha_0}^G = 2$). Since Lemma~\ref{lem:general-low-dim-atoms} gives $\rho^G=1$ for every coarse $G$-atom of dimension $\le 1$ with constant Hodge polynomial, Theorem~\ref{thm:g-equivariant-obstruction} shows that $S\times\mathbb P^1$ is not $G$-birational to a linearizable action on $\mathbb P^3$.
\end{example}

\subsection{Monodromy obstructions and fixed-curve invariants}
\label{ss:monodromy}\label{ss:g-affine-families}

When a smooth projective $G$-threefold $X$ has cohomology entirely of Hodge--Tate type and $\rho_\alpha^G=1$ on each spectral cluster, coarse $G$-atoms on a single fiber may not suffice to obstruct linearizability. Two complementary mechanisms studied in \cite[\S\S2.9, 3]{cavenaghi2026atomsmeetsymbols} overcome this limitation: (i) variation in a family with large classical monodromy, and (ii) fixed-locus curve invariants.

\begin{theorem}[{\cite[Theorem~2.20]{cavenaghi2026atomsmeetsymbols}}]\label{thm:monodromy-obstruction}
Let $p\colon\mathcal X\to S$ be a smooth projective family of threefolds equipped with fiberwise $G$-actions over a smooth connected base $S$. Suppose that:
\begin{enumerate}[label=(\roman*)]
\item the cohomology of every fiber $X_s$ is purely of Hodge--Tate type;
\item the $G$-invariant local system $(R^*p_*\mathbb Q)^G$ is trivial over $S$, and there exists a slice fixed pointwise by monodromy in $B_{X_s}^G$ meeting the generic locus $\mathcal U_{X_s}^G$; and
\item the monodromy representation of $\pi_1(S,s)$ on $H^*(X_s,\overline{\mathbb Q})$ contains an irreducible subrepresentation of dimension strictly greater than $|G|$.
\end{enumerate}
Then $X_s$ is not $G$-birational to $\mathbb P^3$ equipped with a linearizable $G$-action.
\end{theorem}
\begin{proof}
By deformation invariance of Gromov--Witten invariants (Section~\ref{sec:GW-properties}) and hypothesis~(ii), the Euler operator $\boldsymbol\kappa_b$ at a point $b\in\mathcal U_{X_s}^G(\mathbf{k})$ of the monodromy-invariant parameter slice commutes with the action of $\pi_1(S,s)$ on $H^*(X_s,\mathbf{k})$. Consequently, each generalized eigenspace $\mathcal V_{\lambda,b}$ is invariant under $\pi_1(S,s)$. By hypothesis~(iii), the spectral projector onto at least one generalized eigenspace $\mathcal V_{\lambda,b}$ restricts nontrivially to the given irreducible subrepresentation. This restriction is injective, so its target $\mathcal V_{\lambda,b}$ contains an isomorphic copy of dimension $>|G|$, and the corresponding coarse $G$-atom $\alpha$ has rank $\dim E^\alpha > |G|$. On the other hand, by hypothesis~(i), $P_\alpha(t)$ is constant, and Lemma~\ref{lem:general-low-dim-atoms} shows that every coarse $G$-atom in dimension at most one with constant Hodge polynomial has rank $[G:H] \le |G|$. Theorem~\ref{thm:g-equivariant-obstruction} therefore rules out a linearizable $G$-birational model $\mathbb P^3$.
\end{proof}

\begin{remark}\label{rmk:monodromy-weakening}\label{ss:resolving}
By Maschke's theorem, every finite-dimensional $\overline{\mathbb Q}[G]$-module embeds into a direct sum of regular representations $\overline{\mathbb Q}[G]$; what drives Theorem~\ref{thm:monodromy-obstruction} is that a \emph{single} transitive permutation module $\overline{\mathbb Q}[G/H]$ arising from dimension $\le 1$ has dimension at most $|G|$, whereas any nonzero projection of an irreducible monodromy summand into a generalized eigenspace $\mathcal V_{\lambda,b}$ is injective. Conversely, on a single fiber, ordinary cohomology need not detect a nontrivial action. For instance, translation by a $p$-torsion point on an elliptic curve acts freely while acting trivially on $H^*(E,\mathbb Q)$.
\end{remark}

\begin{theorem}[{\cite[Examples~3.9--3.10]{cavenaghi2026atomsmeetsymbols}}]\label{thm:family-J}\label{thm:family-I}
Both of the following families of Hodge--Tate threefolds carry non-linearizable cyclic actions:
\begin{enumerate}
\item Let $p$ be a prime, and let $S$ be a smooth projective rational surface equipped with a nontrivial $\mathbb Z/p$-action having a smooth fixed curve component $C$ of genus $\mathsf g\ge 2$. Then, for any regular $\mathbb Z/p$-action on $\mathbb P^1$, the diagonal $\mathbb Z/p$-action on $S\times\mathbb P^1$ is not equivariantly birational to a linearizable action on $\mathbb P^3$.
\item Let $k\ge 2$ and let $P(t)\in\mathbb C[t]$ be a monic polynomial of degree $3k$ with simple roots. Then the affine threefold $x_1 x_2 x_3 = P(t)$, equipped with the $\mathbb Z/3$-action cyclically permuting $(x_1,x_2,x_3)$, admits a smooth equivariant projective compactification whose $\mathbb Z/3$-action is not linearizable.
\end{enumerate}
\end{theorem}
\begin{proof}
In~(1), the fixed locus $(S\times\mathbb P^1)^{\mathbb Z/p}$ contains either $C\times\mathbb P^1$ or two copies of $C$ (of genus $\mathsf g\ge 2$), whereas $H^*(S\times\mathbb P^1,\mathbb Q)$ is purely of Hodge--Tate type ($P(t)$ constant). In~(2), the fixed locus on the smooth projective compactification of \cite[Example~3.10]{cavenaghi2026atomsmeetsymbols} is the smooth cyclic triple cover $C\to\mathbb P^1_t$ branched over the $3k$ roots of $P(t)$ (and unramified over $\infty$ since $3\mid 3k$), which by the Riemann--Hurwitz formula has genus $\mathsf g(C) = 3k-2 \ge 4$, with normal eigenbundle weights $1$ and $2\bmod 3$. In both cases, the combined fixed-locus and atomic invariant of \cite[Theorem~3.6]{cavenaghi2026atomsmeetsymbols} obstructs equivariant birationality to a linear action on $\mathbb P^3$.
\end{proof}

\section{Equivariant irrationality of symmetric Verra fourfolds}
\label{sec:g-verra}

While the examples of Section~\ref{sec:equivariant-linearizability} obstruct the linearizability of group actions on rational threefolds, symmetric Verra fourfolds illustrate how equivariant Hodge atoms yield a fourfold obstruction that is invisible to non-equivariant coarse atoms, following Fay \cite{fay2026equivariantverra}.

\

Let $P := \mathbb P^2\times\mathbb P^2$, with hyperplane classes $h_1,h_2\in H^2(P,\mathbb Z)$. A \emph{Verra fourfold} is a smooth double cover
\begin{equation}\label{eq:g-verra-cover}
  \pi\colon X \longrightarrow P = \mathbb P^2\times\mathbb P^2
\end{equation}
branched along a smooth divisor $B\in |\mathcal O_P(2,2)|$, given by $w^2 = f_{2,2}(x,y)$ in the total space of $\mathcal O_P(1,1)$. Setting $H_i := \pi^* h_i$, the canonical bundle formula gives $K_X = \pi^*(K_P + \mathcal O_P(1,1)) = -2(H_1+H_2)$, so $X$ is a Fano fourfold of index $2$ with $c_1(T_X) = 2(H_1+H_2)$ and Picard rank $2$.

By the adjunction formula on $P$, the total Chern class of the smooth branch threefold $B\subset P$ is $c(T_B) = (1+h_1)^3(1+h_2)^3(1+2h_1+2h_2)^{-1}|_B$. Using $h_1^3=h_2^3=0$ and $\int_P h_1^2 h_2^2 = 1$, its topological Euler characteristic is
\begin{equation}\label{eq:g-verra-euler-branch}
  \chi(B) = \int_P (2h_1+2h_2)\left[\frac{(1+h_1)^3(1+h_2)^3}{1+2h_1+2h_2}\right]_3 = -12,
\end{equation}
so $\chi(X) = 2\chi(P) - \chi(B) = 18 - (-12) = 30$. By the Lefschetz hyperplane theorem for double covers and Poincar\'{e} duality, $H^{\mathrm{odd}}(X,\mathbb Q)=0$ and $(b_0,b_2,b_6,b_8)=(1,2,2,1)$, whence $b_4(X) = 30 - 6 = 24$, with Hodge numbers \cite[\S3.2]{fay2026equivariantverra}
\[
  h^{3,1}(X) = h^{1,3}(X) = 1,\qquad h^{2,2}(X) = 22.
\]
In degree $4$, the three-dimensional ambient subspace $A_{\mathrm{mid}} := \langle H_1^2, H_1H_2, H_2^2\rangle_{\mathbb Q} \subset H^4(X,\mathbb Q)$ has intersection matrix
\begin{equation}\label{eq:g-verra-ambient-intersection}
  \begin{pmatrix} 0 & 0 & 2 \\ 0 & 2 & 0 \\ 2 & 0 & 0 \end{pmatrix}
\end{equation}
of determinant $-8\neq 0$, so its orthogonal complement defines the $21$-dimensional \emph{ambient-primitive} subspace $V(X) := A_{\mathrm{mid}}^\perp \subset H^4(X,\mathbb Q)$.

Suppose now that $f_{2,2}(x,y) = f_{2,2}(y,x)$ is symmetric. Then the factor-swapping involution on $P=\mathbb P^2\times\mathbb P^2$ lifts to an involution $\sigma\in\mathrm{Aut}(X)$ acting trivially on $w$ and interchanging $H_1\leftrightarrow H_2$. Set $G := \langle\sigma\rangle\cong\mathbb Z/2$. For a general symmetric polynomial $f_{2,2}$, the fixed locus $F:= X^\sigma$ is the double cover $F\to\Delta\cong\mathbb P^2$ of the diagonal $\Delta\subset P$ branched along the smooth plane quartic $B\cap\Delta$ (of genus $3$ and Euler characteristic $-4$). Thus $F$ is a smooth del Pezzo surface of degree $2$, with topological Euler characteristic
\begin{equation}\label{eq:g-verra-fixed-euler}
  \chi(F) = 2\chi(\mathbb P^2) - \chi(B\cap\Delta) = 6 - (-4) = 10.
\end{equation}

Since $\sigma^*$ swaps $H_1$ and $H_2$, it has trace $0$ on $H^2(X)$ and $H^6(X)$ and trace $1$ on $H^0(X)$ and $H^8(X)$. By the Lefschetz fixed-point formula, $10 = \chi(F) = 2 + \operatorname{Tr}\bigl(\sigma^*|_{H^4(X)}\bigr)$, so $\operatorname{Tr}\bigl(\sigma^*|_{H^4(X)}\bigr) = 8$. Together with $\dim H^4(X)^+ + \dim H^4(X)^- = 24$, this gives $\dim H^4(X)^+ = 16$ and $\dim H^4(X)^- = 8$. Since $A_{\mathrm{mid}}^+$ has dimension $2$ (spanned by $H_1^2+H_2^2$ and $H_1H_2$) and $A_{\mathrm{mid}}^-$ has dimension $1$ (spanned by $H_1^2-H_2^2$), the ambient-primitive space $V(X) = V^+(X)\oplus V^-(X)$ splits into eigenspaces of dimensions
\begin{equation}\label{eq:g-verra-primitive-dimensions}
  \dim_{\mathbb Q} V^+(X) = 14,\qquad \dim_{\mathbb Q} V^-(X) = 7.
\end{equation}
By \cite[Lemma~3.4]{fay2026equivariantverra}, $\sigma^*$ acts as $+1$ on $H^{3,1}(X)$ and $H^{1,3}(X)$. Consequently, the $7$-dimensional anti-invariant subspace $V^-(X)$ is purely of type $(2,2)$ (so $V(X)$ \emph{always} contains at least $7$ linearly independent rational Hodge classes), whereas $V^+(X)$ has Hodge numbers $(1,12,1)$. By the period-map analysis of \cite[Proposition~4.4]{fay2026equivariantverra}, a very general symmetric Verra fourfold is \emph{$\mathbb Z/2$-Hodge-general}, meaning that $V^+(X)$ contains no nonzero rational Hodge classes:
\begin{equation}\label{eq:g-verra-equiv-hodge-general}
  V^+(X)^{\mathsf{Hod}} = V^+(X)\cap H^{2,2}(X) = 0.
\end{equation}

\

To obstruct $\mathbb Z/2$-birationality to $\mathbb P^4$, we use the equivariant analog of the fourfold argument of Theorems~\ref{thm:cubic4-irrational} and~\ref{thm:gm4-irrational}. For any representation $E$ of $G\times\mathsf{Hod}_{\overline{\mathbb Q}}$, set $\nu_2(E) := \dim_{\mathbb C}(E_{\mathbb C})_{p-q=2} = [t^2]P_E(t)$ and $\rho^G(E) := \dim_{\overline{\mathbb Q}} E^{G\times\mathsf{Hod}_{\overline{\mathbb Q}}}$.

\begin{theorem}[{\cite[Theorem~5.6 and Corollary~5.7]{fay2026equivariantverra}}]\label{thm:g-verra-evaluated-obstruction}
Let $Y$ be a smooth complex projective fourfold equipped with an action of a finite group $G$. If $Y$ is $G$-birational to $\mathbb P^4$ equipped with any regular $G$-action, then every coarse $G$-equivariant atom $E$ of $Y$ satisfies
\begin{equation}\label{eq:g-verra-necessary-inequality}
  \nu_2(E) = 0 \qquad\text{or}\qquad \rho^G(E) \ge 3.
\end{equation}
Consequently, if at some evaluation point $b_0\in C_Y(\mathbf{k})$ the operator $\boldsymbol\kappa_{b_0}$ has a separated eigenvalue cluster $\mathcal V$ satisfying $\nu_2(\mathcal V) = 1$ and $\rho^G(\mathcal V) \le 2$, then $Y$ is not $G$-birational to $\mathbb P^4$ with any regular $G$-action.
\end{theorem}
\begin{proof}
In an equivariant weak factorization between $Y$ and $\mathbb P^4$, all blowup centers have dimension at most $2$. Because every regular $G$-action on $\mathbb P^4$ acts trivially on $H^*(\mathbb P^4,\mathbb Q)$, all coarse atoms of $\mathbb P^4$ have $\nu_2 = 0$, as do all coarse atoms of varieties of dimension $\le 1$ and of surfaces with $p_{\mathsf g}=0$ (Table~\ref{tab:atoms-dim-2}). For any smooth surface $S$ with $\kappa(S)\ge 0$ and $p_{\mathsf g}(S)>0$ stabilized by $H\le G$, the $(-1)$-curves on $S$ are pairwise disjoint and can be contracted in $H$-orbits. Repeating this operation gives the unique smooth minimal model $S_{\min}$, stripping only $\nu_2=0$ point-orbit atoms by Theorem~\ref{thm:g-blowup}(1). Any coarse $G$-atom $E$ from dimension $\le 2$ with $\nu_2(E) > 0$ must therefore arise from a transitive $G$-orbit $G\times_H S_{\min}$ of a smooth minimal surface $S_{\min}$ with $\kappa(S_{\min})\ge 0$ and $p_{\mathsf g}(S_{\min})>0$. By Lemma~\ref{lem:nef-canonical}, $E = \operatorname{Ind}_H^G H^*(S_{\min},\overline{\mathbb Q})$. Since $H^0(S_{\min})$, an $H$-averaged ample class in $H^2(S_{\min})^H$, and $H^4(S_{\min})$ are linearly independent $(H\times\mathsf{Hod})$-invariant classes, Frobenius reciprocity gives $\rho^G(E) = \dim H^*(S_{\min})^{H\times\mathsf{Hod}} \ge 3$, establishing~\eqref{eq:g-verra-necessary-inequality}.

Finally, if a separated cluster $\mathcal V$ at $b_0\in C_Y(\mathbf{k})$ satisfies $\nu_2(\mathcal V)=1$ and $\rho^G(\mathcal V)\le 2$, then at a nearby generic point $b\in\mathcal U_Y^G(\mathbf{k})$ the cluster $\mathcal V$ decomposes into a direct sum of generic coarse $G$-atoms; the unique summand $E$ carrying the one-dimensional $p-q=2$ subspace satisfies $\nu_2(E)=1$ and $\rho^G(E)\le\rho^G(\mathcal V)\le 2$, violating~\eqref{eq:g-verra-necessary-inequality}.
\end{proof}

We now evaluate $\boldsymbol\kappa_{\mathrm{small}} = c_1(T_X)\star_{\mathrm{small}}(-)$ for a symmetric Verra fourfold $X$ at a $G$-invariant diagonal point $Q_1=Q_2=q\neq 0$ of $B_{X,\mathrm{small}}^G$. The $9$-dimensional ambient cohomology $A := \pi^* H^*(\mathbb P^2\times\mathbb P^2,\mathbb Q)\subset H^*(X,\mathbb Q)$ splits into the $6$-dimensional $\sigma^*$-invariant subspace $A^+$ and the $3$-dimensional anti-invariant subspace $A^-$ with ordered bases
\[
\begin{aligned}
  \mathcal B_+ &= \bigl(1,\, H,\, H_1^2+H_2^2,\, H_1H_2,\, H_1^2H_2+H_1H_2^2,\, H_1^2H_2^2\bigr),\\
  \mathcal B_- &= \bigl(H_1-H_2,\, H_1^2-H_2^2,\, H_1^2H_2-H_1H_2^2\bigr),
\end{aligned}
\]
where $H := H_1+H_2$. Restricting the ambient operator of \cite[Proposition~13]{benedettiGuereManivelPerrin2026Verra} to $\mathcal B_+$ and $\mathcal B_-$ at $Q_1=Q_2=q$ shows that small quantum multiplication by $H$ preserves $A^+$ and $A^-$ with matrices\footnote{Note that the signs in $M_-(q)$ differ from those printed in \cite[Proposition~6.1]{fay2026equivariantverra}: writing $(b_1,b_2,b_3)=\mathcal B_-$, direct evaluation gives $H\star b_2 = b_3 - 2qb_1$ and $H\star b_3 = -2qb_2$.}
\begin{align}
  M_+(q) &= \begin{pmatrix}
    0 & 4q & 0 & 0 & 32q^2 & 0 \\
    1 & 0 & 6q & 2q & 0 & 16q^2 \\
    0 & 1 & 0 & 0 & 6q & 0 \\
    0 & 2 & 0 & 0 & 4q & 0 \\
    0 & 0 & 1 & 1 & 0 & 2q \\
    0 & 0 & 0 & 0 & 2 & 0
  \end{pmatrix}, \label{eq:g-verra-small-plus} \\[4pt]
  M_-(q) &= \begin{pmatrix}
    0 & -2q & 0 \\
    1 & 0 & -2q \\
    0 & 1 & 0
  \end{pmatrix}. \label{eq:g-verra-small-minus}
\end{align}
Since $c_1(T_X) = 2H$, the restriction of $\boldsymbol\kappa_{\mathrm{small}}$ to $A = A^+\oplus A^-$ is $2M_+(q)\oplus 2M_-(q)$, with characteristic polynomials $\det(\lambda I - 2M_+(q)) = \lambda^2(\lambda^2-128q)(\lambda^2+16q)$ and $\det(\lambda I - 2M_-(q)) = \lambda(\lambda^2+16q)$, so
\begin{equation}\label{eq:g-verra-ambient-charpoly}
  \det\bigl(\lambda I - \boldsymbol\kappa_{\mathrm{small}}|_A\bigr) = \lambda^3(\lambda^2-128q)(\lambda^2+16q)^2.
\end{equation}
Furthermore, by \cite[Proposition~6.3]{fay2026equivariantverra}, $\boldsymbol\kappa_{\mathrm{small}}$ annihilates the $21$-dimensional ambient-primitive subspace $V(X) = V^+(X)\oplus V^-(X)$. At $q\neq 0$, $\operatorname{rk} M_+(q)=4$, so the $2$-dimensional $0$-eigenspace $\ker(M_+(q))$ is semisimple ($\ker(M_+(q)^2)=\ker(M_+(q))$). The zero generalized eigenspace $\mathcal V_0$ of $\boldsymbol\kappa_{\mathrm{small}}$ on $H^*(X)$ therefore has dimension $3+21=24$, decomposing into a $G$-invariant part $\ker(M_+(q))\oplus V^+(X)$ of dimension $2+14=16$ and a $G$-anti-invariant part $\ker(M_-(q))\oplus V^-(X)$ of dimension $1+7=8$.

When $X$ is $\mathbb Z/2$-Hodge-general~\eqref{eq:g-verra-equiv-hodge-general}, $V^+(X)^{\mathsf{Hod}} = 0$ whereas $V^-(X)^{\mathsf{Hod}} = V^-(X)$ has dimension $7$. Consequently, the zero cluster $\mathcal V_0$ has
\begin{equation}\label{eq:g-verra-final-invariants}
  \nu_2(\mathcal V_0) = h^{3,1}(X) = 1,\qquad \rho(\mathcal V_0) = 3 + 7 = 10,\qquad \rho^G(\mathcal V_0) = \dim\ker\bigl(M_+(q)\bigr) = 2.
\end{equation}
While the non-equivariant Hodge-invariant rank $\rho(\mathcal V_0) = 10$ satisfies the non-equivariant surface bound $\rho\ge 3$ of Section~\ref{sec:atoms-small-dim}, the $G$-invariant rank $\rho^G(\mathcal V_0) = 2$ violates the equivariant bound $\rho^G\ge 3$ of Theorem~\ref{thm:g-verra-evaluated-obstruction}. Applying Theorem~\ref{thm:g-verra-evaluated-obstruction} yields:

\begin{theorem}[{\cite[Theorem~6.4]{fay2026equivariantverra}}]\label{thm:g-verra-irrational}
A $\mathbb Z/2$-Hodge-general smooth symmetric Verra fourfold $(X,\sigma)$, and in particular a very general smooth symmetric Verra fourfold, is not $\mathbb Z/2$-birational to $\mathbb P^4$ equipped with any regular involution.
\end{theorem}

\begin{remark}\label{rmk:g-verra-distinction}
Theorem~\ref{thm:g-verra-irrational} obstructs $\mathbb Z/2$-equivariant rationality for the pair $(X,\sigma)$ (for the non-equivariant irrationality argument using the transcendental-lattice isometry of \cite[Proposition~26]{Guere2026IntegralHodgeAtoms}, see \cite[Corollary~28]{Guere2026IntegralHodgeAtoms}, the discussion following Theorem~\ref{thm:gm-rational-k3}, and Section~\ref{sec:sod-kuznetsov-2026}). At the same time, the fixed surface $F = X^\sigma$ (a del Pezzo surface of degree $2$ with $\dim H^*(F) = 10$) and its normal bundle $N_{F/X}$ (on which $\sigma$ acts by $-1$, giving orbifold age $\frac{1}{2}+\frac{1}{2}=1$) carry geometric data outside $H^*(X)^G$, motivating the passage to orbifold quantum cohomology on $[X/G]$ in the next section.
\end{remark}

\section{Orbifolds and quantum Chen--Ruan cohomology}
\label{sec:framework}

In Sections~\ref{sec:g-hodge-atoms}--\ref{sec:g-verra}, $G$-equivariant Hodge atoms record the $(G\times\mathsf{Hod})$-representation $H^*(X,\mathbb Q)$ and its quantum multiplication, whereas the fixed-locus strata $X^g$ ($g\neq 1$) and the eigenvalues of $g$ on $N_{X^g/X}$ used in Burnside invariants \cite{kontsevich2021equivariant,kresch2022burnside} are not visible in $H^*(X,\mathbb Q)^G$ (Remark~\ref{rmk:g-verra-distinction}). Introduced as $V$-manifolds by Satake \cite{satake1956generalization} and studied with twisted sectors in string theory by Dixon, Harvey, Vafa, and Witten \cite{DIXON1985678, DIXON1986285} (and via stringy invariants and motivic integration in \cite{Batyrev:1997hj, Yasuda2004}), orbifolds carry a cohomology ring and genus-zero Gromov--Witten theory constructed symplectically by Chen and Ruan \cite{ChenRuan2002OrbifoldGW, Chen2004} and algebro-geometrically on smooth Deligne--Mumford stacks by Fantechi--G\"ottsche \cite{fantechi}, Abramovich--Corti--Vistoli \cite{ACV2003}, Jarvis--Kaufmann--Kimura \cite{Jarvis2005}, and Abramovich--Graber--Vistoli \cite{AGV2008} (see also \cite{BorisovChenSmith2005,adem_leida_ruan_2007}). Next, we quickly recall some facts about this theory for global quotient stacks.

\subsection{Global quotient orbifolds, inertia stacks, and the age grading}
\label{ss:orbifold-basics}\label{ss:orbifold-pi1}\label{ss:orbifold-inertia}\label{ss:orbifold-age}

Let $G$ be a finite group acting regularly on a smooth complex projective variety $X$, and let $\mathcal X:= [X/G]$ be the associated smooth proper Deligne--Mumford global quotient stack, with coarse moduli morphism $\pi_{\mathrm{coarse}}\colon [X/G]\to X/G$. Over a scheme $S$, the groupoid $[X/G](S)$ consists of principal $G$-bundles $P\to S$ equipped with a $G$-equivariant morphism $P\to X$, and the automorphism group of a geometric point $x\in X(\mathbb C)$ in $[X/G]$ is its stabilizer $G_x = \{g\in G \mid gx = x\}$. 

The \emph{inertia stack} $I\mathcal X := \mathcal X\times_{\mathcal X\times\mathcal X}\mathcal X$ of a Deligne--Mumford stack $\mathcal X$ parameterizes pairs $(x,\gamma)$ consisting of an object $x\in\mathcal X$ and an automorphism $\gamma\in\mathrm{Aut}_{\mathcal X}(x)$. For $\mathcal X = [X/G]$, the group $G$ acts on $\bigsqcup_{g\in G}\{(x,g)\in X\times G\mid gx=x\}$ by $h\cdot(x,g)=(hx,hgh^{-1})$. Choosing representatives $g$ for the conjugacy classes $[g]\subset G$ with centralizers $C(g)\le G$ decomposes the inertia stack into open and closed substacks
\begin{equation}\label{eq:orbifold-inertia}
  I[X/G] \;\cong\; \left[\left(\coprod_{g\in G} X^g\right)\Bigg/ G\right] \;\cong\; \coprod_{[g]} \bigl[X^g/C(g)\bigr],
\end{equation}
equipped with the canonical inversion involution $\iota\colon I[X/G]\xrightarrow{\sim} I[X/G]$ sending $(x,g)\mapsto(x,g^{-1})$. The component for $g=1$ is the \emph{untwisted sector} $[X/G]$, and the components for $g\neq 1$ are the \emph{twisted sectors}. As a rational vector space, the \emph{Chen--Ruan orbifold cohomology} of $[X/G]$ is the cohomology of its inertia stack:
\begin{equation}\label{eq:CR-formula}
  H^*_{\mathrm{CR}}\bigl([X/G],\mathbb Q\bigr) \;:=\; H^*\bigl(I[X/G],\mathbb Q\bigr) \;\cong\; \bigoplus_{[g]} H^*(X^g,\mathbb Q)^{C(g)}.
\end{equation}

To define the rational grading and Poincar\'e pairing on $H^*_{\mathrm{CR}}([X/G],\mathbb Q)$, let $F\subset X^g$ be a connected component of the fixed locus of an element $g\in G$ of order $r$. At any point $x\in F$, $g$ acts on $T_x X$ with eigenvalues $\exp(2\pi\mathbf i m_j/r)$ for unique integers $0\le m_j < r$ ($1\le j\le \dim_{\mathbb C}X$), where $m_j=0$ on $T_x F$ and $1\le m_j < r$ on $N_{F/X,x}$. The \emph{age} (or degree-shifting number) of $g$ along $F$ is the locally constant rational number
\[
  \operatorname{age}_F(g) := \sum_{j=1}^{\dim_{\mathbb C}X} \frac{m_j}{r} \in \mathbb Q_{\ge 0}.
\]
Because the nonzero exponents of $g^{-1}$ on $N_{F/X,x}$ are $r-m_j$, the ages of $g$ and $g^{-1}$ along $F\subset X^g=X^{g^{-1}}$ satisfy
\begin{equation}\label{eq:age-inverse}
  \operatorname{age}_F(g) + \operatorname{age}_F(g^{-1}) = \operatorname{codim}_X(F).
\end{equation}
A homogeneous class $\alpha\in H^k(F,\mathbb Q)^{C(g)_F}$ (where $C(g)_F\le C(g)$ denotes the stabilizer of $F$) is assigned the rational \emph{Chen--Ruan degree}
\[
  \deg_{\mathrm{CR}}(\alpha) := k + 2\operatorname{age}_F(g),
\]
while Koszul signs use the ordinary cohomological parity $k\bmod 2$ \cite[\S1]{fantechi} (for instance, the fundamental class in $H^0(F)$ of a sector of age $1/2$ is even and has Chen--Ruan degree $1$). Geometrically, the shift by $2\operatorname{age}_F(g)$ restores ambient Poincar\'e duality on $[X/G]$: if $\alpha\in H^k(F)$ lies in the $g$-sector and $\beta\in H^{2\dim_{\mathbb C}F - k}(F)$ in the $g^{-1}$-sector, so that they have complementary degrees on $F$, then~\eqref{eq:age-inverse} gives
\[
  \deg_{\mathrm{CR}}(\alpha) + \deg_{\mathrm{CR}}(\beta)
  = \bigl(k + 2\operatorname{age}_F(g)\bigr) + \bigl(2\dim_{\mathbb C}F - k + 2\operatorname{age}_F(g^{-1})\bigr)
  = 2\dim_{\mathbb C}X.
\]
Accordingly, the \emph{orbifold Poincar\'{e} pairing}
\begin{equation}\label{eq:orbifold-poincare}
  \eta_{\mathrm{CR}}(\alpha,\beta) \;:=\; \int_{I\mathcal X} \alpha\cup\iota^*\beta
\end{equation}
pairs the $[g]$-sector nondegenerately with the $[g^{-1}]$-sector, contributing $|C(g)_F|^{-1}\int_F\alpha\cup\iota^*\beta$ on one representative $F$ of each $C(g)$-orbit of connected components of $X^g$, and vanishes between all other sector pairs \cite[Proposition~3.3.1]{Chen2004}, \cite[\S1]{fantechi}.

\begin{remark}\label{rmk:orbifold-Hodge-age}
For each $g\in G$, the cohomology $H^k(X^g,\mathbb Q)$ carries a pure polarizable $\mathbb Q$-Hodge structure of weight $k$, hence an algebraic action of $\mathsf{Hod}$ commuting with $C(g)$. Because fractional ages $\operatorname{age}_F(g)\in\mathbb Q\setminus\mathbb Z$ do not correspond to integer Tate twists in $\mathcal{HS}$, the $\mathsf{Hod}$-representation on $H^*(X^g,\mathbb Q)$ and the rational age $\operatorname{age}_F(g)$ on each connected component $F\subset X^g$ are recorded as separate invariants.
\end{remark}

\subsection{Twisted curves, rigidified inertia, and orbifold Gromov--Witten invariants}
\label{ss:twisted-stable-maps}

To define Gromov--Witten invariants of $\mathcal X = [X/G]$ in algebraic geometry, ordinary nodal curves are replaced by twisted nodal curves so that morphisms into $\mathcal X$ are representable \cite{ACV2003, AGV2008}.

An $n$-pointed \emph{twisted curve} $(\mathcal C;\Sigma_1,\dots,\Sigma_n)$ over $\mathbb C$ is a connected proper one-dimensional tame Deligne--Mumford stack $\mathcal C$ with nodal coarse moduli curve $\pi\colon\mathcal C\to C$ and $n$ disjoint closed residual-gerbe markings $\Sigma_i\subset\mathcal C^{\mathrm{sm}}$ ($1\le i\le n$) such that $\pi$ is an isomorphism outside the markings and nodes, each marking has an \'etale neighborhood isomorphic to $[\operatorname{Spec}\mathbb C[z]/\mu_{r_i}]$ with $\zeta\cdot z = \zeta z$ (banding $\Sigma_i\simeq B\mu_{r_i}$ by the character of $\mu_{r_i}$ on the tangent line of the twisted curve $\mathcal C$ at $\Sigma_i$, i.e., on the uniformizing chart $\operatorname{Spec}\mathbb C[z]$; the coarse coordinate $z^{r_i}$ at $p_i=\pi(\Sigma_i)$ is $\mu_{r_i}$-invariant), and each node is \emph{balanced}, meaning that it admits an \'etale chart
\begin{equation}\label{eq:balanced-node}
  \left[\operatorname{Spec}\frac{\mathbb C[x,y]}{(xy)}\,\Bigg/\,\mu_\ell\right],\qquad \zeta\cdot(x,y) = (\zeta x,\zeta^{-1}y).
\end{equation}
A \emph{twisted stable map} of genus $g$ and coarse degree $\overline\beta\in\mathsf{NE}(X/G,\mathbb Z)$ to $\mathcal X=[X/G]$ is a representable morphism $f\colon\mathcal C\to\mathcal X$ from an $n$-pointed genus-$g$ twisted curve whose induced coarse map $\overline f\colon C\to X/G$ is an ordinary $n$-pointed stable map of class $\overline\beta$ \cite[\S4]{AGV2008}. Equivalently, pulling back the principal $G$-bundle $X\to[X/G]$ along $f$ yields a balanced \emph{admissible $G$-cover} $E\to C$ (a nodal curve with $G$-action, principal outside the markings and nodes and balanced at every node) equipped with a $G$-equivariant morphism $\tilde f\colon E\to X$ \cite{ACV2003, Jarvis2005}.

Twisted stable maps form a proper Deligne--Mumford stack $\overline{\mathcal M}_{g,n}(\mathcal X,\overline\beta)$ \cite[\S4.3]{AGV2008}. Restricting $f$ to the $i$-th banded marking gerbe $\Sigma_i\simeq B\mu_{r_i}$ produces a representable morphism $B\mu_{r_i}\to\mathcal X$ \cite[Theorem~4.2.1]{AGV2008}, and quotienting out the central $\mu_{r_i}$-automorphisms lands in the \emph{rigidified cyclotomic inertia stack} $\overline{\mathcal I}_\mu(\mathcal X) = \bigsqcup_{r\ge 1}\overline{\mathcal I}_{\mu_r}(\mathcal X)$ \cite[\S3.4]{AGV2008}, defining canonical evaluation maps
\[
  \mathrm{ev}_i\colon \overline{\mathcal M}_{g,n}(\mathcal X,\overline\beta) \longrightarrow \overline{\mathcal I}_\mu(\mathcal X),
  \qquad
  \check{\mathrm{ev}}_i := \iota\circ\mathrm{ev}_i
  \qquad (1\le i\le n).
\]
Over $\mathbb Q$, the $\mu_r$-gerbe projection $\rho\colon I_{\mu_r}(\mathcal X)\to\overline{\mathcal I}_{\mu_r}(\mathcal X)$ has stack degree $1/r$ and induces an isomorphism $\rho^*\colon H^*(\overline{\mathcal I}_\mu(\mathcal X),\mathbb Q)\cong H^*_{\mathrm{CR}}(\mathcal X,\mathbb Q)$, so $\eta_{\mathrm{CR}}(\rho^*\alpha,\rho^*\beta) = \int_{\overline{\mathcal I}_\mu(\mathcal X)} r^{-1}\,\alpha\cup\iota^*\beta$ absorbs the gerbe-order factor $r$ relating Gromov--Witten classes and numbers in \cite[Proposition~6.4.2]{AGV2008}. Decomposing along the target components $\Omega_i\subset I\mathcal X$ (indexed by conjugacy classes $[g_i]$ and $C(g_i)$-orbits of components $F_i\subset X^{g_i}$) splits $\overline{\mathcal M}_{g,n}(\mathcal X,\overline\beta)$ into open and closed substacks $\overline{\mathcal M}_{g,n}(\mathcal X,\overline\beta;\Omega_1,\dots,\Omega_n)$.

At this point the age shift acquires its Riemann--Roch interpretation. Let $\mathcal E := f^* T\mathcal X$ on a twisted curve $\mathcal C$. At the $i$-th stacky marking $\Sigma_i\simeq B\mu_{r_i}$, passing to $\mu_{r_i}$-invariant sections rounds down fractional line-bundle degrees on $C$, subtracting $\operatorname{age}_{F_i}(g_i)$ from the Euler characteristic, whereas at each balanced node~\eqref{eq:balanced-node} the opposite characters on the two branches satisfy $\operatorname{age}_{q'}(\nu^*\mathcal E)+\operatorname{age}_{q''}(\nu^*\mathcal E)=\operatorname{codim}$ and cancel the node-gluing defect \cite[Theorem~7.2.1]{AGV2008}:
\[
  \chi(\mathcal C,f^* T\mathcal X)
  \;=\;
  (1-g)\dim_{\mathbb C}X + \int_{\mathcal C} f^* c_1(T\mathcal X) - \sum_{i=1}^n \operatorname{age}_{F_i}(g_i).
\]
By the relative obstruction theory of \cite[\S4.5]{AGV2008} (and \cite{ChenRuan2002OrbifoldGW} in the symplectic setting), each substack $\overline{\mathcal M}_{g,n}(\mathcal X,\overline\beta;\Omega_1,\dots,\Omega_n)$ carries an algebraic virtual fundamental class $[\overline{\mathcal M}_{g,n}(\mathcal X,\overline\beta;\Omega_1,\dots,\Omega_n)]^{\mathrm{vir}}$ of expected complex dimension
\begin{equation}\label{eq:orbifold-vdim}
  \operatorname{vdim}_{\mathbb C} = (1-g)(\dim_{\mathbb C}X - 3) + n + \int_{\overline\beta} c_1(T\mathcal X) - \sum_{i=1}^n \operatorname{age}_{F_i}(g_i),
\end{equation}
where $\int_{\overline\beta} c_1(T\mathcal X) := \int_{\mathcal C} f^* c_1(T\mathcal X)\in\mathbb Q$. Pulling back cohomology classes $\alpha_i\in H^*_{\mathrm{CR}}(\mathcal X,\mathbb Q)$ (and optional cotangent-line classes $\psi_i = c_1(L_i)$ pulled back from the coarse moduli stack $\overline{\mathcal M}_{g,n}(X/G,\overline\beta)$) defines the genus-zero \emph{orbifold Gromov--Witten correlators}
\begin{equation}\label{eq:orbifold-gw-correlator}
  \langle\alpha_1,\dots,\alpha_n\rangle^{\mathcal X}_{0,n,\overline\beta}
  \;:=\;
  \int_{[\overline{\mathcal M}_{0,n}(\mathcal X,\overline\beta)]^{\mathrm{vir}}}
  \mathrm{ev}_1^*\alpha_1 \cup \cdots \cup \mathrm{ev}_n^*\alpha_n \;\in\; \mathbb Q,
\end{equation}
which vanish unless $\sum_{i=1}^n \deg_{\mathrm{CR}}(\alpha_i) = 2\bigl(\dim_{\mathbb C}X - 3 + n + \int_{\overline\beta} c_1(T\mathcal X)\bigr)$.

\subsection{Quantum Chen--Ruan cohomology}
\label{ss:orbifold-quantum}

Even for constant maps ($\overline\beta=0$, $n=3$), the three-point correlator~\eqref{eq:orbifold-gw-correlator} defines a nontrivial product across twisted sectors. Specifically, a three-pointed genus-zero twisted cover of $\mathbb P^1$ with monodromies $(g_1,g_2,g_3)$ ($g_1 g_2 g_3 = 1$) mapped constantly into $\mathcal X=[X/G]$ factors through the fixed locus $X^{\langle g_1,g_2\rangle}$. Over each connected component $U\subseteq X^{\langle g_1,g_2\rangle}$, the excess obstruction bundle $\mathcal O\mathrm{bs}_{g_1,g_2} := R^1\pi_* f^* T\mathcal X$ has fiber $H^1(\mathcal C,T_x X)$ of complex rank
\[
  \operatorname{rk}_{\mathbb C}\mathcal O\mathrm{bs}_{g_1,g_2}\big|_U
  \;=\;
  \operatorname{age}(g_1) + \operatorname{age}(g_2) + \operatorname{age}(g_3) - \operatorname{codim}_X(U) \;\in\; \mathbb Z_{\ge 0},
\]
and capping with $c_{\mathrm{top}}(\mathcal O\mathrm{bs}_{g_1,g_2})$ defines the associative, $\deg_{\mathrm{CR}}$-homogeneous \emph{Chen--Ruan cup product} $\alpha_1\cup_{\mathrm{CR}}\alpha_2$ characterized by $\eta_{\mathrm{CR}}(\alpha_1\cup_{\mathrm{CR}}\alpha_2,\alpha_3) = \langle\alpha_1,\alpha_2,\alpha_3\rangle^{\mathcal X}_{0,3,0}$ \cite[Theorems~4.1.5 and~4.1.7]{Chen2004}, \cite[Lemma~1.12 and Theorem~1.18]{fantechi}.

Incorporating all curve classes $\overline\beta\in\mathsf{NE}(X/G,\mathbb Z)$ over an orbifold Novikov ring $\Lambda_{\mathrm{orb}}$ with formal symbols $q^{\overline\beta}$ of degree $\deg(q^{\overline\beta}) := 2\int_{\overline\beta} c_1(T\mathcal X)$, choose a homogeneous basis $\{\phi_a\}$ of $H^*_{\mathrm{CR}}(\mathcal X,\mathbb Q)$ with formal coordinates $\tau = \sum_a t_a\phi_a$. The \emph{big quantum Chen--Ruan product} $\star_\tau$ is characterized by
\begin{equation}\label{eq:orbifold-quantum-product}
  \eta_{\mathrm{CR}}(\alpha\star_\tau\beta,\gamma)
  \;:=\;
  \sum_{m\ge 0}\sum_{\overline\beta\in\mathsf{NE}(X/G,\mathbb Z)}
  \frac{q^{\overline\beta}}{m!}\,\langle\alpha,\beta,\gamma,\tau,\dots,\tau\rangle^{\mathcal X}_{0,m+3,\overline\beta},
\end{equation}
specializing at $\tau=0$ to the small quantum Chen--Ruan product and at $\tau=q=0$ to $\cup_{\mathrm{CR}}$. By the Splitting Axiom at balanced twisted nodes (summing over dual inertia sectors via $\check{\mathrm{ev}} = \iota\circ\mathrm{ev}$), $\star_\tau$ satisfies the WDVV equations and makes $\bigl(H^*_{\mathrm{CR}}(\mathcal X),\star_\tau,\eta_{\mathrm{CR}},\mathbf{1}_{\mathcal X}\bigr)$ a supercommutative, associative, unital Frobenius algebra \cite[Theorems~6.3.2 and~7.4.1]{AGV2008}, \cite[Theorem~3.4.3]{ChenRuan2002OrbifoldGW}. It satisfies the Fundamental Class and String equations for $\mathbf{1}_{\mathcal X}\in H^0(X)^G$, while the Divisor Axiom
\[
  \langle D,\alpha_1,\dots,\alpha_n\rangle^{\mathcal X}_{0,n+1,\overline\beta}
  \;=\;
  \left(\int_{\overline\beta} D\right)\langle\alpha_1,\dots,\alpha_n\rangle^{\mathcal X}_{0,n,\overline\beta}
  \qquad (\overline\beta\neq 0 \text{ or } n\ge 3)
\]
holds for \emph{untwisted} divisor classes $D\in H^2(X,\mathbb Q)^G$ (pulled back from $X/G$ without stacky marking ramification, whereas twisted classes of Chen--Ruan degree $2$ enforce nontrivial stabilizer monodromy and do not integrate over $\overline\beta$ \cite[Theorem~3.4.2]{ChenRuan2002OrbifoldGW}). With the grading operator $\mathsf{Gr}_{\mathrm{CR}}(\phi_a) := \frac{1}{2}(\deg_{\mathrm{CR}}\phi_a - \dim_{\mathbb C}X)\phi_a$ and the \emph{orbifold Euler vector field}
\begin{equation}\label{eq:orbifold-Euler-formula}
  \mathsf{Eu}_{\mathcal X} := c_1(T\mathcal X) + \sum_a \left(1 - \frac{\deg_{\mathrm{CR}}\phi_a}{2}\right) t_a\phi_a,
\end{equation}
the trivialized bundle $H^*_{\mathrm{CR}}(\mathcal X)\times\mathbb D_u$ over the formal parameter space (with $u$ a formal variable) carries the flat formal \emph{orbifold A-model connection}
\begin{equation}\label{eq:orbifold-a-connection}
  \nabla_{\partial_u}
  =
  \partial_u + \frac{\mathsf{Eu}_{\mathcal X}\star_\tau(-)}{u^2} + \frac{\mathsf{Gr}_{\mathrm{CR}}}{u},
  \qquad
  \nabla_{\partial_{t_a}}
  =
  \partial_{t_a} - \frac{\phi_a\star_\tau(-)}{u}.
\end{equation}

Over the non-Archimedean field $\mathbf k$ of~\eqref{eq:puiseux}, these formal series converge near the untwisted small-quantum locus by the same coefficient estimate as in the ordinary case (Lemma~\ref{lem:GW-analyticity}):

\begin{lemma}\label{lem:orbifold-analyticity}
Absorb the untwisted divisor coordinates into the Novikov variables $Q^{\overline\beta}$ by the Divisor Axiom, and let $t_0$ be the coordinate dual to $\mathbf 1_{\mathcal X}$. Then the genus-zero orbifold Gromov--Witten potential of $\mathcal X=[X/G]$ and all its iterated coordinate derivatives converge, coefficientwise in the odd coordinates, on the $\mathbf k$-analytic domain where $-\log|Q|$ lies in the ample cone of the coarse space $X/G$, the coordinate $t_0$ is arbitrary, and every other even coordinate, untwisted or twisted, satisfies $|t_a|<1$. In particular, the orbifold quantum product~\eqref{eq:orbifold-quantum-product} and the orbifold A-model connection~\eqref{eq:orbifold-a-connection} converge on a neighborhood of the untwisted small-quantum locus.
\end{lemma}
\begin{proof}
Fix an ample class $A$ on the projective coarse space $X/G$, a compact box $K$ in its ample cone, radii $0<r_a<1$ for the even coordinates other than $t_0$, and $R>0$. As in the ordinary case, compactness of $K$ gives $\varepsilon>0$ such that $|Q^{\overline\beta}|\le e^{-\varepsilon A\cdot\overline\beta}$ for every effective coarse curve class $\overline\beta$ on the closed domain cut out by $K$, $|t_a|\le r_a$, and $|t_0|\le R$. Orbifold Gromov--Witten correlators and factorial denominators are rational, hence have absolute value at most $1$ in $\mathbf k$, and the Fundamental Class Axiom bounds the degree in $t_0$ by three. Working coefficientwise in the finitely many odd monomials, every term with even multi-index $\nu$ in the remaining coordinates is therefore bounded by $\max\{1,R^3\}\,e^{-\varepsilon A\cdot\overline\beta}\prod_ar_a^{\nu_a}$. Since only finitely many effective coarse classes have bounded $A$-degree, the basis $\{\phi_a\}$ of $H^*_{\mathrm{CR}}(\mathcal X)$ is finite, and only finitely many multi-indices make this bound exceed a given positive number, the terms tend uniformly to zero. This also covers the degree-zero part, which, unlike in the ordinary case, can be an infinite series in the twisted coordinates. Differentiation preserves these estimates, and the closed domains above cover the open domain of the statement.
\end{proof}

The group-theoretic constraint of admissible $G$-covers governs which sectors interact under~\eqref{eq:orbifold-quantum-product}:

\begin{lemma}[{\cite[Lemma~4.1]{cavenaghi2026atomsmeetsymbols}}]\label{lem:CR-selection}
A genus-zero orbifold correlator $\langle\alpha_1,\dots,\alpha_n\rangle^{[X/G]}_{0,n,\overline\beta}$ with insertions $\alpha_i$ supported in conjugacy classes $[g_i]$ vanishes unless there exist representatives $g_i'\in [g_i]$ such that
\[
  g_1' g_2' \cdots g_n' = 1 \quad\text{in } G.
\]
\end{lemma}
\begin{proof}
On each smooth rational component $\mathbb P^1\setminus\{x_1,\dots,x_m\}$ of the normalization of $\mathcal C$, the principal $G$-bundle is classified by a monodromy representation $\pi_1(\mathbb P^1\setminus\{x_1,\dots,x_m\})\to G$, for which the product of standard loops around the punctures is trivial. Inducting over the dual tree of the genus-zero curve $\mathcal C$ and canceling the mutually inverse monodromies at each balanced node~\eqref{eq:balanced-node} yields $g_1'\cdots g_n'=1$.
\end{proof}

When all insertions and parameters lie in the untwisted sector $g_i=1$, induction from the leaves of the dual tree in Lemma~\ref{lem:CR-selection} forces the nodal monodromies at every node to be trivial, so the admissible $G$-cover over the genus-zero nodal curve $C$ is trivial ($E\cong C\times G$). Writing $p\colon X\to X/G$ for the quotient morphism, choosing a trivialization of $E$ identifies a representable map $\mathcal C\to [X/G]$ with an ordinary stable map $C\to X$, while changing the trivialization acts by $G$, so the untwisted orbifold moduli stack of coarse degree $\overline\beta$ is the stack quotient by $G$ of $\bigsqcup_{p_*\beta=\overline\beta}\overline{\mathcal M}_{0,n}(X,\beta)$. For $G$-invariant insertions, each degree-$\overline\beta$ orbifold correlator therefore equals $|G|^{-1}$ times the sum of the ordinary correlators on $X$ over all classes $\beta$ with $p_*\beta=\overline\beta$, and this $|G|^{-1}$ factor cancels identically against the $|G|^{-1}$ normalization of the orbifold Poincar\'{e} pairing~\eqref{eq:orbifold-poincare} on the untwisted sector. Under the compatible Novikov specialization $q^\beta \mapsto Q^{p_*\beta}$, the untwisted orbifold product thus recovers the $G$-invariant ordinary quantum product on $H^*(X)^G$. Using the non-Archimedean convergence of Lemma~\ref{lem:orbifold-analyticity} around the untwisted locus and identifying the invariant torus coordinates along the distinguished component $C_X\subset B_X^G$ (after finite monomial base change when needed to compare character lattices), we obtain the $\mathsf{Hod}$-equivariant \emph{untwisted-slice embedding}
\begin{equation}\label{eq:orbifold-untwisted-base}
  i_X\colon B_X^G \lhook\joinrel\longrightarrow B_{[X/G]}.
\end{equation}
To keep the notation light, $B_X^G$ in~\eqref{eq:orbifold-untwisted-base} and below stands for this domain, namely the component $C_X$, base-changed along that finite monomial map when the two character lattices differ; its image $i_X(B_X^G)$ is the \emph{untwisted slice}. This embedding endows every twisted sector with a module structure over the untwisted quantum ring:

\begin{corollary}[{\cite[Corollary~4.2]{cavenaghi2026atomsmeetsymbols}}]\label{cor:cr-sector-module}
At any untwisted point $b\in B_X^G(\mathbf{k})$, orbifold quantum multiplication by the untwisted algebra $A_b := (H^*(X)^G,\star_b)$ preserves each sector $H^*(X^g)^{C(g)}$, making $H^*(X^g)^{C(g)}$ a unital $A_b$-module (equivariantly for $\mathsf{Hod}_{\mathbf{k}}$ when $b\in B_X^{G\times\mathsf{Hod}}(\mathbf{k})$). In particular, every eigenvalue of the untwisted Euler operator $\boldsymbol\kappa_b = \mathsf{Eu}_b\star_b(-)$ acting on $H^*(X^g)^{C(g)}$ belongs to $\operatorname{spec}(\boldsymbol\kappa_b|_{H^*(X)^G})$.
\end{corollary}
\begin{proof}
By Lemma~\ref{lem:CR-selection}, a genus-zero correlator with untwisted parameter insertions, one untwisted class ($g_1=1$), and one class in the $[g]$-sector ($g_2=g$) can be nonzero only if the third insertion lies in $[g^{-1}]$. Dualizing with respect to the orbifold Poincar\'{e} pairing~\eqref{eq:orbifold-poincare} (which pairs $[g^{-1}]$ with $[g]$) shows that $A_b\star_b H^*(X^g)^{C(g)}\subseteq H^*(X^g)^{C(g)}$, and associativity of $\star_b$ gives the unital module structure. Since the minimal polynomial of $\mathsf{Eu}_b\in A_b$ on any unital $A_b$-module divides its minimal polynomial on $A_b$, no new eigenvalues appear on $H^*(X^g)^{C(g)}$.
\end{proof}

\section{Chen--Ruan atoms}
\label{sec:invariants}

We now explain what a full theory of \emph{Chen--Ruan Hodge atoms} on $\mathcal X=[X/G]$ looks like once orbifold blowup comparisons hold (non-Archimedean convergence near the untwisted locus being provided by Lemma~\ref{lem:orbifold-analyticity}), formulate those conjectures precisely, and then show how Chen--Ruan theory enhances the $G$-equivariant Hodge atoms of Section~\ref{sec:g-hodge-atoms} via the atomic sector matrix and across posets of normal subgroup pairs \cite[\S4]{cavenaghi2026atomsmeetsymbols}.

\

By Lemma~\ref{lem:orbifold-analyticity}, the formal orbifold quantum product~\eqref{eq:orbifold-quantum-product} and orbifold A-model connection~\eqref{eq:orbifold-a-connection} of $\mathcal X = [X/G]$ converge on a $\mathsf{Hod}$-equivariant Berkovich $\mathbf{k}$-analytic supermanifold $B_{\mathcal X}$ (built from an orbifold K\"ahler/Novikov tube domain and an open polydisk along a $\mathsf{Hod}$-invariant complement) containing the untwisted slice $i_X(B_X^G)$, defining the maximal orbifold A-model $F$-bundle $(\mathcal H_{\mathcal X},\nabla)$ over $B_{\mathcal X}\times\mathbb D_u$.

Because the virtual fundamental classes $[\overline{\mathcal M}_{0,n}(\mathcal X,\overline\beta)]^{\mathrm{vir}}$ are algebraic Chow classes \cite{AGV2008}, the action of $\mathsf{Hod}$ on $H^*_{\mathrm{CR}}(\mathcal X,\mathbb Q) = \bigoplus_{[g]} H^*(X^g,\mathbb Q)^{C(g)}$ preserves $\eta_{\mathrm{CR}}$, $\star_b$, and $\mathsf{Eu}_{\mathcal X}$ (note that $c_1(T\mathcal X)\in H^2(X,\mathbb Q)^G$ is a rational $(1,1)$-class, and on each twisted component $F\subset X^g$ the $\mathsf{Hod}$-invariant subspace of $H^*(F,\mathbb Q)$ consists of rational $(p,p)$-classes in even ordinary degree $2p$, so the simultaneous $\mathsf{Hod}$-fixed locus $B_{\mathcal X}^{\mathsf{Hod}}\subset B_{\mathcal X}$ is a smooth, purely even analytic space). Let $C_{\mathcal X}\subset B_{\mathcal X}^{\mathsf{Hod}}$ be the connected component containing $i_X(C_X)$.

At any point $b\in C_{\mathcal X}(\mathbf{k})$, the leading irregular endomorphism of~\eqref{eq:orbifold-a-connection} at $u=0$ is the \emph{orbifold Euler operator}
\[
  \boldsymbol\kappa_{\mathcal X,b} \;:=\; \mathsf{Eu}_{\mathcal X,b}\star_b(-) \;\in\; \operatorname{End}_{\mathsf{Hod}_{\mathbf{k}}}\bigl(H^*_{\mathrm{CR}}(\mathcal X,\mathbf{k})\bigr).
\]
By Lemma~\ref{lem:g-spectrum-reduction} applied to the unital supercommutative algebra $(H^*_{\mathrm{CR}}(\mathcal X,\mathbf{k}),\star_b)$ with $K=\mathsf{Hod}_{\mathbf{k}}$, the reduced spectrum of $\boldsymbol\kappa_{\mathcal X,b}$ equals that of its restriction to $H^*_{\mathrm{CR}}(\mathcal X,\mathbf{k})^{\mathsf{Hod}_{\mathbf{k}}}$. Let $\mathcal U_{\mathcal X}\subset C_{\mathcal X}$ be the open dense generic locus where $|\operatorname{spec}(\boldsymbol\kappa_{\mathcal X,b})|$ attains its maximum on $C_{\mathcal X}$:
\begin{enumerate}
  \item For $b\in\mathcal U_{\mathcal X}(\mathbf{k})$ and $\mu\in\operatorname{spec}(\boldsymbol\kappa_{\mathcal X,b})$, the generalized eigenspace $\mathcal V^{\mathrm{CR}}_{\mu,b}\subset H^*_{\mathrm{CR}}(\mathcal X,\mathbf{k})$ is a $\mathsf{Hod}_{\mathbf{k}}$-subrepresentation descending (up to isomorphism, independently of $b\in\mathcal U_{\mathcal X}(\mathbf{k})$) to a $\mathsf{Hod}_{\overline{\mathbb Q}}$-representation $E^{\mathrm{CR},\alpha}$, defining a \emph{coarse Chen--Ruan Hodge atom} $\alpha$ of $\mathcal X$ with $\mathsf{Hod}$-invariant rank $\rho^{\mathrm{CR}}_\alpha := \dim(E^{\mathrm{CR},\alpha})^{\mathsf{Hod}}\ge 1$ and stringy Hochschild--Hodge polynomial $P^{\mathrm{CR}}_\alpha(t)$.
  \item Globally over $\mathcal U_{\mathcal X}$, the connected components $\alpha\in\pi_0(\tilde{\mathcal U}_{\mathcal X})$ of the reduced spectral cover $\pi\colon\tilde{\mathcal U}_{\mathcal X}\to\mathcal U_{\mathcal X}$ (with covering degrees $m_\alpha$) define the \emph{local Chen--Ruan Hodge atoms} of $\mathcal X$. Provided the orbifold blowup and projective-bundle comparisons formulated below hold, quotienting $\bigsqcup_{[\mathcal X]}\pi_0(\tilde{\mathcal U}_{\mathcal X})/\mathrm{Aut}(\mathcal X)$ by the resulting correspondences defines the global set $\mathsf{HAtoms}^{\mathrm{CR}}$ and the \emph{Chen--Ruan chemical formula} $\mathsf{CF}^{\mathrm{CR}}([X/G])\in\mathbb Z_{\ge 0}^{\oplus\mathsf{HAtoms}^{\mathrm{CR}}}$.
\end{enumerate}
The distinction between $\mathsf{CF}^G(X)$ and $\mathsf{CF}^{\mathrm{CR}}([X/G])$ arises because $B_{\mathcal X}^{\mathsf{Hod}}$ contains deformation directions along twisted $(p,p)$-classes in $H^{2p}(X^g,\mathbb Q)^{C(g)}$ ($g\neq 1$): moving away from the untwisted slice $i_X(C_X)$ into $C_{\mathcal X}$ turns on twisted terms in $\mathsf{Eu}_{\mathcal X,b}\star_b(-)$ that mix untwisted and twisted sectors and can split spectral branches that remained coalesced along $B_X^{G\times\mathsf{Hod}}$.

\

Turning the formal orbifold connection~\eqref{eq:orbifold-a-connection} into the birational invariant $\mathsf{CF}^{\mathrm{CR}}([X/G])$ requires an analytic input and a geometric one.

First, one needs \emph{non-Archimedean analytic convergence} of the genus-zero orbifold Gromov--Witten potential $\Phi_{\mathcal X}$ (and hence of the maximal orbifold A-model $F$-bundle $(\mathcal H_{\mathcal X},\nabla)$) on a $\mathsf{Hod}$-invariant Berkovich analytic domain $B_{\mathcal X}$ meeting the untwisted small-quantum locus $i_X(U_1^G)$. Over $\mathbf k$, this is elementary near the untwisted small-quantum locus (Lemma~\ref{lem:orbifold-analyticity}). It should be distinguished from convergence over $\mathbb C$, which holds for toric Deligne--Mumford stacks and global quotients where twisted invariants are controlled by mirror oscillatory integrals or twisted Gromov--Witten theory \cite{coates2008crepantresolutionconjecturetype, IritaniDiscrepant}, but for which general estimates for arbitrary $[X/G]$ remain open, and from analytic continuation of the orbifold $F$-bundle to larger domains.

Second, whereas Theorem~\ref{thm:g-blowup} establishes the equivariant blowup formula on the untwisted sector $H^*(X)^G$, extending Iritani's quantum blowup theorem to the full inertia stack $I[X/G]$ is open; this orbifold comparison is the remaining geometric issue. Its prototype in orbifold Gromov--Witten theory is Ruan's Crepant Resolution Conjecture \cite{LupercioMCKay2004,bryan2007crepantresolutionconjecture, Coates+Ruan} together with the Coates--Corti--Iritani--Tseng theory of twisted invariants and discrepant transformations \cite{coates2008crepantresolutionconjecturetype, Iritani, IritaniDiscrepant} (alongside destackification and orbifold weak factorization in Bergh and Bergh--Rydh \cite{BERGH2018193,bergh2019functorialdestackificationweakfactorization} and orbifold Burnside relations in \cite{kresch2019birational,kresch2023birational}). In the Coates--Iritani--Ruan framework, birational transformations of orbifolds relate A-model quantum connections after analytic continuation in Novikov and stacky parameters and intertwine flat connections and $\mathsf{Hod}$-structures modulo Tate twists, without preserving the numerical Chen--Ruan age grading. Following \cite[Conjectures~4.3--4.5]{cavenaghi2026atomsmeetsymbols}, in a slightly sharpened form (parts (b) and (c) below), the orbifold blowup comparison is formulated directly at the level of A-model $F$-bundles:

\begin{conjecture}[{\cite[Conjectures~4.3--4.5]{cavenaghi2026atomsmeetsymbols}}]\label{conj:cr-blowup-fbundle}\label{conj:cr-untwisted}\label{conj:cr-Iritani}\label{conj:dt-blowup}
Let $G$ be a finite group acting regularly on a smooth complex projective variety $X$, let $Z\subset X$ be a smooth $G$-invariant closed subvariety of constant codimension $c\ge 2$, and set $\widetilde X:= \mathrm{Bl}_Z X$ and $X':= X\sqcup Z^{\sqcup(c-1)}$. By Lemma~\ref{lem:orbifold-analyticity}, the maximal orbifold A-model $F$-bundles of $[\widetilde X/G]$ and $[X'/G]$ converge on analytic domains containing neighborhoods of their untwisted small-quantum loci. Then there exist nonempty connected $\mathsf{Hod}$-invariant analytic subdomains $V_{\widetilde X}\subset B_{[\widetilde X/G]}$ and $V_{X'}\subset B_{[X'/G]}$, an analytic isomorphism $\varphi\colon V_{\widetilde X}\xrightarrow{\sim} V_{X'}$, and an $F$-bundle isomorphism $\Phi$ over $\varphi\times\operatorname{id}_{\mathbb D_u}$ such that:
\begin{enumerate}
\item[(a)] $(\varphi,\Phi)$ intertwines the orbifold A-model connections ($\Phi\nabla = \varphi^*\nabla'\Phi$) and commutes with the $\mathsf{Hod}$-action on the inertia sectors modulo Tate twists;
\item[(b)] $\varphi$ maps the untwisted slice $V_{\widetilde X}\cap i_{\widetilde X}(B_{\widetilde X}^G)$ isomorphically onto $V_{X'}\cap i_{X'}(B_{X'}^G)$; along this slice, $\Phi$ maps the untwisted subbundle, with fiber $H^*(\widetilde X)^G$, onto the untwisted subbundle, with fiber $H^*(X')^G$, and its restriction there coincides with the $G$-invariant part of the $(G\times\mathsf{Hod})$-equivariant Iritani blowup isomorphism of Theorem~\ref{thm:g-blowup}(1); and
\item[(c)] along the untwisted slice, $\Phi$ maps the $[g]$-sector subbundle, with fiber $H^*(\widetilde X^g)^{C(g)}$, onto the $[g]$-sector subbundle of $[X'/G]$ for every conjugacy class $[g]\subset G$ (by Corollary~\ref{cor:cr-sector-module}, each sector subbundle is preserved by the restricted connection, so that $\Phi$ intertwines the module structures over the untwisted quantum algebras), and $(\varphi,\Phi)$ is compatible with the automorphisms of the pair $(X,Z)$ that commute with $G$.
\end{enumerate}
An analogous $\mathsf{Hod}$-equivariant $F$-bundle comparison is conjectured between $[\mathbb P(E)/G]$ and $[X^{\sqcup r}/G]$ for any $G$-linearized vector bundle $E\to X$ of rank $r\ge 2$ \cite[\S4.3]{cavenaghi2026atomsmeetsymbols}.
\end{conjecture}

Notice that restricting $\Phi$ to the untwisted slice does not remove the twisted sectors from its fibers, whose ranks generally differ from those of $H^*(\cdot)^G$. This is why part~(b) is formulated on the untwisted subbundle, while part~(c) records what $\Phi$ does on each twisted sector; the latter is the information used in Section~\ref{ss:orbifold-atomic-matrix}.

\begin{remark}\label{rmk:cr-age-nonpreservation}
In Conjecture~\ref{conj:cr-blowup-fbundle}(a), the intertwining map $\Phi$ cannot preserve the numerical Chen--Ruan grading $\deg_{\mathrm{CR}}$. For example, let $G=\mathbb Z/2$ act on a smooth surface $X$ with an isolated fixed point $p\in X^G$, where the nontrivial element $\sigma\in G$ acts on $T_p X$ with weights $(-1,-1)$ and hence $\operatorname{age}_p(\sigma) = \frac{1}{2}+\frac{1}{2} = 1$. On $X' = X\sqcup\{p\}$, the twisted sector over $p$ contributes two classes (one from $X^G$ at $p$ of age $1$ and degree $2$, and one from $\{p\}$ of age $0$ and degree $0$), both of \emph{even} Chen--Ruan degree. On the blowup $\widetilde X = \mathrm{Bl}_p X$, the exceptional curve $E\cong\mathbb P^1$ is fixed pointwise by $\sigma$ with normal weight $-1$ and $\operatorname{age}_E(\sigma) = 1/2$, so $H^0(E)$ and $H^2(E)$ contribute Chen--Ruan degrees $1$ and $3$, both \emph{odd}. As in Iritani's discrepant transformation theorem for toric stacks \cite{IritaniDiscrepant}, $\Phi$ matches the underlying $\mathsf{Hod}$-modules $H^0(p)\oplus H^0(p)(-1) \cong H^0(E)\oplus H^2(E)$ up to Tate twists while mixing $u$-powers along the formal disk $\mathbb D_u$.
\end{remark}

Assuming Conjecture~\ref{conj:cr-blowup-fbundle} (together with its projective-bundle counterpart), equivariant weak factorization \cite{AKMW2002} implies that $\mathsf{CF}^{\mathrm{CR}}([X/G])$ satisfies
\begin{gather*}
  \mathsf{CF}^{\mathrm{CR}}\bigl([\mathrm{Bl}_Z X/G]\bigr) = \mathsf{CF}^{\mathrm{CR}}\bigl([X/G]\bigr) + (c-1)\,\mathsf{CF}^{\mathrm{CR}}\bigl([Z/G]\bigr),
  \\
  \mathsf{CF}^{\mathrm{CR}}\bigl([\mathbb P(E)/G]\bigr) = r\,\mathsf{CF}^{\mathrm{CR}}\bigl([X/G]\bigr),
\end{gather*}
making $\mathsf{CF}^{\mathrm{CR}}([X/G])$ a $G$-birational invariant modulo $\mathsf{HAtoms}^{\mathrm{CR}}_{\dim\le \dim X - 2}$.

\subsection{Enhancing \texorpdfstring{$G$}{G}-equivariant atoms}
\label{ss:orbifold-atomic-matrix}\label{ss:orbifold-numerical-obstruction}

Conjecture~\ref{conj:cr-blowup-fbundle}(b) also upgrades the $G$-equivariant Hodge atoms of Section~\ref{sec:g-hodge-atoms} by attaching twisted fixed-locus representations directly along the \emph{untwisted} locus $\mathcal U_X^G \subset B_X^{G\times\mathsf{Hod}}$, without computing twisted-insertion Gromov--Witten invariants away from $B_X^G$ \cite[\S4.4]{cavenaghi2026atomsmeetsymbols}.

\ 

Fix a generic untwisted point $b\in\mathcal U_X^G(\mathbf{k})\subset B_X^{G\times\mathsf{Hod}}(\mathbf{k})$ and write $A_b := (H^*(X,\mathbf{k})^G,\star_b)$. Let $e_{\lambda,b}\in A_b^{\mathsf{Hod}_{\mathbf{k}}}$ ($\lambda\in\operatorname{spec}(\boldsymbol\kappa_b)$) denote the idempotent units of the generalized eigenspaces of $\boldsymbol\kappa_b = \mathsf{Eu}_b\star_b(-)$ (Lemma~\ref{lem:g-spectrum-reduction}). By Corollary~\ref{cor:cr-sector-module}, multiplying each twisted sector of $[X/G]$ by the orthogonal idempotents $e_{\lambda,b}$ splits the centralizer-invariant cohomology into $\mathsf{Hod}_{\mathbf{k}}$-subrepresentations indexed by $\lambda\in\operatorname{spec}(\boldsymbol\kappa_b)$:
\begin{equation}\label{eq:atomic-twisted-sectors-invariant}
  H^*(X^g,\mathbf{k})^{C(g)} = \bigoplus_{\lambda\in\operatorname{spec}(\boldsymbol\kappa_b)} e_{\lambda,b}\star_b H^*(X^g,\mathbf{k})^{C(g)}.
\end{equation}
To retain the full centralizer representation of $C(g)$ on $H^*(X^g,\mathbf{k})$ before taking $C(g)$-invariants, fix $g\in G$ and apply Corollary~\ref{cor:cr-sector-module} first to the cyclic quotient stack $[X/\langle g\rangle]$ along the $G$-invariant locus $B_X^{G\times\mathsf{Hod}}\subseteq B_X^{\langle g\rangle\times\mathsf{Hod}}$ \cite[\S4.4]{cavenaghi2026atomsmeetsymbols}. Because $\langle g\rangle$ is abelian and acts trivially on $X^g$, the $g$-sector of $[X/\langle g\rangle]$ is the entire cohomology $H^*(X^g,\mathbf{k})$, and naturality under conjugation by $C(g)$ equips each summand $H_{\lambda,g} := e_{\lambda,b}\star_b^{[X/\langle g\rangle]} H^*(X^g,\mathbf{k})$ with an algebraic action of $C(g)\times\mathsf{Hod}_{\mathbf{k}}$ descending over $\overline{\mathbb Q}$:
\begin{equation}\label{eq:atomic-twisted-sectors}
  H^*(X^g,\mathbf{k}) = \bigoplus_{\lambda\in\operatorname{spec}(\boldsymbol\kappa_b)} H_{\lambda,g}.
\end{equation}

By the rigidity argument of Lemma~\ref{lem:rigid_rep}, the isomorphism class of the representation $H_{\lambda,g}$ is constant as $(b,\lambda)$ moves along a connected component $\alpha\in\pi_0(\tilde{\mathcal U}_X^G)$ of the reduced spectral cover. Choosing one sheet therefore attaches to each $G$-equivariant atom $\alpha$ of $X$ and each conjugacy class $[g]\subset G$ a $(C(g)\times\mathsf{Hod}_{\overline{\mathbb Q}})$-representation $H_{\alpha,g}$, well defined up to isomorphism, with Hochschild--Hodge polynomial
\[
  P_{\alpha,[g]}(t) := \sum_{k\in\mathbb Z} \dim_{\mathbb C}\bigl((H_{\alpha,g}\otimes_{\overline{\mathbb Q}}\mathbb C)_{p-q=k}\bigr)\,t^k \;\in\; \mathbb Z_{\ge 0}[t,t^{-1}],
\]
so that $H^*(X^g)\cong\bigoplus_\alpha m_\alpha H_{\alpha,g}$, recovering $E^\alpha$ and $P_\alpha(t)$ at $g=1$. (Summing instead over the $m_\alpha$ sheets of $\alpha$ would give $m_\alpha H_{\alpha,g}$, and in particular $m_\alpha E^\alpha$ at $g=1$.) At the coarse level one must record the enhanced class $\bigl([E^\alpha],([H_{\alpha,g}])_{[g]}\bigr)$, since the coarse $G$-atom $[E^\alpha]$ alone does not determine the twisted-sector representations. Recording the classes $[H_{\alpha,g}]$ across the $G$-atoms $\alpha$ (rows) and conjugacy classes $[g]\subset G$ (columns) defines the \emph{atomic sector matrix} $\mathcal M_{\alpha,[g]}$. (Two elements $g_1$ and $g_2 = g_1^m$ generating the same cyclic subgroup with $\gcd(m,\operatorname{ord} g_1)=1$ share the same fixed locus $X^{g_1}=X^{g_2}$, yet can yield distinct decompositions~\eqref{eq:atomic-twisted-sectors} because the marking bandings in $\overline{\mathcal M}_{0,3}([X/\langle g_1\rangle],\overline\beta)$ depend on the chosen generator \cite[\S4.4]{cavenaghi2026atomsmeetsymbols}.)

\begin{example}\label{ex:matrix-BG}
For $X=\mathrm{pt}$, the stack $[\mathrm{pt}/G]=BG$ has a single $G$-atom $\alpha_{\mathrm{pt}}$, so $\mathcal M_{\alpha,[g]}$ consists of a single row whose $[g]$-entry is the trivial one-dimensional representation of $C(g)\times\mathsf{Hod}_{\overline{\mathbb Q}}$ for every conjugacy class $[g]\subset G$ (giving $\dim H^*_{\mathrm{CR}}(BG) = |\mathrm{Conj}(G)|$).
\end{example}

Assuming Conjecture~\ref{conj:cr-blowup-fbundle} (and its projective-bundle counterpart) for the cyclic quotients $[X/\langle g\rangle]$, restricting $(\varphi,\Phi)$ to the untwisted slice $B_{\widetilde X}^{G\times\mathsf{Hod}}$ implies, by parts (b) and (c) (which match the $g$-sectors as modules over the identified untwisted algebras, compatibly with the actions of $C(g)$ and of $\mathsf{Hod}$ as in (a)), that the enhanced rows $\alpha\mapsto\bigl([E^\alpha],([H_{\alpha,g}])_{[g]}\bigr)$ satisfy the same additive blowup and $G$-linearized projective-bundle relations as in Theorem~\ref{thm:g-blowup}. Every low-dimensional enhanced atom then obeys a universal coefficient bound:

\begin{lemma}[{\cite[Lemma~4.6]{cavenaghi2026atomsmeetsymbols}}]\label{lem:cr-row-degree-bound}
Assume Conjecture~\ref{conj:cr-blowup-fbundle} for $[W/\langle g\rangle]$. For every integer $e\ge 1$, every $g\in G$, and every enhanced $G$-atom $\alpha$ occurring in a smooth projective $G$-variety $W$ of dimension at most $e$, one has
\begin{equation}\label{eq:cr-row-bound}
  [t^e]P_{\alpha,[g]}(t) \;\le\; [t^e]P_\alpha(t).
\end{equation}
\end{lemma}
\begin{proof}
Passing to a single $G$-orbit of connected components, let $\dim_{\mathbb C} W = d'\le e$. If $d' < e$, then $\dim_{\mathbb C} W^g \le d' < e$, so neither $H^*(W)$ nor $H^*(W^g)$ contains classes of Hodge weight $p-q = e$, and both sides of~\eqref{eq:cr-row-bound} vanish. Suppose now that $d' = e$. On any connected component $W_0\subset W$ not fixed pointwise by $g$, the smooth fixed locus $W_0^g$ has complex dimension strictly less than $e$, contributing $0$ to $[t^e]P_{\alpha,[g]}(t)$. On any connected component $W_0\subset W$ on which $g$ acts trivially, $W_0^g = W_0$ and the $[X/\langle g\rangle]$-module action on $H^*(W_0^g)$ coincides with untwisted quantum multiplication on $H^*(W_0)$, giving equality on that component. Summing over components yields~\eqref{eq:cr-row-bound}.
\end{proof}

Summing Lemma~\ref{lem:cr-row-degree-bound} across an equivariant weak factorization yields a numerical fixed-locus obstruction to linearizability in terms of $P_{X^g}(t) = \sum_{p,q} h^{p,q}(X^g)t^{p-q}$ and $P_X(t) = \sum_{p,q} h^{p,q}(X)t^{p-q}$:

\begin{theorem}[{\cite[Corollary~4.7]{cavenaghi2026atomsmeetsymbols}}]\label{thm:cr-application}
Assume Conjecture~\ref{conj:cr-blowup-fbundle} (together with its projective-bundle counterpart). Let $X$ be a smooth complex projective $G$-variety of dimension $d\ge 3$. If there exists $g\in G$ such that
\begin{equation}\label{eq:cr-inequality}
  [t^{d-2}]P_{X^g}(t) > [t^{d-2}]P_X(t),
\end{equation}
then $X$ is not $G$-birational to $\mathbb P^d$ equipped with a linearizable $G$-action.
\end{theorem}
\begin{proof}
For a linearizable $G$-action on $\mathbb P^d = \mathbb P(V)$, the projective-bundle comparison identifies the enhanced chemical formula of $\mathbb P(V)$ with $(d+1)$ copies of the point row of Example~\ref{ex:matrix-BG}, for which $[t^{d-2}]P_{\mathrm{pt},[g]}(t) = 0 = [t^{d-2}]P_{\mathrm{pt}}(t)$ since $d-2 \ge 1$. If $X$ were $G$-birational to $\mathbb P(V)$, equivariant weak factorization in the free abelian monoid of enhanced atomic rows ($\mathcal A_{\mathrm{enh}}(X) + C_{\mathrm{up}} = \mathcal A_{\mathrm{enh}}(\mathbb P(V)) + C_{\mathrm{down}}$) would force every enhanced atom $\alpha$ occurring in $X$ with positive multiplicity to occur either in $\mathbb P(V)$ or in a smooth $G$-invariant blowup center $Z$ of dimension at most $e:= d-2$. By Lemma~\ref{lem:cr-row-degree-bound}, every such $\alpha$ satisfies $[t^{d-2}]P_{\alpha,[g]}(t)\le [t^{d-2}]P_\alpha(t)$. Summing over the enhanced chemical formula of $X$ gives $[t^{d-2}]P_{X^g}(t)\le [t^{d-2}]P_X(t)$, contradicting~\eqref{eq:cr-inequality}.
\end{proof}

\begin{example}[{\cite[Examples~4.8--4.10]{cavenaghi2026atomsmeetsymbols}}]\label{rmk:cr-affine-example}
Theorem~\ref{thm:cr-application} and the atomic sector matrix unify several classes of non-linearizable actions:
\begin{enumerate}
  \item  For $d\ge 3$ and a polynomial $P(x_4,\dots,x_{d+1})$ of degree $3k$ ($2k\ge d-1$) cutting out a smooth hypersurface in $\mathbb P^{d-2}$, let $G=\mathbb Z/3$ permute $(x_1,x_2,x_3)$ cyclically on a toric equivariant resolution $\widetilde X$ of $x_1 x_2 x_3 = P(x_4,\dots,x_{d+1})$ (generalizing Theorem~\ref{thm:family-I}(2)). Because the transcendental cohomology of $\widetilde X$ comes from the $(d-3)$-fold $\{P=0\}\subset\mathbb P^{d-2}$, one has $[t^{d-2}]P_{\widetilde X}(t)=0$, whereas the $(d-2)$-dimensional cyclic triple cover $\widetilde X^g = \{x^3 = P\}$ carries the holomorphic $(d-2)$-form $x^{-2}\,dx_4\wedge\dots\wedge dx_{d+1}$ when $2k\ge d-1$, giving $[t^{d-2}]P_{\widetilde X^g}(t) > 0$.
  \item  If $S_1,S_2$ are smooth rational surfaces with involutions fixing curves $C_i\subset S_i^{\mathbb Z/2}$ of genera $\mathsf g_i\ge 1$, then $X=S_1\times S_2$ with the diagonal involution has constant $P_X(t)=\chi(S_1)\chi(S_2)$ ($[t^2]P_X(t)=0$), while $C_1\times C_2\subseteq X^{\mathbb Z/2}$ gives $[t^2]P_{X^{\mathbb Z/2}}(t)\ge \mathsf g_1\mathsf g_2 > 0$.
  \item  Let $X=Q_1\cap Q_2\subset\mathbb P^5$ be a smooth threefold complete intersection invariant under the linear involution on $\mathbb P(\mathbf{1}^{\oplus 2}\oplus(-1)^{\oplus 4})$ whose fixed locus $X^{\mathbb Z/2}$ is a smooth elliptic curve $E$. Here $[t^1]P_X(t) = 2$ (from the genus-$2$ curve atom $\alpha_0$ at $\lambda=0$) exceeds $[t^1]P_{X^{\mathbb Z/2}}(t) = 1$, so~\eqref{eq:cr-inequality} does not apply; nevertheless, comparing the full polynomial $P_{\alpha_0,[\sigma]}(t) = t^{-1}+2+t$ against low-dimensional $\mathbb Z/2$-atoms (where any genus-$2$ curve atom with trivial $\mathbb Z/2$-action would have $P_{\alpha,[g]}=2t^{-1}+2+2t$, and any faithful involution on a genus-$2$ curve has a zero-dimensional or rational fixed locus with $[t^1]P_{\alpha,[\sigma]}=0$) still rules out linearizability \cite[Example~4.10]{cavenaghi2026atomsmeetsymbols}.
\end{enumerate}
\end{example}

\subsection{Subgroup posets and nested inertia}
\label{ss:subgroup-posets}

Even the full orbifold $[X/G]$ records only a single quotient of $X$. When $G$ is nonabelian or contains nested normal subgroups, one obtains a finer diagram of enhancements by varying the stack quotient and fixed-point operations across the poset $\mathcal P$ of normal subgroup pairs $(H_1, H_2)$ ($H_1\triangleleft H_2\le G$), ordered by \cite[\S4.6]{cavenaghi2026atomsmeetsymbols}
\[
  (H_1,H_2)\preceq (H'_1,H'_2) \quad\Longleftrightarrow\quad H_1 \le H'_1 \le H'_2 \le H_2.
\]
For each $(H_1,H_2)\in\mathcal P$, the quotient group $H_2/H_1$ acts on the partial quotient stack $[X/H_1]$ (as does the Weyl group $W_G(H_1) := N_G(H_1)/H_1$, while $G$ permutes the pairs $(H_1,H_2)$ by conjugation), and we set
\begin{equation}\label{eq:subgroup-base}
  \mathcal F_X(H_1,H_2) := \bigl(B_{[X/H_1]}\bigr)^{H_2/H_1}.
\end{equation}

The poset $\mathcal P$ combines the two fundamental embeddings of this chapter:
\begin{itemize}
  \item fixing $H_1$ and shrinking $H_2$ to $H'_2$ ($H_1\le H'_2\le H_2$) relaxes the invariance condition from $H_2/H_1$ to $H'_2/H_1$; and
  \item enlarging $H_1$ to $H'_1$ ($H_1\le H'_1\le H_2$, $H'_1\triangleleft H_2$) embeds $(B_{[X/H_1]})^{H'_1/H_1}\hookrightarrow B_{[X/H'_1]}$ as the untwisted slice relative to $H'_1/H_1$ (generalizing $i_X\colon B_X^G\hookrightarrow B_{[X/G]}$ at $H_1=\{1\}, H'_1=G$) before taking $H_2$-invariants.
\end{itemize}

\begin{lemma}\label{lem:poset-structure}
Assume that the bases $B_{[X/H_1]}$ are defined analytically on compatible domains. For any comparable pair $(H_1,H_2)\preceq(H'_1,H'_2)$ in $\mathcal P$, composing the relative untwisted-slice embedding with fixed-locus inclusion yields a $\mathsf{Hod}$-equivariant closed analytic embedding
\[
  \mathcal F_X(H_1,H_2) \lhook\joinrel\longrightarrow \mathcal F_X(H'_1,H'_2),
\]
containing the minimum element $\mathcal F_X(\{1\},G) = B_X^G$ inside every $\mathcal F_X(H_1,H_2)$.
\end{lemma}
\begin{proof}
Factor $(H_1,H_2)\preceq(H'_1,H'_2)$ through $(H_1,H'_2)$ when $H_1=H'_1$, where $H'_2/H_1\le H_2/H_1$ makes $(B_{[X/H_1]})^{H_2/H_1}$ a closed analytic subspace of $(B_{[X/H_1]})^{H'_2/H_1}$. In general, since $H_1\le H'_1\le H'_2$, the quotient $H'_1/H_1$ acts on $[X/H_1]$ with stack quotient $[X/H'_1]$, so the untwisted-slice construction~\eqref{eq:orbifold-untwisted-base} embeds $(B_{[X/H_1]})^{H'_1/H_1}\hookrightarrow B_{[X/H'_1]}$ equivariantly for $H'_2/H'_1$. Taking $(H'_2/H'_1)$-invariants embeds $\mathcal F_X(H_1,H'_2) = \bigl((B_{[X/H_1]})^{H'_1/H_1}\bigr)^{H'_2/H'_1}$ into $\mathcal F_X(H'_1,H'_2) = (B_{[X/H'_1]})^{H'_2/H'_1}$, and precomposing with $\mathcal F_X(H_1,H_2)\hookrightarrow\mathcal F_X(H_1,H'_2)$ gives the claim. Setting $(H_1,H_2)=(\{1\},G)$ yields $B_X^G \hookrightarrow \mathcal F_X(H'_1,H'_2)$.
\end{proof}

\begin{conjecture}[{\cite[Conjecture~4.11]{cavenaghi2026atomsmeetsymbols}}]\label{conj:poset-functor}\label{conj:subgroup-blowup}
Let $G$ be a finite group acting regularly on a smooth complex projective variety $X$, and assume that the orbifold bases~\eqref{eq:subgroup-base} converge on nonempty analytic domains.
\begin{enumerate}
\item For every comparable pair $(H_1,H_2)\preceq (H'_1,H'_2)$ in $\mathcal P$, the closed analytic inclusion $\mathcal F_X(H_1,H_2)\hookrightarrow\mathcal F_X(H'_1,H'_2)$ of Lemma~\ref{lem:poset-structure} commutes with the partial orbifold blowup isomorphisms of Conjecture~\ref{conj:cr-blowup-fbundle} and with the action of $G\times\mathsf{Hod}$.
\item For every subgroup $H\le G$ and every smooth $N_G(H)$-invariant center $Z\subset X$ of codimension $c\ge 2$, the orbifold blowup comparison for $[X/H]$ (Conjecture~\ref{conj:cr-blowup-fbundle}) holds compatibly with the residual $W_G(H)$-action.
\end{enumerate}
\end{conjecture}

By the same equivariant weak factorization argument as in Theorem~\ref{thm:g-equivariant-obstruction}, Conjecture~\ref{conj:subgroup-blowup} implies the birational invariance of the resulting $(H_1,H_2)$-chemical formulas $\mathsf{CF}_X(H_1,H_2)$ modulo lower-dimensional centers:

\begin{proposition}\label{thm:poset-cobordism}
Fix $(H_1,H_2)\in\mathcal P$ and assume that the orbifold A-models on $\mathcal F_V(H_1,H_2)$ define chemical formulas $\mathsf{CF}(V) := \mathsf{CF}_V(H_1,H_2)$ satisfying the blowup relation $\mathsf{CF}(\mathrm{Bl}_Z V) = \mathsf{CF}(V) + (c-1)\mathsf{CF}(Z)$ for every smooth $G$-invariant center $Z\subset V$ of codimension $c\ge 2$. Then any two $G$-birational smooth projective $d$-folds $X$ and $Y$ satisfy $\mathsf{CF}(X)\equiv\mathsf{CF}(Y)$ modulo classes occurring in dimension at most $d-2$.
\end{proposition}

In this hierarchy, the minimum pair $(H_1,H_2)=(\{1\},G)$ recovers the unconditional $G$-equivariant base $B_X^G$ of Sections~\ref{sec:g-hodge-atoms}--\ref{sec:g-verra}, the pair $(G,G)$ recovers the full Chen--Ruan orbifold base $B_{[X/G]}$, and intermediate pairs $(H_1,H_2)$ attach to each $G$-equivariant atom $\alpha$ of $X$ (germs along $B_X^{G\times\mathsf{Hod}}$ of) a $G$-equivariant diagram of local $F$-bundles and $\mathsf{Hod}$-modules indexed by $\mathcal P$, tracking how residual quotient groups $H_2/H_1$ permute and act on the inertia sectors of $[X/H_1]$ in parallel with the subgroup-lattice stratification of equivariant Burnside groups \cite{Kresch2022-Representation,Kresch-Tschinke-Structure-and-Operations}.

\chapter{Semi-orthogonal decompositions and Hodge atoms}
\label{chap:sod}

In Chapters~\ref{chap:atoms} and~\ref{chap:f-bundles}, we proved that Hodge atoms satisfy additive decomposition formulas under two geometric operations: passing to the projectivization $\mathbb P(V)\to X$ of a rank-$r$ vector bundle multiplies the chemical formula of $X$ by $r$, and blowing up a smooth codimension-$r$ subvariety $Z\subset X$ adds $r-1$ copies of the chemical formula of $Z$ to that of $X$. In derived algebraic geometry, Orlov's theorems \cite{Orlov1993ProjectiveBundles} decompose the bounded derived category $D^b(\mathbb P(V))$ into $r$ copies of $D^b(X)$ and $D^b(\operatorname{Bl}_Z X)$ into $D^b(X)$ together with $r-1$ copies of $D^b(Z)$.

This parallel motivates the two questions treated in this chapter: how semi-orthogonal decompositions of $D^b(X)$ compare with the atomic decomposition of $X$, and whether categorical components retain the birational obstructions detected by Hodge atoms. Because residual subcategories of $D^b(X)$, such as Kuznetsov components of Fano varieties, need not be equivalent to derived categories of varieties, we work with smooth proper dg categories \cite{BondalKapranov1990Serre, BondalVanDenBergh2003, KatzarkovKontsevichPantev2008}, where Serre functors, Hochschild and cyclic homology, and topological $K$-theory lattices are defined uniformly.

Comparing semi-orthogonal decompositions with Hodge atoms reveals differences in both directions. On the categorical side, an ordered semi-orthogonal decomposition retains directed extension bimodules between its summands that vanish under additive invariants ($HH_\bullet$, $HC^-_\bullet$, and topological $K$-theory), and a variety with nef canonical bundle (which has a single coarse Hodge atom) can still admit a nontrivial semi-orthogonal decomposition, or even a nonzero phantom subcategory \cite{BohningGrafKatzarkovSosna2015}, on which Hochschild homology, negative cyclic homology, and the torsion-free topological $K$-lattice all vanish (Section~\ref{ss:sod-phantoms}); such a subcategory admits no Bridgeland stability condition of its own \cite{Bridgeland2007}. On the quantum-cohomological side, an equivalence between a residual category and the derived category of a variety preserves only a stabilized topological $K$-theory lattice rather than the polarized transcendental lattice inside $H^\ast(X,\mathbb Z)$. In the final section, we examine this contrast in detail on special cubic fourfolds in Hassett divisors $\mathcal C_d$, combining the irrationality theorem of \cite{OpenAI2026GeometricK3} with Gu\'er\'e's formulation of its genus-zero Gromov--Witten algebra in terms of integral transcendental Hodge atoms \cite{Guere2026IntegralHodgeAtoms}.

\subsection*{Organization of the chapter}
\begin{itemize}
  \item \textbf{Section~\ref{sec:sod-basics}} introduces smooth proper dg categories, Serre functors, admissible subcategories, semi-orthogonal decompositions, and their gluing bimodules, contrasting $d$-Calabi--Yau orthogonality with fractional Calabi--Yau periodicity.

  \item \textbf{Section~\ref{sec:sod-additive-lattices}} studies additive realizations of semi-orthogonal decompositions: Hochschild and cyclic homology, Kaledin's degeneration theorem, the Euler and Mukai pairings, the unimodular integral topological $K$-theory lattices $\Lambda_{\bar i}(\mathcal A)$ of geometric admissible subcategories, and the absence of Bridgeland stability conditions on phantom subcategories.

  \item \textbf{Section~\ref{sec:sod-geometric}} specializes to $\operatorname{Perf}(X)$ for a smooth projective variety $X$, realizing admissible projections as Fourier--Mukai kernels filtering $\mathcal O_{\Delta_X}$, recalling Orlov's projective-bundle and blowup decompositions, computing Kuznetsov components of Fano hypersurfaces, and describing how semi-orthogonal decompositions vary in families.

  \item \textbf{Section~\ref{sec:sod-kuznetsov-2026}} compares Kuznetsov's categorical K3 condition $\operatorname{Ku}(X)\simeq D^b(S')$ on smooth cubic fourfolds in Hassett divisors $\mathcal C_d$ with integral transcendental Hodge atoms, proving the equivalence between the transcendental Euler algebra and two-input Gromov--Witten operators, deriving integral blowup compatibility from Iritani's theorem, and explaining how integral atomic blocks obstruct rationality where categorical K3 equivalences hold.
\end{itemize}

\section{Smooth proper categories and semi-orthogonal decompositions}
\label{sec:sod-basics}\label{sec:sod-gluing}

Let $k$ be a field of characteristic zero, usually $k=\mathbb C$. A small $k$-linear \emph{dg category} $\mathcal C$ assigns a cochain complex of $k$-vector spaces $\operatorname{Hom}_{\mathcal C}(E,F)$ to every pair of objects $E,F\in\mathcal C$, equipped with associative composition morphisms of complexes
\[
  \operatorname{Hom}_{\mathcal C}(F,G)\otimes_k
  \operatorname{Hom}_{\mathcal C}(E,F)
  \longrightarrow
  \operatorname{Hom}_{\mathcal C}(E,G)
\]
and closed degree-zero identity elements $\operatorname{id}_E\in\operatorname{Hom}_{\mathcal C}^0(E,E)$ satisfying the graded Leibniz rule. Its \emph{homotopy category} $H^0(\mathcal C)$ has the same objects as $\mathcal C$ and morphism spaces
\[
  \operatorname{Hom}_{H^0(\mathcal C)}(E,F)
  :=H^0\bigl(\operatorname{Hom}_{\mathcal C}(E,F)\bigr).
\]
When $\mathcal C$ is pretriangulated (closed under shifts and mapping cones of closed degree-zero morphisms), $H^0(\mathcal C)$ inherits a canonical triangulated structure; $\mathcal C$ is \emph{idempotent complete} if every idempotent endomorphism in $H^0(\mathcal C)$ splits. Retaining the chain-level dg enhancement $\mathcal C$ rather than $H^0(\mathcal C)$ alone is required to form derived tensor products, bimodule functors, and cyclic homology.

A right dg $\mathcal C$-module is a $k$-linear dg functor from $\mathcal C^{\mathrm{op}}$ to cochain complexes of $k$-vector spaces. Inverting objectwise quasi-isomorphisms yields the derived category $D(\mathcal C)$, whose compact objects form the thick triangulated subcategory $D(\mathcal C)^c$ generated by the representable modules $h_E=\operatorname{Hom}_{\mathcal C}(-, E)$. We denote by $\operatorname{Perf}(\mathcal C)$ a canonical pretriangulated dg enhancement of $D(\mathcal C)^c$, so that $H^0\bigl(\operatorname{Perf}(\mathcal C)\bigr)\simeq D(\mathcal C)^c$. Two small dg categories $\mathcal C$ and $\mathcal D$ are \emph{derived Morita equivalent} if $\operatorname{Perf}(\mathcal C)$ and $\operatorname{Perf}(\mathcal D)$ are quasi-equivalent.

\begin{definition}[{\cite[\S2.2.1]{KatzarkovKontsevichPantev2008}}]\label{def:sod-smooth-proper}
A small $k$-linear dg category $\mathcal C$ is called:
\begin{enumerate}
\item \emph{proper} if $\bigoplus_{i\in\mathbb Z} H^i\bigl(\operatorname{Hom}_{\mathcal C}(E,F)\bigr)$ is finite-dimensional over $k$ for all $E,F\in\mathcal C$; and
\item \emph{smooth} if its diagonal bimodule $\Delta_{\mathcal C}(E, F)=\operatorname{Hom}_{\mathcal C}(E, F)$ is perfect as a dg module over the enveloping dg category $\mathcal C^e:=\mathcal C^{\mathrm{op}}\otimes_k\mathcal C$.
\end{enumerate}
A pretriangulated, idempotent-complete dg category that is both smooth and proper is called a \emph{smooth proper category}.
\end{definition}

Both smoothness and properness are invariant under derived Morita equivalence \cite{Kontsevich2008}. Every smooth proper category $\mathcal C$ is saturated \cite{BondalVanDenBergh2003} and admits an intrinsic \emph{Serre functor} $S_{\mathcal C}\colon\mathcal C\to\mathcal C$ \cite{BondalKapranov1990Serre}, represented at the dg level by derived tensor product with the $k$-linear dual diagonal bimodule $\Delta_{\mathcal C}^\vee(E, F)=\operatorname{Hom}_k\bigl(\operatorname{Hom}_{\mathcal C}(F, E),k\bigr)$ and characterized on $H^0(\mathcal C)$ by functorial isomorphisms
\[
  \operatorname{Hom}_{H^0(\mathcal C)}(E,F)^*\;\cong\;
  \operatorname{Hom}_{H^0(\mathcal C)}\bigl(F,S_{\mathcal C}(E)\bigr).
\]

Passing from a single category to functors between two smooth proper categories $\mathcal C_1$ and $\mathcal C_2$, write $\mathcal T_i:= H^0(\mathcal C_i)$ for their triangulated homotopy categories and $S_i:= S_{\mathcal C_i}$ for their Serre functors ($i=1,2$). An \emph{exact functor} $F\colon\mathcal C_1\to\mathcal C_2$ is a quasi-functor represented by a perfect $\mathcal C_1$-$\mathcal C_2$-bimodule, and we denote by $\operatorname{Fun}^{\mathrm{ex}}(\mathcal C_1,\mathcal C_2)$ the dg category of exact functors. Defining the Morita tensor product $\mathcal C_1\otimes\mathcal C_2:=\operatorname{Perf}(\mathcal C_1\otimes_k^{\mathbb L}\mathcal C_2)$, one has
\[
  \operatorname{Fun}^{\mathrm{ex}}(\mathcal C_1,\mathcal C_2)
  \;\simeq\;
  \mathcal C_1^{\mathrm{op}}\otimes\mathcal C_2
  \;=\;
  \operatorname{Perf}\bigl(\mathcal C_1^{\mathrm{op}}\otimes_k^{\mathbb L}\mathcal C_2\bigr).
\]
Because $\mathcal C_1$ and $\mathcal C_2$ are smooth and proper, every exact functor $F\colon\mathcal C_1\to\mathcal C_2$ admits both a left adjoint $F^L$ and a right adjoint $F^R$, related through the Serre functors by
\[
  F^L\;\simeq\; S_1^{-1}F^R S_2,
  \qquad
  (F^R)^R\;\simeq\; S_2 F S_1^{-1},
  \qquad
  (F^L)^L\;\simeq\; S_2^{-1}F S_1.
\]

In the geometric case of a smooth projective variety $X$ of dimension $n$, let $\operatorname{Perf}(X)$ be a dg enhancement of perfect complexes on $X$. Its homotopy category recovers the bounded derived category of coherent sheaves,
\[
  D^b(X):=D^b\!\operatorname{Coh}(X)
        \;\simeq\; H^0\bigl(\operatorname{Perf}(X)\bigr),
\]
with morphism spaces $\operatorname{Hom}_{D^b(X)}(E, F[i])\cong\operatorname{Ext}^i_X(E, F)$: smoothness of $X$ implies that every bounded coherent complex is quasi-isomorphic to a bounded complex of finite-rank locally free sheaves (so that $D^b(X)$ consists of perfect complexes) and that $\mathcal O_{\Delta_X}$ is perfect on $X\times X$ (so that $\operatorname{Perf}(X)$ is smooth), while properness of $X$ implies that the total $\operatorname{Ext}$ spaces are finite-dimensional (so that $\operatorname{Perf}(X)$ is proper). Throughout, we write $\operatorname{Perf}(X)$ when the chain-level dg enhancement is required and $D^b(X)$ when working in the underlying triangulated category. By Grothendieck--Serre duality, the Serre functor on $\operatorname{Perf}(X)$ is
\[
  S_X(-)=(-)\otimes_{\mathcal O_X}K_X[n],
\]
where $K_X$ is the canonical bundle of $X$.

\subsection{Admissible subcategories, semi-orthogonal decompositions, and gluing}
\label{ss:sod-abstract-projectors}

\begin{definition}\label{def:sod-admissible}
Let $\mathcal C$ be a pretriangulated dg category. A full pretriangulated dg subcategory $\mathcal D\subseteq\mathcal C$ is called \emph{admissible} if the inclusion functor $i\colon\mathcal D\hookrightarrow\mathcal C$ admits both a left adjoint $i^L$ and a right adjoint $i^R$ on homotopy categories (and hence as quasi-functors).
\end{definition}

\begin{proposition}[{\cite{BondalKapranov1990Serre,BondalVanDenBergh2003}}]\label{prop:admissible-characterizations}
Let $\mathcal C$ be a smooth proper category, and let $\mathcal D\subseteq\mathcal C$ be a full pretriangulated, idempotent-complete dg subcategory. The following conditions are equivalent:
\begin{enumerate}
  \item $\mathcal D$ is an admissible subcategory of $\mathcal C$.
  \item The inclusion $i\colon\mathcal D\hookrightarrow\mathcal C$ admits a left adjoint (respectively, a right adjoint).
  \item $\mathcal D$ is smooth and proper, hence saturated; equivalently, there exist a smooth proper category $\mathcal A$ and a fully faithful exact functor $\mathcal A\to\mathcal C$ with essential image $\mathcal D$.
\end{enumerate}
When these conditions hold, the compositions $\Pi_{\mathcal D}^{\mathrm L} := i\circ i^L$ and $\Pi_{\mathcal D}^{\mathrm R} := i\circ i^R$ in $\operatorname{Fun}^{\mathrm{ex}}(\mathcal C,\mathcal C)$ are idempotent projection functors onto $\mathcal D$ satisfying $\Pi_{\mathcal D}^{\mathrm L}\Pi_{\mathcal D}^{\mathrm R}\simeq\Pi_{\mathcal D}^{\mathrm R}$ and $\Pi_{\mathcal D}^{\mathrm R}\Pi_{\mathcal D}^{\mathrm L}\simeq\Pi_{\mathcal D}^{\mathrm L}$.
\end{proposition}
\begin{proof}
Clearly $(1)\Longrightarrow(2)$. For $(2)\Longrightarrow(3)$, suppose $i\colon\mathcal D\hookrightarrow\mathcal C$ admits a left adjoint $L$. Properness and idempotent completeness pass directly from $\mathcal C$ to the full subcategory $\mathcal D$. For smoothness, restricting the second variable of the perfect diagonal bimodule $\Delta_{\mathcal C}(E, F)=\operatorname{Hom}_{\mathcal C}(E, F)$ along $i$ and applying derived extension of scalars along $L^{\mathrm{op}}$ in the first variable sends each elementary kernel $\operatorname{Hom}_{\mathcal C}(-, A)\otimes_k\operatorname{Hom}_{\mathcal C}(B,-)$ to $\operatorname{Hom}_{\mathcal D}(-, LA)\otimes_k\operatorname{Hom}_{\mathcal D}(LB,-)$ and carries $\Delta_{\mathcal C}$ to $\Delta_{\mathcal D}$ (since $\operatorname{Hom}_{\mathcal C}(-,iF)$ is representable and $LiF\simeq F$). Thus $\Delta_{\mathcal D}$ is perfect over $\mathcal D^e$; the case where $i$ admits a right adjoint is dual. Finally, for $(3)\Longrightarrow(1)$, any smooth proper category $\mathcal D$ is saturated \cite[Theorem~1.3]{BondalVanDenBergh2003}, so the finite-type cohomological functors $F\mapsto\operatorname{Hom}_{H^0(\mathcal C)}(i(-),F)$ and $F\mapsto\operatorname{Hom}_{H^0(\mathcal C)}(F,i(-))^*$ on $H^0(\mathcal D)$ are representable, supplying both $i^R$ and $i^L$. The identities between $\Pi_{\mathcal D}^{\mathrm L}$ and $\Pi_{\mathcal D}^{\mathrm R}$ follow from $i^L\circ i\simeq\operatorname{id}_{\mathcal D}\simeq i^R\circ i$.
\end{proof}

Write $\mathcal T := H^0(\mathcal C)$ for the triangulated homotopy category of a smooth proper category $\mathcal C$, and put $\operatorname{Hom}^\bullet(A,B) := \bigoplus_{j\in\mathbb Z}\operatorname{Hom}_{\mathcal T}(A,B[j])$. For a full triangulated subcategory $\mathcal A\subset\mathcal T$, its left and right orthogonals are
\[
  \begin{aligned}
  {}^\perp\!\mathcal A
    &:=\bigl\{F\in\mathcal T:\operatorname{Hom}^\bullet(F,A)=0\text{ for all }A\in\mathcal A\bigr\},\\
  \mathcal A^\perp
    &:=\bigl\{F\in\mathcal T:\operatorname{Hom}^\bullet(A,F)=0\text{ for all }A\in\mathcal A\bigr\}.
  \end{aligned}
\]

\begin{definition}\label{def:SOD-2-step}\label{def:sod}
An \emph{ordered semi-orthogonal decomposition} (SOD) of $\mathcal T$ (or of $\mathcal C$, when equipped with induced dg enhancements), written
\[
  \mathcal T=\langle\mathcal A_1,\ldots,\mathcal A_m\rangle,
\]
is a tuple of full triangulated subcategories $\mathcal A_1,\ldots,\mathcal A_m\subseteq\mathcal T$ such that:
\begin{enumerate}
  \item $\operatorname{Hom}^\bullet(A_j,A_i)=0$ whenever $j>i$, $A_i\in\mathcal A_i$, and $A_j\in\mathcal A_j$; and
  \item $\mathcal A_1,\ldots,\mathcal A_m$ generate $\mathcal T$ as a triangulated category (so every $F\in\mathcal T$ admits a Postnikov filtration $0=F_m\to F_{m-1}\to\cdots\to F_0=F$ with $\operatorname{Cone}(F_i\to F_{i-1})\in\mathcal A_i$).
\end{enumerate}
\end{definition}

\begin{proposition}[{\cite{BondalKapranov1990Serre,BondalVanDenBergh2003}}]\label{prop:sod-two-step-equiv}
Let $\mathcal C$ be a smooth proper category with $\mathcal T=H^0(\mathcal C)$. In any semi-orthogonal decomposition $\mathcal T=\langle\mathcal A_1,\ldots,\mathcal A_m\rangle$, every component $\mathcal A_i$ is automatically admissible (hence smooth and proper). For $m=2$, the map $\mathcal D\mapsto\langle\mathcal D,{}^\perp\!\mathcal D\rangle$ is a bijection between admissible subcategories of $\mathcal T$ and two-step decompositions $\mathcal T=\langle\mathcal C_1,\mathcal C_2\rangle$ (with inverse $\langle\mathcal C_1,\mathcal C_2\rangle\mapsto\mathcal C_1=\mathcal C_2^\perp$), and the Serre functor $S_{\mathcal T}$ satisfies
\begin{equation}\label{eq:sod-serre-orthogonals}
  \mathcal D^\perp = S_{\mathcal T}({}^\perp\!\mathcal D),
  \qquad
  {}^\perp({}^\perp\!\mathcal D) = S_{\mathcal T}^{-1}(\mathcal D),
  \qquad
  (\mathcal D^\perp)^\perp = S_{\mathcal T}(\mathcal D).
\end{equation}
\end{proposition}
\begin{proof}
For $\mathcal T=\langle\mathcal C_1,\mathcal C_2\rangle$, the Postnikov triangle $C_2\to F\to C_1\to C_2[1]$ ($C_i\in\mathcal C_i$) of each $F\in\mathcal T$ is functorial by $\operatorname{Hom}^\bullet(\mathcal C_2,\mathcal C_1)=0$, providing a left adjoint to $\mathcal C_1\hookrightarrow\mathcal T$ and a right adjoint to $\mathcal C_2\hookrightarrow\mathcal T$; Proposition~\ref{prop:admissible-characterizations} then makes both $\mathcal C_1$ and $\mathcal C_2$ two-sided admissible, and induction on $m$ yields admissibility of every $\mathcal A_i$. Conversely, if $i\colon\mathcal D\hookrightarrow\mathcal T$ is admissible, completing the counit $i i^R(F)\to F$ and the unit $F\to i i^L(F)$ to distinguished triangles gives $\mathcal T=\langle\mathcal D^\perp,\mathcal D\rangle = \langle\mathcal D,{}^\perp\!\mathcal D\rangle$. The identities~\eqref{eq:sod-serre-orthogonals} follow immediately from $\operatorname{Hom}^\bullet(D,S_{\mathcal T}F)\cong\operatorname{Hom}^\bullet(F,D)^*$.
\end{proof}

Passing between $\langle\mathcal D,{}^\perp\!\mathcal D\rangle$ and $\langle\mathcal D^\perp,\mathcal D\rangle$ is an instance of \emph{mutation}: inside a two-step block $\langle\mathcal A_1,\mathcal A_2\rangle$, the left mutation functor $\mathbb L_{\mathcal A_1}$ restricts to an equivalence $\mathcal A_2\xrightarrow{\sim}\mathcal A_1^\perp\cap\langle\mathcal A_1,\mathcal A_2\rangle$ (with inverse given by the right mutation $\mathbb R_{\mathcal A_1}$), transforming $\langle\mathcal A_1,\mathcal A_2\rangle$ into $\langle\mathbb L_{\mathcal A_1}(\mathcal A_2),\mathcal A_1\rangle$, and adjacent mutations on an $m$-step decomposition generate an action of the braid group $B_m$ \cite{BondalKapranov1990Serre}.

Because the Postnikov filtration triangles are generally nonsplit, an ordered SOD $\mathcal T=\langle\mathcal A_1,\mathcal A_2\rangle$ is not equivalent to the orthogonal direct sum $\mathcal A_1\oplus\mathcal A_2$. Writing $i_j\colon\mathcal A_j\hookrightarrow\mathcal C$ ($j=1,2$) with adjoints $i_j^L\dashv i_j\dashv i_j^R$, the directed morphisms from $\mathcal A_1$ to $\mathcal A_2$ are encoded by the perfect \emph{gluing bimodule}
\begin{equation}\label{eq:sod-gluing-adjunction}
  M_{12}(A_1,A_2) \;:=\; \operatorname{RHom}_{\mathcal C}(i_1 A_1, i_2 A_2)
  \;\simeq\; \operatorname{RHom}_{\mathcal A_1}\bigl(A_1, i_1^R i_2(A_2)\bigr)
  \;\simeq\; \operatorname{RHom}_{\mathcal A_2}\bigl(i_2^L i_1(A_1), A_2\bigr),
\end{equation}
which reconstructs $\mathcal C$ up to derived Morita equivalence as the pretriangulated idempotent-complete hull of the upper-triangular dg category formed from $\mathcal A_1$, $\mathcal A_2$, and $M_{12}$ \cite{KuznetsovLunts2015, Orlov2016Gluing}. (For $m\ge 3$ components, reconstructing $\mathcal C$ requires in addition the coherent composition morphisms $M_{ij}\otimes^{\mathbb L}_{\mathcal A_j} M_{jk}\to M_{ik}$.)

\subsection{Calabi--Yau orthogonality and fractional periodicity}
\label{ss:sod-calabi-yau-orthogonality}

When the Serre functor is a shift, semi-orthogonality upgrades to two-sided orthogonality and all gluing bimodules vanish. A smooth proper category $\mathcal C$ with $\mathcal T=H^0(\mathcal C)$ is \emph{$d$-Calabi--Yau} if $S_{\mathcal T}\simeq[d]$, and \emph{fractional Calabi--Yau} of dimension $n/m$ if there exist integers $m>0$ and $n$ such that
\begin{equation}\label{eq:sod-fractional-cy}
  S_{\mathcal T}^{m}\;\simeq\;[n],
\end{equation}
so that the Serre functor has finite order modulo shifts \cite{Kuznetsov2019FractionalCY}. Write
\[
  HH^0(\mathcal C) \;:=\; H^0\operatorname{RHom}_{\mathcal C^e}(\Delta_{\mathcal C},\Delta_{\mathcal C})
  \;\cong\; \operatorname{Hom}_{H^0(\operatorname{Fun}^{\mathrm{ex}}(\mathcal C,\mathcal C))}(\operatorname{id}_{\mathcal C},\operatorname{id}_{\mathcal C})
\]
for the degree-zero Hochschild cohomology of $\mathcal C$.

\begin{proposition}\label{prop:sod-cy-orthogonal}
Let $\mathcal C$ be a smooth proper $d$-Calabi--Yau category with $\mathcal T=H^0(\mathcal C)$. Every semi-orthogonal decomposition of $\mathcal T$ is completely orthogonal ($\mathcal T\simeq\mathcal A\oplus\mathcal B$). If, in addition, $HH^0(\mathcal C)=k$, then $\mathcal T$ is \emph{indecomposable}: it admits no semi-orthogonal decomposition into nonzero subcategories.
\end{proposition}
\begin{proof}
Let $\mathcal T=\langle\mathcal A,\mathcal B\rangle$. For $A\in\mathcal A$ and $B\in\mathcal B$, semi-orthogonality gives $\operatorname{Hom}^\bullet(B,A)=0$, so Serre duality and $S_{\mathcal T}\simeq[d]$ yield
\[
  \operatorname{Hom}^\bullet(A,B) \;\cong\; \operatorname{Hom}^\bullet(B,A[d])^* \;=\; 0.
\]
Hence the gluing bimodule $M_{12}$ is acyclic and $\mathcal T\simeq\mathcal A\oplus\mathcal B$. If both $\mathcal A$ and $\mathcal B$ are nonzero, the projection onto $\mathcal A$ defines an idempotent endomorphism of $\operatorname{id}_{\mathcal C}$ distinct from $0$ and $\operatorname{id}_{\mathcal C}$, contradicting $HH^0(\mathcal C)=k$.
\end{proof}

For a connected smooth projective variety $X$ with $K_X\cong\mathcal O_X$, one has $S_X\simeq[\dim X]$ and $HH^0\bigl(\operatorname{Perf}(X)\bigr)\cong H^0(X,\mathcal O_X)=\mathbb C$, so $D^b(X)$ is indecomposable; here both the derived category and the coarse chemical formula $\mathsf{CF}_{\mathrm{coarse}}(X)=1\cdot[H^\ast(X)]$ (Lemma~\ref{lem:nef-canonical}) are indecomposable.

By contrast, fractional Calabi--Yau periodicity~\eqref{eq:sod-fractional-cy} with $m\ge 2$ does not force two-sided orthogonality, creating an immediate divergence from coarse Hodge atoms. Let $Y$ be a smooth complex Enriques surface: its canonical bundle $K_Y$ is nontrivial and $2$-torsion ($K_Y^{\otimes 2}\cong\mathcal O_Y$), so $K_Y$ is nef and $\mathsf{CF}_{\mathrm{coarse}}(Y)=1\cdot[H^\ast(Y)]$ consists of a single coarse Hodge atom by Lemma~\ref{lem:nef-canonical}. Categorically, however,
\[
  S_{D^b(Y)}=(-\otimes K_Y)[2],\qquad S_{D^b(Y)}^2\simeq[4],
\]
while $h^1(Y,\mathcal O_Y)=h^2(Y,\mathcal O_Y)=0$ makes $\mathcal O_Y$ (and in fact an exceptional collection of length $10$) admissible inside $D^b(Y)$, producing a nontrivial semi-orthogonal decomposition.

\section{Additive invariants and integral topological \texorpdfstring{$K$}{K}-theory lattices}
\label{sec:sod-additive-lattices}

\subsection{Hochschild and SODs}
For any small $k$-linear dg category $\mathcal C$ with derived enveloping category $\mathcal C^e = \mathcal C^{\mathrm{op}}\otimes_k^{\mathbb L}\mathcal C$, its \emph{Hochschild homology} is
\[
  HH_\bullet(\mathcal C)
  \;:=\;
  H_\bullet\bigl(\Delta_{\mathcal C^{\mathrm{op}}}\otimes_{\mathcal C^e}^{\mathbb L}\Delta_{\mathcal C}\bigr),
\]
which for a smooth proper category $\mathcal C$ is equivalently computed via the Serre functor as
\[
  HH_i(\mathcal C) \;\cong\; H^{-i}\operatorname{RHom}_{\operatorname{Fun}^{\mathrm{ex}}(\mathcal C,\mathcal C)}(\operatorname{id}_{\mathcal C},S_{\mathcal C}).
\]
Explicitly, this derived tensor product is modeled by the Hochschild chain complex $(CC_\bullet(\mathcal C),b)$, equipped with Connes's operator $B$ satisfying $b^2=B^2=bB+Bb=0$. Adjoining a formal variable $u$ of homological degree $-2$ defines the \emph{negative cyclic} and \emph{periodic cyclic} complexes
\begin{equation}\label{eq:sod-cyclic-complexes}
  CC^-_\bullet(\mathcal C) := \bigl(CC_\bullet(\mathcal C)[[u]],\,b+uB\bigr),\qquad
  CC^{\mathrm{per}}_\bullet(\mathcal C) := \bigl(CC_\bullet(\mathcal C)((u)),\,b+uB\bigr),
\end{equation}
whose homologies are denoted by $HC^-_\bullet(\mathcal C)$ and $HP_\bullet(\mathcal C)$, respectively \cite[\S2.2]{KatzarkovKontsevichPantev2008}.

For $\mathcal C=\operatorname{Perf}(X)$ of a smooth projective variety $X$ over $k$, the Hochschild--Kostant--Rosenberg (HKR) isomorphism gives
\[
  HH_m\bigl(\operatorname{Perf}(X)\bigr)
  \;\cong\;
  \bigoplus_{p-q=m} H^q(X,\Omega_X^p),
\]
matching the Hochschild-weight grading $p-q=m$ used to define the Hodge polynomial $P_\alpha(t)$ of a coarse Hodge atom in Definition~\ref{def:hodge_atom_invariants}, while $HP_\bullet\bigl(\operatorname{Perf}(X)\bigr)$ recovers the two-periodic algebraic de Rham cohomology of $X$ over $k((u))$.

For an arbitrary smooth proper dg category $\mathcal C$ over a field $k$ of characteristic zero, Kaledin's degeneration theorem \cite{Kaledin2017Cyclic} proves that the noncommutative Hodge-to-de Rham spectral sequence degenerates at $E_1$. Consequently, $HC^-_\bullet(\mathcal C)$ is a finite-rank $\mathbb Z/2\mathbb Z$-graded free $k[[u]]$-module satisfying
\[
  HC^-_\bullet(\mathcal C)\big/u\,HC^-_\bullet(\mathcal C) \;\cong\; HH_\bullet(\mathcal C),
  \qquad
  HP_\bullet(\mathcal C) \;\cong\; HC^-_\bullet(\mathcal C)\otimes_{k[[u]]} k((u)),
\]
and, since $\mathcal C$ is $\mathbb Z$-graded, carries a canonical meromorphic $u$-connection with a \emph{regular} singularity (pole order one) at $u=0$, furnishing the formal de Rham lattice of Section~\ref{sec:ncHodge}. This is in contrast to the A-model quantum connection of Chapter~\ref{chap:f-bundles}, which has a pole of order two at $u=0$ whenever $\boldsymbol\kappa_b\neq 0$, and to the $\mathbb Z/2\mathbb Z$-graded categories of matrix factorizations of Section~\ref{ss:sod-b-categorical}, whose $u$-connection can also have a pole of order two.

Under any semi-orthogonal decomposition $\mathcal T=\langle\mathcal A_1,\ldots,\mathcal A_m\rangle$ of a smooth proper category, Hochschild homology splits additively across all degrees \cite[Theorem~7.3]{KuznetsovHH},
\begin{equation}\label{eq:sod-hh-additive}
  HH_\bullet(\mathcal T)
  \;\cong\;
  \bigoplus_{i=1}^m HH_\bullet(\mathcal A_i),
\end{equation}
and the same direct-sum decomposition holds for $HC^-_\bullet$ (compatibly with the $u$-adic filtration and canonical $u$-connection), $HP_\bullet$, $K_0$, and all additive invariants of noncommutative motives \cite{Tabuada2015-tu}. Every additive invariant therefore forgets the gluing bimodules~\eqref{eq:sod-gluing-adjunction}.

\subsection{The Euler form and Mukai pairing}
\label{ss:sod-euler-mukai}

On a proper dg category $\mathcal C$ with triangulated homotopy category $\mathcal T=H^0(\mathcal C)$, the Grothendieck group $K_0(\mathcal T)$ carries the bilinear \emph{Euler form}
\begin{equation}\label{eq:sod-euler-form}
  \chi_{\mathcal C}([E],[F])
  \;:=\;
  \sum_{j\in\mathbb Z}(-1)^j \dim_k\operatorname{Hom}_{\mathcal T}(E,F[j]).
\end{equation}
When $\mathcal C$ is smooth and proper, Serre duality gives
\begin{equation}\label{eq:sod-euler-serre}
  \chi_{\mathcal C}(x,y) = \chi_{\mathcal C}(y,S_{\mathcal T,*}x),
  \qquad x,y\in K_0(\mathcal T),
\end{equation}
identifying the left and right radicals of $\chi_{\mathcal C}$, so the numerical Grothendieck group $K_0^{\mathrm{num}}(\mathcal T):= K_0(\mathcal T)/\operatorname{rad}\chi_{\mathcal C}$ carries a nondegenerate (generally nonsymmetric) bilinear pairing of finite rank. Under an ordered decomposition $\mathcal T=\langle\mathcal A_1,\ldots,\mathcal A_m\rangle$, one-sided vanishing $\operatorname{Hom}^\bullet(\mathcal A_j,\mathcal A_i)=0$ ($j>i$) splits $K_0^{\mathrm{num}}(\mathcal T)=\bigoplus_{i=1}^m K_0^{\mathrm{num}}(\mathcal A_i)$ into a block-upper-triangular Gram matrix $B$, in terms of which~\eqref{eq:sod-euler-serre} expresses the numerical Serre operator as
\begin{equation}\label{eq:sod-linear-serre}
  S_* \;=\; B^{-1}B^{\mathsf T}.
\end{equation}

Across all Hochschild degrees, every smooth proper category $\mathcal C$ carries a nondegenerate \emph{Mukai pairing}
\begin{equation}\label{eq:sod-hh-mukai-super}
  \langle-,-\rangle_{\mathrm{Mukai}}\colon
  HH_j(\mathcal C)\otimes_k HH_{-j}(\mathcal C^{\mathrm{op}}) \longrightarrow k,
\end{equation}
which extends $\chi_{\mathcal C}$ via the categorical Chern character $\operatorname{ch}_{\mathcal C}\colon K_0(\mathcal T)\to HH_0(\mathcal C)$ according to Shklyarov's noncommutative Hirzebruch--Riemann--Roch formula \cite{Shklyarov2013HRR}.

\subsection{Integral lattices from topological \texorpdfstring{$K$}{K}-theory}
\label{ss:sod-topological-k}

While $HC^-_\bullet(\mathcal C)$ provides a formal de Rham lattice over $\mathbb C[[u]]$ for any smooth proper $\mathbb C$-linear dg category, equipping $HP_\bullet(\mathcal C)$ with an \emph{integral} Betti lattice uses geometric input. Let $X$ be a smooth projective complex variety and let $\mathcal A\subset\operatorname{Perf}(X)$ be an admissible subcategory (Definition~\ref{def:sod-admissible}). Blanc's topological $K$-theory functor \cite{Blanc2016TopK} assigns two-periodic abelian groups $K_i^{\mathrm{top}}(\mathcal A)$ ($i\in\mathbb Z$) to complex dg categories, recovering complex topological $K$-theory on $X$:
\begin{equation}\label{eq:sod-blanc-geometric}
  K_i^{\mathrm{top}}\bigl(\operatorname{Perf}(X)\bigr) \;\cong\; KU^{-i}(X^{\mathrm{an}}).
\end{equation}
Because $\mathcal A\subset\operatorname{Perf}(X)$ is admissible, its inclusion and adjoint projections make $K_i^{\mathrm{top}}(\mathcal A)$ a direct summand of $KU^{-i}(X^{\mathrm{an}})$ \cite[Theorem~5.1 and Proposition~5.4(1)]{Perry2022IntegralHodge}, hence a finitely generated abelian group. Passing to torsion-free quotients defines the finite-rank free $\mathbb Z$-modules
\begin{equation}\label{eq:sod-integral-lattices}
  \Lambda_{\bar i}(\mathcal A)
    := K_i^{\mathrm{top}}(\mathcal A)\big/\operatorname{Tor}K_i^{\mathrm{top}}(\mathcal A)
  \quad (i=0,1),
  \qquad
  \Lambda(\mathcal A) := \Lambda_{\bar 0}(\mathcal A)\oplus\Lambda_{\bar 1}(\mathcal A),
\end{equation}
and we write $\Lambda_{\bar i}(X):=\Lambda_{\bar i}\bigl(\operatorname{Perf}(X)\bigr)$.

By Blanc's comparison theorem and Perry's Hodge-structure theorem \cite{Blanc2016TopK}, \cite[Proposition~5.4]{Perry2022IntegralHodge}, the periodic topological Chern character is an isomorphism
\begin{equation}\label{eq:sod-topchern}
  \operatorname{ch}^{\mathrm{top}}_{\mathrm{per}}\colon
  \Lambda_{\bar i}(\mathcal A)\otimes_{\mathbb Z}\mathbb C((u))
  \xrightarrow{\ \sim\ } HP_{\bar i}(\mathcal A)
  \qquad (i=0,1),
\end{equation}
and $\Lambda_{\bar i}(\mathcal A)$ carries a canonical pure integral Hodge structure of weight $-i$ whose Hodge filtration satisfies
\[
  \operatorname{gr}_F^p\bigl(\Lambda_{\bar i}(\mathcal A)\otimes_{\mathbb Z}\mathbb C\bigr)
  \;\cong\; HH_{i+2p}(\mathcal A).
\]
For $\mathcal A=\operatorname{Perf}(X)$, the rational topological Chern character identifies this weight-$(-i)$ Hodge structure with the direct sum of Tate-twisted Betti cohomologies \cite[Proposition~5.4(2)]{Perry2022IntegralHodge}:
\begin{equation}\label{eq:sod-perry-chern-betti}
  \Lambda_{\bar i}(X)\otimes_{\mathbb Z}\mathbb Q
  \;\xrightarrow{\;\sim\;}\;
  \bigoplus_{k\in\mathbb Z} H^{2k-i}(X,\mathbb Q)(k).
\end{equation}

Topological $K$-theory also carries an integral \emph{Euler pairing} on both parities \cite[Lemma~5.2]{Perry2022IntegralHodge},
\begin{equation}\label{eq:sod-topological-euler}
  \chi^{\mathrm{top}}_{\mathcal A,i}\colon
  \Lambda_{\bar i}(\mathcal A)\otimes_{\mathbb Z}\Lambda_{\bar i}(\mathcal A)\longrightarrow\mathbb Z
  \qquad (i=0,1),
\end{equation}
which on $\mathcal A=\operatorname{Perf}(X)$ is the $K$-theoretic index pairing
\begin{equation}\label{eq:sod-topological-index}
  \chi_X^{\mathrm{top}}(v,w) = p_!\bigl(v^\vee\otimes w\bigr)\in\mathbb Z,
  \qquad v,w\in KU^{-i}(X^{\mathrm{an}}),
\end{equation}
where $p\colon X\to\operatorname{Spec}\mathbb C$ is the structure morphism and $p_!$ combines the complex $K$-orientation pushforward with Bott periodicity~\eqref{eq:sod-blanc-geometric}. On both $i=0$ and $i=1$, $\chi^{\mathrm{top}}_{\mathcal A,i}$ extends~\eqref{eq:sod-euler-form} and satisfies the ungraded Serre identity $\chi^{\mathrm{top}}_{\mathcal A,i}(v,w)=\chi^{\mathrm{top}}_{\mathcal A,i}(w,S_{\mathcal A,*}v)$.

\begin{proposition}\label{prop:sod-integral-lattice-pairing}
Let $X$ be a smooth projective complex variety and $j\colon\mathcal A\hookrightarrow\operatorname{Perf}(X)$ an admissible subcategory. For each $i\in\{0,1\}$, the pairing $\chi^{\mathrm{top}}_{\mathcal A,i}$ on $\Lambda_{\bar i}(\mathcal A)$ is unimodular (determinant $\pm 1$), the map $j_*\colon\Lambda_{\bar i}(\mathcal A)\hookrightarrow\Lambda_{\bar i}(X)$ is a primitive, form-preserving embedding, and $j_* j^L_*$ and $j_* j^R_*$ are integral idempotent projections onto $j_*\Lambda_{\bar i}(\mathcal A)$ along $\Lambda_{\bar i}({}^\perp\!\mathcal A)$ and $\Lambda_{\bar i}(\mathcal A^\perp)$, respectively. More generally, any semi-orthogonal decomposition $\operatorname{Perf}(X)=\langle\mathcal A_1,\ldots,\mathcal A_m\rangle$ induces an integral direct-sum decomposition $\Lambda_{\bar i}(X)=\bigoplus_{r=1}^m\Lambda_{\bar i}(\mathcal A_r)$ in which $\chi^{\mathrm{top}}_{X,i}$ is block upper triangular with unimodular diagonal blocks.
\end{proposition}
\begin{proof}
By Poincar\'e duality on $X$, the pairing $\chi_X^{\mathrm{top}}$ is unimodular on $\Lambda_{\bar i}(X)$. By Perry \cite[Theorem~5.1]{Perry2022IntegralHodge} and \cite[Lemma~5.2(1)]{Perry2022IntegralHodge}, any decomposition $\operatorname{Perf}(X)=\langle\mathcal A_1,\ldots,\mathcal A_m\rangle$ splits $\Lambda_{\bar i}(X)$ over $\mathbb Z$ into the direct sum of $\Lambda_{\bar i}(\mathcal A_r)$ ($1\le r\le m$), with $\chi_X^{\mathrm{top}}(v,w)=0$ whenever $v\in\Lambda_{\bar i}(\mathcal A_r)$, $w\in\Lambda_{\bar i}(\mathcal A_s)$, and $r>s$. Since the determinant of $\chi_X^{\mathrm{top}}$ is $\pm 1$ and equals the product of the determinants of the integral diagonal blocks $\chi^{\mathrm{top}}_{\mathcal A_r, i}$, every block is unimodular. Specializing to $\langle\mathcal A,{}^\perp\!\mathcal A\rangle$ and $\langle\mathcal A^\perp,\mathcal A\rangle$ shows that $j_*$ is primitive and that $j_* j^L_*$ and $j_* j^R_*$ are integral idempotent projections.
\end{proof}

\subsection{Phantoms and Bridgeland stability}
\label{ss:sod-phantoms}

Additive invariants can vanish entirely on a nonzero admissible subcategory, producing a second contrast between semi-orthogonal decompositions and coarse Hodge atoms.

\begin{definition}\label{def:sod-phantom}
A nonzero admissible subcategory $\mathfrak P\subset D^b(X)$ of a smooth projective variety $X$ is called a \emph{phantom} if $HH_\bullet(\mathfrak P)=0$ and $K_0(\mathfrak P)=0$, and a \emph{quasiphantom} if $HH_\bullet(\mathfrak P)=0$ while $K_0(\mathfrak P)$ is a nonzero finite abelian group.
\end{definition}

For example, the determinantal Barlow surface $S$ \cite{BohningGrafKatzarkovSosna2015} is a smooth minimal surface of general type with $p_{\mathsf g}=q=0$ and $K_S^2=1$. Because $K_S$ is nef (it is the pullback of the ample canonical class of the four-nodal canonical model, hence nef and big but not ample), Lemma~\ref{lem:nef-canonical} gives $\mathsf{CF}_{\mathrm{coarse}}(S)=1\cdot[H^\ast(S)]$, a single coarse Hodge atom of rank $b_0+b_2+b_4=11$. Yet $D^b(S)$ admits an exceptional collection of length $11$ whose orthogonal complement $\mathfrak P$ is nonzero:
\[
  D^b(S)=\langle\mathfrak P,E_1,\ldots,E_{11}\rangle,
  \qquad HH_\bullet(\mathfrak P)=K_0(\mathfrak P)=0.
\]
By Kaledin's degeneration theorem and~\eqref{eq:sod-topchern}, $HH_\bullet(\mathfrak P)=0$ forces $HC^-_\bullet(\mathfrak P)=0$ and $\Lambda(\mathfrak P)=0$, so both the negative cyclic lattice and the torsion-free topological $K$-lattice vanish on $\mathfrak P$. Such a category cannot itself carry a Bridgeland stability condition \cite{Bridgeland2007} (Proposition~\ref{prop:sod-phantom-stability} below); to exclude it as an admissible component of $D^b(X)$, one would additionally need a result inducing a stability condition on that component from one on $D^b(X)$.

Recall that a stability condition $(Z,\mathcal P)$ on a triangulated category $\mathcal A$ consists of a group homomorphism $Z\colon K_0(\mathcal A)\to\mathbb C$ (the central charge) and a slicing $\{\mathcal P(\phi)\}_{\phi\in\mathbb R}$ satisfying the Harder--Narasimhan filtration property, such that every nonzero semistable object $E\in\mathcal P(\phi)$ satisfies $Z([E])\in\mathbb R_{>0}e^{\mathbf i\pi\phi}$.

\begin{proposition}\label{prop:sod-phantom-stability}
A nonzero triangulated category $\mathcal A$ whose Grothendieck group $K_0(\mathcal A)$ is finite admits no Bridgeland stability condition. In particular, no nonzero phantom or quasiphantom admits a Bridgeland stability condition.
\end{proposition}
\begin{proof}
Since $K_0(\mathcal A)$ is finite and $\mathbb C$ is torsion-free, every homomorphism $Z\colon K_0(\mathcal A)\to\mathbb C$ vanishes identically. On the other hand, since $\mathcal A\neq 0$, the Harder--Narasimhan filtration of any nonzero object produces a nonzero semistable object $E\in\mathcal P(\phi)$, which must satisfy $Z([E])\neq 0$, a contradiction.
\end{proof}

By contrast, bounded $t$-structures do exist on almost all known phantom and quasiphantom categories \cite{KuznetsovPerry2026tStructures}; on such categories it is the central charge, not the heart, that obstructs the existence of stability conditions.

\section{Geometric decompositions, Kuznetsov components, and families}
\label{sec:sod-geometric}

Let $X$ be a smooth projective complex variety, with projections $p_1,p_2\colon X\times X\to X$. Every perfect complex $\mathcal K\in\operatorname{Perf}(X\times X)$ defines an exact Fourier--Mukai endofunctor
\[
  \Phi_{\mathcal K}\colon\operatorname{Perf}(X)\longrightarrow\operatorname{Perf}(X),
  \qquad
  \Phi_{\mathcal K}(F) := Rp_{1*}\bigl(\mathcal K\otimes^{\mathbb L} Lp_2^*F\bigr),
\]
with $\Phi_{\mathcal O_{\Delta_X}}\simeq\operatorname{id}_{\operatorname{Perf}(X)}$, and composition is represented by kernel convolution, $\mathcal K\star\mathcal L := Rp_{13*}(Lp_{12}^*\mathcal K\otimes^{\mathbb L} Lp_{23}^*\mathcal L)$. On topological $K$-theory, $\mathcal K$ induces the integral correspondence
\begin{equation}\label{eq:sod-k-kernel-action}
  \Phi^K_{\mathcal K}(v)
  \;:=\;
  p_{1!}\bigl(p_2^*v\cdot[\mathcal K]_{\mathrm{top}}\bigr),
  \qquad v\in KU^*(X^{\mathrm{an}}).
\end{equation}

For any admissible subcategory $j\colon\mathcal A\hookrightarrow\operatorname{Perf}(X)$, Kuznetsov's representability theorem for projection functors \cite[Theorem~3.7]{KuznetsovHH} represents $\Pi_{\mathcal A}^{\mathrm L}=j j^L$ and $\Pi_{\mathcal A}^{\mathrm R}=j j^R$ by convolution-idempotent perfect kernels $\mathcal P_{\mathcal A}^{\mathrm L},\mathcal P_{\mathcal A}^{\mathrm R}\in\operatorname{Perf}(X\times X)$ fitting into distinguished triangles
\begin{equation}\label{eq:sod-general-kernel-triangles}
  \mathcal P_{\mathcal A}^{\mathrm R} \longrightarrow \mathcal O_{\Delta_X} \longrightarrow \mathcal K_{\mathcal A^\perp} \longrightarrow \mathcal P_{\mathcal A}^{\mathrm R}[1],
  \qquad
  \mathcal K_{{}^\perp\!\mathcal A} \longrightarrow \mathcal O_{\Delta_X} \longrightarrow \mathcal P_{\mathcal A}^{\mathrm L} \longrightarrow \mathcal K_{{}^\perp\!\mathcal A}[1],
\end{equation}
whose connecting morphisms encode the gluing bimodules between $\mathcal A$ and its orthogonals, while applying~\eqref{eq:sod-k-kernel-action} recovers the integral projections $j_* j^L_*$ and $j_* j^R_*$ of Proposition~\ref{prop:sod-integral-lattice-pairing}.

An object $E\in D^b(X)$ is called \emph{exceptional} if $\operatorname{Ext}^0_X(E,E)=\mathbb C$ and $\operatorname{Ext}^j_X(E,E)=0$ for all $j\neq 0$. Each exceptional object generates an admissible subcategory $\langle E\rangle\simeq D^b(\mathrm{pt})$ whose right projection functor and left mutation triangle are
\begin{equation}\label{eq:sod-exceptional-projector}
  \Pi_E(F) = \operatorname{RHom}_X(E,F)\otimes_{\mathbb C} E,
\end{equation}
\begin{equation}\label{eq:sod-left-mutation}
  \operatorname{RHom}_X(E,F)\otimes_{\mathbb C} E \xrightarrow{\ \operatorname{ev}\ } F \longrightarrow \mathbb L_E(F) \longrightarrow \operatorname{RHom}_X(E,F)\otimes_{\mathbb C} E[1],
\end{equation}
with $\mathbb L_E(F)\in E^\perp$, represented on $X\times X$ by the kernel triangle
\begin{equation}\label{eq:sod-kernel-triangle}
  E\boxtimes E^\vee \longrightarrow \mathcal O_{\Delta_X} \longrightarrow \mathcal K_{E^\perp} \longrightarrow (E\boxtimes E^\vee)[1].
\end{equation}
An ordered tuple $(E_1,\ldots,E_m)$ of exceptional objects satisfying $\operatorname{Hom}^\bullet(E_j,E_i)=0$ for all $j>i$ is an \emph{exceptional collection}, and is \emph{full} if it generates $D^b(X)$.

\begin{example}\label{ex:sod-projective}
By Beilinson's resolution of the diagonal \cite{Beilinson1978}, $\mathbb P^n$ admits the full exceptional collection
\[
  D^b(\mathbb P^n) = \bigl\langle\mathcal O_{\mathbb P^n},\,\mathcal O_{\mathbb P^n}(1),\,\ldots,\,\mathcal O_{\mathbb P^n}(n)\bigr\rangle.
\]
For $\mathbb P^1$, twisting by $\mathcal O(-1)$ gives $D^b(\mathbb P^1)=\langle\mathcal O(-1),\mathcal O\rangle$. Applying~\eqref{eq:sod-left-mutation} with $E=\mathcal O$ and $F=\mathcal O(1)$ produces the Euler triangle $\mathbb C^2\otimes\mathcal O\to\mathcal O(1)\to\mathcal O(-1)[1]$, so $\mathbb L_{\mathcal O}(\mathcal O(1))\simeq\mathcal O(-1)[1]$. Both summands $\langle\mathcal O(-1)\rangle$ and $\langle\mathcal O\rangle$ are equivalent to $D^b(\mathrm{pt})$, glued along $\operatorname{Hom}_{\mathbb P^1}(\mathcal O(-1),\mathcal O)\cong H^0(\mathbb P^1,\mathcal O(1))\cong\mathbb C^2$. In the ordered basis $([\mathcal O(-1)],[\mathcal O])$ of $K_0(\mathbb P^1)\cong\mathbb Z^2$, the Euler Gram matrix $B$ and numerical Serre matrix~\eqref{eq:sod-linear-serre} are
\[
  B = \bigl(\chi(E_i,E_j)\bigr)_{i,j=1}^2 = \begin{pmatrix}1 & 2 \\ 0 & 1\end{pmatrix},
  \qquad
  S_* = B^{-1}B^{\mathsf T} = \begin{pmatrix}-3 & -2 \\ 2 & 1\end{pmatrix},
\]
matching $S_{\mathbb P^1}(-) = (-)\otimes\mathcal O_{\mathbb P^1}(-2)[1]$ via $[\mathcal O(-2)] = 2[\mathcal O(-1)] - [\mathcal O]$ and $[\mathcal O(-3)] = 3[\mathcal O(-1)] - 2[\mathcal O]$.
\end{example}

\subsection{Orlov's projective-bundle and blowup decompositions and Kuznetsov components}
\label{ss:sod-orlov}

Orlov's geometric decompositions provide the categorical counterparts of the projective-bundle and blowup formulas for Hodge atoms established in Chapters~\ref{chap:atoms} and~\ref{chap:f-bundles}.

\begin{theorem}[{\cite{Orlov1993ProjectiveBundles}}]\label{thm:sod-projective}
Let $p\colon\mathbb P(V)\to X$ be the projectivization of a rank-$r$ vector bundle $V$ ($r\ge 2$) over a smooth projective variety $X$. Then the functors $Lp^*(-)\otimes\mathcal O_{\mathbb P(V)}(k)$ are fully faithful and yield a semi-orthogonal decomposition
\[
  D^b\bigl(\mathbb P(V)\bigr)
  =
  \Big\langle p^*D^b(X),\ p^*D^b(X)\otimes\mathcal O(1),\ \ldots,\ p^*D^b(X)\otimes\mathcal O(r-1)\Big\rangle.
\]
\end{theorem}

\begin{theorem}[{\cite{Orlov1993ProjectiveBundles}}]\label{thm:sod-blowup}
Let $Z\subset X$ be a smooth closed subvariety of codimension $r\ge 2$ in a smooth projective variety $X$, and let $\pi\colon\widetilde X=\operatorname{Bl}_Z X\to X$ be the blowup along $Z$, with exceptional divisor $j\colon E\hookrightarrow\widetilde X$ and projection $p\colon E\to Z$. Then $L\pi^*$ and $Rj_*\bigl(Lp^*(-)\otimes\mathcal O_E(k)\bigr)$ are fully faithful and yield a semi-orthogonal decomposition
\[
  D^b(\widetilde X)
  =
  \Big\langle j_*\bigl(p^*D^b(Z)\otimes\mathcal O_E(1-r)\bigr),\ \ldots,\ j_*\bigl(p^*D^b(Z)\otimes\mathcal O_E(-1)\bigr),\ \pi^*D^b(X)\Big\rangle.
\]
\end{theorem}

Applying~\eqref{eq:sod-hh-additive} and Proposition~\ref{prop:sod-integral-lattice-pairing} to Theorems~\ref{thm:sod-projective} and~\ref{thm:sod-blowup} gives
\[
  \begin{aligned}
  HH_\bullet\bigl(\operatorname{Perf}(\mathbb P(V))\bigr) &\cong HH_\bullet\bigl(\operatorname{Perf}(X)\bigr)^{\oplus r},\\
  HH_\bullet\bigl(\operatorname{Perf}(\widetilde X)\bigr) &\cong HH_\bullet\bigl(\operatorname{Perf}(X)\bigr)\oplus HH_\bullet\bigl(\operatorname{Perf}(Z)\bigr)^{\oplus(r-1)},
  \end{aligned}
\]
together with matching integral direct-sum decompositions of $\Lambda_{\bar i}(\mathbb P(V))$ and $\Lambda_{\bar i}(\widetilde X)$. The multiplicities $r$ and $r-1$ match Proposition~\ref{prop:blowup-bundle-coarse} and Theorem~\ref{thm:global-blowup} (compare also \cite{ElaginSchneiderShinder} for atomic decompositions of derived categories of $G$-surfaces). 
\ 

When an exceptional collection $\mathcal E=\langle E_1,\ldots,E_r\rangle\subset D^b(X)$ is not full, its orthogonal complement defines a nontrivial \emph{residual category}:
\[
  D^b(X) = \langle\mathcal E^\perp,\mathcal E\rangle = \langle\mathcal E,{}^\perp\!\mathcal E\rangle,
\]
where $\mathcal E^\perp$ and ${}^\perp\!\mathcal E$ are equivalent as triangulated categories via~\eqref{eq:sod-serre-orthogonals}. For a smooth Fano hypersurface $X_d\subset\mathbb P^N$ of degree $3\le d\le N$, the line bundles $\mathcal O_{X_d},\mathcal O_{X_d}(1),\ldots,\mathcal O_{X_d}(N-d)$ form an exceptional collection, and their right orthogonal is the \emph{Kuznetsov component}
\[
  \begin{aligned}
  \operatorname{Ku}(X_d)
  &\;:=\;
  \bigl\langle\mathcal O_{X_d},\mathcal O_{X_d}(1),\ldots,\mathcal O_{X_d}(N-d)\bigr\rangle^\perp \\
  &\;=\;
  \bigl\{\, F\in D^b(X_d) \;\big|\; \operatorname{Hom}^\bullet(\mathcal O_{X_d}(i),F)=0 \text{ for } 0\le i\le N-d \,\bigr\}.
  \end{aligned}
\]
Setting $c:=\gcd(d,N+1)$, Kuznetsov \cite[Corollaries~3.18 and~4.1]{Kuznetsov2019FractionalCY} proved that the rotation autoequivalence $\mathsf R_X(F):=\mathbb L_{\mathcal O_{X_d}}\bigl(F\otimes\mathcal O_{X_d}(1)\bigr)$ on $\operatorname{Ku}(X_d)$ satisfies $\mathsf R_X^d\simeq[2]$ and yields the Serre periodicity
\begin{equation}\label{eq:sod-hypersurface-serre}
  S_{\operatorname{Ku}(X_d)}^{\,d/c}
  \;\simeq\;
  \left[\frac{(N+1)(d-2)}{c}\right].
\end{equation}
Thus $\operatorname{Ku}(X_d)$ is Calabi--Yau of integer dimension $(N+1)(d-2)/d$ when $d\mid(N+1)$, and fractional Calabi--Yau otherwise. 

\begin{example}\label{ex:sod-cubic}
Let $X\subset\mathbb P^5$ be a smooth cubic fourfold, for which Kuznetsov \cite{Kuznetsov2010} established
\[
  D^b(X)=\bigl\langle\operatorname{Ku}(X),\,\mathcal O_X,\,\mathcal O_X(1),\,\mathcal O_X(2)\bigr\rangle,
  \qquad S_{\operatorname{Ku}(X)}\simeq[2].
\]
Because $h^{3,1}(X)=h^{1,3}(X)=1$, $h^{2,2}(X)=21$, $h^{p,p}(X)=1$ for $p\in\{0,1,3,4\}$, and all other $h^{p,q}(X)$ vanish, HKR gives $\dim HH_0(X)=25$, $\dim HH_{\pm 2}(X)=1$, and $HH_k(X)=0$ for $k\notin\{-2,0,2\}$. Subtracting the three exceptional line bundles via~\eqref{eq:sod-hh-additive} yields
\[
  \dim HH_0\bigl(\operatorname{Ku}(X)\bigr) = 25 - 3 = 22,
  \qquad
  \dim HH_{\pm 2}\bigl(\operatorname{Ku}(X)\bigr) = 1,
\]
matching the Hochschild dimensions of a K3 surface (and matching the $24$-dimensional generalized zero eigenspace $E_0$ of $c_1(T_X)\star_{\mathrm{small}}$ in Example~\ref{ex:prac-cubic-fourfold}, while the three exceptional line bundles match the three simple nonzero eigenvalues). By $2$-Calabi--Yau duality, $HH^0\bigl(\operatorname{Ku}(X)\bigr)\cong HH_2\bigl(\operatorname{Ku}(X)\bigr)\cong\mathbb C$, so $\operatorname{Ku}(X)$ is indecomposable by Proposition~\ref{prop:sod-cy-orthogonal}, and it admits Bridgeland stability conditions both fiberwise and in families \cite{BLMNPS2021, BayerLahozMacriStellari2023} (categorical Torelli theorems are proved in \cite{Huybrechts2017K3Category} for non-special cubic fourfolds and, using stability conditions on $\operatorname{Ku}(X)$, in \cite{LiPertusiZhao2023}; an analogous $2$-Calabi--Yau Kuznetsov component exists on smooth Gushel--Mukai fourfolds \cite{KuznetsovPerry2018GM}).
\end{example}

\subsection{Semi-orthogonal decompositions in families}
\label{sec:category-category-deformations}\label{ss:sod-categorical-molecules}

To study how residual categories and categorical decompositions behave as a smooth projective variety varies in moduli, let $f\colon\mathcal Y\to S$ be a smooth projective morphism to a separated scheme $S$ of finite type over $\mathbb C$. A $T$-linear ordered semi-orthogonal decomposition of $\operatorname{Perf}(\mathcal Y\times_S T)$ over an $S$-scheme $T\to S$ is encoded by a Postnikov filtration of the relative diagonal sheaf $\mathcal O_{\Delta_{\mathcal Y_T/T}}$ by relative Fourier--Mukai projection kernels on $\mathcal Y_T\times_T\mathcal Y_T$ (extending~\eqref{eq:sod-general-kernel-triangles}).

\begin{theorem}[{\cite[Theorems~A and~B]{BelmansOkawaRicolfi2025}}]\label{thm:category-sod-deformation}
Let $f\colon\mathcal Y\to S$ be a smooth projective morphism to a separated finite-type $\mathbb C$-scheme $S$, and fix $\ell\ge 2$.
\begin{enumerate}
  \item The \'etale sheaf assigning to each affine $S$-scheme $T\to S$ the set of $T$-linear ordered semi-orthogonal decompositions of length $\ell$ of $\operatorname{Perf}(\mathcal Y\times_S T)$ is represented by an algebraic space $\operatorname{SOD}^\ell_f$ that is \'etale over $S$.
  \item Any semi-orthogonal decomposition of a geometric fiber of $f$ extends over an \'etale neighborhood of that point in $S$, and any two extensions agreeing on that geometric fiber coincide after further \'etale localization.
\end{enumerate}
\end{theorem}

Theorem~\ref{thm:category-sod-deformation} shows that semi-orthogonal decompositions are locally rigid in families, while globalizing an \'etale-local decomposition across $S$ can be obstructed by monodromy ($\operatorname{SOD}^\ell_f\to S$ need not be separated or quasi-compact; see also \cite{BastianelliBelmansOkawaRicolfi2025}). At the level of a fixed decomposition $\mathcal C=\langle\mathcal A_1,\ldots,\mathcal A_m\rangle$, grouping a consecutive interval $I=[i,j]$ defines an admissible \emph{categorical block} $\mathcal C_I:=\langle\mathcal A_i,\ldots,\mathcal A_j\rangle$, which retains the internal gluing bimodules among $\mathcal A_i,\ldots,\mathcal A_j$ while splitting additively on $HH_\bullet$, $HC^-_\bullet$, and $\Lambda_{\bar r}$, paralleling how a spectral molecule in Section~\ref{sec:molecule-molecules} groups coalescing eigenvalue branches into a single local $F$-bundle factor.

\section{Cubic fourfolds: categorical K3 surfaces and integral Hodge atoms}
\label{sec:sod-kuznetsov-2026}

Smooth cubic fourfolds in Hassett divisors provide a direct test of whether categorical decompositions capture all atomic obstructions to rationality. In \cite{OpenAI2026GeometricK3}, genus-zero gravitational descendent Gromov--Witten operators on integral transcendental lattices are combined with a four-dimensional Sarkisov-link analysis to prove that very general cubic fourfolds in Hassett divisors of sufficiently large admissible discriminant are irrational, even though their Kuznetsov components are equivalent to derived categories of smooth projective K3 surfaces. Shortly afterward, Gu\'er\'e \cite{Guere2026IntegralHodgeAtoms} proved that the Gromov--Witten operator algebra of \cite{OpenAI2026GeometricK3} coincides with the transcendental restriction of the Euler operator, deduced its integral blowup decomposition directly from Iritani's quantum blowup theorem \cite{iritani2023quantumcohomologyblowups}, and reformulated the resulting invariant as an integral refinement of Hodge atoms. We develop both components of this circle of results below in the non-Archimedean framework of Chapters~\ref{chap:atoms} and~\ref{chap:f-bundles}.

\subsection{Hassett divisors, Mukai lattices, and Kuznetsov's conjecture}
\label{ss:sod-kuznetsov-hassett}

Let $X\subset\mathbb P^5$ be a smooth complex cubic fourfold with hyperplane class $h=c_1(\mathcal O_X(1))$, intersection form $q_X(a,b)=\int_X a\cup b$ on $H^4(X,\mathbb Z)$, primitive cohomology $H^4_{\mathrm{prim}}(X,\mathbb Z)=(h^2)^\perp$, and Kuznetsov component $\operatorname{Ku}(X)=\langle\mathcal O_X,\mathcal O_X(1),\mathcal O_X(2)\rangle^\perp$ (Example~\ref{ex:sod-cubic}). Kuznetsov's rationality conjecture \cite{Kuznetsov2010} proposed that $X$ is rational if and only if there exists an exact $\mathbb C$-linear equivalence
\begin{equation}\label{eq:sod-kuznetsov-equiv}
  \operatorname{Ku}(X) \;\simeq\; D^b(S')
\end{equation}
for a smooth projective K3 surface $S'$ (with trivial Brauer class). This condition holds for the classical rational families (Pfaffian cubics and cubics containing a plane whose associated quadric surface bundle has a rational section), whose rationality was proved in \cite{BeauvilleDonagi1985,Hassett1999SomeRationalCubics} and whose Kuznetsov components were computed in \cite{Kuznetsov2010}. We first express~\eqref{eq:sod-kuznetsov-equiv} Hodge-theoretically using the topological $K$-theory lattices of Section~\ref{ss:sod-topological-k}.

Observe that $KU^1(X^{\mathrm{an}})=0$ and $\Lambda_{\bar 0}(X)=K_0^{\mathrm{top}}(X)$ has rank $b_{\mathrm{even}}(X)=27$. By Proposition~\ref{prop:sod-integral-lattice-pairing}, splitting off the three rank-one unimodular summands $\mathbb Z[\mathcal O_X(i)]$ ($i=0,1,2$) leaves a rank-$24$ unimodular lattice $K_0^{\mathrm{top}}\bigl(\operatorname{Ku}(X)\bigr)$. Because $S_{\operatorname{Ku}(X)}\simeq[2]$, the Serre identity $\chi^{\mathrm{top}}(v,w)=\chi^{\mathrm{top}}(w,S_*v)=\chi^{\mathrm{top}}(w,v)$ makes $\chi^{\mathrm{top}}$ symmetric on $K_0^{\mathrm{top}}\bigl(\operatorname{Ku}(X)\bigr)$. Setting $(v,w)_{\mathrm{Mukai}} := -\chi^{\mathrm{top}}(v,w)$ and shifting Perry's weight-$0$ Hodge structure by $(-1)$ defines the weight-$2$ \emph{Mukai lattice}
\[
  \widetilde H\bigl(\operatorname{Ku}(X),\mathbb Z\bigr)
  \;:=\;
  \bigl(K_0^{\mathrm{top}}(\operatorname{Ku}(X)),\, -\chi^{\mathrm{top}}\bigr)
  \;\cong\;
  E_8(-1)^{\oplus 2}\oplus U^{\oplus 4},
\]
which is even and unimodular of signature $(4,20)$, with algebraic sublattice $\widetilde H^{1,1}\bigl(\operatorname{Ku}(X),\mathbb Z\bigr) := \widetilde H\bigl(\operatorname{Ku}(X),\mathbb Z\bigr)\cap\widetilde H^{1,1}\bigl(\operatorname{Ku}(X)\bigr)$ \cite[\S2]{AddingtonThomas2014}. Projecting the classes $[\mathcal O_{\mathrm{line}}(1)]$ and $[\mathcal O_{\mathrm{line}}(2)]$ into $\operatorname{Ku}(X)$ generates a canonical positive-definite sublattice
\[
  A_2 \;=\; \begin{pmatrix} 2 & -1 \\ -1 & 2 \end{pmatrix} \;\subset\; \widetilde H^{1,1}\bigl(\operatorname{Ku}(X),\mathbb Z\bigr)
  \qquad (\det A_2 = 3),
\]
whose orthogonal complement is Hodge-isometric\footnote{That is, isomorphic as an integral pure Hodge structure via a map preserving the quadratic pairings. Addington and Thomas use the Euler pairing $\chi^{\mathrm{top}}$ itself, so that in their convention $\lambda_1,\lambda_2$ span $-A_2$ and no sign reversal appears in \cite[Proposition~2.3]{AddingtonThomas2014}.} to the Tate-twisted primitive middle cohomology with reversed pairing \cite[Proposition~2.3]{AddingtonThomas2014}:
\begin{equation}\label{eq:sod-at-mukai-primitive}
  A_2^\perp \;\subset\; \widetilde H\bigl(\operatorname{Ku}(X),\mathbb Z\bigr)
  \;\xrightarrow{\;\sim\;}\;
  \bigl(H^4_{\mathrm{prim}}(X,\mathbb Z)(1),\ -q_X\bigr).
\end{equation}
Combining Addington--Thomas \cite[Theorems~1.1 and~3.1]{AddingtonThomas2014} with Bayer--Lahoz--Macr\`\i--Nuer--Perry--Stellari \cite[Corollaries~1.7 and~29.7]{BLMNPS2021}, the untwisted equivalence~\eqref{eq:sod-kuznetsov-equiv} holds if and only if $\widetilde H^{1,1}\bigl(\operatorname{Ku}(X),\mathbb Z\bigr)$ contains a hyperbolic plane $U=\bigl(\begin{smallmatrix}0&1\\1&0\end{smallmatrix}\bigr)$; by \cite[Theorem~1.0.2]{Hassett2000SpecialCubics}, this is in turn equivalent to Hassett's Hodge-theoretic associated-K3 condition.\footnote{For twisted K3 categories $D^b(S',\alpha)$, see \cite[Theorem~1.4]{Huybrechts2017K3Category} and \cite[Corollary~29.7]{BLMNPS2021}.}

Explicitly, write
\[
  A_X := H^4(X,\mathbb Z)\cap H^{2,2}(X),
  \qquad
  T_X := A_X^\perp \subset H^4(X,\mathbb Z)
\]
for the algebraic (Hodge) and transcendental sublattices of $H^4(X,\mathbb Z)$. Because $T_{X,\mathbb Q}:=T_X\otimes_{\mathbb Z}\mathbb Q$ is pure of weight $4$, its $\mathsf{Hod}$-equivariant endomorphism algebra $\operatorname{End}_{\mathsf{Hod}}(T_{X,\mathbb Q})$ coincides with its ring of rational Hodge-structure endomorphisms. A \emph{Hassett divisor} $\mathcal C_d$ in the moduli space of smooth cubic fourfolds parametrizes cubics admitting a saturated positive-definite rank-$2$ sublattice $K\subset A_X$ containing $h^2$ with $\det(q_X|_K)=d$ ($\mathcal C_d$ is a nonempty irreducible divisor whenever $d>6$ and $d\equiv 0,2\pmod 6$ \cite[Theorem~1.0.1]{Hassett2000SpecialCubics}). An integer $d$ is called \emph{admissible} if
\begin{equation}\label{eq:sod-oai-admissible}
  d > 6,\quad
  d \equiv 0,2 \pmod 6,\quad
  4 \nmid d,\quad
  9 \nmid d,\quad
  p \nmid d \quad\text{for every odd prime } p\equiv 2\pmod 3.
\end{equation}
By Nikulin's lattice-embedding criterion \cite{Nikulin1979} and Hassett's classification \cite[Theorem~1.0.2]{Hassett2000SpecialCubics}, $d$ satisfies~\eqref{eq:sod-oai-admissible} if and only if every $(X,K)\in\mathcal C_d$ admits an associated primitively polarized smooth projective K3 surface $(S_{\mathrm{Hdg}},L)$ of degree $L^2=d$ with an integral Hodge isometry
\begin{equation}\label{eq:sod-oai-hassett-isometry}
  \bigl(K^\perp,\ q_X\bigr) \;\simeq\; \bigl(L^\perp(-1),\ -q_{S_{\mathrm{Hdg}}}\bigr),
\end{equation}
and hence also satisfies $\operatorname{Ku}(X)\simeq D^b(S')$ for a smooth projective K3 surface $S'$ \cite[Corollary~29.7]{BLMNPS2021}.

\begin{lemma}[{\cite[Lemma~7.2]{OpenAI2026GeometricK3}}]\label{lem:sod-hassett-very-general}
For every admissible integer $d$, a very general cubic fourfold $X\in\mathcal C_d$ (meaning outside a countable union of proper closed algebraic subsets of $\mathcal C_d$) satisfies
\begin{equation}\label{eq:sod-very-general-tx}
  \operatorname{rk} A_X = 2,\qquad
  \operatorname{rk} T_X = 21,\qquad
  |\det T_X| = d,\qquad
  \operatorname{End}_{\mathsf{Hod}}(T_{X,\mathbb Q}) = \mathbb Q,
\end{equation}
simultaneously with $\operatorname{Ku}(X)\simeq D^b(S')$ for a smooth projective K3 surface $S'$.
\end{lemma}

Passing to the integral transcendental lattice $(T_X,q_X)$ is essential here, because over $\mathbb Q$ the Hodge-atom invariants of Chapters~\ref{chap:atoms} and~\ref{chap:f-bundles} do not obstruct the rationality of $X\in\mathcal C_d$ for admissible $d$:
\begin{enumerate}
  \item In Chapter~\ref{chap:atoms} (Theorem~\ref{thm:cubic4-irrational}), a Noether--Lefschetz general cubic fourfold has $\operatorname{rk} A_X = 1$, so the $24$-dimensional zero generalized eigenspace $E_0 = \langle w_3,w_4\rangle\oplus H^4_{\mathrm{prim}}(X,\mathbf{k})$ has $\rho(E_0)=2<3$, violating the surface bound $\rho_\alpha\ge 3$. On $X\in\mathcal C_d$, however, $\operatorname{rk}(A_X\cap H^4_{\mathrm{prim}}(X,\mathbb Z))\ge 1$ raises $\rho(E_0)$ to at least $3$.
  \item In Chapter~\ref{chap:f-bundles} (Theorem~\ref{thm:guere-rational-cubic-k3}), Gu\'er\'e's Jordan-defect invariant $\gamma_{b_0,0}=1$ forces any rational cubic fourfold to satisfy $H^4_{\mathrm{prim}}(X,\mathbb Q)\cong H^2(S,\mathbb Q)(-1)$ as rational Hodge structures. For admissible $d$, adding a one-dimensional $\mathbb Q(-2)$-summand to~\eqref{eq:sod-oai-hassett-isometry} already yields $H^4_{\mathrm{prim}}(X,\mathbb Q)\cong H^2(S_{\mathrm{Hdg}},\mathbb Q)(-1)$.
\end{enumerate}

\begin{theorem}[{\cite[Theorem~1.1 and Corollaries~1.2--1.3]{OpenAI2026GeometricK3}}]\label{thm:sod-oai-main}
There exists an ineffective\footnote{That is, the proof does not supply an explicit upper bound on $d_0$.} integer $d_0$ such that, for every admissible integer $d > d_0$,\footnote{For example, $d = 2\cdot 7^j$ satisfies~\eqref{eq:sod-oai-admissible} for every $j\ge 1$, so the theorem applies to $\mathcal C_{2\cdot 7^j}$ for all sufficiently large $j$.} a very general cubic fourfold $X\in\mathcal C_d$ is irrational, even though:
\begin{enumerate}
  \item[(a)] $\operatorname{Ku}(X)\simeq D^b(S')$ for a smooth projective K3 surface $S'$; and
  \item[(b)] $X$ admits a Hodge-associated polarized K3 surface $(S_{\mathrm{Hdg}},L)$ of degree $d$ satisfying~\eqref{eq:sod-oai-hassett-isometry}, and for every integer $n\ge 2$ with $d=2n^2+2n+2>d_0$ the Fano variety of lines $F(X)$ is birational to the Hilbert square $S_{\mathrm{Hilb}}^{[2]}$ of a projective K3 surface \cite[Theorem~2]{Addington2016TwoConjectures}.
\end{enumerate}
\end{theorem}

The proof of Theorem~\ref{thm:sod-oai-main} combines two ingredients: an integral Gromov--Witten blowup invariant and a four-dimensional Sarkisov-link analysis. We develop both in the remainder of this chapter, focusing primarily on the first.

\subsection{The transcendental quantum algebra and Euler multiplication}
\label{ss:sod-oai-gw-algebra}

We now formulate the quantum-cohomological half of the argument in the non-Archimedean Berkovich setting of Chapters~\ref{chap:atoms} and~\ref{chap:f-bundles}, following Gu\'er\'e's identification \cite{Guere2026IntegralHodgeAtoms} of the descendent operator algebra of \cite[Definition~3.2]{OpenAI2026GeometricK3} with the Euler operator.

Let $M$ be a smooth complex projective variety, and write $H^\ast(M,\mathbb Q)^{\mathsf{Hod}}$ for its $\mathsf{Hod}$-invariant subspace, spanned in even degrees by rational $(p,p)$-classes (Lemma~\ref{lem:hod-invariants-are-hodge-classes}). Because the Poincar\'e pairing $\eta_M$ is $\mathsf{Hod}$-invariant and $\mathsf{Hod}$ is pro-reductive, the sum of all nontrivial $\mathsf{Hod}$-isotypic components of $H^\ast(M,\mathbb Q)$ coincides with $\bigl(H^\ast(M,\mathbb Q)^{\mathsf{Hod}}\bigr)^\perp$. Setting
\begin{equation}\label{eq:sod-guere-trans-lattice}
  T_M := \bigl(H^\ast(M,\mathbb Z)/\mathrm{tors}\bigr)\cap\bigl(H^\ast(M,\mathbb Q)^{\mathsf{Hod}}\bigr)^\perp,
  \qquad
  H^\ast(M,\mathbb Q) = H^\ast(M,\mathbb Q)^{\mathsf{Hod}}\oplus T_{M,\mathbb Q},
\end{equation}
defines the integral transcendental lattice $T_M$ and an $\eta_M$-orthogonal $\mathsf{Hod}$-module splitting. Write $T_M^+ := T_M\cap H^{\mathrm{even}}(M,\mathbb Z)$, $T_{M,\mathbb Q}^+ := T_M^+\otimes_{\mathbb Z}\mathbb Q$, and $T_{M,\mathbf{k}}^+ := T_M^+\otimes_{\mathbb Z}\mathbf{k}$ over the completed Puiseux field $\mathbf{k}$.

Choose an adapted homogeneous basis $\{\Delta_a\}_{a\in I}$ of $H^\ast(M,\mathbb Q)$ as in~\eqref{eq:Hod-splitting-W}, with $\Delta_0=\mathbf{1}$, an integral basis $\Delta_1,\ldots,\Delta_\rho$ of $\mathsf{NS}(M)$, and $I'_{\mathrm{Hod}} := \{a\in I'_{\mathrm{ev}} : \Delta_a\in \mathcal W^{\mathsf{Hod}}\}$ indexing the non-divisor $\mathsf{Hod}$-invariant classes. On the purely even, smooth, connected Berkovich Hodge-fixed locus $B_M^{\mathsf{Hod}} = U_1\times U_2^{\mathsf{Hod}}\subset B_M$ (Definition~\ref{def:hodge-fixed-locus}), parameterized by the Novikov torus coordinates $(q_1,\ldots,q_\rho)$ on $U_1$, the unit coordinate $t_0$ on $\mathbb A^{1,\mathrm{an}}_{\mathbf{k}}$, and the open unit polydisk coordinates $(t_a)_{a\in I'_{\mathrm{Hod}}}$, Lemma~\ref{lem:euler-invariance} shows that at every $b\in B_M^{\mathsf{Hod}}(\mathbf{k})$ the Euler operator $\boldsymbol{\kappa}_b = (\mathsf{Eu}_b\star_b\cdot)$ belongs to $\operatorname{End}_{\mathsf{Hod}_{\mathbf{k}}}\bigl(H^\ast(M,\mathbf{k})\bigr)$ and preserves cohomological parity. Consequently, $\boldsymbol{\kappa}_b$ preserves the nontrivial $\mathsf{Hod}_{\mathbf{k}}$-isotypic sum $T_{M,\mathbf{k}} = T_{M,\mathbf{k}}^+\oplus T_{M,\mathbf{k}}^-$ directly, defining a global analytic section
\[
  \boldsymbol{\kappa}_b^{M,\mathrm{trans}}
  \;:=\;
  \boldsymbol{\kappa}_b\big|_{T_{M,\mathbf{k}}}
  \;=\;
  \operatorname{pr}_{T_M}\circ\,\boldsymbol{\kappa}_b\big|_{T_{M,\mathbf{k}}}
  \;\in\;
  \operatorname{End}_{\mathsf{Hod}_{\mathbf{k}}}(T_{M,\mathbf{k}})
  \qquad \bigl(b\in B_M^{\mathsf{Hod}}(\mathbf{k})\bigr).
\]
By Lemma~\ref{lem:quantum-analytic-product}, Equation~\eqref{eq:Euler-global}, and the Fundamental Class Axiom~(A4), expanding $\boldsymbol{\kappa}_b^{M,\mathrm{trans}}|_{T_{M,\mathbf{k}}^+}$ on $B_M^{\mathsf{Hod}}$ yields the convergent Laurent--power series
\begin{equation}\label{eq:sod-berkovich-euler-series}
  \boldsymbol{\kappa}_b^{M,\mathrm{trans}}\big|_{T_{M,\mathbf{k}}^+}
  \;=\;
  t_0(b)\operatorname{id}_{T_M^+}
  \;+\;
  C_{0,0}
  \;+\;
  \sum_{a\in I'_{\mathrm{Hod}}} t_a(b)\,C_{0,e_a}
  \;+\;
  \sum_{\beta\in\mathsf{NE}(M,\mathbb Z)\setminus\{0\}}
  \sum_{\underline\nu\in\mathbb Z_{\ge 0}^{I'_{\mathrm{Hod}}}}
  q^\beta(b)\,t(b)^{\underline\nu}\,C_{\beta,\underline\nu},
\end{equation}
where $C_{0,0}$, $C_{0,e_a}$, and $C_{\beta,\underline\nu}$ belong to $\operatorname{End}_{\mathsf{Hod}}(T_{M,\mathbb Q}^+)$. Define $G_{M,\mathbb Q}^+\subseteq\operatorname{End}_{\mathsf{Hod}}(T_{M,\mathbb Q}^+)$ as the $\mathbb Q$-subalgebra generated by $\operatorname{id}_{T_{M,\mathbb Q}^+}$ and all coefficient operators $C_{0,0}$, $C_{0,e_a}$, and $C_{\beta,\underline\nu}$ of~\eqref{eq:sod-berkovich-euler-series} (setting $G_{M,\mathbb Q}^+:=0$ when $T_M^+=0$), and for any nonempty open analytic domain $U\subseteq B_M^{\mathsf{Hod}}$ define the pointwise evaluation algebra
\begin{equation}\label{eq:sod-guere-coeff-alg}
  G_{M,\mathbf{k}}^+(U)
  \;:=\;
  \mathbf{k}\Bigl[\,\boldsymbol{\kappa}_b^{M,\mathrm{trans}}\big|_{T_{M,\mathbf{k}}^+} \;\Big|\; b\in U(\mathbf{k})\,\Bigr]
  \;\subseteq\;
  \operatorname{End}_{\mathsf{Hod}_{\mathbf{k}}}(T_{M,\mathbf{k}}^+)
\end{equation}
(with $G_{M,\mathbf{k}}^+(U):=0$ when $T_M^+=0$), writing $G_{M,\mathbf{k}}^+ := G_{M,\mathbf{k}}^+(B_M^{\mathsf{Hod}})$.

\begin{lemma}\label{lem:sod-berkovich-open-domain}
For every nonempty open strictly $\mathbf{k}$-analytic domain $U\subseteq B_M^{\mathsf{Hod}}$, one has
\[
  G_{M,\mathbf{k}}^+(U)
  \;=\;
  G_{M,\mathbf{k}}^+
  \;=\;
  G_{M,\mathbb Q}^+\otimes_{\mathbb Q}\mathbf{k}
  \qquad\text{and}\qquad
  G_{M,\mathbb Q}^+
  \;=\;
  G_{M,\mathbf{k}}^+(U)\cap\operatorname{End}_{\mathbb Q}(T_{M,\mathbb Q}^+).
\]
\end{lemma}
\begin{proof}\emergencystretch=2em
Assume $T_M^+\neq 0$, and let $V_{\mathbb Q}\subseteq\operatorname{End}_{\mathsf{Hod}}(T_{M,\mathbb Q}^+)$ be the $\mathbb Q$-span of $\{\operatorname{id}_{T_{M,\mathbb Q}^+},\allowbreak C_{0,0},\allowbreak C_{0,e_a},\allowbreak C_{\beta,\underline\nu}\}$. Because $\operatorname{End}_{\mathsf{Hod}_{\mathbf{k}}}(T_{M,\mathbf{k}}^+)$ is finite-dimensional over the complete field $\mathbf{k}$, the subspace $V_{\mathbb Q}\otimes_{\mathbb Q}\mathbf{k}$ is closed in the norm topology, so the convergent sum~\eqref{eq:sod-berkovich-euler-series} belongs to $V_{\mathbb Q}\otimes_{\mathbb Q}\mathbf{k}$ at every $b\in U(\mathbf{k})$. Conversely, if a $\mathbf{k}$-linear functional $\ell$ on $\operatorname{End}_{\mathsf{Hod}_{\mathbf{k}}}(T_{M,\mathbf{k}}^+)$ vanishes on $\boldsymbol{\kappa}_b^{M,\mathrm{trans}}|_{T_{M,\mathbf{k}}^+}$ for all $b\in U(\mathbf{k})$, then the analytic function $f := \ell(\boldsymbol{\kappa}^{M,\mathrm{trans}}|_{T_{M,\mathbf{k}}^+})\allowbreak\in\mathcal O(B_M^{\mathsf{Hod}})$ vanishes on $U(\mathbf{k})$, hence on $U$ by the Nullstellensatz on strictly $\mathbf{k}$-affinoid subdomains, and hence identically on the smooth connected space $B_M^{\mathsf{Hod}}$ by analytic continuation. Since distinct classes $\beta\in\mathsf{NE}(M,\mathbb Z)\subset N_1(M,\mathbb Z)$ define distinct Laurent monomials $q^\beta = \prod_{i=1}^\rho q_i^{\langle\beta,\Delta_i\rangle}$ on $U_1$, uniqueness of Laurent--Taylor coefficients on poly-annuli in $B_M^{\mathsf{Hod}}$ forces $\ell(V_{\mathbb Q}\otimes_{\mathbb Q}\mathbf{k})=0$. Thus $\{\boldsymbol{\kappa}_b^{M,\mathrm{trans}}|_{T_{M,\mathbf{k}}^+} :\allowbreak b\in U(\mathbf{k})\}$ spans $V_{\mathbb Q}\otimes_{\mathbb Q}\mathbf{k}$, and passing to generated $\mathbf{k}$-algebras gives $G_{M,\mathbf{k}}^+(U)=\allowbreak G_{M,\mathbb Q}^+\otimes_{\mathbb Q}\mathbf{k}$.
\end{proof}

To compare $G_{M,\mathbb Q}^+$ with the operator algebra $G_M$ of \cite[Definition~3.2]{OpenAI2026GeometricK3}, we must enlarge our supply of Gromov--Witten correlators. All correlators $\langle\gamma_1,\ldots,\gamma_n\rangle_{n,\beta}$ used in Chapters~\ref{chap:gw}--\ref{chap:cr-atoms} (defined in~\eqref{eq:GW-integral-moduli} by integrating $\mathrm{ev}_1^\ast\gamma_1\cup\cdots\cup\mathrm{ev}_n^\ast\gamma_n$ against $[\overline{\mathcal M}_{0,n}(M,\beta)]^{\mathrm{vir}}$) are \emph{primary} Gromov--Witten invariants, as their integrands pull back cohomology classes exclusively from the target variety $M$. By contrast, applying the normal-cone degeneration formula in \cite[\S\S3.2--3.4]{OpenAI2026GeometricK3} requires \emph{gravitational descendent} invariants, which also cap $[\overline{\mathcal M}_{0,n}(M,\beta)]^{\mathrm{vir}}$ with Chern classes of cotangent line bundles along the marked points of the domain curves.

Specifically, for an admissible pair $(n,\beta)\in\mathsf{Adm}(M)$ with $n\ge 1$, let
\[
  \pi\colon\mathcal C_{0,n}(M,\beta)\longrightarrow\overline{\mathcal M}_{0,n}(M,\beta),
  \qquad
  \sigma_1,\ldots,\sigma_n\colon\overline{\mathcal M}_{0,n}(M,\beta)\longrightarrow\mathcal C_{0,n}(M,\beta)
\]
denote the universal curve (realized by the forgetful stabilization morphism $\pi_{n+1}\colon\allowbreak\overline{\mathcal M}_{0,n+1}(M,\beta)\allowbreak\to\overline{\mathcal M}_{0,n}(M,\beta)$) and the $n$ canonical sections marking the smooth points $x_1,\ldots,x_n$, and let $\omega_\pi$ be the relative dualizing invertible sheaf of $\pi$. Because each section $\sigma_i$ lands in the smooth locus of the fibers of $\pi$, the pullback
\[
  \mathbb L_i \;:=\; \sigma_i^\ast\omega_\pi
  \qquad (1\le i\le n)
\]
is an invertible sheaf on $\overline{\mathcal M}_{0,n}(M,\beta)$, called the $i$-th \emph{tautological cotangent line bundle}, whose fiber at $[f\colon(C;x_1,\ldots,x_n)\to M]$ is the cotangent space $T^\ast_{x_i}C$. Its first Chern class is the $i$-th \emph{$\psi$-class},
\[
  \psi_i \;:=\; c_1(\mathbb L_i) \;\in\; H^2\bigl(\overline{\mathcal M}_{0,n}(M,\beta),\mathbb Q\bigr).
\]
For integers $d_1,\ldots,d_n\in\mathbb Z_{\ge 0}$ and classes $\gamma_1,\ldots,\gamma_n\in H^\ast(M,\mathbb Q)$, write $\tau_{d_i}(\gamma_i)$ for the $d_i$-th descendent symbol and define the \emph{genus-zero gravitational descendent Gromov--Witten invariant} by
\begin{equation}\label{eq:sod-descendent-correlator}
  \bigl\langle\tau_{d_1}(\gamma_1),\ldots,\tau_{d_n}(\gamma_n)\bigr\rangle^M_{n,\beta}
  \;:=\;
  \int_{[\overline{\mathcal M}_{0,n}(M,\beta)]^{\mathrm{vir}}}
  \prod_{i=1}^n \bigl(\psi_i^{d_i}\cup\mathrm{ev}_i^\ast\gamma_i\bigr)
  \;\in\;\mathbb Q
\end{equation}
(we display the target superscript $M$ when comparing varieties, while continuing to omit the genus subscript $0$). Setting $d_1=\cdots=d_n=0$ recovers the primary invariant $\langle\gamma_1,\ldots,\gamma_n\rangle^M_{n,\beta}$ of~\eqref{eq:GW-integral-moduli}. Since $\deg\psi_i = 2$, a correlator~\eqref{eq:sod-descendent-correlator} with homogeneous insertions $\gamma_i$ can be nonzero only when
\begin{equation}\label{eq:sod-descendent-dim}
  \sum_{i=1}^n \bigl(\deg\gamma_i + 2d_i\bigr)
  \;=\;
  2\boldsymbol{\delta}(n,\beta)
  \;=\;
  2\bigl(\dim_{\mathbb C}M - 3 + n + \langle\beta, c_1(T_M)\rangle\bigr).
\end{equation}

Suppose now that $M$ has even dimension $m=\dim_{\mathbb C}M$ and that $T_M^+\subset H^m(M,\mathbb Z)$ lies entirely in middle degree, equipped with the symmetric pairing $q_M(u,v):=\eta_M(u,v)=\int_M u\cup v$. In \cite[Definition~3.2]{OpenAI2026GeometricK3}, $G_M\subseteq\operatorname{End}_{\mathsf{Hod}}(T_{M,\mathbb Q}^+)$ is defined (when $T_M^+\neq 0$, and $G_M:=0$ otherwise) as the unital $\mathbb Q$-subalgebra generated by $\operatorname{id}_{T_{M,\mathbb Q}^+}$ together with all operators $A\in\operatorname{End}_{\mathsf{Hod}}(T_{M,\mathbb Q}^+)$ characterized by
\[
  q_M(Au,v)
  \;=\;
  \bigl\langle\tau_{d_1}(\alpha_1),\ldots,\tau_{d_n}(\alpha_n),\tau_{d_{n+1}}(u),\tau_{d_{n+2}}(v)\bigr\rangle^M_{n+2,\beta}
  \qquad \bigl(u,v\in T_{M,\mathbb Q}^+\bigr),
\]
ranging over $(n+2,\beta)\in\mathsf{Adm}(M)$, $d_1,\ldots,d_{n+2}\in\mathbb Z_{\ge 0}$, and $\alpha_1,\ldots,\alpha_n\in H^\ast(M,\mathbb Q)^{\mathsf{Hod}}$.

\begin{proposition}[{\cite[Proposition~6]{Guere2026IntegralHodgeAtoms}}]\label{prop:sod-guere-euler-equals-oai}
Let $M$ be either a smooth projective surface or a smooth projective fourfold with no degree-two transcendental classes ($H^2(M,\mathbb Q)\subset H^{1,1}(M)$). If $T_M^+\neq 0$, then $G_{M,\mathbb Q}^+ = G_M$.
\end{proposition}

Two mechanisms underlie Proposition~\ref{prop:sod-guere-euler-equals-oai}. First, on primary correlators ($d_1=\cdots=d_{n+2}=0$) with $u,v\in T_{M,\mathbb Q}^+\subset H^m(M,\mathbb Q)$ and $\beta\neq 0$, the dimensional constraint~\eqref{eq:sod-descendent-dim} forces $\langle\beta,c_1(T_M)\rangle + \sum_{a\in I'_{\mathrm{Hod}}}\bigl(1-\frac{1}{2}\deg\Delta_a\bigr)\nu_a = 1$, so the coefficient operator $C_{\beta,\underline\nu}$ in~\eqref{eq:sod-berkovich-euler-series} equals $(\underline\nu!)^{-1}$ times the corresponding primary two-input operator (while $\mathsf{NS}(M)$-insertions are absorbed into scalars $\langle\beta,D\rangle$ by the Divisor Axiom~(A5)). Second, in genus zero, the descendent divisor equation (for $n=0$, $\beta\neq 0$, using $D\cup u=0$ for $D\in\mathsf{NS}(M)$ and $u\in T_{M,\mathbb Q}^+$) and topological recursion on $\overline{\mathcal M}_{0,n+2}(M,\beta)$ ($n+2\ge 3$) express every $\psi_i$-insertion as a $\mathbb Q$-linear combination of boundary divisors \cite[\S10.2]{CoxKatz:1999}; applying the Splitting Axiom~(A6) along the diagonal $\Delta_M = \Delta_M^{\mathsf{Hod}} + \Delta_M^{\mathrm{trans}}$ inductively writes every descendent generator of $G_M$ as a polynomial in the primary operators generating $G_{M,\mathbb Q}^+$.

\begin{lemma}[{\cite[Lemma~9]{Guere2026IntegralHodgeAtoms}}]\label{lem:sod-guere-surface-scalar}
If $Z$ is a smooth projective curve or point, then $T_Z^+=0$ and $G_{Z,\mathbb Q}^+=0$ (whereas for a curve of positive genus, $G_{Z,\mathbb Q}^- = \mathbb Q\cdot\operatorname{id}_{H^1(Z,\mathbb Q)}$ \cite[Lemma~10]{Guere2026IntegralHodgeAtoms}). If $Z$ is a smooth projective surface with $T_Z^+\neq 0$, then
\[
  G_{Z,\mathbb Q}^+ \;=\; \mathbb Q\cdot\operatorname{id}_{T_{Z,\mathbb Q}^+}.
\]
\end{lemma}

On a surface $Z$, Lemma~\ref{lem:sod-guere-surface-scalar} reflects the Divisor Axiom~(A5): every curve class $\beta\in\mathsf{NE}(Z,\mathbb Z)$ is Poincar\'e dual to a class in $\mathsf{NS}(Z)$, so $\langle\beta,u\rangle = 0$ for all $u\in T_{Z,\mathbb Q}^+\subset\mathsf{NS}(Z)_{\mathbb Q}^\perp$, killing all $\beta\neq 0$ terms in~\eqref{eq:sod-berkovich-euler-series} and leaving only $t_0(b)\operatorname{id}_{T_Z^+}$.

We now pass to blowups in dimension four. For a general blowup $\pi\colon Y=\operatorname{Bl}_Z M\to M$ along a smooth codimension-$r$ center $Z\subset M$, the non-Archimedean $F$-bundle comparison of Theorem~\ref{thm:global-blowup} (analyticizing Iritani's quantum blowup theorem \cite{iritani2023quantumcohomologyblowups} over open Berkovich comparison domains $\widetilde U\subset B_Y$ and $U'\subset B_M\times B_Z^{r-1}$) is constructed via a Birkhoff factorization over $\mathbf{k}$ that mixes cohomology classes across degrees, so Hodge atoms are in general defined only as $\mathsf{Hod}_{\overline{\mathbb Q}}$-representations. When $M$ is a fourfold with $H^2(M,\mathbb Q)\subset H^{1,1}(M)$, however, restricting the central-fiber isomorphism of Theorem~\ref{thm:global-blowup} to $T^+$ produces a constant block-scalar matrix compatible with the classical \emph{integral} blowup splitting.

Specifically, let $M$ be a smooth projective fourfold with $H^2(M,\mathbb Q)\subset H^{1,1}(M)$, and let $\pi\colon Y=\operatorname{Bl}_Z M\to M$ be the blowup of a smooth connected subvariety $Z\subset M$ of codimension $r\ge 2$, with exceptional divisor $j\colon E=\mathbb P_Z(N_{Z/M})\hookrightarrow Y$, bundle projection $p\colon E\to Z$, and tautological class $\xi=c_1(\mathcal O_E(1))$.
\begin{itemize}
  \item If $\dim Z\le 1$, all exceptional summands in $H^4(Y,\mathbb Z)$ are algebraic of type $(2,2)$, so $\pi^\ast\colon(T_M^+,q_M)\xrightarrow{\sim}(T_Y^+,q_Y)$ is an integral Hodge isometry.
  \item If $\dim Z = 2$ ($r=2$), the classical blowup map $\pi^\ast\oplus j_\ast p^\ast$ induces an orthogonal \emph{integral} Hodge isometry
  \begin{equation}\label{eq:sod-oai-integral-splitting}
    (T_Y^+,q_Y)
    \;\cong\;
    (T_M^+,q_M) \mathbin{\perp} \bigl(T_Z^+(-1),\,-q_Z\bigr),
  \end{equation}
  since $p_\ast 1 = 0$ makes $\pi^\ast H^4(M)$ orthogonal to $j_\ast p^\ast H^2(Z)$, while $j^\ast j_\ast = -\xi$ and $p_\ast\xi = 1$ give $\int_Y(j_\ast p^\ast u)\cup(j_\ast p^\ast v) = -\int_Z u\cup v = -q_Z(u,v)$.
\end{itemize}

\begin{theorem}[{\cite[Theorem~3.3]{OpenAI2026GeometricK3}, \cite[Proposition~18 and Corollary~19]{Guere2026IntegralHodgeAtoms}}]\label{thm:sod-integral-blowup-algebra}
Let $M$ be a smooth projective fourfold with $H^2(M,\mathbb Q)\subset H^{1,1}(M)$, and let $\pi\colon Y=\operatorname{Bl}_Z M\to M$ be the blowup along a smooth connected center $Z\subset M$ of codimension $r\ge 2$.
\begin{enumerate}
  \item If $\dim Z\le 1$, then $(T_Y^+,q_Y)=(T_M^+,q_M)$ and $G_{Y,\mathbb Q}^+ = G_{M,\mathbb Q}^+$.
  \item If $Z$ is a surface ($r=2$), then under the classical integral decomposition~\eqref{eq:sod-oai-integral-splitting},
  \begin{equation}\label{eq:sod-blowup-algebra-sum}
    G_{Y,\mathbb Q}^+ \;=\; G_{M,\mathbb Q}^+ \oplus G_{Z,\mathbb Q}^+ \;=\; G_{M,\mathbb Q}^+ \oplus \mathbb Q\cdot p_Z^+,
  \end{equation}
  where $p_Z^+$ is the orthogonal projection onto $T_{Z,\mathbb Q}^+(-1)$ (omitted when $T_Z^+=0$).
\end{enumerate}
\end{theorem}
\begin{proof}[Outline of the two proofs]
In \cite[\S\S3.2--3.4]{OpenAI2026GeometricK3},~\eqref{eq:sod-blowup-algebra-sum} is proved for $G_Y = G_{Y,\mathbb Q}^+$ (assuming $M$ is rationally connected) by applying the Jun Li / Abramovich--Fantechi degeneration formula to normal-cone degenerations along $Z$ and along $E$, together with the unobstructed two-point invariant $\langle j_\ast p^\ast u, j_\ast p^\ast v\rangle^Y_{2,e} = \int_Z u\cup v$ on a fiber line $e$ of $E\to Z$ (where $\boldsymbol{\delta}(2,e)=4$), which exhibits $-p_Z^+$ inside $G_Y$.

Gu\'er\'e \cite[\S2]{Guere2026IntegralHodgeAtoms} derives~\eqref{eq:sod-blowup-algebra-sum} directly from Iritani's blowup theorem \cite{iritani2023quantumcohomologyblowups} without requiring $M$ to be rationally connected. In our non-Archimedean formulation (focusing on the surface case $r=2$, as $\dim Z\le 1$ has $T_Z^+=0$), Theorem~\ref{thm:global-blowup} supplies nonempty open analytic comparison domains $\widetilde U\subset B_Y$ and $U'\subset B_M\times B_Z$, a $\mathsf{Hod}$-equivariant analytic isomorphism $\varphi\colon\widetilde U\xrightarrow{\sim} U'$ restricting to $\widetilde U^{\mathsf{Hod}}\xrightarrow{\sim} U^{\prime\,\mathsf{Hod}}$, and a $\mathcal G_{\mathsf{Hod}}$-equivariant isomorphism of maximal $F$-bundles $\Psi$ over $\widetilde U\times\mathbb D_u$. Shrinking $U^{\prime\,\mathsf{Hod}}$ to a nonempty open product subdomain $U_M\times U_Z\subseteq B_M^{\mathsf{Hod}}\times B_Z^{\mathsf{Hod}}$, at every $b\in\widetilde U^{\mathsf{Hod}}(\mathbf{k})$ with $\varphi(b)=(b_M,b_Z)\in U_M(\mathbf{k})\times U_Z(\mathbf{k})$ the central-fiber map $\Psi_{(b,0)}$ preserves parity and~\eqref{eq:sod-guere-trans-lattice}, restricting to a $\mathbf{k}$-linear isomorphism $\Phi_b\colon T_{M,\mathbf{k}}^+\oplus T_{Z,\mathbf{k}}^+(-1)\xrightarrow{\sim} T_{Y,\mathbf{k}}^+$ that intertwines $\boldsymbol{\kappa}_{M,b_M}^{M,\mathrm{trans}}|_{T_{M,\mathbf{k}}^+}\oplus\boldsymbol{\kappa}_{Z,b_Z}^{Z,\mathrm{trans}}|_{T_{Z,\mathbf{k}}^+}$ with $\boldsymbol{\kappa}_{Y,b}^{Y,\mathrm{trans}}|_{T_{Y,\mathbf{k}}^+}$. In Iritani's Birkhoff reconstruction of $\Psi$ \cite[\S4]{iritani2023quantumcohomologyblowups}, the transcendental fundamental solution is already block-diagonal on $T_{M,\mathbf{k}}^+\oplus T_{Z,\mathbf{k}}^+(-1)$, while $T_{M,\mathbb Q}^+\subset H^4(M,\mathbb Q)$ pulls back to zero in $H^4(Z,\mathbb Q)=H^{2,2}(Z)\cap H^4(Z,\mathbb Q)$ and cup products with $c_k(N_{Z/M})$ ($k\ge 1$) vanish on $T_{Z,\mathbb Q}^+\subset H^2(Z,\mathbb Q)$. Consequently, all off-diagonal blocks and coordinate-dependent terms of $\Phi_b$ vanish, its $T_M^+$-block collapses to $\operatorname{id}_{T_M^+}$, and for $r=2$ its $T_Z^+(-1)$-block reduces via Iritani's Mellin--Barnes integral to the constant scalar $\mathbf i=\sqrt{-1}\in\overline{\mathbb Q}\subset\mathbf{k}$ \cite[Lemma~17 and Proposition~18]{Guere2026IntegralHodgeAtoms}: in the classical integral splitting~\eqref{eq:sod-oai-integral-splitting},
\[
  \Phi_b \;=\; \Phi^\circ \;=\; \begin{pmatrix} \operatorname{id}_{T_M^+} & 0 \\ 0 & \mathbf i\cdot\operatorname{id}_{T_Z^+(-1)} \end{pmatrix}.
\]
Conjugating by $\Phi^\circ = \operatorname{diag}(1,\mathbf i)$ fixes every block-diagonal operator on $T_{M,\mathbf{k}}^+\oplus T_{Z,\mathbf{k}}^+(-1)$. By Lemma~\ref{lem:sod-guere-surface-scalar}, $\boldsymbol{\kappa}_{Z,b_Z}^{Z,\mathrm{trans}}|_{T_{Z,\mathbf{k}}^+} = t_{0,Z}(b_Z)\operatorname{id}_{T_Z^+}$; varying $t_{0,Z}(b_Z)$ inside $U_Z(\mathbf{k})$ at fixed $b_M\in U_M(\mathbf{k})$ isolates $p_Z^+$, and varying $b_M\in U_M(\mathbf{k})$ together with Lemma~\ref{lem:sod-berkovich-open-domain} yields $G_{Y,\mathbf{k}}^+ = G_{Y,\mathbf{k}}^+(\widetilde U^{\mathsf{Hod}}) = G_{M,\mathbf{k}}^+(U_M)\oplus\mathbf{k}\cdot p_Z^+ = G_{M,\mathbf{k}}^+\oplus\mathbf{k}\cdot p_Z^+$. Intersecting with $\operatorname{End}_{\mathbb Q}(T_{Y,\mathbb Q}^+)$ descends~\eqref{eq:sod-blowup-algebra-sum} to $\mathbb Q$.
\end{proof}

To turn~\eqref{eq:sod-blowup-algebra-sum} into an integral birational invariant of individual Hodge atoms, let $K$ be a field of characteristic zero (such as $\mathbb Q$ or $\mathbf{k}$), let $G$ be a finite-dimensional $K$-algebra, and let $S_G\subset G\setminus\{0\}$ be the set of nonzero idempotents $x^2=x$ satisfying $xG\subseteq Kx$ and $Gx\subseteq Kx$ (rank-one central idempotents). Distinct elements $x\neq x'$ of $S_G$ satisfy $xx'\in Kx\cap Kx'=0$, so $S_G=\{x_1,\ldots,x_n\}$ is finite and linearly independent, and $G$ splits uniquely as the algebra direct sum
\begin{equation}\label{eq:sod-guere-algebra-decomp}
  G \;=\; H \oplus \bigoplus_{k=1}^n Kx_k,
  \qquad
  H := \bigcap_{k=1}^n \ker(x_k\cdot-),
\end{equation}
compatibly with direct sums: $S_{G_1\oplus G_2} = S_{G_1}\sqcup S_{G_2}$ and $H_{G_1\oplus G_2} = H_{G_1}\oplus H_{G_2}$ \cite[Lemma~21 and Proposition~22]{Guere2026IntegralHodgeAtoms}. Following \cite[Definition~23]{Guere2026IntegralHodgeAtoms}, the algebra $G_{X,K}^+ := G_{X,\mathbb Q}^+\otimes_{\mathbb Q} K$ is called \emph{integral} if its decomposition~\eqref{eq:sod-guere-algebra-decomp} with $S_{G_{X,K}^+} = \{p_{X,1}^+,\ldots,p_{X,n_X}^+\}$ comes from a direct-sum decomposition of free $\mathbb Z$-modules
\[
  T_X^+ \;=\; U_X^+ \oplus \bigoplus_{k=1}^{n_X} L_{X,k}^+
  \qquad\text{with}\qquad
  \bigcap_{k=1}^{n_X}\ker(p_{X,k}^+) = U_X^+\otimes_{\mathbb Z} K,
  \quad
  \operatorname{im}(p_{X,k}^+) = L_{X,k}^+\otimes_{\mathbb Z} K.
\]
By Theorem~\ref{thm:sod-integral-blowup-algebra} and~\eqref{eq:sod-oai-integral-splitting}, for any blowup $\pi\colon Y=\operatorname{Bl}_Z M\to M$ of fourfolds, $H^2(Y,\mathbb Q)\subset H^{1,1}(Y)$ holds if and only if $H^2(M,\mathbb Q)\subset H^{1,1}(M)$, and in that case $G_{Y,K}^+$ is integral if and only if $G_{M,K}^+$ is integral \cite[Proposition~24]{Guere2026IntegralHodgeAtoms}. In particular, when a weak factorization blows \emph{down} a surface center $Z'$ with $T_{Z'}^+\neq 0$, its projector $p_{Z'}^+\in S_{G_{Y,K}^+}$ must coincide with one of the existing rank-one central idempotents of $G_{Y,K}^+$, and intersecting $\operatorname{im}(p_{Z'}^+)$ with the saturated integral direct sum $T_Y^+$ removes an entire integral isometric summand $(T_{Z'}^+(-1),-q_{Z'})$ (even when $T_{Z',\mathbb Q}^+$ is reducible as a rational Hodge structure) \cite[Lemma~3.8]{OpenAI2026GeometricK3}, \cite[\S3.2]{Guere2026IntegralHodgeAtoms}.

Starting from $\mathbb P^4$, where $T_{\mathbb P^4}^+=0$ and $G_{\mathbb P^4,\mathbb Q}^+=0$ is trivially integral, and noting that $\Phi^\circ=\operatorname{diag}(1,\mathbf i)$ places $T_{M,\mathbf{k}}^+$ and each surface summand $T_{Z,\mathbf{k}}^+(-1)$ into distinct generic generalized eigenspaces $\mathcal V_{\lambda,b}$ of $\boldsymbol{\kappa}_b$ for $b\in\mathcal U_Y(\mathbf{k})\subset B_Y^{\mathsf{Hod}}(\mathbf{k})$ (Proposition~\ref{prop:geometric-hod-atomic}), Gu\'er\'e obtains the integral realization of the transcendental part of each Hodge atom on a rational fourfold:

\begin{theorem}[{\cite[Propositions~25--26]{Guere2026IntegralHodgeAtoms}}]\label{thm:sod-guere-integral-atoms}
Let $X$ be a smooth complex rational fourfold. Then $H^2(X,\mathbb Q)\subset H^{1,1}(X)$, the algebra $G_{X,\mathbb Q}^+\cong\mathbb Q^{\oplus n_X}$ is integral over $\mathbb Q$ (and over $\mathbf{k}$) with $U_X^+=0$, and $T_X^+\subset H^4(X,\mathbb Z)$ decomposes into a $q_X$-orthogonal direct sum of integral Hodge sublattices
\[
  (T_X^+,\,q_X) \;=\; \bigoplus_{k=1}^{n_X} (L_{X,k}^+,\,q_X),
\]
cut out by the distinct Hodge atoms $\alpha_1,\ldots,\alpha_{n_X}$ of $X$ meeting $T_{X,\mathbf{k}}^+$. Moreover, in \emph{every} weak factorization between $X$ and $\mathbb P^4$, each summand $(L_{X,k}^+,q_X)$ is Hodge-isometric to $\bigl(T_{\Sigma_k}^+(-1),-q_{\Sigma_k}\bigr)$ for the smooth minimal model $\Sigma_k$ of a surface blowup center $Z_k$.
\end{theorem}

\begin{remark}\label{rem:sod-guere-trans-vs-prim}
Theorem~\ref{thm:sod-guere-integral-atoms} applies specifically to the \emph{transcendental} lattice $T_X = A_X^\perp\subset H^4(X,\mathbb Z)$ rather than to the full primitive lattice $H^4_{\mathrm{prim}}(X,\mathbb Z) = (h^2)^\perp$ (cf.\ the remark following Theorem~\ref{thm:guere-rational-cubic-k3}): on every smooth cubic fourfold $X$, $H^4_{\mathrm{prim}}(X,\mathbb Z)$ has determinant $\pm 3$ whereas $H^2(\Sigma,\mathbb Z)$ is unimodular, so these two lattices are never isometric, while for a very general $X\in\mathcal C_d$ (so that $\operatorname{rk}A_X=2$) and a Picard-rank-one K3 surface $\Sigma$ of degree $d$ the transcendental orthogonal complements $T_X$ and $T_\Sigma$ have matching discriminants $|\det T_X| = |\det T_\Sigma| = d$.
\end{remark}

Before returning to cubic fourfolds, we record an irrationality consequence of Theorem~\ref{thm:sod-guere-integral-atoms} obtained from discriminant groups alone, without Sarkisov-link input:

\begin{corollary}[{\cite[Corollary~28]{Guere2026IntegralHodgeAtoms}}]\label{cor:sod-verra-irrational}
A very general smooth complex Verra fourfold $X$ is irrational.
\end{corollary}
\begin{proof}
Recall that $X$ is a double cover $\pi\colon X\to\mathbb P^2\times\mathbb P^2$ branched along a smooth divisor of bidegree $(2,2)$. Setting $h_i := \pi^\ast c_1(\mathcal O_{\mathbb P^2_i}(1))$ ($i=1,2$), the sublattice $A := \mathbb Z\langle h_1^2, h_1 h_2, h_2^2\rangle\subset H^4(X,\mathbb Z)$ is saturated, with intersection matrix
\[
  \bigl(q_X(e_r,e_s)\bigr) = \begin{pmatrix} 0 & 0 & 2 \\ 0 & 2 & 0 \\ 2 & 0 & 0 \end{pmatrix}
  \qquad\Longrightarrow\qquad
  A^*/A \;\cong\; (\mathbb Z/2\mathbb Z)^3.
\]
For $X$ very general, $A_X = A$, and unimodularity of $H^4(X,\mathbb Z)$ gives $T_X^*/T_X\cong A^*/A\cong(\mathbb Z/2\mathbb Z)^3$. If $X$ were rational, the Verra K3 criterion (Section~\ref{subsec:guere-cubic}) and Theorem~\ref{thm:sod-guere-integral-atoms} would yield an integral Hodge isometry $(T_X,q_X)\simeq (T_\Sigma(-1),-q_\Sigma)$ for a projective K3 surface $\Sigma$. Since $\operatorname{rk} T_X = b_4(X) - 3 = 24 - 3 = 21$, $\Sigma$ would have Picard rank $22 - 21 = 1$, with $\mathsf{NS}(\Sigma)=\mathbb Z H$ ($H^2 = 2\mathsf g-2$, $\mathsf g\ge 2$) primitive in the unimodular lattice $H^2(\Sigma,\mathbb Z)$, forcing $T_\Sigma^*/T_\Sigma\cong \mathsf{NS}(\Sigma)^*/\mathsf{NS}(\Sigma)\cong\mathbb Z/(2\mathsf g-2)\mathbb Z$ to be cyclic, contradicting $T_X^*/T_X\cong(\mathbb Z/2\mathbb Z)^3$.
\end{proof}

We now combine the integral atomic decomposition with the birational-geometric step on cubic fourfolds.

\subsection{Two evaluations of the divisorial cocycle and categorical stabilization}
\label{ss:sod-oai-atomic-comparison}

On a very general cubic fourfold $X\in\mathcal C_d$ with $d$ admissible, $T_X^*/T_X$ is cyclic of order $d$ (by~\eqref{eq:sod-oai-hassett-isometry}, $T_X=K^\perp\simeq L^\perp(-1)$ and $L^\perp$ has discriminant group $\mathbb Z/d\mathbb Z$), so discriminant-group structure alone does not rule out $(T_X,q_X)\simeq(T_S(-1),-q_S)$; indeed, Hassett's associated K3 surface $(S_{\mathrm{Hdg}},L)$ in~\eqref{eq:sod-oai-hassett-isometry} satisfies $(T_{S_{\mathrm{Hdg}}}(-1),-q_{S_{\mathrm{Hdg}}})\simeq(T_X,q_X)$ whenever $\mathsf{NS}(S_{\mathrm{Hdg}})=\mathbb Z L$. Instead, Theorem~\ref{thm:sod-guere-integral-atoms} forces any birational map from $\mathbb P^4$ to $X$ to blow up a surface birational to such a K3 surface, whose geometry is pinned down by the following lemma:

\begin{lemma}[{\cite[Lemma~3.9]{OpenAI2026GeometricK3}}]\label{lem:sod-oai-rank21-k3}
Let $Z$ be a smooth connected complex projective surface with $p_{\mathsf g}(Z)=h^{2,0}(Z)=1$ and $\operatorname{rk} T_Z = 21$, where here and below $T_Z$ denotes the even transcendental lattice $T_Z^+\subset H^2(Z,\mathbb Z)$ of~\eqref{eq:sod-guere-trans-lattice} (as in \cite{OpenAI2026GeometricK3}). Then the minimal model $S$ of $Z$ is a projective K3 surface of Picard rank $1$ whose ample generator $L_S\in\mathsf{NS}(S)$ satisfies $L_S^2 = |\det T_Z|$. If $d := |\det T_Z| > 2$ and $\operatorname{End}_{\mathsf{Hod}}(T_{Z,\mathbb Q})=\mathbb Q$, then $\operatorname{Aut}(S)=\{1\}$.
\end{lemma}
\begin{proof}
Point blowups preserve $p_{\mathsf g}(Z) = 1$ and $(T_Z,q_Z)$, so pass to the smooth minimal model $S$ of $Z$. Since $p_{\mathsf g}(S)=1$, $S$ is not ruled, so $K_S$ is nef and $K_S^2\ge 0$. Combining Noether's formula $12\bigl(1 - h^{1,0}(S) + p_{\mathsf g}(S)\bigr) = K_S^2 + c_2(S)$ with $c_2(S)=2-4h^{1,0}(S)+b_2(S)$ and $p_{\mathsf g}(S)=1$ gives $b_2(S)=22-8h^{1,0}(S)-K_S^2$. Since $S$ is projective ($\rho(S)\ge 1$), $h^{1,0}(S)\ge 0$, $K_S^2\ge 0$, and $\operatorname{rk} T_S = 21$, the identity $b_2(S)=\rho(S)+\operatorname{rk} T_S\ge 22$ forces $h^{1,0}(S)=0$, $K_S^2=0$, and $\rho(S)=1$. By Enriques--Kodaira classification, $\kappa(S)=2$ requires $K_S^2>0$, while $\kappa(S)=1$ supplies an elliptic fiber class $F\neq 0$ with $F^2=0$ independent of an ample class ($\rho(S)\ge 2$); hence $\kappa(S)=0$ with $p_{\mathsf g}(S)=1$ and $h^{1,0}(S)=0$, so $S$ is a K3 surface with $\mathsf{NS}(S)=\mathbb Z L_S$. Unimodularity of $H^2(S,\mathbb Z)$ gives $L_S^2 = |\mathsf{NS}(S)^*/\mathsf{NS}(S)| = |T_S^*/T_S| = |\det T_Z|$.

Finally, any $g\in\operatorname{Aut}(S)$ fixes the unique ample generator $L_S$ ($g^*|_{\mathsf{NS}(S)}=+\operatorname{id}$), and since $\operatorname{End}_{\mathsf{Hod}}(T_{S,\mathbb Q})=\mathbb Q$ and $g^*$ preserves $q_S$, we have $g^*|_{T_S}=\pm\operatorname{id}$. Because $g^*$ preserves the unimodular overlattice $H^2(S,\mathbb Z)$, its induced actions $+1$ and $\pm 1$ on the isomorphic cyclic discriminant groups $\mathsf{NS}(S)^*/\mathsf{NS}(S)\cong T_S^*/T_S\cong\mathbb Z/d\mathbb Z$ \cite[Proposition~1.6.1]{Nikulin1979} must agree; since $d>2$, $-1\not\equiv +1\pmod d$, forcing $g^*=\operatorname{id}_{H^2(S,\mathbb Z)}$ and hence $g=\operatorname{id}_S$ by the Torelli theorem for K3 surfaces.
\end{proof}

Now fix a smooth cubic fourfold $X$ satisfying~\eqref{eq:sod-very-general-tx} with $d>2$, and let $\mathcal S(T_X)$ be the class of isomorphism classes of smooth projective Picard-rank-$1$ K3 surfaces $S$ satisfying $(T_S(-1),-q_S)\simeq(T_X,q_X)$ (so $L_S^2=d$ and $\operatorname{Aut}(S)=\{1\}$ by Lemma~\ref{lem:sod-oai-rank21-k3}). Following Lin and Shinder \cite{LinShinder2024MotivicMaps} and \cite[\S2]{OpenAI2026GeometricK3}, define an indicator $\mathsf u(V)\in\{0,1\}$ (denoted $u$ in \cite{OpenAI2026GeometricK3}; we write $\mathsf u$ to avoid confusion with the spectral parameter) on integral complex varieties $V$ by setting $\mathsf u(V)=1$ if the maximal rationally connected (MRC) quotient of a smooth projective model of $V$ is birational to a member of $\mathcal S(T_X)$ and $\mathsf u(V)=0$ otherwise; by the Graber--Harris--Starr fibration theorem, $\mathsf u(\mathbb P_W(E))=\mathsf u(W)$ for any projective bundle, while $\mathsf u(V)=0$ whenever $\dim V\le 1$ or $V$ is rationally connected. For any birational map $f\colon Y_1\dashrightarrow Y_2$ of normal projective varieties with common function field $F=\mathbb C(Y_1)\cong\mathbb C(Y_2)$ and prime divisorial valuation sets $D_F(Y_i)$, the \emph{divisorial cocycle}
\begin{equation}\label{eq:sod-oai-cocycle}
  c_{\mathsf u}(f)
  \;:=\;
  \sum_{\nu\in D_F(Y_2)\setminus D_F(Y_1)} \mathsf u\bigl(\kappa(\nu)\bigr)
  \;-\;
  \sum_{\nu\in D_F(Y_1)\setminus D_F(Y_2)} \mathsf u\bigl(\kappa(\nu)\bigr)
  \;\in\;\mathbb Z
\end{equation}
where $\kappa(\nu)$ denotes the residue field of $\nu$ and $\mathsf u$ is evaluated on any model of it, is finite, satisfies $c_{\mathsf u}(g\circ f)=c_{\mathsf u}(f)+c_{\mathsf u}(g)$, vanishes on isomorphisms in codimension one, and satisfies $c_{\mathsf u}(\pi^{-1})=+\mathsf u(Z)$ and $c_{\mathsf u}(\pi)=-\mathsf u(Z)$ for the blowup $\pi\colon\operatorname{Bl}_Z Y\to Y$ along a smooth connected center $Z\subset Y$ of codimension at least two (since the exceptional divisor is a projective bundle over $Z$ with the same MRC base).

Assuming for contradiction that there exists a birational map $f\colon\mathbb P^4\dashrightarrow X$, \cite{OpenAI2026GeometricK3} evaluates $c_{\mathsf u}(f)$ along two factorizations:
\begin{enumerate}
  \item \emph{Smooth weak factorization via integral Hodge atoms ($c_{\mathsf u}(f)=1$, \cite[Proposition~3.10]{OpenAI2026GeometricK3}).}
  Factor $f\colon\mathbb P^4 = M_0\dashrightarrow M_1\dashrightarrow\cdots\dashrightarrow M_N = X$ into smooth blowups and blowdowns along connected centers $Z_i$ of dimension at most two. Because $h^{3,1}(X)=1$ and any rational sub-Hodge structure of $T_{X,\mathbb Q}\subset H^{3,1}(X)\oplus H^{2,2}(X)\oplus H^{1,3}(X)$ with vanishing $(3,1)$-component would be purely of type $(2,2)$ and hence zero, $(T_X,q_X)$ cannot split orthogonally into two nonzero Hodge sublattices, so $n_X=1$ in Theorem~\ref{thm:sod-guere-integral-atoms}. Tracking integral atomic blocks $(T_{Z_i}^+(-1),-q_{Z_i})$ from $T_{\mathbb P^4}=0$ to $(T_X,q_X)$ via Theorem~\ref{thm:sod-integral-blowup-algebra} and~\eqref{eq:sod-guere-algebra-decomp} shows that the net number of extractions minus contractions of smooth surface centers in the integral Hodge-isometry class $(T_X,q_X)$ equals $+1$. By Lemma~\ref{lem:sod-oai-rank21-k3} (and the birational uniqueness of K3 minimal models), a smooth surface center $Z_i$ satisfies $(T_{Z_i}(-1),-q_{Z_i})\simeq(T_X,q_X)$ if and only if $\mathsf u(Z_i)=1$, whereas point and curve centers have $\mathsf u(Z_i)=0$. Additivity of~\eqref{eq:sod-oai-cocycle} therefore yields
  \[
    c_{\mathsf u}(f) = 1.
  \]

  \item \emph{Fourfold Sarkisov factorization ($c_{\mathsf u}(f)=0$ for $d>d_0$, \cite[\S\S4--6, Theorem~6.6]{OpenAI2026GeometricK3}).}
  Both $\mathbb P^4$ and $X$ ($\mathrm{Pic}(X)=\mathbb Z\mathcal O_X(1)$, $-K_X=\mathcal O_X(3)$) are smooth terminal Mori fiber spaces over $\operatorname{Spec}\mathbb C$, so the Sarkisov program \cite{HaconMcKernan2013Sarkisov} factors $f$ into elementary links between $\mathbb Q$-factorial terminal fourfold Mori fiber spaces $V\to B$ ($\dim B\le 3$). Using Birkar's boundedness of log-Fano pairs to bound the marked wall diagrams, the bound $2\mathsf g-2\ge\sqrt d$ for curve pencils of genus $\mathsf g$ on Picard-rank-$1$ degree-$d$ K3 surfaces (together with $\operatorname{Aut}(S)=\{1\}$ excluding quadratic Galois orbits over rational surface bases), and a secondary log Sarkisov comparison on threefold conic-bundle bases, \cite[Theorems~6.5--6.6]{OpenAI2026GeometricK3} (cited here as an attributed birational-geometric input) constructs integer node corrections $v(V/B)$ and $s(V/B)$ such that, for a uniform threshold $d_0$ independent of $X$, $f$, and the number of links, every link satisfies $c_{\mathsf u}(\mathrm{link})=\Delta(v+s)$ whenever $d>d_0$. Because $v=s=0$ on Mori fiber spaces over a point, telescoping across the Sarkisov chain gives
  \[
    c_{\mathsf u}(f) = 0 \qquad (d > d_0),
  \]
  contradicting $c_{\mathsf u}(f)=1$ and proving Theorem~\ref{thm:sod-oai-main}.
\end{enumerate}

\ 

We conclude by recording the structural reason why integral Hodge atoms detect this irrationality whereas Kuznetsov's condition $\operatorname{Ku}(X)\simeq D^b(S')$ does not:
\begin{itemize}
  \item Passing from $\operatorname{Perf}(X)$ to $\operatorname{Ku}(X)$ embeds $(H^4_{\mathrm{prim}}(X,\mathbb Z)(1),-q_X)$ as $A_2^\perp$ inside the unimodular rank-$24$ Mukai lattice $\widetilde H\bigl(\operatorname{Ku}(X),\mathbb Z\bigr)\cong E_8(-1)^{\oplus 2}\oplus U^{\oplus 4}$ via~\eqref{eq:sod-at-mukai-primitive}, and then forgets the $A_2$-sublattice. On every admissible Hassett divisor $\mathcal C_d$, the extra algebraic cycle combines with $A_2$ to split off a hyperbolic plane $U\subset\widetilde H^{1,1}\bigl(\operatorname{Ku}(X),\mathbb Z\bigr)$, identifying $\widetilde H\bigl(\operatorname{Ku}(X),\mathbb Z\bigr)$ Hodge-isometrically with the full Mukai lattice $\widetilde H(S',\mathbb Z) = H^0(S',\mathbb Z)(-1)\oplus H^2(S',\mathbb Z)\oplus H^4(S',\mathbb Z)(1)$ of an untwisted projective K3 surface $S'$ regardless of the size of $d$.
  \item The analytic Euler operator $\boldsymbol{\kappa}_b$ ($b\in B_X^{\mathsf{Hod}}(\mathbf{k})$) acts directly on $H^\ast(X,\mathbf{k})$ without adjoining hyperbolic planes. By Proposition~\ref{prop:sod-guere-euler-equals-oai} and Theorem~\ref{thm:sod-guere-integral-atoms}, its transcendental spectral idempotents respect the classical integral blowup decomposition~\eqref{eq:sod-oai-integral-splitting} and isolate the unstabilized rank-$21$ lattice $(T_X,q_X)\subset H^4(X,\mathbb Z)$ together with its discriminant $|\det T_X|=d$, forcing any birational map $\mathbb P^4\dashrightarrow X$ to extract a Picard-rank-$1$ K3 surface of degree $d$.
\end{itemize}

\chapter[Landau--Ginzburg mirrors and categorical atoms]{A look through the mirror}
\label{chap:lg-bmodel}

In Chapters~\ref{chap:gw}--\ref{chap:f-bundles}, we constructed Hodge atoms out of the A-model $F$-bundle of a smooth projective variety $X$, that is, out of a meromorphic connection in a variable $u$ over the non-Archimedean field $\mathbf k$ whose leading term at $u=0$ is the Euler operator $\boldsymbol\kappa_b$, and whose local factors are cut out by the generalized eigenspaces of $\boldsymbol\kappa_b$ (Theorem~\ref{thm:pointwise-isomorphism}). In Chapter~\ref{chap:sod}, we then studied the categorical side, namely semi-orthogonal decompositions of $\operatorname{Perf}(X)$, which split Hochschild homology, negative cyclic homology, and topological $K$-theory additively while forgetting the gluing data. Mirror symmetry offers a third point of view, in which both decompositions acquire a geometric meaning. For a Fano variety $X$, the mirror is a \emph{Landau--Ginzburg model} $(Y,W)$, namely a complex manifold $Y$ equipped with a holomorphic function $W$ (Section~\ref{sec:sod-gabrielov}). Very roughly, the eigenvalues of $\boldsymbol\kappa_b$ correspond to the critical values of $W$, the generalized eigenspaces to the local Jacobian algebras at the critical points, and the A-model $F$-bundle to the Gauss--Manin system of the twisted de Rham complex of $W$ (Section~\ref{sec:sod-b-model-fbundle}). On the categorical side, semi-orthogonal decompositions correspond to decompositions of the Fukaya--Seidel category of $(Y,W)$ into Lefschetz thimbles (Section~\ref{sec:lg-categories}).

\ 

Notice, however, that all of this happens over $\mathbb C$: oscillatory integrals, sectors in the $u$-plane, and Lefschetz thimbles have no meaning over $\mathbf k$, whereas the A-model of these lectures lives over $\mathbf k$ precisely because the Gromov--Witten series converge there. Before comparing the two sides, we must therefore explain which data pass between the two worlds, and why; this is the content of Section~\ref{sec:lg-conventions}. Some of the correspondences above are theorems, for instance the closed-string mirror theorems of Givental and Iritani for complete intersections and toric varieties \cite{Givental1996,Iritani2009Gamma}, while others, notably homological mirror symmetry for general Fano varieties \cite{Kontsevich-HMS}, remain conjectural. In this chapter, we make precise which parts are used, introduce the B-model objects from scratch, compute the mirror of $\mathbb P^1$ in full detail, and formulate the conjectural lifting of Hodge atoms to semi-orthogonal decompositions (Problem~\ref{conj:sod-atoms}).

\subsection*{Organization of the chapter}
\begin{itemize}
  \item \textbf{Section~\ref{sec:lg-conventions}} separates the two analytic worlds used in these lectures, namely the complex $u$-line of the B-model and the non-Archimedean $u$-disk of the A-model. We recall the formal decomposition of a meromorphic connection, which makes sense in both worlds (Theorem~\ref{thm:turrittin-levelt}), and show that for Fano varieties the small quantum connection is a single $\overline{\mathbb Q}$-algebraic object with two analytifications (Lemma~\ref{lem:lg-small-bridge}).
  \item \textbf{Section~\ref{sec:sod-gabrielov}} introduces Landau--Ginzburg models, their critical loci, tameness, and compactifications, together with the mirrors of projective spaces and positive-dimensional (Morse--Bott and Calabi--Yau) critical loci.
  \item \textbf{Section~\ref{sec:lg-categories}} introduces the categories attached to $(Y,W)$, namely the Fukaya--Seidel category, Gabrielov paths and mutations, and matrix factorizations, and recalls Orlov's identification of Kuznetsov components with graded matrix factorizations. We conclude with the Stokes structures of the $u$-connection and their relation to vanishing cycles.
  \item \textbf{Section~\ref{sec:sod-b-model-fbundle}} constructs the B-model $F$-bundle from the twisted de Rham complex, proves the Kodaira--Spencer maximality criterion, matches the A- and B-model conventions (Table~\ref{tab:ab-normalization}), and discusses oscillatory periods and the $\widehat\Gamma$-integral structure.
  \item \textbf{Section~\ref{sec:lg-mirror-prototypes}} computes the two-parameter unfolding of the mirror of $\mathbb P^1$ and identifies it with the maximal A-model $F$-bundle of $\mathbb P^1$, including the quantum differential equation and the Stokes matrix. We then discuss large-volume limits and the categorical B-model.
  \item \textbf{Section~\ref{sec:sod-atomic-conjecture}} contrasts coarse Hodge atoms with categorical indecomposability, revisits the cubic threefold, and formulates the conjectural atomic semi-orthogonal decomposition (Problem~\ref{conj:sod-atoms}).
\end{itemize}

\section{Two analytic worlds: the complex \texorpdfstring{$u$}{u}-line and the non-Archimedean \texorpdfstring{$u$}{u}-disk}
\label{sec:lg-conventions}

Throughout these lectures, the letter $u$ has played two different roles, which the mirror comparison forces us to keep apart:
\begin{itemize}
  \item In Chapters~\ref{chap:practical} and~\ref{chap:f-bundles}, the A-model $F$-bundle lives over the Berkovich A-model base $B_X$ over the completed Puiseux field $\mathbf k$ of~\eqref{eq:puiseux}, and $u$ is the coordinate of the analytic disk $\mathbb D_u$ over $\mathbf k$ (Definition~\ref{def:f-bundles}). Since $\mathbf k$ is non-Archimedean, there are no rays, sectors, or Stokes directions in the $u$-variable, and even $e^{\lambda/u}$ ($\lambda\neq0$) does not converge near $u=0$. Consequently, only \emph{formal} invariants at $u=0$ are available, namely spectra, Jordan types, Levelt--Turrittin decompositions over $\mathbf k(\!(u)\!)$, and residues (Section~\ref{sec:quantum-differential-equation}).
  \item In this chapter, as well as in Sections~\ref{sec:sing-background}--\ref{sec:witten-complexes}, $u$ is instead the coordinate of the \emph{complex} affine line $\mathbb A^1_{\mathbb C}=\operatorname{Spec}\mathbb C[u]$ with its analytic topology, exactly as in the Rees construction of Section~\ref{sec:ncHodge}. Under the analytic-realization hypothesis~(B3) of Section~\ref{sec:sod-b-model-fbundle}, the B-model $F$-bundle is then an $F$-bundle in the sense of Definition~\ref{def:f-bundles} over the \emph{Archimedean} field $\mathbb C$, so that $\mathbb D_u\subset\mathbb C$ is a complex disk, on which sectorial asymptotics, Stokes matrices, monodromy, and oscillatory integrals make sense.
\end{itemize}
What survives in both worlds is the \emph{formal} behavior of the connection at $u=0$, which we now recall. Let $K$ be an algebraically closed field of characteristic zero; in these lectures $K=\mathbb C$ or $K=\mathbf k$. For a polar part $\phi\in v^{-1}K[v^{-1}]$ in a variable $v$ with $v^\ell=u$, let $\mathcal E^{\phi}$ be the rank-one connection $K(\!(v)\!)$ with $\nabla f=df-f\,d\phi$, whose horizontal section is the formal symbol $e^{\phi}$. In particular, $\mathcal E^{\lambda/u}=(K(\!(u)\!),\,d+\lambda u^{-2}du)$. A connection $(\mathcal R,\nabla)$ over $K(\!(u)\!)$ is \emph{regular singular} if it admits a logarithmic lattice in the sense of Section~\ref{sec:ncHodge}.

\begin{theorem}[Levelt--Turrittin {\cite[Chapter~3]{vanderPut2003}}]
\label{thm:turrittin-levelt}
Let $(M,\nabla)$ be a finite-dimensional meromorphic connection over $K(\!(u)\!)$. There exist a finite ramification $u=v^{\ell}$ and a formal gauge transformation over $K(\!(v)\!)$ such that
\[
(M,\nabla)\otimes K(\!(v)\!)\ \cong\ \bigoplus_{i}\mathcal E^{\phi_i}\otimes\mathcal R_i,
\]
where the $\phi_i\in v^{-1}K[v^{-1}]$ are pairwise distinct polar parts and each $\mathcal R_i$ is regular singular. The $\phi_i$ and the isomorphism classes of the $\mathcal R_i$ are unique. The decomposition is equivariant for $\mu_\ell$ acting by $v\mapsto\zeta v$, and it is compatible with extensions of the algebraically closed field $K$.
\end{theorem}

\begin{definition}\label{def:exponential-type}
A meromorphic connection over $K(\!(u)\!)$ with a pole of order at most two is of \emph{unramified exponential type} if no ramification is needed in Theorem~\ref{thm:turrittin-levelt}, so that $M\cong\bigoplus_{c}\mathcal E^{c/u}\otimes\mathcal R_c$ with $c\in K$ and $\mathcal R_c$ regular singular. Its exponential factors are then the polar parts $c/u$, and we often identify them with the scalars $c$.
\end{definition}

Notice that ramification does occur in general. For instance, the \emph{Bessel--Kloosterman connection} $(u\partial_u)^2\psi=u^{-1}\psi$, written as a system for $(\psi,u\partial_u\psi)$, has a pole of order two with nilpotent leading term, and its formal solutions behave like $e^{\pm2u^{-1/2}}$; hence it is not of unramified exponential type. Moreover, since Theorem~\ref{thm:turrittin-levelt} is purely algebraic, it is available over $\mathbf k$ as well as over $\mathbb C$. What is \emph{not} algebraic is the comparison between the formal decomposition and actual solutions: over $\mathbb C$, the formal summands lift to genuine decompositions on sectors of the $u$-plane, and the failure of these lifts to glue around $u=0$ is measured by the Stokes matrices of Section~\ref{ss:sod-stokes-paths}, whereas over $\mathbf k$ there are no sectors, and the formal decomposition is all the A-model provides.

We nevertheless keep the same letter in both worlds, because mirror symmetry identifies the two variables; whenever confusion is possible, we say explicitly over which field we are working. Table~\ref{tab:ab-worlds} summarizes this dictionary.

\begin{table}[ht]
\centering
\footnotesize
\begin{tabularx}{\textwidth}{@{}>{\raggedright\arraybackslash}p{3.0cm}>{\raggedright\arraybackslash}X>{\raggedright\arraybackslash}X@{}}
\toprule
 & \textbf{A-model (Chapters~\ref{chap:atoms}--\ref{chap:f-bundles}, \ref{chap:spectra})} & \textbf{B-model (this chapter)} \\
\midrule
Coefficient field & completed Puiseux field $\mathbf k\supset\overline{\mathbb Q}$ (non-Archimedean, trivial on $\overline{\mathbb Q}$) & $\mathbb C$ (Archimedean) \\
$u$-variable & coordinate on the Berkovich disk $\mathbb D_u$ over $\mathbf k$ & coordinate on the complex line $\mathbb A^1_{\mathbb C}$ or a complex disk $\mathbb D_u\subset\mathbb C$ \\
Base of the family & Berkovich A-model base $B_X$ (Definition~\ref{def:A-manifold}) & complex (or formal) deformation space $S$ of $(Y,W)$ \\
Convergence & Gromov--Witten series converge on $B_X$ (Lemma~\ref{lem:GW-analyticity}) & periods converge; complex convergence of the Gromov–Witten series is known in special cases \\
Available invariants at $u=0$ & formal: spectra, Jordan types, Levelt--Turrittin type, residues, growth orders & formal invariants \emph{and} Stokes data, monodromy, Betti lattices, periods \\
Novikov variables & $q_j\in\mathbf k^\times$ with $(\log|q_j|)_j\in-(\text{ample cone})$ & $q^\beta=\exp\bigl(2\pi i\langle B+i\omega,\beta\rangle\bigr)$, $\omega$ K\"ahler, so $|q^\beta|=e^{-2\pi\langle\omega,\beta\rangle}<1$ \\
\bottomrule
\end{tabularx}
\caption{The two analytic worlds of these lectures.}
\label{tab:ab-worlds}
\end{table}

 Notice that the last row of Table~\ref{tab:ab-worlds} also explains why the tube $U_1$ of Definition~\ref{def:A-manifold} is the natural domain: on the complex side, the Novikov variables are specialized to exponentials of the complexified K\"ahler class, so that $|q^\beta|<1$ on effective classes is exactly the K\"ahler condition, while on the non-Archimedean side the same inequality defines $U_1$, with $-\log|q|$ playing the role of $2\pi\omega$.

\ 

\begin{remark}
In general, we expect the genus-zero Gromov--Witten potential to converge near the large-volume limit, so that the A-model quantum connection can also be studied over $\mathbb C$. Working over $\mathbf k$ gives an analytic A-model without this convergence assumption (Lemma~\ref{lem:GW-analyticity}). On the B-side, the twisted de Rham construction makes sense over a Novikov field whenever the Landau--Ginzburg model is defined over that field. On the A-side, working over a Novikov field with complex coefficients, we may ask for an analogue of $\widehat\Gamma$-integral structure~\cite{Iritani2009Gamma}, recalled in Section~\ref{ss:sod-b-oscillatory}. This will be discussed in detail in~\cite{Integral-Structures}.
\end{remark}

\ 

For a Fano variety, the two worlds meet in a precise algebraic way. Indeed, every structure constant of the small quantum product is then a polynomial in the Novikov variables, since a monomial $q^\beta$ contributes to the product of two homogeneous classes only if $\langle c_1(T_X),\beta\rangle$ is bounded by their degrees, and $c_1(T_X)$ is ample. Hence the small quantum connection is defined over $\mathbb Q$ before any analytic choice is made. Recall from Lemma~\ref{lem:flag-homogeneous-specialization} the homogeneous small-quantum points $b_s$, defined by $q^\beta(b_s)=s^{\langle c_1(T_X),\beta\rangle}$.

\begin{lemma}\label{lem:lg-small-bridge}
Let $X$ be a smooth Fano variety, choose a homogeneous basis of $H^\ast(X,\mathbb Q)$, and let $\boldsymbol\kappa(s)$ be the matrix of $c_1(T_X)\star_{\mathrm{small}}$ after the substitution $q^\beta=s^{\langle c_1(T_X),\beta\rangle}$, so that $\boldsymbol\kappa(s)$ has entries in $\mathbb Q[s]$. Consider the algebraic connection
\[
 \nabla^{\mathrm{alg}}_s
 = d+\Bigl(\frac{\boldsymbol\kappa(s)}{u^{2}}+\frac{\mathsf{Gr}}{u}\Bigr)du
 \quad\text{on}\quad
 H^\ast(X,\mathbb Q)\otimes_{\mathbb Q}\mathbb Q[s^{\pm1/2}][u^{\pm1}],
\]
with $\mathsf{Gr}|_{H^k}=\tfrac{k-\dim X}{2}$.
\begin{enumerate}
  \item \emph{Homogeneity.} $\boldsymbol\kappa(s)=s\,s^{-\mathsf{Gr}}\,\boldsymbol\kappa(1)\,s^{\mathsf{Gr}}$, and the substitution $u=sv$ followed by the constant gauge transformation $s^{\mathsf{Gr}}$ identifies $(\nabla^{\mathrm{alg}}_s)_{\partial_u}$ with $s^{-1}(\nabla^{\mathrm{alg}}_1)_{\partial_v}$. In particular, the distinguished lattice $H^\ast(X)[[u]]=H^\ast(X)[[v]]$ is preserved.
  \item \emph{Non-Archimedean analytification.} For $s\in\mathbf k$ with $0<|s|_{\mathbf k}<1$, the point $b_s$ lies in $B_X(\mathbf k)$, and the restriction of the A-model $F$-bundle of Section~\ref{sec:a-model} to $\{b_s\}\times\mathbb D_u$ is the base change of $\nabla^{\mathrm{alg}}_s$ along $\mathbb Q[s^{\pm 1/2}]\to\mathbf k$.
  \item \emph{Complex analytification.} For $s\in\mathbb C^\times$, the base change of $\nabla^{\mathrm{alg}}_s$ to $\mathbb C$ is the small quantum connection of $X$ at $q^\beta=s^{\langle c_1(T_X),\beta\rangle}$, an algebraic connection on the complex $u$-line with a pole of order two at $u=0$ and a regular singularity at $u=\infty$.
  \item \emph{Transfer of formal data.} For all $s$ in (2) and (3), the following agree: the spectrum of $\boldsymbol\kappa$ (up to the scaling $\lambda\mapsto s\lambda$), the dimensions and Jordan types of its generalized eigenspaces, and the formal decomposition of Theorem~\ref{thm:turrittin-levelt}: the ramification and the regular-singular factors are unchanged, while an exponential factor $\varphi(v)=\sum_jc_jv^{-j/\ell}$ of $\nabla^{\mathrm{alg}}_1$ becomes $\varphi(u/s)=\sum_jc_js^{j/\ell}u^{-j/\ell}$ (for compatible choices of roots), so that unramified factors $c/u$ scale linearly to $sc/u$. All of these are computed by the $\overline{\mathbb Q}$-algebraic connection $\nabla^{\mathrm{alg}}_1$, through identifications that preserve the lattice $H^\ast(X)[[u]]$.
\end{enumerate}
\end{lemma}
\begin{proof}
For (1), a monomial $q^\beta$ contributes to the matrix entry $\boldsymbol\kappa_{ij}$ between basis vectors of degrees $2p_i$ and $2p_j$ only if $\langle c_1(T_X),\beta\rangle=p_j-p_i+1$ (as in the proof of Lemma~\ref{lem:flag-homogeneous-specialization}; odd classes are treated in the same way with half-integral $p_i$). Hence $\boldsymbol\kappa_{ij}(s)=s^{p_j-p_i+1}\boldsymbol\kappa_{ij}(1)$, which is the stated conjugation since $s^{\mathsf{Gr}}$ is diagonal with entries $s^{p_i-\dim X/2}$. Substituting $u=sv$ gives
\[
 \partial_u+\frac{\boldsymbol\kappa(s)}{u^{2}}+\frac{\mathsf{Gr}}{u}
 = s^{-1}\Bigl(\partial_v+\frac{s^{-\mathsf{Gr}}\boldsymbol\kappa(1)s^{\mathsf{Gr}}}{v^2}+\frac{\mathsf{Gr}}{v}\Bigr)
 = s^{-1}\,s^{-\mathsf{Gr}}\Bigl(\partial_v+\frac{\boldsymbol\kappa(1)}{v^{2}}+\frac{\mathsf{Gr}}{v}\Bigr)s^{\mathsf{Gr}},
\]
because $s^{\mathsf{Gr}}$ is constant and commutes with $\mathsf{Gr}$.

For (2), write $c_1(T_X)=\sum_i c_i\Delta_i$. Then $\log|q_i(b_s)|=c_i\log|s|$, so $\bigl(\log|q_i(b_s)|\bigr)_i=\log|s|\cdot(c_1,\dots,c_\rho)$ lies in the negated ample cone, because $c_1(T_X)$ is ample and $\log|s|<0$. Thus $b_s\in U_1$, and $t=0$ lies in $U_2\times U_{\mathrm{odd}}$. At $t=0$ the Euler field is $\mathsf{Eu}=c_1(T_X)$, and the big quantum product restricts to the small one, so the framing operators of Section~\ref{sec:a-model} at $b_s$ are $\boldsymbol K=\boldsymbol\kappa(s)$ and $\boldsymbol G=\mathsf{Gr}$. Statement (3) is the definition of the small quantum connection with the variable $u$ of Section~\ref{sec:a-model} (Dubrovin's variable is $z=-u$). Its only singularities are at $0$ and $\infty$, and in the coordinate $w=1/u$ the residue at $w=0$ is $-\mathsf{Gr}$.

For (4), the decomposition of Theorem~\ref{thm:turrittin-levelt} is unique and compatible with extensions of algebraically closed fields. Hence the decomposition of $\nabla^{\mathrm{alg}}_1$ over $\overline{\mathbb Q}$ base-changes to the decompositions over $\mathbb C$ and over $\mathbf k$. By (1), passing from $s$ to $1$ rescales $u$ by a constant and conjugates by a constant invertible matrix preserving $H^\ast(X)[[u]]$. This substitutes $v=u/s$ in the exponential factors, which multiplies unramified factors by $s$ and a ramified term $c_jv^{-j/\ell}$ by $s^{j/\ell}$, and changes nothing else; in particular, the eigenvalues of the leading term $\boldsymbol\kappa$ scale by $s$.
\end{proof}

In particular, Lemma~\ref{lem:lg-small-bridge} justifies the computations ``at $q=1$'' used throughout Chapter~$1\frac12$ and Chapter~\ref{chap:spectra}: these are computations with $\nabla^{\mathrm{alg}}_1$, and they are valid both for the complex quantum connection and at the non-Archimedean points $b_s$. It also allows us to transport complex-analytic theorems about formal data to the A-model, as we do with Chen's exponential-type theorem in Theorem~\ref{thm:fano-exp-type}. Stokes data, by contrast, do not transfer: they exist only on the complex side, and the A-model of Chapters~\ref{chap:gw}--\ref{chap:f-bundles} does not see them.

\section{Landau--Ginzburg models and distinguished paths}
\label{sec:sod-gabrielov}

\subsection{Landau--Ginzburg models, critical loci, and tameness}

\begin{definition}\label{def:lg-model}
A \emph{Landau--Ginzburg model} is a pair $(Y,W)$ consisting of a smooth complex quasi-projective variety (or, more generally, a complex manifold) $Y$ of dimension $n$ and a regular (respectively holomorphic) function $W\colon Y\to\mathbb C$, the \emph{superpotential}. Its \emph{critical locus} is $\operatorname{Crit}(W)=\{dW=0\}$, with critical values $W(\operatorname{Crit}(W))$. For an isolated critical point $p$, the \emph{local Jacobian (Milnor) algebra} is $\mathcal O_{Y,p}/(\partial_1W,\dots,\partial_nW)$ in local coordinates, and its dimension $\mu_p$ is the \emph{Milnor number}. The point is \emph{Morse} if $\mu_p=1$, that is, if the Hessian $\det(\partial_i\partial_jW)(p)\neq0$.
\end{definition}

The mirror of a Fano variety typically begins as a Laurent polynomial on a torus $(\mathbb C^\times)^n$, which is not proper. For non-proper $W$, however, the topology of the fibers $W^{-1}(c)$ can change at values $c$ that are not critical values, since critical points may ``escape to infinity''; for instance, $W(z)=z$ on $Y=\mathbb C^\times$ has no critical points, yet its fiber over $0$ is empty. Global statements therefore require some control at infinity, which comes in one of the following two forms:
\begin{itemize}
  \item \emph{Compactification.} One chooses a commutative diagram
\begin{equation}\label{eq:sod-lg-compactification}
 \begin{tikzcd}
 Y \arrow[r,hook] \arrow[d,"W"'] & \overline Y \arrow[d,"\overline W"]\\
 \mathbb A^1 \arrow[r,hook] & \mathbb P^1
 \end{tikzcd}
\end{equation}
with $\overline Y$ projective, $\overline W$ proper, and boundary divisor $D=\overline Y\setminus Y$ (often with normal crossings, as in the log Calabi--Yau compactifications of Katzarkov, Kontsevich, and Pantev \cite{KKPLandauGinzburgBTT2017}). Retaining $D$ allows one to distinguish the vanishing cycles at $\operatorname{Crit}(W)$ from those created along the boundary.
  \item \emph{Tameness.} One assumes that $W$ has no critical points at infinity, so that the topology of the fibers changes only at critical values. For a Laurent polynomial this holds when $W$ is \emph{convenient} (its Newton polytope contains the origin in its interior) and \emph{nondegenerate} with respect to its Newton polytope, which implies cohomological tameness in the sense of Sabbah. Its total Milnor number is then $n!$ times the volume of the Newton polytope (Kouchnirenko), and the Gauss--Manin theory of Section~\ref{sec:sod-b-model-fbundle} is fully available \cite{SODDouaiSabbah2003}.
\end{itemize}

\begin{example}[Mirrors of projective spaces]\label{ex:lg-pn}
The Givental--Hori--Vafa mirror of $\mathbb P^n$ \cite{Givental1996,hori2000mirrorsymmetry} is
\[
 Y=(\mathbb C^\times)^n,\qquad
 W_q(x_1,\dots,x_n)=x_1+\cdots+x_n+\frac{q}{x_1\cdots x_n}\qquad(q\in\mathbb C^\times),
\]
with holomorphic volume form $\Omega=\frac{dx_1}{x_1}\wedge\cdots\wedge\frac{dx_n}{x_n}$. The logarithmic derivatives are $x_i\partial_{x_i}W_q=x_i-q/(x_1\cdots x_n)$, so at a critical point all coordinates are equal, $x_1=\cdots=x_n=x$ with $x^{n+1}=q$. Hence there are $n+1$ critical points, and they are all Morse: $W_q$ is convenient and nondegenerate, the Newton polytope is the simplex with vertices $e_1,\dots,e_n,-(e_1+\cdots+e_n)$ of normalized volume $n+1$, and this equals the number of critical points. The critical values are
\[
 W_q(x,\dots,x)=nx+x=(n+1)\,\zeta\,q^{1/(n+1)}\qquad(\zeta^{n+1}=1).
\]
In the Jacobian ring the relations $x_i\partial_{x_i}W_q=0$ force $[x_1]=\cdots=[x_n]=:[x]$ and $[x]^{n+1}=q$, so
\[
 \operatorname{Jac}(W_q)=\mathbb C[x_1^{\pm1},\dots,x_n^{\pm1}]\big/\bigl(x_i\partial_{x_i}W_q\bigr)_i\;\cong\;\mathbb C[x]/(x^{n+1}-q),\qquad [W_q]=(n+1)[x].
\]
On the A-side, $QH^\ast_{\mathrm{small}}(\mathbb P^n)=\mathbb C[H]/(H^{\star(n+1)}-q)$ with $c_1(T_{\mathbb P^n})=(n+1)H$. Hence $[x]\mapsto H$ is an isomorphism $\operatorname{Jac}(W_q)\cong QH^\ast_{\mathrm{small}}(\mathbb P^n)|_q$ sending $[W_q]$ to $c_1(T_{\mathbb P^n})$, and the eigenvalues $(n+1)\zeta q^{1/(n+1)}$ of $c_1\star$ are exactly the critical values. Notice that the critical values themselves, and not their negatives, appear; since for $n=2$ the set $\{3\zeta q^{1/3}\}$ is not invariant under $\lambda\mapsto-\lambda$, this fixes the sign conventions of Section~\ref{sec:sod-b-model-fbundle}.
\end{example}

The isomorphism of Example~\ref{ex:lg-pn} is the simplest instance of the closed-string mirror theorem. More generally, for a smooth toric Fano variety and its Hori--Vafa mirror, the small quantum $D$-module is isomorphic to the Gauss--Manin system of $W_q$ \cite{Iritani2009Gamma}, building on Givental's mirror theorems, while for complete intersections in projective spaces Givental's mirror theorem \cite{Givental1996} identifies the small $J$-function, restricted to the \emph{ambient} part $H^\ast_{\mathrm{amb}}(X)$, with a hypergeometric $I$-function, which is an oscillatory integral of a Landau--Ginzburg model of Givental type. In particular, the Laurent-polynomial mirror of a complete intersection only sees the ambient part, which coincides with the $\mathsf{Hod}$-invariant part for Noether--Lefschetz general members. Consequently, it computes the $\mathsf{Hod}$-invariant sub-$F$-bundle of Lemma~\ref{lem:hodge-invariant-fbundle-reduction}, which is precisely the object controlling coarse atoms and Hodge-invariant ranks, whereas the primitive part is governed by monodromy and Schur's lemma, as in Section~\ref{subsec:flag-atomic-algorithm} and Proposition~\ref{prop:closedness-fano}.

\subsection{Morse--Bott critical loci and categorical blocks}
\label{ss:sod-lg-morse-bott}

Among positive-dimensional critical loci, the simplest are the \emph{holomorphic Morse--Bott} ones. A smooth connected component $Z\subset\operatorname{Crit}(W)$ is Morse--Bott if the Hessian of $W$ is nondegenerate normal to $Z$:
\[
 \ker\bigl(\operatorname{Hess}_z(W):T_zY\longrightarrow T_z^*Y\bigr)
   =T_zZ \qquad (z\in Z).
\]
Then $W$ is locally constant on $Z$, the normal Hessian equips $N_{Z/Y}$ with a nondegenerate quadratic form, and by the holomorphic Morse--Bott lemma $W$ is, in suitable local coordinates along $Z$, a constant plus a nondegenerate quadratic form in the normal variables. Unlike at an isolated Morse point, the vanishing cycles now carry the cohomology of $Z$, twisted by the quadratic normal bundle.

\ 

For instance, for a smooth projective variety $Z$, the product model $Y=Z\times\mathbb A^r$ with $W(z,x_1,\ldots,x_r)=\sum_{j=1}^r x_j^2$ has the compact Morse--Bott critical locus $Z\times\{0\}$. In general, adjunction gives $K_Z\simeq K_Y|_Z\otimes\det N_{Z/Y}$, and the nondegenerate quadratic form identifies $N_{Z/Y}\cong N_{Z/Y}^\vee$, so that $(\det N_{Z/Y})^{\otimes2}\simeq\mathcal O_Z$. Hence $K_Z$ is $2$-torsion whenever $K_Y|_Z$ is trivial, while without this assumption $K_Z$ is unrestricted, as the product model with $Z=\mathbb P^1$ shows. Notice also that a compact Morse--Bott component cannot be broken into isolated Morse points by adding a small holomorphic function defined near $Z$, since the restriction of such a function to the compact connected manifold $Z$ is constant; breaking it up requires global deformation data.

Categorically, positive-dimensional critical loci behave as \emph{blocks} rather than as single exceptional objects. On the B-side, Teleman \cite{SODTeleman2020MorseBott} proves that when the first-order neighborhood of $Z$ in $Y$ is split, the matrix-factorization category of $W$ (Section~\ref{sec:lg-categories}) is equivalent to a $2$-periodic category of coherent complexes on $Z$ twisted by a Clifford (super-Brauer) class arising from the normal quadratic form, and he also establishes the corrected statement in the non-split case. On the symplectic side, Abouzaid, Auroux, and Katzarkov construct fully faithful $A_\infty$-functors from (suitably twisted) Fukaya categories of Morse--Bott critical loci into the Fukaya--Seidel category of the superpotential \cite[Corollary~7.8]{SODAbouzaidAurouxKatzarkov2016}, although full generation depends on further assumptions.

\subsection{A geometric source of Calabi--Yau critical manifolds}
\label{ss:sod-lg-complete-intersection}

We now recall a standard construction producing compact Morse--Bott critical loci that are smooth Calabi--Yau complete intersections. Let $B$ be smooth projective, let $E\to B$ be a vector bundle of rank $r$, and let $s\in H^0(B,E)$ be a regular section cutting out a smooth codimension-$r$ subvariety $Z=s^{-1}(0)$. On the total space $\pi\colon Y=\operatorname{Tot}(E^\vee)\to B$, define
\begin{equation}\label{eq:sod-lg-section-potential}
 W(x,p)=\langle p,s(x)\rangle,
 \qquad x\in B,\quad p\in E_x^\vee.
\end{equation}
Differentiating in the fiber direction forces $s(x)=0$, and since $s$ is regular, $ds_x\colon T_xB\to E_x$ is surjective along $Z$, so that differentiating along $B$ then forces $p=0$. Hence
\begin{equation}\label{eq:sod-lg-section-critical}
 \operatorname{Crit}(W)=\{(x,0):s(x)=0\}\cong Z,
\end{equation}
and in local coordinates $(x_1,\dots,x_r)$ transverse to $Z$ in $B$ (with $s=(x_1,\dots,x_r)$) and dual fiber coordinates $p_j$, one has $W=\sum_{j=1}^r p_jx_j$, a nondegenerate quadratic form in the $2r$ normal variables. Thus $W$ is holomorphic Morse--Bott along $Z$. Since $N_{Z/B}\cong E|_Z$ and $T_Y$ is an extension of $\pi^\ast T_B$ by $\pi^\ast E^\vee$,
\begin{equation}\label{eq:sod-lg-section-canonical}
 K_Z\simeq(K_B\otimes\det E)|_Z,
 \qquad
 K_Y\simeq\pi^*(K_B\otimes\det E),
\end{equation}
so that both $Y$ and $Z$ are Calabi--Yau whenever $\det E\simeq K_B^{-1}$. Letting $\mathbb G_m$ act on the fibers of $E^\vee$ with weight one, so that $W$ has weight one, the \emph{Kn\"orrer periodicity} theorems of Isik \cite{SODIsik2013} and Shipman \cite{SODShipman2012} identify the $\mathbb G_m$-equivariant (graded) singularity category of $W^{-1}(0)$ with $D^b(Z)$, while forgetting the grading yields a $2$-periodic category. Since $W$ is not proper, global vanishing cycles and a comparison of $\operatorname{FS}(Y,W)$ with the Fukaya category of $Z$ require control at infinity; nevertheless, this construction is the basic mechanism by which Calabi--Yau categorical blocks arise from non-isolated critical loci.

\section{Categories of a Landau--Ginzburg model and Stokes data}
\label{sec:lg-categories}

\subsection{The Fukaya--Seidel category and Gabrielov paths}

Suppose first that $W$ is a \emph{tame symplectic Lefschetz fibration}: $Y$ carries a K\"ahler (or exact symplectic) form $\omega_Y$ with suitable convexity at infinity, $W$ has finitely many Morse critical points $p_1,\ldots,p_m$, and the critical values $c_i=W(p_i)$ are pairwise distinct. Fix a regular value $c_0$ and embedded paths $\gamma_i\subset\mathbb C$ from $c_0$ to $c_i$, pairwise disjoint away from $c_0$, avoiding the other critical values, and ordered counterclockwise by their tangent directions at $c_0$. Such a collection is called a \emph{distinguished system of Gabrielov paths}. Symplectic parallel transport along $\gamma_i$ collapses a Lagrangian sphere $V_i\subset W^{-1}(c_0)$, called the \emph{vanishing cycle}, to $p_i$, and the union of the transported spheres is a Lagrangian disk $\Delta_i\subset Y$ with boundary $V_i$, called the \emph{Lefschetz thimble}.

The \emph{Fukaya--Seidel category} $\operatorname{FS}(Y,W)$ \cite{Seidel2008} is the pretriangulated hull of the directed $A_\infty$-category with objects $\Delta_1,\dots,\Delta_m$ and morphisms
\[
 \hom(\Delta_i,\Delta_j)=
 \begin{cases}
 CF^\bullet(V_i,V_j) & i<j,\\
 \mathbb C\cdot\operatorname{id} & i=j,\\
 0 & i>j,
 \end{cases}
\]
with $A_\infty$-operations computed by holomorphic polygons in the fiber $W^{-1}(c_0)$ \cite{Seidel2008} (see \cite{Fukaya1993,FOOO2009,Auroux2014} for Lagrangian Floer theory). By construction, $(\Delta_1,\dots,\Delta_m)$ is a full exceptional collection of $\operatorname{FS}(Y,W)$ in the sense of Section~\ref{ss:sod-orlov}. Moreover, changing the distinguished system by a \emph{Hurwitz move}, which slides one path across a neighbor, replaces the collection by a mutated one, thereby realizing the action of the braid group $B_m$ on exceptional collections recalled after~\eqref{eq:sod-serre-orthogonals} \cite{Seidel2008}. Notice also that the Euler form of $\operatorname{FS}(Y,W)$ is the (Seifert-type) intersection pairing of the vanishing cycles, so that the upper-triangular Gram matrix $B$ of~\eqref{eq:sod-linear-serre} acquires a Picard--Lefschetz interpretation.

When critical loci are non-Morse or positive-dimensional, or when infinity contributes vanishing cycles, one replaces the thimbles by vanishing-cycle blocks or passes to sectorial versions of the Fukaya--Seidel category, and exceptional objects are then replaced by the blocks of Section~\ref{ss:sod-lg-morse-bott}.

\subsection{Matrix factorizations and Kuznetsov components}

On the other side of mirror symmetry, the B-brane category of a Landau--Ginzburg model is built out of \emph{matrix factorizations}. For $Y$ smooth affine and $W\in\mathcal O(Y)$ non-constant on every connected component of $Y$ (so that each $W-c$ is a non-zero-divisor and $W^{-1}(c)$ is a hypersurface; for $W=0$, the category below is nonzero, whereas $D_{\mathrm{sg}}(Y)=0$), a matrix factorization is a pair of maps $P_0\xrightarrow{d_0}P_1\xrightarrow{d_1}P_0$ of finitely generated projective $\mathcal O(Y)$-modules with $d_1d_0=W\cdot\operatorname{id}$ and $d_0d_1=W\cdot\operatorname{id}$. These form a $\mathbb Z/2$-graded dg category $\operatorname{MF}(Y,W)$, whose homotopy category Orlov \cite{Orlov2004} showed to be equivalent to the \emph{singularity category} $D_{\mathrm{sg}}(W^{-1}(0)):=D^b(W^{-1}(0))/\operatorname{Perf}(W^{-1}(0))$ of the fiber over $0$. In particular, $\operatorname{MF}(Y,W)$ only sees the critical points lying over the critical value $0$, and the B-brane category of $(Y,W)$ is the orthogonal sum of the categories $\operatorname{MF}(Y,W-c)$ over the critical values $c$.

\ 

When $W=f\in\mathbb C[x_1,\dots,x_N]$ is homogeneous of degree $d$, one can moreover impose a $\mathbb Z$-grading compatible with $\deg x_i=1$; the resulting category $\operatorname{HMF}^{\mathrm{gr}}(f)$ of \emph{graded matrix factorizations} is equivalent to the graded singularity category of $\mathbb C[x]/(f)$. Orlov's theorem \cite{OrlovICM2006} relates it to the hypersurface $X=\{f=0\}\subset\mathbb P^{N-1}$: if $X$ is smooth and Fano ($d<N$), then $D^b(X)$ admits a semi-orthogonal decomposition into the $N-d$ exceptional line bundles of Section~\ref{ss:sod-orlov} and a copy of $\operatorname{HMF}^{\mathrm{gr}}(f)$, so that
\begin{equation}\label{eq:lg-orlov-ku}
 \operatorname{Ku}(X)\;\simeq\;\operatorname{HMF}^{\mathrm{gr}}(f).
\end{equation}
Equivalence~\eqref{eq:lg-orlov-ku} thus places the Kuznetsov components of Chapter~\ref{chap:sod} in Landau--Ginzburg language. Notice that the Landau--Ginzburg model here is the affine cone $(\mathbb C^N,f)$ with its grading, and not the Laurent-polynomial mirror, and that Kuznetsov's fractional Calabi--Yau property~\eqref{eq:sod-hypersurface-serre} becomes a statement about the Serre functor of graded matrix factorizations. We return to this point in Chapter~\ref{chap:spectra}, where the same number appears as the width of the Steenbrink spectrum of the isolated singularity of $f$ at the origin.

\subsection{Homological mirror symmetry}

For a mirror pair $(X;\,Y,W)$ of a Fano variety and a Landau--Ginzburg model, Kontsevich's homological mirror symmetry conjecture \cite{Kontsevich-HMS} predicts an equivalence of enhanced triangulated categories
\begin{equation}\label{eq:sod-hms-fs}
 \operatorname{Perf}(X)\simeq\operatorname{FS}(Y,W),
\end{equation}
together with an identification of the A-model quantum connection of $X$ with the B-model Gauss--Manin system of $(Y,W)$. This conjecture has been proved in a number of cases, for instance for weighted projective planes and their noncommutative deformations \cite{AurouxKatzarkovOrlov2008} (see \cite{Seidel2008} for the Picard--Lefschetz framework). Under~\eqref{eq:sod-hms-fs}, a distinguished system of Gabrielov paths produces a full exceptional collection of $\operatorname{Perf}(X)$ when all critical points are Morse with distinct critical values, while a critical value with several or degenerate critical points produces an admissible subcategory instead. This is the source of the expectation, formulated in Problem~\ref{conj:sod-atoms}, that eigenvalue clusters of $\boldsymbol\kappa_b$ should lift to semi-orthogonal components.

\subsection{Stokes data and vanishing cycles}
\label{ss:sod-stokes-paths}

From now on in this section, we use that $u$ is a complex variable. Let $(H,\nabla)$ be a meromorphic connection on a complex disk $\mathbb D_u$ with a pole of order two at $u=0$. Suppose it is of unramified exponential type (Definition~\ref{def:exponential-type}), with pairwise distinct exponential factors $c_1,\dots,c_m$, so that after base change to $\mathbb C(\!(u)\!)$ it decomposes as $\bigoplus_i\mathcal E^{c_i/u}\otimes\mathcal R_i$. A direction $\theta\in\mathbb R/2\pi\mathbb Z$ is \emph{admissible} if $\operatorname{Re}\bigl((c_i-c_j)e^{-i\theta}\bigr)\neq0$ for all $i\neq j$, so that the exponentials $e^{c_i/u}$ have pairwise distinct growth rates along the ray $\arg u=\theta$. The Hukuhara--Turrittin--Malgrange--Sibuya theorem \cite{Sabbah_2013} lifts the formal decomposition uniquely to a decomposition of $H$ on a sector of opening slightly larger than $\pi$ around each admissible ray. Comparing the lifts on two sectors that overlap across the non-admissible rays gives unipotent \emph{Stokes matrices}, triangular with respect to the dominance order of the $e^{c_i/u}$ along $\theta$. Notice that none of this exists over $\mathbf k$: the formal decomposition is the only shadow of the Stokes structure available in the A-model of Chapter~\ref{chap:f-bundles}.

Yu and Zhang relate Stokes data to vanishing cycles through a \emph{topological Laplace transform}, namely an equivalence between Stokes structures of exponential type and constructible sheaves $\mathcal F$ on $\mathbb C$ with $R\Gamma(\mathbb C,\mathcal F)=0$ \cite{YuZhang2024TopologicalLaplace}. If the singular points $c_i$ of $\mathcal F$ are joined by straight segments to a common reference point $c_0$ far away in a fixed admissible direction $\theta$, the specialization maps give the \emph{vanishing-cycle decomposition}
\begin{equation}\label{eq:sod-vanishing-decomp}
 \mathcal F_{c_0}
 \xrightarrow{\ \sim\ }
 \bigoplus_i
 \mathcal F_{c_0}/\mathcal F_{c_i}
\end{equation}
\cite[\S7 and \S8.2]{YuZhang2024TopologicalLaplace}. Their Theorem~8.13 states that, for an algebraic bundle with connection on $\mathbb A^1_u$ with a regular singularity at $u=\infty$ and an irregular singularity of exponential type at $u=0$, the sectorial lift of the spectral decomposition along an admissible direction agrees with the vanishing-cycle decomposition~\eqref{eq:sod-vanishing-decomp} at a point near infinity in that direction \cite[Theorem~8.13]{YuZhang2024TopologicalLaplace}. For the B-model of a Landau--Ginzburg model, $\mathcal F$ is built from the relative cohomology of the fibers of $W$ \cite[\S7.2]{YuZhang2024TopologicalLaplace}, and the summands of~\eqref{eq:sod-vanishing-decomp} are then spanned by the vanishing cycles of the Gabrielov paths; this is the linear shadow of the thimble decomposition of $\operatorname{FS}(Y,W)$.

Dubrovin conjectured that, for a Fano variety $X$ with generically semisimple quantum cohomology, the Stokes matrix of the quantum connection along an admissible direction equals the Gram matrix $\bigl(\chi(E_i,E_j)\bigr)$ of a full exceptional collection of $D^b(X)$, up to the braid group action and signs \cite{Dubrovin1999}. Galkin, Golyshev, and Iritani refined this into Gamma conjecture~II, which matches the asymptotic bases of horizontal sections with the $\widehat\Gamma$-classes of the exceptional objects \cite{Galkin} (compare also \cite{Sanda2020}). Consequently, the upper-triangular Gram matrix $B$ of~\eqref{eq:sod-linear-serre} appears on the A-side as a Stokes matrix and on the B-side as the intersection matrix of vanishing cycles; we check this for $\mathbb P^1$ in Section~\ref{sec:lg-mirror-prototypes}.

\section{The B-model \texorpdfstring{$F$}{F}-bundle}
\label{sec:sod-b-model-fbundle}

We now attach to a Landau--Ginzburg model a formal $F$-bundle, which becomes a complex-analytic $F$-bundle under the analytic-realization hypothesis~(B3) below, and which plays the role of the A-model $F$-bundle under mirror symmetry. We first work locally near the critical locus, without assuming that $Y$ is affine or that critical points are isolated. We then specialize to isolated critical points, where Jacobian algebras and Kodaira--Spencer maps make everything explicit.

\subsection{Polyvector fields and the deformation problem}

Let $Y$ be a complex manifold of dimension $n$, let $W\colon Y\to\mathbb C$ be holomorphic with compact critical locus $Z=\operatorname{Crit}(W)$, and choose an open neighborhood $U\subset Y$ of $Z$. The \emph{Dolbeault polyvector fields}
\begin{equation}\label{eq:sod-b-polyvector-dolbeault}
 \operatorname{PV}^{p,q}(U)
   :=A^{0,q}(U,\wedge^pT_U^{1,0}),\qquad
 \operatorname{PV}(U)=\bigoplus_{p,q}\operatorname{PV}^{p,q}(U),
\end{equation}
are graded by total degree $q-p$. They carry the operator $\bar\partial$ and the Schouten--Nijenhuis bracket $[\cdot,\cdot]_{\mathrm{Sch}}$, which raises the total degree $q-p$ by one and therefore makes the shift $\operatorname{PV}(U)[-1]$ (with the convention $V[k]^i=V^{i+k}$) a dg Lie algebra; since only the $\mathbb Z/2$-grading is used below, this agrees with $\operatorname{PV}(U)[1]$ modulo two. Contraction with $dW$ gives the Koszul operator
\begin{equation}\label{eq:sod-b-koszul-polyvectors}
 \iota_{dW}:\operatorname{PV}^{p,q}(U)
   \longrightarrow\operatorname{PV}^{p-1,q}(U),
\end{equation}
and since $W$ is holomorphic, $\bar\partial\iota_{dW}+\iota_{dW}\bar\partial=\iota_{\bar\partial dW}=0$. Hence
\begin{equation}\label{eq:sod-b-polyvector-koszul}
 \delta_W=\bar\partial+\iota_{dW},\qquad \delta_W^2=0.
\end{equation}
In the $2$-periodic curved deformation theory of $(U,W)$, the function $W$ is an even curvature element, and formal deformations $\gamma$ satisfy the twisted Maurer--Cartan equation
\begin{equation}\label{eq:sod-b-general-MC}
 \delta_W\gamma+\tfrac12[\gamma,\gamma]_{\mathrm{Sch}}=0
\end{equation}
modulo gauge equivalence. Different bidegrees play different roles: functions ($p=q=0$) deform the potential, Beltrami differentials ($p=q=1$) deform the complex structure, and higher polyvectors give noncommutative deformations. For a geometric deformation consisting of a Beltrami differential $\varphi\in A^{0,1}(U,T^{1,0}_U)$ and a perturbed function $\widetilde W=W+h$, equation~\eqref{eq:sod-b-general-MC} reduces to
\begin{equation}\label{eq:sod-b-MC-complex}
 \bar\partial\varphi+\tfrac12[\varphi,\varphi]=0,
\end{equation}
\begin{equation}\label{eq:sod-b-MC-potential}
 (\bar\partial+\varphi\cdot\partial)\widetilde W=0,
\end{equation}
whose linearization $\bar\partial\varphi=0$, $\bar\partial h+\varphi(W)=0$ couples deformations of $W$ to deformations of the complex structure. Since $\iota_{dW}$ is exact away from $Z$ (the Koszul complex of a nowhere-vanishing $1$-form is acyclic), the cohomology of $(\operatorname{PV}(U),\delta_W)$ is supported on $Z$ and does not change when $U$ is shrunk around $Z$; it models the Hochschild cohomology of the matrix-factorization category completed along $Z$.

\begin{remark}
Notice that compact critical support makes the formal deformation problem~\eqref{eq:sod-b-general-MC} finite-dimensional. However, only its geometric part, namely families of holomorphic pairs $(Y_s,W_s)$, produces moving critical values, Lefschetz thimbles, and Stokes matrices, whereas higher-polyvector directions deform the B-model into curved dg categories, where the analogous structures must be formulated through cyclic homology (Section~\ref{ss:sod-b-categorical}).
\end{remark}

\subsection{The twisted de Rham complex and the Gauss--Manin connection}
\label{ss:sod-b-twisted-dR}

The fiber of the B-model $F$-bundle is the hypercohomology of the \emph{twisted de Rham complex}
\begin{equation}\label{eq:sod-b-twisted-differential}
 \bigl(\Omega_U^\bullet[[u]],D_{W,u}\bigr),\qquad
 D_{W,u}=u\,d-dW\wedge(-).
\end{equation}
Since $d\bigl(e^{-W/u}\omega\bigr)=u^{-1}e^{-W/u}D_{W,u}\omega$, a $D_{W,u}$-closed form $\omega$ corresponds to the closed form $e^{-W/u}\omega$ after inverting $u$, so that~\eqref{eq:sod-b-twisted-differential} is a $u$-adic lattice in the de Rham cohomology of the exponentially twisted connection $d-u^{-1}dW$. This is the convention of Yu and Zhang \cite[Definition~7.6]{YuZhang2024TopologicalLaplace}, and, as Example~\ref{ex:lg-pn} and Remark~\ref{rem:b-normalization} show, it is the convention compatible both with the A-model connection of Section~\ref{sec:a-model} and with the identification of eigenvalues with critical values. Other references use $u\,d+dW\wedge$, which amounts to replacing $W$ by $-W$, or $u$ by $-u$.

\ 

Over a neighborhood of a positive-dimensional critical locus, or on a non-affine $U$, several hypercohomology degrees can contribute, and the B-model fiber $\mathcal H_B$ is assembled from all of them as a $\mathbb Z/2$-graded module. When $K_U$ is trivialized by a holomorphic volume form $\Omega$, contraction $\alpha\mapsto\alpha\lrcorner\Omega$ identifies $\wedge^pT_U\cong\Omega^{n-p}_U$ and, up to the standard Koszul signs, transforms $dW\wedge$ into $\iota_{dW}$ and $d$ into the divergence operator $\partial_\Omega$. Hence~\eqref{eq:sod-b-twisted-differential} becomes $\bar\partial-\iota_{dW}+u\,\partial_\Omega$ on $\operatorname{PV}(U)[[u]]$, whose reduction modulo $u$ is the deformation differential~\eqref{eq:sod-b-polyvector-koszul} (with $W$ replaced by $-W$). On a log Calabi--Yau compactification, one uses logarithmic forms along $D$ instead \cite{KKPLandauGinzburgBTT2017}.

For a family of potentials $W_s$ on a fixed complex manifold, the Gauss--Manin connection on the relative twisted cohomology with $u$ inverted is obtained by differentiating $e^{-W_s/u}\omega$:
\begin{equation}\label{eq:sod-b-connection}
 \nabla^B_\xi[\omega]
    =\Bigl[\xi(\omega)-\frac{\xi(W_s)}u\,\omega\Bigr],
 \qquad
 \nabla^B_{\partial_u}[\omega]
    =\Bigl[\partial_u\omega+\frac{W_s}{u^2}\,\omega\Bigr],
\end{equation}
for vector fields $\xi$ on the parameter space. Writing $D=u\,d-dW\wedge$, $D_\xi=\xi-\xi(W)/u$, and $D_u=\partial_u+W/u^2$, and using $[W,u\,d]=-u\,dW\wedge$ and $[\xi(W),u\,d]=-u\,d\xi(W)\wedge$, one checks that
\[
 [D_u,D]=d-u^{-1}dW\wedge=u^{-1}D,\qquad [D_\xi,D]=-d\xi(W)\wedge+d\xi(W)\wedge=0,
\]
and $[D_\xi,D_\zeta]=[D_\xi,D_u]=0$ for commuting parameter fields. Hence $\nabla^B$ is well defined on cohomology and flat; moreover, the rescaled operators $u\nabla^B_\xi$ and $u^2\nabla^B_{\partial_u}$ preserve the $u$-adic lattice whenever it satisfies base change. When the complex structure varies as well, $\nabla^B$ is defined intrinsically on relative hypercohomology and is given by~\eqref{eq:sod-b-connection} in local trivializations.

\begin{definition}\label{def:sod-b-brieskorn}
For a family $W/S$ satisfying the critical-support, finiteness, and base-change hypotheses below, its \emph{B-model Brieskorn module} is the relative hypercohomology of $(\Omega^\bullet[[u]],D_{W,u})$, or of its completed or logarithmic version. It is a \emph{Brieskorn lattice} when it is locally free of finite rank over $\mathcal O_S[[u]]$ and compatible with reduction modulo $u$. For isolated critical points, only the top degree $n$ contributes (shifted to degree zero), and on a single fiber
\begin{equation}\label{eq:sod-b-brieskorn}
 \mathcal H_B=\mathbb H^n\bigl(U,
     (\Omega_U^\bullet[[u]],u\,d-dW\wedge)\bigr).
\end{equation}
In a family $f\colon\mathcal Y\to S$, it is $\mathbb R^n f_*(\Omega^\bullet_{\mathcal Y/S}[[u]],u\,d-dW\wedge)$.
\end{definition}

The basic finiteness statement holds on a single K\"ahler manifold, without any assumption at infinity:

\begin{theorem}[{Mochizuki \cite[Theorem~1.6 and Corollary~3.10]{Mochizuki2025TwistedDegeneration}}]
\label{thm:lg-degeneration}
Let $Y$ be a K\"ahler manifold and $W\colon Y\to\mathbb C$ a holomorphic function with compact critical locus. The spectral sequence of the $u$-adic filtration on the twisted de Rham complex $(\Omega_Y^\bullet[[u]],u\,d\mp dW\wedge)$ degenerates at $E_1$. Consequently, for each $j$,
\[
\mathbb H^j\bigl(Y,(\Omega_Y^\bullet[[u]],u\,d\mp dW\wedge)\bigr)
\]
is a free $\mathbb C[[u]]$-module of finite rank, whose reduction modulo $u$ is $\mathbb H^j(Y,(\Omega_Y^\bullet,dW\wedge))$.
\end{theorem}

Theorem~\ref{thm:lg-degeneration} extends the Barannikov--Kontsevich theorem \cite{BarannikovKontsevich1998} (for algebraic $Y$ and $W$) to arbitrary K\"ahler Landau--Ginzburg models with compact critical locus, and it is the commutative counterpart of the freeness of $HC^-_\bullet$ given by Kaledin's theorem in Chapter~\ref{chap:sod} (the two signs being exchanged by $W\mapsto-W$). For families and for convergent global periods, however, one needs more:
\begin{enumerate}
\item[(B1)] a tame compactification, or a local critical-support model, whose twisted cohomology has finite rank;
\item[(B2)] local freeness of the relative Brieskorn module, together with $u$-adic degeneration and base change, so that its reduction modulo $u$ computes the relative Koszul cohomology; and
\item[(B3)] for analytic continuation, thimbles, Stokes matrices, and oscillatory integrals, a convergent analytic realization with control at infinity.
\end{enumerate}
These conditions hold for cohomologically tame Laurent polynomials by work of Douai and Sabbah \cite{SODDouaiSabbah2003}, for noncompact Calabi--Yau pairs under analytic growth bounds by $L^2$-Hodge theory \cite{SODLiWen2022}, and for log Calabi--Yau compactifications by the deformation theory of Katzarkov, Kontsevich, and Pantev \cite{KKPLandauGinzburgBTT2017}.

\begin{definition}\label{def:sod-b-model-fbundle}
Assume (B1)--(B2), and suppose that the total Brieskorn lattice (graded modulo two by cohomological parity) is a locally free $\mathcal O_S[[u]]$-module on which $\nabla^B$ has the pole behavior of Definition~\ref{def:f-bundles}. Then
\begin{equation}\label{eq:sod-b-fbundle-definition}
 \mathcal F_B(W/S)=(\mathcal H_B,\nabla^B)/S
\end{equation}
is called the \emph{formal B-model $F$-bundle}; it is an $F$-bundle over the formal $u$-disk, in the sense of the remark following Definition~\ref{def:f-bundles}. If, in addition, (B3) holds, in the sense that $\mathcal F_B(W/S)$ is the $u$-adic completion of a locally free analytic bundle on $S\times\mathbb D_u$, with $\mathbb D_u$ a complex disk, carrying a meromorphic connection with the same pole behavior, we call this realization the (analytic) \emph{B-model $F$-bundle}; it is an $F$-bundle over the Archimedean field $\mathbb C$ in the sense of Definition~\ref{def:f-bundles}, and analytic statements about it (sectors, Stokes data, periods) refer to this realization. Promoting it to a Frobenius manifold requires, in addition, a pairing (K.~Saito's higher residue pairing) and a primitive form, in the sense of Saito, Hertling, and Li--Li--Saito \cite{SaitoPrimitiveForms1983,Hertling2002,LiLiSaitoPrimitiveFormsPolyvectors2013} (compare polyvector formality \cite{KontsevichFormality1997} in the curved deformation setting).
\end{definition}

\begin{remark}\label{rem:b-normalization}
In the convention~\eqref{eq:sod-b-twisted-differential}, we have $\nabla^B_{\partial_u}=\partial_u+W/u^2$, so that the leading endomorphism $(u^2\nabla^B_{\partial_u})|_{u=0}$ is multiplication by $+[W]$; this is the endomorphism matched with the A-model Euler endomorphism $\boldsymbol\kappa_b$, so that eigenvalues correspond to critical values. Notice that the oscillatory periods $\int_\Gamma e^{-W/u}\omega$ of Section~\ref{ss:sod-b-oscillatory} are horizontal sections of the \emph{dual} connection and behave like $e^{-W(p)/u}$, whereas horizontal sections of $\nabla^B$ behave like $e^{+W(p)/u}$.

For an isolated critical point in dimension $n$, the \emph{centered} convention is
\[
 \nabla^{B,\mathrm{cen}}_{\partial_u}
 =\nabla^B_{\partial_u}-\frac{n}{2u}\operatorname{Id}.
\]
To see why, take $W=c+\tfrac12\sum_{i=1}^n z_i^2$ and $\eta_i=(-1)^{i-1}z_i\,dz_1\wedge\cdots\wedge\widehat{dz_i}\wedge\cdots\wedge dz_n$. Then $D_{W,u}\eta_i=(u-z_i^2)\,dz$ with $dz=dz_1\wedge\cdots\wedge dz_n$, so $[z_i^2\,dz]=u[dz]$ in cohomology and
\[
 \nabla^B_{\partial_u}[dz]=\Bigl(\frac{c}{u^2}+\frac{n}{2u}\Bigr)[dz].
\]
Hence the horizontal section is $e^{c/u}u^{-n/2}$, which has order $-n/2$ once the exponential is removed, and centering makes this order zero, as for a simple eigenvalue of the A-model (Remark~\ref{rem:simple-exponent-zero} in Chapter~\ref{chap:spectra}). Notice that centering is a change of normalization, and not an invertible holomorphic gauge transformation preserving the lattice; in odd dimension, it moreover requires a half-integral rank-one twist. All exponent comparisons below use the centered convention, which is summarized in Table~\ref{tab:ab-normalization}.
\end{remark}

\begin{table}[ht]
\centering
\footnotesize
\begin{tabularx}{\textwidth}{@{}>{\raggedright\arraybackslash}p{3.2cm}>{\raggedright\arraybackslash}X>{\raggedright\arraybackslash}X>{\raggedright\arraybackslash}X@{}}
\toprule
\textbf{Datum} & \textbf{A-model (over $\mathbf k$ or $\mathbb C$)} & \textbf{Raw B-model (over $\mathbb C$)} & \textbf{Centered B-model ($n=\dim Y$)} \\
\midrule
Twisted differential & \textemdash & $u\,d - dW\wedge$ & $u\,d - dW\wedge$ \\
$u$-connection $\nabla_{\partial_u}$ & $\partial_u + u^{-2}(\mathsf{Eu}\star) + u^{-1}\mathsf{Gr}$ & $\partial_u + u^{-2}W$ & $\partial_u + u^{-2}W - \tfrac{n}{2u}\operatorname{Id}$ \\
Parameter connection $\nabla_\xi$ & $\partial_\xi - u^{-1}(\xi\star)$ & $\partial_\xi - u^{-1}\xi(W)$ & $\partial_\xi - u^{-1}\xi(W)$ \\
Leading endomorphism & $\boldsymbol\kappa_b = (\mathsf{Eu}_b\star_b\cdot)$ & $[W]\cdot(-)$ & $[W]\cdot(-)$ \\
Horizontal-section exponential & $e^{\lambda/u}$ ($\lambda\in\operatorname{spec}\boldsymbol\kappa_b$) & $e^{W(p)/u}$ & $e^{W(p)/u}$ \\
Dual oscillatory period & \textemdash & $\int_\Gamma e^{-W/u}\omega$ & $\int_\Gamma e^{-W/u}\omega$ (rescaled by $u^{-n/2}$) \\
Simple / Morse exponent & $0$ & $-n/2$ & $0$ \\
\bottomrule
\end{tabularx}
\caption{A-model, raw B-model, and centered B-model conventions. The A-model is the one of Section~\ref{sec:a-model}. Under Dubrovin's variable $z=-u$ it becomes $\nabla_{z\partial_z}=z\partial_z-z^{-1}(\mathsf{Eu}\star)+\mathsf{Gr}$.}
\label{tab:ab-normalization}
\end{table}

\subsection{What the critical scheme contributes}
\label{ss:sod-b-MC}

Under~(B2), reducing modulo $u$ gives
\begin{equation}\label{eq:sod-b-polyvector-central}
 \mathcal H_B/u\mathcal H_B
 \simeq\mathbb H^\bullet\bigl(U,
       (\Omega_U^\bullet,dW\wedge)\bigr),
\end{equation}
with the understood degree shift, and the right-hand side is supported on $Z$. When $Z$ has positive dimension, Koszul cohomology in several degrees survives alongside the Jacobian ring; this is the B-model counterpart of the odd and multi-degree pieces of atoms.

When $Y$ is smooth affine and $Z$ is finite, the Koszul complex is exact outside the top degree. The Jacobian ideal and Jacobian algebra
\[
 J(W)=\langle\xi(W):\xi\in\Gamma(Y,T_Y)\rangle,
 \qquad
 \operatorname{Jac}(W)=\mathcal O(Y)/J(W),
\]
are then finite, $\operatorname{Jac}(W)=\bigoplus_{p\in Z}\operatorname{Jac}_p(W)$ splits into the local Jacobian algebras of Definition~\ref{def:lg-model}, and a nowhere-vanishing top form $\Omega$ identifies the central fiber~\eqref{eq:sod-b-polyvector-central} with $\operatorname{Jac}(W)\cdot[\Omega]$.

\begin{lemma}\label{lem:sod-b-infinitesimal-gauge}
In this isolated affine case, first-order deformations of $W$ on the fixed variety $Y$, modulo infinitesimal coordinate changes, are classified by $\operatorname{Jac}(W)$. More precisely, for $\varepsilon^2=0$ and $\xi\in\Gamma(Y,T_Y)$, the infinitesimal automorphism $a\mapsto a+\varepsilon\xi(a)$ sends $W+\varepsilon h$ to $W+\varepsilon(h+\xi(W))$.
\end{lemma}
\begin{proof}
Expanding to first order in $\varepsilon$ gives the displayed transformation. Quotienting the space of perturbations $h$ by the image of $\xi\mapsto\xi(W)$ gives $\operatorname{Jac}(W)$.
\end{proof}

For a formal unfolding of an isolated critical scheme, choose functions $f_0,\ldots,f_{N-1}$ on $Y$ and set
\begin{equation}\label{eq:sod-b-unfolding}
 W_{\boldsymbol y}=W_0+\sum_{a=0}^{N-1}y_af_a,
 \qquad S=\operatorname{Spf}\mathbb C[[y_0,\ldots,y_{N-1}]].
\end{equation}
Its \emph{Kodaira--Spencer map} is
\begin{equation}\label{eq:sod-b-KS-origin}
 \operatorname{KS}_{\boldsymbol y}:T_{S,\boldsymbol y}\longrightarrow\operatorname{Jac}(W_{\boldsymbol y}),
 \qquad \xi\longmapsto[\xi(W_{\boldsymbol y})],
\end{equation}
so that $\operatorname{KS}_0(\partial_{y_a})=[f_a]$. Choosing the $f_a$ to form a basis of $\operatorname{Jac}(W_0)$ gives a miniversal family for this restricted deformation problem, while convergence and control at infinity are separate questions. Notice that the constant function $1$ is an essential direction once critical \emph{values} are part of the deformation: adding a constant does not move the critical points, but it shifts all critical values and multiplies all periods by a common exponential factor. It is the B-model counterpart of the coordinate $t_0$ dual to $\mathbf 1$ in Definition~\ref{def:A-manifold}.

\begin{lemma}\label{lem:sod-b-central}
Let $Y$ be smooth affine with finite critical scheme and a nowhere-vanishing top form $\Omega$, and assume (B1)--(B2) for a formal unfolding. Then
\[
 \mathcal H_B/u\mathcal H_B
   \cong \operatorname{Jac}(W_{\boldsymbol y})\cdot[\Omega].
\]
\end{lemma}
\begin{proof}
At $u=0$ the twisted differential is $-dW_{\boldsymbol y}\wedge$. The top Koszul cohomology is the quotient of top forms by $dW_{\boldsymbol y}\wedge\Omega^{n-1}$, and contraction with $\Omega$ identifies this submodule with the Jacobian ideal times $\Omega$. The comparison with the central fiber of the Brieskorn lattice is the base-change assumption (B2).
\end{proof}

\subsection{Maximality and the Kodaira--Spencer map}
\label{ss:sod-b-maximal}

Under the hypotheses of Lemma~\ref{lem:sod-b-central}, the residues of~\eqref{eq:sod-b-connection} are multiplication operators in the relative Jacobian algebra:
\begin{equation}\label{eq:sod-b-residues}
 \mu^B_{\boldsymbol y}(\xi)
   :=(u\nabla^B_\xi)|_{u=0}=-[\xi(W_{\boldsymbol y})]\cdot(-),
 \qquad
 K_{\boldsymbol y}:=(u^2\nabla^B_{\partial_u})|_{u=0}
   =[W_{\boldsymbol y}]\cdot(-).
\end{equation}
These are the exact counterparts of the A-model operators $\mu_b(\xi)=-(\xi\star_b\cdot)$ and $\boldsymbol\kappa_b=(\mathsf{Eu}_b\star_b\cdot)$ of Section~\ref{sec:a-model}. Recall that the $F$-bundle is maximal when an even cyclic vector identifies the tangent space of the deformation base with the central fiber; as we now show, the class $[\Omega]$ is such a vector exactly when the Kodaira--Spencer map is an isomorphism.

\begin{remark}\label{def:sod-b-maximal-meaning}
Notice that maximality is a property of a \emph{chosen} deformation family, and not of the central fiber alone: a finite-rank Brieskorn lattice does not guarantee that a given family has enough parameters to span $\operatorname{Jac}(W_0)$. For instance, Example~\ref{ex:lg-p1} shows that the one-parameter mirror family of $\mathbb P^1$ is not maximal, while its two-parameter unfolding is.
\end{remark}

\begin{proposition}\label{prop:sod-b-maximal}
In the setting of Lemma~\ref{lem:sod-b-central}, the B-model $F$-bundle is maximal at $\boldsymbol y$ if and only if $\operatorname{KS}_{\boldsymbol y}$ is an isomorphism, in which case $[\Omega]$ is a cyclic vector. If $\operatorname{KS}_0$ is an isomorphism, then $\operatorname{KS}_{\boldsymbol y}$ is an isomorphism throughout the formal neighborhood.
\end{proposition}
\begin{proof}
By~\eqref{eq:sod-b-residues}, the evaluation map at the cyclic candidate $[a\Omega]$ is $\xi\mapsto-a\,[\xi(W_{\boldsymbol y})]\,[\Omega]$. For $a=1$ it is, up to sign, the Kodaira--Spencer map followed by the isomorphism $\operatorname{Jac}\cong\operatorname{Jac}\cdot[\Omega]$. Conversely, if $[a\Omega]$ is cyclic, then $\xi\mapsto a[\xi(W_{\boldsymbol y})]$ is an isomorphism, so multiplication by $a$ is surjective, hence bijective, on the finite-dimensional algebra $\operatorname{Jac}(W_{\boldsymbol y})$, and $\operatorname{KS}_{\boldsymbol y}$ is an isomorphism. Finally, the last assertion holds because a matrix over $\mathbb C[[\boldsymbol y]]$ with invertible constant term is invertible.
\end{proof}

\begin{corollary}\label{cor:sod-b-product-euler}
If the Kodaira--Spencer map is an isomorphism, set $\Theta^B_{\boldsymbol y}:=-\operatorname{KS}_{\boldsymbol y}$. The intrinsic product $\circ$, unit $e$, and Euler field $\mathsf{Eu}^F$ of the maximal $F$-bundle (Section~\ref{sec:f-bundles}) satisfy
\begin{equation}\label{eq:sod-b-tangent-product}
 \Theta^B(\xi\circ\zeta)
   =\Theta^B(\xi)\,\Theta^B(\zeta),\qquad \Theta^B(e)=1,
\end{equation}
\begin{equation}\label{eq:sod-b-euler}
 \Theta^B(\mathsf{Eu}^F)=[W_{\boldsymbol y}].
\end{equation}
Equivalently, $\operatorname{KS}(\xi\circ\zeta)=-\operatorname{KS}(\xi)\operatorname{KS}(\zeta)$, $\operatorname{KS}(e)=-1$, and $\operatorname{KS}(\mathsf{Eu}^F)=-[W_{\boldsymbol y}]$. These are exactly the A-model identities $\xi\circ_b\zeta=-\xi\star_b\zeta$, $e=-\mathbf 1$, and $\mathsf{Eu}^F=-\mathsf{Eu}$ of Section~\ref{sec:a-model}, with $\Theta^B$ in the role of $\Theta_b(\xi)=-\xi$. In particular, the Frobenius-type structure induced on $T_S$ through $\operatorname{KS}$ is the Jacobian ring with Euler element $[W_{\boldsymbol y}]$, the B-model counterpart of $(QH^\ast(X),\star,\mathsf{Eu})$.
\end{corollary}
\begin{proof}
Use $[\Omega]$ as cyclic vector. By~\eqref{eq:sod-b-residues}, $\mu^B(\xi\circ\zeta)[\Omega]=\mu^B(\xi)\mu^B(\zeta)[\Omega]$ reads $-[(\xi\circ\zeta)(W)]=[\xi(W)][\zeta(W)]$, which is~\eqref{eq:sod-b-tangent-product}. The unit is characterized by $\mu^B(e)=\operatorname{id}$, that is $-[e(W)]=1$. The Euler field is characterized by $\mu^B(\mathsf{Eu}^F)[\Omega]=K[\Omega]$, that is $-[\mathsf{Eu}^F(W)]=[W]$.
\end{proof}

Recall that a Frobenius metric requires, in addition, K.~Saito's higher residue pairing and a primitive form. In the non-isolated setting, the tangent space and the central fiber are no longer identified with a Jacobian algebra, and maximality and primitive forms must then be formulated for the full $\mathbb Z/2$-graded Gauss--Manin system or its cyclic counterpart.

\subsection{Critical values and the spectral decomposition}
\label{ss:sod-b-critical-spectrum}

For finite isolated critical schemes, the leading endomorphism $K_{\boldsymbol y}=[W_{\boldsymbol y}]\cdot(-)$ has a geometric spectrum. Indeed, the Artinian algebra $\operatorname{Jac}(W_{\boldsymbol y})$ splits into local factors $\operatorname{Jac}_p$ at the critical points $p$, of dimensions $\mu_p$, and on $\operatorname{Jac}_p$ the function $W_{\boldsymbol y}-W_{\boldsymbol y}(p)$ lies in the maximal ideal and hence acts nilpotently. Therefore
\begin{equation}\label{eq:sod-b-critical-characteristic}
 \det(\lambda\operatorname{id}-K_{\boldsymbol y})  =\prod_{p\in\operatorname{Crit}(W_{\boldsymbol y})}
    \bigl(\lambda-W_{\boldsymbol y}(p)\bigr)^{\mu_p},
\end{equation}
and the generalized eigenspace of $K_{\boldsymbol y}$ for an eigenvalue $c$ is the product of the local Jacobian algebras at the critical points with critical value $c$. This is the B-model form of Lemma~\ref{lem:eigenspace-algebra}, according to which generalized eigenspaces of $\boldsymbol\kappa_b$ are unital ideals of the quantum product. Under mirror symmetry, we therefore obtain the following dictionary:
\begin{itemize}
  \item a simple eigenvalue of $\boldsymbol\kappa_b$, which gives a rank-one atom, corresponds to a Morse critical point with a unique critical value;
  \item the rank of an eigenvalue cluster is the total Milnor number over the corresponding critical value; and
  \item the local Jacobian algebra $\operatorname{Jac}_p$ at a degenerate critical point is non-reduced, the B-model picture of a generalized eigenspace that is a non-semisimple algebra; the Jordan structure of $K_{\boldsymbol y}$ on $\operatorname{Jac}_p$ is that of multiplication by the nilpotent element $W_{\boldsymbol y}-W_{\boldsymbol y}(p)$, which may vanish (for $W=z^3$, $\operatorname{Jac}_0=\mathbb C[z]/(z^2)$ is not semisimple, but $[W]=0$ there), so degeneracy of $p$ does not by itself force a nontrivial Jordan block.
\end{itemize}
In the non-isolated case, $W$ acts on the full critical-support hypercohomology~\eqref{eq:sod-b-polyvector-central}, and its generalized eigenspaces replace the local algebras; separating eigenvalues in an analytic unfolding then gives the B-model counterpart of the $F$-bundle decompositions of Section~\ref{sec:f-bundles}.

\subsection{Oscillatory integrals, lattices, and asymptotics}
\label{ss:sod-b-oscillatory}

Suppose now that the compactification, or the symplectic geometry, supplies rapid-decay cycles that pair perfectly with the twisted de Rham system. For a relative middle-dimensional cycle $\Gamma$ on which $\operatorname{Re}(W/u)\to+\infty$ at infinity, the \emph{oscillatory period} is
\begin{equation}\label{eq:sod-b-period}
 I_{\Gamma,u}([\omega])
   =\int_\Gamma e^{-W/u}\,\omega.
\end{equation}
It vanishes on $D_{W,u}$-exact forms, and differentiating under the integral sign gives $\partial_uI_{\Gamma,u}([\omega])=I_{\Gamma,u}(\nabla^B_{\partial_u}[\omega])$, so that $I_{\Gamma,u}$ is a horizontal section of the dual connection. For the Lefschetz thimble $\Gamma_p$ of a Morse critical point $p$, the method of steepest descent gives
\[
 I_{\Gamma_p,u}([\Omega])\sim
 e^{-W(p)/u}\,(2\pi u)^{n/2}\bigl(a_0+a_1u+a_2u^2+\cdots\bigr),\qquad a_0=\frac{(\Omega/dz)(p)}{\sqrt{\det\operatorname{Hess}_p(W)}},
\]
in holomorphic coordinates $z$ at $p$ and for a suitable branch of the square root. Degenerate critical points produce, instead, regular-singular factors with fractional powers of $u$ and powers of $\log u$, governed by the local monodromy; under the usual geometric-origin hypotheses this monodromy is quasi-unipotent, and the exponents of the expansions are governed by the Steenbrink spectrum of Chapter~\ref{chap:spectra} \cite{Malgrange1974Asymptotic}.

Modulo torsion, the relative homology of Lefschetz thimbles is a finite-rank integral Betti lattice, paired with the de Rham realization and its Stokes filtration. On the A-side, the matching integral structure is Iritani's \emph{$\widehat\Gamma$-integral structure} \cite{Iritani2009Gamma}. Writing $\widehat\Gamma_X=\prod_i\Gamma(1+\delta_i)$, where the $\delta_i$ are the Chern roots of $T_X$ and $\Gamma$ is Euler's Gamma function expanded at $1$, Iritani assigns to each class $E\in K^0(X)$ a horizontal section of the quantum connection, whose behavior at the regular singular point $u=\infty$ is prescribed, up to the standard factors $u^{-\mathsf{Gr}}u^{c_1(T_X)}$ and normalizations, by $\widehat\Gamma_X\cup(2\pi i)^{\deg/2}\operatorname{ch}(E)$ \cite{Iritani2009Gamma}. This replaces the Todd class of Hirzebruch--Riemann--Roch by the $\widehat\Gamma$-class, which is a square root of the Todd class in the following sense: if $\widehat\Gamma_X^\vee$ is obtained by negating the Chern roots, the identity $\Gamma(1+z)\Gamma(1-z)=\pi z/\sin(\pi z)$ gives $\widehat\Gamma_X\cup\widehat\Gamma_X^\vee=(2\pi i)^{\deg/2}\bigl(e^{-c_1(T_X)/2}\operatorname{td}(T_X)\bigr)$ \cite{Iritani2009Gamma,KatzarkovKontsevichPantev2008}. For toric Fano varieties, the mirror isomorphism matches this lattice with the lattice of thimbles \cite{Iritani2009Gamma} (see also \cite{Galkin-Iritani-Gamma-via-Mirror} for the Gamma conjectures via mirror symmetry), and, through the topological $K$-theory lattices $\Lambda_{\bar i}(X)$ of Section~\ref{ss:sod-topological-k}, the integral lattices of Chapter~\ref{chap:sod} thus acquire a Betti realization on the Landau--Ginzburg side. Moreover, along paths in the deformation base, Picard--Lefschetz monodromy and Hurwitz moves act on thimbles as mutations, while monodromy around $u=\infty$ corresponds to the Serre functor up to shift. Lifting periods to Bridgeland central charges, and extending the comparison from the small-quantum locus to the whole even A-model base, remain open problems.

\section{Mirror prototypes, cusps, and the categorical B-model}
\label{sec:lg-mirror-prototypes}

\subsection{The mirror of \texorpdfstring{$\mathbb P^1$}{P1}}

We now compute every structure introduced so far for the Hori--Vafa mirror of $\mathbb P^1$, namely the Koszul cohomology, the Brieskorn lattice, the Kodaira--Spencer map, the centered connection, the quantum differential equation, and the Stokes matrix. The computation also shows concretely which steps belong to which of the two worlds of Section~\ref{sec:lg-conventions}. Indeed, the first three steps are algebraic in $q$ and formal in $u$: they take place in modules over $\mathbb C[q^{\pm1}][[y_0,y_1]][[u]]$, and no analytic property of $u$ is used. Their outcome, the connection matrices, has entries in $\mathbb Q[t_0,Q][u^{\pm1}]$ and can therefore be read over $\mathbb C$, or over $\mathbf k$ at the points of the A-model base of $\mathbb P^1$; this is how it is compared with the A-model of Section~\ref{sec:a-model}. Only the last step, the Stokes matrix, uses that $u$ is a complex variable.

\begin{example}\label{ex:lg-p1}
Let
\[
 Y=\mathbb C^\times=\operatorname{Spec}\mathbb C[z,z^{-1}],\qquad
 W_0(z)=z+\frac qz\quad(q\in\mathbb C^\times),\qquad
 \Omega=\frac{dz}{z},
\]
the case $n=1$ of Example~\ref{ex:lg-pn}. The critical equation $z\partial_z W_0=z-q/z=0$ gives two Morse critical points $z_{\pm}=\pm\sqrt q$ with critical values $W_0(z_{\pm})=\pm2\sqrt q$. The Jacobian algebra
\begin{equation}\label{eq:sod-b-p1-jac}
 \operatorname{Jac}(W_0)
 =\mathbb C[z,z^{-1}]/(z-q/z)
 \cong\mathbb C[z]/(z^2-q)
\end{equation}
is two-dimensional with basis $([1],[z])$. It is also the degree-zero cohomology of the two-term polyvector Koszul complex $\mathbb C[z,z^{-1}]\,z\partial_z\xrightarrow{\ \xi\mapsto\xi(W_0)\ }\mathbb C[z,z^{-1}]$. Thus~\eqref{eq:sod-b-p1-jac} is at once the space of first-order deformations of $W_0$ modulo coordinate changes and the central fiber $\mathcal H_B/u\mathcal H_B$ of the Brieskorn lattice.

\emph{The two-parameter unfolding.} Over $A=\mathbb C[[y_0,y_1]]$, consider
\begin{equation}\label{eq:sod-b-p1-versal}
 W_{y_0,y_1}(z)=(1+y_1)z+\frac qz+y_0 .
\end{equation}
Since $z\partial_z W_{y_0,y_1}=(1+y_1)z-q/z$, the relative Jacobian algebra $\operatorname{Jac}(W_{y_0,y_1})=A[z,z^{-1}]/\bigl((1+y_1)z^2-q\bigr)$ is free of rank two over $A$ with basis $([1],[z])$. The Kodaira--Spencer map sends $\partial_{y_0}\mapsto[1]$ and $\partial_{y_1}\mapsto[z]$, so it is an isomorphism. Using $(1+y_1)z^2=q$ in $\operatorname{Jac}(W_{y_0,y_1})$,
\[
 W_{y_0,y_1}\cdot[1]=y_0[1]+2(1+y_1)[z],\qquad
 W_{y_0,y_1}\cdot[z]=2q[1]+y_0[z].
\]
The characteristic polynomial of $K=[W_{y_0,y_1}\cdot]$ is $(\lambda-y_0)^2-4q(1+y_1)$, with roots $\lambda=y_0\pm2\sqrt{q(1+y_1)}$, the deformed critical values, in accordance with~\eqref{eq:sod-b-critical-characteristic}.

\emph{The Brieskorn lattice is free of rank two.} Write relative $1$-forms as $f(z)\Omega$ with $f=\sum_k a_kz^k$. Since
\[
 D_{W,u}(z^k)
 =\bigl(u\,z\partial_z(z^k)-z\partial_z(W_{y_0,y_1})\,z^k\bigr)\Omega
 =\bigl(ku\,z^k-(1+y_1)z^{k+1}+q\,z^{k-1}\bigr)\Omega,
\]
cohomology satisfies the three-term relation
\begin{equation}\label{eq:lg-p1-recursion}
 (1+y_1)[z^{k+1}\Omega]=ku\,[z^k\Omega]+q\,[z^{k-1}\Omega]\qquad(k\in\mathbb Z).
\end{equation}
Since $1+y_1$ and $q$ are units, \eqref{eq:lg-p1-recursion} reduces every $[z^k\Omega]$ to an $A[[u]]$-combination of $[\Omega]$ and $[z\Omega]$, and these two classes are independent. Indeed, $\mathcal H_B$ has no $u$-torsion: if $D_{W,u}(f)=u\omega$, then reduction modulo $u$ gives $z\partial_zW\cdot(f\bmod u)=0$, and since $z\partial_zW$ is a non-zerodivisor in $A[z^{\pm1}]$, we get $f=ug$ with $D_{W,u}(g)=\omega$. Consequently, a relation $c_0[\Omega]+c_1[z\Omega]=0$ reduces modulo $u$ to a relation in the free module $\operatorname{Jac}(W_{y_0,y_1})$, forcing $u\mid c_0,c_1$, and $u$-adic separatedness gives $c_0=c_1=0$. By Proposition~\ref{prop:sod-b-maximal}, the family~\eqref{eq:sod-b-p1-versal} is therefore a maximal B-model $F$-bundle, whereas the slice $y_0=0$ is not maximal, although both critical points remain Morse.

\emph{The centered connection.} We take the frame $e_0:=[\Omega]$ and $e_1:=(1+y_1)[z\Omega]$ of $\mathcal H_B$. The cases $k=0,1$ of~\eqref{eq:lg-p1-recursion} give $q[z^{-1}\Omega]=e_1$ and $(1+y_1)[z^2\Omega]=q\,e_0+u[z\Omega]$. Hence $[W\Omega]=y_0e_0+2e_1$ and $[We_1]=2Q\,e_0+(y_0+u)\,e_1$, where $Q:=q(1+y_1)$. By~\eqref{eq:sod-b-connection} and Remark~\ref{rem:b-normalization} with $n=1$,
\[
 \nabla^{B,\mathrm{cen}}_{\partial_u} e_0 = \Bigl(\frac{y_0}{u^2}-\frac{1}{2u}\Bigr)e_0 + \frac{2}{u^2}\,e_1,
 \qquad
 \nabla^{B,\mathrm{cen}}_{\partial_u} e_1 = \frac{2Q}{u^2}\,e_0 + \Bigl(\frac{y_0}{u^2}+\frac{1}{2u}\Bigr)e_1 .
\]
In the parameter directions, $\nabla^B_{\partial_{y_0}}e_i=-u^{-1}e_i$. Moreover, $Q\partial_Q=(1+y_1)\partial_{y_1}$ at fixed $q$, and~\eqref{eq:lg-p1-recursion} gives
\[
 \nabla^B_{Q\partial_Q}e_0=-u^{-1}e_1,\qquad
 \nabla^B_{Q\partial_Q}e_1=(1+y_1)\Bigl([z\Omega]-\tfrac{1+y_1}{u}[z^2\Omega]\Bigr)=-u^{-1}Q\,e_0 .
\]
Setting $t_0:=y_0$ and identifying $(e_0,e_1)$ with the basis $(\mathbf 1,H)$ of $H^\ast(\mathbb P^1)$, we obtain in this frame $\nabla^{B,\mathrm{cen}}=d+(K/u^2+G/u)\,du-u^{-1}(\mathbf 1\star)\,dt_0-u^{-1}(H\star)\,\tfrac{dQ}{Q}$, with
\[
 K=\begin{pmatrix} t_0 & 2Q\\ 2 & t_0\end{pmatrix},\qquad G=\operatorname{diag}\bigl(-\tfrac12,\tfrac12\bigr),
\]
which is exactly the maximal A-model $F$-bundle connection of $\mathbb P^1$ from Section~\ref{sec:a-model} and Example~\ref{ex:P1-detailed}, where $\mathsf{Eu}=t_0\mathbf 1+2H$, $\mathbf 1\star H=H$, $H\star H=Q\,\mathbf 1$, and $\mathsf{Gr}=\operatorname{diag}(-\tfrac12,\tfrac12)$. Notice that this is an identity between connections with coefficients in $\mathbb Q[t_0,Q][u^{\pm1}]$, so that it holds over $\mathbb C$ and, after specializing $(t_0,Q)$ to a point of $B_{\mathbb P^1}(\mathbf k)$, over $\mathbf k$ as well. Notice also that the additive parameter $y_0$ of $W$ matches $+t_0$, as the convention~\eqref{eq:sod-b-twisted-differential} requires.

\emph{The quantum differential equation and the Stokes matrix.} From now on, $u$ is a complex variable and $q\in\mathbb C^\times$ is fixed. On the small slice $y_0=y_1=0$, the relation~\eqref{eq:lg-p1-recursion} gives $u\nabla^B_{q\partial_q}[\Omega]=-[z\Omega]$ and $u\nabla^B_{q\partial_q}[z\Omega]=-q[\Omega]$, hence $\bigl((u\nabla^B_{q\partial_q})^2-q\bigr)[\Omega]=0$, which is the modified Bessel equation, that is, the quantum differential equation $\bigl((u\,q\partial_q)^2-q\bigr)\psi=0$ of $\mathbb P^1$. Its exponential factors are $\pm2\sqrt q$, matching the eigenvalues of $c_1(T_{\mathbb P^1})\star_{\mathrm{small}}$, and this formal statement holds in both worlds. Along an admissible ray in the complex $u$-plane, which exists only over $\mathbb C$, its Stokes matrix is $\bigl(\begin{smallmatrix}1&\pm2\\0&1\end{smallmatrix}\bigr)$, where the entry $2$ is the intersection number of the two vanishing cycles of $W_0$ in the fiber; it therefore agrees with the Gram matrix $\bigl(\begin{smallmatrix}1&2\\0&1\end{smallmatrix}\bigr)$ of the Euler form of Beilinson's collection $\langle\mathcal O(-1),\mathcal O\rangle$ from Example~\ref{ex:sod-projective}, as predicted by Dubrovin's conjecture \cite{Dubrovin1999,Galkin}.
\end{example}

\subsection{Cusps, large-volume limits, and stability conditions}
\label{ss:sod-lg-cusps-stability}

In the Calabi--Yau setting, the mirror dictionary is cleanest near a large-volume boundary point, called a \emph{cusp} of the moduli space. To make sense of it, one specializes the Novikov variables to complex numbers, $q^\beta=\exp\bigl(2\pi i\langle B+i\omega,\beta\rangle\bigr)$, for a complexified K\"ahler class $B+i\omega$; this is legitimate only on the domain of convergence of the Gromov--Witten potential, and it is the complex analogue of the non-Archimedean tube $U_1$ (Table~\ref{tab:ab-worlds}). The large-volume limit $\omega\to\infty$ then sends $q^\beta\to0$ and matches a large-complex-structure degeneration on the mirror. Haiden, Katzarkov, Kontsevich, and Pandit \cite[\S\S3.1--3.2]{SODHaidenKatzarkovKontsevichPandit2026} describe this boundary geometry as a \emph{product of cusps}, and propose a theory of \emph{categorical K\"ahler geometry} refining Bridgeland stability \cite{Bridgeland2007} with Archimedean and non-Archimedean metric data.

Near a large-volume limit, central charges of B-branes are modeled by
\begin{equation}\label{eq:sod-large-volume-charge}
 Z_{B+i\omega}(E)
   =-\int_X e^{-(B+i\omega)}
      \operatorname{ch}(E)\sqrt{\operatorname{td}(T_X)},
\end{equation}
which on a projective K3 surface recovers twisted Gieseker stability in the large-volume limit \cite[\S14]{SODBridgeland2008K3}. Mirror symmetry interprets these central charges as periods of the holomorphic volume form over Lagrangian cycles, while loops around boundary divisors induce autoequivalences, such as line-bundle twists or spherical twists, which in general differ from the Serre shift. For Fano varieties, whose mirrors are Landau--Ginzburg models rather than compact Calabi--Yau varieties, this cusp geometry serves mainly as motivation. On the quantum-cohomological side, however, Zuliani constructs quasi-convergent paths in the stability manifold of $\mathbb P^n$, in the sense of Halpern-Leistner, whose central charges come from fundamental solutions of the quantum differential equation, and these paths induce semi-orthogonal decompositions of $D^b(\mathbb P^n)$ directly from small quantum cohomology \cite{Zuliani2026SODQuantum}.

\subsection{The broader categorical B-model}
\label{ss:sod-b-categorical}

The twisted de Rham construction of $\mathcal F_B(W/S)$ is the geometric prototype of the categorical B-model attached to a formal family of smooth proper dg (or curved $A_\infty$-) categories (Section~\ref{sec:category-category-deformations}). For a family of smooth proper categories over $S=\operatorname{Spf}A$, negative cyclic homology $HC^-_\bullet$ plays the role of the Brieskorn lattice over $A[[u]]$ (with $u$ a formal variable, as in Chapter~\ref{chap:sod}), while periodic cyclic homology $HP_\bullet$ plays the role of its localization after inverting $u$. Moreover, a Maurer--Cartan deformation induces the flat Getzler--Gauss--Manin connection on these cyclic theories, with a $u$-connection governed by noncommutative Hodge-to-de Rham degeneration \cite{KatzarkovKontsevichPantev2008,KontsevichLefschetz2008}. For $\operatorname{MF}(Y,W)$, the negative cyclic homology recovers, under suitable finiteness hypotheses, the twisted de Rham lattice of Section~\ref{ss:sod-b-twisted-dR}, while for $\operatorname{Perf}(X)$ it recovers the regular-singular lattice of Chapter~\ref{chap:sod}. Notice that the irregular A-model $F$-bundle is obtained only after the quantum deformation, which is why homological mirror symmetry must be combined with the closed-string mirror theorem in order to compare categorical decompositions with Hodge atoms.

This dictionary motivates the categorical lifting problem: to lift the spectral summands of an A-model $F$-bundle to admissible subcategories of a semi-orthogonal decomposition of $\operatorname{Perf}(X)$, with braid-group mutations governing their analytic continuation and Stokes gluing.

\section{From categorical pieces to Hodge atoms}
\label{sec:sod-atomic-conjecture}

We now compare two decompositions attached to a smooth projective variety $X$: on the one hand, an ordered semi-orthogonal decomposition of $\operatorname{Perf}(X)$, whose additive shadows split $HH_\bullet$, $HC^-_\bullet$, and $\Lambda_{\bar i}$ while forgetting the gluing; on the other hand, the generic spectral decomposition of the A-model $F$-bundle over $\mathcal U_X$, together with the intermediate spectral molecules of Section~\ref{sec:molecule-molecules}. Notice that the parity of $p-q$ in $HH_{p-q}(\operatorname{Perf}(X))$ equals the cohomological parity of $p+q$, so that any categorical lift of a Hodge atom must match its even and odd parts simultaneously; in particular, exceptional objects alone cannot account for odd cohomology. When $X$ admits a Landau--Ginzburg mirror $(Y,W)$ (with the caveats of Sections~\ref{ss:sod-lg-morse-bott} and~\ref{ss:sod-lg-cusps-stability}), homological mirror symmetry~\eqref{eq:sod-hms-fs} and the topological Laplace transform of Section~\ref{ss:sod-stokes-paths} relate the two decompositions through Gabrielov paths and Stokes filtrations.

Recall from Lemma~\ref{lem:nef-canonical} that every connected smooth projective variety with nef canonical divisor has a single coarse Hodge atom. For a connected Calabi--Yau variety ($K_X\cong\mathcal O_X$), $D^b(X)$ is also indecomposable by Proposition~\ref{prop:sod-cy-orthogonal}, but for a different reason, namely Serre duality. When $K_X$ is nef but nontrivial, however, the two notions diverge: both the Enriques surface of Section~\ref{ss:sod-calabi-yau-orthogonality} and the determinantal Barlow surface of Section~\ref{ss:sod-phantoms} have a single coarse Hodge atom, yet their derived categories admit nontrivial semi-orthogonal decompositions (without phantoms in the Enriques case, and with a phantom complement for the Barlow surface). Consequently, a categorical block realizing a single Hodge atom may still decompose as a triangulated category, and the lifting problem below asks for a semi-orthogonal decomposition compatible with the spectral projectors, and not for indecomposable atomic summands.

\begin{example}[The cubic threefold through the mirror]\label{ex:lg-cubic3-blocks}
Let $X\subset\mathbb P^4$ be a smooth cubic threefold. On the small-quantum locus, $\boldsymbol\kappa_b$ has the two simple eigenvalues $\pm6\sqrt{3q}$ and the eigenvalue $0$ with a $12$-dimensional generalized eigenspace, consisting of $2$ even and $10$ odd dimensions (see Example~\ref{ex:cubic-spectral-dimension} in Chapter~\ref{chap:spectra}). On the categorical side, $D^b(X)=\langle\operatorname{Ku}(X),\mathcal O_X,\mathcal O_X(1)\rangle$, where the two exceptional line bundles account for the two simple eigenvalues, while, by the HKR isomorphism and~\eqref{eq:sod-hh-additive}, $\dim HH_\bullet(\operatorname{Ku}(X))=2+5+5=12$ matches the zero eigenspace, including its odd part (Section~\ref{sec:categorical-dimension}). Moreover, by~\eqref{eq:lg-orlov-ku}, $\operatorname{Ku}(X)\simeq\operatorname{HMF}^{\mathrm{gr}}(f)$ for the cubic form $f$ defining $X$, and $\operatorname{Ku}(X)$ is fractional Calabi--Yau with $S^3\simeq[5]$ by~\eqref{eq:sod-hypersurface-serre}. The Laurent-polynomial mirror, however, needs more care. Consider the weak Landau--Ginzburg model in the sense of Przyjalkowski \cite{Przyjalkowski2007LG}
\[
 W_X=\frac{(x+y+1)^3}{xyz}+z\qquad\text{on }(\mathbb C^\times)^3 .
\]
Its constant-term series reproduces the regularized quantum period of $X$: the constant term of $W_X^{2d}$ is $(2d)!\,(3d)!/(d!)^5$ (that is, $12,540,33600,2425500$ for $d=1,\dots,4$), while those of odd powers vanish. A Gr\"obner basis computation shows, however, that $\operatorname{Jac}(W_X)$ on the torus is only two-dimensional, with two Morse critical points of critical values $\pm6\sqrt3$, which match the two simple eigenvalues at $q=1$, that is, the two exceptional objects. The eigenvalue $0$ has no critical point in the torus: $W_X$ is not cohomologically tame, and the zero block, both its even part and its $10$-dimensional odd part, is carried by a non-isolated fiber of a compactification of $\bigl((\mathbb C^\times)^3,W_X\bigr)$. This is a concrete instance of the role of the boundary emphasized in Section~\ref{sec:sod-gabrielov}. As we show in Chapter~\ref{chap:spectra}, the zero block carries the fractional growth dimension $5/3$, which equals the Serre dimension of $\operatorname{Ku}(X)$ (Section~\ref{sec:categorical-dimension}) and the width of the Steenbrink spectrum of the cubic cone singularity $f$, the Landau--Ginzburg model of $\operatorname{Ku}(X)$ in~\eqref{eq:lg-orlov-ku} (Example~\ref{ex:cubic-cone-spectrum}), and not the width of an isolated critical point of the mirror.
\end{example}

Following \cite[\S2.7]{cavenaghi2026atomsmeetsymbols}, we formulate the categorical comparison as a lifting problem, without requiring the atomic blocks to be indecomposable. Notice that a precise statement must also include a geometric or mirror-symmetric bridge between the A-model parameter space and a family of categories, since the quantum parameters $(q,t)$ of a fixed variety $X$ deform the quantum connection on $H^*(X)$ without deforming the dg category $\operatorname{Perf}(X)$; moreover, the comparison involves Stokes data, which exist only after passing to the complex side through Lemma~\ref{lem:lg-small-bridge}.

\begin{problem}\label{conj:sod-atoms}
Let $X$ be a smooth projective complex variety, and fix a generic point $b$ of its Hodge-fixed A-model base, $b\in\mathcal U_X$. Write $E_1,\ldots, E_N$ for the generalized eigenspaces of Euler multiplication $\boldsymbol\kappa_b$ at $b$. Determine geometric hypotheses under which there is a semi-orthogonal decomposition
\[
 \operatorname{Perf}(X)
   =\langle\mathcal P,\mathcal C_1,\ldots,\mathcal C_N\rangle
\]
with the following properties.
\begin{enumerate}
\item Under the Todd-twisted HKR comparison and scalar extension, $HH_\bullet(\mathcal C_i)$ realizes the Hochschild-graded space $(E_i)_{p-q=\bullet}$ for each $1\le i\le N$, and $HH_\bullet(\mathcal P)=0$.
\item On a complex realization (for instance at small-quantum points of a Fano variety, via Lemma~\ref{lem:lg-small-bridge}), the sectorial Stokes comparison along an admissible ray in the complex $u$-plane identifies the following two structures, compatibly with braid-group mutations under analytic continuation: the semi-orthogonal splitting $\Lambda_{\bar\bullet}(X)=\bigoplus_i\Lambda_{\bar\bullet}(\mathcal C_i)$ of topological $K$-theory with its upper-triangular Euler pairing, and the Stokes-filtered exponential decomposition of the quantum connection, via the $\widehat\Gamma$-integral structure when available. On monodromy-invariant spectral clusters, such as rational Hodge-type blocks, the induced categorical projection kernels should match the corresponding rational or integral cluster projectors.
\item Every nonzero component of the decomposition, including $\mathcal P$ if present, admits a Bridgeland stability condition.
\end{enumerate}
\end{problem}

Notice that Condition~(2) must be formulated through the Stokes comparison, rather than as a pointwise identity of idempotents on $H^*(X)$. Indeed, already for $X=\mathbb P^1$, the spectral idempotents of $c_1(T_{\mathbb P^1})\star_{\mathrm{small}}$ depend on $\sqrt q$ and are orthogonal for the Poincar\'e pairing, whereas the Fourier--Mukai projectors of $D^b(\mathbb P^1)=\langle\mathcal O(-1),\mathcal O\rangle$ are constant rational correspondences with upper-triangular Euler matrix $\bigl(\begin{smallmatrix}1&2\\0&1\end{smallmatrix}\bigr)$; Example~\ref{ex:lg-p1} shows how the Stokes matrix reconciles the two. More generally, one looks for compatible categorical blocks over spectrally separated molecules (Section~\ref{sec:molecule-molecules}), with nested clusters lifting to flags of admissible subcategories.

We conclude by emphasizing three features of Problem~\ref{conj:sod-atoms}:
\begin{itemize}
  \item Condition~(3) and Proposition~\ref{prop:sod-phantom-stability} exclude phantom and quasiphantom summands, which have finite Grothendieck group.
  \item When a connected component $\tilde{\mathcal U}_{X,\alpha}$ of the spectral cover has degree $m_\alpha>1$, monodromy permutes its sheets over $\mathcal U_X$, so globally the associated subcategories should be grouped into a single monodromy-invariant block. Likewise, when an eigenvalue has multiplicity greater than one, the nilpotent Jordan structure of $\boldsymbol\kappa_b$ (Section~\ref{subsec:evaluation-dictionary}) carries finer data than the graded dimensions of $HH_\bullet(\mathcal C_i)$. On the B-side this structure is the local Jacobian algebra of Section~\ref{ss:sod-b-critical-spectrum}.
  \item The Stokes-filtered lattice comparison in~(2) is much stronger than matching Hochschild dimensions, since it links the Fourier--Mukai correspondences~\eqref{eq:sod-k-kernel-action} directly to the irregular $F$-bundle.
\end{itemize}

Notice also that, in view of the cubic-fourfold results of Section~\ref{sec:sod-kuznetsov-2026}, an abstract equivalence $\operatorname{Ku}(X)\simeq D^b(S')$ determines only the stabilized Mukai lattice $\widetilde H(\operatorname{Ku}(X),\mathbb Z)$, whereas Condition~(2) of Problem~\ref{conj:sod-atoms} requires compatibility with the quantum connection and its integral projectors on $H^*(X)$, and in particular preserves the transcendental lattice $T_X\subset H^4(X,\mathbb Z)$.

\ 

With the B-model $F$-bundle, its Stokes data, and the categorical lifting problem now in place, we turn in Chapter~\ref{chap:spectra} to the finer numerical information carried by the exponents of the quantum connection, which detects fractional dimensions such as the number $5/3$ of Example~\ref{ex:lg-cubic3-blocks}.

\chapter[Spectral dimension]{Spectral dimension: quantum connections, singularities, and categories}
\label{chap:spectra}

Recall from Chapter~\ref{chap:atoms} that, by the non-rationality criterion of Katzarkov, Kontsevich, Pantev, and Yu \cite[Proposition~5.30]{katzarkovpantevyu}, every atom of a rational smooth projective $n$-fold already occurs on a smooth projective variety of dimension at most $n-2$. Katzarkov and Kontsevich asked whether this dimensional constraint can be detected by a single number attached to an atom. A natural candidate comes from Chapter~\ref{chap:sod}: for a smooth Fano complete intersection $Y$ of index $r_Y$ and maximal degree $d_{\max}$, the residual category of $D^b(Y)$ has upper Serre dimension
\[
 \sigma(Y)=\dim Y-\frac{2r_Y}{d_{\max}}
\]
(Section~\ref{sec:categorical-dimension}), and $\sigma(Y)>\dim Y-2$ holds exactly when $r_Y<d_{\max}$. The first basic question one would ask is then whether this inequality forces irrationality \cite{carazolli2026quantumconnectionapproachrationality,CaiHarderLee2026}.

\ 

In this final lecture, we explain how the A-model $F$-bundle of Chapter~\ref{chap:f-bundles} answers questions of this kind at two levels of precision. The first level consists of \emph{classes modulo $\mathbb Z$}, namely ranks and exponent classes (Definition~\ref{def:exponent-classes}) of the regularized factors of the $u$-connection; these do not depend on any choice of lattice, and they already prove irrationality in dimensions at most four \cite{carazolli2026quantumconnectionapproachrationality,CaiHarderLee2026}. The second level consists of \emph{actual rational numbers}, namely the growth orders of horizontal sections measured against the natural lattice $H^\ast(X,\mathbf k)[[u]]$, out of which we build the spectral dimension (Definition~\ref{def:dimension}); in all the examples we compute, it reproduces $\sigma(Y)$.

Notice that Sections~\ref{sec:quantum-differential-equation}--\ref{sec:spectral-dimension} work over the non-Archimedean field $\mathbf k$, since the A-model $F$-bundle lives over the Berkovich base $B_X$, so that only formal invariants at $u=0$ are available (Section~\ref{sec:lg-conventions}). Sections~\ref{sec:sing-background} and~\ref{sec:witten-complexes}, on the other hand, work over $\mathbb C$, where singularities, categories, and analysis provide independent sources of actual numbers; for Fano varieties, Lemma~\ref{lem:lg-small-bridge} identifies the formal data on both sides.

\subsection*{Organization of the chapter}
\begin{itemize}
  \item \textbf{Section~\ref{sec:quantum-differential-equation}} studies the formal disk connection at a point of $B_X$, defines exponent classes modulo $\mathbb Z$, and proves unramified exponential type at the small-quantum points of Fano varieties and on varieties with nef canonical class.
  \item \textbf{Section~\ref{sec:recent-spectral-results}} follows Carazolli, Cavenaghi, Katzarkov, Kontsevich, and Muniz Martins \cite{carazolli2026quantumconnectionapproachrationality}. We show that exponent classes of cyclic generic factors are birational invariants, classify them in dimension at most two, derive an irrationality criterion in dimensions at most four, and compute the cubic threefold, the Gushel--Mukai threefold, and the quartic fourfold.
  \item \textbf{Section~\ref{sec:cai-harder-lee}} compares this approach with the symplectic and formal-atom methods of Cai and of Cai, Harder, and Lee \cite{Cai2026QuarticSymplectic,Cai2026CubicSymplectic,CaiHarderLee2026}, which also work with classes modulo $\mathbb Z$.
  \item \textbf{Section~\ref{sec:spectral-dimension}} passes from classes to actual numbers. We define the spectral dimension, show that it equals $\sigma$ on all three examples, and explain what is lost and what must be controlled when one keeps track of a lattice.
  \item \textbf{Section~\ref{sec:sing-background}} computes the same numbers on the singularity side (Steenbrink spectra) and on the categorical side (Serre dimensions), and explains how the mirror comparison of Chapter~\ref{chap:lg-bmodel} relates them.
  \item \textbf{Section~\ref{sec:witten-complexes}} explains where actual numbers come from analytically, namely from oscillatory integrals and Witten's deformed complexes, which produce exponents with a built-in bound by the dimension.
  \item \textbf{Section~\ref{sec:stratification}} studies spectral dimensions in families and proves a conditional obstruction to rationality.
\end{itemize}

\section{The formal disk connection at a point}
\label{sec:quantum-differential-equation}

Let $X$ be a smooth projective complex variety of dimension $d$, and let $b\in B_X(\mathbf k)$ be a $\mathbf k$-rational point. Restricting the A-model $F$-bundle of Section~\ref{sec:a-model} to $\{b\}\times\mathbb D_u$ and completing at $u=0$, we obtain the free $\mathbf k[[u]]$-module
\[
 L_b:=H^\ast(X,\mathbf k)[[u]],
\]
the \emph{natural lattice}, together with the connection on $M_b:=L_b[u^{-1}]$
\begin{equation}\label{eq:qde}
\nabla_{\partial_u} = \partial_u + u^{-2}\boldsymbol\kappa_b + u^{-1}\mathsf{Gr},\qquad \boldsymbol\kappa_b=(\mathsf{Eu}_b\star_b\cdot),\quad \mathsf{Gr}|_{H^k}=\tfrac{k-d}{2}.
\end{equation}
Its horizontal sections satisfy the \emph{quantum differential equation}
\begin{equation}\label{eq:qde-cleared}
\bigl(u^{2}\partial_u + \boldsymbol\kappa_b + u\,\mathsf{Gr}\bigr)\psi(u)=0 .
\end{equation}
On the small-quantum locus we have $\mathsf{Eu}=c_1(T_X)$, so that $\boldsymbol\kappa_b=c_1(T_X)\star_b$. Let us stress why we complete at $u=0$, instead of working with the analytic germ: over the non-Archimedean field $\mathbf k$, the exponential $e^{\lambda/u}$ ($\lambda\neq0$) converges only on the annulus $|u|>|\lambda|$, and there are no sectors in which one could compare horizontal sections, so that the Stokes data of Section~\ref{ss:sod-stokes-paths} are not available. What remains are the formal invariants of $(M_b,\nabla)$ over $\mathbf k(\!(u)\!)$, together with the distinguished lattice $L_b$.

By Theorem~\ref{thm:pointwise-isomorphism}, the generalized eigenspace decomposition $H^\ast(X,\mathbf k)=\bigoplus_\lambda\mathcal V_{\lambda,b}$ of $\boldsymbol\kappa_b$ lifts uniquely to a decomposition $L_b=\bigoplus_\lambda L_{b,\lambda}$ into $\nabla_{u^2\partial_u}$-stable summands, hence to $M_b=\bigoplus_\lambda M_{b,\lambda}$ with $\operatorname{rk}M_{b,\lambda}=\dim\mathcal V_{\lambda,b}$. To see which exponential factors of Theorem~\ref{thm:turrittin-levelt} can occur in $M_{b,\lambda}$, we substitute a formal ansatz $\psi=e^{\phi(u)}u^s(v_0+v_1u+\cdots)$, $v_0\neq0$, into~\eqref{eq:qde-cleared}. The most singular terms give $(\boldsymbol\kappa_b+u^2\phi'(u))|_{u=0}v_0=0$, and if $\phi=\lambda/u+(\text{milder terms})$, then $u^2\phi'|_{u=0}=-\lambda$ and $(\boldsymbol\kappa_b-\lambda)v_0=0$. Hence the slope-one part of every exponential factor of $M_{b,\lambda}$ is $\lambda/u$, and after twisting by $\mathcal E^{-\lambda/u}$ the leading term becomes nilpotent and all remaining slopes are less than one. Consequently, $M_b$ is of unramified exponential type (Definition~\ref{def:exponential-type}) if and only if every twisted summand $\mathcal E^{-\lambda/u}\otimes M_{b,\lambda}$ is regular singular, and in that case $M_{b,\lambda}\cong\mathcal E^{\lambda/u}\otimes\mathcal R_{b,\lambda}$ with $\operatorname{rk}\mathcal R_{b,\lambda}$ equal to the algebraic multiplicity of $\lambda$ \cite[Corollary~3.4]{carazolli2026quantumconnectionapproachrationality}. Notice that this is automatic when $\boldsymbol\kappa_b$ has distinct eigenvalues, since every summand then has rank one, whereas in a non-semisimple block it is a genuine condition: the Bessel--Kloosterman connection of Section~\ref{sec:lg-conventions} has a nilpotent leading term and slopes $\tfrac12$.

Recall from Section~\ref{sec:ncHodge} that a lattice $L\subset\mathcal R$ is \emph{logarithmic} if $\nabla_{u\partial_u}L\subseteq L$ (the definition there is stated over $\mathbb C$, but it applies verbatim over $\mathbf k[[u]]$), in which case $\nabla_{u\partial_u}$ induces the residue on $L/uL$. A regular-singular connection has many logarithmic lattices, but their residue eigenvalues agree \emph{modulo $\mathbb Z$}, with multiplicities \cite[Lemma~3.1]{carazolli2026quantumconnectionapproachrationality}. Moreover, a horizontal section of a logarithmic frame with residue $\vartheta$ grows like $u^{-\vartheta}$, which motivates the sign in the following definition.

\begin{definition}\label{def:exponent-classes}
For a regular-singular connection $\mathcal R$ over $\mathbf k(\!(u)\!)$, its \emph{exponent classes} form the multiset
\[
 \overline{\mathrm{Exp}}(\mathcal R):=\bigl\{\!\bigl\{-\vartheta+\mathbb Z\ :\ \vartheta \text{ a residue eigenvalue of a logarithmic lattice}\bigr\}\!\bigr\}\subset\mathbf k/\mathbb Z,
\]
counted with algebraic multiplicity. We say $\mathcal R$ has \emph{rational residues} if these classes lie in $\mathbb Q/\mathbb Z$. For a summand $M_{b,\lambda}\cong\mathcal E^{\lambda/u}\otimes\mathcal R_{b,\lambda}$ of unramified exponential type, we write $\overline{\mathrm{Exp}}(M_{b,\lambda}):=\overline{\mathrm{Exp}}(\mathcal R_{b,\lambda})$.
\end{definition}

Notice that the bar is there to remind us that these are classes, and not numbers. Over $\mathbb C$, the class $-\vartheta+\mathbb Z$ is the same datum as the eigenvalue $e^{-2\pi i\vartheta}$ of the regularized monodromy, since $u^{-\vartheta}$ is multiplied by $e^{-2\pi i\vartheta}$ around $u=0$; in particular, rational residues correspond to quasi-unipotent regularized monodromy. Moreover, both notions are insensitive to the choice of algebraically closed coefficient field: if $F\subseteq F'$ are algebraically closed of characteristic zero, a connection $\partial_u+A_2u^{-2}+A_1u^{-1}$ with $A_i$ over $F$ is of unramified exponential type with rational residues over $F(\!(u)\!)$ if and only if it is so over $F'(\!(u)\!)$, and its exponent classes are the same \cite[Lemma~3.5]{carazolli2026quantumconnectionapproachrationality}. Together with Lemma~\ref{lem:lg-small-bridge}, this allows us to import Chen's complex-analytic theorem:

\begin{theorem}[{\cite[Theorem~3.6]{carazolli2026quantumconnectionapproachrationality}}]\label{thm:fano-exp-type}
Let $X$ be a smooth Fano variety and $b_s\in B_X(\mathbf k)$ a homogeneous small-quantum point (Lemma~\ref{lem:flag-homogeneous-specialization}). Then $M_{b_s}$ is of unramified exponential type with rational residues:
\[
 M_{b_s}\cong\bigoplus_{\lambda\in\operatorname{spec}\boldsymbol\kappa_{b_s}}\mathcal E^{\lambda/u}\otimes\mathcal R_{\lambda},\qquad \operatorname{rk}\mathcal R_\lambda=\text{algebraic multiplicity of }\lambda .
\]
The same holds on any graded ambient subspace closed under the small quantum product, and on the Hodge-invariant part.
\end{theorem}
\begin{proof}
By Lemma~\ref{lem:lg-small-bridge}(1), $M_{b_s}$ is obtained from the connection $\nabla^{\mathrm{alg}}_1$ over $\overline{\mathbb Q}$ by a constant gauge transformation and the rescaling $u\mapsto u/s$, and these operations multiply exponential factors by $s$ (they are unramified, by Chen's theorem recalled below) and leave residues unchanged. Choosing a K\"ahler form in $c_1(T_X)$, $X$ becomes a closed monotone symplectic manifold whose small quantum product at Novikov parameter $1$ is the algebraic one \cite{AF5Siebert1999}, and Chen \cite{chen2024exponentialtypeconjecture} proves that the complex connection $\nabla^{\mathrm{alg}}_1\otimes\mathbb C$ is of unramified exponential type with quasi-unipotent regularized monodromy, that is, with rational residues (Chen's quantum connection $\partial_t+\mu/t-c_1\star/t^2$ is written in Dubrovin's variable $t=-u$; the substitution $u\mapsto-u$ changes the signs of the exponential factors and preserves unramified exponential type and residues). By the field-independence statement above, both properties descend from $\mathbb C$ to $\overline{\mathbb Q}$ and ascend to $\mathbf k$. Finally, the rank formula and the ambient and Hodge-invariant statements follow from the splitting of the natural lattice.
\end{proof}

\begin{proposition}[{\cite[Proposition~3.8]{carazolli2026quantumconnectionapproachrationality}}]\label{prop:nef-exponents}
Let $W$ be a connected smooth projective variety of dimension $d$ with nef canonical class, and let $b\in B_W^{\mathsf{Hod}}(\mathbf k)$. On the Hodge-invariant part, the disk connection has the single exponential factor $\mathcal E^{t_0(b)/u}$, where $t_0$ is the coordinate dual to $\mathbf 1$. After twisting it is regular singular, with all exponent classes equal to $\overline{d/2}$.
\end{proposition}
\begin{proof}
By the Fundamental Class Axiom, $\boldsymbol\kappa_b=t_0(b)\operatorname{id}+N$. Since $K_W$ is nef, we have $\langle c_1(T_W),\beta\rangle\le0$ for effective $\beta$, and on $B_W^{\mathsf{Hod}}$ every remaining insertion is a Hodge class of degree at least four, so that the dimensional constraint~\eqref{eq:dimensional-constraint} shows that $N$ strictly raises cohomological degree, $N=\sum_{j\ge1}N_j$ with $N_j$ raising degree by $2j$; this is the quantum refinement of Lemma~\ref{lem:nef-canonical}. Writing $\Gamma=p$ on $H^{2p}$, one has $u^\Gamma N_ju^{-\Gamma}=u^jN_j$ and $u^\Gamma\partial_uu^{-\Gamma}=\partial_u-\Gamma/u$, and hence, after the twist, the gauge transformation $u^{\Gamma}$ turns~\eqref{eq:qde} into $\partial_u+\sum_{j\ge1}u^{j-2}N_j-\tfrac d2u^{-1}$, which is logarithmic with residue $N_1-\tfrac d2$. Since $N_1$ is nilpotent, every residue eigenvalue equals $-d/2$.
\end{proof}

Finally, notice that the data just defined do not jump near a point at which the Euler powers span the Hodge-invariant tangent space. Indeed, if the cyclicity determinant of Section~\ref{subsec:choosing-quantum-points} is nonzero at $b$, then on a neighborhood of $b$ in $B_X^{\mathsf{Hod}}$ the spectral multiplicities and Jordan types are constant (Corollary~\ref{cor:small-point-generic-cyclicity}), and by the formal-persistence statement of \cite[Remark~3.14]{katzarkovpantevyu}, proved in \cite[Theorem~A.3]{carazolli2026quantumconnectionapproachrationality}, unramified exponential type and the isomorphism classes of the regularized factors persist there as well \cite[Lemma~3.9]{carazolli2026quantumconnectionapproachrationality}.

\section{Exponent classes and an irrationality criterion}
\label{sec:recent-spectral-results}

We now follow Carazolli, Cavenaghi, Katzarkov, Kontsevich, and Muniz Martins \cite{carazolli2026quantumconnectionapproachrationality} and turn the formal data of Section~\ref{sec:quantum-differential-equation} into birational invariants. Notice that their convention is $K^F_b=-\boldsymbol\kappa_b$ (the intrinsic $F$-bundle sign of Section~\ref{sec:a-model}), and that we translate everything to $\boldsymbol\kappa_b$. Let $W$ be a connected smooth projective variety. We work on the Hodge-invariant maximal $F$-bundle over $B_W^{\mathsf{Hod}}$ of Lemma~\ref{lem:hodge-invariant-fbundle-reduction}, on its generic locus $\mathcal U_W$, and on the reduced spectral cover $\tilde{\mathcal U}_W\to\mathcal U_W$ of Chapter~\ref{chap:atoms}. Fix a connected component $S\subset\tilde{\mathcal U}_W$, with tautological eigenvalue $\lambda\in\mathcal O(S)$, whose generalized eigenspace has constant rank $m$. For $s\in S(\mathbf k)$, the corresponding formal summand $M_s$ of the Hodge-invariant disk connection at the image of $s$ is called a \emph{generic Hodge factor}, and it is called \emph{cyclic} if $\boldsymbol\kappa-\lambda$ has a single Jordan block on the generalized eigenspace. The cyclic locus $S^{\mathrm{cyc}}$ is the nonvanishing locus of the analytic section $v_0\wedge Nv_0\wedge\cdots\wedge N^{m-1}v_0$, where $v_0$ is the spectral projection of $\mathbf 1$ and $N=\boldsymbol\kappa-\lambda$; hence $S^{\mathrm{cyc}}$ is open and dense as soon as it is nonempty.

\begin{proposition}[{\cite[Proposition~4.2]{carazolli2026quantumconnectionapproachrationality}}]\label{prop:exp-classes-constant}
Suppose that $M_b$ is of unramified exponential type with rational residues for some $b\in S^{\mathrm{cyc}}(\mathbf k)$. Then the same holds for every $s\in S^{\mathrm{cyc}}(\mathbf k)$, and $\overline{\mathrm{Exp}}(M_s)=\overline{\mathrm{Exp}}(M_b)\subset\mathbb Q/\mathbb Z$.
\end{proposition}
\begin{proof}[Idea of proof]
On $S^{\mathrm{cyc}}$, the spectral projection $v$ of $\mathbf 1$ is a cyclic vector for $D:=\nabla_{u\partial_u}-\lambda u^{-1}$, so one can write $D^mv+\sum_{i<m}a_iD^iv=0$ with coefficients $a_i$ that are meromorphic on $S$ with values in Laurent series. By Fuchs' criterion, regular singularity is equivalent to $a_i\in\mathbf k[[u]]$; this holds near $b$ by formal persistence, and hence everywhere by the identity principle. Moreover, the residue polynomial $T^m+\sum a_i(0)T^i$ has analytic coefficients whose values at rational points near $b$ are rational numbers. Since the absolute value of $\mathbf k$ is trivial on $\mathbb Q$, two such values at distance less than one coincide, so that the coefficients are locally constant, and hence constant on $S$ by the identity principle.
\end{proof}

The second input is the behavior of these factors under the comparisons of Chapters~\ref{chap:gw} and~\ref{chap:f-bundles}. Recall that a blowup $\operatorname{Bl}_ZY$ along a smooth center of codimension $c$, or a projective bundle $\mathbb P(E)\to Y$ of rank $r$, has its Hodge-invariant $F$-bundle identified, on the analytic comparison domains of Theorem~\ref{thm:global-blowup} and Theorem~\ref{thm:quantum-LH-existence}, with the external sum of $F_Y$ and $c-1$ copies of $F_Z$ (respectively $r$ copies of $F_Y$). The comparison isomorphism $\Psi(u)$ fixes $u$, is \emph{regular and invertible at $u=0$}, intertwines the connections, and commutes with the Hodge groups, since the Tate twists of the classical decompositions are invisible to $\mathsf{Hod}$; moreover, its value $\Psi(0)$ intertwines the leading endomorphisms, and twisting the selected factors by $\mathcal E^{-\lambda/u}$ yields isomorphic regular-singular connections. Consequently, a cyclic generic Hodge factor of unramified exponential type with rational residues transfers in both directions, preserving its rank, cyclicity, and exponent classes \cite[Lemma~4.3]{carazolli2026quantumconnectionapproachrationality}. We shall come back in Section~\ref{sec:spectral-dimension} to the fact that $\Psi$ also preserves natural lattices. Tracking a selected factor along a weak factorization thus reduces the birational question to the classification of factors on varieties of dimension at most two:

\begin{proposition}[{\cite[Proposition~4.4]{carazolli2026quantumconnectionapproachrationality}}]\label{prop:low-dim-types}
Let $W$ be a connected smooth projective variety of dimension at most two, and let $(m,\overline{\mathrm{Exp}})$ be the rank and exponent classes of a cyclic generic Hodge factor of unramified exponential type with rational residues. Then $(m,\overline{\mathrm{Exp}})$ is one of
\[
 \text{point type } \bigl(1,\{\!\{\overline 0\}\!\}\bigr),\qquad
 \text{curve type } \bigl(2,\{\!\{\overline{1/2},\overline{1/2}\}\!\}\bigr),\qquad
 \text{surface type } \bigl(3,\{\!\{\overline 0,\overline 0,\overline 0\}\!\}\bigr).
\]
Every such factor of a projective space is of point type.
\end{proposition}
\begin{proof}
A point has $\boldsymbol\kappa=t_0$ and $\mathsf{Gr}=0$, so its factor has point type, and projective spaces reduce to points by the projective-bundle comparison. For a curve of genus ${\mathsf g}\ge1$, all genus-zero stable maps are constant, and $\boldsymbol\kappa-t_0=(2-2g)\eta\cup$ on $H_{\mathrm{Hdg}}=\mathbb Q\mathbf 1\oplus\mathbb Q\eta$; this is cyclic exactly when ${\mathsf g}\ge2$, in which case Proposition~\ref{prop:nef-exponents} with $d=1$ gives curve type. Finally, a surface reduces, by contracting $(-1)$-curves, to a minimal model, which is either $\mathbb P^2$, a projective bundle over a curve, or a surface with nef canonical class. In the last case, $\boldsymbol\kappa-t_0$ raises degree on $H^0\oplus H^2\oplus H^4$, so that a single Jordan block has size $m\le3$; since $m=\rho+2$ and $\rho\ge1$ by projectivity, we get $m=3$, and Proposition~\ref{prop:nef-exponents} with $d=2$ gives surface type.
\end{proof}

\begin{theorem}[{\cite[Theorem~4.5]{carazolli2026quantumconnectionapproachrationality}}]\label{thm:ccckm-criterion}
Let $X$ be a connected smooth projective variety of dimension $2\le n\le4$ with a cyclic generic Hodge factor of unramified exponential type with rational residues, of rank $m$ and exponent classes $\overline{\mathrm{Exp}}$. If $X$ is rational, then $(m,\overline{\mathrm{Exp}})$ is of point type when $n=2$, of point or curve type when $n=3$, and of point, curve, or surface type when $n=4$.
\end{theorem}
\begin{proof}
Factor a birational map $X\dashrightarrow\mathbb P^n$ into smooth blowups and blowdowns \cite{AKMW2002} and transport the selected factor step by step; it ends either on $\mathbb P^n$ or on a center of dimension at most $n-2$, and Proposition~\ref{prop:low-dim-types} applies.
\end{proof}

To apply Theorem~\ref{thm:ccckm-criterion} one needs a cyclic generic factor and its exponent classes. For a Fano variety, the former is certified at a small-quantum point by a nonzero cyclicity determinant (Corollary~\ref{cor:small-point-generic-cyclicity}), Theorem~\ref{thm:fano-exp-type} gives unramified exponential type, and the exponents are then computed by the Frobenius recursion already used in Chapter~$1\frac12$. Indeed, writing a horizontal section of the selected factor as $\psi=e^{\lambda/u}\varphi$ with $\varphi=u^s\sum_{k\ge0}v_ku^k$ and $v_0\neq0$, equation~\eqref{eq:qde-cleared} becomes
\begin{equation}\label{eq:frobenius-recursion}
 (\lambda\operatorname{id}-\boldsymbol\kappa_b)\,v_0=0,\qquad
 (\lambda\operatorname{id}-\boldsymbol\kappa_b)\,v_k=\bigl(\mathsf{Gr}+(s+k-1)\operatorname{id}\bigr)v_{k-1}\quad(k\ge1).
\end{equation}
Pairing with a left null vector $w$ of $\lambda-\boldsymbol\kappa_b$ gives the solvability conditions $w^{\mathsf T}(\mathsf{Gr}+(s+k-1))v_{k-1}=0$. In the examples below, the factor is cyclic of rank $m$, the conditions with $k<m$ hold identically by degree reasons, and the first nontrivial condition, at $k=m$, is a polynomial of degree $m$ in $s$, called the \emph{indicial polynomial} of the factor; every exponent class is represented by one of its roots \cite[Lemma~5.1]{carazolli2026quantumconnectionapproachrationality}. For a simple eigenvalue ($m=1$), the condition reads $s=-\langle w,\mathsf{Gr}\,v_0\rangle/\langle w,v_0\rangle$, which leads to the following observation.

\begin{remark}\label{rem:simple-exponent-zero}
For a simple eigenvalue, the exponent is $0$. Indeed, the Poincar\'e pairing $g$ makes $\boldsymbol\kappa_b$ self-adjoint and $\mathsf{Gr}$ anti-self-adjoint, since $g$ pairs $H^k$ with $H^{2d-k}$, where $\mathsf{Gr}$ takes opposite values. Consequently, distinct generalized eigenspaces are $g$-orthogonal, and $g$ is nondegenerate on each of them. Moreover, a one-dimensional nondegenerate summand is even, since the pairing is alternating on odd classes, so that for a simple eigenvalue with eigenvector $v$ we have $g(v,v)\neq0$, the left eigenvector is $gv$, and $g(v,\mathsf{Gr}v)=-g(\mathsf{Gr}v,v)=-g(v,\mathsf{Gr}v)$ vanishes.
\end{remark}

\begin{example}[The cubic threefold]\label{ex:cubic-spectral-dimension}
Let $X\subset\mathbb P^4$ be a smooth cubic threefold, and write $[\omega]$ for the hyperplane class, so that $c_1(T_X)=2[\omega]$ (Example~\ref{ex:cubicthreefold}). Then $H_{\mathrm{Hdg}}(X)=\langle\mathbf 1,[\omega],[\omega]^2,[\omega]^3\rangle$ and $\mathsf{Gr}=\tfrac12\operatorname{diag}(-3,-1,1,3)$ on it. Writing $\ell$ for the line class and $\mathrm{pt}$ for the point class, we have $[\omega]^2=3\ell$ and $[\omega]^3=3\,\mathrm{pt}$. The only genus-zero input is classical, namely $6$ lines pass through a general point, $5$ lines meet two general lines, and $6$ conics pass through two general points; for the conics, the plane spanned by the two points and a line through the third intersection point of their connecting line with $X$ cuts $X$ in that line plus a conic. Together with the Divisor Axiom, these numbers give
\begin{equation}
\label{eq:cubic-matrices}
\boldsymbol\kappa_b=
\begin{pmatrix}
0 & 12q & 0 & 72q^2\\ 2 & 0 & 30q & 0\\ 0 & 2 & 0 & 12q\\ 0 & 0 & 2 & 0
\end{pmatrix},
\qquad \det(\lambda-\boldsymbol\kappa_b)=\lambda^2(\lambda^2-108q),
\end{equation}
and $\boldsymbol\kappa_b$ vanishes on $H^3(X)$ (Proposition~\ref{prop:closedness-fano}). Since the cyclicity determinant equals $64$, the small-quantum point is generic, and the eigenvalue $0$ gives a cyclic generic factor of rank two, while the simple eigenvalues $\pm6\sqrt{3q}$ have exponent $0$ by Remark~\ref{rem:simple-exponent-zero}. For $\lambda=0$, the right and left null vectors are $v_0=(0,-6q,0,1)^{\mathsf T}$ and $w=(1,0,-6q,0)$, the condition at $k=1$ holds identically, with $v_1=\bigl(\tfrac{3q(14s+13)}4,0,-\tfrac s2-\tfrac34,0\bigr)^{\mathsf T}$ up to adding multiples of $v_0$, and the condition at $k=2$ reads
\[
 w^{\mathsf T}\bigl(\mathsf{Gr}+(s+1)\bigr)v_1=\tfrac{3q}{8}\,(6s+1)(6s+5).
\]
To see that both roots are realized, we eliminate the first three coordinates of~\eqref{eq:qde-cleared} in terms of the $[\omega]^3$-coordinate $f$: with $\theta=u\partial_u$, the last three rows give $c=-\tfrac u2(\theta+\tfrac32)f$, $b=\tfrac{u^2}4(\theta+\tfrac32)^2f-6qf$, and $a=-\tfrac{u^3}8(\theta+\tfrac32)^3f+\tfrac{qu}4(42\theta+39)f$, and the first row becomes the scalar equation
\[
 \bigl[3q(6\theta+1)(6\theta+5)-u^2(\theta+\tfrac32)^4\bigr]f=0 .
\]
Its recurrence $3q\bigl(6(s+k)+1\bigr)\bigl(6(s+k)+5\bigr)a_k=(s+k-\tfrac12)^4a_{k-2}$ has nonvanishing left coefficients for $k\ge1$ at both roots $s\in\{-\tfrac16,-\tfrac56\}$, which differ by $\tfrac23$, so that there are two independent solutions without logarithms. Hence
\[
 \overline{\mathrm{Exp}}=\{\!\{\overline{1/6},\overline{5/6}\}\!\}\neq\{\!\{\overline{1/2},\overline{1/2}\}\!\},
\]
and Theorem~\ref{thm:ccckm-criterion} recovers the irrationality of every smooth cubic threefold \cite{Clemens1972}. Moreover, since $X\times\mathbb P^1=\mathbb P(\mathcal O_X\oplus\mathcal O_X)$, the projective-bundle comparison transfers this rank-two factor to $X\times\mathbb P^1$, and since a rational fourfold allows only curve type among rank-two cyclic factors, $X\times\mathbb P^1$ is irrational as well \cite[Proposition~5.5]{carazolli2026quantumconnectionapproachrationality}.
\end{example}

The same computation applies to the following two examples, which we only summarize. For an \emph{ordinary Gushel--Mukai threefold} $X\subset\operatorname{Gr}(2,5)$, the matrix of $c_1(T_X)\star_{\mathrm{small}}=[\omega]\star$ in the basis $\mathbf 1,[\omega],[\omega]^2,[\omega]^3$ has columns
\[
 (0,1,0,0),\quad(156q^2,10q,1,0),\quad(3600q^3,380q^2,10q,1),\quad(33120q^4,3600q^3,156q^2,0),
\]
with characteristic polynomial $(\lambda+6q)^2(\lambda^2-32q\lambda-244q^2)$ and cyclicity determinant $1$ \cite[Example~5.3]{carazolli2026quantumconnectionapproachrationality}; at $\lambda=-6q$, the indicial polynomial is proportional to $s(s+1)$, so that $\overline{\mathrm{Exp}}=\{\!\{\overline0,\overline0\}\!\}$ is not of curve type, and every smooth ordinary Gushel--Mukai threefold, as well as its product with $\mathbb P^1$, is therefore irrational. For a \emph{quartic fourfold} $X\subset\mathbb P^5$ with $H^4_{\mathrm{prim}}(X,\mathbb Q)\cap H^{2,2}(X)=0$ (true for very general $X$), $c_1(T_X)\star=2[\omega]\star$ on $\langle\mathbf 1,\ldots,[\omega]^4\rangle$ has characteristic polynomial $\lambda^3(\lambda^2-1024q)$ and cyclicity determinant $2^{10}$; at $\lambda=0$, the indicial polynomial is proportional to $(s+1)(2s+1)(2s+3)$, so that $\overline{\mathrm{Exp}}=\{\!\{\overline0,\overline{1/2},\overline{1/2}\}\!\}$ is not of surface type, and the very general quartic fourfold is therefore irrational \cite[Example~5.4]{carazolli2026quantumconnectionapproachrationality}, which recovers the irrationality part of Totaro's stable-irrationality theorem \cite{Totaro2016Hypersurfaces}. Notice that the three indicial polynomials above can be recomputed directly from~\eqref{eq:frobenius-recursion}. Finally, combined with toric localization for the small quantum product, the same procedure proves the irrationality of every smooth complete intersection of a quadric and a cubic in $\mathbb P^5$ \cite[Theorem~A]{BrockhofGalindoKatzarkovMartins2026}.

\section{Formal monodromy and formal atoms}
\label{sec:cai-harder-lee}

The exponent classes of Definition~\ref{def:exponent-classes} have also appeared, independently, in symplectic birational geometry. Following Iritani, Cai proved a decomposition theorem for quantum cohomology under symplectic blowups, and deduced that smooth quartic threefolds are symplectically irrational, using the multiplicity of an eigenvalue of big quantum multiplication by the Euler field \cite{Cai2026QuarticSymplectic}. For smooth cubic threefolds, however, eigenvalue multiplicities do not exclude a curve center, and Cai instead computes the formal monodromy of the quantum connection around $u=0$ \cite{Cai2026CubicSymplectic}: over $\mathbb C$, the regularized monodromy of the zero factor has eigenvalues $e^{2\pi i/6}$ and $e^{2\pi i\cdot 5/6}$, which is the exponential form of the classes $\{\!\{\overline{1/6},\overline{5/6}\}\!\}$ of Example~\ref{ex:cubic-spectral-dimension}. The symplectic and the Hodge-theoretic proofs thus read the same data in two different worlds: Cai uses complex formal monodromy, while Example~\ref{ex:cubic-spectral-dimension} uses residues over $\mathbf k$.

Cai, Harder, and Lee pushed this to an all-member theorem in dimension four \cite{CaiHarderLee2026}. Their \emph{formal atoms} are the summands of the formal spectral decomposition of the big quantum $D$-module over the field of fractions of $\mathbb C[[Q]][[\tau]]$, with neither a Berkovich base nor a Hodge group. To each atom they attach its multiplicity, the Jordan partition of the Euler multiplication, and the formal type of its $z$-connection (their variable is $z=-u$), and when the atom is of unramified exponential type, these data reduce to the triple formed by the multiplicity, the Jordan type, and the exponent classes in $\mathbb C/\mathbb Z$. Classes of primitive cohomology, which Hodge-invariance discards, are instead controlled by monodromy: for the families they treat, the Zariski closure of monodromy is the orthogonal group of the primitive lattice, which reduces the dependence on primitive variables to one variable and produces a trivial summand $\mathbf 1^{\oplus N}$, $N=\dim H^4_{\mathrm{prim}}$, inside a distinguished atom. Combining this with Cai's symplectic blowup formula, they prove that every smooth member of $18$ of the $22$ families of smooth well-formed Fano weighted complete intersection fourfolds is irrational, and symplectically irrational except for $X_{2,6}\subset\mathbb P(1^6,3)$ \cite[Theorem~1.1]{CaiHarderLee2026}; in terms of $\sigma$, they deduce that, among these $22$ families, $\sigma(X)>2$ forces the irrationality of every smooth member \cite[Corollary~1.5]{CaiHarderLee2026}.

Comparing the two approaches, one sees what is gained by working with the Hodge group. Carazolli et al. restrict to the Hodge-invariant part, where the generic locus, cyclicity, and the triviality of the absolute value of $\mathbf k$ on $\mathbb Q$ directly give the rigidity of Proposition~\ref{prop:exp-classes-constant}; consequently, their invariants are attached to atoms in the sense of Chapter~\ref{chap:atoms}, at the cost of Hodge-genericity assumptions such as the one for the quartic fourfold. Cai, Harder, and Lee, on the other hand, keep the whole even cohomology and pay with a finer analysis of primitive classes through monodromy reduction, obtaining statements for every smooth member and in the symplectic category. Both approaches control deformations through the flows of powers of the Euler field, which is the mechanism of Proposition~\ref{prop:euler-power-leaf-computations}, and both arguments end by comparison with a classified list of low-dimensional types; this is their common limitation. Indeed, in dimension $n\ge5$ blowup centers of dimension $3$ appear, whose possible ranks and exponent classes are not classified, and, more fundamentally, classes modulo $\mathbb Z$ carry no information about dimension: the Katzarkov--Kontsevich question is about a \emph{number}, $\sigma(Y)$, compared with $\dim Y-2$, and classes in $\mathbb Q/\mathbb Z$ cannot see such a comparison. For the cubic threefold, for instance, the leading power $-\tfrac56$, which represents the class $\overline{1/6}$, equals $-\tfrac12\sigma(X)$, but nothing in the class $\overline{1/6}$ itself singles out this representative. This is the reason for keeping track of actual numbers, which we now do.

\section{Actual numbers: growth orders and the spectral dimension}
\label{sec:spectral-dimension}

To turn exponent classes into numbers, one must measure horizontal sections against a lattice. In the A-model there is a distinguished choice, namely the natural lattice $L_b=H^\ast(X,\mathbf k)[[u]]$, in which the $F$-bundle itself is defined.

\begin{definition}\label{def:dimension}
Let $b\in B_X(\mathbf k)$ be a point at which the connection~\eqref{eq:qde} is of unramified exponential type with rational residues, and let $\lambda$ be an eigenvalue of $\boldsymbol\kappa_b$. Every horizontal section of $M_{b,\lambda}$ can be written, after adjoining rational powers of $u$ and a symbol $\log u$, as
\[
 \psi=e^{\lambda/u}\sum_{a\in\mathbb Q}u^aP_a(\log u),\qquad P_a\in H^\ast(X,\mathbf k)[\log u],
\]
with exponents bounded below. Its \emph{order} is the smallest $a$ with $P_a\neq0$. The solutions of order at least $a$ form a decreasing filtration $F^{\ge a}$ of the solution space. Let $\mathrm{Exp}(\lambda)\subset\mathbb Q$ be the multiset of its jumps, $a$ counted $\dim F^{\ge a}/F^{>a}$ times. The \emph{spectral dimension} of $\lambda$ is
\[
 \dim_{\mathrm{spec}}(\lambda):=\max\bigl\{0,\,-2\min\mathrm{Exp}(\lambda)\bigr\}.
\]
\end{definition}

Notice that the solution space splits according to exponent classes, and that a Laurent change of frame shifts orders by integers; hence the reduction of $\mathrm{Exp}(\lambda)$ modulo $\mathbb Z$ is $\overline{\mathrm{Exp}}(M_{b,\lambda})$. In other words, $\mathrm{Exp}(\lambda)$ refines the classes of Section~\ref{sec:recent-spectral-results} by choosing representatives, which are dictated by $L_b$ and are not affected by changes of frame in $\operatorname{GL}(L_b)$.

\begin{remark}\label{rem:exponents-vs-residue}
If $L_b\cap\mathcal R_{b,\lambda}$ happened to be logarithmic with residue $R$, then $\mathrm{Exp}(\lambda)$ would be the multiset of eigenvalues of $-R$: by Levelt's theorem, a gauge transformation that is holomorphic and invertible at $u=0$, and hence preserves orders, brings $\nabla$ to a normal form whose horizontal sections have these orders. The residue alone does not give the sections, however: they are $u^{-R}c$ only for the constant-residue connection $d+R\,du/u$, and in the resonant case they acquire corrections and logarithmic terms; for instance,
\[
 \nabla_{\partial_u}=\partial_u+\frac1u\begin{pmatrix}0&0\\0&-1\end{pmatrix}+\begin{pmatrix}0&0\\1&0\end{pmatrix}
\]
has the horizontal sections $(1,-u\log u)^{T}$ and $(0,u)^{T}$, of orders $0$ and $1$. In general, however, the natural lattice is \emph{not} logarithmic, since $\boldsymbol\kappa_b-\lambda$ is nilpotent but nonzero on the block, and passing to a logarithmic lattice shifts exponents by integers; Definition~\ref{def:dimension} works in $L_b$ precisely in order to keep track of these integers.
\end{remark}

On the three examples of Section~\ref{sec:recent-spectral-results}, the leading powers found there are the orders of the corresponding solutions: for the cubic threefold this follows from the scalar equation, and for the other two from the realization statement of \cite{carazolli2026quantumconnectionapproachrationality}; when two roots differ by an integer, the solution of smaller order may carry a logarithm, but its order is still the smaller root. Moreover, middle-degree classes on which $\boldsymbol\kappa_b$ acts by the scalar $\lambda$ contribute order $0$, since $\mathsf{Gr}$ vanishes in middle degree; this applies to $H^3$ of the cubic threefold, where $\boldsymbol\kappa_b=0$ (Proposition~\ref{prop:closedness-fano}), and to $H^4_{\mathrm{prim}}$ of the quartic fourfold, which $\boldsymbol\kappa_b$ annihilates since the index is at least two. Hence we obtain the following table:
\begin{center}
\renewcommand{\arraystretch}{1.25}
\begin{tabular}{@{}llll@{}}
\toprule
$X$ & selected $\lambda$ & $\mathrm{Exp}(\lambda)$ & $\dim_{\mathrm{spec}}(\lambda)$\\
\midrule
cubic threefold & $0$ & $\{-\tfrac56,-\tfrac16,0^{\times10}\}$ & $5/3$\\
ordinary Gushel--Mukai threefold & $-6q$ & $\{-1,0\}$ on $H_{\mathrm{Hdg}}$ & $2$\\
very general quartic fourfold & $0$ & $\{-\tfrac32,-1,-\tfrac12,0^{\times N}\}$ & $3$\\
\bottomrule
\end{tabular}
\end{center}
Here $N=\dim H^4_{\mathrm{prim}}$ for the quartic fourfold, and the zero block of the cubic threefold includes $H^3(X)$. Notice that in each case $\dim_{\mathrm{spec}}$ is the upper Serre dimension of the residual category: for the cubic threefold and the quartic fourfold, this is $\sigma=3-\tfrac43$ and $\sigma=4-1$ (Section~\ref{sec:categorical-dimension}), while for the Gushel--Mukai threefold, the Kuznetsov component has Serre functor $\tau\circ[2]$ with $\tau$ an involution \cite[Proposition~2.6]{KuznetsovPerry2018GM}, hence Serre dimension $2$. The observation that $-\min\mathrm{Exp}=\tfrac12\sigma$ goes back to \cite{carazolli2026quantumconnectionapproachrationality}. Moreover, in each case $\dim_{\mathrm{spec}}>\dim X-2$, consistently with the irrationality proved above.

Let us explain why actual numbers are harder to control than classes. Three lattices are in play. First, the natural lattice $L_b$ is geometric, and it is preserved by the comparison isomorphisms of Section~\ref{sec:recent-spectral-results}, since these are regular and invertible at $u=0$; consequently, growth orders, and not only their classes, are preserved at points of the comparison domains. Second, the cyclic lattice $\sum_i\mathbf k[[u]]D^iv$ used in Proposition~\ref{prop:exp-classes-constant} is logarithmic, and its residues are actual rational numbers which are constant along $S^{\mathrm{cyc}}$; it is, however, not geometric, since it depends on the cyclic vector and does not coincide with $L_b$. Finally, arbitrary logarithmic lattices only determine classes. What is missing, therefore, is the comparison between the first two lattices along a generic component, that is, the constancy of $\mathrm{Exp}(\lambda)$ on generic loci, together with a bound of exponents in terms of the dimension of the variety on which the atom lives. The cubic threefold makes both points concrete.

\emph{The zero block of the cubic threefold.} We normalize the two solutions as $\psi_1\sim u^{-1/6}v_0$ and $\psi_2\sim u^{-5/6}v_0$. The functions $u^{1/6}\psi_1$ and $u^{5/6}\psi_2$ both reduce to $v_0$, and their difference divided by $u$ has an independent leading vector, so that the even part of $L_b\cap\mathcal R_0$ has the basis $f_1=u^{1/6}\psi_1$, $f_2=u^{-1}(u^{1/6}\psi_1-u^{5/6}\psi_2)$. Their reductions are $v_0$ and $v_1(-\tfrac16)-v_1(-\tfrac56)=(7q,0,-\tfrac13,0)$, and since $\boldsymbol\kappa_b(7q,0,-\tfrac13,0)=-\tfrac23v_0\neq0$, this lattice is not logarithmic. Measuring $L_b$ with the Kashiwara--Malgrange filtration of the localized module, normalized so that $u$ shifts the index by one and $\nabla_{u\partial_u}-\alpha$ is nilpotent on $\operatorname{gr}^\alpha$, gives the symmetric lattice spectrum $\{-\tfrac56,0^{\times10},+\tfrac56\}$, whose width $\tfrac53$ equals $\dim_{\mathrm{spec}}(0)$, while $\mathrm{Exp}(0)$ itself is asymmetric. At the classical limit $q=0$, outside the Novikov torus, one has $\boldsymbol\kappa=c_1(T_X)\cup$, and the gauge transformation $\psi=u^{-\mathsf{Gr}}\chi$ gives $\psi=u^{-\mathsf{Gr}}e^{-c_1\log u}c$; all four even solutions then have order $-\tfrac32$, so that $\dim_{\mathrm{spec}}(0)|_{q=0}=3=\dim X$. Hence the value jumps up at the special point, and it reaches exactly the dimension; these are the two phenomena formalized in Section~\ref{sec:stratification}.

\section{Singularities and categories}
\label{sec:sing-background}

The numbers $\tfrac53$, $2$, and $3$ of Section~\ref{sec:spectral-dimension} also arise from singularity theory and from Serre functors. Since both sources are complex-analytic or categorical, this section works over $\mathbb C$.

\subsection{Steenbrink spectra}

Let $f\colon(\mathbb C^n,0)\to(\mathbb C,0)$ have an isolated critical point. Its Milnor algebra $M_f$, the quotient of $\mathbb C\{z_1,\dots,z_n\}$ by the partial derivatives of $f$, has dimension $\mu$ (Definition~\ref{def:lg-model}). The Milnor fiber $F=f^{-1}(\varepsilon)\cap B_\eta$ ($0<|\varepsilon|\ll\eta\ll1$) is homotopy equivalent to a bouquet of $\mu$ spheres of dimension $n-1$ \cite{Milnor1968SingularPoints}. Its reduced cohomology carries Steenbrink's limit mixed Hodge structure and a quasi-unipotent monodromy $T$ \cite{steenbrink1977}.

\begin{definition}\label{def:hodge-spectrum}
For $0<\alpha<n$, let $n_\alpha=\dim\operatorname{Gr}^{\lfloor n-\alpha\rfloor}_F\widetilde H^{n-1}(F,\mathbb C)_{\exp(-2\pi i\alpha)}$, where the subscript denotes a generalized eigenspace of $T$. The \emph{spectrum} $\mathrm{Sp}(f)$ contains $\alpha$ with multiplicity $n_\alpha$. It consists of $\mu$ rational numbers in $(0,n)$, symmetric under $\alpha\mapsto n-\alpha$. Its \emph{width} is $\delta(f):=\alpha_{\max}-\alpha_{\min}=n-2\alpha_{\min}$.
\end{definition}

Notice that the spectrum consists of actual numbers, and not classes, and that its exponentials $e^{-2\pi i\alpha}$ are the monodromy eigenvalues. The smallest spectral number is Saito's minimal exponent, so that $\operatorname{lct}_0(f)=\min\{1,\alpha_{\min}\}$ \cite{Budur2003,JanosEDemailly}. Moreover, the containment in $(0,n)$ is a bound by dimension of exactly the kind missing in the A-model: for a Brieskorn lattice, it is the analogue of the expectation, made precise in Conjecture~\ref{lem:dimension-bound}, that exponents lie in $[-\tfrac d2,\tfrac d2]$ after centering.

\begin{theorem}[Steenbrink \cite{steenbrink1977}]\label{thm:qh-dimension}
If $f$ is quasi-homogeneous with weights $w_i\in\mathbb Q_{>0}$ (weight of $f$ equal to $1$) and $\{z^a\}_{a\in B}$ is a monomial basis of $M_f$, then $\mu=\prod_i(w_i^{-1}-1)$ and $\mathrm{Sp}(f)=\{\sum_iw_i(a_i+1):a\in B\}$. In particular $\alpha_{\min}=\sum_iw_i$ is attained by $1$, $\alpha_{\max}=n-\sum_iw_i$ is attained by the Hessian, which spans the socle of $M_f$, and
\[
 \delta(f)=\sum_{i=1}^n(1-2w_i).
\]
\end{theorem}

Widths add under Thom--Sebastiani sums $f_1\boxplus f_2$, since spectra do \cite{ScherkSteenbrink,VarchenkoTS}, and $\delta$ vanishes exactly for Morse points. Up to stabilization, the quasi-homogeneous singularities with $\delta<1$ are the simple ones, with
\[
 \delta(A_k)=\tfrac{k-1}{k+1},\quad\delta(D_k)=\tfrac{k-2}{k-1},\quad\delta(E_6)=\tfrac56,\quad\delta(E_7)=\tfrac89,\quad\delta(E_8)=\tfrac{14}{15},
\]
that is, $\delta=1-\tfrac2h$ for the Coxeter number $h$. On the other hand, the Fukaya--Seidel category of a simple singularity is the derived category of the corresponding Dynkin quiver, which is fractional Calabi--Yau of dimension $1-\tfrac2h$, so that the two lists agree.

\begin{example}[The cubic cone]\label{ex:cubic-cone-spectrum}
Let $X=\{f=0\}\subset\mathbb P^4$ be a smooth cubic threefold, and regard $f$ as a function on $\mathbb C^5$, with an isolated critical point at $0$ and weights $w_i=\tfrac13$. By Theorem~\ref{thm:qh-dimension}, we have $\mu=32$ and
\[
 \mathrm{Sp}(f)=\Bigl\{\tfrac{5+|a|}{3}:a\in\{0,1\}^5\Bigr\}\ \text{(multiplicity }\tbinom5{|a|}),\qquad\delta(f)=5\bigl(1-\tfrac23\bigr)=\tfrac53 .
\]
Here the basis is computed for the Fermat cubic, and the spectrum is constant in the family. The integral spectral numbers $2$ and $3$ (for $|a|=1,4$) each occur five times, and by Griffiths' residue description they correspond to $H^{2,1}(X)\oplus H^{1,2}(X)$. Moreover, by Orlov's theorem~\eqref{eq:lg-orlov-ku}, $\operatorname{Ku}(X)\simeq\operatorname{HMF}^{\mathrm{gr}}(f)$, and the width $\tfrac53$ of the cone singularity is the number of Example~\ref{ex:cubic-spectral-dimension}, whereas the Laurent-polynomial mirror of $X$ has no critical point over the eigenvalue $0$ (Example~\ref{ex:lg-cubic3-blocks}).
\end{example}

\subsection{Serre dimensions}
\label{sec:categorical-dimension}

Let $\mathcal C$ be a nonzero smooth proper dg category with Serre functor $S$ (Section~\ref{ss:sod-calabi-yau-orthogonality}) and a split generator $G$, and set $e_-(E,F)=\min\{i:\operatorname{Hom}(E,F[i])\neq0\}$ and $e_+(E,F)=\max\{i:\operatorname{Hom}(E,F[i])\neq0\}$. Elagin and Lunts define the \emph{upper} and \emph{lower Serre dimensions} \cite[Definition~5.3]{ElaginLunts}
\[
 \overline{\mathrm{Sdim}}\,\mathcal C=\limsup_{m\to\infty}\frac{-e_-(G,S^mG)}m,\qquad
 \underline{\mathrm{Sdim}}\,\mathcal C=\liminf_{m\to\infty}\frac{-e_+(G,S^mG)}m .
\]
Both equal $\dim X$ for $\mathcal C=D^b(X)$ \cite{ElaginLunts}, and both equal $n/k$ if $S^k\simeq[n]$; in particular:
\begin{itemize}
  \item $\operatorname{FS}(\mathbb C,x^d)\simeq D^b(A_{d-1})$ satisfies $S^d\simeq[d-2]$, and Thom--Sebastiani sums add dimensions, so $\operatorname{Sdim}\operatorname{FS}(\mathbb C^n,\sum x_i^d)=n(1-\tfrac2d)$, the width of the Brieskorn--Pham spectrum;
  \item for the cubic threefold, $D^b(X)=\langle\operatorname{Ku}(X),\mathcal O_X,\mathcal O_X(1)\rangle$ and $S^3_{\operatorname{Ku}(X)}\simeq[5]$ by~\eqref{eq:sod-hypersurface-serre}, so both Serre dimensions equal $\tfrac53$, while HKR and~\eqref{eq:sod-hh-additive} give $\dim HH_\bullet(\operatorname{Ku}(X))=2+5+5=12$, the dimension of the zero block; and
  \item for Gushel--Mukai threefolds, the Kuznetsov component has $S^2\simeq[4]$ \cite[Proposition~2.6]{KuznetsovPerry2018GM}, so its Serre dimension is $2$.
\end{itemize}
Notice that Hochschild homology alone does not determine Serre dimension: $D^b(\mathbb P^1)$ and the derived category of an Enriques surface both have $HH_k=0$ for $k\neq0$, but Serre dimensions $1$ and $2$. For a smooth Fano complete intersection $X\subset\mathbb P^{N-1}$ of multidegree $(d_1,\dots,d_r)$ with all $d_i>1$, index $I=N-\sum_id_i$, and residual category $\mathcal A_X=\langle\mathcal O_X,\ldots,\mathcal O_X(I-1)\rangle^\perp$, Kuznetsov and Perry prove \cite[Theorem~1.7]{KuznetsovPerry2023Residual}
\[
 \overline{\mathrm{Sdim}}(\mathcal A_X)=\dim X-\frac{2I}{d_{\max}},\qquad \underline{\mathrm{Sdim}}(\mathcal A_X)=\dim X-\frac{2I}{d_{\min}},
\]
using that every smooth complete intersection over $\mathbb C$ is smoothly attainable \cite[Lemma~6.11]{KuznetsovPerry2023Residual}; this is the number $\sigma(X)$ of the introduction. The analogous formula for smooth well-formed weighted complete intersections, with $I=\sum_jw_j-\sum_id_i$ and $\mathcal O_X(1)$ a line bundle generating an exceptional collection of length $I$, is expected to hold:

\begin{conjecture}\label{conj:weighted-ci}
Let $X\subset\mathbb P(w_0,\ldots,w_n)$ be a smooth well-formed Fano weighted complete intersection, not an intersection with a linear cone, satisfying the assumptions above with $\mathcal A_X\neq0$. Then $\overline{\mathrm{Sdim}}(\mathcal A_X)=\dim X-2I/d_{\max}$.
\end{conjecture}

\subsection{What the mirror comparison would give}
\label{sec:lg-bmodel}

The coincidence of the three numbers, namely the growth orders, the spectral width, and the Serre dimension, would follow from an identification of \emph{filtered} connections, rather than of eigenvalues. On the B-side, Mochizuki's theorem (Theorem~\ref{thm:lg-degeneration}) makes the twisted de Rham lattice of a K\"ahler Landau--Ginzburg model with compact critical locus free over $\mathbb C[[u]]$, and this is the B-model analogue of $L_b$. At an isolated critical point, we use this twisted de Rham lattice localized at the critical point, $H''_u:=\mathbb H^n\bigl(\Omega^\bullet_{Y,0}[[u]],u\,d-dW\wedge\bigr)$: since the Koszul cohomology of $dW\wedge$ is concentrated in degree $n$, it is free of rank $\mu$ with $H''_u/uH''_u\cong\Omega^n_{Y,0}/dW\wedge\Omega^{n-1}_{Y,0}$. It corresponds to the microlocal Brieskorn lattice, which is obtained from the classical Brieskorn lattice $\Omega^n_{Y,0}/dW\wedge d\Omega^{n-2}_{Y,0}$ ($n\ge2$), a module over $\mathbb C\{t\}$ with $t$ acting by $W$, through the inverse Gauss--Manin operator $\partial_t^{-1}$, which corresponds to $u$, and microlocalization \cite{SaitoPrimitiveForms1983,ScherkSteenbrink}. The Kashiwara--Malgrange filtration on $H''_u/uH''_u$ reproduces Steenbrink's spectrum; in the centered normalization of Remark~\ref{rem:b-normalization}, the exponent of a Morse point is $0$, as for a simple eigenvalue (Remark~\ref{rem:simple-exponent-zero}). For instance, for $W=c+z^N$ ($n=1$, where $H''_u/uH''_u=\mathbb C\{z\}dz/(z^{N-1}dz)$ has dimension $\mu=N-1$), the relation $[z^{j+N}dz]=u\tfrac{j+1}N[z^jdz]$ in $H''_u$ gives the centered residues $\tfrac{j+1}N-\tfrac12$, that is, the centered spectrum. Consequently, if a mirror isomorphism identifies the centered Brieskorn lattice at an isolated critical point with critical value $c=\lambda$ with $L_{b,\lambda}$ (Table~\ref{tab:ab-normalization}), then
\[
 \dim_{\mathrm{spec}}(\lambda)\overset{?}{=}\delta(W-c),
\]
provided the extreme growth order equals minus the largest centered spectral number, as it does on the cubic threefold. Notice, however, that this requires $\lambda$ to be realized by isolated critical points of a \emph{tame} mirror, and Example~\ref{ex:lg-cubic3-blocks} shows that this fails for the cubic threefold, where the matching singularity is the cone of Example~\ref{ex:cubic-cone-spectrum}, reached through Orlov's theorem instead of the mirror. In families, Varchenko and Steenbrink proved that the smallest spectral number cannot decrease under small deformations, so that $\delta=n-2\alpha_{\min}$ is upper semicontinuous \cite{VarchenkoSemicont,Steenbrink1985}; this is the model for Conjecture~\ref{lem:spectral-usc}.

\section{Where actual numbers come from: oscillatory integrals and Witten complexes}
\label{sec:witten-complexes}\label{sec:dimension-oscillatory}

Recall that classes modulo $\mathbb Z$ are monodromy data, which over $\mathbb C$ are read off from the eigenvalues of a monodromy operator, whereas actual numbers require, in addition, a lattice. The natural question is then which geometric structure selects such a lattice. On the complex side there are two classical answers, both of which come with a bound by the dimension, and they explain why the spectral dimension should satisfy Conjecture~\ref{lem:dimension-bound}. Indeed, for a Fano variety, Lemma~\ref{lem:lg-small-bridge} places the A-model connection at small-quantum points on the complex side, where, through Iritani's $\widehat\Gamma$-integral structure (Section~\ref{ss:sod-b-oscillatory}), horizontal sections become oscillatory integrals of a mirror whenever the mirror is tame; the growth orders of Definition~\ref{def:dimension} should then be stationary-phase exponents.

\emph{Oscillatory integrals.} Let $f\colon Y\to\mathbb C$ be holomorphic on a complex $n$-manifold with compact critical locus over the single value $0$, and let $\rho$ be a compactly supported smooth density, positive near $\operatorname{Crit}(f)$; here $\varepsilon\in\mathbb C^\times$ plays the role of $u$. Asymptotic expansions of $I_\rho(\varepsilon)=\int_Y\exp\bigl(i\operatorname{Re}(f/\varepsilon)\bigr)\rho$ exist for isolated singularities \cite{Malgrange1974Asymptotic,AGV1988SingularitiesII}, with exponents controlled by the spectrum: for instance, the quadratic phase $\operatorname{Re}(\sum z_j^2)$ on $\mathbb R^{2n}$ gives decay $|\varepsilon|^n$, while the homogeneous phase $\operatorname{Re}(z^N)$ gives $|\varepsilon|^{2/N}$. The decay exponent is thus $n-\delta$, with $\delta\in[0,n]$, which suggests the following conjecture.

\begin{conjecture}\label{conj:oscillatory}
In this situation the leading term along each ray $\arg\varepsilon=\theta$ has the form
\[
 I_\rho(\varepsilon)\sim c_{\rho,\theta}\,|\varepsilon|^{n-\delta}\bigl(\log|\varepsilon|^{-1}\bigr)^{\delta'},\qquad c_{\rho,\theta}\neq0,
\]
with $\delta\in\mathbb Q\cap[0,n]$ and $\delta'\in\mathbb Z_{\ge0}$ independent of $\rho$ and $\theta$. The resulting \emph{global dimension} $\delta_{\mathrm{global}}(Y,f):=\delta$ is the maximum of local contributions, and equals $\delta(f,y)=n-2\min\mathrm{Sp}(f,y)$ at an isolated critical point $y$. One expects $\delta=0$ for Morse points, $\delta=k$ for a Morse--Bott locus of dimension $k$, and $\delta=1-\tfrac2N$ for $z^N$.
\end{conjecture}

Notice that the real counterpart of Conjecture~\ref{conj:oscillatory} fails: on two copies of $\mathbb R^2$ with $f=\pm(x^2+y^2)$ and Lebesgue density near the origins, $f_*\rho$ is smooth.

\emph{Witten's deformation.} The second answer replaces integration cycles by harmonic forms. On a Hermitian manifold with holomorphic $f$, the operators
\[
 d_{\mathbf t}:=t_1\,\partial+t_2\,\bar\partial+t_3\,\partial f\wedge\cdot+t_4\,\bar\partial\bar f\wedge\cdot\qquad(\mathbf t\in\mathbb C^4)
\]
square to zero, since all graded commutators vanish when $f$ is holomorphic, and for $s_1,s_2\neq0$ the map $\alpha\mapsto s_1^ps_2^qe^{s_3f+s_4\bar f}\alpha$ on $(p,q)$-forms conjugates $d_{\mathbf t}$ to $d_{\mathbf t'}$ with $\mathbf t'=\bigl(s_1t_1,s_2t_2,s_1(t_3-s_3t_1),s_2(t_4-s_4t_2)\bigr)$. Consequently, Witten's deformed Dolbeault operator $\bar\partial_\varepsilon=\bar\partial+\varepsilon^{-1}\partial f\wedge$ is conjugate, by $\alpha\mapsto\varepsilon^p\alpha$, to the Koszul--Dolbeault operator $\bar\partial+\partial f\wedge$, whose cohomology for an isolated singularity is $M_f\,dz$. The twisted de Rham operator $d+\varepsilon^{-1}df\wedge=e^{-f/\varepsilon}de^{f/\varepsilon}$, by contrast, is conjugate to $d$ on unrestricted smooth forms, so that seeing $M_f$ requires algebraic forms, rapid decay, or a fixed $L^2$ domain; this is where the lattice enters. In the algebraic setting, the corresponding irregular Hodge filtration degenerates \cite{EsnaultSabbahYu2017}, its jumps are again actual rational numbers, and Harder and Lee prove that, for stacky Clarke dual pairs, the resulting orbifold irregular Hodge numbers are exchanged by duality \cite[Theorems~1.1 and~1.3]{HarderLee2024IrregularHodge}; see also \cite{Harder2021HodgeLG}.

\begin{example}[Scaling for $z^N$]\label{ex:zN-witten}
Let $f=z^N$ on $\mathbb C$, so that $M_f=\mathbb C[z]/(z^{N-1})$. Harmonic representatives of $\bar\partial_\varepsilon$ concentrate at the scale $|z|\asymp|\varepsilon|^{1/N}$, and a degree-$j$ representative ($0\le j\le N-2$) has leading part proportional to $\varepsilon^{-1}z^j\,dz$; including the area element $|z|^2\,d^2w$ after $z=|\varepsilon|^{1/N}w$, its squared $L^2$-norm scales as
\[
 \frac{|z|^{2j}|z|^2}{|\varepsilon|^2}\Big|_{|z|\sim|\varepsilon|^{1/N}}=|\varepsilon|^{2\left(\frac{j+1}N-1\right)} .
\]
Hence the filtration by the order of growth of the norm recovers the spectrum $\{\tfrac{j+1}N\}$, as actual numbers, of width $1-\tfrac2N$, and the bound by dimension is visible as the contribution of the area element. Making this heuristic rigorous requires constructing the normalized $L^2$ harmonic forms and controlling their decay.
\end{example}

For a real Morse function $g$ on a compact Riemannian manifold, Witten's theorem \cite{witten1982} is the model of such statements: as $\varepsilon\to0^+$, the spectrum of the Laplacian of $d_\varepsilon=e^{-g/\varepsilon}de^{g/\varepsilon}$ splits into a bounded low-energy part and a part tending to infinity, and the low-energy subspace has dimension equal to the number of critical points and is spanned by Gaussian quasimodes, from which the Morse inequalities follow. For degenerate critical sets, the natural replacement is the Conley index, which leads to the following problem.

\begin{problem}\label{conj:conley-witten}
For a real-analytic function whose compact critical set is an isolated invariant set of the negative gradient flow, with an index pair $(N,L)$ and Conley cohomology $H^\bullet(N,L;\mathbb R)$ \cite{Conley1978IsolatedInvariantSets}, construct finite-dimensional low-energy spaces for $d+\varepsilon^{-1}dg\wedge$ with elliptic boundary conditions, together with comparison maps to $H^\bullet(N,L)$ whose transported norms have power-law growth defining a filtration independent of the index pair.
\end{problem}

A solution would give, for degenerate and non-isolated critical loci, the analytic counterpart of the growth filtration of Definition~\ref{def:dimension}, with the dimension bound coming from local scaling; this is the analytic content of Conjecture~\ref{lem:dimension-bound}.

\section{Spectral dimension in families and a conditional obstruction}
\label{sec:stratification}\label{sec:rationality-criterion}

To extract a birational invariant from $\dim_{\mathrm{spec}}$, we must follow it across $B_X$. Recall that the number $\#(b)$ of distinct eigenvalues of $\boldsymbol\kappa_b$ is lower semicontinuous, with strata cut out by subresultants of the characteristic polynomial (Chapter~\ref{chap:atoms}), and that when eigenvalues collide, spectral molecules (Section~\ref{sec:molecule-molecules}) retain the local $F$-bundle factor of the cluster. The classical limit of Section~\ref{sec:spectral-dimension} suggests that spectral dimensions can only drop when a cluster separates; notice that Proposition~\ref{prop:exp-classes-constant} gives constancy of classes, but not of the representatives selected by $L_b$. We therefore formulate the following conjecture.

\begin{conjecture}\label{lem:spectral-usc}
Suppose the A-model connection is of unramified exponential type with rational residues throughout a deformation. Whenever an eigenvalue $\lambda$ of $\boldsymbol\kappa_b$ splits, inside a limiting spectral molecule, into a cluster $\{\lambda_1',\ldots,\lambda_r'\}$, each nearby branch satisfies $\dim_{\mathrm{spec}}(\lambda_j')\le\dim_{\mathrm{spec}}(\lambda)$.
\end{conjecture}

If Conjecture~\ref{lem:spectral-usc} holds and every eigenvalue at a nearby point lies in a cluster limiting to an eigenvalue at $b$, the maximal spectral dimension at the nearby point is at most the maximum at $b$; this is the A-model analogue of the semicontinuity of the spectrum. Notice that growth orders depend on the extension across $u=0$, so that they are preserved only by gauge equivalences invertible there, such as the comparison isomorphisms, and isomonodromy of the localized connection, which controls classes and Stokes data, is not enough. On each chosen connected component of $B_X^{\mathsf{Hod}}$, we therefore assume \emph{generic constancy}: on a dense analytic open subset the multiset $\{\!\{\dim_{\mathrm{spec}}(\lambda)\}\!\}$ is constant, and we write $\delta^{\max}_{\mathrm{spec}}(X)$ for its maximum. For instance, the small-quantum value $\tfrac53$ of the cubic threefold equals $\delta^{\max}_{\mathrm{spec}}(X)$ if generic constancy holds on the component through the small-quantum point, which is generic by its cyclicity determinant.

\begin{conjecture}\label{lem:dimension-bound}
Let $Y$ be a smooth projective variety of dimension $d$ satisfying unramified exponential type, rational residues, and generic constancy on the chosen Hodge-fixed component. Then every growth order of the quantum connection on $L_b$, after removing exponential factors, lies in $[-\tfrac d2,\tfrac d2]$, and consequently $\delta^{\max}_{\mathrm{spec}}(Y)\le d$.
\end{conjecture}

\begin{theorem}\label{thm:rationality-criterion}
Fix $n\ge2$. Assume, for smooth projective varieties of dimension at most $n$:
\begin{enumerate}[label=(\roman*)]
\item unramified exponential type, rational residues, and generic constancy on the chosen Hodge-fixed components, with the component of $\mathbb P^n$ containing the small-quantum simple-spectrum locus;
\item the bound $0\le\delta^{\max}_{\mathrm{spec}}(Y)\le\dim Y$ of Conjecture~\ref{lem:dimension-bound}; and
\item for every blowup $\widetilde Y=\operatorname{Bl}_ZY$ along a smooth center, the comparison domains of Theorem~\ref{thm:global-blowup} meet the generic Hodge-fixed loci of $\widetilde Y$, $Y$, and the copies of $Z$.
\end{enumerate}
If $X$ is a smooth projective $n$-fold with $\delta^{\max}_{\mathrm{spec}}(X)>n-2$, then $X$ is not rational.
\end{theorem}
\begin{proof}
Since the comparison isomorphism is regular and invertible at $u=0$, it preserves natural lattices and growth orders, so that, by (iii) and generic constancy, $\delta^{\max}_{\mathrm{spec}}(\widetilde Y)=\max\{\delta^{\max}_{\mathrm{spec}}(Y),\delta^{\max}_{\mathrm{spec}}(Z)\}$. A nontrivial center has $\dim Z\le n-2$, so by (ii) the inequality $\delta^{\max}_{\mathrm{spec}}>n-2$ holds for $\widetilde Y$ if and only if it holds for $Y$, and by weak factorization \cite{AKMW2002} it is a birational invariant among smooth projective $n$-folds. Finally, on $\mathbb P^n$ at a small-quantum point, $\det(\lambda-\boldsymbol\kappa)=\lambda^{n+1}-(n+1)^{n+1}q$ has $n+1$ simple roots, and Remark~\ref{rem:simple-exponent-zero} gives $\delta^{\max}_{\mathrm{spec}}(\mathbb P^n)=0\le n-2$.
\end{proof}

For the three examples of Section~\ref{sec:spectral-dimension}, the hypothesis of Theorem~\ref{thm:rationality-criterion} reads $\tfrac53>1$, $2>1$, and $3>2$, which are exactly the inequalities $\sigma>\dim-2$ of the Katzarkov--Kontsevich question. In dimension four, Cai, Harder, and Lee proved the corresponding statement for the $22$ families of smooth well-formed Fano weighted complete intersection fourfolds, with classes modulo $\mathbb Z$ and a separate analysis in each family. In general, Theorem~\ref{thm:rationality-criterion} reduces the question to the following expectations: that the spectral dimension of the relevant atom equals $\sigma$, which holds in all cases computed here; that the bound of Conjecture~\ref{lem:dimension-bound} holds; and that the standing hypotheses (i) and (iii) of the theorem hold, namely unramified exponential type, rational residues, and generic constancy on the chosen Hodge-fixed components, and comparison domains meeting the generic Hodge-fixed loci. Conjecture~\ref{lem:spectral-usc} supports, but does not by itself imply, generic constancy. These are precisely the points at which actual numbers must replace classes modulo $\mathbb Z$.


\backmatter

\bibliographystyle{amsplain}
\bibliography{main}

@book{Manin:Frobenius:1999,
  author = {Manin, Yuri I.},
  title = {{Frobenius} manifolds, quantum cohomology, and moduli spaces},
  series = {Colloquium Publications},
  volume = {47},
  publisher = {American Mathematical Society},
  address = {Providence, RI},
  year = {1999},
  isbn = {978-0-8218-1917-3}
}

@article{diFrancesco,
     author = {Di Francesco, Philippe and Itzykson, Claude},
     title = {Quantum intersection rings},
     journal = {Les rencontres physiciens-math\'ematiciens de Strasbourg---RCP25},
     note = {Expos\'e~8},
     pages = {153--226},
     year = {1994},
     publisher = {Institut de Recherche Math\'ematique Avanc\'ee, Universit\'e Louis Pasteur},
     volume = {46},
     url = {https://www.numdam.org/item/RCP25_1994__46__153_0/}
}

@incollection{Kontsevich:1995,
  author    = {Kontsevich, Maxim},
  title     = {Enumeration of rational curves via torus actions},
  booktitle = {The Moduli Space of Curves},
  editor    = {Dijkgraaf, Robbert H. and Faber, Carel and van der Geer, Gerard B. M.},
  series    = {Progress in Mathematics},
  volume    = {129},
  pages     = {335--368},
  publisher = {Birkh\"{a}user},
  address   = {Boston, MA},
  year      = {1995},
  isbn      = {9781461242642},
  doi       = {10.1007/978-1-4612-4264-2_12},
  eprint    = {hep-th/9405035},
  archivePrefix = {arXiv}
}

@article{Givental1996,
  author    = {Givental, Alexander B.},
  title     = {Equivariant {G}romov--{W}itten invariants},
  journal   = {International Mathematics Research Notices},
  volume    = {1996},
  number    = {13},
  pages     = {613--663},
  year      = {1996},
  doi       = {10.1155/S1073792896000414}
}

@book{CoxKatz:1999,
    AUTHOR = {Cox, David A. and Katz, Sheldon},
     TITLE = {Mirror symmetry and algebraic geometry},
    SERIES = {Mathematical Surveys and Monographs},
    VOLUME = {68},
 PUBLISHER = {American Mathematical Society, Providence, RI},
      YEAR = {1999},
}

@inproceedings{Witten:1991,
    AUTHOR = {Witten, Edward},
     TITLE = {Mirror manifolds and topological field theory},
 BOOKTITLE = {Essays on mirror manifolds},
    EDITOR = {Yau, Shing-Tung},
 PUBLISHER = {Int. Press, Hong Kong},
      YEAR = {1992},
     PAGES = {120--158},
}

@misc{ElaginSchneiderShinder,
  author = {Elagin, Alexey and Schneider, Julia and Shinder, Evgeny},
  title = {Atomic decompositions for derived categories of {$G$}-surfaces},
  year = {2025},
  note = {arXiv:2512.05064},
  eprint = {2512.05064},
  archivePrefix = {arXiv},
  primaryClass = {math.AG},
  url = {https://arxiv.org/abs/2512.05064}
}

@article{Kresch-Tschinke-Structure-and-Operations,
  author = {Kresch, Andrew and Tschinkel, Yuri},
  title = {Equivariant {Burnside} groups: structure and operations},
  journal = {Taiwanese Journal of Mathematics},
  volume = {29},
  number = {6},
  pages = {1507--1529},
  year = {2025},
  doi = {10.11650/tjm/250304}
}

@article{Kontsevich1996,
  title = {Quantum cohomology of a product},
  volume = {124},
  ISSN = {1432-1297},
  url = {http://dx.doi.org/10.1007/s002220050055},
  DOI = {10.1007/s002220050055},
  number = {1--3},
  journal = {Inventiones Mathematicae},
  publisher = {Springer Science and Business Media LLC},
  author = {Kontsevich, Maxim and Manin, Yuri I.},
  year = {1996},

  pages = {313--339},
  note = {With an appendix by Ralph Kaufmann}
}

@article{Kresch2022-Representation,
  title = {{Equivariant Burnside groups and representation theory}},
  volume = {28},
  ISSN = {1420-9020},
  url = {http://dx.doi.org/10.1007/s00029-022-00797-9},
  DOI = {10.1007/s00029-022-00797-9},
  number = {4},
  journal = {Selecta Mathematica},
  publisher = {Springer Science and Business Media LLC},
  author = {Kresch,  A. and Tschinkel,  Y.},
  year = {2022},

  pages = {81}
}

@article{Graber1999,
  title = {Localization of virtual classes},
  volume = {135},
  ISSN = {1432-1297},
  url = {http://dx.doi.org/10.1007/s002220050293},
  DOI = {10.1007/s002220050293},
  number = {2},
  journal = {Inventiones Mathematicae},
  publisher = {Springer Science and Business Media LLC},
  author = {Graber, Tom and Pandharipande, Rahul},
  year = {1999},

  pages = {487--518}
}

@article{Liu-Sheshmani,
  title = {Equivariant {Gromov--Witten} invariants of algebraic {GKM} manifolds},
  ISSN = {1815-0659},
  url = {http://dx.doi.org/10.3842/SIGMA.2017.048},
  DOI = {10.3842/sigma.2017.048},
  journal = {Symmetry, Integrability and Geometry: Methods and Applications},
  publisher = {SIGMA (Symmetry, Integrability and Geometry: Methods and Applications)},
  author = {Liu, Chiu-Chu Melissa and Sheshmani, Artan},
  year = {2017},
  volume = {13},
  pages = {048},
  note = {21 pages},

}

@article{Atiyah1984,
  title = {The moment map and equivariant cohomology},
  volume = {23},
  ISSN = {0040-9383},
  url = {http://dx.doi.org/10.1016/0040-9383(84)90021-1},
  DOI = {10.1016/0040-9383(84)90021-1},
  number = {1},
  journal = {Topology},
  publisher = {Elsevier BV},
  author = {Atiyah,  M.F. and Bott,  R.},
  year = {1984},
  pages = {1--28}
}

@article{Goresky1997,
  title = {Equivariant cohomology, {Koszul} duality, and the localization theorem},
  volume = {131},
  ISSN = {1432-1297},
  url = {http://dx.doi.org/10.1007/s002220050197},
  DOI = {10.1007/s002220050197},
  number = {1},
  journal = {Inventiones Mathematicae},
  publisher = {Springer Science and Business Media LLC},
  author = {Goresky, Mark and Kottwitz, Robert and MacPherson, Robert},
  year = {1998},

  pages = {25--83}
}

@misc{holmes2025computationsequivariantgromovwittentheory,
  author        = {Holmes, Daniel and Muratore, Giosu{\`e}},
  title         = {Computations in equivariant {Gromov--Witten} theory of {GKM} spaces},
  year          = {2025},
  note          = {arXiv:2509.07562v3},
  eprint        = {2509.07562},
  archivePrefix = {arXiv},
  primaryClass  = {math.AG},
  url           = {https://arxiv.org/abs/2509.07562}
}

@article{Kim2003,
  title = {Functoriality in intersection theory and a conjecture of {Cox}, {Katz}, and {Lee}},
  volume = {179},
  ISSN = {0022-4049},
  url = {http://dx.doi.org/10.1016/S0022-4049(02)00293-1},
  DOI = {10.1016/s0022-4049(02)00293-1},
  number = {1--2},
  journal = {Journal of Pure and Applied Algebra},
  publisher = {Elsevier BV},
  author = {Kim, Bumsig and Kresch, Andrew and Pantev, Tony},
  year = {2003},

  pages = {127--136}
}

@article{Edidin1998,
  title = {Equivariant intersection theory},
  volume = {131},
  ISSN = {1432-1297},
  url = {http://dx.doi.org/10.1007/s002220050214},
  DOI = {10.1007/s002220050214},
  number = {3},
  journal = {Inventiones Mathematicae},
  publisher = {Springer Science and Business Media LLC},
  author = {Edidin,  Dan and Graham,  William},
  year = {1998},

  pages = {595--634}
}

@article{Clemens1972,
  title = {The intermediate {Jacobian} of the cubic threefold},
  volume = {95},
  ISSN = {0003-486X},
  url = {http://dx.doi.org/10.2307/1970801},
  DOI = {10.2307/1970801},
  number = {2},
  journal = {Annals of Mathematics},
  publisher = {JSTOR},
  author = {Clemens, C. Herbert and Griffiths, Phillip A.},
  year = {1972},

  pages = {281--356}
}

@incollection{simpson1996hodgefiltrationnonabeliancohomology,
  author    = {Simpson, Carlos T.},
  title     = {The {Hodge} filtration on nonabelian cohomology},
  booktitle = {Algebraic Geometry---Santa Cruz 1995},
  series    = {Proceedings of Symposia in Pure Mathematics},
  volume    = {62, Part~2},
  pages     = {217--281},
  publisher = {American Mathematical Society},
  address   = {Providence, RI},
  year      = {1997},
  eprint    = {alg-geom/9604005},
  archivePrefix = {arXiv},
  doi       = {10.1090/pspum/062.2/1492538}
}

@article{pomerleano2024quantumconnectionfourierlaplacetransform,
  title = {The quantum connection, {Fourier--Laplace} transform, and families of {$A_\infty$}-categories},
  author = {Daniel Pomerleano and Paul Seidel},
  year = {2026},
  eprint = {2308.13567},
  archiveprefix = {arXiv},
  primaryclass = {math.SG},
  url = {https://arxiv.org/abs/2308.13567},
  journal = {Inventiones Mathematicae},
  volume = {246},
  pages = {405--577},
  doi = {10.1007/s00222-026-01435-3},
}

@misc{chen2024exponentialtypeconjecture,
  author        = {Chen, Zihong},
  title         = {On the exponential type conjecture},
  year          = {2026},
  note          = {Journal of the American Mathematical Society, electronically published ahead of issue assignment, doi:10.1090/jams/1089, arXiv:2409.03922},
  doi           = {10.1090/jams/1089},
  eprint        = {2409.03922},
  archivePrefix = {arXiv},
  primaryClass  = {math.SG},
  url           = {https://arxiv.org/abs/2409.03922}
}

@book{Seidel2008,
  author    = {Seidel, Paul},
  title     = {{Fukaya} categories and {Picard--Lefschetz} theory},
  series    = {Zurich Lectures in Advanced Mathematics},
  publisher = {European Mathematical Society (EMS)},
  address   = {Z\"urich},
  year      = {2008},
  doi = {10.4171/063}
}

@article{Iritani2009Gamma,
  author  = {Iritani, Hiroshi},
  title   = {An integral structure in quantum
             cohomology and mirror symmetry
             for toric orbifolds},
  journal = {Advances in Mathematics},
  volume  = {222},
  number  = {3},
  pages   = {1016--1079},
  year    = {2009},
  doi     = {10.1016/j.aim.2009.05.016}
}

@article{Orlov2004,
  author    = {Orlov, Dmitri O.},
  title     = {Triangulated categories of singularities and {D}-branes in {Landau--Ginzburg} models},
  journal   = {Proceedings of the Steklov Institute of Mathematics},
  volume    = {246},
  number    = {3},
  pages     = {227--248},
  year      = {2004}
}

@book{FOOO2009,
  author    = {Fukaya, Kenji and Oh, Yong-Geun and Ohta, Hiroshi and Ono, Kaoru},
  title     = {Lagrangian Intersection {Floer} Theory: Anomaly and Obstruction},
  series    = {AMS/IP Studies in Advanced Mathematics},
  volume    = {46},
  publisher = {American Mathematical Society and International Press},
  address   = {Providence, RI and Somerville, MA},
  year      = {2009}
}

@incollection{Auroux2014,
  author    = {Auroux, Denis},
  title     = {A beginner's introduction to {Fukaya} categories},
  booktitle = {Contact and Symplectic Topology},
  series    = {Bolyai Society Mathematical Studies},
  volume    = {26},
  publisher = {Springer},
  address   = {Berlin},
  pages     = {85--136},
  year      = {2014},
  doi = {10.1007/978-3-319-02036-5_3}
}

@misc{debarre2025gushelmukaivarieties,
  author        = {Debarre, Olivier},
  title         = {{Gushel--Mukai} varieties},
  year          = {2026},
  note          = {EMS Surveys in Mathematical Sciences, electronically published ahead of issue assignment, doi:10.4171/emss/125, arXiv:2001.03485v2},
  doi           = {10.4171/emss/125},
  eprint        = {2001.03485},
  archivePrefix = {arXiv},
  url           = {https://doi.org/10.4171/emss/125}
}

@inproceedings{Fukaya1993,
  author    = {Fukaya, Kenji},
  title     = {Morse homotopy, {$A^\infty$}-category, and {Floer} homologies},
  booktitle = {Proceedings of {GARC} Workshop on Geometry and Topology '93 ({S}eoul, 1993)},
  series    = {Lecture Notes in Math.},
  volume    = {18},
  publisher = {Seoul Nat. Univ.},
  address   = {Seoul},
  pages     = {1--102},
  year      = {1993}
}

@incollection{OrlovICM2006,
  author    = {Orlov, Dmitri},
  title     = {Derived categories of coherent sheaves and triangulated categories of singularities},
  booktitle = {Algebra, Arithmetic, and Geometry: In Honor of Yu. I. Manin},
  series    = {Progress in Mathematics},
  volume    = {270},
  pages     = {503--531},
  publisher = {Birkh\"auser},
  year      = {2009}
}

@incollection{Kuznetsov2010,
  author    = {Kuznetsov, Alexander},
  title     = {Derived categories of cubic fourfolds},
  booktitle = {Cohomological and Geometric Approaches to Rationality Problems},
  editor    = {Bogomolov, Fedor and Tschinkel, Yuri},
  series    = {Progress in Mathematics},
  volume    = {282},
  pages     = {219--243},
  publisher = {Birkh\"auser},
  year      = {2010},
  doi = {10.1007/978-0-8176-4934-0_9}
}

@article{AurouxKatzarkovOrlov2008,
  author    = {Auroux, Denis and Katzarkov, Ludmil and Orlov, Dmitri},
  title     = {Mirror symmetry for weighted projective planes and their noncommutative deformations},
  journal   = {Annals of Mathematics},
  volume    = {167},
  number    = {3},
  pages     = {867--943},
  year      = {2008},
  doi       = {10.4007/annals.2008.167.867}
}

@article{Bridgeland2007,
  author    = {Bridgeland, Tom},
  title     = {Stability conditions on triangulated categories},
  journal   = {Annals of Mathematics},
  volume    = {166},
  number    = {2},
  pages     = {317--345},
  year      = {2007},
  doi       = {10.4007/annals.2007.166.317}
}

@article{Ruan1995,
  author    = {Ruan, Yongbin and Tian, Gang},
  title     = {A mathematical theory of quantum cohomology},
  journal   = {Journal of Differential Geometry},
  volume    = {42},
  number    = {2},
  pages     = {259--367},
  year      = {1995},
  doi       = {10.4310/jdg/1214457234},
}

@article{Ruan1996,
  author    = {Ruan, Yongbin},
  title     = {Topological sigma model and {D}onaldson-type invariants
               in {G}romov theory},
  journal   = {Duke Mathematical Journal},
  volume    = {83},
  number    = {2},
  pages     = {461--500},
  year      = {1996},
  doi       = {10.1215/S0012-7094-96-08316-7},
}

@inproceedings{Batyrev:1997hj,
    author = "Batyrev, V. V.",
    title = "{Stringy {Hodge} numbers of varieties with {Gorenstein} canonical singularities}",
    booktitle = "{Integrable Systems and Algebraic Geometry (Kobe/Kyoto, 1997)}",
    publisher = "World Scientific",
    address = "River Edge, NJ",
    pages = "1--32",
    year = "1998"
}

@article{Jarvis2005,
  title = {Pointed admissible {$G$}-covers and {$G$}-equivariant cohomological field theories},
  volume = {141},
  ISSN = {1570-5846},
  url = {http://dx.doi.org/10.1112/S0010437X05001284},
  DOI = {10.1112/s0010437x05001284},
  number = {4},
  journal = {Compositio Mathematica},
  publisher = {Wiley},
  author = {Jarvis,  T. J. and Kaufmann,  R. and Kimura,  T.},
  year = {2005},

  pages = {926--978}
}

@incollection{Dolgachev2009,
  author = {Dolgachev, Igor V. and Iskovskikh, Vasily A.},
  title = {Finite Subgroups of the Plane {Cremona} Group},
  booktitle = {Algebra, Arithmetic, and Geometry: In Honor of Yu. I. Manin. Vol. I},
  editor = {Tschinkel, Yuri and Zarhin, Yuri},
  series = {Progress in Mathematics},
  volume = {269},
  publisher = {Birkh{\"a}user},
  pages = {443--548},
  year = {2009},
  doi = {10.1007/978-0-8176-4745-2_11}
}

@inproceedings{Galkin-Iritani-Gamma-via-Mirror,
  title = {Gamma conjecture via mirror symmetry},
year={2019},
  ISSN = {0920-1971},
  url = {http://dx.doi.org/10.2969/aspm/08310055},
  DOI = {10.2969/aspm/08310055},
  booktitle = {{Primitive Forms and Related Subjects --- Kavli IPMU 2014}},
  publisher = {{Mathematical Society of Japan}},
  author = {Galkin,  S. and Iritani,  H.},
  pages = {55--115}
}

@misc{hori2000mirrorsymmetry,
  author        = {Hori, Kentaro and Vafa, Cumrun},
  title         = {Mirror symmetry},
  year          = {2000},
  note          = {arXiv:hep-th/0002222},
  eprint        = {hep-th/0002222},
  archivePrefix = {arXiv},
  primaryClass  = {hep-th},
  url           = {https://arxiv.org/abs/hep-th/0002222}
}

@article{LupercioMCKay2004,
  title = {{The global McKay-Ruan correspondence via motivic integration}},
  volume = {36},
  ISSN = {1469-2120},
  url = {http://dx.doi.org/10.1112/S002460930300290X},
  DOI = {10.1112/s002460930300290x},
  number = {4},
  journal = {Bulletin of the London Mathematical Society},
  publisher = {Wiley},
  author = {E. Lupercio and M. Poddar},
  year = {2004},

  pages = {509--515}
}

@article{DIXON1985678,
title = {Strings on orbifolds},
journal = {Nuclear Physics B},
volume = {261},
pages = {678-686},
year = {1985},
issn = {0550-3213},
doi = {10.1016/0550-3213(85)90593-0},
url = {https://www.sciencedirect.com/science/article/pii/0550321385905930},
author = {L. Dixon and J.A. Harvey and C. Vafa and E. Witten}
}

@article{DIXON1986285,
title = {Strings on orbifolds ({II})},
journal = {Nuclear Physics B},
volume = {274},
number = {2},
pages = {285-314},
year = {1986},
issn = {0550-3213},
doi = {10.1016/0550-3213(86)90287-7},
url = {https://www.sciencedirect.com/science/article/pii/0550321386902877},
author = {L. Dixon and J. Harvey and C. Vafa and E. Witten}
}

@article{JanosEDemailly,
     author = {Demailly, Jean-Pierre and Koll\'ar, J\'anos},
     title = {Semi-continuity of complex singularity exponents and {K\"ahler-Einstein} metrics on {Fano} orbifolds},
     journal = {Annales scientifiques de l'\'Ecole Normale Sup\'erieure},
     pages = {525--556},
     publisher = {Elsevier},
     volume = {Ser. 4, 34},
     number = {4},
     year = {2001},
     doi = {10.1016/s0012-9593(01)01069-2},
     zbl = {0994.32021},
     language = {en},
     url = {http://www.numdam.org/articles/10.1016/s0012-9593(01)01069-2/}
}

@Article{Budur2003,
author={Budur, Nero},
title={On {Hodge} spectrum and multiplier ideals},
journal={Mathematische Annalen},
year={2003},

volume={327},
number={2},
pages={257-270},
issn={1432-1807},
doi={10.1007/s00208-003-0450-9},
url={https://doi.org/10.1007/s00208-003-0450-9}
}

@misc{kraft2018,
  author        = {Kraft, Hanspeter},
  title         = {Regularization of rational group actions},
  year          = {2018},
  note          = {arXiv:1808.08729},
  eprint        = {1808.08729},
  archivePrefix = {arXiv},
  primaryClass  = {math.AG},
  url           = {https://arxiv.org/abs/1808.08729}
}

@incollection{Iritani,
  author    = {Iritani, Hiroshi},
  title     = {Ruan's conjecture and integral structures in quantum cohomology},
  booktitle = {New Developments in Algebraic Geometry, Integrable Systems and Mirror Symmetry},
  series    = {Advanced Studies in Pure Mathematics},
  volume    = {59},
  pages     = {111--166},
  publisher = {Mathematical Society of Japan},
  year      = {2010},
  doi       = {10.2969/aspm/05910111},
  eprint    = {0809.2749},
  archivePrefix = {arXiv},
  url       = {https://arxiv.org/abs/0809.2749}
}

@article{IritaniDiscrepant,
  title = {Global Mirrors and Discrepant Transformations for Toric {Deligne--Mumford} Stacks},
  ISSN = {1815-0659},
  url = {http://dx.doi.org/10.3842/SIGMA.2020.032},
  DOI = {10.3842/sigma.2020.032},
  journal = {Symmetry,  Integrability and Geometry: Methods and Applications},
  publisher = {SIGMA (Symmetry,  Integrability and Geometry: Methods and Application)},
  author = {Iritani,  Hiroshi},
  year = {2020},

  volume = {16},
  pages = {032}
}

@article{hinault2024decompositionframingfbundlesapplications,
  title = {Decomposition and framing of {$F$}-bundles and applications to quantum cohomology},
  author = {Thorgal Hinault and Tony Yue Yu and Chi Zhang and Shaowu Zhang},
  year = {2026},
  journal = {Proceedings of the London Mathematical Society},
  url = {https://arxiv.org/abs/2411.02266},
  volume = {133},
  number = {3},
  pages = {e70209},
  doi = {10.1112/plms.70209},
  eprint = {2411.02266},
  archiveprefix = {arXiv},
}

@misc{iritani2024quantumcohomologyprojectivebundles,
  author        = {Iritani, Hiroshi and Koto, Yuki},
  title         = {Quantum cohomology of projective bundles},
  year          = {2023},
  note          = {To appear in Geometry \& Topology, arXiv:2307.03696v4 (31 January 2026)},
  eprint        = {2307.03696},
  archivePrefix = {arXiv},
  primaryClass  = {math.AG},
  url           = {https://arxiv.org/abs/2307.03696v4}
}

@article{ThomasReichelt2017,
  title = {Non-affine {Landau--Ginzburg} models and intersection cohomology},
  volume = {50},
  ISSN = {1873-2151},
  url = {http://dx.doi.org/10.24033/asens.2330},
  DOI = {10.24033/asens.2330},
  number = {3},
  journal = {Annales Scientifiques de l'{\'E}cole Normale Sup{\'e}rieure},
  publisher = {Societe Mathematique de France},
  author = {Thomas Reichelt and Christian Sevenheck},
  year = {2017},
  pages = {665--753}
}

@article{behrend1999product,
  title={The product formula for {Gromov--Witten} invariants},
  author={Behrend, Kai},
  journal={Journal of Algebraic Geometry},
  volume={8},
  pages={529--541},
  year={1999}
}

@article{Mukai1989Biregular,
  author  = {Mukai, Shigeru},
  title   = {Biregular classification of {Fano} 3-folds and {Fano} manifolds of coindex 3},
  journal = {Proceedings of the National Academy of Sciences of the USA},
  volume  = {86},
  number  = {9},
  pages   = {3000--3002},
  year    = {1989},
  doi     = {10.1073/pnas.86.9.3000}
}

@book{lazarsfeld2004positivity,
  author    = {Lazarsfeld, Robert},
  title     = {Positivity in Algebraic Geometry {II}: Positivity for Vector Bundles, and Multiplier Ideals},
  series    = {Ergebnisse der Mathematik und ihrer Grenzgebiete},
  volume    = {49},
  publisher = {Springer},
  address   = {Berlin},
  year      = {2004},
  doi       = {10.1007/978-3-642-18810-7}
}

@incollection{Pandharipande1998,
     author = {Pandharipande, Rahul},
     title = {Rational curves on hypersurfaces},
     booktitle = {S\'eminaire Bourbaki, vol.~1997/98, expos\'es 835--849},
     series = {Ast\'erisque},
     note = {Expos\'e~848},
     pages = {307--340},
     year = {1998},
     publisher = {Soci\'et\'e math\'ematique de France},
     number = {252},
     zbl = {0932.14029},
     url = {https://www.numdam.org/item/SB_1997-1998__40__307_0/}
}

@misc{benedetti2026quantumcohomologyirrationalitygushelmukai,
  author        = {Benedetti, Vladimiro and Manivel, Laurent and Perrin, Nicolas},
  title         = {Quantum cohomology and irrationality of {Gushel--Mukai} fourfolds},
  year          = {2026},
  note          = {arXiv:2603.17487v2},
  eprint        = {2603.17487},
  archivePrefix = {arXiv},
  primaryClass  = {math.AG},
  url           = {https://arxiv.org/abs/2603.17487}
}

@article{Iritani2007,
  author        = {Iritani, Hiroshi},
  title         = {Convergence of quantum cohomology
                   by quantum {L}efschetz},
  journal       = {Journal f{\"u}r die reine
                   und angewandte Mathematik},
  volume        = {610},
  pages         = {29--69},
  year          = {2007},
  doi           = {10.1515/CRELLE.2007.067},
  eprint        = {math/0506236},
  archivePrefix = {arXiv},
  url           = {https://arxiv.org/abs/math/0506236}
}

@article{FedorBogomolov2013,
author = {Bogomolov, F. and Prokhorov, Y.},
journal = {Central European Journal of Mathematics},
note = {Now \emph{Open Mathematics}},
language = {eng},
number = {12},
pages = {2099-2105},
title = {{On stable conjugacy of finite subgroups of the plane Cremona group, I}},
url = {http://eudml.org/doc/269556},
volume = {11},
year = {2013},
}

@Article{Chen2004,
author={W. Chen
and Y. Ruan},
title={A New Cohomology Theory of Orbifold},
journal={Communications in Mathematical Physics},
year={2004},

volume={248},
number={1},
pages={1-31},
issn={1432-0916},
doi={10.1007/s00220-004-1089-4},
url={https://doi.org/10.1007/s00220-004-1089-4}
}

@article{satake1956generalization,
  title={On a generalization of the notion of manifold},
  author={Satake, I.},
  journal={Proceedings of the National Academy of Sciences},
  volume={42},
  number={6},
  pages={359--363},
  year={1956},
  publisher={Proceedings of the National Academy of Sciences},
  doi={10.1073/pnas.42.6.359},
  url={https://doi.org/10.1073/pnas.42.6.359}
}

@misc{guere2026irrationalitycubicfourfolds,
  author        = {Gu{\'e}r{\'e}, J{\'e}r{\'e}my},
  title         = {On the irrationality of cubic fourfolds},
  year          = {2026},
  eprint        = {2603.04518},
  archivePrefix = {arXiv},
  primaryClass  = {math.AG},
  note          = {arXiv:2603.04518, Version~2, 4 September 2026},
  url           = {https://arxiv.org/abs/2603.04518}
}

@article{Hertling-Manin,
    author = {Hertling, Claus and Manin, Yuri I.},
    title = {Weak {Frobenius} manifolds},
    journal = {International Mathematics Research Notices},
    volume = {1999},
    number = {6},
    pages = {277--286},
    year = {1999},
    issn = {1073-7928},
    doi = {10.1155/S1073792899000148},
    url = {https://doi.org/10.1155/S1073792899000148},
    eprint = {math/9810132},
  archivePrefix = {arXiv},
}

@article{HertlingManinTeleman2009,
  author    = {C. Hertling and Y. I. Manin and C. Teleman},
  title     = {An update on semisimple quantum cohomology and {$F$}-manifolds},
  journal   = {Tr. Mat. Inst. Steklova},
  volume    = {264},
  pages     = {69--76},
  year      = {2009}
}

@article{CSabbah,
     author = {Sabbah, Claude},
     title = {Non-commutative {Hodge} structures},
     journal = {Annales de l'Institut Fourier},
     pages = {2681--2717},
     publisher = {Association des Annales de l{\textquoteright}institut Fourier},
     volume = {61},
     number = {7},
     year = {2011},
     doi = {10.5802/aif.2790},
     url = {http://www.numdam.org/articles/10.5802/aif.2790/}
}

@incollection{KatzarkovKontsevichPantev2008,
  author    = {Katzarkov, Ludmil and Kontsevich, Maxim and Pantev, Tony},
  title     = {Hodge theoretic aspects of mirror symmetry},
  booktitle = {From Hodge Theory to Integrability and TQFT {$tt^*$}-Geometry},
  series    = {Proceedings of Symposia in Pure Mathematics},
  volume    = {78},
  pages     = {87--174},
  publisher = {American Mathematical Society},
  address   = {Providence, RI},
  year      = {2008},
  doi       = {10.1090/pspum/078/2483750},
  eprint    = {0806.0107},
  archivePrefix = {arXiv}
}

@article{Deligne-HodgeII,
     author = {Deligne, P.},
     title = {Th\'eorie de {Hodge} : {II}},
     journal = {Publications Math\'ematiques de l'IH\'ES},
     pages = {5--57},
     publisher = {Institut des Hautes \'Etudes Scientifiques},
     volume = {40},
     year = {1971},
     mrnumber = {58 \#16653a},
     zbl = {0219.14007},
     language = {fr},
     url = {http://www.numdam.org/item/PMIHES_1971__40__5_0/}
}

@InProceedings{Kontsevich-HMS,
author="Kontsevich, M.",
editor="Chatterji, S. D.",
title="Homological Algebra of Mirror Symmetry",
booktitle="Proceedings of the International Congress of Mathematicians",
year="1995",
publisher="Birkh{\"a}user Basel",
address="Basel",
pages="120--139",
isbn="978-3-0348-9078-6"
}

@article{kontsevich2021equivariant,
  author = {Kontsevich, M. and Pestun, V. and Tschinkel, Y.},
  title = {Equivariant birational geometry and modular symbols},
  journal = {Journal of the European Mathematical Society},
  volume = {25},
  number = {1},
  pages = {153--202},
  year = {2023},
  publisher = {European Mathematical Society - EMS - Publishing House GmbH},
  doi = {10.4171/jems/1170},
}

@article{Kontsevich2019,
author={Kontsevich, M.
and Tschinkel, Y.},
title={Specialization of birational types},
journal={Inventiones mathematicae},
year={2019},

volume={217},
number={2},
pages={415-432},
issn={1432-1297},
doi={10.1007/s00222-019-00870-9},
url={https://doi.org/10.1007/s00222-019-00870-9}
}

@incollection{Dubrovin1999,
  author = {Dubrovin, Boris},
  editor = {Conte, Robert},
  title = {{Painlev{\'e}} transcendents in two-dimensional topological field theory},
  booktitle = {The Painlev{\'e} Property: One Century Later},
  year = {1999},
  publisher = {Springer New York},
  address = {New York, NY},
  pages = {287--412},
  isbn = {978-1-4612-1532-5},
  doi = {10.1007/978-1-4612-1532-5_6},
  url = {https://doi.org/10.1007/978-1-4612-1532-5_6},
}

@article{AKMW2002,
  author    = {Abramovich, Dan and Karu, Kalle and Matsuki, Kenji and W\l{}odarczyk, Jaros\l{}aw},
  title     = {Torification and factorization of birational maps},
  journal   = {Journal of the American Mathematical Society},
  volume    = {15},
  number    = {3},
  pages     = {531--572},
  year      = {2002}
}

@article{ArtinMumford1972,
  author    = {Artin, Michael and Mumford, David},
  title     = {Some elementary examples of unirational varieties which are not rational},
  journal   = {Proceedings of the London Mathematical Society},
  volume    = {25},
  pages     = {75--95},
  year      = {1972}
}

@article{Voisin2015,
  author    = {Voisin, Claire},
  title     = {Unirational threefolds with no universal codimension 2 cycle},
  journal   = {Inventiones Mathematicae},
  volume    = {201},
  pages     = {207--237},
  year      = {2015}
}

@article{ColliotThelene2016,
  author    = {Colliot-Th\'el\`ene, Jean-Louis and Pirutka, Alena},
  title     = {Hypersurfaces quartiques de dimension 3: non-rationalit\'e stable},
  journal   = {Annales Scientifiques de l'\'Ecole Normale Sup\'erieure},
  volume    = {49},
  pages     = {371--397},
  year      = {2016}
}

@article{DebKuznGM2021,
  author    = {Debarre, Olivier and Kuznetsov, Alexander},
  title     = {{Gushel--Mukai} varieties: classification and birationalities},
  journal   = {Algebraic Geometry},
  volume    = {5},
  number    = {1},
  pages     = {15--76},
  year      = {2018},
  doi       = {10.14231/AG-2018-002}
}

@article{Tschinkel2024,
  title = {Equivariant birational geometry of linear actions},
  volume = {11},
  ISSN = {2308-216X},
  url = {http://dx.doi.org/10.4171/EMSS/82},
  DOI = {10.4171/emss/82},
  number = {2},
  journal = {EMS Surveys in Mathematical Sciences},
  publisher = {European Mathematical Society - EMS - Publishing House GmbH},
  author = {Tschinkel,Y. and Yang, K. and Zhang,Z.},
  year = {2024},

  pages = {235--276}
}

@book{adem_leida_ruan_2007,
  author    = {Adem, Alejandro and Leida, Johann and Ruan, Yongbin},
  title     = {Orbifolds and Stringy Topology},
  series    = {Cambridge Tracts in Mathematics},
  volume    = {171},
  publisher = {Cambridge University Press},
  address   = {Cambridge},
  year      = {2007},
  doi       = {10.1017/CBO9780511543081}
}

@article{Kontsevich1994,
  title = {{Gromov--Witten} classes, quantum cohomology, and enumerative geometry},
  volume = {164},
  ISSN = {1432-0916},
  url = {http://dx.doi.org/10.1007/BF02101490},
  DOI = {10.1007/bf02101490},
  number = {3},
  journal = {Communications in Mathematical Physics},
  publisher = {Springer Science and Business Media LLC},
  author = {Kontsevich, Maxim and Manin, Yuri I.},
  year = {1994},

  pages = {525--562}
}

@article{GALKIN2015238,
title = {Derived categories of {Keum}'s fake projective planes},
journal = {Advances in Mathematics},
volume = {278},
pages = {238--253},
year = {2015},
issn = {0001-8708},
doi = {10.1016/j.aim.2015.03.001},
url = {https://www.sciencedirect.com/science/article/pii/S0001870815000687},
author = {Sergey Galkin and Ludmil Katzarkov and Anton Mellit and Evgeny Shinder}
}

@article{kresch2019birational,
  title = {Birational types of algebraic orbifolds},
  volume = {212},
  ISSN = {1064-5616},
  url = {http://dx.doi.org/10.1070/sm9386},
  DOI = {10.1070/sm9386},
  number = {3},
  journal = {Sbornik: Mathematics},
  publisher = {Steklov Mathematical Institute},
  author = {Kresch,  A. and Tschinkel,  Y.},
  year = {2021},

  pages = {319--331}
}

@incollection{Kresch,
  author = {Kresch, Andrew},
  title = {On the geometry of {Deligne--Mumford} stacks},
  booktitle = {Algebraic Geometry---Seattle 2005. Part 1},
  series = {Proceedings of Symposia in Pure Mathematics},
  volume = {80},
  pages = {259--271},
  publisher = {American Mathematical Society},
  address = {Providence, RI},
  year = {2009}
}

@misc{kresch2023birational,
  author        = {Kresch, Andrew and Tschinkel, Yuri},
  title         = {Birational geometry of {Deligne--Mumford} stacks},
  year          = {2025},
  note          = {To appear in \emph{Ann. Sc. Norm. Super. Pisa Cl. Sci. (5)}, DOI: 10.2422/2036-2145.202405\_011, arXiv:2312.14061},
  doi           = {10.2422/2036-2145.202405_011},
  eprint        = {2312.14061},
  archivePrefix = {arXiv},
  primaryClass  = {math.AG}
}

@article{Zariski1958,
  author = {Zariski, Oscar},
  title = {On {Castelnuovo}'s criterion of rationality {$p_{a} = P_{2} = 0$} of an algebraic surface},
  journal = {Illinois Journal of Mathematics},
  volume = {2},
  number = {3},
  pages = {303--315},
  year = {1958},
  ISSN = {0019-2082},
  DOI = {10.1215/ijm/1255454536},
  url = {http://dx.doi.org/10.1215/ijm/1255454536}
}

@article{ASENS_1977_4_10_3_309_0,
     author = {Beauville, A.},
     title = {Vari\'et\'es de {Prym} et jacobiennes interm\'ediaires},
     journal = {Annales scientifiques de l'\'Ecole Normale Sup\'erieure},
     pages = {309--391},
     publisher = {Elsevier},
     volume = {4e s{\'e}rie, 10},
     number = {3},
     year = {1977},
     doi = {10.24033/asens.1329},
     zbl = {0368.14018},
     language = {fr}
}

@article{Wlodarczyk2000,
    author    = {W{\l}odarczyk, J.},
    title     = {Birational cobordisms and factorization of birational maps},
    journal   = {Journal of Algebraic Geometry},
    volume    = {9},
    number    = {3},
    pages     = {425--449},
    year      = {2000}
}

@book{Tabuada2015-tu,
  author    = {Tabuada, Gon{\c{c}}alo},
  title     = {Noncommutative Motives},
  series    = {University Lecture Series},
  volume    = {63},
  publisher = {American Mathematical Society},
  address   = {Providence, RI},
  year      = {2015}
}

@incollection{Kontsevich2008,
  title = {{Notes on $A_{\infty}$-Algebras, $A_{\infty}$-Categories and Non-Commutative Geometry}},
  isbn = {9783540680307},
  issn = {1616-6361},
  url = {http://dx.doi.org/10.1007/978-3-540-68030-7_6},
  doi = {10.1007/978-3-540-68030-7_6},
  booktitle = {Homological Mirror Symmetry},
  publisher = {Springer Berlin Heidelberg},
  author = {Kontsevich,  M. and Soibelman,  Y.},
  year = {2008},
  pages = {1--67},
}

@book{Voisin_2002,
  author    = {Voisin, Claire},
  title     = {Hodge Theory and Complex Algebraic Geometry {I}},
  series    = {Cambridge Studies in Advanced Mathematics},
  volume    = {76},
  publisher = {Cambridge University Press},
  address   = {Cambridge},
  year      = {2002},
  isbn      = {9780521802604},
  doi       = {10.1017/CBO9780511615344},
  note      = {Translated by Leila Schneps}
}

@misc{bergh2019functorialdestackificationweakfactorization,
  author        = {Bergh, Daniel and Rydh, David},
  title         = {Functorial destackification and weak factorization of orbifolds},
  year          = {2019},
  note          = {arXiv:1905.00872},
  eprint        = {1905.00872},
  archivePrefix = {arXiv},
  primaryClass  = {math.AG},
  url           = {https://arxiv.org/abs/1905.00872}
}

@article{BERGH2018193,
title = {Weak factorization and the {Grothendieck} group of {Deligne--Mumford} stacks},
journal = {Advances in Mathematics},
volume = {340},
pages = {193-210},
year = {2018},
issn = {0001-8708},
doi = {10.1016/j.aim.2018.09.030},
url = {https://www.sciencedirect.com/science/article/pii/S0001870818303682},
author = {D. Bergh}
}

@incollection{kresch2022burnside,
author={Kresch, A.
and Tschinkel, Y.},
editor={Albano, Alberto
and Aluffi, Paolo
and Bolognesi, Michele
and Casagrande, Cinzia
and Colombo, Elisabetta
and Conte, Alberto
and Grassi, Antonella
and Pedrini, Claudio
and Pirola, Gian Pietro
and Verra, Alessandro},
title={{Burnside Groups and Orbifold Invariants of Birational Maps}},
bookTitle={{Perspectives on Four Decades of Algebraic Geometry, Volume 2: In Memory of Alberto Collino}},
series={Progress in Mathematics},
year={2025},
publisher={Springer Nature Switzerland},
address={Cham},
pages={433--446},
isbn={978-3-031-66234-8},
doi={10.1007/978-3-031-66234-8_11},
url={https://doi.org/10.1007/978-3-031-66234-8_11}
}

@article{behrend-fantechi1997,
  author    = {Behrend, Kai and Fantechi, Barbara},
  title     = {The intrinsic normal cone},
  journal   = {Inventiones Mathematicae},
  year      = {1997},
  volume    = {128},
  number    = {1},
  pages     = {45--88},
  doi       = {10.1007/s002220050136},
  eprint    = {alg-geom/9601010},
  archivePrefix = {arXiv}
}

@article{li-tian1998,
  author    = {Li, Jun and Tian, Gang},
  title     = {Virtual moduli cycles and {Gromov--Witten} invariants of algebraic varieties},
  journal   = {Journal of the American Mathematical Society},
  year      = {1998},
  volume    = {11},
  number    = {1},
  pages     = {119--174},
  doi       = {10.1090/S0894-0347-98-00250-1}
}

@misc{birkar2012lecturesbirationalgeometry,
  author        = {Birkar, Caucher},
  title         = {Lectures on birational geometry},
  year          = {2012},
  note          = {arXiv:1210.2670},
  eprint        = {1210.2670},
  archivePrefix = {arXiv},
  primaryClass  = {math.AG},
  url           = {https://arxiv.org/abs/1210.2670}
}

@incollection{fulton1997notesstablemapsquantum,
  author = {Fulton, William and Pandharipande, Rahul},
  title = {Notes on stable maps and quantum cohomology},
  booktitle = {Algebraic Geometry---Santa Cruz 1995},
  series = {Proceedings of Symposia in Pure Mathematics},
  volume = {62},
  number = {2},
  pages = {45--96},
  publisher = {American Mathematical Society},
  address = {Providence, RI},
  year = {1997},
  doi = {10.1090/pspum/062.2/1492534},
  eprint = {alg-geom/9608011},
  archivePrefix = {arXiv}
}

@misc{katzarkovpantevyu,
  author        = {Katzarkov, Ludmil and Kontsevich, Maxim and Pantev, Tony and Yu, Tony Yue},
  title         = {Birational invariants from {Hodge} structures and quantum multiplication},
  year          = {2025},
  note          = {arXiv:2508.05105v2, revised March 2026},
  eprint        = {2508.05105},
  archivePrefix = {arXiv},
  primaryClass  = {math.AG},
  url           = {https://arxiv.org/abs/2508.05105v2}
}

@article{Voisin2016StableBI,
  author = {Voisin, Claire},
  title = {Stable birational invariants and the {L{\"u}roth} problem},
  journal = {Surveys in Differential Geometry},
  volume = {21},
  pages = {313--342},
  year = {2016},
  url = {https://api.semanticscholar.org/CorpusID:15445320}
}

@Article{Hassett2016,
author={Hassett, Brendan and Kresch, Andrew and Tschinkel, Yuri},
title={{Stable rationality and conic bundles}},
journal={Mathematische Annalen},
year={2016},

volume={365},
number={3--4},
pages={1201-1217},
issn={1432-1807},
doi={10.1007/s00208-015-1292-y},
url={https://doi.org/10.1007/s00208-015-1292-y}
}

@book{blanc2017algebraic,
  title={Algebraic structures of groups of birational transformations},
  author={Blanc, J.},
  isbn={9781470426019},
  lccn={2016021970},
  series={Proceedings of Symposia in Pure Mathematics},
  url={https://books.google.com/books?id=1fCcDgAAQBAJ},
  year={2017},
  publisher={American Mathematical Society}
}

@article{demazure1970sous,
  title = {{Sous-groupes alg\'ebriques de rang maximum du groupe de Cremona}},
  author = {Demazure, M.},
  journal = {Annales scientifiques de l'{\'E}cole Normale Sup\'erieure},
  series = {Serie 4},
  volume = {3},
  number = {4},
  pages = {507-588},
  year = {1970},
  doi = {10.24033/asens.1201},
  url = {http://www.numdam.org/articles/10.24033/asens.1201/}
}

@article{cheltsov2024equivariant,
  author = {Cheltsov, Ivan and Tschinkel, Yuri and Zhang, Zhijia},
  title = {Equivariant geometry of singular cubic threefolds},
  journal = {Forum of Mathematics, Sigma},
  volume = {13},
  pages = {e9},
  year = {2025},
  doi = {10.1017/fms.2024.148},
  eprint = {2401.10974},
  archivePrefix = {arXiv},
  primaryClass = {math.AG}
}

@article{Coates+Ruan,
     author = {Coates, T. and Ruan, Y.},
     title = {Quantum {Cohomology} and {Crepant} {Resolutions:} {A} {Conjecture}},
     journal = {Annales de l'Institut Fourier},
     pages = {431--478},
     publisher = {Association des Annales de l{\textquoteright}institut Fourier},
     volume = {63},
     number = {2},
     year = {2013},
     doi = {10.5802/aif.2766},
     mrnumber = {3112518},
     zbl = {1275.53083},
     language = {en},
     url = {https://aif.centre-mersenne.org/articles/10.5802/aif.2766/}
}

@misc{iritani2023quantumcohomologyblowups,
  author        = {Iritani, Hiroshi},
  title         = {Quantum cohomology of blowups},
  year          = {2023},
  note          = {To appear in Kyoto Journal of Mathematics, arXiv:2307.13555},
  eprint        = {2307.13555},
  archivePrefix = {arXiv},
  primaryClass  = {math.AG},
  url           = {https://arxiv.org/abs/2307.13555}
}

@misc{Iritani2026BlowupNotes,
  author        = {Iritani, Hiroshi},
  title         = {Notes on the decomposition theorem for blowups},
  year          = {2026},
  note          = {arXiv:2604.10028},
  eprint        = {2604.10028},
  archivePrefix = {arXiv},
  primaryClass  = {math.AG},
  url           = {https://arxiv.org/abs/2604.10028}
}

@article{coates2008crepantresolutionconjecturetype,
  author  = {Coates, Tom and Corti, Alessio and Iritani, Hiroshi and Tseng, Hsian-Hua},
  title   = {Computing genus-zero twisted {Gromov--Witten} invariants},
  journal = {Duke Mathematical Journal},
  volume  = {147},
  number  = {3},
  pages   = {377--438},
  year    = {2009},
  doi     = {10.1215/00127094-2009-015},
  note    = {Appendix~A: The Crepant Resolution Conjecture for Type~{A} Surface Singularities (superseding arXiv:0704.2034)},
  eprint  = {math/0702234},
  archivePrefix = {arXiv}
}

@incollection{bryan2007crepantresolutionconjecture,
  author    = {Bryan, Jim and Graber, Tom},
  title     = {The {Crepant} {Resolution} {Conjecture}},
  booktitle = {Algebraic Geometry---{Seattle} 2005, Part 1},
  series    = {Proceedings of Symposia in Pure Mathematics},
  volume    = {80},
  pages     = {23--42},
  publisher = {American Mathematical Society},
  address   = {Providence, RI},
  year      = {2009},
  eprint    = {math/0610129},
  archivePrefix = {arXiv}
}

@misc{cavenaghi2026atomsmeetsymbols,
  author        = {Cavenaghi, Leonardo F. and Katzarkov, Ludmil and Kontsevich, Maxim},
  title         = {Atoms meet symbols},
  year          = {2026},
  note          = {arXiv:2509.15831v4, revised April 2026},
  eprint        = {2509.15831},
  archivePrefix = {arXiv},
  primaryClass  = {math.AG},
  url           = {https://arxiv.org/abs/2509.15831}
}

@article{Yasuda2004,
  title = {Twisted jets,  motivic measures and orbifold cohomology},
  volume = {140},
  ISSN = {1570-5846},
  url = {http://dx.doi.org/10.1112/S0010437X03000368},
  DOI = {10.1112/s0010437x03000368},
  number = {2},
  journal = {Compositio Mathematica},
  publisher = {Wiley},
  author = {Yasuda,  T.},
  year = {2004},

  pages = {396--422}
}

@article{Sanda2020,
  title = {An analogue of {Dubrovin}'s conjecture},
  volume = {70},
  ISSN = {1777-5310},
  url = {http://dx.doi.org/10.5802/aif.3321},
  DOI = {10.5802/aif.3321},
  number = {2},
  journal = {Annales de l'Institut Fourier},
  publisher = {Cellule MathDoc/CEDRAM},
  author = {Sanda, Fumihiko and Shamoto, Yota},
  year = {2020},
  pages = {621--682}
}

@article{Reichstein2002,
  title = {A birational invariant for algebraic group actions},
  volume = {204},
  ISSN = {0030-8730},
  url = {http://dx.doi.org/10.2140/pjm.2002.204.223},
  DOI = {10.2140/pjm.2002.204.223},
  number = {1},
  journal = {Pacific Journal of Mathematics},
  publisher = {Mathematical Sciences Publishers},
  author = {Reichstein,  Z. and Youssin,  B.},
  year = {2002},

  pages = {223--246}
}

@article{fantechi,
  author = {Fantechi, Barbara and G{\"o}ttsche, Lothar},
  title = {Orbifold cohomology for global quotients},
  journal = {Duke Mathematical Journal},
  volume = {117},
  number = {2},
  pages = {197--227},
  year = {2003},
  publisher = {Duke University Press},
  doi = {10.1215/S0012-7094-03-11721-4},
  URL = {https://doi.org/10.1215/S0012-7094-03-11721-4}
}

@article{Galkin,
author = {Galkin, Sergey and Golyshev, Vasily and Iritani, Hiroshi},
title = {{Gamma} classes and quantum cohomology of {Fano} manifolds: {Gamma} conjectures},
volume = {165},
journal = {Duke Mathematical Journal},
number = {11},
publisher = {Duke University Press},
pages = {2005--2077},
year = {2016},
doi = {10.1215/00127094-3476593},
URL = {https://doi.org/10.1215/00127094-3476593}
}

@incollection{deligne1982hodge,
  author    = {Deligne, Pierre},
  title     = {Hodge cycles on abelian varieties},
  booktitle = {Hodge Cycles, Motives, and Shimura Varieties},
  series    = {Lecture Notes in Mathematics},
  volume    = {900},
  pages     = {9--100},
  publisher = {Springer},
  address   = {Berlin},
  year      = {1982},
  note      = {Notes by J.S. Milne}
}

@incollection{DeligneMilne1982,
  author    = {Deligne, Pierre and Milne, James S.},
  title     = {Tannakian categories},
  booktitle = {Hodge Cycles, Motives, and Shimura Varieties},
  series    = {Lecture Notes in Mathematics},
  volume    = {900},
  pages     = {101--228},
  publisher = {Springer},
  address   = {Berlin},
  year      = {1982},
  doi       = {10.1007/978-3-540-38955-2_4}
}

@book{SaavedraRivano1972,
  author    = {Saavedra Rivano, Neantro},
  title     = {Cat\'egories {T}annakiennes},
  series    = {Lecture Notes in Mathematics},
  volume    = {265},
  publisher = {Springer-Verlag},
  address   = {Berlin-New York},
  year      = {1972},
  doi = {10.1007/BFb0059108}
}

@article{Voisin1986,
  title = {Th\'eor\`eme de {Torelli} pour les cubiques de {$\mathbb P^5$}},
  volume = {86},
  ISSN = {1432-1297},
  url = {http://dx.doi.org/10.1007/BF01389270},
  DOI = {10.1007/bf01389270},
  number = {3},
  journal = {Inventiones Mathematicae},
  publisher = {Springer Science and Business Media LLC},
  author = {Voisin, Claire},
  year = {1986},

  pages = {577--601}
}

@article{debarrekuznetsov,
author = {Debarre, Olivier and Kuznetsov, Alexander},
title = {{Gushel--Mukai} varieties: linear spaces and periods},
volume = {59},
journal = {Kyoto Journal of Mathematics},
number = {4},
publisher = {Duke University Press},
pages = {897--953},
year = {2019},
doi = {10.1215/21562261-2019-0030},
URL = {https://doi.org/10.1215/21562261-2019-0030}
}

@article{CDG,
  title = {Isomonodromy deformations at an irregular singularity with coalescing eigenvalues},
  volume = {168},
  ISSN = {0012-7094},
  url = {http://dx.doi.org/10.1215/00127094-2018-0059},
  DOI = {10.1215/00127094-2018-0059},
  number = {6},
  pages = {967--1108},
  journal = {Duke Mathematical Journal},
  publisher = {Duke University Press},
  author = {Cotti,  Giordano and Dubrovin,  Boris and Guzzetti,  Davide},
  year = {2019},

}

@article{Laterveer,
title = {{Algebraic cycles and Gushel--Mukai fivefolds}},
journal = {Journal of Pure and Applied Algebra},
volume = {225},
number = {5},
pages = {106582},
year = {2021},
issn = {0022-4049},
doi = {10.1016/j.jpaa.2020.106582},
url = {https://www.sciencedirect.com/science/article/pii/S0022404920302838},
author = {Robert Laterveer}
}

@article{Bittner_2004,
  author = {Bittner, Franziska},
  title = {The universal {Euler} characteristic for varieties of characteristic zero},
  journal = {Compositio Mathematica},
  volume = {140},
  number = {4},
  pages = {1011--1032},
  year = {2004},
  doi = {10.1112/S0010437X03000617}
}

@book{voisin2003hodge2,
  author    = {Voisin, Claire},
  title     = {Hodge Theory and Complex Algebraic Geometry {II}},
  series    = {Cambridge Studies in Advanced Mathematics},
  volume    = {77},
  publisher = {Cambridge University Press},
  address   = {Cambridge},
  year      = {2003},
  isbn      = {9780511615177},
  doi       = {10.1017/cbo9780511615177},
  note      = {Translated by Leila Schneps}
}

@article{Knudsen1983,
  author    = {Knudsen, Finn F.},
  title     = {The projectivity of the moduli space of stable curves, {II}: The stacks {$M_{g,n}$}},
  journal   = {Mathematica Scandinavica},
  volume    = {52},
  number    = {2},
  pages     = {161--199},
  year      = {1983},
  publisher = {Mathematica Scandinavica},
  issn      = {0025-5521, 1903-1807},
  url       = {http://www.jstor.org/stable/24491475},
  doi       = {10.7146/math.scand.a-12001},
  urldate   = {2026-06-14}
}

@book{Berkovich1990,
  author    = {Berkovich, Vladimir G.},
  title     = {Spectral theory and analytic geometry over non-{Archimedean} fields},
  series    = {Mathematical Surveys and Monographs},
  volume    = {33},
  publisher = {American Mathematical Society},
  address   = {Providence, RI},
  year      = {1990},
  doi = {10.1090/surv/033}
}

@incollection{Temkin2011,
  author    = {Temkin, Michael},
  title     = {Introduction to {Berkovich} analytic spaces},
  booktitle = {Berkovich Spaces and Applications},
  editor    = {Ducros, Antoine and Favre, Charles and Nicaise, Johannes},
  series    = {Lecture Notes in Mathematics},
  volume    = {2119},
  pages     = {3--66},
  publisher = {Springer},
  year      = {2015},
  note      = {arXiv:1010.2235},
  doi = {10.1007/978-3-319-11029-5_1}
}

@article{Berkovich1993,
  author    = {Berkovich, Vladimir G.},
  title     = {{\'E}tale cohomology for non-{Archimedean} analytic spaces},
  journal   = {Publications Math{\'e}matiques de l'Institut des Hautes {\'E}tudes Scientifiques},
  volume    = {78},
  pages     = {5--161},
  year      = {1993},
  doi       = {10.1007/BF02712916},
  url       = {https://www.numdam.org/item/PMIHES_1993__78__5_0/}
}

@article{Ducros2009,
  author    = {Ducros, Antoine},
  title     = {Les espaces de {Berkovich} sont excellents},
  journal   = {Annales de l'Institut Fourier},
  volume    = {59},
  number    = {4},
  pages     = {1443--1552},
  year      = {2009},
  doi       = {10.5802/aif.2470},
  eprint    = {0706.0666},
  archivePrefix = {arXiv}
}

@book{vanderPut2003,
  title = {{Galois} theory of linear differential equations},
  ISBN = {9783642557507},
  ISSN = {0072-7830},
  url = {http://dx.doi.org/10.1007/978-3-642-55750-7},
  DOI = {10.1007/978-3-642-55750-7},
  series = {Grundlehren der mathematischen Wissenschaften},
  volume = {328},
  publisher = {Springer Berlin Heidelberg},
  author = {van der Put, Marius and Singer, Michael F.},
  year = {2003}
}

@book{Sabbah_2013,
   title={Introduction to {Stokes} structures},
   ISBN={9783642316951},
   ISSN={1617-9692},
   url={http://dx.doi.org/10.1007/978-3-642-31695-1},
   DOI={10.1007/978-3-642-31695-1},
   series={Lecture Notes in Mathematics},
   volume={2060},
   publisher={Springer Berlin Heidelberg},
   author={Sabbah, Claude},
   year={2013} }

@misc{KuznetsovHH,
  author        = {Kuznetsov, Alexander},
  title         = {{Hochschild} homology and semiorthogonal decompositions},
  year          = {2009},
  note          = {arXiv:0904.4330},
  eprint        = {0904.4330},
  archivePrefix = {arXiv},
  primaryClass  = {math.AG},
  url           = {https://arxiv.org/abs/0904.4330}
}

@incollection{steenbrink1977,
  author    = {Steenbrink, Joseph H. M.},
  title     = {Mixed {Hodge} structure on the vanishing cohomology},
  booktitle = {Real and Complex Singularities},
  editor    = {Holm, Per},
  pages     = {525--563},
  publisher = {Sijthoff and Noordhoff},
  year      = {1977},
  url       = {https://webhomes.maths.ed.ac.uk/~v1ranick/papers/steenbrink2.pdf}
}

@article{ScherkSteenbrink,
  author  = {Scherk, John and Steenbrink, Joseph H. M.},
  title   = {On the mixed {Hodge} structure on the cohomology of the {Milnor} fibre},
  journal = {Mathematische Annalen},
  volume  = {271},
  number  = {4},
  pages   = {641--665},
  year    = {1985},
  doi     = {10.1007/BF01456138},
  url     = {https://webhomes.maths.ed.ac.uk/~v1ranick/papers/steenbrink3.pdf}
}

@article{VarchenkoTS,
  author  = {Varchenko, Alexander N.},
  title   = {Asymptotic {Hodge} structure in the vanishing cohomology},
  journal = {Mathematics of the USSR-Izvestiya},
  volume  = {18},
  number  = {3},
  pages   = {469--512},
  year    = {1982},
  doi     = {10.1070/IM1982v018n03ABEH001395},
  url     = {https://www.mathnet.ru/eng/im2380}
}

@article{witten1982,
  author  = {Witten, Edward},
  title   = {Supersymmetry and {Morse} theory},
  journal = {Journal of Differential Geometry},
  volume  = {17},
  number  = {4},
  pages   = {661--692},
  year    = {1982},
  doi     = {10.4310/jdg/1214437492},
  url     = {https://www.ias.edu/sites/default/files/sns/files/supersymmetry-and-morse-theory-1982.pdf}
}

@article{VarchenkoSemicont,
  author  = {Varchenko, Alexander N.},
  title   = {Semicontinuity of the spectrum and an upper bound for the number of singular points of the projective hypersurface},
  journal = {Doklady Akademii Nauk SSSR},
  volume  = {270},
  number  = {6},
  pages   = {1294--1297},
  year    = {1983},
  url     = {https://www.mathnet.ru/eng/dan10042}
}

@article{Steenbrink1985,
  author  = {Steenbrink, Joseph H. M.},
  title   = {Semicontinuity of the singularity spectrum},
  journal = {Inventiones Mathematicae},
  volume  = {79},
  number  = {3},
  pages   = {557--565},
  year    = {1985},
  doi     = {10.1007/BF01388523},
  url     = {https://webhomes.maths.ed.ac.uk/~v1ranick/papers/steenbrink1.pdf}
}

@article{ElaginLunts,
  author        = {Elagin, Alexey and Lunts, Valery A.},
  title         = {Three notions of dimension for triangulated categories},
  journal       = {Journal of Algebra},
  volume        = {569},
  pages         = {334--376},
  year          = {2021},
  doi           = {10.1016/j.jalgebra.2020.10.027},
  eprint        = {1901.09461},
  archivePrefix = {arXiv},
  url           = {https://arxiv.org/abs/1901.09461}
}

@misc{alexeev2026atomicdecompositioncompleteintersection,
  author        = {Alexeev, Boris and Cavenaghi, Leonardo F. and Galindo, Giovane and Georgiev, Bogdan and Katzarkov, Ludmil and Muniz Martins, Pedro Antonio},
  title         = {On the atomic decomposition of complete intersection in flag varieties},
  year          = {2026},
  note          = {arXiv:2609.21914},
  eprint        = {2609.21914},
  archivePrefix = {arXiv},
  primaryClass  = {math.AG},
  url           = {https://arxiv.org/abs/2609.21914}
}

@misc{benedettiFayGuereManivelPerrin2026Criterion,
  author        = {Benedetti, Vladimiro and Fay, Aideen and Gu{\'e}r{\'e}, J{\'e}r{\'e}my and Manivel, Laurent and Perrin, Nicolas},
  title         = {An atomic criterion for irrationality without quantum computations},
  year          = {2026},
  note          = {arXiv:2607.26718},
  eprint        = {2607.26718},
  archivePrefix = {arXiv},
  primaryClass  = {math.AG},
  url           = {https://arxiv.org/abs/2607.26718}
}

@misc{benedettiGuereManivelPerrin2026Verra,
  author        = {Benedetti, Vladimiro and Gu{\'e}r{\'e}, J{\'e}r{\'e}my and Manivel, Laurent and Perrin, Nicolas},
  title         = {Quantum cohomology and birational geometry of {Verra} fourfolds},
  year          = {2026},
  note          = {arXiv:2605.30450},
  eprint        = {2605.30450},
  archivePrefix = {arXiv},
  primaryClass  = {math.AG},
  url           = {https://arxiv.org/abs/2605.30450}
}

@misc{carazolli2026quantumconnectionapproachrationality,
  author        = {Carazolli, Luiz and Cavenaghi, Leonardo F. and Katzarkov, Ludmil and Kontsevich, Maxim and Muniz Martins, Pedro Antonio},
  title         = {A quantum connection approach to rationality},
  year          = {2026},
  note          = {arXiv:2610.06669},
  eprint        = {2610.06669},
  archivePrefix = {arXiv},
  primaryClass  = {math.AG},
  url           = {https://arxiv.org/abs/2610.06669}
}

@article{AGV2008,
  author = {Abramovich, Dan and Graber, Tom and Vistoli, Angelo},
  title = {{Gromov--Witten} theory of {Deligne--Mumford} stacks},
  journal = {American Journal of Mathematics},
  volume = {130},
  number = {5},
  pages = {1337--1398},
  year = {2008},
  doi = {10.1353/ajm.0.0017},
  eprint = {math/0603151},
  archivePrefix = {arXiv}
}

@article{ACV2003,
  author = {Abramovich, Dan and Corti, Alessio and Vistoli, Angelo},
  title = {Twisted bundles and admissible covers},
  journal = {Communications in Algebra},
  volume = {31},
  number = {8},
  pages = {3547--3618},
  year = {2003},
  doi = {10.1081/AGB-120022434},
  eprint = {math/0106211},
  archivePrefix = {arXiv}
}

@article{Beilinson1978,
  author  = {Beilinson, Alexander A.},
  title   = {Coherent sheaves on {$\mathbb{P}^n$} and problems of linear algebra},
  journal = {Functional Analysis and Its Applications},
  year    = {1978},
  volume  = {12},
  number  = {3},
  pages   = {214--216},
  doi     = {10.1007/BF01681436}
}

@article{Orlov1993ProjectiveBundles,
  author  = {Orlov, Dmitri O.},
  title   = {Projective bundles, monoidal transformations, and derived categories of coherent sheaves},
  journal = {Russian Academy of Sciences. Izvestiya Mathematics},
  volume  = {41},
  number  = {1},
  pages   = {133--141},
  year    = {1993},
  doi     = {10.1070/IM1993v041n01ABEH002182}
}

@misc{YuZhang2024TopologicalLaplace,
  author        = {Yu, Tony Yue and Zhang, Shaowu},
  title         = {Topological {Laplace} transform and decomposition of nc-{Hodge} structures},
  year          = {2024},
  note          = {arXiv:2405.19549},
  eprint        = {2405.19549},
  archivePrefix = {arXiv},
  primaryClass  = {math.AG},
  url           = {https://arxiv.org/abs/2405.19549}
}

@misc{HinaultLiYuZhangZhang2025,
  author        = {Hinault, Thorgal and Li, Changzheng and Yu, Tony Yue and Zhang, Chi and Zhang, Shaowu},
  title         = {Unfolding of equivariant {$F$}-bundles and application to the mirror symmetry of flag varieties},
  year          = {2025},
  note          = {arXiv:2505.09950},
  eprint        = {2505.09950},
  archivePrefix = {arXiv},
  primaryClass  = {math.AG},
  url           = {https://arxiv.org/abs/2505.09950}
}

@article{KKPLandauGinzburgBTT2017,
  author  = {Katzarkov, Ludmil and Kontsevich, Maxim and Pantev, Tony},
  title   = {{Bogomolov--Tian--Todorov} theorems for {Landau--Ginzburg} models},
  journal = {Journal of Differential Geometry},
  year    = {2017},
  volume  = {105},
  number  = {1},
  pages   = {55--117},
  doi     = {10.4310/jdg/1483655860},
  eprint  = {1409.5996},
  archivePrefix = {arXiv}
}

@misc{KontsevichLefschetz2008,
  author = {Kontsevich, Maxim},
  title = {{XI} {Solomon Lefschetz} Memorial Lecture Series: {Hodge} structures in non-commutative geometry},
  note = {Notes by Ernesto Lupercio, arXiv:0801.4760},
  year = {2008},
  eprint = {0801.4760},
  archivePrefix = {arXiv},
  url = {https://arxiv.org/abs/0801.4760}
}

@article{KontsevichFormality1997,
  author  = {Kontsevich, Maxim},
  title   = {Deformation quantization of {Poisson} manifolds},
  journal = {Letters in Mathematical Physics},
  volume  = {66},
  number  = {3},
  pages   = {157--216},
  year    = {2003},
  doi     = {10.1023/B:MATH.0000027508.00421.bf},
  eprint  = {q-alg/9709040},
  archivePrefix = {arXiv}
}

@article{SaitoPrimitiveForms1983,
  author = {Saito, Kyoji},
  title = {Period Mapping Associated to a Primitive Form},
  journal = {Publications of the Research Institute for Mathematical Sciences},
  volume = {19},
  number = {3},
  pages = {1231--1264},
  year = {1983},
  doi = {10.2977/prims/1195182028}
}

@misc{LiLiSaitoPrimitiveFormsPolyvectors2013,
  author        = {Li, Changzheng and Li, Si and Saito, Kyoji},
  title         = {Primitive forms via polyvector fields},
  year          = {2013},
  note          = {arXiv:1311.1659},
  eprint        = {1311.1659},
  archivePrefix = {arXiv},
  primaryClass  = {math.AG},
  url           = {https://arxiv.org/abs/1311.1659}
}

@misc{OpenAI2026GeometricK3,
  author       = {{OpenAI}},
  title        = {Irrational cubic fourfolds with geometric {K3} categories},
  year         = {2026},
  month        = sep,
  note         = {OpenAI Math Release preprint, 24 September 2026; manuscript 054, 62 pp.},
  url          = {https://github.com/openai/math/blob/main/preprints/Irrational-cubic-fourfolds-with-geometric-K3-categories-September-24-2026/Irrational-cubic-fourfolds-with-geometric-K3-categories-September-24-2026.pdf}
}

@article{LinShinder2024MotivicMaps,
  author       = {Hsueh-Yung Lin and Evgeny Shinder},
  title        = {Motivic invariants of birational maps},
  journal      = {Annals of Mathematics},
  volume       = {199},
  number       = {1},
  pages        = {445--478},
  year         = {2024},
  doi          = {10.4007/annals.2024.199.1.6},
  eprint       = {2207.07389},
  archivePrefix= {arXiv}
}

@article{Hassett2000SpecialCubics,
  author       = {Hassett, Brendan},
  title        = {Special cubic fourfolds},
  journal      = {Compositio Mathematica},
  volume       = {120},
  number       = {1},
  pages        = {1--23},
  year         = {2000},
  doi          = {10.1023/A:1001706324425}
}

@article{Addington2016TwoConjectures,
  author       = {Nicolas Addington},
  title        = {On two rationality conjectures for cubic fourfolds},
  journal      = {Mathematical Research Letters},
  volume       = {23},
  number       = {1},
  pages        = {1--13},
  year         = {2016},
  eprint       = {1405.4902},
  archivePrefix= {arXiv}
}

@misc{fay2026equivariantverra,
  author        = {Fay, Aideen},
  title         = {Equivariant irrationality of very general symmetric {Verra} fourfolds},
  year          = {2026},
  note          = {arXiv:2605.30439},
  eprint        = {2605.30439},
  archivePrefix = {arXiv},
  primaryClass  = {math.AG},
  url           = {https://arxiv.org/abs/2605.30439}
}

@article{EsnaultSabbahYu2017,
  author = {H\'el\`ene Esnault and Claude Sabbah and Jeng-Daw Yu},
  title = {{$E_1$}-degeneration of the irregular {Hodge} filtration},
  journal = {Journal f\"ur die reine und angewandte Mathematik},
  volume = {729},
  pages = {171--227},
  year = {2017},
  eprint = {1302.4537},
  archivePrefix = {arXiv},
  url = {https://arxiv.org/abs/1302.4537}
}

@article{AF5Beauville1995,
  author = {Beauville, Arnaud},
  title = {Quantum cohomology of complete intersections},
  journal = {Matematicheskaya Fizika, Analiz, Geometriya},
  volume = {2},
  number = {3--4},
  pages = {384--398},
  year = {1995},
  note = {arXiv:alg-geom/9501008},
  eprint = {alg-geom/9501008},
  archivePrefix = {arXiv},
  url = {https://arxiv.org/abs/alg-geom/9501008}
}

@article{AF5FaveroIlievKatzarkov2014,
  author = {Favero, David and Iliev, Atanas and Katzarkov, Ludmil},
  title = {On the {Griffiths} groups of {Fano} manifolds of {Calabi--Yau Hodge} type},
  year = {2014}, eprint = {1212.2608}, archivePrefix = {arXiv},
  url = {https://arxiv.org/abs/1212.2608},
  journal = {Pure and Applied Mathematics Quarterly}, volume = {10},
  number = {1}, pages = {1--55}, doi = {10.4310/PAMQ.2014.v10.n1.a1}
}

@book{AF5KollarMori1998,
  author    = {Koll{\'a}r, J{\'a}nos and Mori, Shigefumi},
  title     = {Birational Geometry of Algebraic Varieties},
  series    = {Cambridge Tracts in Mathematics},
  volume    = {134},
  publisher = {Cambridge University Press},
  address   = {Cambridge},
  year      = {1998},
  doi       = {10.1017/CBO9780511662560}
}

@misc{AF5Wendl2014,
  author        = {Wendl, Chris},
  title         = {Lectures on holomorphic curves in symplectic and contact geometry},
  year          = {2014},
  note          = {arXiv:1011.1690v2},
  eprint        = {1011.1690},
  archivePrefix = {arXiv},
  primaryClass  = {math.SG},
  url           = {https://arxiv.org/abs/1011.1690v2}
}

@misc{AF5Siebert1998,
  author        = {Siebert, Bernd},
  title         = {{Gromov--Witten} invariants of general symplectic manifolds},
  year          = {1998},
  note          = {arXiv:dg-ga/9608005},
  eprint        = {dg-ga/9608005},
  archivePrefix = {arXiv},
  url           = {https://arxiv.org/abs/dg-ga/9608005}
}

@article{AF5Siebert1999,
  author = {Siebert, Bernd},
  title = {Algebraic and symplectic {Gromov--Witten} invariants coincide},
  journal = {Annales de l'Institut Fourier},
  volume = {49}, number = {6}, pages = {1743--1795}, year = {1999},
  doi = {10.5802/aif.1737},
  url = {https://arxiv.org/abs/math/9804108}
}

@article{AF5Deligne1974,
  author = {Deligne, Pierre},
  title = {Th{\'e}orie de {Hodge}, {III}},
  journal = {Publications Math{\'e}matiques de l'Institut des Hautes {\'E}tudes Scientifiques},
  volume = {44}, pages = {5--77}, year = {1974},
  doi = {10.1007/BF02685881},
  url = {https://numdam.org/item/PMIHES_1974__44__5_0/}
}

@misc{BelmansOkawaRicolfi2025,
  author = {Belmans, Pieter and Okawa, Shinnosuke and Ricolfi, Andrea T.},
  title = {Moduli spaces of semiorthogonal decompositions in families},
  year = {2025},
  note = {arXiv:2002.03303v3},
  eprint = {2002.03303},
  archivePrefix = {arXiv},
  primaryClass = {math.AG},
  url = {https://arxiv.org/abs/2002.03303v3}
}

@misc{Guere2026IntegralHodgeAtoms,
  author = {Gu{\'e}r{\'e}, J{\'e}r{\'e}my},
  title = {Integral {Hodge} structures and atoms of fourfolds},
  year = {2026},
  eprint = {2610.40811},
  archivePrefix = {arXiv},
  primaryClass = {math.AG},
  note = {arXiv:2610.40811, Version~1, 29 October 2026},
  url = {https://arxiv.org/abs/2610.40811}
}

@misc{Mochizuki2025TwistedDegeneration,
  author = {Mochizuki, Takuro},
  title = {A generalization of {Barannikov--Kontsevich} theorem},
  year = {2025},
  note = {arXiv:2508.18690},
  eprint = {2508.18690},
  archivePrefix = {arXiv},
  primaryClass = {math.CV},
  url = {https://arxiv.org/abs/2508.18690}
}

@incollection{Kaledin2017Cyclic,
  author    = {Kaledin, Dmitry},
  title     = {Spectral Sequences for Cyclic Homology},
  booktitle = {Algebra, Geometry, and Physics in the 21st Century:
               Kontsevich Festschrift},
  editor    = {Auroux, Denis and Katzarkov, Ludmil and
               Pantev, Tony and Soibelman, Yan and Tschinkel, Yuri},
  series    = {Progress in Mathematics},
  volume    = {324},
  pages     = {99--129},
  publisher = {Birkh{\"a}user},
  year      = {2017},
  doi       = {10.1007/978-3-319-59939-7_3}
}

@article{KuznetsovLunts2015,
  author  = {Kuznetsov, Alexander and Lunts, Valery A.},
  title   = {Categorical resolutions of irrational singularities},
  journal = {International Mathematics Research Notices},
  volume  = {2015},
  number  = {13},
  pages   = {4536--4625},
  year    = {2015},
  doi     = {10.1093/imrn/rnu072}
}

@article{Orlov2016Gluing,
  author  = {Orlov, Dmitri},
  title   = {Smooth and proper noncommutative schemes and gluing of {DG} categories},
  journal = {Advances in Mathematics},
  volume  = {302},
  pages   = {59--105},
  year    = {2016},
  doi     = {10.1016/j.aim.2016.07.014}
}

@article{Przyjalkowski2007LG,
  author  = {Przyjalkowski, Victor},
  title   = {On {Landau--Ginzburg} models for {Fano} varieties},
  journal = {Communications in Number Theory and Physics},
  volume  = {1},
  number  = {4},
  pages   = {713--728},
  year    = {2007},
  doi     = {10.4310/CNTP.2007.v1.n4.a4},
  eprint  = {0707.3758},
  archivePrefix = {arXiv}
}

@article{BohningGrafKatzarkovSosna2015,
  author  = {B{\"o}hning, Christian and
             {Graf von Bothmer}, Hans-Christian and
             Katzarkov, Ludmil and
             Sosna, Pawel},
  title   = {Determinantal {Barlow} surfaces and phantom categories},
  journal = {Journal of the European Mathematical Society},
  volume  = {17},
  number  = {7},
  pages   = {1569--1592},
  year    = {2015},
  doi     = {10.4171/JEMS/539}
}

@article{Nikulin1979,
  author  = {Nikulin, Viacheslav V.},
  title   = {Integral Symmetric Bilinear Forms and Some of Their
             Applications},
  journal = {Izvestiya Akademii Nauk SSSR.
             Seriya Matematicheskaya},
  volume  = {43},
  number  = {1},
  pages   = {111--177},
  year    = {1979},
  note    = {In Russian. English translation:
             Mathematics of the USSR-Izvestiya,
             14 (1980), no. 1, 103--167},
  doi     = {10.1070/IM1980v014n01ABEH001060}
}

@article{HaconMcKernan2013Sarkisov,
  author  = {Hacon, Christopher D. and McKernan, James},
  title   = {The {Sarkisov} Program},
  journal = {Journal of Algebraic Geometry},
  volume  = {22},
  number  = {2},
  pages   = {389--405},
  year    = {2013},
  doi     = {10.1090/S1056-3911-2012-00599-2}
}

@article{Voisin2008TorelliCorrection,
  author  = {Voisin, Claire},
  title   = {Correction {\`a} : ``{T}h{\'e}or{\`e}me de
             {Torelli} pour les cubiques de
             {$\mathbb{P}^5$}''},
  journal = {Inventiones Mathematicae},
  volume  = {172},
  number  = {2},
  pages   = {455--458},
  year    = {2008},
  doi     = {10.1007/s00222-008-0116-z}
}

@article{BondalVanDenBergh2003,
  author  = {Bondal, Alexei I. and {Van den Bergh}, Michel},
  title   = {Generators and Representability of Functors in
             Commutative and Noncommutative Geometry},
  journal = {Moscow Mathematical Journal},
  volume  = {3},
  number  = {1},
  pages   = {1--36},
  year    = {2003},
  doi     = {10.17323/1609-4514-2003-3-1-1-36}
}

@article{Shklyarov2013HRR,
  author  = {Shklyarov, Dmytro},
  title   = {{Hirzebruch--Riemann--Roch}-type formula for
             {DG} algebras},
  journal = {Proceedings of the London Mathematical Society},
  volume  = {106},
  number  = {1},
  pages   = {1--32},
  year    = {2013},
  doi     = {10.1112/plms/pds034}
}

@article{Blanc2016TopK,
  author  = {Blanc, Anthony},
  title   = {Topological {$K$}-Theory of Complex
             Noncommutative Spaces},
  journal = {Compositio Mathematica},
  volume  = {152},
  number  = {3},
  pages   = {489--555},
  year    = {2016},
  doi     = {10.1112/S0010437X15007617},
  eprint  = {1211.7360},
  archivePrefix = {arXiv}
}

@article{Perry2022IntegralHodge,
  author  = {Perry, Alexander},
  title   = {The Integral {Hodge} Conjecture for
             Two-Dimensional {Calabi--Yau} Categories},
  journal = {Compositio Mathematica},
  volume  = {158},
  number  = {2},
  pages   = {287--333},
  year    = {2022},
  doi     = {10.1112/S0010437X22007266},
  eprint  = {2004.03163},
  archivePrefix = {arXiv}
}

@article{BondalKapranov1990Serre,
  author  = {Bondal, Alexei I. and Kapranov, Mikhail M.},
  title   = {Representable Functors, {Serre} Functors,
             and Mutations},
  journal = {Mathematics of the USSR-Izvestiya},
  volume  = {35},
  number  = {3},
  pages   = {519--541},
  year    = {1990},
  doi     = {10.1070/IM1990v035n03ABEH000716},
  note    = {English translation of Izvestiya Akademii Nauk SSSR,
             Seriya Matematicheskaya 53 (1989), no. 6, 1183--1205}
}

@article{Kuznetsov2019FractionalCY,
  author  = {Kuznetsov, Alexander},
  title   = {{Calabi--Yau} and Fractional
             {Calabi--Yau} Categories},
  journal = {Journal f{\"u}r die reine und angewandte Mathematik},
  volume  = {753},
  pages   = {239--267},
  year    = {2019},
  doi     = {10.1515/crelle-2017-0004},
  eprint  = {1509.07657},
  archivePrefix = {arXiv},
  primaryClass  = {math.AG}
}

@article{SODDouaiSabbah2003,
  author  = {Douai, Antoine and Sabbah, Claude},
  title   = {{Gauss--Manin} systems, {Brieskorn} lattices
             and {Frobenius} structures ({I})},
  journal = {Annales de l'Institut Fourier},
  volume  = {53},
  number  = {4},
  pages   = {1055--1116},
  year    = {2003},
  doi     = {10.5802/aif.1974}
}

@article{SODLiWen2022,
  author  = {Li, Si and Wen, Hao},
  title   = {On the {$L^2$}-{Hodge} Theory of
             {Landau--Ginzburg} Models},
  journal = {Advances in Mathematics},
  volume  = {396},
  pages   = {108165},
  year    = {2022},
  doi     = {10.1016/j.aim.2021.108165}
}

@article{SODTeleman2020MorseBott,
  author        = {Teleman, Constantin},
  title         = {Matrix Factorisation of {Morse--Bott} Functions},
  journal       = {Duke Mathematical Journal},
  year          = {2020},
  volume        = {169},
  number        = {3},
  pages         = {533--549},
  doi           = {10.1215/00127094-2019-0048},
  eprint        = {1611.07057},
  archivePrefix = {arXiv},
  primaryClass  = {math.AG}
}

@article{SODAbouzaidAurouxKatzarkov2016,
  author  = {Abouzaid, Mohammed and Auroux, Denis and Katzarkov, Ludmil},
  title   = {Lagrangian Fibrations on Blowups of Toric Varieties and
             Mirror Symmetry for Hypersurfaces},
  journal = {Publications Math{\'e}matiques de l'Institut des Hautes
             {\'E}tudes Scientifiques},
  year    = {2016},
  volume  = {123},
  pages   = {199--282},
  doi     = {10.1007/s10240-016-0081-9}
}

@article{SODIsik2013,
  author        = {Isik, Mehmet Umut},
  title         = {Equivalence of the Derived Category of a Variety with
                   a Singularity Category},
  journal       = {International Mathematics Research Notices},
  year          = {2013},
  volume        = {2013},
  number        = {12},
  pages         = {2787--2808},
  doi           = {10.1093/imrn/rns125},
  eprint        = {1011.1484},
  archivePrefix = {arXiv}
}

@article{SODShipman2012,
  author        = {Shipman, Ian},
  title         = {A Geometric Approach to {Orlov}'s Theorem},
  journal       = {Compositio Mathematica},
  year          = {2012},
  volume        = {148},
  number        = {5},
  pages         = {1365--1389},
  doi           = {10.1112/S0010437X12000255},
  eprint        = {1012.5282},
  archivePrefix = {arXiv}
}

@misc{SODHaidenKatzarkovKontsevichPandit2026,
  author        = {Haiden, Fabian and Katzarkov, Ludmil and
                   Kontsevich, Maxim and Pandit, Pranav},
  title         = {Towards categorical {K{\"a}hler} geometry},
  year          = {2026},
  note          = {arXiv:2609.00978},
  eprint        = {2609.00978},
  archivePrefix = {arXiv},
  primaryClass  = {math.AG},
  url           = {https://arxiv.org/abs/2609.00978}
}

@article{SODBridgeland2008K3,
  author  = {Bridgeland, Tom},
  title   = {Stability Conditions on {K3} Surfaces},
  journal = {Duke Mathematical Journal},
  year    = {2008},
  volume  = {141},
  number  = {2},
  pages   = {241--291},
  doi     = {10.1215/S0012-7094-08-14122-5}
}

@article{Harder2021HodgeLG,
  author = {Harder, Andrew},
  title = {Hodge numbers of {Landau--Ginzburg} models},
  journal = {Advances in Mathematics},
  volume = {378},
  pages = {107436},
  year = {2021},
  doi = {10.1016/j.aim.2020.107436},
  eprint = {1708.01174},
  archivePrefix = {arXiv},
  primaryClass = {math.AG}
}

@misc{HarderLee2024IrregularHodge,
  author = {Harder, Andrew and Lee, Sukjoo},
  title = {Irregular {Hodge} numbers of stacky {Clarke} mirror pairs},
  year = {2024},
  note = {arXiv:2408.09016v2, revised January 2025},
  eprint = {2408.09016},
  archivePrefix = {arXiv},
  primaryClass = {math.AG},
  url = {https://arxiv.org/abs/2408.09016}
}

@misc{Cai2026CubicSymplectic,
  author = {Cai, Jiaji},
  title = {The cubic threefold is symplectically irrational},
  year = {2026},
  note = {arXiv:2608.01577},
  eprint = {2608.01577},
  archivePrefix = {arXiv},
  primaryClass = {math.SG},
  url = {https://arxiv.org/abs/2608.01577}
}

@book{deligne1970equations,
  author    = {Deligne, Pierre},
  title     = {{\'E}quations diff{\'e}rentielles {\`a} points singuliers r{\'e}guliers},
  series    = {Lecture Notes in Mathematics},
  volume    = {163},
  publisher = {Springer-Verlag},
  address   = {Berlin-New York},
  year      = {1970},
  doi       = {10.1007/BFb0061194}
}

@misc{li2026convergencesemisimplicitybigquantum,
  author        = {Li, Changzheng and Liu, Zhaoyang and Yu, Tony Yue and Zhang, Chi},
  title         = {Convergence and semisimplicity of big quantum cohomology of flag varieties},
  year          = {2026},
  note          = {arXiv:2610.28418},
  eprint        = {2610.28418},
  archivePrefix = {arXiv},
  primaryClass  = {math.AG},
  url           = {https://arxiv.org/abs/2610.28418}
}

@article{AddingtonThomas2014,
  author  = {Addington, Nicolas and Thomas, Richard},
  title   = {{Hodge} theory and derived categories of cubic fourfolds},
  journal = {Duke Mathematical Journal},
  volume  = {163},
  number  = {10},
  pages   = {1885--1927},
  year    = {2014},
  doi     = {10.1215/00127094-2738639}
}

@article{BLMNPS2021,
  author  = {Bayer, Arend and Lahoz, Mart{\'\i} and Macr{\`\i}, Emanuele and Nuer, Howard and Perry, Alexander and Stellari, Paolo},
  title   = {Stability conditions in families},
  journal = {Publications Math{\'e}matiques de l'Institut des Hautes {\'E}tudes Scientifiques},
  volume  = {133},
  pages   = {157--325},
  year    = {2021},
  doi     = {10.1007/s10240-021-00124-6}
}

@article{KuznetsovPerry2018GM,
  author  = {Kuznetsov, Alexander and Perry, Alexander},
  title   = {Derived categories of {Gushel--Mukai} varieties},
  journal = {Compositio Mathematica},
  volume  = {154},
  number  = {7},
  pages   = {1362--1406},
  year    = {2018},
  doi     = {10.1112/S0010437X18007091}
}

@misc{KuznetsovPerry2023Residual,
  author        = {Kuznetsov, Alexander and Perry, Alexander},
  title         = {{Serre} functors and dimensions of residual categories},
  year          = {2021},
  note          = {arXiv:2109.02026},
  eprint        = {2109.02026},
  archivePrefix = {arXiv},
  primaryClass  = {math.AG},
  url           = {https://arxiv.org/abs/2109.02026}
}

@misc{KuznetsovPerry2026tStructures,
  author        = {Kuznetsov, Alexander and Liu, Shengxuan and Perry, Alexander},
  title         = {Inducing {$t$}-structures on semiorthogonal components},
  year          = {2026},
  note          = {arXiv:2606.26193},
  eprint        = {2606.26193},
  archivePrefix = {arXiv},
  primaryClass  = {math.AG},
  url           = {https://arxiv.org/abs/2606.26193}
}

@misc{Cai2026QuarticSymplectic,
  author        = {Cai, Jiaji},
  title         = {The quartic threefold is symplectically irrational},
  year          = {2026},
  note          = {arXiv:2605.29143},
  eprint        = {2605.29143},
  archivePrefix = {arXiv},
  primaryClass  = {math.SG},
  url           = {https://arxiv.org/abs/2605.29143}
}

@misc{Zuliani2026SODQuantum,
  author        = {Zuliani, Vanja},
  title         = {Semiorthogonal decompositions of projective spaces from small quantum cohomology},
  year          = {2025},
  note          = {To appear in Kyoto Journal of Mathematics, arXiv:2406.17616v2},
  eprint        = {2406.17616},
  archivePrefix = {arXiv},
  primaryClass  = {math.AG},
  url           = {https://arxiv.org/abs/2406.17616}
}

@article{BastianelliBelmansOkawaRicolfi2025,
  author  = {Bastianelli, Francesco and Belmans, Pieter and Okawa, Shinnosuke and Ricolfi, Andrea T.},
  title   = {Indecomposability of derived categories in families},
  journal = {Journal of Geometry and Physics},
  volume  = {217},
  pages   = {105600},
  year    = {2025},
  doi     = {10.1016/j.geomphys.2025.105600}
}

@article{BarannikovKontsevich1998,
  author  = {Barannikov, Sergey and Kontsevich, Maxim},
  title   = {{Frobenius} manifolds and formality of {Lie} algebras of polyvector fields},
  journal = {International Mathematics Research Notices},
  volume  = {1998},
  number  = {4},
  pages   = {201--215},
  year    = {1998},
  doi     = {10.1155/S1073792898000166}
}

@book{Milnor1968SingularPoints,
  author    = {Milnor, John},
  title     = {Singular Points of Complex Hypersurfaces},
  series    = {Annals of Mathematics Studies},
  volume    = {61},
  publisher = {Princeton University Press},
  address   = {Princeton, NJ},
  year      = {1968}
}

@book{Conley1978IsolatedInvariantSets,
  author    = {Conley, Charles},
  title     = {Isolated Invariant Sets and the {Morse} Index},
  series    = {CBMS Regional Conference Series in Mathematics},
  volume    = {38},
  publisher = {American Mathematical Society},
  address   = {Providence, RI},
  year      = {1978}
}

@book{AGV1988SingularitiesII,
  author    = {Arnold, Vladimir I. and Gusein-Zade, Sabir M. and Varchenko, Alexander N.},
  title     = {Singularities of Differentiable Maps. {Vol. II}: Monodromy and Asymptotics of Integrals},
  series    = {Monographs in Mathematics},
  volume    = {83},
  publisher = {Birkh{\"a}user},
  address   = {Boston, MA},
  year      = {1988}
}

@article{IskovskikhManin1971,
  author = {Iskovskikh, Vasily A. and Manin, Yuri I.},
  title = {Three-dimensional quartics and counterexamples to the {L}{\"u}roth problem},
  journal = {Mathematics of the USSR-Sbornik},
  volume = {15},
  number = {1},
  pages = {141--166},
  year = {1971},
  doi = {10.1070/SM1971v015n01ABEH001536}
}

@article{BlochSrinivas1983,
  author = {Bloch, Spencer and Srinivas, Vasudevan},
  title = {Remarks on correspondences and algebraic cycles},
  journal = {American Journal of Mathematics},
  volume = {105},
  number = {5},
  pages = {1235--1253},
  year = {1983},
  doi = {10.2307/2374341}
}

@article{Schreieder2019SmallSlopes,
  author = {Schreieder, Stefan},
  title = {Stably irrational hypersurfaces of small slopes},
  journal = {Journal of the American Mathematical Society},
  volume = {32},
  number = {4},
  pages = {1171--1199},
  year = {2019},
  doi = {10.1090/jams/928}
}

@article{Bartenwerfer1976,
  author  = {Bartenwerfer, Wolfgang},
  title   = {Der erste {Riemannsche} {Hebbarkeitssatz} im nichtarchimedischen {Fall}},
  journal = {Journal f{\"u}r die reine und angewandte Mathematik},
  volume  = {286/287},
  pages   = {144--163},
  year    = {1976},
  doi     = {10.1515/crll.1976.286-287.144}
}

@misc{BrockhofGalindoKatzarkovMartins2026,
  author        = {Brockhof, Milena and Galindo, Giovane and Katzarkov, Ludmil and Muniz Martins, Pedro Antonio},
  title         = {On the atomic decomposition of complete intersections in toric varieties},
  year          = {2026},
  note          = {arXiv:2611.16068v1},
  eprint        = {2611.16068},
  archivePrefix = {arXiv},
  primaryClass  = {math.AG},
  url           = {https://arxiv.org/abs/2611.16068v1}
}

@misc{CavenaghiKatzarkovPomerleanoZhang2026,
  author        = {Cavenaghi, Leonardo F. and Katzarkov, Ludmil and Pomerleano, Daniel and Zhang, Zhijia},
  title         = {An atomic approach to {Shokurov}'s conic-bundle conjecture},
  year          = {2026},
  note          = {arXiv:2610.41174v1},
  eprint        = {2610.41174},
  archivePrefix = {arXiv},
  primaryClass  = {math.AG},
  url           = {https://arxiv.org/abs/2610.41174v1}
}

@article{BeauvilleDonagi1985,
  author  = {Beauville, Arnaud and Donagi, Ron},
  title   = {La vari{\'e}t{\'e} des droites d'une hypersurface cubique de dimension {$4$}},
  journal = {Comptes Rendus de l'Acad{\'e}mie des Sciences. S{\'e}rie I. Math{\'e}matique},
  volume  = {301},
  number  = {14},
  pages   = {703--706},
  year    = {1985}
}

@article{BCTSSD1985,
  author  = {Beauville, Arnaud and Colliot-Th{\'e}l{\`e}ne, Jean-Louis and Sansuc, Jean-Jacques and Swinnerton-Dyer, Peter},
  title   = {Vari{\'e}t{\'e}s stablement rationnelles non rationnelles},
  journal = {Annals of Mathematics. Second Series},
  volume  = {121},
  number  = {2},
  pages   = {283--318},
  year    = {1985},
  doi     = {10.2307/1971174}
}

@article{Huybrechts2017K3Category,
  author  = {Huybrechts, Daniel},
  title   = {The {K3} category of a cubic fourfold},
  journal = {Compositio Mathematica},
  volume  = {153},
  number  = {3},
  pages   = {586--620},
  year    = {2017},
  doi     = {10.1112/S0010437X16008137}
}

@book{Huybrechts2023CubicFourfolds,
  author    = {Huybrechts, Daniel},
  title     = {The Geometry of Cubic Hypersurfaces},
  series    = {Cambridge Studies in Advanced Mathematics},
  volume    = {206},
  publisher = {Cambridge University Press},
  address   = {Cambridge},
  year      = {2023},
  doi       = {10.1017/9781009280020}
}

@article{BayerLahozMacriStellari2023,
  author  = {Bayer, Arend and Lahoz, Mart{\'\i} and Macr{\`\i}, Emanuele and Stellari, Paolo},
  title   = {Stability conditions on {Kuznetsov} components},
  journal = {Annales Scientifiques de l'{\'E}cole Normale Sup{\'e}rieure. Quatri{\`e}me S{\'e}rie},
  volume  = {56},
  number  = {2},
  pages   = {517--570},
  year    = {2023},
  note    = {With an appendix by A. Bayer, M. Lahoz, E. Macr{\`\i}, P. Stellari, and X. Zhao},
  doi     = {10.24033/asens.2539}
}

@article{LiPertusiZhao2023,
  author  = {Li, Chunyi and Pertusi, Laura and Zhao, Xiaolei},
  title   = {Twisted cubics on cubic fourfolds and stability conditions},
  journal = {Algebraic Geometry},
  volume  = {10},
  number  = {5},
  pages   = {620--642},
  year    = {2023},
  doi     = {10.14231/AG-2023-022}
}

@article{Hassett1999SomeRationalCubics,
  author  = {Hassett, Brendan},
  title   = {Some rational cubic fourfolds},
  journal = {Journal of Algebraic Geometry},
  volume  = {8},
  number  = {1},
  pages   = {103--114},
  year    = {1999}
}

@incollection{HassettTschinkel2021Equivariant,
  author    = {Hassett, Brendan and Kresch, Andrew and Tschinkel, Yuri},
  title     = {Symbols and equivariant birational geometry in small dimensions},
  booktitle = {Rationality of Varieties},
  series    = {Progress in Mathematics},
  volume    = {342},
  pages     = {201--236},
  publisher = {Birkh{\"a}user/Springer},
  address   = {Cham},
  year      = {2021},
  doi       = {10.1007/978-3-030-75421-1_8}
}

@incollection{ChenRuan2002OrbifoldGW,
  author    = {Chen, Weimin and Ruan, Yongbin},
  title     = {Orbifold {Gromov--Witten} theory},
  booktitle = {Orbifolds in Mathematics and Physics ({Madison}, {WI}, 2001)},
  series    = {Contemporary Mathematics},
  volume    = {310},
  pages     = {25--85},
  publisher = {American Mathematical Society},
  address   = {Providence, RI},
  year      = {2002},
  doi       = {10.1090/conm/310/05398}
}

@article{BorisovChenSmith2005,
  author  = {Borisov, Lev A. and Chen, Linda and Smith, Gregory G.},
  title   = {The orbifold {Chow} ring of toric {Deligne--Mumford} stacks},
  journal = {Journal of the American Mathematical Society},
  volume  = {18},
  number  = {1},
  pages   = {193--215},
  year    = {2005},
  doi     = {10.1090/S0894-0347-04-00471-0}
}

@article{ChengPerryZhao2025,
  author  = {Cheng, Raymond and Perry, Alexander and Zhao, Xiaolei},
  title   = {Derived categories of quartic double fivefolds},
  journal = {International Mathematics Research Notices},
  volume  = {2025},
  number  = {10},
  pages   = {rnaf119},
  year    = {2025},
  doi     = {10.1093/imrn/rnaf119}
}

@article{PavicSchreieder2023,
  author  = {Pavi{\'c}, Neboj{\v{s}}a and Schreieder, Stefan},
  title   = {The diagonal of quartic fivefolds},
  journal = {Algebraic Geometry},
  volume  = {10},
  number  = {6},
  pages   = {754--778},
  year    = {2023},
  doi     = {10.14231/AG-2023-027}
}

@article{IlievManivel2015,
  author  = {Iliev, Atanas and Manivel, Laurent},
  title   = {{Fano} manifolds of {Calabi--Yau} {Hodge} type},
  journal = {Journal of Pure and Applied Algebra},
  volume  = {219},
  number  = {6},
  pages   = {2225--2244},
  year    = {2015},
  doi     = {10.1016/j.jpaa.2014.07.033}
}

@misc{CaiHarderLee2026,
  author        = {Cai, Jiaji and Harder, Andrew and Lee, Sukjoo},
  title         = {Irrational families of {Fano} weighted complete intersection fourfolds},
  year          = {2026},
  note          = {arXiv:2610.18489v1},
  eprint        = {2610.18489},
  archivePrefix = {arXiv},
  primaryClass  = {math.AG},
  url           = {https://arxiv.org/abs/2610.18489v1}
}

@misc{GEOATOMS2026,
  author       = {Alexeev, Boris and Brockhof, Milena and Cavenaghi, Leonardo F. and Galindo, Giovane and Georgiev, Bogdan and Katzarkov, Ludmil and Kontsevich, Maxim and Muniz Martins, Pedro Antonio},
  title        = {{GEOATOMS}: Quantum cohomology computations and atomic decompositions},
  year         = {2026},
  howpublished = {\url{https://leonardofcavenaghi.github.io/atomicdecompositions/}},
  note         = {Source repository: \url{https://github.com/leonardofcavenaghi/atomicdecompositions}; catalogue counts as of commit \texttt{a45b3e7} (30 November 2026); stable flag release \texttt{v1.0.5}}
}

@book{Hertling2002,
  author    = {Hertling, Claus},
  title     = {{Frobenius} Manifolds and Moduli Spaces for Singularities},
  series    = {Cambridge Tracts in Mathematics},
  volume    = {151},
  publisher = {Cambridge University Press},
  address   = {Cambridge},
  year      = {2002}
}

@article{Luroth1876,
  author  = {L{\"u}roth, Jacob},
  title   = {Beweis eines {Satzes} {\"u}ber rationale {Curven}},
  journal = {Mathematische Annalen},
  volume  = {9},
  number  = {2},
  pages   = {163--165},
  year    = {1876}
}

@article{Castelnuovo1896,
  author  = {Castelnuovo, Guido},
  title   = {Sulle superficie di genere zero},
  journal = {Memorie della Societ{\`a} Italiana delle Scienze (detta dei XL), Serie III},
  volume  = {10},
  pages   = {103--123},
  year    = {1896}
}

@article{Kollar1995Nonrational,
  author  = {Koll{\'a}r, J{\'a}nos},
  title   = {Nonrational hypersurfaces},
  journal = {Journal of the American Mathematical Society},
  volume  = {8},
  number  = {1},
  pages   = {241--249},
  year    = {1995}
}

@article{Pukhlikov1998,
  author  = {Pukhlikov, Aleksandr V.},
  title   = {Birational automorphisms of {Fano} hypersurfaces},
  journal = {Inventiones Mathematicae},
  volume  = {134},
  number  = {2},
  pages   = {401--426},
  year    = {1998}
}

@article{Shokurov1984Prym,
  author  = {Shokurov, Vyacheslav V.},
  title   = {{Prym} varieties: theory and applications},
  journal = {Mathematics of the USSR-Izvestiya},
  volume  = {23},
  number  = {1},
  pages   = {83--147},
  year    = {1984}
}

@article{Sarkisov1982Conic,
  author  = {Sarkisov, Valerii G.},
  title   = {On conic bundle structures},
  journal = {Mathematics of the USSR-Izvestiya},
  volume  = {20},
  number  = {2},
  pages   = {355--390},
  year    = {1983}
}

@article{Gromov1985,
  author  = {Gromov, Mikhael},
  title   = {Pseudoholomorphic curves in symplectic manifolds},
  journal = {Inventiones Mathematicae},
  volume  = {82},
  number  = {2},
  pages   = {307--347},
  year    = {1985}
}

@article{Witten1988Sigma,
  author  = {Witten, Edward},
  title   = {Topological sigma models},
  journal = {Communications in Mathematical Physics},
  volume  = {118},
  number  = {3},
  pages   = {411--449},
  year    = {1988}
}

@article{Totaro2016Hypersurfaces,
  author  = {Totaro, Burt},
  title   = {Hypersurfaces that are not stably rational},
  journal = {Journal of the American Mathematical Society},
  volume  = {29},
  number  = {3},
  pages   = {883--891},
  year    = {2016}
}

@article{Malgrange1974Asymptotic,
  author  = {Malgrange, Bernard},
  title   = {Int{\'e}grales asymptotiques et monodromie},
  journal = {Annales Scientifiques de l'{\'E}cole Normale Sup{\'e}rieure (4)},
  volume  = {7},
  number  = {3},
  pages   = {405--430},
  year    = {1974}
}

@misc{HolmesMuratore2026Effective,
  author        = {Holmes, Daniel and Muratore, Giosu{\`e}},
  title         = {Effective {Gromov--Witten} computations for {GKM} spaces and a semisimple application},
  year          = {2026},
  note          = {arXiv:2610.37273v2},
  eprint        = {2610.37273},
  archivePrefix = {arXiv},
  primaryClass  = {math.AG},
  url           = {https://arxiv.org/abs/2610.37273}
}

@article{Guenancia2014Cusp,
  author  = {Guenancia, Henri},
  title   = {K{\"a}hler--Einstein metrics with mixed {Poincar\'e} and cone
             singularities along a normal crossing divisor},
  journal = {Annales de l'Institut Fourier},
  year    = {2014},
  volume  = {64},
  number  = {3},
  pages   = {1291--1330},
  doi     = {10.5802/aif.2881}
}

@misc{Integral-Structures,
    author = {Ludmil Katzarkov and Maxim Kontsevich and Tony Pantev and Tony Yue Yu},
    title = {Integral structures},
    note = {In preparation}
}

@article{Pardon2016,
  title = {An algebraic approach to virtual fundamental cycles on moduli spaces of pseudo-holomorphic curves},
  volume = {20},
  ISSN = {1465-3060},
  url = {http://dx.doi.org/10.2140/gt.2016.20.779},
  DOI = {10.2140/gt.2016.20.779},
  number = {2},
  journal = {Geometry \& Topology},
  publisher = {Mathematical Sciences Publishers},
  author = {Pardon,  John},
  year = {2016},
  month = Apr,
  pages = {779--1034}
}

@misc{BelmansFanography,
  author       = {Belmans, Pieter},
  title        = {{Fanography}: an interactive visual atlas of smooth {Fano} 3-folds},
  year         = {2026},
  howpublished = {\url{https://fanography.info/}}
}

@misc{BelmansBenedettiEtAl2026FanoBase,
  author       = {Belmans, Pieter and Benedetti, Vladimiro and Denisi, Francesco and Fatighenti, Enrico and Fern{\'a}ndez P{\'i}riz, Javier and Frassineti, Alessandro and Manivel, Laurent and Papa, Federico and Tanturri, Fabio and Tufo, Federico},
  title        = {{FanoBase}: smooth {Fano} fourfolds in type~{A}},
  year         = {2026},
  howpublished = {\url{https://type-a.fanobase.net/}},
  note         = {Project portal: \url{https://fanobase.net/}}
}

@misc{khan2026intersectiontheoryderivedstacks,
      title={Intersection theory on derived stacks}, 
      author={Adeel A. Khan},
      year={2026},
      eprint={1909.01332},
      archivePrefix={arXiv},
      primaryClass={math.AG},
      url={https://arxiv.org/abs/1909.01332}, 
}

\end{document}